\documentclass[11pt,twoside]{article}
\usepackage{amsmath}
\usepackage{amssymb}
\usepackage{amsthm}
\usepackage{mathrsfs}
\IfFileExists{simplewick.sty}{\usepackage{simplewick}}{}
\usepackage{times}
\usepackage{color}
\let\mathcdot\cdot
\IfFileExists{hep.sty}{\IfFileExists{SIunits.sty}{\usepackage{hep}}{}}{}
\let\cdot\mathcdot
\IfFileExists{leftidx.sty}{\usepackage{leftidx}}{}
\usepackage{graphicx}
\usepackage{float}
\usepackage{enumerate}
\IfFileExists{titletoc.sty}{\usepackage{titletoc}}{}
\IfFileExists{epstopdf.sty}{\usepackage{epstopdf}}{}
\IfFileExists{ulem.sty}{\usepackage{ulem}\normalem}{}
\IfFileExists{appendix.sty}{\usepackage{appendix}}{}

\makeatletter
\IfFileExists{enumitem.sty}{%
  \usepackage{enumitem}
  \@ifpackagelater{enumitem}{2015/01/01}{}{%
    \let\originaldescription\description
    \newcommand{\compactdescription}[1][]{%
      \originaldescription[itemsep=0pt,parsep=0pt,topsep=0pt,partopsep=0pt]}
    \let\description\compactdescription}
}{%
  \let\originalenumerate\enumerate
  \newcommand{\romanenumerate}[1][]{\originalenumerate[\upshape(i)]}
  \def\enumerate{\@ifnextchar[{\romanenumerate}{\originalenumerate}}
  \let\originaldescription\description
  \renewcommand{\description}[1][]{%
    \originaldescription\itemsep=0pt\parsep=0pt\parskip=0pt}
}
\makeatother

\usepackage{array,longtable}
\IfFileExists{booktabs.sty}{\usepackage{booktabs}}{%
  \let\toprule\hline
  \let\midrule\hline
  \let\bottomrule\hline}
\newcolumntype{P}[1]{>{\raggedright\arraybackslash}p{#1}}

\IfFileExists{pgflibraryarrows.meta.code.tex}{%
  \usepackage{tikz}
  \usetikzlibrary{arrows.meta}
  \definecolor{RefBlue}{rgb}{0,0.27451,0.62745}
}{%
  \usepackage{verbatim}
  \newenvironment{tikzpicture}
    {\includegraphics{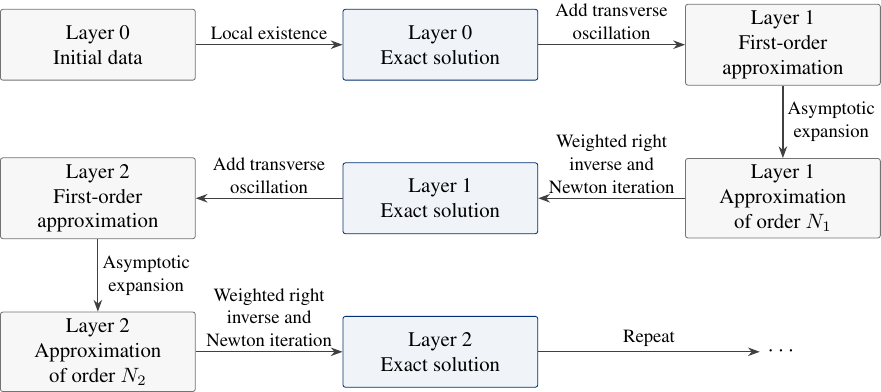}\comment}
    {\endcomment}
}

\usepackage[hyperfootnotes=false]{hyperref}

\allowdisplaybreaks

\def\cA{\mathcal A}
\def\cB{\mathcal B}

\def\cG{\mathcal G}

\def\cL{\mathcal L}

\def\cN{\mathcal N}

\def\cV{\mathcal V}

\def\N{\mathbb N}
\def\Z{{\mathbb Z}}
\def\Q{\mathbb Q}
\def\R{\mathbb R}
\def\T{\mathbb T}

\def\ds{\displaystyle}
\def\f{\frac}
\def\defeq{\stackrel{\rm def}{=}}
\def\p{\partial}

\def\ve{\varepsilon}

\def\ls{\lesssim}

\newcommand{\q}{\dot{Q}}
\newcommand{\abs}[1]{\left|#1\right|}

\newcommand{\Id}{\mathrm{Id}}

\DeclareMathOperator{\Div}{div}

\DeclareMathOperator{\supp}{supp}

\hypersetup{colorlinks=true,linkcolor=blue,citecolor=red,urlcolor=cyan,
  bookmarksnumbered=true,bookmarksdepth=2,
  pdftitle={A counterexample to 3D Majda conjecture},
  pdfauthor={Gao Mu, Lu Yu, Tao Fei, Yin Huicheng}}

\theoremstyle{plain}
\newtheorem{theorem}{Theorem}[section]

\newtheorem{lemma}[theorem]{Lemma}

\newtheorem{assumption2}[theorem]{Assumption}

\theoremstyle{definition}

\newtheorem{remark}[theorem]{Remark}

\numberwithin{equation}{section}
\theoremstyle{plain}

\newcommand{\dd}{\,\mathrm d}
\newcommand{\norm}[1]{\left\lVert #1\right\rVert}
\newcommand{\ii}{\mathrm{i}}
\DeclareMathOperator{\curl}{curl}
\DeclareMathOperator{\tr}{tr}
\providecommand{\Small}{\small}
\makeatletter
\let\originalparagraph\paragraph
\renewcommand{\paragraph}{%
  \@ifnextchar\bgroup{\originalparagraph*}{\originalparagraph}}
\makeatother

\let\originaleqref\eqref
\DeclareRobustCommand{\captioneqref}[1]{\originaleqref{#1}}
\let\eqref\captioneqref

\title{A counterexample to 3D Majda conjecture}

\begin{document}
\author{%
  Gao Mu$^{1}$ \quad Lu Yu$^{2}$ \quad Tao Fei$^{3}$ \quad Yin Huicheng$^{4,}$%
  \footnote{Corresponding author.\newline
    Gao Mu (\texttt{876117149@qq.com}, \texttt{mu\_gao@smail.nju.edu.cn}) is supported by the
    National key research and development program of China (No.~2024YFA1013301).
    Lu Yu (\texttt{luyumath@163.com}) is supported by the NSFC (No.~12501285, No.~12671259),
    the project (No.~ZR2025QC40) supported by the Shandong Provincial Natural Science Foundation,
    and the Science and Technology Start-up Foundation of Shandong University of Technology (No.~425051).
    Tao Fei (\texttt{feitao@njupt.edu.cn}) is supported by the NSFC (No.~12501283),
    the Natural Science Foundation of Jiangsu Province (No.~BK20240602),
    and the Natural Science Research Start-up Foundation of Recruiting Talents of NJUPT (Grant No.~NY223200).
    Yin Huicheng (\texttt{huicheng@nju.edu.cn}, \texttt{05407@njnu.edu.cn}) is supported by the
    NSFC (No.~12331007, No.~12101304).}%
  \\[0.5cm]
  \small $^{1}$ School of Mathematics, Nanjing University, Nanjing 210009, China\\
  \small $^{2}$ School of Mathematics and Statistics, Shandong University of Technology, Zibo 255049, China\\
  \small $^{3}$ School of Science, Nanjing University of Posts and Telecommunications, Nanjing 210023, China\\
  \small $^{4}$ School of Mathematical Sciences and IMS, Nanjing Normal University, Nanjing 210023, China
}
\date{}
\maketitle
\thispagestyle{myheadings}

\begin{abstract}
	On page~89 of the book \emph{``Compressible Fluid Flow and Systems of Conservation Laws in Several Space Variables"} (Springer-Verlag, 1984), A.~Majda conjectured that if a $d$-dimensional nonlinear symmetric hyperbolic system is totally linearly degenerate, then it typically has smooth global solutions when the initial data are in $H^s(\R^d)$ with $s>\frac{d}{2}+1$ unless the solution itself blows up in finite time. In particular, the shock wave formation never happens for any smooth initial data. The pressure law for the 3D isentropic Chaplygin gases is $p(\rho)=p_0-\rho^{-1}$. For positive density, the corresponding compressible Euler equations of Chaplygin gases is a typical example of the totally linearly degenerate system. With respect to the 3D  Euler equations of Chaplygin gases, we will give an example to illustrate that even though the solution itself remains bounded, its first derivatives can blow up in finite time. This is a counterexample of the 3D Majda conjecture. The main ingredient is to use the shear generated at the origin by high frequency oscillations to amplify the vorticity. In this process,
we construct a right inverse for the linearized equations and then use asymptotic expansions and Newton iteration to correct the approximate solution at each layer so that an exact solution is obtained. In this way, the vorticity blows up in finite time while the velocity remains bounded and the density stays between uniform positive lower and upper bounds.
\end{abstract}

\smallskip
\begingroup
\Small
\leftskip=3pc
\rightskip=3pc
\noindent\textbf{Keywords.}\enspace Majda conjecture, symmetric hyperbolic systems, totally linearly degenerate,

\qquad \quad Chaplygin gases, small initial data in Sobolev spaces, vorticity blowup\par
\par
\endgroup
\begingroup
\linespread{0.89}\selectfont
\tableofcontents
\endgroup

\section{Introduction}\label{sec:introduction}

\subsection{Main results and remarks}

Consider the Cauchy problem for a $d$-dimensional nonlinear symmetric hyperbolic system
\begin{equation}\label{eq:intro-symmetric-cauchy}
	\begin{cases}
		\mathbf{A}_0(U)\p_t U+\sum\limits_{j=1}^{d}\mathbf{A}_j(U)\p_j U=0,\quad (t,x)\in(0,T)\times\R^d,\\
		U(0,x)=U_0(x),\quad \quad \quad \quad \quad \quad \quad \quad x\in\R^d,
	\end{cases}
\end{equation}
where $x=(x_1,\ldots,x_d)$, $\p_j=\p_{x_j}$, and $U=U(t,x)=(U_1, \cdot\cdot\cdot, U_m)^T$ takes values in an open set $\Omega\subset\R^m$ containing $0$. The matrices $\mathbf{A}_j(U)$ ($0\le j\le d$) are smooth, real symmetric $m\times m$ matrices,
and $\mathbf{A}_0(U)$ is positive definite in $\Omega$.
Assume that $U_0=(U_{0,1}, \cdot\cdot\cdot, U_{0,m})^T\in H^s(\R^d)$ with $s>\frac{d}{2}+1$ and $U_0(x)\in\Omega$ for $x\in\R^d$.
By \cite{Kato1975,Taylor2011}, there exists $T>0$ such that system \eqref{eq:intro-symmetric-cauchy} admits a unique local classical solution $U$ satisfying
\begin{equation}\label{eq:intro-symmetric-local-regularity}
	U\in C([0,T];H^s(\R^d))\cap C^1([0,T];H^{s-1}(\R^d)).
\end{equation}
For any unit direction $\nu\in\mathbb S^{d-1}$, let $\lambda(U,\nu)$ be a simple eigenvalue of the matrix
$\mathbf{A}_0(U)^{-1}\sum\limits_{j=1}^{d}\nu_j\mathbf{A}_j(U)$,
and let $r(U,\nu)$ be a corresponding right eigenvector.
We recall the following definitions (see \cite{Lax1957}):

If $\nabla_U\lambda(U,\nu)\cdot r(U,\nu)\ne 0$
holds for each state $U$ and some $\nu$,
then $\lambda$ is said to be \textbf{genuinely nonlinear} with respect to the $\nu$-direction;
If $\nabla_U\lambda(U,\nu)\cdot r(U,\nu)=0$ holds for each state $U$ and some $\nu$,
then $\lambda$ is said to be \textbf{linearly degenerate} with respect to the $\nu$-direction.

In addition, if
\begin{equation}\label{eq:intro-linear-degeneracy}
	\nabla_U\lambda(U,\nu)\cdot r(U,\nu)\equiv0
\end{equation}
holds for each eigenvalue $\lambda(U,\nu)$  and all $\nu\in\mathbb S^{d-1}$,
then the system \eqref{eq:intro-symmetric-cauchy} is said to be \textbf{totally linearly degenerate}
(see \cite{Majda1984}).

In general, for nonlinear hyperbolic systems with small smooth initial data or with initial data that are small smooth perturbations,
genuine nonlinearity can lead to the finite time blowup of smooth solutions, which corresponds to the shock formation.
For the 1D case, see \cite{Lax1964,Lax1973} and \cite{John1974}.
For the blowup and shock formation in higher dimensions, see \cite{Alinhac1995Blowup,Alinhac1995Explosion} and \cite{Christodoulou2007}.
On the other hand, for totally linearly degenerate 1D nonlinear hyperbolic systems, global classical solutions can be obtained for small initial data.
See \cite{Bressan1988} and \cite{Li1994}.

\newtheorem*{MajdaConjecture}{Majda Conjecture}
For totally linearly degenerate nonlinear hyperbolic systems in higher dimensions,
A.~Majda proposed the following important conjecture on page~89 of \cite{Majda1984}.

\begin{MajdaConjecture}
	If the multidimensional nonlinear symmetric hyperbolic system is totally linearly degenerate, then it typically has smooth global solutions
	when the initial data are in $H^s(\R^d)$ with $s>\frac{d}{2}+1$ unless the solution itself blows up in finite time.
	In particular, the shock wave formation never happens for any smooth initial data.
\end{MajdaConjecture}

By our knowledge, so far this conjecture has not been solved yet even for the
small initial data. As illustrated in Page 89 of \cite{Majda1984}, the above conjecture is mainly of
mathematical interest but its resolution would elucidate both the nonlinear nature
of the conditions requiring linear degeneracy of each wave field and also might
isolate the fashion in which the shock wave formation arises in quasilinear hyperbolic
systems.
We now give a counterexample to the 3D Majda conjecture. Let's study the Cauchy problem for the 3D isentropic Euler equations
of Chaplygin gases
\begin{equation}\label{eq:intro-euler-cauchy}
	\begin{cases}
		\p_t\rho+\Div(\rho v)=0,\\
		\p_tv+v\cdot\nabla v+\f{1}{\rho}\nabla p(\rho)=0,\\
		(v,\rho)|_{t=0}=(v_{\rm ini},\rho_{\rm ini}),
	\end{cases}
	\qquad (t,x)\in[0,T]\times\R^3,
\end{equation}
where $v=(v^1,v^2,v^3)$ and $\rho>0$ are the velocity and density of the gases, respectively, and the pressure is given by
$p(\rho)=p_0-\rho^{-1}$ with $p_0$ being a constant. It is assumed that $(v_{\rm ini},\rho_{\rm ini})$ is a perturbation of $(v,\rho)=(0,1)$.

Set $U=\binom{v^T}{\rho-1}$. For any unit direction $\nu\in\mathbb S^2$, the characteristic matrix of the system in \eqref{eq:intro-euler-cauchy} is
\begin{equation*}
	\mathbf A_0(U)^{-1}\sum_{j=1}^3\nu_j\mathbf A_j(U)
	=\begin{pmatrix}
		(v\cdot\nu)\mathbf I_3 & \rho^{-3}\nu\\
		\rho\nu^{\mathsf T} & v\cdot\nu
	\end{pmatrix}.
\end{equation*}
Its eigenvalues are
\begin{equation*}
	\lambda_\pm=v\cdot\nu\pm\rho^{-1},\quad \lambda_0=v\cdot\nu,
\end{equation*}
where $\lambda_0$ has multiplicity $2$. The corresponding right eigenvectors are,
\begin{equation*}
	r_\pm=\binom{\nu^T}{\pm\rho^2},\quad r_0=\binom{a^T}{0}\quad (a\ne0,\ a\cdot\nu=0).
\end{equation*}
It is easy to know that
\begin{equation*}
\text{$\nabla_U\lambda_\pm\cdot r_\pm=0$ and $\nabla_U\lambda_0\cdot r_0=0$,}
\end{equation*}
which satisfies \eqref{eq:intro-linear-degeneracy}.
Thus, the 3D isentropic Chaplygin gas equations provide a typical example of a totally linearly degenerate system with
physical significance.

In what follows, $T_{\max}$ denotes the maximal existence time of smooth  solution $(\rho, v)$.
Denote by $C_0(\R^3)$ the space of continuous functions vanishing at infinity, equipped with the norm
$\norm{f}_{C_0(\R^3)}
=\sup\limits_{x\in\R^3}|f(x)|$.
Our main result is stated as follows.

\begin{theorem}\label{thm:round7-small-Hs-blowup}
	For any given $s>\frac{5}{2}$, $\ve>0$ and $\eta>0$,
	there exist initial data $(v_{\rm ini},\rho_{\rm ini})$ satisfying
	\begin{equation}\label{eq:round7-main-compact-data}
		\begin{gathered}
			(v_{\rm ini}, \rho_{\rm ini}-1)\in C_0^\infty(\R^3),\quad
			\inf_{\R^3}\rho_{\rm ini}>0,\quad
			\curl v_{\rm ini}\not\equiv0,\\
			\norm{v_{\rm ini}}_{H^s(\R^3)}
			+\norm{\rho_{\rm ini}-1}_{H^s(\R^3)}<\ve
		\end{gathered}
	\end{equation}
	such that \eqref{eq:intro-euler-cauchy} admits a classical solution $(v,\rho)$ with
	\begin{equation*}
		(v,\rho-1)\in C([0,T_{\max});H^s(\R^3))
		\cap C^1([0,T_{\max});H^{s-1}(\R^3)).
	\end{equation*}
	Meanwhile, it holds that
	\begin{enumerate}
		
		\item
		$0<T_{\max}<\infty$ with $T_{\max}\ls_{s,\eta}\ve^{-1-\eta}$ for
		  $0<\ve\le1$.

		\item $(v,\rho-1)\in C([0,T_{\max}];C_0(\R^3))$
		and
		\begin{equation}\label{eq:round8-main-bounded-state}
			\begin{gathered}
				\sup_{0\le t\le T_{\max}}
				\norm{v(t)}_{L^\infty(\R^3)}\le1,\quad\sup_{0\le t\le T_{\max}}
				\norm{\rho(t)-1}_{L^\infty(\R^3)}\le\f12.
			\end{gathered}
		\end{equation}
		
		\item
		\begin{equation}\label{eq:round8-main-vorticity-and-endpoint}
			\limsup_{t\uparrow T_{\max}}|\curl v(t,0)|=\infty,\quad \limsup_{t\uparrow T_{\max}}
			\norm{\nabla v(t)}_{L^\infty(\R^3)}=\infty.
		\end{equation}
	\end{enumerate}
\end{theorem}

\begin{remark}[Irrotational initial data]\label{rmk:irrotational-global}
	Let $s\ge5$ be an integer. If the initial data satisfy
	\begin{equation*}
		\curl v_{\rm ini}=0,\quad
		\norm{v_{\rm ini}}_{H^s(\R^3)}+\norm{\rho_{\rm ini}-1}_{H^s(\R^3)}\le\ve,
	\end{equation*}
	then the corresponding classical solution exists globally for sufficiently small $\ve>0$. See \cite{GaoYin2026}.
\end{remark}

\begin{remark}[Polytropic gases]
	The conclusions of Theorem~\ref{thm:round7-small-Hs-blowup} also hold for the 3D isentropic Euler equations of polytropic gases
with pressure law
	$p(\rho)=A\rho^\gamma$, where $A>0$ and $\gamma>1$ are constants.
	For any $s>\f{5}{2}$ and $\eta>0$, one can choose initial data $(v_{\rm ini},\rho_{\rm ini})$ satisfying \eqref{eq:round7-main-compact-data}
	such that $\limsup_{t\uparrow T_{\max}}|\curl v(t,0)|=\infty$, whereas the velocity and density remain bounded and
keep continuous up to $T_{\max}$,
	$\f{1}{2}\le\rho\le\f{3}{2}$ and $T_{\max}\ls_{A,\gamma,s,\eta}\ve^{-1-\eta}$ for $0<\ve\le1$. Indeed, by setting the enthalpy
	$h=\f{A\gamma}{\gamma-1}(\rho^{\gamma-1}-1)$, one can write the equation of the enthalpy as $(\p_t+v\cdot\nabla)h+[A\gamma+(\gamma-1)h]\Div v=0$ (comparing with \eqref{gm-10} below). Note that here method can be used to keep the enthalpy $h$ uniformly small in time
since the resulting equations of polytropic gases and Chaplygin gases have entirely analogous structures.
\end{remark}

\begin{remark}[Lifespan]
	By the standard energy estimates for symmetric hyperbolic systems, for any fixed $s>\frac{5}{2}$ and sufficiently small initial data satisfying
	\eqref{eq:round7-main-compact-data}, the local solution with the regularity
	\eqref{eq:intro-symmetric-local-regularity} admits $T_{\max}\gtrsim_s\ve^{-1}$.
	On the other hand, it follows from our Theorem~\ref{thm:round7-small-Hs-blowup} that
	for any $\eta>0$, there exist smooth and compactly supported initial perturbations satisfying
	\eqref{eq:round7-main-compact-data} such that $T_{\max}\ls_{s,\eta}\ve^{-1-\eta}$.
	Since $\eta>0$ can be arbitrarily small,
	even if the initial perturbations are restricted to smooth functions of compact support,
	the above lower bound of the lifespan cannot be uniformly improved to
	$T_{\max}\gtrsim_{s,\sigma}\ve^{-1-\sigma}$
	for any fixed constant $\sigma>0$.
\end{remark}

\begin{remark}[Comparison with 3D incompressible Euler equations]
The proof on Theorem \ref{thm:round7-small-Hs-blowup} is essentially motivated by  \cite{AlpogeBuckmasterCoiculescu2026}
and \cite{OpenAI2026},  where the lifespan $T_{\rm Op}$ of smooth solutions to 3D incompressible Euler equations is finite
due to $\limsup\limits_{t\uparrow T_{\rm Op}}\norm{\nabla u(t,\cdot)}_{L^\infty(\R^3)}=\infty$ and $\int_0^{T_{\rm Op}}\norm{\curl u(t,\cdot)}_{L^\infty(\R^3)}\dd t=\infty$ for some class of smooth initial data $u(0,x)$. Note that for the 3D incompressible Euler equations, the pressure is determined
by an elliptic equation derived from the divergence constraint $\Div u=0$.
However, for the 3D compressible Chaplygin gases, the pressure is given by the density, and
we require to control the coupling between the density and the velocity. In this process,
a weighted right inverse is constructed for the linearized equations and the Newton iteration
is used to correct the approximate solution at each layer.
\end{remark}

\begin{remark}[2D case of \eqref{eq:intro-euler-cauchy}]\label{Rem-3}
	In the 2D case of \eqref{eq:intro-euler-cauchy}, when the general initial perturbations satisfy
	$(v_{\rm ini},\rho_{\rm ini}-1)\in C_0^\infty(\R^2;\R^3)$
	and $\curl v_{\rm ini}\not\equiv0$, the Majda conjecture remains open.
It is pointed out that for the small axisymmetric initial data,  \eqref{eq:intro-euler-cauchy} in 2D case
has global smooth solutions (see \cite{HouYinAxis2019,HouYin2020}).
\end{remark}

\subsection{Previous results}

\textbf{Nonlinear hyperbolic systems.}
For 1D strictly hyperbolic systems with being weakly linearly degenerate, the global classical small solutions exist (see \cite{LiZhouKong1994}).
In addition, when 1D strictly hyperbolic and totally linearly degenerate systems of conservation laws admit a particular block reduction
and the $C^1$ norm of the initial data is bounded,
a uniform bound on the solution itself over a finite time interval can control its first derivatives (see \cite{LiPengYangZhou2008,Li2009}).
For the plane waves of the augmented Born-Infeld system with linearly degenerate characteristic families,
the classical solution can blow up in finite time while the wave speeds remain bounded (see \cite{NevesSerre2005}).
For global existence of solutions to the 3D Maxwell-Born-Infeld equations with small initial data in weighted spaces,
one can be referred to \cite{Speck2012}.
On the other hand, for the compressible Euler equations of polytropic gases, see \cite{chen-young-zhang-2013,ChenChenZhu2021} for shock formation and global solutions in 1D case,
and see \cite{Alinhac1993,Godin2005,MakinoUkaiKawashima1986,Rammaha1989,Sideris1985,Sideris1997} for finite
time blowup and the lifespan of solutions in higher dimensions.
For the construction of shocks in 3D spherically symmetric flows, see \cite{Yin2004}.
For shock formation from initial data with nonzero vorticity in 2D and 3D isentropic flows, see \cite{LukSpeckShock2018,buckmaster-shkoller-vicol-2022,BuckmasterShkollerVicol2023}.
For asymptotically self-similar implosion of 3D polytropic gases, see \cite{MerleEtAlProfiles2022,MerleEtAl2022}.
In 2D rotationally symmetric flows and in dimensions $d\ge3$, density implosion can be accompanied by vorticity blowup,
see \cite{ChenCialdeaShkollerVicol2026,Chen2025}.
For the construction of nonisentropic self-similar cavity flows, see \cite{JenssenTsikkou2026}.

\medskip
The relevant results for compressible Euler equations of  Chaplygin gases are as follows.

\medskip
\noindent\textbf{(1) Isentropic irrotational flows.}
In this case, the corresponding potential flow equation satisfies both the first and the second null conditions. Then
the global existence results for the small and compactly supported initial data in 2D and 3D follow from the corresponding
conclusions of nonlinear wave equations with null conditions (see
\cite{Alinhac2001,Alinhac2001II,Christodoulou1986,Klainerman1986}).
For the results on the related 2D nonlinear wave equations with small initial data of noncompact support, one can see \cite{CaiLeiMasmoudi2018,HouYinNull2020}.
In 3D case, we have established the global existence for small initial data with weak decay (\cite{GaoYinWeak2026}),
as well as the global existence and scattering for small initial data in the usual $H^s$ space
with $s\ge5$ an integer (\cite{GaoYin2026}).
For the global smooth solutions in 2D and 3D with large short-pulse initial data satisfying compatibility conditions,
one can see
\cite{DingXinYin2025}.
On $\R^3\times\T$ and $\R^2\times\T$, the related global existence and scattering in the energy space for small data in weighted spaces
were proved in \cite{HouTaoYinWaveguide2024} and \cite{HouTaoYinWaveguide2026}, respectively.
For the global existence of small smooth solutions in 2D/3D cases and in the exterior domain of a convex obstacle, see \cite{HouYinYuanExterior2026,LiYinExterior2018}.
Additionally, for 3D case, the authors in \cite[Theorem~11.3]{AbbresciaSpeckYu2026} proved global existence of classical solutions
for a class of small spherically symmetric perturbations with a rarefactive $\frac{1}{r}$ tail in the density.
For 2D case, it is shown that the radial initial data satisfying a compression condition on an annulus can lead to finite time blowup
(see \cite[Theorem~3.3]{LaiZhu2022}).
For 1D isentropic case, a global classical solution exists if the initial Riemann invariants belong to $H^s_{\mathrm{ul}}$ with $s\ge2$ and take values in a compact rectangle (see \cite[Theorem~3.5(b)]{Majda1984}).
Finite time blowup of the density and delta-like singularities can occur when the initial characteristic speeds
satisfy a crossing condition (see \cite{KongWeiZhang2014}).
For the local continuation by a $\delta$-shock after cusp formation, see \cite{KongWei2014}. For other conditions leading to
density blowup and constructions of such solutions, see \cite{LaiZhu2022,DingXinYin2025}.
For mass concentration in 1D Riemann problem, the existence and uniqueness of global weak solutions for large initial
data in $L^1_{\mathrm{loc}}$, and measure-valued solutions to the free piston problem, one can be referred to  \cite{Brenier2005,ChenQuWang2021,ZhouChenWang2026}, respectively.

\medskip
\noindent\textbf{(2) Isentropic flows with nonzero vorticity.}
For global existence in 2D case, with respect to the small compactly supported axisymmetric perturbations
and nonzero vorticity, see \cite{HouYinAxis2019}.
For global existence with small axisymmetric perturbations of a background flow with large angular velocity, see \cite{WeiZhangZhao2022}.
For initial data with nonzero vorticity and without the symmetry assumptions, the authors in \cite{HouYin2023,HouYin2022} proved that the
lifespan $T_{\max}\ge\frac{c}{\delta}$ holds in 2D and 3D cases, where $\delta$ is the size of the initial vorticity.

\medskip
\noindent\textbf{(3) Nonisentropic flows.}
For the global smooth solutions arising from small and smooth compactly supported perturbations with spherical symmetry in 3D and radial symmetry in 2D, see \cite{Godin2007,DingWittYin2015}, respectively.
For 2D small axisymmetric perturbations, the global existence result in \cite{HouYin2020} was obtained for variable entropy, nonzero vorticity and noncompactly supported initial data.

\begingroup
\fontsize{9}{11.4}\selectfont
\setlength{\tabcolsep}{3pt}
\renewcommand{\arraystretch}{1.17}

\begin{longtable}{@{}P{.72cm}P{1.36cm}P{1.38cm}P{1.94cm}
P{\dimexpr\linewidth-10.70cm-12\tabcolsep\relax}P{2.60cm}P{2.70cm}@{}}
	\caption{Global existence, lower bounds on the lifespan and finite time blowup for Chaplygin gases}%
	\label{tab:previous-chaplygin}\\
	\toprule
	Dim. & Equations & Initial vorticity & Symmetry & Conditions on the initial data & Conclusion & Reference\\
	\midrule
	\endfirsthead
	
	\toprule
	Dim. & Equations & Initial vorticity & Symmetry & Conditions on the initial data & Conclusion & Reference\\
	\midrule
	\endhead
	
	\midrule
	\endfoot
	
	\bottomrule
	\endlastfoot
		1 & Isentropic & -- & General & Initial Riemann invariants in $H^s_{\mathrm{ul}}$, $s\ge2$, taking values in a compact rectangle contained in the region of strict hyperbolicity & $T_{\max}=\infty$ & \cite{Majda1984}\\
		1 & Isentropic & -- & General & A specific crossing condition on the two families of initial characteristic speeds & Density blowup and delta-like singularities & \cite{KongWeiZhang2014}\\
		1 & Isentropic & -- & General & Constant density and a compression condition on the velocities at both ends & Density blowup & \cite{LaiZhu2022}\\
		\midrule
		2 & Isentropic & Zero & Radial & A compression condition on an annulus away from the origin & Density blowup & \cite{LaiZhu2022}\\
		2 & Isentropic & Zero & General & Small, smooth, compactly supported perturbations & $T_{\max}=\infty$ & \cite{Alinhac2001}\\
		2 & Isentropic & Zero & General & Large short-pulse data satisfying the required conditions & $T_{\max}=\infty$ & \cite{DingXinYin2025}\\
		2 & Full Euler & Zero & Radial & Small, smooth, compactly supported perturbations with possibly variable entropy & $T_{\max}=\infty$ & \cite{DingWittYin2015}\\
		2 & Isentropic & Possibly nonzero & Axisymmetric & Small, smooth, compactly supported perturbations & $T_{\max}=\infty$ & \cite{HouYinAxis2019}\\
		2 & Full Euler & Possibly nonzero & Axisymmetric & Perturbations small in weighted norms, possibly with noncompact support and variable entropy & $T_{\max}=\infty$ & \cite{HouYin2020}\\
		2 & Isentropic & Possibly nonzero & Axisymmetric & Small axisymmetric perturbations of a flow with large angular velocity & $T_{\max}=\infty$ & \cite{WeiZhangZhao2022}\\
		2 & Isentropic & Possibly nonzero & General & Perturbations small in weighted norms & $T_{\max}\ge\frac{c}{\delta}$ & \cite{HouYin2023}\\
		\midrule
		3 & Isentropic & Zero & General & Small, smooth, compactly supported perturbations & $T_{\max}=\infty$ & \cite{Christodoulou1986}, \cite{Klainerman1986}\\
		3 & Isentropic & Zero & General & Small unweighted $H^s$ norm for an integer $s\ge5$ & $T_{\max}=\infty$, scattering & \cite{GaoYin2026}\\
		3 & Isentropic & Zero & General & Large short-pulse data satisfying compatibility conditions & $T_{\max}=\infty$ &  \cite{DingXinYin2025}\\
		3 & Full Euler & Zero & Spherical & Small, smooth, compactly supported perturbations with possibly variable entropy & $T_{\max}=\infty$ &  \cite{Godin2007}\\
		3 & Isentropic & Possibly nonzero & General & Perturbations small in weighted norms & $T_{\max}\ge\frac{c}{\delta}$ & \cite{HouYin2022}\\
		3 & Isentropic & Zero & Spherical & Small perturbations with a rarefactive $\frac{1}{r}$ tail in the density & $T_{\max}=\infty$ & \cite{AbbresciaSpeckYu2026}\\
	\end{longtable}
	\endgroup

\subsection{Sketch of the proof}
We reformulate \eqref{eq:intro-euler-cauchy} as a system of the velocity $v$ and the enthalpy $h=\f{1-\rho^{-2}}{2}$
\begin{equation}\label{gm-10}
	\begin{cases}
		(\p_t+v\cdot\nabla)v+\nabla h=0,\\
		(\p_t+v\cdot\nabla)h+(1-2h)\Div v=0,
	\end{cases}	\qquad (t,x)\in[0,T]\times\R^3.
\end{equation}
Our aim is to amplify the vorticity at the origin layer by layer through an iteration
and let the vorticity blow up in finite time.
More concretely, we first construct a solution for the initial iteration,
which is called the solution at layer 0 and is constructed as follows.

Taking a large parameter $L_1\ge2$ and a small parameter $0<\ve_1\ll1$ which will be determined later, and setting
\begin{equation*}
	\mathbf{B}_{L_1}=\begin{pmatrix}
		0&1&0\\
		0&0&0\\
		0&L_1^{-2}&0
	\end{pmatrix}.
\end{equation*}
Choosing a smooth radial cutoff function $\chi_0$
such that $\chi_0$ equals $1$ for $|x|\le1$ and $0$ for $|x|\ge2$.
Let the initial velocity and enthalpy at layer~0 defined as
\begin{equation*}
	v_0(0,x)=\ve_1\curl\big[-\f13\chi_0(x)x\times(\mathbf{B}_{L_1}x)\big],
	\quad h_0(0,x)=0.
\end{equation*}
In particular, one has that for $|x|\le1$,
\begin{equation*}
	v_0(0,x)=\ve_1(x_2,0,L_1^{-2}x_2),
	\quad \nabla v_0(0,0)=\ve_1\mathbf{B}_{L_1}.
\end{equation*}
The left panel of Figure~\ref{fig:sketch-seed-velocity-components} below shows the velocity field near the origin. By the
local existence theory, these initial data lead to a smooth solution $(v_0,h_0)$ at layer~0.

Adding an oscillation to the solution $(v_0,h_0)$ at layer 0 gives the first order approximation in
the scale $\lambda_1^{-1}$ at layer 1
\begin{equation*}
	(v_1^{(1)},h_1^{(1)})
	=\bigl(v_0+\lambda_1^{-1}\vec a_1 f_{\nu_1}(\lambda_1\phi_1),\,h_0\bigr),
\end{equation*}
where the phase $\phi_1$ is transported by $v_0$ and the amplitude $\vec a_1$ is orthogonal to $\nabla\phi_1$.
Take $\Lambda>0$ sufficiently large and set $\lambda_1=L_1^\Lambda$, $\nu_1=L_1^{-1010}$ and
$\chi_{\rm osc}(x)=\chi_0(4x)$ so that the initial velocity increment is
\begin{equation*}
	(v_1^{(1)}-v_0)(0,x)
	=\f{\ve_1L_1^{-10}}{\lambda_1}
	\chi_{\rm osc}(L_1^{1000}x)f_{\nu_1}(\lambda_1x_1)e_2.
\end{equation*}
One can see the middle panel of Figure~\ref{fig:sketch-seed-velocity-components}. Here $f_{\nu_1}$ is assumed to satisfy
$f_{\nu_1}(0)=0$ and $f_{\nu_1}'(0)=\nu_1^{-1}$. It follows that
\begin{equation}\label{gm-11}
	\nabla(v_1^{(1)}-v_0)(0,0)
	=\ve_1L_1^{1000}e_2e_1^{\mathsf T},
	\quad
	\curl(v_1^{(1)}-v_0)(0,0)=\ve_1L_1^{1000}e_3.
\end{equation}
This oscillation produces a shear at the origin, which will initiate the amplification of vorticity in subsequent layers.
\begin{figure}[H]
	\centering
	\includegraphics[width=\linewidth]{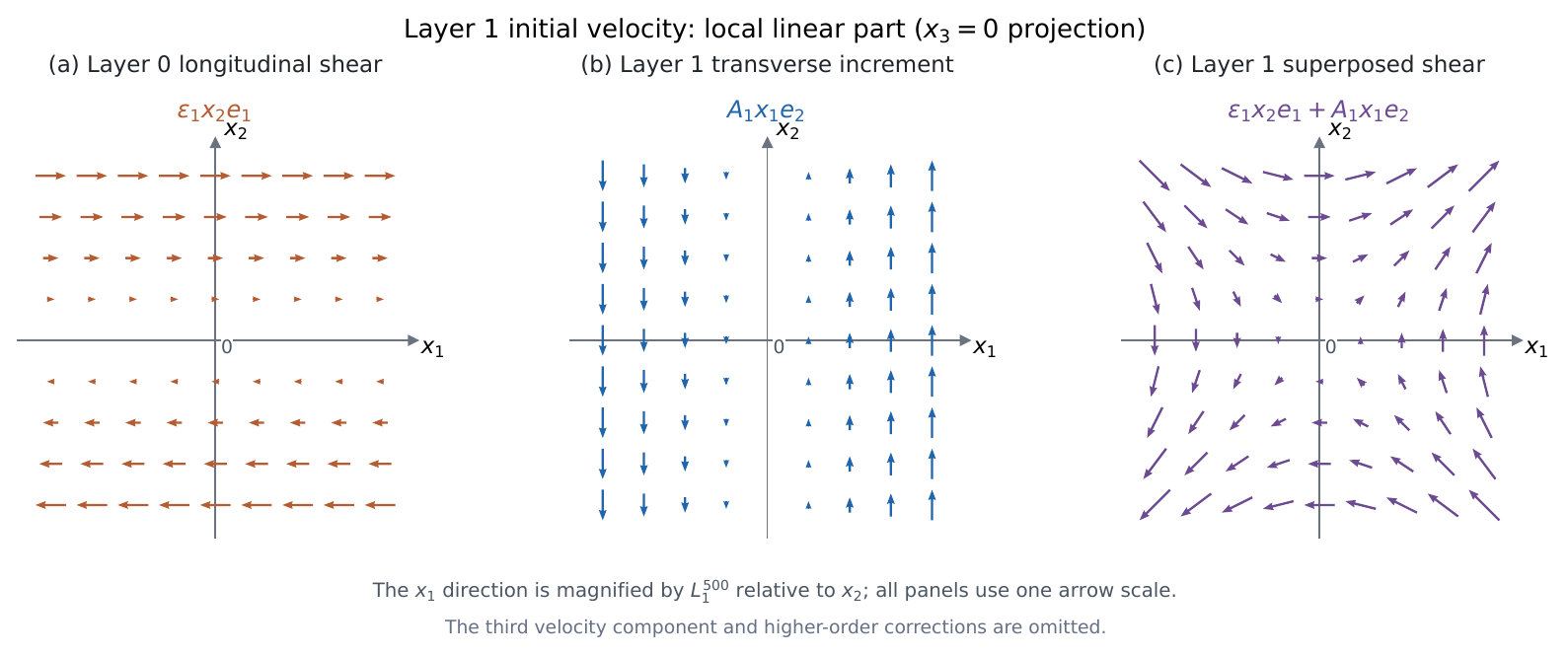}
	\caption{
		The left, middle and right panels show the initial velocity at layer~0, the velocity increment in the $e_2$ direction and their superposition, respectively. In panels (b) and (c), $A_1=\ve_1L_1^{1000}$ by \eqref{gm-11}.
		}
	\label{fig:sketch-seed-velocity-components}
\end{figure}

\noindent\textbf{Vorticity amplification in the first order approximation.}
\vskip 0.1 true cm

It is pointed out that the amplification of vorticity from one layer to the next layer relies on the same shear mechanism as in~\cite{AlpogeBuckmasterCoiculescu2026,OpenAI2026}. To see intuitively how the vorticity grows from layer to layer, we first make a heuristic calculation through assuming that the approximate solution obtained after each addition of an oscillation is itself an exact solution.
In the following formal iteration, it is supposed that the solution at layer $j$ is
\begin{equation*}
 (v_j,h_j)
 =\bigl(v_{j-1}+\lambda_j^{-1}\vec a_j f_{\nu_j}(\lambda_j\phi_j),\ h_{j-1}\bigr),
 \quad j\ge1.
\end{equation*}
Let the phase $\phi_j$ be odd, $\phi_j(t,0)=0$, and
\begin{equation*}
 (\p_t+v_{j-1}\cdot\nabla)\phi_j=0,\quad \vec a_j\cdot\nabla\phi_j=0.
\end{equation*}
In addition, let $p_j^{\rm fr}(t)$ and $q_j^{\rm fr}(t)$ be the unit vectors in the directions of the nonzero
vectors $\nabla\phi_j(t,0)$ and $\vec a_j(t,0)$ at the origin, respectively. Define
\begin{equation*}
 \mathfrak s_j(t)=\f{|\vec a_j(t,0)|\,|\nabla\phi_j(t,0)|}{\nu_j},
 \quad n_j^{\rm fr}(t)=p_j^{\rm fr}(t)\times q_j^{\rm fr}(t).
\end{equation*}
Due to $f_{\nu_j}(0)=0$, $f_{\nu_j}'(0)=\nu_j^{-1}$ and $\phi_j(t,0)=0$, one has
\begin{equation}\label{gm-12}
 \begin{gathered}
  \nabla(v_j-v_{j-1})(t,0)
  =\f{\vec a_j(t,0)(\nabla\phi_j(t,0))^{\mathsf T}}{\nu_j}
  =\mathfrak s_j(t)q_j^{\rm fr}(t)(p_j^{\rm fr}(t))^{\mathsf T},\\
  \curl(v_j-v_{j-1})(t,0)
  =\f{\nabla\phi_j(t,0)\times\vec a_j(t,0)}{\nu_j}
  =\mathfrak s_j(t)n_j^{\rm fr}(t).
 \end{gathered}
\end{equation}
Note that $\mathfrak s_1(0)=\ve_1 L_1^{1000}$ by \eqref{gm-11}.

For $j\ge2$, set
\begin{equation*}
 L_2=L_1,\quad L_{j+1}=L_j^2,\quad
 \nu_j=e^{-8L_j^{1/4}},\quad \lambda_j=e^{L_j^{3/8}}.
\end{equation*}
Let $t_1=0$. By continuity of the vorticity at the preceding layer, one can successively choose $t_j>t_{j-1}$ in the existence
interval of the smooth solution at that layer so that
\begin{equation*}
 \begin{gathered}
  0<t_j-t_{j-1}\le2^{-j},\quad j\ge2,\\
  |\curl v_{j-1}(t_j,0)-\curl v_{j-1}(t_{j-1},0)|
  \le\mathfrak s_{j-1}(t_{j-1}).
 \end{gathered}
\end{equation*}
Thus $t_j\uparrow T_\infty<\infty$. Once $t_j$ is fixed, one then normalizes the amplitude at layer $j$ so that
\begin{equation*}
 |\vec a_j(t_j,0)|\,|\nabla\phi_j(t_j,0)|
 =\ve_1 e^{-7L_j^{1/4}},
 \quad \mathfrak s_j(t_j)=\ve_1 e^{L_j^{1/4}}.
\end{equation*}
Consequently,
\begin{equation}\label{eq:sketch-target-vorticity-increment}
	|\curl(v_j-v_{j-1})(t_j,0)|= \ve_1 e^{L_j^{1/4}}.
\end{equation}

The initial data at layer~0 together with \eqref{gm-11} give $|\curl v_1(0,0)|\ls\ve_1 L_1^{1000}$.
By the choice of $t_2$ and \eqref{eq:sketch-target-vorticity-increment}, for sufficiently large $L_1$ one obtains
\begin{equation*}
 |\curl v_2(t_2,0)|
 \le C\ve_1L_1^{1000}+\ve_1e^{L_2^{1/4}}
 \le2\ve_1e^{L_2^{1/4}} .
\end{equation*}
For $j\ge3$, suppose that $|\curl v_{j-1}(t_{j-1},0)|\le2\ve_1e^{L_{j-1}^{1/4}}$.
In view of the choice of $t_j$ and the identity $\mathfrak s_{j-1}(t_{j-1})=\ve_1e^{L_{j-1}^{1/4}}$, we have
\begin{equation*}
 |\curl v_{j-1}(t_j,0)|\le3\ve_1e^{L_{j-1}^{1/4}} .
\end{equation*}
Combining \eqref{gm-12} with $|n_j^{\rm fr}(t_j)|=1$ and $L_{j-1}^{1/4}=L_j^{1/8}$ yields that for sufficiently large $L_1$,
\begin{equation*}
 \begin{aligned}
  |\curl v_j(t_j,0)|
  &=\big|\curl v_{j-1}(t_j,0)+\ve_1 e^{L_j^{1/4}}n_j^{\rm fr}(t_j)\big|\\
  &\le\ve_1 e^{L_j^{1/4}}+3\ve_1e^{L_{j-1}^{1/4}}
  \le2\ve_1e^{L_j^{1/4}},\\
  |\curl v_j(t_j,0)|
  &\ge\ve_1 e^{L_j^{1/4}}-3\ve_1e^{L_{j-1}^{1/4}}
  \ge\f12\ve_1e^{L_j^{1/4}} .
 \end{aligned}
\end{equation*}
The upper bound closes the induction, while the lower bound tends to infinity as $j\to\infty$.

\medskip
\noindent\textbf{From the first order approximation to an exact solution}
\vskip 0.1 true cm

The difficulty with the preceding argument is that the approximate solutions are not exact. An elaborate correction
will turn each approximate solution into an exact one while preserving the amplification of vorticity from layer to layer. In the rigorous argument, we also need the solution itself to remain bounded as the vorticity blows up in finite time. Based on this, the preceding heuristic argument
needs to be refined and some parameters including $\{t_j\}$ may have to be chosen again. \textbf{To handle the coupling between density and velocity in the compressible equations, we construct a weighted right inverse for the linearized equations
and use Newton iteration to correct the approximate solution at each layer to obtain an exact solution.
This method is obviously different from those in \cite{AlpogeBuckmasterCoiculescu2026,OpenAI2026}.}

The actual iteration will utilize the exact solution at layer $j-1$ as the background.
Note that the residual of the first order approximation still contains the terms of order $\lambda_j^{-1}$.
Successively canceling the coefficients of the residual in the increasing powers of $\lambda_j^{-1}$ will yield the approximation of order $N_j$
\begin{equation*}
	(v_j^a,h_j^a)
	=(v_{j-1},h_{j-1})
	+\sum_{n=1}^{N_j}\lambda_j^{-n}V_{n,j}\big(t,x,\lambda_j\phi_j(t,x)\big).
\end{equation*}
Denote by $\cN$ the residual map formed by the left-hand sides of \eqref{gm-10} (see Section~\ref{subsec:common-residual}).
In the $\mathcal F_1$ norm (see Section~\ref{subsec:common-function-spaces}), the residual of the approximate solution will satisfy
\begin{equation*}
	\norm{\cN(v_j^a,h_j^a)}_{\mathcal F_1}
	\le\lambda_j^{-N_j}e^{G_j}.
\end{equation*}

Set $\Phi_j(z)=\cN\big((v_j^a,h_j^a)+z\big)$. We seek $z$ such that $\Phi_j(z)=0$ holds and $(v_j^a,h_j^a)+z$ is an exact solution of \eqref{gm-10}.
To this end, we will construct a weighted right inverse $\cG_j(z)$ for the linearized equations such that
\begin{equation*}
	\Phi_j'(z)\cG_j(z)f=f .
\end{equation*}
The map $\Phi_j$ is a quadratic polynomial. Choosing the iteration increment given by the right inverse to cancel the residual
against the linear term, and leaving the quadratic remainder $\cB(w^{(k)},w^{(k)})$ as the new residual. More precisely,
\begin{equation*}
	\begin{gathered}
		z^{(0)}=0,\quad
		w^{(k)}=-\cG_j(z^{(k)})\Phi_j(z^{(k)}),\quad
		z^{(k+1)}=z^{(k)}+w^{(k)},\\
		\Phi_j(z^{(k+1)})=\cB(w^{(k)},w^{(k)}).
	\end{gathered}
\end{equation*}
Noting that the loss of derivatives at each step can be controlled in the norms defined in Section~\ref{subsec:common-function-spaces}.
By choosing the truncation order $N_j$ large enough to make the initial residual sufficiently small, one obtains $z^{(k)}\to z_j$ and $\Phi_j(z_j)=0$ by Newton iteration.

It can be shown that at the origin the exact solution $(v_j,h_j)=(v_j^a,h_j^a)+z_j$ satisfies
\begin{equation*}
	\nabla(v_j-v_{j-1})(t,0)
	=\mathfrak s_j(t)q_j^{\rm fr}(t)(p_j^{\rm fr}(t))^{\mathsf T}+\mathbf{E}_j(t),
	\quad \sup_{0\le t\le T_j}|\mathbf{E}_j(t)|\le\ve_1\lambda_j^{-1/4}.
\end{equation*}
Thus the vorticity can still be made to increase from layer to layer. Finally, passing to the limit in the sequence of exact solutions obtained at successive layers yields a solution for which both the vorticity and the $L^\infty$ norm of the velocity gradient blow up in finite time. The following diagram summarizes the iteration.

\begin{center}
	\begin{tikzpicture}[
		state box/.style={draw=black!55,fill=black!3,rounded corners=1.2pt,
			minimum width=33mm,minimum height=12mm,inner sep=3pt,font=\small,align=center},
		exact box/.style={state box,draw=RefBlue!70!black,fill=RefBlue!6},
		construction arrow/.style={-{Stealth[length=2.0mm,width=1.45mm]},semithick,draw=black!75},
		arrow text/.style={font=\footnotesize,align=center,inner sep=2pt}
		]
		\node[state box] (initial) at (0,0) {Layer 0\\Initial data};
		\node[exact box] (layerzero) at (5.8,0) {Layer 0\\Exact solution};
		\node[state box] (seedfirst) at (11.6,0) {Layer 1\\First order\\approximation};
		\node[state box] (seedhigh) at (11.6,-2.60) {Layer 1\\Approximation\\of order $N_1$};
		\node[exact box] (seedexact) at (5.8,-2.60) {Layer 1\\Exact solution};
		\node[state box] (nextfirst) at (0,-2.60) {Layer 2\\First order\\approximation};
		\node[state box] (nexthigh) at (0,-5.20) {Layer 2\\Approximation\\of order $N_2$};
		\node[exact box] (nextexact) at (5.8,-5.20) {Layer 2\\Exact solution};
		\node (repeat) at (11.6,-5.20) {$\cdots$};
		\draw[construction arrow] (initial) -- node[arrow text,above]{Local existence} (layerzero);
		\draw[construction arrow] (layerzero) -- node[arrow text,above]{Add transverse\\oscillation} (seedfirst);
		\draw[construction arrow] (seedfirst) -- node[arrow text,right]{Asymptotic\\expansion} (seedhigh);
		\draw[construction arrow] (seedhigh) -- node[arrow text,above]{Weighted right\\inverse and\\Newton iteration} (seedexact);
		\draw[construction arrow] (seedexact) -- node[arrow text,above]{Add transverse\\oscillation} (nextfirst);
		\draw[construction arrow] (nextfirst) -- node[arrow text,right]{Asymptotic\\expansion} (nexthigh);
		\draw[construction arrow] (nexthigh) -- node[arrow text,above]{Weighted right\\inverse and\\Newton iteration} (nextexact);
		\draw[construction arrow] (nextexact) -- node[arrow text,above]{Repeat} (repeat);
	\end{tikzpicture}
\end{center}

The rest of the paper is organized as follows.
Section~\ref{sec:preliminaries} gives Gevrey energy estimates, defines the weighted function spaces and establishes the
basic lemma on Newton iteration used below.
In Section~\ref{sec:iteration-process}, we write the equations in \eqref{eq:intro-euler-cauchy} as a symmetric hyperbolic system for the velocity and enthalpy, choose the initial data at layer~0 and construct the solution at layer~0.
In Section~\ref{sec:construct-1}, we add an oscillation to the solution at layer~0 and construct the solution at layer~1 by an asymptotic expansion and a Newton correction.
Section~\ref{sec:physical-one-step} constructs the solution at layer~$j$ and verifies the induction hypotheses required for the next layer.
In Section~\ref{sec:physical-limit}, we construct the limiting solution, cut off the limiting initial data and prove Theorem~\ref{thm:round7-small-Hs-blowup}.
To bring out the main steps of the iterative construction, we defer the proofs of a number of estimates in the main text to the appendices.
Appendix~\ref{sec:appendix-displacement-tools} collects the auxiliary lemmas used in the main text.
Appendices~\ref{sec:appendix-0-proofs}, \ref{sec:appendix-seed-proofs} and \ref{sec:appendix-outer-proofs} give the proofs of the relevant lemmas in Sections~\ref{sec:iteration-process}, \ref{sec:construct-1} and \ref{sec:physical-one-step}, respectively.
For convenience of readers, Appendix~\ref{sec:notations} collects the notation used in different sections of the main text and the corresponding definitions.

\subsection{Declaration on the use of AI and formal verification}

The mathematical proofs, including the development
of the arguments and the derivation of the estimates,
were obtained with assistance from GPT-6.0 Astra (OpenAI)
in Chat mode.
GPT-6.1 Sol, GPT-6.2 Sol, GPT-6.0 Astra, and GPT-6.2 Astra
(OpenAI) were subsequently used to refine the mathematical
arguments, improve the exposition and construct the
formal proofs in Lean~4.

The authors have a clear understanding of the main ideas
and the overall structure of the construction.
The authors themselves have reorganized and rewritten the
manuscript. The present version makes the main line of the
proof explicitly and presents the mathematical arguments
in a form that allows readers to follow and verify them
step by step.

The authors have also examined the formal statements of
the main results in Lean~4. A complete line-by-line human
verification of the written proof is still in progress.

We make the present manuscript and the accompanying Lean~4
formalization publicly available for independent examination
by the mathematical community. The exposition will be
further refined in subsequent versions.

The authors take full responsibility for the contents
of this work.

\section{Preliminaries}\label{sec:preliminaries}
Throughout this paper, for a tensor $\mathbf A$ of order $k$ ($k\ge1$), define the operator norm by
\begin{equation*}
	\begin{gathered}
		\abs{\mathbf A}_{\mathrm{op}}
		=\sup_{\abs{z_1}=\cdots=\abs{z_k}=1}\abs{\mathbf A [z_1,\ldots,z_k]}.
	\end{gathered}
\end{equation*}
For a tensor field $\mathbf A(x)$, define
\begin{equation*}
	\norm{\mathbf A}_{L^\infty(\R^3)}
	=\operatorname*{ess\,sup}_{x\in\R^3}
	\abs{\mathbf A(x)}_{\mathrm{op}}.
\end{equation*}
Let $\mathbf A(x)=(A_\iota(x))_{\iota\in\mathcal I}$, where $\mathcal I$ is the index set of the scalar components of $\mathbf A$.
For $s\in\R$, we adopt the convention
\begin{equation*}
	\norm{\mathbf A}_{H^s(\R^3)}=\sum_{\iota\in\mathcal I}\norm{A_\iota}_{H^s(\R^3)}.
\end{equation*}
For spatial derivatives of order $m$, each multi-index is counted once. Set
\begin{equation*}
		\norm{\nabla^m \mathbf A}_{H^s(\R^3)}
	=
	\sum_{\substack{\alpha\in\N_0^3\\|\alpha|=m}}
	\norm{\nabla^\alpha \mathbf A}_{H^s(\R^3)}
	=
	\sum_{\substack{\alpha\in\N_0^3\\|\alpha|=m}}
	\sum_{\iota\in\mathcal I}
	\norm{\nabla^\alpha  A_\iota}_{H^s(\R^3)} .
\end{equation*}
In the weighted $L^2$ norm, the same weighted measure is used for all components. The norm on an intersection of two spaces is defined by
\begin{equation*}
 \norm{f}_{L^2(\R^3)\cap L^\infty(\R^3)}
 =\max\{\norm{f}_{L^2(\R^3)},\norm{f}_{L^\infty(\R^3)}\}.
\end{equation*}

\subsection{Gevrey energy estimates}
For a scalar, vector or tensor field $f$ with sufficient spatial decay, define
\begin{equation}\label{eq:app-gevrey-norm}
	\norm{f}_{\mathfrak G_r}
	=\sum_{m\ge0}\f{r^m}{(m!)^2}
	\norm{\nabla^m f}_{H^5(\R^3)},\quad r>0 .
\end{equation}
For $n\in\N_0$, write
\begin{equation*}
	\norm{f}_{\mathfrak G_{r,n}} =\sum_{m=0}^n\f{r^m}{(m!)^2}
	\norm{\nabla^m f}_{H^5(\R^3)} .
\end{equation*}

\begin{lemma}[Product estimates in Gevrey norms]\label{lem:seed-gevrey-product}
	Let $0<r\le1$ and $n\in\N_0$,
	and let $f,g$ be smooth functions. Then the following estimates hold when the related norms on the right-hand sides are finite.
	\begin{equation}\label{eq:seed-gevrey-G-product}
		\norm{fg}_{\mathfrak G_{r,n}}
		\ls \norm{f}_{\mathfrak G_{r,n}}\norm{g}_{\mathfrak G_{r,n}},
	\end{equation}
	\begin{equation}\label{eq:seed-gevrey-right-multiplier}
		\norm{fg}_{\mathfrak G_{r,n}}
		\ls \big(\norm{f}_{L^\infty(\R^3)}+\norm{\nabla f}_{\mathfrak G_r}\big)
		\norm{g}_{\mathfrak G_{r,n}},
	\end{equation}
	where the implicit constants in both estimates are absolute.
\end{lemma}

\begin{proof}
	With the notation
	$
		w_m(r)=\f{r^m}{(m!)^2},
	$
	the product estimate in $H^5_x$ and the Leibniz formula give
	\begin{equation}\label{eq:seed-gevrey-N-product}
		\norm{\nabla^m(fg)}_{H^5_x}
		\ls \sum_{j=0}^m\binom mj
		\norm{\nabla^j f}_{H^5_x}\norm{\nabla^{m-j}g}_{H^5_x}.
	\end{equation}
Due to
	\begin{equation}\label{eq:seed-gevrey-product-weight}
		w_m(r)\binom mj
		=\f{w_j(r)w_{m-j}(r)}{\binom mj}
		\le w_j(r)w_{m-j}(r),
	\end{equation}
	one obtains
	\begin{equation*}
		\norm{fg}_{\mathfrak G_{r,n}}
		\ls \sum_{m=0}^n\sum_{j=0}^m w_j(r)w_{m-j}(r)
		\norm{\nabla^j f}_{H^5_x}\norm{\nabla^{m-j}g}_{H^5_x}
		\le \norm{f}_{\mathfrak G_{r,n}}\norm{g}_{\mathfrak G_{r,n}}.
	\end{equation*}
	This proves \eqref{eq:seed-gevrey-G-product}.
	
	Applying the product estimate in $H^5_x$ and the Leibniz formula again yields
	\begin{equation}\label{eq:seed-gevrey-H5-multiplier}
		\norm{fg}_{H^5_x}
		\ls \big(\norm{f}_{L^\infty_x}+\norm{\nabla f}_{H^5_x}\big)
		\norm{g}_{H^5_x}.
	\end{equation}
	Note that
	\begin{equation*}
		\f{w_m(r)\binom mj}{w_{j-1}(r)w_{m-j}(r)}
		=\f{r}{j^2\binom mj}\le1.
	\end{equation*}
	Consequently,
	\begin{equation*}
		\begin{aligned}
			\norm{fg}_{\mathfrak G_{r,n}}
			&=\norm{fg}_{H^5_x}+\sum_{m=1}^n w_m(r)
			\norm{\nabla^m (fg)}_{H^5(\R^3)} \\
			&\ls \big(\norm{f}_{L^\infty_x}+\norm{\nabla f}_{H^5_x}\big)
			\norm{g}_{\mathfrak G_{r,n}}
			\\
			&\quad+\sum_{m=1}^n\sum_{j=1}^m w_{j-1}(r)w_{m-j}(r)
			\norm{\nabla^{j-1}(\nabla f)}_{H^5_x}
			\norm{\nabla^{m-j}g}_{H^5_x}\\
			&\ls \big(\norm{f}_{L^\infty_x}+\norm{\nabla f}_{\mathfrak G_r}\big)
			\norm{g}_{\mathfrak G_{r,n}}.
		\end{aligned}
	\end{equation*}
	Thus, \eqref{eq:seed-gevrey-right-multiplier} is shown.
\end{proof}

\begin{lemma}[Gevrey energy estimate]\label{lem:seed-gevrey-energy}
Let $U$ be a smooth solution of the system
	\begin{equation}\label{eq:seed-gevrey-system}
		\begin{gathered}
			\mathbf{A}_0(t,x)\p_tU+\sum_{i=1}^3\mathbf{A}_i(t,x)\p_iU=\mathbf{B}_0(t,x)U+G,\quad
			(t,x)\in[0,T]\times\R^3,
		\end{gathered}
	\end{equation}
	where $\mathbf{A}_i=\mathbf{A}_i^{\mathsf T}$ for $0\le i\le3$.
	Suppose that for every integer $b\ge0$,
	\begin{equation*}
		U\in C([0,T];H^b(\R^3)),\quad
		\p_t U\in L^1([0,T];H^b(\R^3)).
	\end{equation*}
	Let $C\ge1$ be a sufficiently large constant independent of $r_{\rm ini}, M$ and $T$.
	For any $0<r_{\rm ini}\le1$ and $0\le M\le1$, set
	$r(t)=r_{\rm ini}e^{-CMt}$ for $0\le t\le T$.
	It is supposed that the coefficients satisfy
	\begin{equation}\label{gm-20}
		\begin{gathered}
			\f12\mathbf{I}\le\mathbf{A}_0(t,x)\le2\mathbf{I},\quad
			\sum_{i=1}^3
			\norm{\mathbf{A}_i}_{L^\infty([0,T]\times\R^3)}\le10,\\
			\norm{\mathbf{A}_0^{-1}}_{L^\infty([0,T]\times\R^3)}
			+\sup_{0\le t\le T}
			\norm{\mathbf{A}_0^{-1}(t)-\mathbf{I}}_{\mathfrak G_{r(t)}}\le3.
		\end{gathered}
	\end{equation}
	Assume in addition that for $0\le t\le T$,
	\begin{equation}\label{gm-21}
		\norm{\p_t\mathbf{A}_0(t)}_{\mathfrak G_{r(t)}}
		+\sum_{i=0}^3\norm{\nabla\mathbf{A}_i(t)}_{\mathfrak G_{r(t)}}
		+\norm{\mathbf{B}_0(t)}_{\mathfrak G_{r(t)}}\le M.
	\end{equation}
	Then
	\begin{equation}\label{eq:seed-linear-gevrey-energy}
		\norm{U(t)}_{\mathfrak G_{r(t)}}
		\le Ce^{CMt}
		\big(
		\norm{U(0)}_{\mathfrak G_{r_{\rm ini}}}
		+\int_0^t\norm{G(s)}_{\mathfrak G_{r(s)}}\dd s
		\big),
		\quad 0\le t\le T.
	\end{equation}
\end{lemma}
\begin{proof}
In what follows, let $r=r(t)\le r_{\rm ini} \le 1$. Set
$\widetilde{\mathbf{A}}_i=\mathbf{A}_0^{-1}\mathbf{A}_i$,
$\widetilde{\mathbf{B}}_0=\mathbf{A}_0^{-1}\mathbf{B}_0$ and $\widetilde G=\mathbf{A}_0^{-1}G$.
Multiplying \eqref{eq:seed-gevrey-system} on the left by $\mathbf{A}_0^{-1}$ yields
\begin{equation}\label{eq:seed-gevrey-normalized-system}
\p_tU+\sum_{i=1}^3\widetilde{\mathbf{A}}_i\p_iU
=\widetilde{\mathbf{B}}_0U+\widetilde G,
\quad \mathbf{A}_0\widetilde{\mathbf{A}}_i
=\mathbf{A}_i=\mathbf{A}_i^{\mathsf T}.
\end{equation}
Writing $\mathbf{A}_0^{-1}$ as $\mathbf{I}+(\mathbf{A}_0^{-1}-\mathbf{I})$ and using \eqref{eq:seed-gevrey-G-product}, one obtains the following estimates
\begin{equation}\label{eq:seed-gevrey-P-multiplier}
\begin{gathered}
\norm{\mathbf{A}_0^{-1}f}_{\mathfrak G_{r,n}}
\ls\big(1+\norm{\mathbf{A}_0^{-1}-\mathbf{I}}_{\mathfrak G_r}\big)\norm{f}_{\mathfrak G_{r,n}},\\
\norm{f\mathbf{A}_0^{-1}}_{\mathfrak G_{r,n}}
\ls\big(1+\norm{\mathbf{A}_0^{-1}-\mathbf{I}}_{\mathfrak G_r}\big)\norm{f}_{\mathfrak G_{r,n}}.
\end{gathered}
\end{equation}

Differentiating $\mathbf{A}_0^{-1}\mathbf{A}_0=\mathbf{I}$ gives
\[
\p_k(\mathbf{A}_0^{-1})=-\mathbf{A}_0^{-1}(\p_k\mathbf{A}_0)\mathbf{A}_0^{-1}.
\]
Together with \eqref{eq:seed-gevrey-P-multiplier} and \eqref{gm-20}-\eqref{gm-21}, this yields
\begin{equation}\label{eq:seed-gevrey-inverse-gradient}
\norm{\nabla(\mathbf{A}_0^{-1})}_{\mathfrak G_r}
\ls \big(1+\norm{\mathbf{A}_0^{-1}-\mathbf{I}}_{\mathfrak G_r}\big)^2
\norm{\nabla\mathbf{A}_0}_{\mathfrak G_r}\ls M.
\end{equation}
It then follows from Lemma~\ref{lem:seed-gevrey-product}, $M\le1$, \eqref{gm-20}-\eqref{gm-21} and \eqref{eq:seed-gevrey-P-multiplier}-\eqref{eq:seed-gevrey-inverse-gradient} that
\begin{subequations}
\begin{gather}
\|\nabla\widetilde{\mathbf{A}}_i\|_{\mathfrak G_r}
\ls\big(\|\mathbf{A}_i\|_{L^\infty_x}
+\norm{\nabla\mathbf{A}_i}_{\mathfrak G_r}\big)\norm{\nabla(\mathbf{A}_0^{-1})}_{\mathfrak G_r}
+\big(1+\norm{\mathbf{A}_0^{-1}-\mathbf{I}}_{\mathfrak G_r}\big)\norm{\nabla\mathbf{A}_i}_{\mathfrak G_r}
\ls M,
\label{eq:seed-gevrey-normalized-principal}\\
\|\widetilde{\mathbf{B}}_0\|_{\mathfrak G_r}\ls \big(1+\norm{\mathbf{A}_0^{-1}-\mathbf{I}}_{\mathfrak G_r}\big)\norm{\mathbf{B}_0}_{\mathfrak G_r}\ls M,
\label{eq:seed-gevrey-normalized-zero-order}\\
\|\widetilde G\|_{\mathfrak G_{r,n}}\ls \norm{G}_{\mathfrak G_{r,n}},
\label{eq:seed-gevrey-normalized-source}\\
\|\p_t\mathbf{A}_0\|_{L^\infty_x}
+\sum_{i=1}^3\|\p_i\mathbf{A}_i\|_{L^\infty_x}\ls M.
\label{eq:seed-gevrey-symmetrizer-derivatives}
\end{gather}
\end{subequations}

Set
\[
\mathscr E_m(t):=\sum_{|\alpha|=m}
\big(\sum_{|\beta|\le5}\int_{\R^3}
(\nabla^{\alpha+\beta}U)^{\mathsf T}\mathbf{A}_0
(\nabla^{\alpha+\beta}U)\,\dd x\big)^{1/2}.
\]
In view of $\frac12\mathbf{I}\le\mathbf{A}_0\le2\mathbf{I}$, one has
\begin{equation}\label{gm-24}
	\mathscr E_m(t)\sim\|\nabla^m U(t)\|_{H^5_x},
\end{equation}
where the equivalent constant is independent of $m$. For $|\alpha|=m$, applying $\nabla^\alpha$ to
\eqref{eq:seed-gevrey-normalized-system} yields
\begin{subequations}\label{eq:seed-gevrey-differentiated-system}
\begin{gather}
\p_t\nabla^\alpha U+\sum_{i=1}^3\widetilde{\mathbf{A}}_i\p_i\nabla^\alpha U
=F_\alpha,\label{eq:seed-gevrey-differentiated-system-evolution}\\
F_\alpha
=\nabla^\alpha(\widetilde{\mathbf{B}}_0U+\widetilde G)
-\sum_{i=1}^3\sum_{0<\mu\le\alpha}
\binom{\alpha}{\mu}(\nabla^\mu\widetilde{\mathbf{A}}_i)
\p_i\nabla^{\alpha-\mu}U.\label{eq:seed-gevrey-differentiated-system-source}
\end{gather}
\end{subequations}
Acting $\nabla^\beta$ ($|\beta|\le5$) to \eqref{eq:seed-gevrey-differentiated-system-evolution}
and using the integration by parts together with $\mathbf{A}_0\widetilde{\mathbf{A}}_i=\mathbf{A}_i=\mathbf{A}_i^{\mathsf T}$ give
\begin{equation}\label{eq:seed-gevrey-symmetric-energy-identity}
\begin{aligned}
&\frac12\frac{\dd}{\dd t}
 \int_{\R^3}(\nabla^{\alpha+\beta}U)^{\mathsf T}\mathbf{A}_0
 (\nabla^{\alpha+\beta}U)\,\dd x\\
&=\frac12\int_{\R^3}(\nabla^{\alpha+\beta}U)^{\mathsf T}
 \big(\p_t\mathbf{A}_0+\sum_{i=1}^3\p_i\mathbf{A}_i\big)
 (\nabla^{\alpha+\beta}U)\,\dd x\\
&\quad+\int_{\R^3}(\nabla^{\alpha+\beta}U)^{\mathsf T}\mathbf{A}_0
 \big(\nabla^\beta F_\alpha
 -\sum_{i=1}^3[\nabla^\beta,\widetilde{\mathbf{A}}_i]\p_i\nabla^\alpha U\big)\dd x.
\end{aligned}
\end{equation}
By the Sobolev embedding $H^2_x\hookrightarrow L^\infty_x$, we have
\begin{equation}\label{eq:seed-gevrey-inner-commutator}
\|[\nabla^\beta,\widetilde{\mathbf{A}}_i]\p_i\nabla^\alpha U\|_{L^2_x}
\ls \|\nabla\widetilde{\mathbf{A}}_i\|_{H^5_x}
\|\nabla^\alpha U\|_{H^5_x}
\ls M\|\nabla^\alpha U\|_{H^5_x}.
\end{equation}
Note that the total number of derivatives on the two factors in each product of \eqref{eq:seed-gevrey-symmetric-energy-identity}
is at most $6$. Thus at least one factor carries at most $3$ derivatives and can be estimated in $L^\infty_x$. On the other hand, for $1\le j\le m$,
\begin{equation}\label{eq:seed-gevrey-outer-commutator}
\begin{aligned}
&\sum_{|\alpha|=m}
\sum_{\substack{0<\mu\le\alpha\\|\mu|=j}}
\binom{\alpha}{\mu}
\|(\nabla^\mu\widetilde{\mathbf{A}}_i)
\p_i\nabla^{\alpha-\mu}U\|_{H^5_x}\ls\binom mj\|\nabla^j\widetilde{\mathbf{A}}_i\|_{H^5_x}
\|\nabla^{m-j+1}U\|_{H^5_x}.
\end{aligned}
\end{equation}
Summing \eqref{eq:seed-gevrey-symmetric-energy-identity} over $|\beta|\le5$ and then over $|\alpha|=m$, and using
\eqref{eq:seed-gevrey-symmetrizer-derivatives}--\eqref{eq:seed-gevrey-outer-commutator}, one can find a constant $C_0>0$
independent of $m$ such that
\begin{equation}\label{eq:seed-gevrey-order-energy}
\begin{aligned}
\mathscr E_m'(t)\le{}&C_0M\mathscr E_m(t)
+C_0\|\nabla^m(\widetilde{\mathbf{B}}_0U)\|_{H^5_x}
+C_0\|\nabla^m\widetilde G\|_{H^5_x}\\
&+C_0\sum_{i=1}^3\sum_{j=1}^m
\binom mj\|\nabla^j\widetilde{\mathbf{A}}_i\|_{H^5_x}
\|\nabla^{m-j+1}U\|_{H^5_x}.
\end{aligned}
\end{equation}

Set $l=m-j+1$. Note that the factorial weights satisfy
\begin{equation}\label{eq:seed-gevrey-weighted-commutator-identity}
w_m(r)\binom mj
=\frac{l}{j\binom m{j-1}}w_{j-1}(r)w_l(r)
\le\frac{l}{j}w_{j-1}(r)w_l(r).
\end{equation}
In addition, one deduces from \eqref{eq:seed-gevrey-normalized-principal} and $\|\nabla^j\widetilde{\mathbf{A}}_i\|_{H^5_x}
\le\|\nabla^{j-1}(\nabla\widetilde{\mathbf{A}}_i)\|_{H^5_x}$ that
\begin{equation}\label{eq:seed-gevrey-coefficient-weight-sum}
\sum_{j=1}^\infty\frac{w_{j-1}(r)}j
\|\nabla^j\widetilde{\mathbf{A}}_i\|_{H^5_x}
\le\big|\nabla\widetilde{\mathbf{A}}_i\|_{\mathfrak G_r}\ls M.
\end{equation}
Thus, multiplying the last term on the right-hand side of \eqref{eq:seed-gevrey-order-energy} by $w_m(r)$, summing and using
$\mathscr E_m(t)\sim\|\nabla^m U(t)\|_{H^5_x}$ and \eqref{eq:seed-gevrey-weighted-commutator-identity}--\eqref{eq:seed-gevrey-coefficient-weight-sum}, we arrive at
\begin{equation}\label{eq:seed-gevrey-weighted-commutator}
\sum_{m=1}^nw_m(r)\sum_{j=1}^m\binom mj
\|\nabla^j\widetilde{\mathbf{A}}_i\|_{H^5_x}
\|\nabla^{m-j+1}U\|_{H^5_x}
\ls M\sum_{l=1}^nlw_l(r)\mathscr E_l(t).
\end{equation}
Moreover, combining \eqref{eq:seed-gevrey-G-product} with \eqref{eq:seed-gevrey-normalized-zero-order}--\eqref{eq:seed-gevrey-normalized-source} yields
\begin{equation}\label{eq:seed-gevrey-zero-order-source}
\begin{aligned}
\sum_{m=0}^nw_m(r)\|\nabla^m(\widetilde{\mathbf{B}}_0U)\|_{H^5_x}
&\ls M\sum_{m=0}^nw_m(r)\mathscr E_m(t),\\
\sum_{m=0}^nw_m(r)\|\nabla^m\widetilde G\|_{H^5_x}
&\ls \norm{G}_{\mathfrak G_{r,n}}.
\end{aligned}
\end{equation}

Finally, set
\[
\widetilde{\mathscr  E}_n(t)=\sum_{m=0}^nw_m(r(t))\mathscr E_m(t).
\]
Note that $r'(t)=-CMr(t)$ and
$\frac{\dd}{\dd t}w_m(r(t))=-CMm w_m(r(t))$. Combining this identity with
\eqref{eq:seed-gevrey-order-energy},
\eqref{eq:seed-gevrey-weighted-commutator} and
\eqref{eq:seed-gevrey-zero-order-source}, one finds some positive constants $C_1,C_2,C_3$ such that
\begin{equation}\label{eq:seed-gevrey-weighted-differential}
\widetilde{\mathscr E}_n'(t)
\le C_1M\widetilde{\mathscr E}_n(t)
+C_2\|G(t)\|_{\mathfrak G_{r(t),n}}
+\underbrace{(C_3-C)M\sum_{m=1}^n m\,w_m(r(t))\mathscr E_m(t)}_{\le 0\ \text{if }C\ge C_3},
\end{equation}
where $C_1,C_2,C_3$ are independent of $C, n, r_{\rm ini}, M$ and $T$. Choosing $C>0$ sufficiently large and applying Gronwall's inequality together with
$\mathscr E_m(t)\sim\|\nabla^m U(t)\|_{H^5_x}$ gives
\begin{equation}\label{eq:seed-gevrey-truncated-conclusion}
\norm{U(t)}_{\mathfrak G_{r(t),n}}
\le Ce^{CMt}\big(\norm{U(0)}_{\mathfrak G_{r_{\rm ini},n}}
+\int_0^t\norm{G(s)}_{\mathfrak G_{r(s),n}}\,\dd s\big).
\end{equation}
Letting $n\to\infty$ and invoking the monotone convergence theorem, one obtains
\eqref{eq:seed-linear-gevrey-energy}.
\end{proof}

\subsection{The weighted function spaces \texorpdfstring{$\mathcal E_{\mathfrak a}, \mathcal F_{\mathfrak a}$}{E(a), F(a)} and Newton iteration}\label{subsec:common-function-spaces}

Fix $T>0$, $\lambda\ge2$ and $R\ge\max(1,T)$.
For $b\in \R$, define
\begin{equation}\label{eq:seed-frequency-Sobolev-norm}
	\norm f_{H_\lambda^b(\R^3)}
	=\|(1-\lambda^{-2}\Delta)^{b/2}f\|_{L^2(\R^3)}.
\end{equation}
For $f=(f^1,\ldots,f^m)$, set
\begin{equation*}
	\norm{f}_{H_\lambda^b(\R^3;\R^m)}
	=\sum_{i=1}^{m}\norm{f^i}_{H_\lambda^b(\R^3)}.
\end{equation*}
Take $\varpi_R(x)=\langle x/R\rangle^{5/4}$ and define
\begin{equation*}
	\begin{gathered}
		H_{\lambda,\varpi}^b(\R^3;\R^4)
		=\{f:\varpi_Rf\in H_\lambda^b(\R^3;\R^4)\},\quad
		\norm f_{H_{\lambda,\varpi}^b(\R^3;\R^4)}
		=\norm{\varpi_Rf}_{H_\lambda^b(\R^3;\R^4)}.
	\end{gathered}
\end{equation*}
In what follows, both $z=(z_v,z_h)$ and $f=(f_v,f_h)$ take values in $\R^3\times\R$.
For $b\in \R$, let
\begin{equation*}
	\begin{gathered}
		E_b=E_b(T,\lambda,R)
		=\bigcap_{k=0}^2
		C^k([0,T];H_{\lambda,\varpi}^{b-k}(\R^3;\R^4)),\\
		F_b=F_b(T,\lambda,R)
		=\bigcap_{k=0}^1
		C^k([0,T];H_{\lambda,\varpi}^{b-k}(\R^3;\R^4)).
	\end{gathered}
\end{equation*}
Their norms are defined by
\begin{subequations}\label{eq:seed-correction-scale-norms}
	\begin{gather}
		\norm z_{E_b}
		=\max_{0\le k\le2}\lambda^{-k}
		\|\varpi_R\p_t^kz\|
		_{C([0,T];H_\lambda^{b-k}(\R^3;\R^4))},\label{eq:seed-correction-scale-norms-solution}\\
		\norm f_{F_b}
		=\max_{0\le k\le1}\lambda^{-k}
		\|\varpi_R\p_t^kf\|
		_{C([0,T];H_\lambda^{b-k}(\R^3;\R^4))}.\label{eq:seed-correction-scale-norms-source}
	\end{gather}
\end{subequations}
For each integer $b\ge1$, define the following closed subspaces of $E_b$ and $F_b$, respectively.
\begin{equation*}
	\thickmuskip=4mu\relax
	\begin{aligned}
		E_b^0=\{z\in E_b:\ \forall t\in[0,T],\ a.e.\ x\in\R^3,\,
		z_v(t,-x)=-z_v(t,x),\,
		z_h(t,-x)=z_h(t,x),\,
		z_h(0,x)=0 \}.
	\end{aligned}
\end{equation*}
\begin{equation*}
	\begin{aligned}
		F_b^{0}
		=\bigl\{f\in F_b:\
		\forall t\in[0,T],\ \text{a.e. }x\in\R^3,\
		f_v(t,-x)=-f_v(t,x),\
		f_h(t,-x)=f_h(t,x)\bigr\}.
	\end{aligned}
\end{equation*}

All the above spaces are Banach spaces with their respective norms, and
\begin{equation*}
	\begin{gathered}
		E_{b+1}\hookrightarrow E_b,\qquad
		F_{b+1}\hookrightarrow F_b,\\
		\norm z_{E_b}\le\norm z_{E_{b+1}},\quad
		\norm f_{F_b}\le\norm f_{F_{b+1}}.
	\end{gathered}
\end{equation*}
Fix the parameters
\begin{equation}\label{eq:seed-allorder-parameters}
	b^*\in\N,\quad b^*\ge1,\quad
	G\ge1+\log\lambda,\quad 1\le\mathfrak a\le2.
\end{equation}
Define
\begin{equation}\label{eq:seed-allorder-norms}
	\begin{gathered}
		\norm z_{\mathcal E_{\mathfrak a}}
		=\sup_{m\in\N_0}
		\f{\norm z_{E_{b^*+m}}}
		{\lambda^m(m!)^2e^{\mathfrak aGm^{16}}},\quad
		\norm f_{\mathcal F_{\mathfrak a}}
		=\sup_{m\in\N_0}
		\f{\norm f_{F_{b^*+m}}}
		{\lambda^m(m!)^2e^{\mathfrak aGm^{16}}}.
	\end{gathered}
\end{equation}
The corresponding spaces consist of the function fields that belong to all the finite order spaces and have finite norms as defined above. Both are Banach spaces.
\begin{equation*}
	\mathcal E_{\mathfrak a}^0
	=\mathcal E_{\mathfrak a}\cap E_{b^*}^0,\qquad
	\mathcal F_{\mathfrak a}^0
	=\mathcal F_{\mathfrak a}\cap F_{b^*}^0.
\end{equation*}
These two spaces inherit the norms of $\mathcal E_{\mathfrak a}$ and $\mathcal F_{\mathfrak a}$, respectively, and are both Banach spaces.

With the same parameters $T,\lambda,R,b^*$ and $G$ fixed, for $1\le\mathfrak a\le\mathfrak a'\le2$ one has
\begin{equation}\label{gm-23}
	\begin{gathered}
		\mathcal E_{\mathfrak a}\hookrightarrow\mathcal E_{\mathfrak a'},
		\quad
		\mathcal F_{\mathfrak a}\hookrightarrow\mathcal F_{\mathfrak a'},\\
		\norm z_{E_{b^*}}
		\le\norm z_{\mathcal E_{\mathfrak a'}}
		\le\norm z_{\mathcal E_{\mathfrak a}},\quad
		\norm f_{F_{b^*}}
		\le\norm f_{\mathcal F_{\mathfrak a'}}
		\le\norm f_{\mathcal F_{\mathfrak a}}.
	\end{gathered}
\end{equation}
We shall use these spaces to construct the exact solutions at successive layers in Sections~\ref{sec:iteration-process}-\ref{sec:physical-one-step}, and meanwhile specify $T,\lambda,R,b^*,G$ separately for each layer.

For the Newton iteration below, write
\begin{equation}\label{eq:direct-newton-scale-schedule}
	\delta_k=\f14(1-2^{-1/30})2^{-k/30},\quad
	\mathfrak a_0=1,\quad
	\mathfrak a_{k+1}=\mathfrak a_k+2\delta_k,\quad
	\mathfrak a_\infty=\f32<2.
\end{equation}

\begin{lemma}[Newton iteration for a quadratic map]\label{lem:prelim-direct-newton}
	Fix the parameters $T,\lambda,R,b^*$ and $G$ in the above function spaces.
	Choosing constants $C,B>0$ and $\gamma_{\rm ball}\ge0$ independent of $G$. Set $\ds C_{\rm Newt} = 1+B+3C\sum_{k=0}^{\infty}
	2^{-(k+1)}\delta_k^{-15}$ and take $\mathcal K\ge(1+C_{\rm Newt}+\gamma_{\rm ball})G$. Let $\Phi$ be a quadratic polynomial map satisfying the following four conditions.
	
	\smallskip
	\noindent\textup{(i)} \emph{Residual map.}
	For every integer $b\ge b^*$, the map $\Phi:E_{b+1}^0\to F_b^{0}$ is continuous and satisfies
	\begin{equation}\label{eq:statement-revised-1}
		\Phi(z+w)=\Phi(z)+\Phi'(z)w+\f12\Phi''(0)(w,w),
		\quad z,w\in E_{b+1}^0.
	\end{equation}
	
	\smallskip
	\noindent\textup{(ii)} \emph{Right inverse.}
	Given any $\mathfrak a\in[1,2)$ and $z\in\mathcal E_{\mathfrak a}^0$ satisfying
	\begin{equation}\label{eq:direct-newton-neighborhood}
		\norm z_{\mathcal E_{\mathfrak a}}\le1,\quad
		\norm z_{E_{b^*}}\le e^{-\gamma_{\rm ball}G},
	\end{equation}
	 suppose that one can choose a right inverse $\mathcal G(z)$ of $\Phi'(z)$ such that
	for any $0<\delta\le2-\mathfrak a$ and
	$f\in\mathcal F_{\mathfrak a}^{0}$, one has
	\begin{equation}\label{eq:direct-newton-loss-bounds}
		\begin{gathered}
			\Phi'(z)\mathcal G(z) f=f,\quad
			\mathcal G(z) f\in\mathcal E_{\mathfrak a+\delta}^0,\quad
			\norm{\mathcal G(z) f}_{\mathcal E_{\mathfrak a+\delta}}
			\le e^{CG\delta^{-15}}\norm f_{\mathcal F_{\mathfrak a}}.
		\end{gathered}
	\end{equation}
	
	\smallskip
	\noindent\textup{(iii)} \emph{Quadratic remainder.}
	Assume that for any $1\le\mathfrak a<2$, $0<\delta\le2-\mathfrak a$
	and $w\in\mathcal E_{\mathfrak a}^0$, one has
	\begin{equation}\label{eq:direct-newton-quadratic-bound}
		\begin{gathered}
			\f12\Phi''(0)(w,w)\in\mathcal F_{\mathfrak a+\delta}^{0},\quad
			\|\f12\Phi''(0)(w,w)\|_{\mathcal F_{\mathfrak a+\delta}}
			\le e^{CG\delta^{-15}}\norm w_{\mathcal E_{\mathfrak a}}^2.
		\end{gathered}
	\end{equation}
	
	\smallskip
	\noindent\textup{(iv)} \emph{Initial residual.}
	Suppose that
	\begin{equation}\label{eq:direct-newton-initial-residual}
		\Phi(0)\in\mathcal F_1^{0},\quad
		\norm{\Phi(0)}_{\mathcal F_1}\le e^{-\mathcal K+BG}.
	\end{equation}
	
	Then the Newton iteration
	\begin{equation}\label{eq:direct-newton-iteration}
		z_0=0,\quad \Delta z_k=-\mathcal G(z_k)\Phi(z_k),\quad
		z_{k+1}=z_k+\Delta z_k,\quad k\ge0,
	\end{equation}
	is well-defined at every step, and $z_k\in\mathcal E_{\mathfrak a_k}^0$ satisfies
	$
	\|z_k\|_{\mathcal E_{\mathfrak a_k}}\le1,\
	\|z_k\|_{E_{b^*}}\le e^{-\gamma_{\rm ball}G}$.
	Moreover, the sequence $\{z_k\}$ converges in $\mathcal E_{\mathfrak a_\infty}^0$ to $z$, and
	\begin{equation}\label{eq:direct-newton-conclusion}
		\begin{gathered}
			\Phi(z)=0,\quad
			\lim_{k\to\infty}\norm{\Phi(z_k)}_{\mathcal F_{\mathfrak a_k}}=0,\quad
			\norm z_{\mathcal E_{\mathfrak a_\infty}}
			\le\sum_{k\ge0}\norm{\Delta z_k}_{\mathcal E_{\mathfrak a_k+\delta_k}}
			\le e^{-\mathcal K+C_{\rm Newt}G}.
		\end{gathered}
	\end{equation}
\end{lemma}

\begin{remark}
It is pointed out that the linear right inverse constructed in Section~\ref{subsec:physical-seed-right-inverse} entails a loss of derivatives. This makes it necessary to introduce the spaces defined in \eqref{eq:seed-allorder-norms}, which involve the derivatives of all orders. It
is not enough only to fix $s>5/2$ and derive the energy estimates in $H^s$ space.
\end{remark}

\begin{proof}
For $k\ge0$, set
\begin{equation}\label{eq:direct-newton-proof-tail}
	S_k=3C\sum_{i=k}^{\infty}2^{-(i+1)}\delta_i^{-15},
	\quad
	\widetilde{\mathcal K}=\mathcal K-(B+S_0)G
	=\mathcal K-(C_{\rm Newt}-1)G>0.
\end{equation}
We claim that the following estimates hold:
\begin{equation}\label{eq:direct-newton-proof-induction}
	\begin{gathered}
	z_k\in\mathcal E_{\mathfrak a_k}^0,\quad
	\norm{z_k}_{\mathcal E_{\mathfrak a_k}}\le1,\quad
	\norm{z_k}_{E_{b^*}}\le e^{-\gamma_{\rm ball}G},\\
	\Phi(z_k)\in\mathcal F_{\mathfrak a_k}^0,\quad
	\norm{\Phi(z_k)}_{\mathcal F_{\mathfrak a_k}}
	\le e^{-2^k(\widetilde{\mathcal K}+GS_k)}.
	\end{gathered}
\end{equation}

Indeed, the proof of \eqref{eq:direct-newton-proof-induction} can be done by induction. For $k=0$, one has $z_0=0$, and it follows from \eqref{eq:direct-newton-initial-residual} and
\eqref{eq:direct-newton-proof-tail} that
\begin{equation}\label{eq:direct-newton-proof-base-residual}
	\norm{\Phi(z_0)}_{\mathcal F_{\mathfrak a_0}}
	=\norm{\Phi(0)}_{\mathcal F_1}
	\le e^{-\mathcal K+BG}
	=e^{-(\widetilde{\mathcal K}+GS_0)}.
\end{equation}
Thus, by \eqref{eq:direct-newton-proof-base-residual}, \eqref{eq:direct-newton-proof-induction} holds for $k=0$.

Suppose that \eqref{eq:direct-newton-proof-induction} holds for some $k$.
The induction hypothesis gives the two norm bounds in \eqref{eq:direct-newton-neighborhood}.
Moreover, \eqref{eq:direct-newton-scale-schedule} implies $\delta_k<2-\mathfrak a_k$. Hence one can take $\mathfrak a=\mathfrak a_k$ and $\delta=\delta_k$ in \eqref{eq:direct-newton-loss-bounds}.
The Newton increment $\Delta z_k=-\mathcal G(z_k)\Phi(z_k)$ is well defined, and
\begin{equation}\label{eq:direct-newton-proof-increment}
	\begin{aligned}
	\norm{\Delta z_k}_{\mathcal E_{\mathfrak a_k+\delta_k}}
	&\le e^{CG\delta_k^{-15}}
	\norm{\Phi(z_k)}_{\mathcal F_{\mathfrak a_k}}\\
	&\le e^{-2^k\widetilde{\mathcal K}}
	\exp\!\big(G(C\delta_k^{-15}-2^kS_k)\big)
	\le e^{-2^k\widetilde{\mathcal K}}.
	\end{aligned}
\end{equation}
The last step follows from $2^kS_k\ge\frac32C\delta_k^{-15}$.

In view of $z_{k+1}=\sum_{i=0}^{k}\Delta z_i$ and \eqref{gm-23}, one has $z_{k+1}\in\mathcal E_{\mathfrak a_{k+1}}^0$.
Using \eqref{eq:direct-newton-proof-increment} together with $2^i\ge i+1$, we obtain
\begin{equation}\label{eq:direct-newton-proof-ball}
	\begin{aligned}
	\norm{z_{k+1}}_{\mathcal E_{\mathfrak a_{k+1}}}
	&\le\sum_{i=0}^{k}
	\norm{\Delta z_i}_{\mathcal E_{\mathfrak a_i+\delta_i}}
	\le\sum_{i=0}^{\infty}e^{-2^i\widetilde{\mathcal K}}\\
	&\le\frac{e^{-\widetilde{\mathcal K}}}{1-e^{-\widetilde{\mathcal K}}}
	\le e^{-\widetilde{\mathcal K}+G}
	\le e^{-(1+\gamma_{\rm ball})G}.
	\end{aligned}
\end{equation}
Here, due to $\widetilde{\mathcal K}\ge2G\ge2$,
$(1-e^{-\widetilde{\mathcal K}})^{-1}\le2\le e^G$ holds.
Consequently,
\begin{equation}\label{eq:direct-newton-proof-ball-low}
	\norm{z_{k+1}}_{E_{b^*}}
	\le\norm{z_{k+1}}_{\mathcal E_{\mathfrak a_{k+1}}}
	\le e^{-(1+\gamma_{\rm ball})G}
	\le e^{-\gamma_{\rm ball}G}.
\end{equation}

On the other hand, combining \eqref{eq:direct-newton-iteration} with the right inverse identity \eqref{eq:direct-newton-loss-bounds} yields
\begin{equation}\label{eq:direct-newton-proof-linear-cancellation}
	\Phi'(z_k)\Delta z_k
	=-\Phi'(z_k)\mathcal G(z_k)\Phi(z_k)
	=-\Phi(z_k).
\end{equation}
By $z_k\in\mathcal E_{\mathfrak a_k}^0$ and $\Delta z_k\in\mathcal E_{\mathfrak a_k+\delta_k}^0$, the definition of $\mathcal E_{\mathfrak a}^0$ shows that both belong to $E_{b^*+1}^0$.
Substituting \eqref{eq:direct-newton-proof-linear-cancellation} into \eqref{eq:statement-revised-1} with $b=b^*$ gives
\begin{equation}\label{eq:direct-newton-proof-quadratic-cancellation}
	\Phi(z_{k+1})
	=\Phi(z_k)+\Phi'(z_k)\Delta z_k
	+\frac12\Phi''(0)(\Delta z_k,\Delta z_k)
	=\frac12\Phi''(0)(\Delta z_k,\Delta z_k).
\end{equation}
In addition, one can see from \eqref{eq:direct-newton-scale-schedule} that $0<\delta_k\le2-(\mathfrak a_k+\delta_k)$.
Hence we may take $\mathfrak a=\mathfrak a_k+\delta_k$ and $\delta=\delta_k$ in \eqref{eq:direct-newton-quadratic-bound}.
Together with the first line of \eqref{eq:direct-newton-proof-increment}, this yields
\begin{equation}\label{eq:direct-newton-proof-residual}
	\begin{aligned}
	\norm{\Phi(z_{k+1})}_{\mathcal F_{\mathfrak a_{k+1}}}
	&\le e^{CG\delta_k^{-15}}
	\norm{\Delta z_k}_{\mathcal E_{\mathfrak a_k+\delta_k}}^2\\
	&\le e^{3CG\delta_k^{-15}}
	\norm{\Phi(z_k)}_{\mathcal F_{\mathfrak a_k}}^2\\
	&\le
	\exp\!\big(-2^{k+1}(\widetilde{\mathcal K}+GS_k)+3CG\delta_k^{-15}\big)\\
	&=e^{-2^{k+1}(\widetilde{\mathcal K}+GS_{k+1})}.
	\end{aligned}
\end{equation}
It follows from \eqref{eq:direct-newton-proof-quadratic-cancellation} and \eqref{eq:direct-newton-quadratic-bound} that $\Phi(z_{k+1})\in\mathcal F_{\mathfrak a_{k+1}}^0$.
Combining this with \eqref{eq:direct-newton-proof-ball}-\eqref{eq:direct-newton-proof-residual} shows that \eqref{eq:direct-newton-proof-induction} holds for $k+1$. This proves \eqref{eq:direct-newton-proof-induction}.

Due to $\widetilde{\mathcal K}>0$, the inductive estimate \eqref{eq:direct-newton-proof-induction} gives
\begin{equation}\label{eq:direct-newton-proof-residual-vanishes}
	\norm{\Phi(z_k)}_{\mathcal F_{\mathfrak a_k}}
	\le e^{-2^k\widetilde{\mathcal K}}\longrightarrow0.
\end{equation}
By \eqref{eq:direct-newton-scale-schedule}, one has $\mathcal E_{\mathfrak a_k+\delta_k}\hookrightarrow
\mathcal E_{\mathfrak a_\infty}$. The same calculation as in \eqref{eq:direct-newton-proof-ball} then yields
\begin{equation}\label{eq:direct-newton-proof-convergence}
	\begin{aligned}
	\sum_{k=0}^{\infty}
	\norm{\Delta z_k}_{\mathcal E_{\mathfrak a_\infty}}
	\le\sum_{k=0}^{\infty}
	\norm{\Delta z_k}_{\mathcal E_{\mathfrak a_k+\delta_k}}
	\le e^{-\widetilde{\mathcal K}+G}
	=e^{-\mathcal K+C_{\rm Newt}G}.
	\end{aligned}
\end{equation}
Thus,
$\sum_{k\ge0}\Delta z_k$ converges absolutely in $\mathcal E_{\mathfrak a_\infty}^0$.
In addition, completeness of $\mathcal E_{\mathfrak a_\infty}^0$ ensures that this series has a sum $z$.
Hence, the identity $z_k=\sum_{i=0}^{k-1}\Delta z_i$ implies that $z_k\to z$ in
$\mathcal E_{\mathfrak a_\infty}^0$ and
$
	\norm z_{\mathcal E_{\mathfrak a_\infty}}
	\le e^{-\mathcal K+C_{\rm Newt}G}.
$
This proves the norm bound in \eqref{eq:direct-newton-conclusion}.
Finally, it follows from \eqref{eq:seed-allorder-norms} and \eqref{eq:direct-newton-proof-residual-vanishes} that
\begin{equation}\label{eq:direct-newton-proof-limit-passage}
	\norm{z_k-z}_{E_{b^*+1}}
	\le\lambda e^{\mathfrak a_\infty G}
	\norm{z_k-z}_{\mathcal E_{\mathfrak a_\infty}}
	\longrightarrow0,
	\quad
	\norm{\Phi(z_k)}_{F_{b^*}}
	\le\norm{\Phi(z_k)}_{\mathcal F_{\mathfrak a_k}}
	\longrightarrow0.
\end{equation}
Taking $b=b^*$ in condition~(i) and using
the continuity of $\Phi:E_{b^*+1}^0\to F_{b^*}^0$ together with \eqref{eq:direct-newton-proof-limit-passage}, one obtains $\Phi(z)=0$.
This completes the proof of Lemma~\ref{lem:prelim-direct-newton}.
\end{proof}

\section{Layer 0 of the iterative construction of a blowup solution}\label{sec:iteration-process}

\subsection{Reformulation and related notation}\label{sec:backbone-equation}

\subsubsection{Writing the Euler equations as a symmetric hyperbolic system}\label{subsec:enthalpy-reformulation}

Define the enthalpy and the material derivative by
\begin{equation*}
	h=\f{1-\rho^{-2}}{2},\quad D=\p_t+v\cdot\nabla.
\end{equation*}
Then, when \(1-2h>0\), system \eqref{eq:intro-euler-cauchy} is equivalent to
\begin{equation}\label{eq:physical-vh}
	\begin{cases}
		Dv+\nabla h=0,\\
		Dh+(1-2h)\Div v=0,\\
		(v,h)|_{t=0}=(v_{\rm ini},h_{\rm ini}),
	\end{cases}	\qquad (t,x)\in[0,T]\times\R^3,
\end{equation}
where \(h_{\rm ini}=(1-\rho_{\rm ini}^{-2})/2\).
\subsubsection{Flow map of the velocity field}
For any solution $(v,h)$ of \eqref{eq:physical-vh}, define the flow map of $v$ by
\begin{equation}\label{eq:physical-flow}
	\p_tX(t,y)=v(t,X(t,y)),\quad X(0,y)=y.
\end{equation}
Differentiating the momentum equation in \eqref{eq:physical-vh} gives
\begin{equation}\label{eq:physical-gradient}
	D(\nabla v)+(\nabla v)^2+\nabla^2h=0.
\end{equation}
It follows from \eqref{eq:physical-flow} and \eqref{eq:physical-gradient} that
\begin{equation}
	\begin{gathered}
		\nabla_yX(0,y)=\mathbf{I},\\
		\p_t(\nabla_yX)(t,y)
		=(\nabla v)(t,X(t,y))\nabla_yX(t,y),\\
		\p_t^2(\nabla_yX)(t,y)
		=-(\nabla^2h)(t,X(t,y))\nabla_yX(t,y).
	\end{gathered}
\end{equation}

\subsubsection{Residual and linearization}\label{subsec:common-residual}
For smooth $(v,h)$, define the residual of \eqref{eq:physical-vh} by
\begin{equation}\label{eq:physical-residual-map}
	\cN(v,h)=\binom{\cN_v}
	{\cN_h}(v,h)=\binom{\p_tv+v\cdot\nabla v+\nabla h}
	{\p_th+v\cdot\nabla h+(1-2h)\Div v}.
\end{equation}
A solution of \eqref{eq:physical-vh} satisfies $\cN(v,h)=0$.
For the vector-scalar pairs $V=(u,\sigma)$ and $W=(w,\zeta)$, define
\begin{equation}\label{eq:physical-bilinear}
	\cB(V,W)=(u\cdot\nabla w,\ u\cdot\nabla\zeta-2\sigma\Div w),
\end{equation}
\begin{equation}\label{eq:common-linearization}
	\cL(u,\sigma)=\cN'(v,h)[(u,\sigma)]
	=\binom{Du+(\nabla v)u+\nabla\sigma}
	{D\sigma+u\cdot\nabla h+(1-2h)\Div u-2\sigma\Div v}.
\end{equation}
Direct calculation shows that
\begin{equation}\label{eq:common-quadratic-identity}
	\cN((v,h)+(u,\sigma))
	=\cN(v,h)+\cL(u,\sigma)+\cB((u,\sigma),(u,\sigma)).
\end{equation}

\subsection{A basic theorem to be proved}

Starting from the small-data solution at layer 0, we construct an exact solution at each successive layer by adding an oscillation and making a correction.
The result of the iteration needed below is as follows.

\begin{theorem}[Iterative construction of a blowup solution]
	\label{thm:iteration-chapter-main}
	Fix $s>5/2$ and $\eta>0$.
	For any $0<\ve\le1$, one can construct a nonincreasing sequence of times $\{T_j\}_{j\ge0}$ converging to $T_{\infty}$, a family of smooth solutions
	$\{(v_j,h_j)\}_{j\in\N_0}$ and a limiting solution $(v_{\infty},h_{\infty})$
	such that $0<T_{\infty}\ls_{s,\eta}\ve^{-1-\eta}$, the velocity of each solution is odd, its enthalpy is even, and the following assertions hold.
	
	\begin{enumerate}
		\item \textbf{Solutions at successive layers and their existence intervals.}
		For each $j\in\N_0$, the solution $(v_j,h_j)$ at layer $j$ is smooth on $[0,T_j]\times\R^3$ and satisfies the first two equations of \eqref{eq:physical-vh}.
	
		\item \textbf{Smallness of the initial data and convergence of the solutions.}
		The initial data of $(v_{\infty},h_{\infty})$ satisfy
		\begin{equation}\label{eq:iteration-chapter-small-data}
			\norm{v_{\infty}(0)}_{H^s(\R^3)}
			+\norm{h_{\infty}(0)}_{H^s(\R^3)}<\ve.
		\end{equation}
		For every finite $b\ge0$, the series on the right-hand side of the following identity converges in $H^b(\R^3)$, and one has
		\begin{equation}\label{eq:iteration-chapter-limit-conclusion}
			\begin{gathered}
				(v_{\infty},h_{\infty})(0)
				=(v_1,h_1)(0)
				+\sum_{j\ge2}(v_j-v_{j-1},h_j-h_{j-1})(0),\\
				(v_j,h_j)\longrightarrow(v_{\infty},h_{\infty})
				\quad\text{in }\ C([0,T];H^b(\R^3)),
				\quad 0<T<T_{\infty}.
			\end{gathered}
		\end{equation}
		The limiting solution $(v_{\infty},h_{\infty})$ is smooth on $[0,T_{\infty})\times\R^3$ and satisfies the first two equations of \eqref{eq:physical-vh}.
		
		\item \textbf{Boundedness and continuous extension.}
		The velocity and enthalpy can be extended continuously to $t=T_{\infty}$, and $1-2h_{\infty}>0$ holds.
		Set $\rho_{\infty}=(1-2h_{\infty})^{-1/2}$. Then
		\begin{equation}\label{eq:iteration-chapter-state-conclusion}
			\begin{gathered}
				v_{\infty}\in C([0,T_{\infty}];C_0(\R^3;\R^3)),\quad
				h_{\infty},\ \rho_{\infty}-1
				\in C([0,T_{\infty}];C_0(\R^3)),\\
				\norm{v_{\infty}}_{L^\infty([0,T_{\infty}]\times\R^3)}
				\le\ve,\quad
				\norm{h_{\infty}}_{L^\infty([0,T_{\infty}]\times\R^3)}
				+\norm{\rho_{\infty}-1}_{L^\infty([0,T_{\infty}]\times\R^3)}
				\le\ve^2.
			\end{gathered}
		\end{equation}
		
		\item \textbf{First singularity and vorticity blowup.}
		The time $T_{\infty}$ is precisely the maximal existence time of the limiting solution, and
		\begin{equation}\label{eq:iteration-chapter-blowup-conclusion}
			\curl v_{\infty}(0,0)\ne0,\quad
			\limsup_{t\uparrow T_{\infty}}|\curl v_{\infty}(t,0)|=\infty.
		\end{equation}
	\end{enumerate}
\end{theorem}

This section deals first with layer 0. The construction and properties of the solutions at layer 1 and the subsequent layers
will be  given in subsequent sections.

\subsection{Choice of initial data for the solution at layer 0}
For a parameter $L_1\ge2$ to be chosen later, define
\begin{equation}\label{eq:seed-base-matrix}
	\mathbf{B}_{L_1}=\begin{pmatrix}0&1&0\\0&0&0\\0&L_1^{-2}&0\end{pmatrix},
	\quad \tr \mathbf{B}_{L_1}=0,\quad \mathbf{B}_{L_1}^2=0.
\end{equation}
Take the even radial cutoff function
\begin{equation}\label{eq:physical-base-cutoff}
	\chi_{0}(x)=
	\begin{cases}
		1,& |x|\le1,\\[2pt]
		\displaystyle
		\f{\exp\big(-\f1{4-|x|^2}\big)}
		{\exp\big(-\f1{4-|x|^2}\big)+\exp\big(-\f1{|x|^2-1}\big)},
		&1<|x|<2,\\[8pt]
		0,&|x|\ge2.
	\end{cases}
\end{equation}
It is easy to know that this cutoff function is smooth and satisfies
\begin{equation*}
	\norm{\nabla^a\chi_{0}}_{L^\infty(\R^3)}
	\le C^{|a|+1}(|a|!)^2,\qquad a\in\N_0^3.
\end{equation*}
For an amplitude $0<\ve_1\ll1$ to be chosen later, define the initial velocity field and enthalpy at layer 0 as follows.
\begin{equation}\label{eq:physical-base-data}
	\begin{gathered}
		v_{0}(0,x)
		=\ve_1\curl\big[-\f13\chi_{0}(x)x\times(\mathbf{B}_{L_1}x)\big],\quad
		h_{0}(0,x)=0.
	\end{gathered}
\end{equation}
It follows from $\curl(x\times \mathbf{B}_{L_1}x)=-3\mathbf{B}_{L_1}x$ that
\begin{equation}\label{eq:physical-base-core}
	v_{0}(0,x)=\ve_1(x_2,0,L_1^{-2}x_2),\quad |x|\le1.
\end{equation}
The initial velocity at layer 0 is smooth, compactly supported and divergence free, and
\begin{equation}\label{eq:physical-base-center}
	\nabla v_{0}(0,0)=\ve_1\mathbf{B}_{L_1}.
\end{equation}
\begin{figure}[H]
	\centering
	\includegraphics[width=0.70\linewidth]{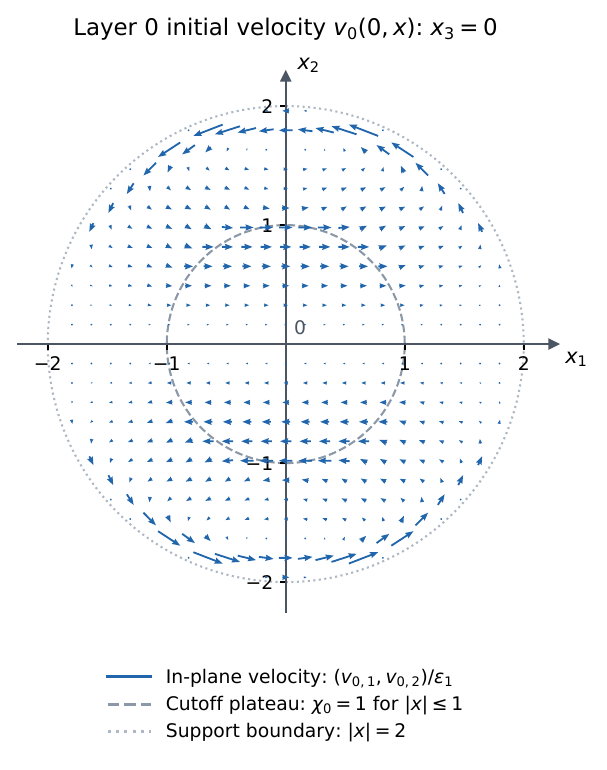}
	\caption{Projection of the initial velocity field at layer 0 onto the plane $x_3=0$}
	\label{fig:physical-layer0-velocity}
\end{figure}

\subsection{Construction and properties of the solution at layer 0}

Set
\begin{equation}\label{eq:physical-seed-time}
	T_0=\f{6L_1^{-498}}{\ve_1}.
\end{equation}
By local existence theory for symmetric hyperbolic systems,
the initial data \eqref{eq:physical-base-data} give rise to a local smooth solution $(v_0,h_0)$ of \eqref{eq:physical-vh}.
We now state the existence result and estimates for the solution on $[0,T_0]$, together with the properties of its flow map.

\begin{lemma}[Existence and properties of the solution at layer 0]
	\label{lem:physical-base}
	For $L_1$ sufficiently large and $\ve_1>0$ sufficiently small,
	the solution $(v_0,h_0)$ arising from the initial data \eqref{eq:physical-base-data}
	exists and is smooth on $[0,T_0]\times\R^3$.
	Moreover, for any given $b\in\N_0$, one has
	\begin{equation}\label{eq:round7-base-grades}
		\begin{gathered}
			\sup_{0\le t\le T_0}
			\norm{(v_0,h_0)(t)}_{H^{b+2}(\R^3)}
			\ls_b\ve_1,\quad
			\sup_{0\le t\le T_0}
			\norm{\p_t(v_0,h_0)(t)}_{H^{b+1}(\R^3)}
			\ls_b\ve_1^2,\\
			\sup_{0\le t\le T_0}
			\big(
			\norm{\nabla h_0(t)}_{H^b(\R^3)}
			+\norm{\Div v_0(t)}_{H^b(\R^3)}
			+\norm{h_0(t)}_{L^\infty(\R^3)}
			\big)
			\ls_b\ve_1^2.
		\end{gathered}
	\end{equation}
	Given $B\in\Z_+$, there exists $r_B>0$ depending only on $B$ such that
	\begin{subequations}\label{eq:physical-base-spatial-Gevrey}
		\begin{gather}
			\sup_{0\le t\le T_0}
			\norm{(v_0(t),h_0(t))}_{\mathfrak G_{r_1}}
			\ls\ve_1,\label{eq:physical-base-spatial-Gevrey-state}\\
			\sup_{0\le t\le T_0}
			\norm{(\nabla h_0(t),\Div v_0(t))}_{\mathfrak G_{r_1}}
			\ls\ve_1^2,\label{eq:physical-base-spatial-Gevrey-acoustic}\\
			\max_{1\le b\le B}\sup_{0\le t\le T_0}
			\|\p_t^b(v_0,h_0)(t)\|_{\mathfrak G_{r_B}}
			\ls_B\ve_1^2.\label{eq:physical-base-spatial-Gevrey-time}
		\end{gather}
	\end{subequations}
	The implicit constants in the above inequalities are all independent of $\ve_1,L_1$.
	
	The solution preserves the parity of the initial data and admits the following finite propagation property:
	\begin{subequations}\label{eq:physical-base-parity-support}
		\begin{gather}
			v_0(t,-x)=-v_0(t,x),\quad
			h_0(t,-x)=h_0(t,x),\label{eq:physical-base-parity-support-parity}\\
			\supp v_0(t)\cup\supp h_0(t)
			\subset\{x\in\R^3:|x|\le2+2t\},
			\quad 0\le t\le T_0.\label{eq:physical-base-parity-support-finite-propagation}
		\end{gather}
	\end{subequations}
	On $[0,T_0]\times\R^3$, the solution $(v_0,h_0)$ satisfies
	\begin{equation}\label{eq:physical-base-state}
		\begin{gathered}
			\f12\le1-2h_0(t,x)\le\f32,\quad
			|v_0(t,x)|\le\f12\sqrt{1-2h_0(t,x)},\\
			\|(1-2h_0)^{-1/2}-1\|
			_{L^\infty([0,T_0]\times\R^3)}
			\ls\ve_1^2.
		\end{gathered}
	\end{equation}
	The velocity gradient $\nabla v_0$ satisfies
	\begin{equation}\label{eq:physical-base-center-evolution}
		|\nabla v_0(t,0)-\ve_1\mathbf{B}_{L_1}|
		\ls\ve_1^2t,\quad 0\le t\le T_0.
	\end{equation}
\end{lemma}

\begin{proof}
See Appendix~\ref{subsec:appendix-proof-physical-base}.
\end{proof}

\begin{lemma}[Properties of the flow map at layer 0]\label{lem:physical-base-flow}
	Let $(v_0,h_0)$ be the solution given by Lemma~\ref{lem:physical-base},
	and let $X_0$ be the flow map of $v_0$.
	For any $0\le t\le T_0$, $X_0(t,\cdot)$ is a smooth diffeomorphism of $\R^3$, and
	\begin{subequations}\label{eq:physical-base-flow-estimates}
		\begin{gather}
			\text{$X_0(t,-y)=-X_0(t,y)$ for $y\in\R^3$},\quad X_0(t,0)=0,
			\label{eq:physical-base-flow-parity}\\
			\norm{X_0(t)-\mathrm{id}}_{L^\infty(\R^3)}
			\ls\ve_1t,
			\label{eq:physical-base-flow-position}\\
			\norm{\nabla_yX_0(t)-\mathbf{I}_3}_{L^\infty(\R^3)}
			+\norm{(\nabla_yX_0(t))^{-1}-\mathbf{I}_3}_{L^\infty(\R^3)}
			\ls\ve_1t .
			\label{eq:physical-base-flow-jacobian}
		\end{gather}
	\end{subequations}
	The implicit constants in both estimates are independent of $\ve_1,L_1$.
\end{lemma}
\begin{proof}
	See Appendix~\ref{subsec:appendix-proof-physical-base-flow}.
\end{proof}

\begin{lemma}[Higher-order derivative estimates for the flow map at layer 0]
	\label{lem:physical-base-flow-gevrey}
	Let $X_0$ be the flow map in Lemma~\ref{lem:physical-base-flow},
	and let $X_0^{-1}(t,\cdot)$ be the inverse of $X_0(t,\cdot)$.
	There exists a constant $C\ge1$ independent of $\ve_1$ and $L_1$ such that for all sufficiently large $L_1$
	and any $m\in\N_0$, it holds that
	\begin{equation}\label{eq:physical-base-flow-gevrey}
		\sup_{0\le t\le T_0}\big(
		\norm{\nabla_y^{m+1}X_0(t)}_{L^\infty(\R^3)}
		+\norm{\nabla_x^{m+1}X_0^{-1}(t)}_{L^\infty(\R^3)}
		\big)
		\le C^{m+1}(m!)^2.
	\end{equation}
\end{lemma}
\begin{proof}
	See Appendix~\ref{subsec:appendix-proof-physical-base-flow-gevrey}.
\end{proof}

\section{Layer 1 of the iterative construction of a blowup solution}\label{sec:construct-1}
We now construct the solution at layer 1. Since the subsequent iteration will use the strong shear at the origin in the preceding layer to amplify the newly added oscillation, we first add a localized oscillation to the solution at layer $0$ to construct the solution at layer $1$ that provides the initial shear.

\subsection{Leading part of the initial velocity at layer 1}

Take
\begin{equation*}
	\eta_0(r)=
	\begin{cases}
		\displaystyle\exp\big(1-\f1{1-4r^2}\big),
		& |r|<\f12,\\[4pt]
		0,& |r|\ge\f12.
	\end{cases}
\end{equation*}
Then $\eta_0\in C_0^\infty((-1,1))$ is even,
$0\le\eta_0\le1$, $\eta_0(0)=1$, and
\begin{equation*}
	\|\eta_0^{(k)}\|_{L^\infty(\R)}
	\le C^{k+1}(k!)^2,\qquad k\in\N_0.
\end{equation*}

Define $f_\nu$ on $[-\pi,\pi]$ as follows and extend it periodically with period $2\pi$ to obtain $f_\nu\in C^\infty(\T)$.
\begin{equation}\label{eq:physical-periodic-profile}
	f_\nu=\f1\nu\p_\theta^{-1}
	\big(\f{\eta_0(\theta/\nu)-\f{\nu}{2\pi}\int_{-1}^1\eta_0(r)\dd r}
	{1-\f{\nu}{2\pi}\int_{-1}^1\eta_0(r)\dd r}\big),\quad 0<\nu\le1.
\end{equation}
Here, for a periodic function $g$ of mean zero, we adopt the following convention
\begin{equation*}
	(\p_\theta^{-1}g)(\theta)
	=\int_0^\theta g(\vartheta)\dd \vartheta
	-\f1{2\pi}\int_0^{2\pi}\int_0^\zeta g(\vartheta)\dd \vartheta\dd\zeta.
\end{equation*}
It follows from \eqref{eq:physical-periodic-profile} that
\begin{equation*}
	\begin{gathered}
		f_\nu(-\theta)=-f_\nu(\theta),\quad f_\nu(0)=0,\quad f_\nu'(0)=\nu^{-1},\\
		\norm{f_\nu}_{L^\infty(\T)}\ls1,\quad
		\max\{-f_\nu',0\}\ls1.
	\end{gathered}
\end{equation*}

Set $\chi_{\rm osc}(x)=\chi_0(4x)$, where $\chi_0$ is defined by \eqref{eq:physical-base-cutoff}.
Then $\chi_{\rm osc}=1$ for $|x|\le1/4$ and $\chi_{\rm osc}=0$ for $|x|\ge1/2$. Choose
\begin{equation}\label{eq:physical-seed-scales}
	\lambda_1=L_1^\Lambda,\quad
	\ve_1=\lambda_1^{-s-10-s/\eta},\quad \nu_1=L_1^{-1010}.
\end{equation}
We take the leading part of the initial velocity at layer 1 to be
\begin{equation}\label{eq:physical-seed-leading}
v_1(0,x)
\approx v_0(0,x)
+\f{\ve_1L_1^{-10}}{\lambda_1}
\chi_{\rm osc}(L_1^{1000}x)e_2f_{\nu_1}(\lambda_1x_1),
\end{equation}
where $\Lambda\ge1000$ is a parameter to be determined. The leading part \eqref{eq:physical-seed-leading} of the initial velocity at layer~1 near the origin is illustrated in Figure~\ref{fig:sketch-seed-velocity-components} in the Introduction.

Due to $f_{\nu_1}(0)=0$ and $f_{\nu_1}'(0)=\nu_1^{-1}$, the gradient of the leading part at $x=0$ is
\begin{equation}\label{eq:physical-seed-center-leading}
	\nabla\big(v_0(0,x)+\f{\ve_1L_1^{-10}}{\lambda_1}
        \chi_{\rm osc}(L_1^{1000}x)e_2f_{\nu_1}(\lambda_1x_1)\big)\big|_{x=0}
        =\ve_1\mathbf{B}_{L_1}+\ve_1L_1^{1000}e_2e_1^{\mathsf T}.
\end{equation}

\subsection{Construction of the approximation of order \texorpdfstring{$1$}{1} at layer 1}\label{subsec:physical-phase}

Set $T_1=T_0=\f{6L_1^{-498}}{\ve_1}$, denote the flow map of $v_0$ by $X_0$, and write
$
	D_0=\p_t+v_0\cdot\nabla.
$
With $\phi_1,\vec a_1$ to be determined, we construct the following approximation of order $1$ to \eqref{eq:physical-vh}
\begin{equation}\label{eq:physical-leading-approximation}
	\big(
	v_0(t,x)
	+\lambda_1^{-1}\vec a_1(t,x)f_{\nu_1}(\lambda_1\phi_1(t,x)),
	\ h_0(t,x)
	\big),
\end{equation}
where $\phi_1$ is a scalar function that determines the location of the oscillation, and $\vec a_1$ is a vector field that determines the direction and magnitude of the velocity oscillation. Later, we introduce the remainder terms of higher order in $\lambda_1^{-1}$ to correct \eqref{eq:physical-leading-approximation} and obtain a new exact solution of \eqref{eq:physical-vh}.

We now determine $\phi_1,\vec a_1$. To satisfy \eqref{eq:physical-seed-leading}, the initial values of $\phi_1$ and $\vec a_1$ should be chosen as follows:
\begin{equation}\label{eq:physical-leading-initial}
	\phi_1(0,x)=x_1,\quad
	\vec a_1(0,x)=\ve_1L_1^{-10}\chi_{\rm osc}(L_1^{1000}x)e_2.
\end{equation}

First determine $\phi_1$. The oscillation is required to move with the velocity field $v_0$ at layer 0.
\begin{equation}\label{eq:physical-phase}
	\begin{gathered}
		D_0\phi_1=0 \Longleftrightarrow \phi_1(t,X_0(t,y))=y_1 \Longleftrightarrow
		\phi_1(t,x)=e_1\cdot X_0^{-1}(t,x).
	\end{gathered}
\end{equation}
Taking the spatial gradient of the transport equation in \eqref{eq:physical-phase} gives
\begin{equation*}
	0=\nabla(D_0\phi_1)
	=D_0(\nabla\phi_1)+(\nabla v_0)^{\mathsf T}\nabla\phi_1.
\end{equation*}
By \eqref{eq:physical-leading-initial} and the chain rule for the flow map, one has
\begin{equation}\label{eq:physical-phase-gradient}
	\begin{gathered}
		D_0(\nabla\phi_1)=-(\nabla v_0)^{\mathsf T}\nabla\phi_1,\quad (\nabla\phi_1)(0,x)=e_1,\\
		\Longrightarrow(\nabla\phi_1)(t,X_0(t,y))=(\nabla_yX_0(t,y))^{-\mathsf T}e_1.
	\end{gathered}
\end{equation}
Since the Jacobian of the flow map is invertible, $\nabla\phi_1$ never vanishes.

To determine $\vec a_1$, consider next the residual defined by \eqref{eq:physical-residual-map}.
By $\cN(v_0,h_0)=0$, we have
\begin{equation}\label{eq:physical-leading-enthalpy-residual}
	\begin{aligned}
		\cN_h\big(
		v_0+\lambda_1^{-1}\vec a_1
		f_{\nu_1}(\lambda_1\phi_1),h_0
		\big)
		&=(1-2h_0)(\vec a_1\cdot\nabla\phi_1)
		f_{\nu_1}'(\lambda_1\phi_1)\\
		&\quad+\lambda_1^{-1}
		\big(
		\vec a_1\cdot\nabla h_0
		+(1-2h_0)\Div\vec a_1
		\big)f_{\nu_1}(\lambda_1\phi_1).
	\end{aligned}
\end{equation}
To eliminate the term in \eqref{eq:physical-leading-enthalpy-residual} that does not contain $\lambda_1^{-1}$, we require
\begin{equation}\label{eq:physical-leading-orthogonality}
	\vec a_1\cdot\nabla\phi_1=0.
\end{equation}
On the other hand, it follows from $D_0\phi_1=0$ and \eqref{eq:physical-leading-orthogonality} that the velocity residual is
\begin{equation}\label{eq:physical-leading-momentum-residual}
	\begin{aligned}
		\cN_v\big(
		v_0+\lambda_1^{-1}\vec a_1
		f_{\nu_1}(\lambda_1\phi_1),h_0
		\big)
		=\lambda_1^{-1}
		\big(D_0\vec a_1+(\nabla v_0)\vec a_1\big)
		f_{\nu_1}(\lambda_1\phi_1)
		+\lambda_1^{-2}
		\big((\vec a_1\cdot\nabla)\vec a_1\big)
		f_{\nu_1}(\lambda_1\phi_1)^2.
	\end{aligned}
\end{equation}
In the next subsection, a correction to the enthalpy will cancel the residual of order $\lambda_1^{-1}$ in the direction of $\nabla\phi_1$.
Thus the velocity residual of order $\lambda_1^{-1}$ is required to have only a component in that direction, i.e.,
\begin{equation}\label{eq:physical-leading-transverse}
	D_0\vec a_1+(\nabla v_0)\vec a_1
	=\f{(\nabla\phi_1)\cdot
		\big(D_0\vec a_1+(\nabla v_0)\vec a_1\big)}
	{|\nabla\phi_1|^2}\nabla\phi_1.
\end{equation}

To satisfy \eqref{eq:physical-leading-orthogonality} and \eqref{eq:physical-leading-transverse}, solve the following equation with the initial value $\vec a_1(0,x)$ given in \eqref{eq:physical-leading-initial}
\begin{equation}\label{eq:physical-amplitude}
	D_0\vec a_1=-(\nabla v_0)\vec a_1
	+2\f{(\nabla\phi_1)\cdot\big((\nabla v_0)\vec a_1\big)}
	{|\nabla\phi_1|^2}\nabla\phi_1.
\end{equation}
Equivalently, solve
\begin{equation}\label{eq:physical-amplitude-2}
	\begin{cases}
		\frac{\mathrm d}{\mathrm dt}\vec a_1(t,X_0(t,y))
		=
		-\big[
		\big(\mathbf{I}_3-2\frac{\nabla\phi_1\otimes\nabla\phi_1}{|\nabla\phi_1|^2}\big)
		(\nabla v_0)
		\big](t,X_0(t,y))\,\vec a_1(t,X_0(t,y)).\\
		\vec a_1(0,X_0(0,y))
		=\varepsilon_1L_1^{-10}\chi_{\rm osc}(L_1^{1000}y)e_2.
	\end{cases}
\end{equation}
Its coefficients are determined by the known solution at layer 0 and by $\phi_1$. Due to $|\nabla\phi_1|>0$, one can solve this linear equation along the flow at layer 0 to obtain $\vec a_1$.

It remains to verify that the resulting $\vec a_1$ is still orthogonal to $\nabla\phi_1$.
Combining \eqref{eq:physical-phase-gradient} and \eqref{eq:physical-amplitude} yields
\begin{equation*}
	\begin{aligned}
		D_0(\vec a_1\cdot\nabla\phi_1)
		&=(D_0\vec a_1)\cdot\nabla\phi_1
		+\vec a_1\cdot D_0(\nabla\phi_1)\\
		&=-2(\nabla\phi_1)\cdot\big((\nabla v_0)\vec a_1\big)
		+2(\nabla\phi_1)\cdot\big((\nabla v_0)\vec a_1\big)\\
		&=0.
	\end{aligned}
\end{equation*}
Moreover, by \eqref{eq:physical-leading-initial}, one has
$
	\vec a_1(0,x)\cdot(\nabla\phi_1)(0,x)
	=\ve_1L_1^{-10}\chi_{\rm osc}(L_1^{1000}x)e_2\cdot e_1=0.
$
Hence $\vec a_1\cdot\nabla\phi_1=0$.
It follows from \eqref{eq:physical-amplitude} that $D_0\vec a_1+(\nabla v_0)\vec a_1$ is parallel to $\nabla\phi_1$, so \eqref{eq:physical-leading-transverse} also holds.

Substituting the resulting $\phi_1,\vec a_1$ into \eqref{eq:physical-leading-approximation} gives the first order approximation.
Its residual is given by \eqref{eq:physical-leading-enthalpy-residual} and \eqref{eq:physical-leading-momentum-residual}.

\begin{lemma}[Properties of the first order approximation at layer 1]
	\label{lem:physical-leading-properties}
	Let $(v_0,h_0)$ be the solution at layer 0 given by Lemma~\ref{lem:physical-base},
	and let $\phi_1,\vec a_1$ satisfy \eqref{eq:physical-phase} and \eqref{eq:physical-amplitude}, respectively, with initial data given by \eqref{eq:physical-leading-initial}.
	For $L_1$ sufficiently large and $\ve_1$ sufficiently small, the following assertions hold.
	
	\begin{enumerate}
		\item The phase is nondegenerate throughout the interval.
		\begin{equation}\label{eq:physical-leading-phase-bounds}
			\f12\le|\nabla\phi_1(t,x)|\le2,
			\quad (t,x)\in[0,T_0]\times\R^3.
		\end{equation}
		
		\item The phase is odd, the amplitude is even, and the support of the amplitude satisfies
		\begin{equation}\label{eq:physical-leading-parity-support}
			\begin{gathered}
				\phi_1(t,-x)=-\phi_1(t,x),\quad
				\vec a_1(t,-x)=\vec a_1(t,x),\\
				\supp\vec a_1(t)
				\subset X_0\big(t,L_1^{-1000}\supp\chi_{\rm osc}\big)
				\subset B(0,CL_1^{-1000}),
				\quad 0\le t\le T_0.
			\end{gathered}
		\end{equation}
		Consequently, in \eqref{eq:physical-leading-approximation} the velocity is odd and the enthalpy is even.
		
		\item Given $b\in\N_0$, there exists a constant $C_b\ge1$ independent of $\ve_1,L_1$ and $\lambda_1$ such that for all integers $m\ge0$, $0\le \ell\le b$, one has
		\begin{equation}\label{eq:physical-leading-derivative-bounds}
			\begin{gathered}
				\max_{|\alpha|=m}\sup_{0\le t\le T_0}
				\|\nabla_x^\alpha\p_t^\ell(\nabla\phi_1)(t)\|
				_{L^\infty(\R^3)}
				\le \ve_1^{\min(1,\ell)} C_b^{m+1}(m!)^2,\\
				\max_{|\alpha|+k=m}\sup_{0\le t\le T_0}
				\|\nabla_x^\alpha\p_\theta^k\p_t^\ell
					\big(\vec a_1(t,x)f_{\nu_1}(\theta)\big)\|_{L^2(\R^3\times\T)\cap L^\infty(\R^3\times\T)}
				\le
				\ve_1^{1+\min(1,\ell)}
				L_1^{C_b(m+1)}(m!)^2.
			\end{gathered}
		\end{equation}
	\end{enumerate}
\end{lemma}

\begin{proof}
See Appendix~\ref{subsec:appendix-proof-physical-leading-properties}.
\end{proof}

\subsection{Construction of the approximation of order \texorpdfstring{$N_1$}{N1} at layer 1}\label{subsec:physical-profiles}

Note that the low order residual terms remain in \eqref{eq:physical-leading-enthalpy-residual} and \eqref{eq:physical-leading-momentum-residual}.
We now add some higher order profiles for the velocity and enthalpy to construct a higher order approximation.

By \eqref{eq:common-linearization}, the operator obtained by linearizing about the solution at layer 0 is
\begin{equation}\label{eq:physical-first-linearization}
 \cL_0(u,\sigma)
 =\cN'(v_0,h_0)[(u,\sigma)]
 =\binom{D_0u+(\nabla v_0)u+\nabla\sigma}
 {D_0\sigma+u\cdot\nabla h_0+(1-2h_0)\Div u-2\sigma\Div v_0}.
\end{equation}
For $V=(u,\sigma)$ and $W=(w,\zeta)$, define
\begin{equation}\label{eq:physical-fast-bilinear}
 \cB_{\nabla\phi_1}(V,\p_\theta W)
 =\big((u\cdot\nabla\phi_1)\p_\theta w,
 (u\cdot\nabla\phi_1)\p_\theta\zeta
 -2\sigma\nabla\phi_1\cdot\p_\theta w\big).
\end{equation}
Also define
\begin{equation}\label{eq:physical-linear-operators}
 \begin{gathered}
 \cA_1(u,\sigma)
 =\big(\sigma\nabla\phi_1,(1-2h_0)\nabla\phi_1\cdot u\big),\\
 \Pi_1(u,\sigma)
 =\big(u-\f{\nabla\phi_1\cdot u}{|\nabla\phi_1|^2}\nabla\phi_1,0\big).
 \end{gathered}
\end{equation}
The range of $\Pi_1$ consists of all pairs $(u,0)$ such that $u\cdot\nabla\phi_1=0$.
On the range of $\mathbf{I}_4-\Pi_1$, the inverse of $\cA_1$ is given by
\begin{equation}\label{eq:physical-acoustic-inverse}
 \cA_1^{-1}(\mathbf{I}_4-\Pi_1)(F,G)
 =\big(\f{G}{(1-2h_0)|\nabla\phi_1|^2}\nabla\phi_1,
 \f{\nabla\phi_1\cdot F}{|\nabla\phi_1|^2}\big).
\end{equation}

Take an integer $N_1\ge2$ and construct
\begin{equation*}
 (v_1^a,h_1^a)
 =(v_0,h_0)+\sum_{n=1}^{N_1}\lambda_1^{-n}
 V_{n,1}(t,x,\lambda_1\phi_1(t,x)),\quad
 V_{1,1}=(\vec a_1f_{\nu_1},0),
\end{equation*}
where $V_{n,1} = V_{n,1}(t,x,\theta)$ with $\theta\in\T$.
Applying the chain rule to each $V_{n,1}(t,x,\lambda_1\phi_1(t,x))$ and using \eqref{eq:common-quadratic-identity}, one obtains
\begin{equation}\label{eq:physical-profile-residual}
 \begin{aligned}
 \cN(v_1^a,h_1^a)
 &=\sum_{n=1}^{N_1}\lambda_1^{1-n}\cA_1(\p_\theta V_{n,1})
 +\sum_{n=1}^{N_1}\lambda_1^{-n}\cL_0V_{n,1}\\
 &\quad+\sum_{n,r=1}^{N_1}\lambda_1^{-n-r}\cB(V_{n,1},V_{r,1})
 +\sum_{n,r=1}^{N_1}\lambda_1^{1-n-r}
 \cB_{\nabla\phi_1}(V_{n,1},\p_\theta V_{r,1}),
 \end{aligned}
\end{equation}
where all the terms on the right hand side of \eqref{eq:physical-profile-residual} are evaluated at $\theta=\lambda_1\phi_1(t,x)$.

It follows from \eqref{eq:physical-leading-orthogonality} that for any $W= (w,\zeta)$,
\begin{equation*}
 \cA_1(\p_\theta V_{1,1})=0,\quad
 \cB_{\nabla\phi_1}(V_{1,1},\p_\theta W)=0.
\end{equation*}
In view of \eqref{eq:physical-amplitude} and \eqref{eq:physical-acoustic-inverse}, set
\begin{equation}\label{eq:physical-second-profile}
 P_{2,1}
=-\big(
 \big(\Div\vec a_1+\f{\vec a_1\cdot\nabla h_0}{1-2h_0}\big)
 \f{\nabla\phi_1}{|\nabla\phi_1|^2},\
 \f{2\nabla\phi_1\cdot((\nabla v_0)\vec a_1)}{|\nabla\phi_1|^2}
 \big)\p_\theta^{-1}f_{\nu_1}.
 \end{equation}
 Then
 $\cA_1(\p_\theta P_{2,1})+\cL_0V_{1,1}=0$.
This cancels the coefficient of $\lambda_1^{-1}$ in \eqref{eq:physical-profile-residual}.

For $2\le n\le N_1$, decompose the profile as follows
\begin{equation}\label{eq:physical-first-profile-decomposition}
 \begin{gathered}
 V_{n,1}=\overline{V_{n,1}}+K_{n,1}+P_{n,1},\\
 \overline V_{n,1}=\f{1}{2\pi}\int_0^{2\pi}V_{n,1}\dd\theta,\quad
 K_{n,1}=\Pi_1(V_{n,1}-\overline{V_{n,1}}),\quad
 P_{n,1}=(\mathbf{I}_4-\Pi_1)(V_{n,1}-\overline{V_{n,1}}).
 \end{gathered}
\end{equation}
For $2\le n\le N_1-1$, suppose that $V_{r,1}$ ($r<n$) and $P_{n,1}$ are known. Define
\begin{equation}\label{eq:physical-first-profile-source}
 F_{n,1}
 =\sum_{\substack{r+k=n\\r,k\ge1}}\cB(V_{r,1},V_{k,1})
 +\sum_{\substack{r+k=n+1\\r,k\ge2}}
 \cB_{\nabla\phi_1}(V_{r,1},\p_\theta V_{k,1}).
\end{equation}
Canceling the coefficient of $\lambda_1^{-n}$ in \eqref{eq:physical-profile-residual} is equivalent to solving
\begin{equation}\label{eq:physical-first-profile-recursion}
 \cA_1(\p_\theta P_{n+1,1})+\cL_0V_{n,1}
 +\cB_{\nabla\phi_1}(\overline{V_{n,1}}+P_{n,1},\p_\theta V_{1,1})
 +F_{n,1}=0.
\end{equation}
Taking the angular average first gives
\begin{equation}\label{gm-c4}
 \cL_0\overline{V_{n,1}}
 =-\overline{F_{n,1}
 +\cB_{\nabla\phi_1}(P_{n,1},\p_\theta V_{1,1})},
 \quad \overline{V_{n,1}}(0,x)=0.
\end{equation}
Thus one can solve for $\overline{V_{n,1}}$. Write $K_{n,1}=(k_{n,1},0)$ and denote the known source term by
\begin{equation*}\label{YHC-1}
 H_{n,1}
 =\cL_0P_{n,1}
 +\cB_{\nabla\phi_1}(\overline{V_{n,1}}+P_{n,1},\p_\theta V_{1,1})
 +F_{n,1}.
\end{equation*}
Through subtracting the angular average of \eqref{eq:physical-first-profile-recursion} from \eqref{eq:physical-first-profile-recursion} itself and
then applying $\Pi_1$ on the resulting equality, and noting
$\Pi_1\cA_1=0$, one obtains
\begin{equation}\label{gm-13}
 \Pi_1\cL_0 K_{n,1}=-\Pi_1(H_{n,1}-\overline{H_{n,1}}).
\end{equation}
By $D_0\nabla\phi_1=-(\nabla v_0)^{\mathsf T}\nabla\phi_1$ and $k_{n,1}\cdot\nabla\phi_1=0$, it holds that
\begin{equation}\label{gm-14}
 \nabla\phi_1\cdot\big(D_0 k_{n,1}+(\nabla v_0)k_{n,1}\big)
 =2\nabla\phi_1\cdot((\nabla v_0)k_{n,1}).
\end{equation}
Combining \eqref{gm-13} and \eqref{gm-14} yields
\begin{equation}\label{gm-2}
 \begin{cases}
 D_0 k_{n,1}=-(\nabla v_0)k_{n,1}
 +2\f{\nabla\phi_1\cdot((\nabla v_0)k_{n,1})}{|\nabla\phi_1|^2}\nabla\phi_1
 -\big(\Pi_1(H_{n,1}-\overline{H_{n,1}})\big)_v,\\
 k_{n,1}(0,x,\theta)=0,
 \end{cases}
\end{equation}
where the subscript $v$ denotes the velocity component. For each fixed $\theta$, solving the above linear transport equation gives \(k_{n,1}\).

Since $
-\bigl(\Pi_1(H_{n,1}-\overline{H_{n,1}})\bigr)_v
$ is orthogonal to $\nabla\phi_1$, one has $D_0(k_{n,1}\cdot\nabla\phi_1)=0$.
Taking the angular average of the above transport equation shows that $\overline{k_{n,1}}$ satisfies the homogeneous equation with zero initial data. Thus $k_{n,1}$ satisfies $
k_{n,1}\cdot\nabla\phi_1=0
$ and has zero angular average, then \(k_{n,1}\) can actually serve as the velocity component of \(K_{n,1}\) in the decomposition.
Finally, by \eqref{eq:physical-acoustic-inverse}, set
\begin{equation*}
 \begin{aligned}
 P_{n+1,1}
 =-\p_\theta^{-1}\cA_1^{-1}(\mathbf{I}_4-\Pi_1)\big(
 \cL_0V_{n,1}
 +\cB_{\nabla\phi_1}(\overline{V_{n,1}}+P_{n,1},\p_\theta V_{1,1})
 +F_{n,1}\big).
 \end{aligned}
\end{equation*}
Proceed recursively for $2\le n\le N_1-1$ and take $V_{N_1,1}=P_{N_1,1}$ at the last order.

This determines all the profiles $V_{1,1},\ldots,V_{N_1,1}$ and hence gives the approximate solution
\begin{equation}\label{eq:approx-1}
	(v_1^a,h_1^a)
	=(v_0,h_0)+\sum_{n=1}^{N_1}\lambda_1^{-n}
	V_{n,1}(t,x,\lambda_1\phi_1(t,x)),\quad
	V_{1,1}=(\vec a_1f_{\nu_1},0).
\end{equation}
It follows from \eqref{eq:physical-profile-residual} and the choice of the coefficients at each order that the residual is
\begin{equation}\label{gm-7}
	\begin{aligned}
		\cN(v_1^a,h_1^a)
		=\lambda_1^{-N_1}\cL_0V_{N_1,1}
		+\sum_{\substack{1\le r,k\le N_1\\r+k\ge N_1}}
		\lambda_1^{-r-k}\cB(V_{r,1},V_{k,1})
		+\sum_{\substack{1\le r,k\le N_1\\r+k\ge N_1+1}}
		\lambda_1^{1-r-k}
		\cB_{\nabla\phi_1}(V_{r,1},\p_\theta V_{k,1}).
	\end{aligned}
\end{equation}
Each profile on the right-hand side of \eqref{gm-7} is evaluated at $\theta=\lambda_1\phi_1(t,x)$.
Thus every remaining term contains at least a factor of $\lambda_1^{-N_1}$.

\subsection{Properties of the approximation of order \texorpdfstring{$N_1$}{N1} at layer 1}\label{subsec:physical-profiles-prop}

For integers $N_1\ge2$ and $b\ge 0 $, we now state the properties of the approximation of order $N_1$ defined by \eqref{eq:approx-1}.
In what follows, it is always assumed that
$
 \Lambda\ge\underline\Lambda(N_1,b)\ge1000
$
and that $L_1$ is sufficiently large.
The constant $C_{N_1,b}$ is independent of $\Lambda,L_1,\lambda_1,\ve_1$ and is nondecreasing in $b$.

\begin{lemma}[Derivative estimates and supports of the profiles]
\label{lem:seed-profile-derivatives}
Write $V_{n,1}=(u_{n,1},\sigma_{n,1})$, $1\le n\le N_1$.
	For fixed integers $b\ge0$, $m\ge0$ and $0\le \ell\le b$, there exists a constant \(C_{N_1,b}\ge1\) such that
	\begin{equation}\label{eq:seed-profile-derivative-grades}
		\begin{gathered}
			\max_{|\alpha|+k=m}\sup_{0\le t\le T_1}
			\|\nabla_x^\alpha\p_\theta^k\p_t^\ell u_{n,1}(t)\|
			_{L^2(\R^3\times\T)\cap L^\infty(\R^3\times\T)}
			\le\ve_1^{1+\min(1,\ell)}
			L_1^{C_{N_1,b}(m+1)}(m!)^2,\\
			\max_{|\alpha|+k=m}\sup_{0\le t\le T_1}
			\|\nabla_x^\alpha\p_\theta^k\p_t^\ell \sigma_{n,1}(t)\|
			_{L^\infty(\R^3\times\T)}
			\le\ve_1^2L_1^{C_{N_1,b}(m+1)}(m!)^2,\\
			\max_{|\alpha|+k=m}\sup_{0\le t\le T_1}
			\|\nabla_x^\alpha\p_\theta^k\p_t^\ell \sigma_{n,1}(t)\|
			_{L^2(\R^3\times\T)}
			\le\ve_1^{1+\min(1,m+\ell)}
			L_1^{C_{N_1,b}(m+1)}(m!)^2.
		\end{gathered}
	\end{equation}
	The enthalpy profiles also satisfy
	\begin{equation}\label{eq:seed-zero-mean-enthalpy}
		\sup_{0\le t\le T_1}
		\norm{\sigma_{n,1}(t)-\overline{\sigma_{n,1}}(t)}
		_{L^2(\R^3\times\T)}
		\le\ve_1^2L_1^{C_{N_1,0}}.
	\end{equation}
	The supports of the profiles satisfy for $0\le t\le T_1$
	\begin{equation}\label{eq:seed-profile-supports}
		\begin{gathered}
			\supp_xV_{n,1}(t,\cdot,\cdot)
			\subset B(0,C(1+T_1)),\quad
			\supp_xV_{1,1}(t,\cdot,\cdot)
			\subset B(0,CL_1^{-1000}).
		\end{gathered}
	\end{equation}
\end{lemma}

\begin{proof}
See Appendix~\ref{subsec:appendix-proof-seed-profile-derivatives}.
\end{proof}

\begin{lemma}[Initial data, state and residual of the approximate solution]
\label{lem:physical-profiles}
The initial data of the approximate solution $(v_1^a,h_1^a)$ at layer 1 satisfy
\begin{equation}\label{eq:physical-seed-formal-estimates}
 \begin{gathered}
 \norm{v_1^a(0)-v_0(0)}_{H^s(\R^3)}
 \ls_{N_1,s}L_1^{C_{N_1,s}}\ve_1\lambda_1^{s-1},\\
 \norm{h_1^a(0)}_{H^s(\R^3)}
 \ls_{N_1,s}L_1^{C_{N_1,s}}\ve_1^2\lambda_1^{s-2}.
 \end{gathered}
\end{equation}
 The velocity $v_1^a$ is odd, the enthalpy $h_1^a$ is even, and
\begin{equation}\label{eq:seed-approximate-state}
		\begin{gathered}
			\norm{v_1^a}_{L^\infty([0,T_1]\times\R^3)}
			\ls\ve_1,\quad
			\norm{h_1^a}_{L^\infty([0,T_1]\times\R^3)}
			\ls\ve_1^2,\quad
			|v_1^a|\le\f12\sqrt{1-2h_1^a}.
		\end{gathered}
	\end{equation}
Define the approximate density and the two residuals by
\begin{equation}\label{eq:seed-approximate-density-residuals}
	\rho_1^a=(1-2h_1^a)^{-1/2},\quad
	e_1^a=\cN_v(v_1^a,h_1^a),\quad
	\mathfrak m_1^a=\f{\cN_h(v_1^a,h_1^a)}{1-2h_1^a}.
\end{equation}
Then $\supp_x(v_1^a,h_1^a,e_1^a,\mathfrak m_1^a)\subseteq B(0,C(1+T_1))$.
	Moreover, for given $b\in\N_0$ and $\ell \in\{0,1\}$, one has
	\begin{subequations}\label{eq:seed-finite-residual-grades}
		\begin{gather}
			\sup_{0\le t\le T_1}
			\|\p_t^\ell e_1^a(t)\|_{H^b(\R^3)}
			\ls_{N_1,b}
			\ve_1^2L_1^{C_{N_1,b}}\lambda_1^{b+\ell-N_1},\label{eq:seed-finite-residual-grades-momentum}\\
			\sup_{0\le t\le T_1}
			\|\p_t^\ell\mathfrak m_1^a(t)\|_{H^b(\R^3)}
			\ls_{N_1,b}
			\ve_1L_1^{C_{N_1,b}}\lambda_1^{b+\ell-N_1}.\label{eq:seed-finite-residual-grades-mass}
		\end{gather}
	\end{subequations}
	In particular,
	\begin{equation}\label{eq:seed-ordinary-Sobolev-residual}
		\norm{\cN(v_1^a,h_1^a)}
		_{C([0,T_1];H^b(\R^3))}
		\ls_{N_1,b}
		\ve_1L_1^{C_{N_1,b}}\lambda_1^{b-N_1}.
	\end{equation}
	Furthermore, there exists a constant $C_{N_1}\ge1$ depending only on $N_1$ such that
	\begin{equation}\label{eq:lem-seed-pointwise-residual}
		T_1\norm{\mathfrak m_1^a}_{L^\infty([0,T_1]\times\R^3)}
		+\ve_1^{-2}\norm{\nabla e_1^a}_{L^\infty([0,T_1]\times\R^3)}
		\ls L_1^{C_{N_1}}\lambda_1^{1-N_1}.
	\end{equation}
\end{lemma}

\begin{proof}
See Appendix~\ref{subsec:appendix-proof-physical-profiles}.
\end{proof}

\begin{lemma}[Shear at the origin]
\label{lem:seed-approximate-center}
The gradient of $v_1^a$ at the origin can be written as
	\begin{equation}\label{eq:seed-approximate-center-gradient}
		\nabla v_1^a(t,0)
		=\nabla v_0(t,0)
		+\f1{\nu_1}\vec a_1(t,0)\otimes(\nabla\phi_1)(t,0)
		+\mathbf{E}_1^a(t),
	\end{equation}
	and there exists a constant $C_{N_1}>0$ such that the error matrix satisfies
	\begin{equation}\label{eq:seed-approximate-center-errors}
		\begin{gathered}
			\sup_{0\le t\le T_1}|\mathbf{E}_1^a(t)|
			\ls\ve_1\lambda_1^{-1}L_1^{C_{N_1}},\quad
			\sup_{0\le t\le T_1}|\p_t\mathbf{E}_1^a(t)|
			\ls\ve_1^2\lambda_1^{-1}L_1^{C_{N_1}}.
		\end{gathered}
	\end{equation}
	The strength of the leading shear satisfies
	\begin{equation}\label{eq:seed-approximate-shear-size}
		\begin{gathered}
			\f{|\vec a_1(0,0)||( \nabla\phi_1)(0,0)|}{\nu_1}=\ve_1L_1^{1000},\\
			\f{\ve_1L_1^{1000}}{2}
			\le\f{|\vec a_1(t,0)||( \nabla\phi_1)(t,0)|}{\nu_1}
			\le2\ve_1L_1^{1000},\quad 0\le t\le T_1.
		\end{gathered}
	\end{equation}
\end{lemma}

\begin{proof}
See Appendix~\ref{subsec:appendix-proof-seed-approximate-center}.
\end{proof}

\begin{lemma}[Upper bound for the Hessian of the approximate enthalpy]
	\label{lem:seed-effective-curvature}
	The Hessian of the enthalpy of the approximate solution satisfies
	\begin{equation}\label{eq:seed-positive-Hessian}
		T_1^2\max\big\{
		0,\sup_{(t,x)\in[0,T_1]\times\R^3}
		\lambda_{\max}(\nabla^2h_1^a(t,x))
		\big\}
		\ls L_1^{-996}.
	\end{equation}
	Moreover, there exists $K_1^a\ge0$ such that
	\begin{subequations}\label{eq:seed-effective-curvature-margin}
		\begin{gather}
			\nabla^2h_1^a
			+\f{\mathfrak m_1^a}{2}
			\big(\nabla v_1^a+(\nabla v_1^a)^{\mathsf T}\big)
			-\f12
			\big(\nabla e_1^a+(\nabla e_1^a)^{\mathsf T}\big)
			\le K_1^a\mathbf{I}_3,\label{eq:seed-effective-curvature-margin-matrix}\\
			T_1^2K_1^a
			\exp\!\big(
			\norm{\mathfrak m_1^a}_{L^1([0,T_1];L^\infty(\R^3))}
			\big)
			\le \f{\pi^2}{4}.\label{eq:seed-effective-curvature-margin-time}
		\end{gather}
	\end{subequations}
\end{lemma}

\begin{proof}
See Appendix~\ref{subsec:appendix-proof-seed-effective-curvature}.
\end{proof}

\begin{lemma}[Radial envelope of the approximate solution]
\label{lem:seed-radial-envelope}
There exists a fixed constant $C\ge1$ independent of $N_1$ such that the approximate solution admits the radial envelope
	\begin{equation}\label{eq:seed-approximate-radial-envelope}
		\begin{aligned}
			B_1^a(r)
			=\ve_1(1+\lambda_1^{-2}L_1^{C_{N_1}})
			\boldsymbol1_{[0,C(1+T_1)]}(r)
			+\ve_1L_1^{1000}
			\boldsymbol1_{[0,CL_1^{-1000}]}(r),
			\quad r\ge0,
		\end{aligned}
	\end{equation}
	which satisfies
	\begin{equation}\label{eq:seed-radial-coefficients}
		|\p_{t,x}(v_1^a,\rho_1^a)(t,x)|
		+|\nabla v_1^a-(\nabla v_1^a)^{\mathsf T}|(t,x)
		+|\mathfrak m_1^a(t,x)|
		\le CB_1^a(|x|),
	\end{equation}
    and
	\begin{equation}\label{eq:seed-radial-smallness}
		\norm{B_1^a}_{L^1(0,\infty)}
		+T_1^{3/4}\norm{B_1^a}_{L^4(0,\infty)}
		\ls\ve_1+L_1^{-498}
		+\ve_1^{1/4}L_1^{753/2},
	\end{equation}
	where $\rho_1^a$ is defined by \eqref{eq:seed-approximate-density-residuals}, and the right-hand side
of \eqref{eq:seed-radial-smallness} tends to zero as $L_1\to\infty$.
\end{lemma}

\begin{proof}
See Appendix~\ref{subsec:appendix-proof-seed-radial-envelope}.
\end{proof}

\begin{lemma}[Flow map of the approximate solution]
\label{lem:seed-approximate-flow}
On $[0,T_1]\times\R^3$, let $X^a_1$ be the flow map of the approximate velocity $v_1^a$. Then
	there exists a constant $C\ge1$ independent of $N_1$ such that
	\begin{equation}\label{eq:seed-approximate-flow-Jacobians}
		\sup_{0\le t\le T_1}
		\big(
		\norm{\nabla_yX_1^a(t)}_{L^\infty(\R^3)}
		+\norm{(\nabla_yX_1^a(t))^{-1}}_{L^\infty(\R^3)}
		\big)
		\ls L_1^C.
	\end{equation}
	In addition,
	\begin{equation}\label{eq:seed-approximate-flow-jets}
		\begin{gathered}
			\max_{|\alpha|\le1}\sup_{0\le t\le T_1}
			\norm{\nabla_y^\alpha
				(\nabla_yX_1^a,(\nabla_yX_1^a)^{-1},
				\p_t\nabla_yX_1^a,\p_t^2\nabla_yX_1^a)(t)}
			_{L^\infty(\R^3)}
			\le\lambda_1^{10},\\
			\max_{|\alpha|\le1}\sup_{0\le t\le T_1}
			\norm{\nabla_y^\alpha
				((\nabla v_1^a)\circ X_1^a,
				(\nabla^2h_1^a)\circ X_1^a,
				\rho_1^a\circ X_1^a,\rho_1^a(0))(t)}
			_{L^\infty(\R^3)}
			\le\lambda_1^{10}.
		\end{gathered}
	\end{equation}
\end{lemma}

\begin{proof}
See Appendix~\ref{subsec:appendix-proof-seed-approximate-flow}.
\end{proof}

\subsection{A right inverse for the linearized equations at layer 1}
\label{subsec:physical-seed-right-inverse}

Condition~(ii) of Lemma~\ref{lem:prelim-direct-newton} requires that the linearized equations are solvable
at each step so that the linear term cancels the current residual.
To this end, for $(v,h)=(v_1^a,h_1^a)+z$ we construct a right inverse $\cG_1(z)$ of $\cN'(v,h)$
and establish the estimates required in \eqref{eq:direct-newton-loss-bounds}.
\textbf{This is the most technical subsection in the paper.}

Retaining the scales in \eqref{eq:physical-seed-scales}, take the following parameters in \eqref{eq:seed-correction-scale-norms} and \eqref{eq:seed-allorder-norms}.
\begin{subequations}\label{eq:physical-seed-parameter-choice}
 \begin{gather}
  \lambda_1=L_1^\Lambda,\quad \ve_1=\lambda_1^{-(s+10+s/\eta)},\quad T_1=6\ve_1^{-1}L_1^{-498},\label{eq:physical-seed-parameter-choice-scales}\\
  b_1=\lceil s\rceil+20,\quad R_1=\ve_1^{-2},\quad
  G_1=1+\log\lambda_1+\log\ve_1^{-1},\label{eq:physical-seed-parameter-choice-weighted-parameters}\\
  (T,\lambda,R,b^*,G)=(T_1,\lambda_1,R_1,b_1+6,G_1).\label{eq:physical-seed-parameter-choice-spaces}
 \end{gather}
\end{subequations}
For $L_1$ sufficiently large, $R_1\ge\max\{1,T_1\}$.
In what follows, the right inverse is constructed under the assumptions that $N_1\ge6$, $\Lambda\ge\underline\Lambda(N_1,b_1+6)$ and $L_1$ is sufficiently large.

\begin{lemma}[An $\mathcal E_1$ estimate for the approximate background at layer 1]\label{lem:seed-allorder-background}
Under the above conditions on the parameters, one has
 \begin{equation}\label{eq:seed-allorder-background}
  \norm{(v_1^a,h_1^a)}_{\mathcal E_1}\le e^{G_1}.
 \end{equation}
\end{lemma}

\begin{proof}
See Appendix~\ref{subsec:appendix-proof-seed-allorder-background}.
\end{proof}

Fix $\mathfrak a\in[1,2)$ and $z\in\mathcal E_{\mathfrak a}^0$ satisfying
\begin{equation}\label{eq:seed-Newton-neighborhood}
\begin{gathered}
 \norm z_{\mathcal E_{\mathfrak a}}\le1,\quad
 \norm z_{E_{b_1+6}}\le e^{-\gamma_{b_1}G_1},
\end{gathered}
\end{equation}
where $\gamma_{b_1}$ is given in Lemma~\ref{lem:seed-uniform-Newton-neighborhood} below.
Set $(v,h)=(v_1^a,h_1^a)+z$.
By \eqref{eq:seed-approximate-state} and the smallness of the low order norm in \eqref{eq:seed-Newton-neighborhood}, one has $\f13\le1-2h\le3$.
Collecting \eqref{eq:seed-allorder-background}, the embedding $\mathcal E_1\hookrightarrow\mathcal E_{\mathfrak a}$ and \eqref{eq:seed-Newton-neighborhood} yields
\begin{equation*}
\norm{(v,h)}_{\mathcal E_{\mathfrak a}}
 \le \norm{(v_1^a,h_1^a)}_{\mathcal E_1}+\norm z_{\mathcal E_{\mathfrak a}}
 \le e^{G_1}+1.
\end{equation*}
Write
\begin{subequations}\label{eq:seed-linear-background}
 \begin{gather}
  D=\p_t+v\cdot\nabla,\quad \rho(h)=(1-2h)^{-1/2},\qquad
  \mathbf{\Omega}=\nabla v-(\nabla v)^{\mathsf T},\label{eq:seed-linear-background-transport}\\
  e=\cN_v(v,h),\quad \mathfrak m
   =\rho^2\cN_h(v,h),\quad
  \widetilde{\mathbf{H}}=\nabla^2h+\mathfrak m\nabla v-\nabla e.\label{eq:seed-linear-background-residuals}
 \end{gather}
\end{subequations}
For $f=(f_v,f_h)\in\mathcal F_{\mathfrak a}^0$, it follows from \eqref{eq:common-linearization} that
solving $\cN'(v,h)(w,\sigma)=f$ amounts to solving
\begin{equation}\label{eq:seed-linear-enthalpy-equations}
 \begin{cases}
  Dw+(\nabla v)w+\nabla\sigma=f_v,\\
  D\sigma+w\cdot\nabla h+\rho^{-2}\Div w-2\sigma\Div v=f_h.
 \end{cases}
\end{equation}
Take the density increment to be $\Delta_\rho=
\left.\frac{\mathrm d}{\mathrm d\tau}\rho(h+\tau\sigma)\right|_{\tau=0}
=\rho^3\sigma$ and write $f_\rho=\rho^3f_h$.
Using $D\rho=(\mathfrak m-\Div v)\rho$ and $\nabla\rho=\rho^3\nabla h$, one can rewrite \eqref{eq:seed-linear-enthalpy-equations} as
\begin{equation}\label{eq:seed-linear-density-mass}
	\begin{cases}
		Dw+(\nabla v)w+\nabla(\rho^{-3}\Delta_\rho)=f_v,\\
		\p_t \Delta_\rho+\Div(v\Delta_\rho+\rho w)=f_\rho+3\mathfrak m \Delta_\rho.
	\end{cases}
\end{equation}

\paragraph{\textbf{Step 1. Decomposition of the velocity increment $w$.}}
For each $t\in[0,T_1]$ and $U\in L^2(\R^3;\R^3)$, define the potential $ \Psi_\rho [U]$ of $U$ by
\begin{equation}\label{eq:seed-linear-mass-projection}
 \Div(\rho\nabla \Psi_\rho [U])=\Div(\rho U),\quad
 \Psi_\rho [U]\in\dot H^1(\R^3)\subset L^6(\R^3).
\end{equation}
 Decompose the velocity increment and define the auxiliary variable $\beta$ as follows
\begin{equation}\label{eq:seed-linear-decomposition}
 \begin{gathered}
  \psi=\Psi_\rho [w],\quad w=u+\nabla\psi,\quad \Div(\rho u)=0,\\
   \beta=D\psi+\rho^{-3}\Delta_\rho.
 \end{gathered}
\end{equation}
Substituting \eqref{eq:seed-linear-decomposition} into the first line of \eqref{eq:seed-linear-density-mass}
and applying $D\nabla\psi=\nabla D\psi-(\nabla v)^{\mathsf T}\nabla\psi$ yield
\begin{equation}\label{eq:seed-linear-split-momentum}
 Du+(\nabla v)u+\nabla\beta=f_v-\mathbf{\Omega}\nabla\psi.
\end{equation}
Due to $\mathfrak m =\rho^2\cN_h(v,h)$, for any smooth vector field $Y$ one has
\begin{equation}\label{eq:seed-linear-mass-divergence}
 \Div\big(\rho(DY-(\nabla v)Y+\mathfrak m Y)\big)
 =(D+\Div v)\Div(\rho Y).
\end{equation}
Take $Y=u$, multiply \eqref{eq:seed-linear-split-momentum} by $\rho$ and take the divergence.
It then follows from \eqref{eq:seed-linear-mass-projection} that
\begin{equation}\label{gm-33}
	\beta=\Psi_\rho\big[f_v-\mathbf{\Omega}\nabla\psi-(2\nabla v-\mathfrak m \mathbf{I}_3)u\big].
\end{equation}
Substituting \eqref{eq:seed-linear-decomposition} into the second line of \eqref{eq:seed-linear-density-mass}, using $\beta=D\psi+\rho^{-3}\Delta_\rho$
and choosing zero initial data, one obtains
\begin{equation}\label{eq:seed-linear-acoustic-step}
 \begin{cases}
  D\psi=-\rho^{-3}\Delta_\rho+\Psi_\rho\big[f_v-\mathbf{\Omega}\nabla\psi-(2\nabla v-\mathfrak m \mathbf{I}_3)u\big],\\
  \p_t\Delta_\rho=-\Div(\rho\nabla\psi+v\Delta_\rho)+f_\rho+3\mathfrak m\Delta_\rho,\\
  \psi(0,x)=\Delta_\rho(0,x)=0.
 \end{cases}
\end{equation}

\paragraph{\textbf{Step 2. Introduction of the displacement $\xi$.}}
 Denote the flow map of $v$ by $X$.
For $u$ defined in \eqref{eq:seed-linear-decomposition}, solve the following equation along the background flow.
\begin{equation}\label{eq:seed-linear-displacement-definition}
 (D+\mathfrak m)\xi-(\nabla v)\xi=u,\quad \xi(0,x)=0.
\end{equation}
This determines $\xi$.
Taking $Y=\xi$ in \eqref{eq:seed-linear-mass-divergence} yields
\begin{equation*}
 \Div(\rho u)=(D+\Div v)\Div(\rho\xi),\quad \Div(\rho\xi)(0,\cdot)=0.
\end{equation*}
By uniqueness of the solution of the homogeneous transport equation,
\begin{equation*}
 \Div(\rho u)=0\quad\Longleftrightarrow\quad\Div(\rho\xi)=0.
\end{equation*}

In view of \eqref{eq:seed-linear-background-residuals}, taking the spatial gradient of $Dv=e-\nabla h$ gives the first line below,
and substituting \eqref{eq:seed-linear-displacement-definition} into $Du+(\nabla v)u$ gives the second and third lines, respectively.
\begin{equation}\label{eq:seed-linear-displacement-velocity}
 \begin{aligned}
 D(\nabla v)+(\nabla v)^2&=\nabla e-\nabla^2h,\\
 Du+(\nabla v)u&=D((D+\mathfrak m)\xi)+\big(\mathfrak m\nabla v-D(\nabla v)-(\nabla v)^2\big)\xi\\
 &=D((D+\mathfrak m)\xi)+\widetilde{\mathbf{H}}\xi.
 \end{aligned}
\end{equation}
Substituting the second identity in \eqref{eq:seed-linear-displacement-velocity} into \eqref{eq:seed-linear-split-momentum},
and imposing $\xi(T_1,x)=0$ to facilitate the subsequent integration by parts, we can consider the following equations
\begin{subequations}\label{eq:seed-linear-displacement-step}
 \begin{gather}
  D((D+\mathfrak m)\xi)+\widetilde{\mathbf{H}}\xi+\nabla\beta=F:=f_v-\mathbf{\Omega}\nabla\psi,\label{eq:seed-linear-displacement-step-equation}\\
  \Div(\rho\xi)=0,\quad \xi(0,x)=\xi(T_1,x)=0.\label{eq:seed-linear-displacement-step-constraints}
 \end{gather}
\end{subequations}

\paragraph{\textbf{Step 3. Solution of \eqref{eq:seed-linear-displacement-step} in the weak sense.}}
Denote the weighted space of vector fields by $\mathscr H_\rho=L^2((0,T_1)\times\R^3;\rho\,\dd x\dd t)$.
Its inner product is
\begin{equation*}
 \langle U,W\rangle_\rho
 =\int_0^{T_1}\!\!\int_{\R^3}\rho\,U\cdot W\,\dd x\dd t,\quad U,W\in\mathscr H_\rho.
\end{equation*}
Set
\begin{equation*}
 \cV=\big\{\xi:\xi\circ X\in H^1_0((0,T_1);L^2(\R^3;\R^3)),\ \Div(\rho\xi)=0\big\},
 \quad \norm{\xi}_{\cV}=\norm{(D+\mathfrak m)\xi}_{\mathscr H_\rho}.
\end{equation*}
By the weighted Poincar\'e inequality along the flow (Lemma~\ref{lem:appendix-flow-poincare}) and \eqref{eq:appendix-flow-mass-weight},
using also $D\xi=(D+\mathfrak m)\xi-\mathfrak m\xi$, one sees that $\norm{\xi}_{\cV}$ is equivalent to the $H^1((0,T_1);L^2(\R^3;\R^3))$ norm of $\xi\circ X$.
Since the constraint $\Div(\rho\xi)=0$ is closed under convergence in $L^2$, the space $\cV$ is a real Hilbert space.

For $\zeta\in\cV$, multiplying \eqref{eq:seed-linear-displacement-step-equation} by $\rho\zeta$ and integrating the resulting equality.
Together with $\Div(\rho\zeta)=0$ , $\p_t\rho+\Div(\rho v)=\mathfrak m\rho$ and $D^*=-D-\mathfrak m$, one has
\begin{subequations}\label{eq:seed-linear-displacement-weak}
 \begin{gather}
 a_\rho(\xi,\zeta)=\int_0^{T_1}\!\!\int_{\R^3}\rho
 \big((D+\mathfrak m)\xi\cdot(D+\mathfrak m)\zeta-(\widetilde{\mathbf{H}}\xi)\cdot\zeta\big)\dd x\dd t,\label{eq:seed-linear-displacement-weak-bilinear-form}\\
 \ell_F(\zeta)=-\int_0^{T_1}\!\!\int_{\R^3}\rho F\cdot\zeta\dd x\dd t,\label{eq:seed-linear-displacement-weak-linear-form}\\
 a_\rho(\xi,\zeta)=\ell_F(\zeta),\quad \zeta\in\cV.\label{eq:seed-linear-displacement-weak-equation}
 \end{gather}
\end{subequations}

Write $\widetilde{\mathbf{H}}^a=\widetilde{\mathbf{H}}|_{z=0}$ and set $K_{\rm eff}=K_1^a+\|\widetilde{\mathbf{H}}-\widetilde{\mathbf{H}}^a\|_{L^\infty([0,T_1]\times\R^3)}$.
The inequality \eqref{eq:seed-effective-curvature-margin-matrix} states precisely that $\f12(\widetilde{\mathbf{H}}^a+(\widetilde{\mathbf{H}}^a)^{\mathsf T})\le K_1^a\mathbf{I}_3$. Therefore,
\begin{equation*}
 (\widetilde{\mathbf{H}}\xi)\cdot\xi
 =\big(\f{\widetilde{\mathbf{H}}+\widetilde{\mathbf{H}}^{\mathsf T}}2\xi\big)\cdot\xi
 \le K_{\rm eff}|\xi|^2.
\end{equation*}
Taking $b=2$ and $\ell=0$ in \eqref{eq:seed-finite-residual-grades-mass} and using the Sobolev embedding and the choice of parameters, one obtains
\begin{equation*}
 \norm{\mathfrak m_1^a}_{L^1([0,T_1];L^\infty(\R^3))}
 \ls_{N_1} T_1\ve_1 L_1^{C_{N_1,2}}\lambda_1^{2-N_1}\le1.
\end{equation*}
The smallness of the $E_{b_1+6}$ norm in \eqref{eq:seed-Newton-neighborhood} and the estimate \eqref{eq:seed-linear-curvature-stability} in the appendix allow one to choose $\gamma_{b_1}$ so that
\begin{equation*}
 \norm{\mathfrak m-\mathfrak m_1^a}_{L^1([0,T_1];L^\infty(\R^3))}
 +T_1^2\|\widetilde{\mathbf{H}}-\widetilde{\mathbf{H}}^a\|_{L^\infty([0,T_1]\times\R^3)}\le\f1{16}.
\end{equation*}
It follows from \eqref{eq:seed-effective-curvature-margin-time} that
\begin{equation*}
 \f{T_1^2K_{\rm eff}}{\pi^2}
 \exp\big(\norm{\mathfrak m}_{L^1([0,T_1];L^\infty(\R^3))}\big)
 \le \f{e^{1/16}}4+\f{e^{17/16}}{16\pi^2}<\f12.
\end{equation*}
Taking $\zeta=\xi$ in \eqref{eq:seed-linear-displacement-weak-bilinear-form} and
using \eqref{eq:appendix-flow-poincare} to control $K_{\rm eff}\norm{\xi}_{\mathscr H_\rho}^2$ by $\norm{(D+\mathfrak m)\xi}_{\mathscr H_\rho}^2$,
one has
\begin{equation*}
 a_\rho(\xi,\xi)
 \ge\norm{(D+\mathfrak m)\xi}_{\mathscr H_\rho}^2-K_{\rm eff}\norm{\xi}_{\mathscr H_\rho}^2
 \ge\f12\norm{\xi}_{\cV}^2.
\end{equation*}
For $F\in\mathscr H_\rho$, the Cauchy-Schwarz inequality, the boundedness of $\widetilde{\mathbf{H}}$ and \eqref{eq:appendix-flow-poincare} give
\begin{equation*}
 \abs{a_\rho(\xi,\zeta)}\ls_{T_1,\mathfrak m,\widetilde{\mathbf{H}}}\norm{\xi}_{\cV}\norm{\zeta}_{\cV},
 \quad
 \abs{\ell_F(\zeta)}\ls_{T_1,\mathfrak m}\norm F_{\mathscr H_\rho}\norm{\zeta}_{\cV}.
\end{equation*}
By the Lax-Milgram theorem (Lemma~\ref{lem:appendix-lax-milgram}), there exists a unique $\xi=\xi[F]\in\cV$ satisfying $a_\rho(\xi,\zeta)=\ell_F(\zeta)$ for $\zeta\in\cV$, where $F=f_v-\mathbf{\Omega}\nabla\psi$ involves the unknown $\psi$.
In turn, \(\psi\) must be determined from \(u\), which is obtained from \(\xi\). A further argument is therefore needed (see \textbf{Step 5}).

\paragraph{\textbf{Step 4. Verification of \eqref{eq:seed-linear-displacement-step} in the $L^2$ sense.}}
We now justify the calculations in \textbf{Steps 1 and 2}. In the application of the Lax-Milgram theorem to solve \(\xi\) in \textbf{Step 3}, the test vector \(\zeta\) satisfies \(\operatorname{div}(\rho\zeta)=0\). Thus \(\nabla\beta\) drops out of the integral, and the resulting weak formulation tests the equation only against such vectors. It remains to verify that \eqref{eq:seed-linear-displacement-step} holds in the $L^2$ sense.

For the source term $F=f_v-\mathbf{\Omega}\nabla\psi$ in \eqref{eq:seed-linear-displacement-step-equation}, let $\xi=\xi[F]\in\cV$ be the solution obtained in Step~3.
By the definition of $\cV$ and \eqref{eq:appendix-flow-poincare}, one has
$\xi,(D+\mathfrak m)\xi\in\mathscr H_\rho$.
It follows from \eqref{eq:seed-linear-displacement-definition} and the boundedness of $\nabla v$ that
\begin{equation*}
	u=(D+\mathfrak m)\xi-(\nabla v)\xi\in\mathscr H_\rho.
\end{equation*}
Taking $Y=\xi$ in the distributional form of \eqref{eq:seed-linear-mass-divergence} yields, successively,
\begin{equation*}
	\begin{gathered}
		\Div(\rho u)=(D+\Div v)\Div(\rho\xi)=0.
	\end{gathered}
\end{equation*}
As in \eqref{gm-33}, define
\begin{equation}\label{eq:seed-linear-displacement-pressure}
	\beta=\Psi_\rho\bigl[F-(2\nabla v-\mathfrak m \mathbf{I}_3)u\bigr],\quad \beta(t,\cdot)\in \dot H^1(\R^3).
\end{equation}
In view of \eqref{eq:app2-mass-projection-L2} and the boundedness of $\nabla v,\mathfrak m$, one obtains
\begin{equation*}
	\norm{\nabla\beta}_{\mathscr H_\rho}
	\le \norm{F-(2\nabla v-\mathfrak m \mathbf{I}_3)u}_{\mathscr H_\rho}<\infty.
\end{equation*}

Taking $\zeta\in\cV$. Then,
by \eqref{eq:seed-linear-displacement-weak-equation}, $D^*=-D-\mathfrak m$,
the second and third lines of \eqref{eq:seed-linear-displacement-velocity}, we have
\begin{equation*}
	-\int_0^{T_1}\!\!\int_{\R^3}\rho u\cdot(D+\mathfrak m)\zeta\,\dd x\dd t
	=\int_0^{T_1}\!\!\int_{\R^3}\rho\bigl(F-(\nabla v)u\bigr)\cdot\zeta\,\dd x\dd t.
\end{equation*}
Applying Lemma~\ref{lem:app2-velocity-time-trace} with $T=T_1$, $F_0=F$, $F_1=0$ and $\mathbf{B}=\nabla v$ yields $u\in C([0,T_1];L^2(\R^3))$.

Using \eqref{eq:app2-velocity-time-trace-equation} and then substituting \eqref{eq:seed-linear-displacement-pressure}, one obtains
\begin{equation*}
	\begin{aligned}
		Du
		&=(\Id-\nabla\Psi_\rho)\bigl[F-(\nabla v)u\bigr]
		+\nabla\Psi_\rho\bigl[(\nabla v-\mathfrak m \mathbf{I}_3)u\bigr]\\
		&=F-(\nabla v)u-\nabla\Psi_\rho\bigl[F-(2\nabla v-\mathfrak m \mathbf{I}_3)u\bigr]\\
		&=F-(\nabla v)u-\nabla\beta\in\mathscr H_\rho.
	\end{aligned}
\end{equation*}
The second and third lines of \eqref{eq:seed-linear-displacement-velocity} now give the following identity in $\mathscr H_\rho$:
\begin{equation*}
	D((D+\mathfrak m)\xi)+\widetilde{\mathbf{H}}\xi+\nabla\beta
	=Du+(\nabla v)u+\nabla\beta=F.
\end{equation*}
Thus \eqref{eq:seed-linear-displacement-step-equation} holds in $L^2((0,T_1)\times\R^3)$
and \eqref{eq:seed-linear-displacement-step-constraints} follows from $\xi\in\cV$.

\paragraph{\textbf{Step 5. Solving \eqref{eq:seed-linear-acoustic-step} and \eqref{eq:seed-linear-displacement-step} alternately.}}
Fix a background $(v,h)=(v_1^a,h_1^a)+z$ satisfying \eqref{eq:seed-Newton-neighborhood} and a source term $(f_v,f_\rho)$.

\begin{enumerate}
	\item \emph{Solvability of the acoustic equations.}
	It follows from \eqref{eq:seed-approximate-state} and the smallness of the correction in the low order norm that
	\begin{equation*}
		\f13\le1-2h\le3,\quad |v|\le\f23\sqrt{1-2h}.
	\end{equation*}
	Let $n_*>0$ be a fixed smallness constant for the radial envelope.
	In view of \eqref{eq:seed-radial-coefficients}, \eqref{eq:seed-radial-smallness} and the smallness of the correction in the low-order norm,
	one can choose a bounded, nonnegative, nonincreasing function $B:[0,\infty)\to[0,\infty)$ such that
	\begin{equation*}
		\begin{gathered}
			|\p_{t,x}(v,\rho)(t,x)|+|\mathbf{\Omega}(t,x)|+|\mathfrak m(t,x)|\le B(|x|),\\
			\norm B_{L^1(0,\infty)}+T_1^{3/4}\norm B_{L^4(0,\infty)}\le n_*.
		\end{gathered}
	\end{equation*}
	Under these conditions, given $u^{(m)}\in\mathscr H_\rho$,
	one can solve the first two equations in \eqref{eq:seed-linear-acoustic-step} with the zero initial data in the third line
	to obtain $(\psi^{(m)},\Delta_\rho^{(m)})$ with $\nabla\psi^{(m)}\in\mathscr H_\rho$.
	
	\item \emph{Solvability of the displacement equation.}
	Take $F=f_v-\mathbf{\Omega}\nabla\psi^{(m)}\in\mathscr H_\rho$.
	By the solvability established above, \eqref{eq:seed-linear-displacement-step} gives $\xi^{(m+1)}\in\cV$.
\end{enumerate}

This leads to the following iteration.
Set $\xi^{(0)}=0$. Given $\xi^{(m)}$, $u^{(m)}$ is determined from \eqref{eq:seed-linear-displacement-definition}.
With $u^{(m)}$ fixed, solve the first two equations in \eqref{eq:seed-linear-acoustic-step} with the zero initial data in the third line
to obtain $(\psi^{(m)},\Delta_\rho^{(m)})$.
Next set $F=f_v-\mathbf{\Omega}\nabla\psi^{(m)}$ and solve \eqref{eq:seed-linear-displacement-step-equation} under the constraints \eqref{eq:seed-linear-displacement-step-constraints}
to obtain $\xi^{(m+1)}$.
\begin{equation}\label{eq:seed-linear-displacement-iteration}
	\xi^{(m)}
	\xrightarrow{\;\eqref{eq:seed-linear-displacement-definition}\;}
	u^{(m)}
	\xrightarrow{\;\eqref{eq:seed-linear-acoustic-step}\;}
	(\psi^{(m)},\Delta_\rho^{(m)})
	\xrightarrow{\;\eqref{eq:seed-linear-displacement-step}\;}
	\xi^{(m+1)},\quad m\ge0.
\end{equation}
We now compare two applications of the iteration map $\xi_i\mapsto\widetilde\xi_i$ ($i=1,2$).
In the first line of \eqref{eq:seed-linear-acoustic-step}, the source term arising from the difference of the velocities is
$-\Psi_\rho[(2\nabla v-\mathfrak m \mathbf{I}_3)(u_1-u_2)]$.
In \eqref{eq:seed-linear-displacement-step-equation}, the difference of the source terms is
$-\mathbf{\Omega}\nabla(\psi_1-\psi_2)$.

\begin{lemma}\label{lem:seed-displacement-contraction}
	For the two iteration maps $\xi_i\mapsto\widetilde\xi_i$ ($i=1,2$) in \eqref{eq:seed-linear-displacement-iteration}, one has
	\begin{equation}\label{eq:seed-displacement-contraction}
		\|\widetilde\xi_1-\widetilde\xi_2\|_{\cV}
		\le\f12\norm{\xi_1-\xi_2}_{\cV}.
	\end{equation}
\end{lemma}

\begin{proof}
See Appendix~\ref{subsec:appendix-displacement-pressure}.
\end{proof}
The above lemma and the contraction mapping principle give a unique fixed point $\xi$.
Denote by $u$ and $(\psi,\Delta_\rho)$ the fields obtained by starting from $\xi$ and carrying out the first two steps of \eqref{eq:seed-linear-displacement-iteration}.

From the first line of \eqref{eq:seed-linear-acoustic-step} and \eqref{eq:seed-linear-displacement-pressure}, it is easy to check that at the fixed point, $\beta=D\psi+\rho^{-3}\Delta_\rho$ holds.
Moreover, by \eqref{eq:seed-linear-displacement-definition} and $w=u+\nabla\psi$, one has $(D+\mathfrak m)\xi-(\nabla v)\xi+\nabla\psi
=w.$
It is readily verified that \((w,\Delta_\rho)\) satisfies system \eqref{eq:seed-linear-density-mass}.

We now determine the initial data of \((w,\Delta_\rho)\). At the fixed point $\xi$, write \eqref{eq:seed-linear-displacement-definition} along the flow as
\begin{equation*}
	\p_t\bigl(\xi(t,X(t,\cdot))\bigr)
	=\bigl(u+(\nabla v-\mathfrak m \mathbf{I}_3)\xi\bigr)(t,X(t,\cdot)).
\end{equation*}
By Step~4, $u(t,\cdot)$ is continuous in time in the \(L^2_x\) norm and $\xi\circ X\in H^1_0((0,T_1);L^2)$.
Thus the right-hand side of the preceding identity is continuous in $L^2$ and equals $u(0,\cdot)$ at $t=0$.
Integrating along the flow and using the strong continuity of composition with $X(t,\cdot)^{-1}$ yield
\begin{equation*}
	\f{\xi(t,\cdot)-\xi(0,\cdot)}{t}
	=\big[\f{\xi(t,X(t,\cdot))}{t}\big]\circ X(t,\cdot)^{-1}
	\xrightarrow[t\downarrow0]{L^2(\R^3;\R^3)} u(0,\cdot).
\end{equation*}
The zero initial data in the third line of \eqref{eq:seed-linear-acoustic-step} and the identity $w=u+\nabla\psi$ give
that in the sense of $L^2$ time traces,
\begin{equation}\label{eq:seed-initial-gaomu}
	\Delta_\rho(0,\cdot)=0,\quad
	w(0,\cdot)=u(0,\cdot)=\p_t\xi(0,\cdot).
\end{equation}
More precisely, one has
\begin{equation*}
	\begin{gathered}
		\Delta_\rho(t,\cdot)
		\xrightarrow[t\downarrow0]{L^2(\R^3)}0,\quad
		w(t,\cdot),\ u(t,\cdot),\
		\f{\xi(t,\cdot)-\xi(0,\cdot)}{t}
		\xrightarrow[t\downarrow0]{L^2(\R^3;\R^3)}u(0,\cdot).
	\end{gathered}
\end{equation*}
Define
\begin{equation}\label{eq:seed-linear-density-inverse}
	\cG^\rho_{(v,h)}(f_v,f_\rho)
	=(w,\Delta_\rho).
\end{equation}
The pair $(w,\Delta_\rho)$ defined in \eqref{eq:seed-linear-density-inverse} solves \eqref{eq:seed-linear-density-mass} and has the initial $L^2$ traces specified in \eqref{eq:seed-initial-gaomu}.

\begin{lemma}[Estimate for the unweighted right inverse at layer 1]\label{lem:seed-unweighted-right-inverse}
	Assume that $N_1\ge6$, $\Lambda\ge\underline\Lambda(N_1,b_1+6)$ and $L_1$ is sufficiently large.
	There exists $\gamma_{b_1}\ge1$ independent of $N_1,\Lambda$ and $L_1$ such that for every $1\le\mathfrak a<2$
	and every $z\in\mathcal E_{\mathfrak a}^0$ satisfying \eqref{eq:seed-Newton-neighborhood},
	there is a uniform constant $\varkappa_1\ge1$ such that for any $(f_v,f_\rho)\in L^2([0,T_1]\times\R^3)$,
	\begin{subequations}\label{eq:seed-right-inverse-zeroth-order}
		\begin{gather}
			\|\cG^\rho_{(v,h)}(f_v,f_\rho)\|_{C([0,T_1];L^2(\R^3))}
			\le \varkappa_1\norm{(f_v,f_\rho)}_{L^2([0,T_1]\times\R^3)},\label{eq:seed-right-inverse-zeroth-order-estimate}\\
			\varkappa_1\ls\ve_1^{-1/2}L_1^{755},\quad
			\f{\varkappa_1\sqrt{T_1}}{R_1}\ls\ve_1L_1^{506}.\label{eq:seed-right-inverse-zeroth-order-constants}
		\end{gather}
	\end{subequations}
\end{lemma}

\begin{proof}
See Appendix~\ref{subsec:appendix-proof-seed-unweighted-right-inverse}.
\end{proof}

\paragraph{\textbf{Step 6. Introduction of the spatial weight.}}
Set $(\widetilde{w},\widetilde{\Delta_\rho})=\varpi_{R_1}(w,\Delta_\rho)$.
Multiply the first and second equations in \eqref{eq:seed-linear-density-mass} by $\varpi_{R_1}$ and define the commutator term by
\begin{equation}\label{eq:seed-linear-weight-commutator}
 \operatorname{Comm}_{R_1}(\widetilde{w},\widetilde{\Delta_\rho})=
 \binom{(v\cdot\nabla\log\varpi_{R_1})\widetilde{w}
        +\rho^{-3}(\nabla\log\varpi_{R_1})\widetilde{\Delta_\rho}}
       {(v\cdot\nabla\log\varpi_{R_1})\widetilde{\Delta_\rho}
        +\rho(\nabla\log\varpi_{R_1})\cdot\widetilde{w}}.
\end{equation}
Moving $3\mathfrak m\widetilde{\Delta_\rho}$ to the left-hand side gives the weighted equations
\begin{equation}\label{eq:seed-linear-weighted-density}
 \binom{D\widetilde{w}+(\nabla v)\widetilde{w}+\nabla(\rho^{-3}\widetilde{\Delta_\rho})}
       {\p_t\widetilde{\Delta_\rho}+\Div(v\widetilde{\Delta_\rho}+\rho\widetilde{w})
        -3\mathfrak m\widetilde{\Delta_\rho}}
 =\varpi_{R_1}\binom{f_v}{f_\rho}+\operatorname{Comm}_{R_1}(\widetilde{w},\widetilde{\Delta_\rho}).
\end{equation}
To select a solution of \eqref{eq:seed-linear-weighted-density} by means of \eqref{eq:seed-linear-density-inverse}, solve the fixed point equation
\begin{equation}\label{eq:seed-linear-weighted-inverse-construction}
 (\widetilde{w},\widetilde{\Delta_\rho})
 =\cG^\rho_{(v,h)}\big(
 \varpi_{R_1}(f_v,f_\rho)+\operatorname{Comm}_{R_1}(\widetilde{w},\widetilde{\Delta_\rho})\big).
\end{equation}

By $\nabla\log\varpi_{R_1}=\f{5x}{4(R_1^2+|x|^2)}$ and the uniform upper bounds for $v,\rho$ and $\rho^{-1}$,
the coefficients of both components in \eqref{eq:seed-linear-weight-commutator} are $O(R_1^{-1})$.
For each source $(f_v,f_\rho)$, the contraction estimate \eqref{eq:seed-displacement-contraction} gives a unique fixed point of the map in \eqref{eq:seed-linear-displacement-iteration}.
By superposition and uniqueness, the unweighted right inverse $\cG^\rho_{(v,h)}$ is linear in $(f_v,f_\rho)$.
It follows from \eqref{eq:seed-right-inverse-zeroth-order-estimate} that
\begin{equation}\label{gaomu-1}
 \begin{aligned}
\|\cG^\rho_{(v,h)}
       \big(\operatorname{Comm}_{R_1}(\widetilde{w},\widetilde{\Delta_\rho})\big)\|
       _{C([0,T_1];L^2(\R^3))}
 &\le \varkappa_1\|\operatorname{Comm}_{R_1}(\widetilde{w},\widetilde{\Delta_\rho})\|
       _{L^2([0,T_1]\times\R^3)}\\
 &\ls \f{\varkappa_1\sqrt{T_1}}{R_1}
       \|(\widetilde{w},\widetilde{\Delta_\rho})\|_{C([0,T_1];L^2(\R^3))}.
 \end{aligned}
\end{equation}
Taking the difference of the right-hand sides of \eqref{eq:seed-linear-weighted-inverse-construction} and using the linearity of $\cG^\rho_{(v,h)}$ and of the commutator term, one obtains an analogous estimate in the same way.

In view of \eqref{eq:seed-right-inverse-zeroth-order-constants} and \eqref{eq:physical-seed-parameter-choice-scales},
the coefficient in the last line of \eqref{gaomu-1} is controlled by $\ve_1L_1^{506}=L_1^{506-\Lambda(s+10+s/\eta)}$.
Increasing $L_1$ so that the contraction factor is at most $1/2$.
Given $\varpi_{R_1}(f_v,f_\rho)\in L^2([0,T_1]\times\R^3;\R^4)$,
the estimate \eqref{eq:seed-right-inverse-zeroth-order-estimate} controls the fixed source term in \eqref{eq:seed-linear-weighted-inverse-construction}.
By the contraction mapping theorem, \eqref{eq:seed-linear-weighted-inverse-construction} has a unique fixed point $ (\widetilde{w},\widetilde{\Delta_\rho})$ in $C([0,T_1];L^2(\R^3))$ and
\begin{equation*}
 \|(\widetilde{w},\widetilde{\Delta_\rho})\|_{C([0,T_1];L^2(\R^3))}
 \le 2\varkappa_1\norm{\varpi_{R_1}(f_v,f_\rho)}_{L^2([0,T_1]\times\R^3)}.
\end{equation*}

\paragraph{\textbf{Step 7. Definition of the weighted right inverse.}}
For the above fixed point, use $\Delta_\rho=\rho^3\sigma$ to define
\begin{equation}\label{eq:seed-linear-inverse-definition}
 \cG_1(z)f=(w,\sigma)
 =\varpi_{R_1}^{-1}(\widetilde{w},\rho^{-3}\widetilde{\Delta_\rho}).
\end{equation}
Using \eqref{eq:seed-linear-weight-commutator} and the product rule, one can recover \eqref{eq:seed-linear-density-mass} from \eqref{eq:seed-linear-weighted-density}.
Substituting $\sigma=\rho^{-3}\Delta_\rho$ then gives \eqref{eq:seed-linear-enthalpy-equations} in the sense of distributions.
Uniqueness of the solution of \eqref{eq:seed-linear-weighted-inverse-construction} and linearity of the unweighted right inverse imply that $\cG_1(z)$ is linear in $f$.
For $f\in\mathcal F_{\mathfrak a}^0$, the parity of the background, the evenness of $\varpi_{R_1}$ and the uniqueness of both fixed points imply that
$w$ is odd and $\sigma$ is even. By \eqref{eq:seed-initial-gaomu} and \eqref{eq:seed-linear-inverse-definition}, one has $\sigma(0,x)=0$.

\begin{lemma}[Estimate for the right inverse of the linearized equations at layer 1]\label{lem:seed-uniform-Newton-neighborhood}
 Under the conditions on the parameters in Lemma~\ref{lem:seed-unweighted-right-inverse},
 there exist constants $\gamma_{b_1}$ and $C_{b_1}^{\rm lin}\ge1$ independent of $N_1,\Lambda$ and $L_1$,
 where $\gamma_{b_1}$ may be increased from the value used in the preceding zero-th order estimate.
 For every $1\le\mathfrak a<2$ and every $z\in\mathcal E_{\mathfrak a}^0$ satisfying \eqref{eq:seed-Newton-neighborhood},
 the right inverse $\cG_1(z)$ defined by \eqref{eq:seed-linear-inverse-definition} has the following properties for every
 $0<\delta\le2-\mathfrak a$ and $f\in\mathcal F_{\mathfrak a}^0$,
 \begin{equation}\label{eq:seed-uniform-linear-inverse}
  \begin{gathered}
   \cN'(v,h)\cG_1(z)f=f,\quad \cG_1(z)f\in\mathcal E_{\mathfrak a+\delta}^0,\\
   \norm{\cG_1(z)f}_{\mathcal E_{\mathfrak a+\delta}}
   \le e^{C_{b_1}^{\rm lin}G_1\delta^{-15}}\norm f_{\mathcal F_{\mathfrak a}}.
  \end{gathered}
 \end{equation}
\end{lemma}

\begin{proof}
See Appendix~\ref{subsec:appendix-proof-seed-uniform-Newton-neighborhood}.
\end{proof}

\subsection{Correction of the approximate solution by Newton iteration}\label{subsec:physical-newton}

On $[0,T_1]$, set $\Phi_1(z)=\cN\big((v_1^a,h_1^a)+z\big)$.
We apply Lemma~\ref{lem:prelim-direct-newton} to solve $\Phi_1(z)=0$ in $\mathcal E_{\mathfrak a}^0$. For the exact solution obtained,
the velocity remains odd, the enthalpy remains even and the initial enthalpy equals $h_1^a(0)$.

Throughout this subsection, we retain $(v,h)=(v_1^a,h_1^a)+z$ and the parameters of the function spaces in \eqref{eq:physical-seed-parameter-choice-spaces}.
We next verify the hypotheses of Lemma~\ref{lem:prelim-direct-newton} one by one and finally determine $N_1$ and $\Lambda$.

\paragraph{(i) Residual map.}
For any given integer $b\ge b_1+6$, it follows from \eqref{eq:seed-allorder-background} and the definition of $\mathcal E_1$ that $(v_1^a,h_1^a)\in E_{b+1}$.

Take $z\in E_{b+1}^0$ and set $(v,h)=(v_1^a,h_1^a)+z$. By parity,
\begin{equation*}
	\begin{aligned}
		&\p_t v,\quad v\cdot\nabla v,\quad \nabla h
		&&\text{are odd in $x$},\\
		&\p_t h,\quad v\cdot\nabla h,\quad (1-2h)\Div v
		&&\text{are even in $x$}.
	\end{aligned}
\end{equation*}
Thus the vector component of $\Phi_1(z)$ is odd and the scalar component is even.
By the definition of $\Phi_1(z)$, \eqref{eq:physical-residual-map} and the Sobolev product estimate,
for any $z,\widetilde z\in E_{b+1}^0$ one has
\begin{equation*}
	\begin{aligned}
		\norm{\Phi_1(z)-\Phi_1(\widetilde z)}_{F_b}
		\ls_{b,\lambda_1,R_1}
		\bigl(1+\norm{(v_1^a,h_1^a)}_{E_{b+1}}
		+\norm z_{E_{b+1}}+\norm{\widetilde z}_{E_{b+1}}\bigr)
		\norm{z-\widetilde z}_{E_{b+1}}.
	\end{aligned}
\end{equation*}
Hence $\Phi_1:E_{b+1}^0\to F_b^0$ is continuous.

Next, take an increment $w=(u,\sigma)\in E_{b+1}^0$. The identity \eqref{eq:common-quadratic-identity} gives
\begin{equation}\label{eq:seed-newton-detailed-residual-identity}
	\Phi_1(z+w)=\Phi_1(z)+\Phi_1'(z)w+\cB(w,w).
\end{equation}

\paragraph{(ii) Right inverse.}
By the definition of $\Phi_1$, one has $\Phi_1'(z)=\cN'((v_1^a,h_1^a)+z)$.
Thus $\cG_1(z)$ constructed in the preceding subsection is a right inverse of $\Phi_1'(z)$.
Set $\gamma_{\rm ball}=\gamma_{b_1}$. Then
\eqref{eq:seed-Newton-neighborhood} coincides with \eqref{eq:direct-newton-neighborhood}.
The estimate \eqref{eq:seed-uniform-linear-inverse} gives the right inverse identity and the norm bound required in condition~(ii) of Lemma~\ref{lem:prelim-direct-newton}.

\paragraph{(iii) Quadratic remainder.}
It follows from \eqref{eq:seed-newton-detailed-residual-identity} that $\f12\Phi_1''(0)(w,w)=\cB(w,w)$. For $w\in\mathcal E_{\mathfrak a}^0$,
\eqref{eq:physical-bilinear} shows that the vector component of $\cB(w,w)$ is odd and its scalar component is even.

\begin{lemma}[Estimate for the quadratic remainder]\label{lem:physical-allorder-quadratic}
 In the function spaces of Section~\ref{subsec:common-function-spaces}, assume $b^*\ge6$.
 There exists a constant $C_{b^*}^{\rm quad}\ge1$ depending only on $b^*$ such that for
 $1\le\mathfrak a<2$, $0<\delta\le2-\mathfrak a$ and $w\in\mathcal E_{\mathfrak a}^0$, one has
 \begin{equation}\label{eq:seed-uniform-quadratic-remainder}
  \cB(w,w)\in\mathcal F_{\mathfrak a+\delta}^0,\quad
  \norm{\cB(w,w)}_{\mathcal F_{\mathfrak a+\delta}}
  \le e^{C_{b^*}^{\rm quad}G\delta^{-15}}\norm w_{\mathcal E_{\mathfrak a}}^2.
 \end{equation}
\end{lemma}

\begin{proof}
See Appendix~\ref{subsec:appendix-proof-physical-allorder-quadratic}.
\end{proof}

\paragraph{(iv) Initial residual.}

\begin{lemma}[Initial residual]\label{lem:seed-allorder-residual}
 Assume that $N_1\ge6$, $\Lambda\ge\underline\Lambda(N_1,b_1+6)$ and $L_1$ is sufficiently large.
 Then
 \begin{equation}\label{eq:seed-allorder-Newton-data}
  \lambda_1^{N_1}\norm{\Phi_1(0)}_{\mathcal F_1}\le e^{G_1},
  \quad \Phi_1(0)\in\mathcal F_1^0.
 \end{equation}
\end{lemma}

\begin{proof}
See Appendix~\ref{subsec:appendix-proof-seed-allorder-residual}.
\end{proof}

\paragraph{Application of Newton iteration and choice of the truncation order.}
In \eqref{eq:seed-uniform-quadratic-remainder}, take $(T,\lambda,R,b^*,G)=(T_1,\lambda_1,R_1,b_1+6,G_1)$.
In view of \eqref{eq:seed-uniform-linear-inverse}, \eqref{eq:seed-uniform-quadratic-remainder}
and \eqref{eq:seed-allorder-Newton-data}, making the following choices in Lemma~\ref{lem:prelim-direct-newton}.
\begin{equation*}
 C=\max(C_{b_1}^{\rm lin},C_{b_1+6}^{\rm quad}),\quad
 B=1,\quad \gamma_{\rm ball}=\gamma_{b_1},\quad
 \mathcal K=N_1\log\lambda_1.
\end{equation*}
Denote the corresponding $C_{\rm Newt}$ by $K_{b_1}$. Note that Lemma~\ref{lem:prelim-direct-newton} requires
\begin{equation}\label{eq:seed-Newton-threshold}
 N_1\log\lambda_1\ge(K_{b_1}+\gamma_{b_1}+1)G_1.
\end{equation}
By \eqref{eq:physical-seed-parameter-choice}, when $\log\lambda_1\ge1$ one has
\begin{equation}\label{eq:seed-newton-fixed-order-choice}
 \begin{gathered}
  G_1\le(s+12+s/\eta)\log\lambda_1.
 \end{gathered}
\end{equation}
Choosing $D_{b_1}\in\N_0$ such that $D_{b_1}>b_1+6+(s+12+s/\eta)K_{b_1}$, and then making the following choices in succession
\begin{subequations}\label{eq:seed-Newton-final-choices}
 \begin{gather}
  N_1=\max\big\{6,\ \lceil(K_{b_1}+\gamma_{b_1}+1)(s+12+s/\eta)\rceil,\
   D_{b_1}+\lceil4(s+10+s/\eta)\rceil+2\big\},\label{eq:seed-Newton-final-choices-order}\\
  \underline\Lambda=\underline\Lambda(N_1,b_1+6),\quad \Lambda=\underline\Lambda .\label{eq:seed-Newton-final-choices-frequency}
 \end{gather}
\end{subequations}
Finally, increasing $L_1$ to meet the lower bounds required at this layer.
Combining \eqref{eq:seed-Newton-final-choices} and \eqref{eq:seed-newton-fixed-order-choice} yields \eqref{eq:seed-Newton-threshold}.
The third term in \eqref{eq:seed-Newton-final-choices-order} gives
\begin{equation*}
 R_1\lambda_1^{-N_1+D_{b_1}}\le\ve_1^2\lambda_1^{-1}.
\end{equation*}

\begin{lemma}[Correction of the approximate solution at layer 1]\label{lem:physical-correction}
 With the parameters chosen as in \eqref{eq:seed-Newton-final-choices}, the iteration
 \begin{equation}\label{eq:physical-newton-iteration}
  z_{1,0}=0,\quad \Delta z_k=-\cG_1(z_{1,k})\Phi_1(z_{1,k}),\quad
  z_{1,k+1}=z_{1,k}+\Delta z_k,\quad k\ge0
 \end{equation}
 converges to $z_1=\sum_{k\ge0}\Delta z_k\in\mathcal E_{\mathfrak a_\infty}^0$, and
 \begin{equation}\label{eq:seed-newton-allorder-correction}
  \norm{z_1}_{\mathcal E_{\mathfrak a_\infty}}
  \le\sum_{k\ge0}\norm{\Delta z_k}_{\mathcal E_{\mathfrak a_k+\delta_k}}
  \le\lambda_1^{-N_1}e^{K_{b_1}G_1}.
 \end{equation}
 The exact solution at layer 1 satisfies
 \begin{subequations}\label{eq:physical-exact-correction}
  \begin{gather}
   (v_1,h_1)=(v_1^a,h_1^a)+z_1,\label{eq:physical-exact-correction-definition}\\
   \cN(v_1,h_1)=0,\quad (z_1)_h(0,x)=0,\label{eq:physical-exact-correction-equations}\\
   \max_{0\le r\le2}\big(
    \norm{\varpi_{R_1}\p_t^rz_1}_{C([0,T_1];H^{b_1}(\R^3))}
    +\sum_{|\alpha|\le b_1}
     \norm{\varpi_{R_1}\nabla^\alpha\p_t^rz_1}_{C([0,T_1];L^\infty(\R^3))}
   \big)
   \le\lambda_1^{-N_1+D_{b_1}} .\label{eq:physical-exact-correction-estimate}
  \end{gather}
 \end{subequations}
\end{lemma}

\begin{proof}
 Formula \eqref{eq:direct-newton-iteration} in Lemma~\ref{lem:prelim-direct-newton} gives \eqref{eq:physical-newton-iteration}. In \eqref{eq:direct-newton-conclusion},
 the identity $\Phi(z)=0$ and the last inequality give $\cN(v_1,h_1)=0$
 and \eqref{eq:seed-newton-allorder-correction}, respectively.
Due to $z_1\in E_{b_1+6}^0$, one has $(z_1)_h(0,x)=0$,
 which proves \eqref{eq:physical-exact-correction-equations}.

 For $0\le r\le2$, taking in \eqref{eq:app2-scaled-embedding-product}
 with $b=b_1+6-r>|\alpha|+\frac32$ ($|\alpha|\le b_1$).
 Applying \eqref{eq:seed-frequency-Sobolev-norm}, \eqref{eq:seed-correction-scale-norms-solution} and \eqref{eq:seed-allorder-norms} then yields
 \begin{equation}\label{eq:appendix-seed-correction-weighted-norm}
 	\begin{aligned}
 		&\max_{0\le r\le2}\big(
 		\norm{\varpi_{R_1}\p_t^rz_1}_{C_tH_x^{b_1}}
 		+\sum_{|\alpha|\le b_1}
 		\norm{\varpi_{R_1}\nabla^\alpha\p_t^rz_1}_{C_tL^\infty_x}
 		\big)\\
 		&\le C_{b_1}\max_{0\le r\le2}
 		\big(\lambda_1^{b_1}+\sum_{|\alpha|\le b_1}\lambda_1^{|\alpha|+\frac32}\big)
 		\norm{\varpi_{R_1}\p_t^rz_1}_{C_tH_{\lambda_1}^{b_1+6-r}}\\
 		&\le C_{b_1}\lambda_1^{b_1+\frac72}\norm{z_1}_{E_{b_1+6}}
 		\le C_{b_1}\lambda_1^{b_1+6}\norm{z_1}_{\mathcal E_{\mathfrak a_\infty}} .
 	\end{aligned}
 \end{equation}
 In view of $D_{b_1}>b_1+6+(s+12+s/\eta)K_{b_1}$, one can increase $L_1$ so that
 $C_{b_1}\le\lambda_1^{D_{b_1}-b_1-6-(s+12+s/\eta)K_{b_1}}$.
 It now follows from \eqref{eq:seed-newton-allorder-correction} and \eqref{eq:seed-newton-fixed-order-choice} that
 \begin{equation*}
 	\begin{aligned}
 		C_{b_1}\lambda_1^{b_1+6}\norm{z_1}_{\mathcal E_{\mathfrak a_\infty}}
 		&\le C_{b_1}\lambda_1^{-N_1+b_1+6}e^{K_{b_1}G_1}\\
 		&\le C_{b_1}\lambda_1^{-N_1+b_1+6+(s+12+s/\eta)K_{b_1}}
 		\le\lambda_1^{-N_1+D_{b_1}} .
 	\end{aligned}
 \end{equation*}
 This, together with \eqref{eq:appendix-seed-correction-weighted-norm}, proves \eqref{eq:physical-exact-correction-estimate}.
\end{proof}

By $(v_1,h_1)=(v_1^a,h_1^a)+z_1$ and $z_1\in\mathcal E_{\mathfrak a_\infty}^0$, one has
\begin{equation*}
 v_1(t,-x)=-v_1(t,x),\quad h_1(t,-x)=h_1(t,x),\quad
 v_1(0,x)-v_1^a(0,x)=\sum_{k\ge0}(\Delta z_k)_v(0,x).
\end{equation*}
Successive recovery of the time derivatives of $v_1,h_1$ from system \eqref{eq:physical-vh}
shows that $(v_1,h_1)$ is smooth on $[0,T_1]\times\R^3$.

\subsection{Properties of the exact solution at layer 1}\label{subsec:physical-seed-properties}

Fix $N_1,\Lambda$ as in \eqref{eq:seed-Newton-final-choices}. From now on, only $L_1$ will be increased.
The remaining parameters are determined by \eqref{eq:physical-seed-parameter-choice} and
\eqref{eq:seed-Newton-threshold} is satisfied.

Substituting \eqref{eq:approx-1} into $(v_1,h_1)=(v_1^a,h_1^a)+z_1$
and setting $t=0$. Then by \eqref{eq:physical-leading-initial} and \eqref{eq:physical-exact-correction-equations}, one obtains
\begin{subequations}\label{eq:physical-first-exact-data}
 \begin{gather}
 (v_1,h_1)(0,x)
 =(v_0,h_0)(0,x)
 +\sum_{n=1}^{N_1}\lambda_1^{-n}V_{n,1}(0,x,\lambda_1x_1)+z_1(0,x),\label{eq:physical-first-exact-data-expansion}\\
 V_{1,1}(0,x,\theta)
 =\big(\ve_1L_1^{-10}\chi_{\rm osc}(L_1^{1000}x)e_2f_{\nu_1}(\theta),0\big),
 \quad (z_1)_h(0,x)=0.\label{eq:physical-first-exact-data-profile}
 \end{gather}
\end{subequations}
Note that the oscillatory term in \eqref{eq:physical-seed-leading} is the velocity component of the term with $n=1$ in the sum in \eqref{eq:physical-first-exact-data-expansion}.

Let $X_1$ be the flow map of $v_1$ and define the density of the exact solution at layer 1 by $\rho_1=(1-2h_1)^{-1/2}$.

\begin{lemma}[State of the exact solution at layer 1 and its structure at the origin]\label{lem:physical-seed}
With the above choice of parameters, the solution $(v_1,h_1)$ defined by \eqref{eq:physical-exact-correction} exists and is smooth on $[0,T_1]\times\R^3$, where $T_1=T_0$.
\begin{equation}\label{eq:physical-seed-parity}
 \begin{gathered}
 v_1(t,-x)=-v_1(t,x),\quad h_1(t,-x)=h_1(t,x),\\
 X_1(t,0)=0,\quad \phi_1(t,0)=\p_t\phi_1(t,0)=0,
 \quad 0\le t\le T_1.
 \end{gathered}
\end{equation}
On $[0,T_1]\times\R^3$, the initial data and the solution itself satisfy
\begin{subequations}\label{eq:physical-seed-state}
 \begin{gather}
 \norm{v_1(0)}_{H^s(\R^3)}+\norm{h_1(0)}_{H^s(\R^3)}
 \ls_{s,\eta}\ve_1\lambda_1^s+\ve_1^2,\label{eq:physical-seed-state-initial}\\	
 \norm{v_1}_{L^\infty([0,T_1]\times\R^3)}\ls\ve_1,\quad
 \norm{h_1}_{L^\infty([0,T_1]\times\R^3)}\ls\ve_1^2,\label{eq:physical-seed-state-size}\\
 \f12\le\rho_1(t,x)\le2,\quad
 |v_1(t,x)|\le\f12\sqrt{1-2h_1(t,x)}.\label{eq:physical-seed-state-density-speed}
 \end{gather}
\end{subequations}
At $x=0$, define an orthonormal frame and a shear coefficient by
\begin{equation}\label{eq:physical-seed-frame}
 \begin{gathered}
 p_1^{\rm fr}(t)=\f{(\nabla\phi_1)(t,0)}{|(\nabla\phi_1)(t,0)|},\quad
 q_1^{\rm fr}(t)=\f{\vec a_1(t,0)}{|\vec a_1(t,0)|},\quad
 n_1^{\rm fr}=p_1^{\rm fr}\times q_1^{\rm fr},\\
 \mathfrak s_1(t)=\f{|\vec a_1(t,0)|\,|(\nabla\phi_1)(t,0)|}{\nu_1},\\
 p_1^{\rm fr}(0)=e_1,\quad q_1^{\rm fr}(0)=e_2,\quad
 \mathfrak s_1(0)=\ve_1L_1^{1000}.
 \end{gathered}
\end{equation}
The gradient at the origin satisfies
\begin{equation}\label{eq:physical-seed-center}
 \nabla v_1(t,0)=\nabla v_0(t,0)
 +\mathfrak s_1(t)q_1^{\rm fr}(t)(p_1^{\rm fr}(t))^{\mathsf T}+\mathbf{E}_1(t),
 \quad 0\le t\le T_1,
\end{equation}
where the error matrix satisfies
\begin{equation}\label{eq:physical-seed-error}
 \begin{gathered}
 \sup_{0\le t\le T_1}|\mathbf{E}_1(t)|\le\ve_1\lambda_1^{-1/4},\\
 \sup_{0\le t\le T_1}|\p_t\mathbf{E}_1(t)|\le\ve_1^2\lambda_1^{-1/4}.
 \end{gathered}
\end{equation}
The frame and the shear coefficient satisfy
\begin{equation}\label{eq:physical-seed-frame-evolution}
 \begin{gathered}
 \dot p_1^{\rm fr}=-(\nabla v_0)(t,0)^{\mathsf T}p_1^{\rm fr}
 +\big(p_1^{\rm fr}\cdot(\nabla v_0)(t,0)p_1^{\rm fr}\big)p_1^{\rm fr},\\
 \dot q_1^{\rm fr}=-(\nabla v_0)(t,0)q_1^{\rm fr}
 +2\big(p_1^{\rm fr}\cdot(\nabla v_0)(t,0)q_1^{\rm fr}\big)p_1^{\rm fr}
 +\big(q_1^{\rm fr}\cdot(\nabla v_0)(t,0)q_1^{\rm fr}\big)q_1^{\rm fr},\\
 \f{\dot{\mathfrak s}_1}{\mathfrak s_1}
 =-p_1^{\rm fr}\cdot(\nabla v_0)(t,0)p_1^{\rm fr}
 -q_1^{\rm fr}\cdot(\nabla v_0)(t,0)q_1^{\rm fr}.
 \end{gathered}
\end{equation}
\end{lemma}

\begin{proof}
See Appendix~\ref{subsec:appendix-proof-physical-seed}.
\end{proof}

\begin{lemma}[Radial estimates and flow map of the exact solution at layer 1]
\label{lem:physical-seed-flow-properties}
There exists a nonnegative, bounded, nonincreasing radial function $B_1:[0,\infty)\to[0,\infty)$ such that
\begin{equation}\label{eq:physical-seed-exact-radial}
 \begin{gathered}
 |\p_{t,x}(v_1,\rho_1)(t,x)|
 +|\nabla v_1(t,x)-(\nabla v_1(t,x))^{\mathsf T}|
 \le B_1(|x|),\\
 \norm{B_1}_{L^1(0,\infty)}+T_1^{3/4}\norm{B_1}_{L^4(0,\infty)}
 \ls\ve_1+L_1^{-498}+\ve_1^{1/4}L_1^{753/2}
 +\ve_1^2\lambda_1^{-1}\le n_*/4.
 \end{gathered}
\end{equation}
Moreover,
\begin{subequations}\label{eq:physical-seed-exact-curvature-flow}
 \begin{gather}
 T_1^2\max\big\{0,\sup_{(t,x)\in[0,T_1]\times\R^3}
 \lambda_{\max}(\nabla^2h_1(t,x))\big\}\ls L_1^{-996},\label{eq:physical-seed-exact-curvature-flow-curvature}\\
 \sup_{0\le t\le T_1}
 \big(\norm{\nabla_yX_1(t)}_{L^\infty(\R^3)}
 +\norm{(\nabla_yX_1(t))^{-1}}_{L^\infty(\R^3)}\big)
 \ls L_1^C,\label{eq:physical-seed-exact-curvature-flow-flow}\\
 \norm{\nabla v_1}_{L^\infty([0,T_1]\times\R^3)}
 \ls\ve_1L_1^{1000}.\label{eq:physical-seed-exact-curvature-flow-gradient}
 \end{gather}
\end{subequations}
The constant $C$ is independent of $L_1,\lambda_1$ and $\ve_1$.
For each $t\in[0,T_1]$, $X_1(t,\cdot)$ is a smooth diffeomorphism of $\R^3$.

There exist constants $H_{{\rm der},1},K_{{\rm der},1}\ge1$ and $\Gamma_{{\rm der},1}\ge0$ such that
$
 \Gamma_{{\rm der},1}+\log H_{{\rm der},1}+\log K_{{\rm der},1}
 \ls_{s,\eta}\log L_1.
$
For every integer $m\ge0$ and every field
$
 f\in\{v_1,h_1,X_1-\mathrm{id},X_1^{-1}-\mathrm{id},
 \nabla X_1-\mathbf{I}_3,(\nabla X_1)^{-1}-\mathbf{I}_3\},
$
one has
\begin{equation}\label{eq:physical-seed-exact-derivative-class}
\begin{aligned}
 \max_{0\le r\le2}\sup_{0\le t\le T_1}
 \norm{\varpi_{R_1}\nabla^m\p_t^r f(t)}_{L^2(\R^3)\cap L^\infty(\R^3)}
 \le H_{{\rm der},1}K_{{\rm der},1}^m(m!)^2
 e^{\Gamma_{{\rm der},1}m^{16}}.
\end{aligned}
\end{equation}
\end{lemma}

\begin{proof}
See Appendix~\ref{subsec:appendix-proof-physical-seed-flow-properties}.
\end{proof}

\section{Layer \texorpdfstring{$j$}{j} of the iterative construction of a blowup solution}\label{sec:physical-one-step}

Fix $N_1$ and $\Lambda$ as in \eqref{eq:seed-Newton-final-choices}.
The remaining parameters at layer~1 are given by \eqref{eq:physical-seed-parameter-choice}. In what follows, only $L_1$ will be increased.
Set $t_1=0$ and take
\begin{equation}\label{eq:physical-layer-lengths}
 L_2=L_1,\quad L_{j+1}=L_j^2,\quad j\ge2 .
\end{equation}
The oscillation parameters at layer $j$ ($j\ge2$) are
\begin{equation}\label{eq:physical-outer-scales}
 \nu_j=\exp(-8L_j^{1/4}),\quad \lambda_j=\exp(L_j^{3/8}).
\end{equation}
In this section, when  the approximation of order $N_j$ is constructed by an asymptotic expansion and the right inverse is given, we initially treat $\lambda_j$ as an independent variable.
Below, $C_j$ may depend on the preceding solution and on the parameters already fixed at the current layer, but is independent of $\lambda_j$ when the latter is treated as an independent parameter.

\subsection{Induction hypotheses}\label{subsec:physical-layer-induction}

Fix $j\ge2$ and suppose that the exact solutions at layers~0 through $j-1$ have been constructed. For the properties of the solution at layer~0, see Lemma~\ref{lem:physical-base}.
We shall close the induction in Section~\ref{subsec:physical-layer-exact-properties}.

\begin{assumption2}
\begin{enumerate}[label=\textup{(\roman*)},leftmargin=*]
\item \emph{State and flow map.}
For $1\le i<j$, the solution $(v_i,h_i)$ is smooth on $[0,T_i]\times\R^3$.
Write $\rho_i=(1-2h_i)^{-1/2}$ and let $X_i$ be the flow map of $v_i$.
For every $t\in[0,T_i]$, $X_i(t,\cdot)$ is a smooth diffeomorphism of $\R^3$, and
\begin{equation}\label{eq:physical-induction-state}
 \begin{gathered}
 v_i(t,-x)=-v_i(t,x),\quad h_i(t,-x)=h_i(t,x),\quad X_i(t,0)=0,\\
 \f12\le\rho_i(t,x)\le2,\quad |v_i(t,x)|\le\f23\sqrt{1-2h_i(t,x)},\\
 \norm{v_i}_{L^\infty([0,T_i]\times\R^3)}\ls\ve_1,\quad
 \norm{h_i}_{L^\infty([0,T_i]\times\R^3)}\ls\ve_1^2 .
 \end{gathered}
\end{equation}

\item \emph{Shear and frame at the origin.}
For $1\le i<j$ and $t\in[0,T_i]$, the frame, shear coefficient and error matrix satisfy
\begin{equation}\label{eq:physical-induction-center}
 \begin{gathered}
 |p_i^{\rm fr}(t)|=|q_i^{\rm fr}(t)|=1,\quad
 p_i^{\rm fr}(t)\cdot q_i^{\rm fr}(t)=0,\quad n_i^{\rm fr}(t)=p_i^{\rm fr}(t)\times q_i^{\rm fr}(t),\\
 \nabla v_i(t,0)=\nabla v_{i-1}(t,0)+\mathfrak s_i(t)q_i^{\rm fr}(t)(p_i^{\rm fr}(t))^{\mathsf T}+\mathbf{E}_i(t),\quad
 \sup_{0\le t\le T_i}|\mathbf{E}_i(t)|\le\ve_1\lambda_i^{-1/4},\\
 p_1^{\rm fr}(0)=e_1,\quad q_1^{\rm fr}(0)=e_2,\quad
 \mathfrak s_1(0)=\ve_1L_1^{1000},\quad
 \mathfrak s_i(t_i)=\ve_1e^{L_i^{1/4}}\quad(2\le i<j),
 \end{gathered}
\end{equation}
where $\mathfrak s_i(t)>0$. The frame and shear satisfy
\begin{equation}\label{eq:physical-induction-frame-evolution}
 \begin{aligned}
 \dot p_i^{\rm fr}
 &=-(\nabla v_{i-1})(t,0)^{\mathsf T}p_i^{\rm fr}
   +\big(p_i^{\rm fr}\cdot(\nabla v_{i-1})(t,0)p_i^{\rm fr}\big)p_i^{\rm fr},\\
 \dot q_i^{\rm fr}
 &=-(\nabla v_{i-1})(t,0)q_i^{\rm fr}
   +2\big(p_i^{\rm fr}\cdot(\nabla v_{i-1})(t,0)q_i^{\rm fr}\big)p_i^{\rm fr}\\
 &\quad+\big(q_i^{\rm fr}\cdot(\nabla v_{i-1})(t,0)q_i^{\rm fr}\big)q_i^{\rm fr},\\
 \f{\dot{\mathfrak s}_i}{\mathfrak s_i}
 &=-p_i^{\rm fr}\cdot(\nabla v_{i-1})(t,0)p_i^{\rm fr}
   -q_i^{\rm fr}\cdot(\nabla v_{i-1})(t,0)q_i^{\rm fr}.
 \end{aligned}
\end{equation}

\item \emph{Coupling coefficients and compression at the target time.}
Once the construction at layer $i$ ($i\ge1$) is completed, one can use the related frame at $t_i$ to define the coupling coefficients for the next layer by
\begin{equation}\label{eq:physical-a-beta}
	\begin{gathered}
		\alpha_{i+1}
		=\bigl[p_i^{\rm fr}\cdot(\nabla v_{i-1})(\cdot,0)
		q_i^{\rm fr}\bigr](t_i),\quad
		\beta_{i+1}
		=\f1{\alpha_{i+1}}{\bigl[n_i^{\rm fr}\cdot(\nabla v_{i-1})(\cdot,0)
			q_i^{\rm fr}\bigr](t_i)}.
	\end{gathered}
\end{equation}
The induction hypothesis is
\begin{equation}\label{eq:physical-induction-coupling}
	\f{\ve_1}{2}\le\alpha_{i+1}\le2\ve_1,\quad
	\f12\le\beta_{i+1}L_i^2\le2\quad(1\le i<j).
\end{equation}
For $2\le i<j$, one has
\begin{equation}\label{eq:physical-induction-activation}
 \begin{gathered}
 (p_i^{\rm fr}(t_i))^{\mathsf T}
 \big[\nabla v_{i-1}(t_i,0)+\mathbf{E}_i(t_i)\big]p_i^{\rm fr}(t_i)<0,\\
 |\nabla v_{i-1}(t_i,0)+\mathbf{E}_i(t_i)|\le\f{\ve_1e^{L_i^{1/4}}}{L_i},
 \quad t_i^{-1}\le\ve_1e^{L_i^{1/4}} .
 \end{gathered}
\end{equation}

\item \emph{Smallness of the radial envelope.}
For $1\le i<j$, there exists a nonnegative, bounded, nonincreasing radial envelope $B_i:[0,\infty)\to[0,\infty)$ such that
\begin{subequations}\label{eq:physical-induction-radial}
 \begin{gather}
 |\p_{t,x}(v_i,\rho_i)(t,x)|+|\nabla v_i(t,x)-(\nabla v_i(t,x))^{\mathsf T}|
 \le B_i(|x|),\quad (t,x)\in[0,T_i]\times\R^3,\label{eq:physical-induction-radial-pointwise}\\
 \norm{B_i}_{L^1(0,\infty)}+T_1^{3/4}\norm{B_i}_{L^4(0,\infty)}\le\f{n_*}{2},
 \quad
 \norm{B_1}_{L^1(0,\infty)}+T_1^{3/4}\norm{B_1}_{L^4(0,\infty)}\le\f{n_*}{4}.\label{eq:physical-induction-radial-smallness}
 \end{gather}
\end{subequations}
For $2\le i<j$, there exists a nonnegative, nonincreasing radial envelope $B_i^\Delta:[0,\infty)\to[0,\infty)$ for the increment such that on $[0,T_i]\times\R^3$ one has
\begin{equation}\label{eq:physical-induction-radial-increments}
	\begin{gathered}
		|\p_{t,x}(v_i-v_{i-1},\rho_i-\rho_{i-1})(t,x)|
		+|\nabla(h_i-h_{i-1})(t,x)|
		\le B_i^\Delta(|x|),\\
		\sum_{i=2}^{j-1}\big(
		\norm{B_i^\Delta}_{L^1(0,\infty)}
		+T_1^{3/4}\norm{B_i^\Delta}_{L^4(0,\infty)}
		\big)\le\ve_1^2 .
	\end{gathered}
\end{equation}

\item \emph{Velocity gradient and Hessian of the enthalpy.}
For $0\le i<j$, one has
\begin{equation}\label{eq:physical-induction-low-derivatives}
 \begin{gathered}
 \norm{\nabla v_i}_{L^\infty([0,T_i]\times\R^3)}
 \ls\ve_1
 \begin{cases}
 1,& i=0,\\
 L_1^{1000},& i=1,\\
 e^{L_i^{1/4}},& 2\le i<j,
 \end{cases}\\
 \norm{\nabla^2h_i}_{L^\infty([0,T_i]\times\R^3)}
 \ls\ve_1^2
 \begin{cases}
 1,& i=0,\\
 L_1^{C},& i=1,\\
 L_1^{1000}e^{L_2^{1/4}},& i=2,\\
 e^{L_i^{1/4}+L_{i-1}^{1/4}},& 3\le i<j .
 \end{cases}
 \end{gathered}
\end{equation}
The largest eigenvalue of the Hessian of the enthalpy satisfies
\begin{equation}\label{eq:physical-induction-curvature}
	T_1^2\max\big\{0,\sup_{\substack{1\le i<j,\ 0\le t\le T_i\\x\in\R^3}}
	\lambda_{\max}(\nabla^2h_i(t,x))\big\}\le\f14 .
\end{equation}

\item \emph{Radius of the spatial weight and derivative estimates of all orders.}
The radius of the spatial weight $\varpi_{R_i}$ satisfies
\begin{equation}\label{eq:physical-induction-radii}
 R_1=\ve_1^{-2},\quad \text{$R_i\ge\max\{1,T_i\}$ for $1\le i<j$},\quad
 \log R_i\ls L_i^{1/4}\quad(2\le i<j).
\end{equation}
For $m\in\N_0$, $1\le i<j$ and
$f\in\{v_i,h_i,X_i-\mathrm{id},X_i^{-1}-\mathrm{id},\nabla X_i-\mathbf{I}_3,(\nabla X_i)^{-1}-\mathbf{I}_3\}$, one has
\begin{equation}\label{eq:physical-induction-weighted-derivatives}
\begin{aligned}
  \max_{0\le r\le2}\sup_{0\le t\le T_i}
\norm{\varpi_{R_i}\nabla^m\p_t^r f(t)}_{L^2(\R^3)\cap L^\infty(\R^3)}
 \le (m!)^2
 \begin{cases}
 H_{{\rm der},1}K_{{\rm der},1}^{m}e^{\Gamma_{{\rm der},1}m^{16}},& i=1,\\
 e^{2L_i^{7/16}(1+m^{16})},& 2\le i<j,
 \end{cases}
\end{aligned}
\end{equation}
where $H_{{\rm der},1},K_{{\rm der},1}\ge1$, $\Gamma_{{\rm der},1}\ge0$, and
\begin{equation}\label{eq:physical-induction-seed-derivative-constants}
 \Gamma_{{\rm der},1}+\log H_{{\rm der},1}+\log K_{{\rm der},1}\ls_{s,\eta}\log L_1 .
\end{equation}
\end{enumerate}
\end{assumption2}

\begin{remark}
	For sufficiently large $L_1$, layer~1 satisfies the above induction hypotheses, see
	\eqref{eq:physical-seed-parity}, \eqref{eq:physical-seed-state-size},
	\eqref{eq:physical-seed-state-density-speed} and
	\eqref{eq:physical-seed-frame}--\eqref{eq:physical-seed-exact-derivative-class}.
	By \eqref{eq:physical-base-center} and \eqref{eq:physical-seed-frame},
	direct computation gives $\alpha_2=\ve_1$ and $\beta_2=L_1^{-2}$ so that
	\eqref{eq:physical-induction-coupling} holds.
	
	The identity $R_1=\ve_1^{-2}$ in \eqref{eq:physical-seed-parameter-choice-weighted-parameters} and the inequality $R_1\ge\max\{1,T_1\}$ following \eqref{eq:physical-seed-parameter-choice} give \eqref{eq:physical-induction-radii} for $i=1$.
	
	Taking $f=h_1$, $m=2$ and $r=0$ in \eqref{eq:physical-seed-exact-derivative-class},
	and using $ \Gamma_{{\rm der},1}+\log H_{{\rm der},1}+\log K_{{\rm der},1}
	\ls_{s,\eta}\log L_1$ from Lemma~\ref{lem:physical-seed-flow-properties} together with $\varpi_{R_1}\ge1$, \eqref{eq:physical-seed-parameter-choice-scales} and the fact that $\Lambda$ is fixed, one obtains
	\begin{equation*}
		\ve_1^{-2}\norm{\nabla^2h_1}_{L^\infty([0,T_1]\times\R^3)}
		\ls L_1^{2\Lambda(s+10+s/\eta)}
		H_{{\rm der},1}K_{{\rm der},1}^2
		e^{2^{16}\Gamma_{{\rm der},1}}
		\ls L_1^C.
	\end{equation*}
	This is the estimate for the Hessian of the enthalpy in \eqref{eq:physical-induction-low-derivatives} for $i=1$.
\end{remark}

\subsection{Construction of the approximation of order \texorpdfstring{$1$}{1} at layer \texorpdfstring{$j$}{j}}\label{subsec:physical-layer-leading}

As in \eqref{eq:physical-leading-approximation}, we seek an approximate solution of the form $ \big(v_{j-1}(t,x)+\lambda_j^{-1}\vec a_j(t,x)f_{\nu_j}(\lambda_j\phi_j(t,x)),\allowbreak
h_{j-1}(t,x)\big)$.
Following the construction of OpenAI \cite[Proposition~4.1]{OpenAI2026} for amplifying the amplitude along particle trajectories,
we use the frame at layer $j-1$ at time $t_{j-1}$ to choose $\phi_j$ and $\vec a_j$ so that the oscillation produces the required shear at $t_j$.

\paragraph{\textbf{Target time and interval of construction.}}
Taking $i=j-1$ in \eqref{eq:physical-a-beta} and \eqref{eq:physical-induction-coupling}
gives the coupling coefficients $\alpha_j,\beta_j$ for the current layer and the corresponding estimates. The shear at time $t_{j-1}$ in the preceding layer determines the target time as follows
\begin{equation}\label{eq:physical-target-time}
 \begin{gathered}
 t_2=\f{L_1^{-498}}{\ve_1},\quad
 t_j=t_{j-1}+\f{L_j}{\sqrt{\beta_j \alpha_j\ve_1e^{L_{j-1}^{1/4}}}},\quad j\ge3.
 \end{gathered}
\end{equation}
Thus, due to $t_1=0$, for $j\ge2$ one has $t_j-t_{j-1}=L_j/\sqrt{\beta_j\alpha_j\mathfrak s_{j-1}(t_{j-1})}$.

Using $t_j$ to determine the right endpoint of the time interval for this layer by
\begin{equation}\label{eq:physical-time-interval-choices}
 T_j=t_j+\f{6L_{j+1}L_j}{\ve_1e^{L_j^{1/4}/2}},\quad j\ge2,
\end{equation}
where $T_1 =T_0 =6L_1^{-498}/\ve_1$ is defined in \eqref{eq:physical-seed-time}.
Combining \eqref{eq:physical-induction-coupling} and \eqref{eq:physical-target-time} yields
\begin{equation}\label{eq:physical-time-increment-bounds}
 \f{L_jL_{j-1}}{2\ve_1e^{L_{j-1}^{1/4}/2}}
 \le t_j-t_{j-1}
 \le\f{2L_jL_{j-1}}{\ve_1e^{L_{j-1}^{1/4}/2}},\quad j\ge3 .
\end{equation}
On the other hand, for $j\ge2$ we have $L_{j+1}=L_j^2$. Increasing $L_1$ if necessary, one obtains
\begin{equation}\label{eq:physical-time-increment-ratio}
\f{T_{j+1}-t_{j+1}}{T_j-t_j}
 =L_j^3\exp\big(-\f{L_j^{1/2}-L_j^{1/4}}2\big)\le\f12,\quad j\ge2 .
\end{equation}
Using \eqref{eq:physical-time-increment-bounds} to bound $t_j-t_{j-1}$ and \eqref{eq:physical-time-increment-ratio}
to bound $T_j-t_j$, one has that for $j\ge3$,
\begin{equation*}
 T_j-T_{j-1}
 =(t_j-t_{j-1})+(T_j-t_j)-(T_{j-1}-t_{j-1})
 \le-\f{L_jL_{j-1}}{\ve_1e^{L_{j-1}^{1/4}/2}}<0 .
\end{equation*}
By \eqref{eq:physical-target-time} and \eqref{eq:physical-time-interval-choices}, increasing $L_1$ also ensures that $T_2<T_1$.
Thus the construction at layer $j$ can be carried out within the existence interval of the preceding solution.
\begin{equation}\label{eq:physical-layer-time-nesting}
 t_{j-1}<t_j<T_j<T_{j-1},\quad j\ge2.
\end{equation}

\paragraph{\textbf{Phase.}}
Writing $D_{j-1}=\p_t+v_{j-1}\cdot\nabla$ and $\rho_{j-1}=(1-2h_{j-1})^{-1/2}$.
Choosing $\nabla\phi_j(t_{j-1},0)$ to point in the same direction as the normal $n_{j-1}^{\rm fr}(t_{j-1})$ of the preceding frame.
Following the derivation from \eqref{eq:physical-phase} to \eqref{eq:physical-phase-gradient}, set
\begin{subequations}\label{eq:physical-layer-phase}
 \begin{gather}
 (\nabla\phi_j)(0,x)=
 \f{(\nabla_yX_{j-1}(t_{j-1},0))^{\mathsf T}n_{j-1}^{\rm fr}(t_{j-1})}
 {|(\nabla_yX_{j-1}(t_{j-1},0))^{\mathsf T}n_{j-1}^{\rm fr}(t_{j-1})|},
 \quad \phi_j(0,x)=(\nabla\phi_j)(0,0)\cdot x,\label{eq:physical-layer-phase-initial}\\
 D_{j-1}\phi_j=0,\quad
 \phi_j(t,x)=\phi_j(0,X_{j-1}^{-1}(t,x)).\label{eq:physical-layer-phase-transport}
 \end{gather}
\end{subequations}
Taking the spatial gradient of $D_{j-1}\phi_j=0$ gives
\begin{subequations}\label{eq:physical-layer-phase-gradient}
 \begin{gather}
 D_{j-1}(\nabla\phi_j)=-(\nabla v_{j-1})^{\mathsf T}\nabla\phi_j,\label{eq:physical-layer-phase-gradient-transport}\\
 (\nabla\phi_j)(t,X_{j-1}(t,y))
 =(\nabla_yX_{j-1}(t,y))^{-\mathsf T}(\nabla\phi_j)(0,y).\label{eq:physical-layer-phase-gradient-flow}
 \end{gather}
\end{subequations}
Thus $|\nabla\phi_j|>0$. Since $v_{j-1}$ is odd, both $X_{j-1}(t,\cdot)$ and $\phi_j(t,\cdot)$ are odd.

\paragraph{\textbf{Amplitude equation.}}
As in \eqref{eq:physical-amplitude-2}, constructing an amplitude $\vec{\mathrm{a}}_j(t,y)\in\R^3$ to satisfy
\begin{equation}\label{eq:physical-ray-system}
 \p_t\vec{\mathrm{a}}_j(t,y)
 =-\big[\big(\mathbf{I}_3-2\f{(\nabla\phi_j)\otimes(\nabla\phi_j)}
 {|\nabla\phi_j|^2}\big)(\nabla v_{j-1})\big](t,X_{j-1}(t,y))\vec{\mathrm{a}}_j(t,y) .
\end{equation}
Later, we shall adjust $\vec{\mathrm{a}}_j$ to obtain $\vec a_j$, where $\vec a_1$ is defined as in \eqref{eq:physical-amplitude-2}.

At layer~2, solve this equation on $[0,T_2]$ with $\vec{\mathrm{a}}_2(0,y)=q_1^{\rm fr}(0)$.

For $j\ge3$, we first solve a variational problem with two prescribed endpoints on $[0,t_{j-1}]$ and use the resulting displacement to determine
$\vec{\mathrm{a}}_j(t_{j-1},y)$.
Choose a constant matrix $\mathbf{M}_j^\perp\in\R^{3\times2}$ whose columns form an orthonormal basis of $(\nabla\phi_j(0,0))^\perp$.
By \eqref{eq:physical-layer-phase-initial} and \eqref{eq:physical-layer-phase-gradient-flow},
the two columns of $\nabla_yX_{j-1}(t,y)\mathbf{M}_j^\perp$ form a basis of $(\nabla\phi_j(t,X_{j-1}(t,y)))^\perp$.
\textbf{For now on, leave the undetermined endpoint value $\xi^*_{j}\in\R^2$, which is independent}. For each fixed $y\in\R^3$, represent the displacement by a two dimensional path
$\xi_j(\cdot,y)\in H^1((0,t_{j-1});\R^2)$ and define
\begin{equation}\label{gm-3}
	\mathbf{M}_j(t,y)=\nabla_yX_{j-1}(t,y)\mathbf{M}_j^\perp,\quad
	\mathbf H_{j-1}(t,y)=(\nabla^2h_{j-1})(t,X_{j-1}(t,y)).
\end{equation}
Consider the variational problem
\begin{equation}\label{eq:physical-layer-history-action}
	\inf_{\substack{
			\xi_j(\cdot,y)\in H^1((0,t_{j-1});\mathbb R^2)\\
			\xi_j(0,y)=0,\ \xi_j(t_{j-1},y)=\xi^*_{j}
	}}
	\int_0^{t_{j-1}}
	\left(
	|\partial_t (\mathbf M_j\xi_j)|^2
	-(\mathbf M_j\xi_j)^T
	\mathbf H_{j-1}(\mathbf M_j\xi_j)
	\right)(t,y)\,\mathrm dt .
\end{equation}
For $\zeta\in H^1_0((0,t_{j-1});\R^2)$, substituting $\xi_j+\epsilon\zeta$
and differentiating with respect to $\epsilon$ at $0$ give the stationarity condition $a_y(\xi_j,\zeta)=0$, where
\begin{equation}\label{gm-4}
 \begin{aligned}
  a_y(\xi,\zeta)
  &=\int_0^{t_{j-1}}
  \big[\p_t(\mathbf M_j\xi)\cdot\p_t(\mathbf M_j\zeta)
  -(\mathbf M_j\zeta)^{\mathsf T}\mathbf H_{j-1}(\mathbf M_j\xi)\big]\dd t .
 \end{aligned}
\end{equation}

It follows from \eqref{eq:physical-induction-curvature} that
$\mathbf H_{j-1}(t,y)\le (4T_1^2)^{-1}\mathbf{I}_3$.
Applying the one-endpoint Poincar\'e inequality (\eqref{eq:appendix-poincare-one-end} in Lemma~\ref{lem:appendix-time-poincare}) to $\mathbf M_j\zeta$, which vanishes at $t=0$, and using $t_{j-1}\le T_1$, one obtains
\begin{equation}\label{eq:physical-layer-history-coercivity}
 a_y(\zeta,\zeta)
 \ge\big(1-\f{t_{j-1}^2}{8T_1^2}\big)
 \int_0^{t_{j-1}}|\p_t(\mathbf M_j\zeta)|^2\dd t
 \ge\f12\int_0^{t_{j-1}}|\p_t(\mathbf M_j\zeta)|^2\dd t .
\end{equation}
By induction hypothesis~\textup{(i)}, for each fixed \(y\), both \(\mathbf M_j(t,y)\) and its left inverse $(\mathbf{M}_j^\perp)^{\mathsf T}(\nabla_yX_{j-1})^{-1}$ are smooth in \(t\).
Differentiating the product and applying the one-endpoint Poincar\'e inequality yields
\begin{equation*}
 \norm{\p_t(\mathbf M_j\zeta)}_{L^2(0,t_{j-1})}
 \sim\norm{\zeta}_{H^1((0,t_{j-1});\R^2)},\quad \zeta\in H^1_0((0,t_{j-1});\R^2).
\end{equation*}
Hence $a_y$ is continuous and coercive on $H^1_0((0,t_{j-1});\R^2)$.
Writing $\xi_j$ as $t\xi^*_{j}/t_{j-1}+\widetilde\xi_j$ and applying the Lax-Milgram theorem
(Lemma~\ref{lem:appendix-lax-milgram}) to solve the following equation in $H^1_0((0,t_{j-1});\R^2)$
\begin{equation*}
 a_y(\widetilde\xi_j,\zeta)=-a_y(t\xi^*_{j}/t_{j-1},\zeta),
 \quad \zeta\in H^1_0((0,t_{j-1});\R^2).
\end{equation*}
By \eqref{eq:physical-layer-history-coercivity}, the resulting $\xi_j$ is the unique minimizing path for \eqref{eq:physical-layer-history-action}.

Integrating by parts in $a_y(\xi_j,\zeta)=0$ and using the arbitrariness of $\zeta$ give the Euler-Lagrange equation in the sense of distributions, namely the first line below.
A direct calculation shows that
$\p_t^2\mathbf M_j=-\mathbf H_{j-1}\mathbf M_j$. Expanding $\p_t^2(\mathbf M_j\xi_j)$ in the first line gives the second line.
\begin{equation}\label{eq:physical-layer-history-euler-lagrange}
 \begin{gathered}
  \mathbf M_j^{\mathsf T}\big[\p_t^2(\mathbf M_j\xi_j)+\mathbf H_{j-1}(\mathbf M_j\xi_j)\big]=0,\\
  \Longleftrightarrow\mathbf M_j^{\mathsf T}\big[\mathbf M_j\p_t^2\xi_j+2(\p_t\mathbf M_j)\p_t\xi_j\big]=0 .
 \end{gathered}
\end{equation}
Fix $y\in\R^3$. For any $\mathfrak p\in\R^2$, taking
\begin{equation*}
\text{$\xi_j^{(\mathfrak p)}(0,y)=0$ and $\p_t\xi_j^{(\mathfrak p)}(0,y)=\mathfrak p$}
\end{equation*}
as the initial data and solving the second equation in \eqref{eq:physical-layer-history-euler-lagrange}.
Since the coefficient $\mathbf M_j^{\mathsf T}\mathbf M_j$ of $\p_t^2\xi_j^{(\mathfrak p)}$ is positive definite,
this initial value problem has a unique solution on $[0,t_{j-1}]$.
By linearity of the equation, the map
\begin{equation*}
	\mathcal{S}_y\colon\R^2\to\R^2,\quad \mathcal{S}_y \mathfrak p=\xi_j^{(\mathfrak p)}(t_{j-1},y)
\end{equation*}
is linear.
If $\mathcal{S}_y \mathfrak p=0$, then $\xi_j^{(\mathfrak p)}$ vanishes at both $t=0$ and $t=t_{j-1}$.
Integrating by parts in the first line of \eqref{eq:physical-layer-history-euler-lagrange}
shows that $\xi_j^{(\mathfrak p)}$ is a stationary point of the variational problem with both endpoint values zero.
By uniqueness of the solution of this problem, $\xi_j^{(\mathfrak p)}\equiv0$ and hence $\mathfrak p=0$ hold.
Thus $\mathcal{S}_y$ is an injection from $\R^2$ into $\R^2$ and is therefore invertible.
To impose the terminal condition $\xi_j(t_{j-1},y)=\xi^*_{j}$, choosing the initial time derivative as follows
\begin{equation*}
	\p_t\xi_j(0,y)=\mathcal{S}_y^{-1}\xi^*_{j}.
\end{equation*}

Solving the above initial value problem with each of the two standard basis vectors of $\R^2$ as the initial derivative.
The resulting terminal coordinates are the two columns of $\mathcal{S}_y$.
By smooth dependence of solutions of ordinary differential equations on parameters, both columns are smooth in $y$.
Since matrix inversion is smooth on the set of invertible matrices and $\xi^*_{j}$ is independent of $y$,
the chosen initial derivative $\mathcal{S}_y^{-1}\xi^*_{j}$ is smooth in $y$.
Smooth dependence for the initial value problem then shows that $\xi_j(t,y)$ is smooth in $(t,y)$.

\textbf{Thus, for any given $\xi^*_{j}$, the variational problem yields a smooth path $\xi_j$, which is used to define the amplitude $\vec{\mathrm{a}}_j$.}
\begin{equation}\label{eq:physical-layer-history-amplitude}
		 \vec{\mathrm{a}}_j
		=\p_t(\mathbf M_j\xi_j)
		-(\nabla v_{j-1})(t,X_{j-1}(t,y))\mathbf M_j\xi_j
		=\mathbf M_j\p_t\xi_j,\quad t\in[0,t_{j-1}].
\end{equation}
The last equality follows by differentiating $\p_tX_{j-1}(t,y)=v_{j-1}(t,X_{j-1}(t,y))$ with respect to $y$. In particular, $\vec{\mathrm a}_j(0,y)=\mathbf{M}_j^\perp \mathcal{S}_y^{-1}\xi^*_j$.

Differentiating along the trajectories gives
\begin{equation*}
 \p_t\vec{\mathrm{a}}_j+(\nabla v_{j-1})(t,X_{j-1}(t,y))\vec{\mathrm{a}}_j
 =\p_t^2(\mathbf M_j\xi_j)+\mathbf H_{j-1}(\mathbf M_j\xi_j)
 \ \parallel\ (\nabla\phi_j)(t,X_{j-1}(t,y)).
\end{equation*}
The parallelism in the last relation follows from the first line of \eqref{eq:physical-layer-history-euler-lagrange}.

On the other hand, due to $\vec{\mathrm a}_j=\mathbf M_j\,\partial_t\xi_j\perp \nabla\phi_j$,
differentiating $\vec{\mathrm{a}}_j\cdot(\nabla\phi_j)(t,X_{j-1}(t,y))=0$
and then using \eqref{eq:physical-layer-phase-gradient-transport} to determine the parallel component above yield \eqref{eq:physical-ray-system}.
Thus the amplitude $\vec{\mathrm{a}}_j$ defined by \eqref{eq:physical-layer-history-amplitude} satisfies \eqref{eq:physical-ray-system} on $[0,t_{j-1}]$.

\paragraph{\textbf{Choice of $\xi^*_{j}$ and extension of the amplitude.}}
For $j\ge3$, we now choose $\xi^*_{j}$.
Temporarily write $p=p_{j-1}^{\rm fr}(t_{j-1})$ and $q=q_{j-1}^{\rm fr}(t_{j-1})$.
It follows from \eqref{eq:physical-layer-phase} and \eqref{eq:physical-layer-phase-gradient} that $
\bigl(\nabla\phi_j(t_{j-1},0)\bigr)^\perp
=(p\times q)^\perp
=\operatorname{span}\{p,q\}
$.
For $x^*\in\operatorname{span}\{p,q\}$ to be determined, taking
$\xi^*_j=(\mathbf{M}_j^\perp)^{\mathsf T}(\nabla_yX_{j-1}(t_{j-1},0))^{-1}x^*$
so that
\begin{equation}\label{gm-d2}
	\mathbf M_j(t_{j-1},0)\xi^*_{j}=x^*.
\end{equation}
Denote the minimizing path with these endpoint conditions by $\xi_j(\cdot,0)$ and define the linear map
\begin{equation}\label{gm-d3}
 \mathcal T_jx^*=\mathbf M_j(t_{j-1},0)\p_t\xi_j(t_{j-1},0).
\end{equation}
Set
\begin{equation}\label{eq:physical-layer-history-trial-endpoint}
 x^*_j=
 \begin{cases}
  -p,&q\cdot\mathcal T_jp\le-\mathfrak s_{j-1}(t_{j-1})/4,\\[2pt]
  \f{(p\cdot\mathcal T_jp)q-(p\cdot\mathcal T_jq)p}{\mathfrak s_{j-1}(t_{j-1})},
  &q\cdot\mathcal T_jp>-\mathfrak s_{j-1}(t_{j-1})/4.
 \end{cases}
\end{equation}
Note that if $q\cdot\mathcal T_jp>-\mathfrak s_{j-1}(t_{j-1})/4$,
 then $p\cdot\mathcal{T}_j x^*_j=0$. The estimate \eqref{eq:physical-layer-trial-amplitude} in Lemma~\ref{lem:physical-layer-amplitude-geometry} ensures that $q\cdot\mathcal T_jx^*_j>0$.
Substituting $x^*=x^*_j/(q\cdot\mathcal T_jx^*_j)$ into $\xi^*_j=(\mathbf{M}_j^\perp)^{\mathsf T}(\nabla_yX_{j-1}(t_{j-1},0))^{-1}x^*$ gives
\begin{equation}\label{eq:physical-layer-history-endpoint-choice}
 \xi^*_j=
 \f{(\mathbf{M}_j^\perp)^{\mathsf T}(\nabla_yX_{j-1}(t_{j-1},0))^{-1}x^*_j}
 {q\cdot\mathcal T_jx^*_j}.
\end{equation}
With $\xi^*_j$ given by \eqref{eq:physical-layer-history-endpoint-choice}, solving \eqref{eq:physical-layer-history-action} to obtain $\xi_j(\cdot,y)$
and then using \eqref{eq:physical-layer-history-amplitude} to obtain $\vec{\mathrm{a}}_j$.
By the linearity of $\mathcal T_j$, one has
\begin{equation*}
 \vec{\mathrm{a}}_j(t_{j-1},0)=\f{\mathcal T_jx^*_j}{q\cdot\mathcal T_jx^*_j}.
\end{equation*}
The estimate \eqref{eq:physical-layer-trial-amplitude} in Lemma~\ref{lem:physical-layer-amplitude-geometry} will give
\begin{equation}\label{eq:physical-layer-history-end-value}
 q\cdot\vec{\mathrm{a}}_j(t_{j-1},0)=1,\quad
 -C\le p\cdot\vec{\mathrm{a}}_j(t_{j-1},0)\le0.
\end{equation}

\textbf{In summary, for $j\ge3$, substituting $\xi_j^*$ given by \eqref{eq:physical-layer-history-endpoint-choice} into \eqref{eq:physical-layer-history-action}, solving for $\xi_j(\cdot,y)$ and using \eqref{eq:physical-layer-history-amplitude} to define
\begin{equation*}
	\vec{\mathrm{a}}_j(t,y)=\mathbf M_j(t,y)\p_t\xi_j(t,y),
	\qquad 0\le t\le t_{j-1}.
\end{equation*}
This amplitude satisfies \eqref{eq:physical-ray-system} on $[0,t_{j-1}]$.
Taking the terminal value $\vec{\mathrm{a}}_j(t_{j-1},y)$ as the initial value,
continuing to solve \eqref{eq:physical-ray-system} and extend the amplitude to $T_j$, then a smooth amplitude is obtained on $[0,T_j]$.
When $j=2$, one can solve \eqref{eq:physical-ray-system} directly with the initial value $\vec{\mathrm{a}}_2(0,y)=q_1^{\rm fr}(0)$. This determines the amplitude $\vec{\mathrm{a}}_j$.}

It is easy to check that for $j\ge2$,
\begin{equation}\label{gm-1}
	\vec{\mathrm{a}}_j(t,y)\cdot(\nabla\phi_j)(t,X_{j-1}(t,y))=0,
	\quad 0\le t\le T_j,\quad y\in\R^3.
\end{equation}

\paragraph{\textbf{Adjustment of the amplitude and the frame at the new layer.}}
For $j\ge3$, it follows from \eqref{eq:physical-layer-history-end-value}, the related conclusion for $j=2$ and the initial value prescribed above
that $\vec{\mathrm{a}}_j(t_{j-1},0)\ne0$ in either case. By uniqueness of the solution of \eqref{eq:physical-ray-system},
$\vec{\mathrm{a}}_j(t,0)\ne0$ for $0\le t\le T_j$.
To make the oscillation in the first order approximation produce a shear of magnitude $\ve_1e^{L_j^{1/4}}$ at the origin at time $t_j$, set
\begin{equation}\label{eq:physical-alpha}
 A_j=\f{\nu_j\ve_1e^{L_j^{1/4}}}{|(\nabla\phi_j)(t_j,0)|\,|\vec{\mathrm{a}}_j(t_j,0)|},
\end{equation}
where $\nu_j$ is given by \eqref{eq:physical-outer-scales}. Using the cutoff $\chi_{\rm osc}$ from layer~1, define the physical amplitude by
\begin{equation}\label{eq:physical-layer-amplitude}
 \vec a_j(t,x)=A_j\chi_{\rm osc}(e^{8L_j^{1/4}}X_{j-1}^{-1}(t,x))\vec{\mathrm{a}}_j(t,X_{j-1}^{-1}(t,x)).
\end{equation}
The cutoff is transported along $X_{j-1}$. By \eqref{eq:physical-ray-system} and \eqref{gm-1},
\begin{subequations}\label{eq:physical-layer-amplitude-equation}
 \begin{gather}
 D_{j-1}\vec a_j=-(\nabla v_{j-1})\vec a_j
 +2\f{(\nabla\phi_j)\cdot((\nabla v_{j-1})\vec a_j)}{|\nabla\phi_j|^2}\nabla\phi_j,\label{eq:physical-layer-amplitude-equation-transport}\\
 \vec a_j\cdot\nabla\phi_j=0,\label{eq:physical-layer-amplitude-equation-orthogonality}
 \end{gather}
\end{subequations}
and for all \(0\le t\le T_j\),
\begin{equation}\label{eq:physical-layer-physical-support-radius}
 \operatorname{supp}_x\vec a_j(t,\cdot)\subseteq\{|x|\le r_j\},\quad r_j=\f12e^{-8L_j^{1/4}}\norm{\nabla_yX_{j-1}}_{L^\infty([0,T_j]\times\R^3)}.
\end{equation}
As in \eqref{eq:physical-seed-frame}, define the new frame at the origin by
\begin{equation}\label{eq:physical-frame}
 \begin{gathered}
 p_j^{\rm fr}(t)=\f{(\nabla\phi_j)(t,0)}{|(\nabla\phi_j)(t,0)|},\quad
 q_j^{\rm fr}(t)=\f{\vec a_j(t,0)}{|\vec a_j(t,0)|},\quad
 n_j^{\rm fr}=p_j^{\rm fr}\times q_j^{\rm fr}.
 \end{gathered}
\end{equation}
Due to $\chi_{\rm osc}(0)=1$, the vector $q_j^{\rm fr}(t)$ is also the unit vector in the direction of $\vec{\mathrm{a}}_j(t,0)$.

\paragraph{\textbf{First order approximation.}}
For $\lambda_j\ge2$, constructing the first order approximation at layer $j$ as in \eqref{eq:physical-leading-approximation}
\begin{equation}\label{eq:physical-layer-leading-approximation}
	\big(v_{j-1}(t,x)+\lambda_j^{-1}\vec a_j(t,x)f_{\nu_j}(\lambda_j\phi_j(t,x)),
	h_{j-1}(t,x)\big).
\end{equation}
Substituting \eqref{eq:physical-layer-leading-approximation} into \eqref{eq:physical-residual-map},
and then making use of \eqref{eq:physical-layer-phase-transport} and
\eqref{eq:physical-layer-amplitude-equation}, and repeating the calculations in \eqref{eq:physical-leading-enthalpy-residual} and \eqref{eq:physical-leading-momentum-residual} give
\begin{equation*}
	\begin{aligned}
		\cN_h
		&=\lambda_j^{-1}
		\bigl(\vec a_j\cdot\nabla h_{j-1}
		+(1-2h_{j-1})\Div\vec a_j\bigr)
		f_{\nu_j}(\lambda_j\phi_j),\\
		\cN_v
		&=\lambda_j^{-1}
		\bigl(D_{j-1}\vec a_j+(\nabla v_{j-1})\vec a_j\bigr)
		f_{\nu_j}(\lambda_j\phi_j)+\lambda_j^{-2}
		(\vec a_j\cdot\nabla)\vec a_j\,f_{\nu_j}(\lambda_j\phi_j)^2.
	\end{aligned}
\end{equation*}
By \eqref{eq:physical-layer-amplitude-equation-transport}, the term of order $\lambda_j^{-1}$ in $\cN_v$ is parallel to $\nabla\phi_j$.

\paragraph{\textbf{Estimates for the amplitude and the frame.}}
Write $\tau_j(t)=\sqrt{\alpha_j\mathfrak s_{j-1}(t_{j-1})}(t-t_{j-1})$.

\begin{lemma}\label{lem:physical-layer-amplitude-geometry}
 Let $j\ge2$ and suppose that the induction hypotheses in Section~\ref{subsec:physical-layer-induction} hold.
 For sufficiently large $L_1$, there exist constants $c,C,d_{\rm dec}>0$ independent of $j,L_1,\lambda_j$
 and a constant $C_j\ge1$ independent of the new frequency $\lambda_j$ such that
 \begin{equation}\label{eq:physical-layer-amplitude-constant}
  \log C_j\le C L_j^{1/4},
 \end{equation}
 and the following estimates hold.

 \smallskip
 \noindent\textup{(i)} \emph{Verification of the estimates for $x^*_j$.}
 For $j\ge3$, the vector $x^*_j$ given by \eqref{eq:physical-layer-history-trial-endpoint} satisfies
 \begin{equation}\label{eq:physical-layer-trial-amplitude}
  q\cdot\mathcal T_jx^*_j\ge c\,\mathfrak s_{j-1}(t_{j-1}),\quad
  -C\mathfrak s_{j-1}(t_{j-1})\le p\cdot\mathcal T_jx^*_j\le0.
 \end{equation}

 \smallskip
 \noindent\textup{(ii)} \emph{Physical amplitude.}
 For $\vec a_j$ given by \eqref{eq:physical-layer-amplitude},
 whenever $0\le t\le T_j$ and $x\in\supp\vec a_j(t,\cdot)$, one has
 \begin{equation}\label{eq:physical-layer-amplitude-comparison}
  \begin{gathered}
  \f{|\vec a_j(t,x)|\,|(\nabla\phi_j)(t,x)|}{\nu_j}
  \le C\ve_1e^{L_j^{1/4}}
  \begin{cases}
  C_je^{-d_{\rm dec}L_j^{15/32}},&\tau_j(t)<1,\\
  1,&\tau_j(t)\ge1,
  \end{cases}
  \qquad
  A_j\le C_je^{-d_{\rm dec}L_j^{15/32}} .
  \end{gathered}
 \end{equation}
If $t\in[0,T_j]$ also satisfies $\tau_j(t)\ge1$, then for every $x\in\supp\vec a_j(t,\cdot)$ one has
\begin{equation}\label{eq:physical-layer-amplitude-comparison-2}
(\nabla\phi_j)\cdot((\nabla v_{j-1})\vec a_j)(t,x)\ge0.
\end{equation}

 \smallskip
 \noindent\textup{(iii)} \emph{Coupling coefficients for the next layer and compression at the target time.}
 For the frame \eqref{eq:physical-frame} constructed in this subsection, define $\alpha_{j+1}$ and $\beta_{j+1}$ as in \eqref{eq:physical-a-beta}. Then
 \begin{subequations}\label{eq:physical-layer-frame-comparison}
  \begin{gather}
   \f{\ve_1}{2}\le\alpha_{j+1}\le2\ve_1,\quad
   \f12\le\beta_{j+1}L_j^2\le2,\label{eq:physical-layer-frame-comparison-coupling}\\
   -(p_j^{\rm fr}(t_j))^{\mathsf T}(\nabla v_{j-1})(t_j,0)p_j^{\rm fr}(t_j)
   \ge c\f{\sqrt{\alpha_j\mathfrak s_{j-1}(t_{j-1})}}{L_{j-1}^{2}L_j}.\label{eq:physical-layer-frame-comparison-compression}
  \end{gather}
 \end{subequations}

 \smallskip
 \noindent\textup{(iv)} \emph{Forward propagation.}
 There exists $g_j:[t_{j-1},T_j]\to(0,\infty)$ with $g_j(t_{j-1})=1$.
 For $|y|\le e^{-8L_j^{1/4}}/2$, if $\mathbf{a}(\cdot,y)$ satisfies \eqref{eq:physical-ray-system}
 and $\mathbf{a}(t,y)\cdot(\nabla\phi_j)(t,X_{j-1}(t,y))=0$,
 then for $t_{j-1}\le t'\le t\le T_j$ one has
 \begin{equation}\label{eq:physical-layer-amplitude-propagator}
  |\mathbf{a}(t,y)|\le C_j\f{g_j(t)}{g_j(t')}|\mathbf{a}(t',y)|,\quad
  A_j\sup_{t_{j-1}\le t\le T_j}g_j(t)\le C_j .
 \end{equation}
\end{lemma}

\begin{proof}
See Appendix~\ref{subsec:appendix-proof-physical-layer-amplitude-geometry}.
\end{proof}

\subsection{A right inverse for the equations linearized about the preceding solution}
\label{subsec:physical-layer-mean-right-inverse}

To solve the mean equation \eqref{eq:physical-layer-mean-equation} below, taking the exact solution at layer $j-1$ as the background on the interval $[0,T_j]$ given by \eqref{eq:physical-layer-time-nesting}.
Given a source term $f=(f_v,f_h)$, seek $(w,\sigma)$ such that
\begin{equation}\label{eq:physical-layer-mean-linear-system}
 \begin{cases}
 D_{j-1}w+(\nabla v_{j-1})w+\nabla\sigma=f_v,\\
 D_{j-1}\sigma+w\cdot\nabla h_{j-1}+(1-2h_{j-1})\Div w
       -2\sigma\Div v_{j-1}=f_h.
 \end{cases}
\end{equation}
The left-hand side of \eqref{eq:physical-layer-mean-linear-system} is precisely
$\cN'(v_{j-1},h_{j-1})(w,\sigma)$. In what follows, we select a solution satisfying $\sigma(0,x)=0$.

\paragraph{\textbf{Unweighted right inverse.}} The construction is the same as in Section~\ref{subsec:physical-seed-right-inverse}. We outline it below.
Taking $(v,h)=(v_{j-1},h_{j-1})$ in \eqref{eq:seed-linear-background} gives $e=\mathfrak m=0$ and
$\widetilde{\mathbf{H}}=\nabla^2h_{j-1}$. Set $\Delta_\rho=\rho_{j-1}^3\sigma$ and $f_\rho=\rho_{j-1}^3 f_h$.
Then \eqref{eq:physical-layer-mean-linear-system} is reduced to system \eqref{eq:seed-linear-density-mass} with $\mathfrak m=0$.

Taking $i=j-1$ in \eqref{eq:physical-induction-state} and \eqref{eq:physical-induction-radial}
gives the bounds on the state and the radial smallness required to solve \eqref{eq:seed-linear-acoustic-step} (see \emph{Solvability of the acoustic equations} in \textbf{Step 5} of Section~\ref{subsec:physical-seed-right-inverse}).
By \eqref{eq:physical-induction-curvature} and $T_j\le T_1$, for $K_+=\max\{0,\sup_{[0,T_j]\times\R^3}\lambda_{\max}(\nabla^2 h_{j-1})\}$ one has $T_j^2K_+\le\f14$.
Thus \eqref{eq:appendix-flow-poincare} ensures the coercivity of \eqref{eq:seed-linear-displacement-weak-bilinear-form}, so \eqref{eq:seed-linear-displacement-step} can be solved.
Using the alternating solution procedure in \eqref{eq:seed-linear-displacement-iteration} and the contraction estimate \eqref{eq:seed-displacement-contraction}, one can define the unweighted right inverse as in \eqref{eq:seed-linear-density-inverse} by $
	\cG^\rho_{(v_{j-1},h_{j-1})}(f_v,f_\rho)
	=(w,\Delta_\rho)$.

\begin{lemma}[Estimate for the unweighted right inverse at the preceding solution]
	\label{lem:physical-layer-mean-unweighted-right-inverse}
	Assume that \eqref{eq:physical-induction-state}, \eqref{eq:physical-induction-radial}
	and \eqref{eq:physical-induction-curvature} hold.
	Then there exists $\varkappa_j^{\mathrm{mean}}\ge1$ such that for any
	$(f_v,f_\rho)\in L^2([0,T_j]\times\R^3;\R^4)$, one has
	\begin{subequations}\label{eq:physical-layer-mean-unweighted-right-inverse}
		\begin{gather}
			\|\cG^\rho_{(v_{j-1},h_{j-1})}(f_v,f_\rho)\|
			_{C([0,T_j];L^2(\R^3;\R^4))}
			\le \varkappa_j^{\mathrm{mean}}
			\norm{(f_v,f_\rho)}_{L^2([0,T_j]\times\R^3;\R^4)},\label{eq:physical-layer-mean-unweighted-right-inverse-estimate}\\
			\varkappa_j^{\mathrm{mean}}
			\le C(1+\sqrt{T_j})
			\big(1+T_j\norm{\nabla v_{j-1}}_{L^\infty([0,T_j]\times\R^3)}\big)^3,\label{eq:physical-layer-mean-unweighted-right-inverse-constant}
		\end{gather}
	\end{subequations}
	where $C>0$ is independent of $j,L_1,\lambda_j$.
\end{lemma}

\begin{proof}
See Appendix~\ref{subsec:appendix-proof-physical-layer-mean-unweighted-right-inverse}.
\end{proof}

\paragraph{\textbf{Introduction of the spatial weight.}}
In \eqref{eq:seed-linear-weighted-inverse-construction}, taking $T=T_j$
and replacing $R_1$ by $R_{{\rm mean},j}$, where
\begin{equation*}
	R_{{\rm mean},j}
	=\max\big\{
	1,\ T_j,\ 2C \varkappa_j^{\mathrm{mean}}\sqrt{T_j},\
	C T_j\big(1+T_j\norm{\nabla v_{j-1}}_{L^\infty([0,T_j]\times\R^3)}\big)
	\big\}.
\end{equation*}
Here $C>0$ is a sufficiently large uniform constant. Using \eqref{eq:physical-layer-mean-unweighted-right-inverse-constant},
\eqref{eq:physical-seed-parameter-choice-scales} and
the velocity gradient estimate in \eqref{eq:physical-induction-low-derivatives},
together with $T_j\le T_1$ and \eqref{eq:physical-layer-lengths},
one readily obtains $\log R_{{\rm mean},j}\ls L_j^{1/4}$.

By \eqref{eq:physical-layer-mean-unweighted-right-inverse-estimate},
the same argument as in \eqref{gaomu-1} shows that the contraction factor for the weighted iteration is at most
$C\varkappa_j^{\mathrm{mean}}\sqrt{T_j}/R_{{\rm mean},j}\le\f12$.
This gives the weighted fixed point. Recover $(w,\sigma)$ as in \eqref{eq:seed-linear-inverse-definition} and define $\cG_j^{\rm mean}f=(w,\sigma)$.

\begin{lemma}[Estimate for the weighted right inverse at the preceding solution]
	\label{lem:physical-layer-mean-weighted-right-inverse}
	Suppose that the induction hypotheses in Section~\ref{subsec:physical-layer-induction} hold.
	In the function spaces with $(T,\lambda,R)=(T_j,2,R_{{\rm mean},j})$,
	the weighted right inverse $\cG_j^{\rm mean}$ constructed above is linear, and
	\begin{equation}\label{eq:physical-layer-mean-right-inverse}
		\begin{gathered}
			\cG_j^{\rm mean}:\bigcap_{b\in\N,\ b\ge1}F_b^0
			\longrightarrow\bigcap_{b\in\N,\ b\ge1}E_b^0,\\
			\cN'(v_{j-1},h_{j-1})\cG_j^{\rm mean}f=f,
			\quad f\in\bigcap_{b\in\N,\ b\ge1}F_b^0.
		\end{gathered}
	\end{equation}
	
	Fix a sufficiently large integer $b^*$. In \eqref{eq:seed-allorder-norms} one can take
	$G=G_{{\rm mean},j}$, where
	$1+\log2\le G_{{\rm mean},j}\ls_{b^*}1+L_j^{1/4}$.
	For $1\le\mathfrak a<\mathfrak a+\delta\le2$ and
	$f\in\mathcal F_{\mathfrak a}^0$, the right inverse satisfies
	\begin{equation}\label{eq:physical-layer-mean-allorder-inverse}
		\cG_j^{\rm mean}f\in\mathcal E_{\mathfrak a+\delta}^0,\quad
		\norm{\cG_j^{\rm mean}f}_{\mathcal E_{\mathfrak a+\delta}}
		\le e^{C_{b^*}G_{{\rm mean},j}\delta^{-15}}
		\norm f_{\mathcal F_{\mathfrak a}},
	\end{equation}
	where $C_{b^*}>0$ is independent of $j,L_1$ and $\lambda_j$.
\end{lemma}

\begin{proof}
See Appendix~\ref{subsec:appendix-proof-physical-layer-mean-weighted-right-inverse}.
\end{proof}

\subsection{Construction of the approximation of order \texorpdfstring{$N_j$}{Nj} at layer \texorpdfstring{$j$}{j}}\label{subsec:physical-layer-profiles}

We construct the profiles for any integer $N_j\ge6$.
As in \eqref{eq:physical-first-linearization}, linearize about the background $(v_{j-1},h_{j-1})$ and set
\begin{equation}\label{eq:physical-layer-linearization}
 \cL_{j-1}(u,\sigma)=\cN'(v_{j-1},h_{j-1})[(u,\sigma)]
 =\binom{D_{j-1}u+(\nabla v_{j-1})u+\nabla\sigma}
 {D_{j-1}\sigma+u\cdot\nabla h_{j-1}+(1-2h_{j-1})\Div u-2\sigma\Div v_{j-1}} .
\end{equation}
Following \eqref{eq:physical-fast-bilinear} through \eqref{eq:physical-acoustic-inverse},
replace $\phi_1,h_0$ by $\phi_j,h_{j-1}$, respectively, we then define
$\cB_{\nabla\phi_j},\cA_j,\Pi_j$ and $\cA_j^{-1}(\mathbf{I}_4-\Pi_j)$.
Taking $V_{n,j}=(u_{n,j},\sigma_{n,j})(t,x,\theta)$ for $\theta\in\T$, where
$V_{1,j}=(\vec a_j f_{\nu_j},0)$, and setting
\begin{equation}\label{eq:physical-layer-finite-expansion}
 (v_j^a,h_j^a)
 =(v_{j-1},h_{j-1})+\sum_{n=1}^{N_j}\lambda_j^{-n}V_{n,j}(t,x,\lambda_j\phi_j(t,x)).
\end{equation}
The residual has the same expansion as in \eqref{eq:physical-profile-residual}.

Due to $\vec a_j\cdot\nabla\phi_j=0 $, one has
$\cA_j(\p_\theta V_{1,j})=0$ and
$\cB_{\nabla\phi_j}(V_{1,j},\p_\theta W)=0$ for any $W$.
Following the calculation in \eqref{eq:physical-second-profile}, set
\begin{subequations}\label{eq:physical-layer-second-profile}
 \begin{gather}
 P_{2,j}=
 -\big(\big(\Div\vec a_j+\f{\vec a_j\cdot\nabla h_{j-1}}{1-2h_{j-1}}\big)
 \f{\nabla\phi_j}{|\nabla\phi_j|^2},\
 \f{2(\nabla\phi_j)\cdot((\nabla v_{j-1})\vec a_j)}{|\nabla\phi_j|^2}\big)
 \p_\theta^{-1}f_{\nu_j},\label{eq:physical-layer-second-profile-definition}\\
 \cA_j(\p_\theta P_{2,j})+\cL_{j-1}V_{1,j}=0 .\label{eq:physical-layer-second-profile-cancellation}
 \end{gather}
\end{subequations}
Note that the identity \eqref{eq:physical-layer-second-profile-cancellation} cancels the coefficient of $\lambda_j^{-1}$.

For $2\le n\le N_j$, it follows from the decomposition in \eqref{eq:physical-first-profile-decomposition} that
\begin{equation}\label{eq:physical-layer-profile-decomposition}
 \begin{gathered}
 V_{n,j}=\overline{V_{n,j}}+K_{n,j}+P_{n,j},\\
 \overline{V_{n,j}}=\f1{2\pi}\int_0^{2\pi}V_{n,j}\dd\theta,\quad
 K_{n,j}=\Pi_j(V_{n,j}-\overline{V_{n,j}}),\quad
 P_{n,j}=(\mathbf{I}_4-\Pi_j)(V_{n,j}-\overline{V_{n,j}}).
 \end{gathered}
\end{equation}
For $2\le n<N_j$, once $V_{r,j}$ ($r<n$) and $P_{n,j}$ are known, define the following source term as in \eqref{eq:physical-first-profile-source}.
\begin{equation}\label{eq:physical-layer-profile-source}
 F_{n,j}
 =\sum_{\substack{r+k=n\\r,k\ge1}}\cB(V_{r,j},V_{k,j})
 +\sum_{\substack{r+k=n+1\\r,k\ge2}}
 \cB_{\nabla\phi_j}(V_{r,j},\p_\theta V_{k,j}).
\end{equation}
As in \eqref{eq:physical-first-profile-recursion}, canceling the coefficient of $\lambda_j^{-n}$ is equivalent to solving
\begin{equation}\label{eq:physical-layer-profile-recursion}
 \cA_j(\p_\theta P_{n+1,j})+\cL_{j-1}V_{n,j}
 +\cB_{\nabla\phi_j}(\overline{V_{n,j}}+P_{n,j},\p_\theta V_{1,j})+F_{n,j}=0.
\end{equation}

\paragraph{\textbf{First determine the mean.}}
Taking the angular average of \eqref{eq:physical-layer-profile-recursion} gives
\begin{equation}\label{eq:physical-layer-mean-equation}
 \cL_{j-1}\overline{V_{n,j}}
 =-\overline{\cB_{\nabla\phi_j}(P_{n,j},\p_\theta V_{1,j})+F_{n,j}} .
\end{equation}
Note that the right-hand side in \eqref{eq:physical-layer-mean-equation} is known. By the parity of the profiles under $(x,\theta)\mapsto(-x,-\theta)$ and the weighted Sobolev product estimate,
it is easy to see that the right-hand side of \eqref{eq:physical-layer-mean-equation} belongs to
$\bigcap_{b\in\N,\ b\ge1}F_b^0$, with the parameters of the function spaces chosen as in \eqref{eq:physical-layer-mean-right-inverse}. In accordance with \eqref{eq:physical-layer-mean-right-inverse}, set
\begin{equation*}
 \overline{V_{n,j}}
 =-\cG_j^{\rm mean}\bigl(\overline{\cB_{\nabla\phi_j}(P_{n,j},\p_\theta V_{1,j})+F_{n,j}}\bigr).
\end{equation*}
Due to $\overline{V_{n,j}}\in E_b^0$, one has $\overline{\sigma_{n,j}}(0,x)=0$.
The initial mean velocity is determined by $\cG_j^{\rm mean}$, namely $
	\overline{u_{n,j}}(0,x)
	=\varpi_{R_{{\rm mean},j}}(x)^{-1}\partial_t\widetilde\xi(0,x)
	$, where \(\widetilde\xi\) is the displacement obtained in the construction of the weighted fixed point.

\paragraph{\textbf{Next determine $K_{n,j}$.}}
Write $K_{n,j}=(k_{n,j},0)$ and set
$H_{n,j}=\cL_{j-1}P_{n,j}+\cB_{\nabla\phi_j}(\overline{V_{n,j}}+P_{n,j},\p_\theta V_{1,j})+F_{n,j}$.
Subtracting the angular average of \eqref{eq:physical-layer-profile-recursion} from the equation itself and then applying $\Pi_j$ yield
\begin{equation}\label{eq:physical-layer-transverse-equation}
 \Pi_j\cL_{j-1}K_{n,j}=-\Pi_j(H_{n,j}-\overline{H_{n,j}}).
\end{equation}
Restoring the component in the direction of $\nabla\phi_j$, one obtains that as in \eqref{gm-2},
\begin{equation}\label{gm-5}
	\begin{aligned}
		D_{j-1}k_{n,j}
		=-(\nabla v_{j-1})k_{n,j}
		+2\f{\nabla\phi_j\cdot((\nabla v_{j-1})k_{n,j})}{|\nabla\phi_j|^2}
		\nabla\phi_j
		-\bigl(\Pi_j(H_{n,j}-\overline{H_{n,j}})\bigr)_v.
	\end{aligned}
\end{equation}
For $j=2$, taking $k_{n,2}(0,x,\theta)=0$.
For $j\ge3$ and each fixed $y\in\R^3$ and $\theta\in\T$, one can first determine the displacement on $[0,t_{j-1}]$.
Retaining $\mathbf M_j(t,y) = \nabla_y X_{j-1}(t,y)\mathbf{M}_j^\perp$ defined by \eqref{gm-3}, where the two columns of the constant matrix $\mathbf{M}_j^\perp$
form an orthonormal basis of $(\nabla\phi_j(0,0))^\perp$.

Evaluate the velocity source term in \eqref{eq:physical-layer-transverse-equation} along the flow and denote it by
\begin{equation*}
 f_{n,j}(t,y,\theta)
 =-\bigl[\Pi_j(H_{n,j}-\overline{H_{n,j}})\bigr]_v
 (t,X_{j-1}(t,y),\theta).
\end{equation*}
By the definition of $\Pi_j$, $f_{n,j}$ is orthogonal to $\nabla\phi_j(t,X_{j-1}(t,y))$.

For each fixed $y\in\R^3$ and $\theta\in\T$, consider the variational problem
\begin{equation*}
	\begin{aligned}
		\inf_{\substack{\xi\in H^1((0,t_{j-1});\R^2)\\
				\xi(0)=\xi(t_{j-1})=0}}
		\big\{
		&\int_0^{t_{j-1}}
		\bigl(
		|\p_t(\mathbf M_j\xi)|^2
		-(\mathbf M_j\xi)^{\mathsf T}
		\mathbf H_{j-1}(\mathbf M_j\xi)
		\bigr)\dd t\\
		&+2\int_0^{t_{j-1}}
		f_{n,j}(t,y,\theta)\cdot\mathbf M_j(t,y)\xi(t)\dd t
		\big\},
	\end{aligned}
\end{equation*}
where $(\mathbf M_j\xi)(t)=\mathbf M_j(t,y)\xi(t)$
and $\mathbf H_{j-1}(t,y)=(\nabla^2h_{j-1})(t,X_{j-1}(t,y))$.
Taking the first variation gives
\begin{equation}\label{gm-6}
 a_y(\xi,\zeta)
 =-\int_0^{t_{j-1}} f_{n,j}\cdot(\mathbf M_j\zeta)\dd t,
 \quad \zeta\in H^1_0((0,t_{j-1});\R^2),
\end{equation}
where $a_y$ is the bilinear form defined in \eqref{gm-4}.
It follows from \eqref{eq:physical-layer-history-coercivity} and the Lax-Milgram theorem
(Lemma~\ref{lem:appendix-lax-milgram}) that the above equation has a unique solution $\xi_{n,j}(\cdot,y,\theta)\in H^1_0((0,t_{j-1});\R^2)$, which is the minimizing path for the variational problem.

As in \eqref{eq:physical-layer-history-amplitude}, define
\begin{subequations}\label{eq:physical-layer-transverse-endpoints}
 \begin{gather}
 k_{n,j}(t,X_{j-1}(t,y),\theta)
 =\mathbf M_j(t,y)\p_t\xi_{n,j}(t,y,\theta),
 \quad 0\le t\le t_{j-1},\label{eq:physical-layer-transverse-endpoints-velocity}\\
 \xi_{n,j}(0,y,\theta)=\xi_{n,j}(t_{j-1},y,\theta)=0 .\label{eq:physical-layer-transverse-endpoints-boundary}
 \end{gather}
\end{subequations}
As in the paragraph on the amplitude equation in Section~\ref{subsec:physical-layer-leading}, one can show that $ k_{n,j}$ satisfies \eqref{gm-5} on $[0,t_{j-1}]$.
It is easy to check that $\p_t\xi_{n,j}(\cdot,y,\theta)\in H^1((0,t_{j-1});\R^2)$, so one can take its continuous representative on $[0,t_{j-1}]$.
Next, take
\begin{equation*}
 k_{n,j}(t_{j-1},X_{j-1}(t_{j-1},y),\theta)
 =\mathbf M_j(t_{j-1},y)\p_t\xi_{n,j}(t_{j-1},y,\theta)
\end{equation*}
as the initial value and extend $k_{n,j}$ to $[t_{j-1},T_j]$ by solving \eqref{gm-5}.

For $j\ge3$, since $\Pi_j$ and $X_{j-1}$ are independent of $\theta$,
one has $\overline{f_{n,j}}=0$. As $a_y$ is also independent of $\theta$,
taking the angular average of \eqref{gm-6} gives $a_y(\overline{\xi_{n,j}},\zeta)=0$,
and $\overline{\xi_{n,j}}$ vanishes at both endpoints.
Uniqueness of the solution to the variational problem implies $\overline{\xi_{n,j}}=0$.
It then follows from \eqref{eq:physical-layer-transverse-endpoints-velocity} that $\overline{k_{n,j}}=0$ holds on $[0,t_{j-1}]$.

Taking the angular average of \eqref{gm-5} gives an equation with zero source term.
For $j\ge3$, its initial value at $t_{j-1}$ is zero.
For $j=2$, its initial value at $t=0$ is zero.
By uniqueness of the solution to the transport equation, $\overline{K_{n,j}}=0$ holds on $[0,T_j]$.

\paragraph{\textbf{Finally determine $P_{n+1,j}$.}}
By the preceding two steps, the sum of all terms except the first on the left-hand side of \eqref{eq:physical-layer-profile-recursion}
has zero angular average and zero projection under $\Pi_j$.
Thus one can take the following expression in that equation
\begin{equation}\label{eq:physical-layer-acoustic-equation}
 P_{n+1,j}=-\p_\theta^{-1}\cA_j^{-1}(\mathbf{I}_4-\Pi_j)
   \big(\cL_{j-1}V_{n,j}
       +\cB_{\nabla\phi_j}(\overline{V_{n,j}}+P_{n,j},\p_\theta V_{1,j})+F_{n,j}\big).
\end{equation}
Finally, set $V_{N_j,j}=P_{N_j,j}$. As in \eqref{gm-7}, all the remaining terms in the residual of
\begin{equation*}
	(v_j^a,h_j^a)
	=(v_{j-1},h_{j-1})+\sum_{n=1}^{N_j}\lambda_j^{-n}V_{n,j}(t,x,\lambda_j\phi_j(t,x))
\end{equation*} carry a factor $\lambda_j^{-k}$ for some integer $k\ge N_j$. This completes the construction of the approximation of order $N_j$ at layer $j$.

\subsection{Properties of the approximation of order \texorpdfstring{$N_j$}{Nj} at layer \texorpdfstring{$j$}{j}}\label{subsec:physical-layer-approximate-properties}

Suppose that the induction hypotheses in Section~\ref{subsec:physical-layer-induction} hold and take $L_1$ sufficiently large.
Fix the preceding solution, the scales $L_j,\nu_j$ and time parameters $t_{j-1},t_j,T_j$ at the current layer,
and the phase $\phi_j$ and amplitude $\vec a_j$ constructed in Section~\ref{subsec:physical-layer-leading}. The integers $N_j\ge6$ and $b_j\ge b_1$ remain to be chosen. There exists $\underline\lambda_j(N_j,b_j)\ge2$ depending on the data fixed above
such that all the estimates below in this subsection hold for every $\lambda_j\ge\underline\lambda_j(N_j,b_j)$.

\begin{lemma}[Supports of the profiles]\label{lem:physical-layer-profile-support}
	Suppose that the profiles are constructed according to \eqref{eq:physical-layer-second-profile} through
	\eqref{eq:physical-layer-acoustic-equation}, where $V_{N_j,j}=P_{N_j,j}$.
	For $2\le n\le N_j$ and each $(t,\theta)\in[0,T_j]\times\T$, one has
	\begin{equation}\label{eq:physical-layer-profile-support}
		\supp_x\bigl((K_{n,j}+P_{n,j})(t,\cdot,\theta)\bigr)
		\subseteq\{x\in\R^3:|X_{j-1}^{-1}(t,x)|\le\nu_j/2\}
		\subseteq\{x\in\R^3:|x|\le r_j\},
	\end{equation}
	where $r_j$ is given by \eqref{eq:physical-layer-physical-support-radius}.
\end{lemma}

\begin{proof}
See Appendix~\ref{subsec:appendix-proof-physical-layer-profile-support}.
\end{proof}

\begin{lemma}[Parity and state of the approximate solution]
\label{lem:physical-layer-approximate-state}
For $(t,x)\in[0,T_j]\times\R^3$, the approximate solution satisfies
\begin{subequations}\label{eq:physical-layer-approximate-state}
 \begin{gather}
 v_j^a(t,-x)=-v_j^a(t,x),\quad h_j^a(t,-x)=h_j^a(t,x),\label{eq:physical-layer-approximate-state-parity}\\
 \f12\le1-2h_j^a(t,x)\le2,\quad
 |v_j^a(t,x)|\le\f12\sqrt{1-2h_j^a(t,x)}.\label{eq:physical-layer-approximate-state-bounds}
 \end{gather}
\end{subequations}
\end{lemma}

\begin{proof}
See Appendix~\ref{subsec:appendix-proof-physical-layer-approximate-state}.
\end{proof}

As in \eqref{eq:seed-approximate-density-residuals}, define the approximate density and the residuals by
\begin{equation}\label{eq:physical-layer-approximate-density-residuals}
 \rho_j^a=(1-2h_j^a)^{-1/2},\quad
 e_j^a=\cN_v(v_j^a,h_j^a),\quad
 \mathfrak m_j^a=\f{\cN_h(v_j^a,h_j^a)}{1-2h_j^a}.
\end{equation}

\begin{lemma}[Upper bound for the Hessian of $h_j^a$ plus the residual terms]
\label{lem:physical-layer-approximate-curvature}
Taking $e_j^a,\mathfrak m_j^a$ as in \eqref{eq:physical-layer-approximate-density-residuals}
and writing $\operatorname{sym}\mathbf{M}=(\mathbf{M}+\mathbf{M}^{\mathsf T})/2$.
Then there exists $K_j^a\ge0$ such that
\begin{equation}\label{eq:physical-layer-approximate-effective-curvature}
 \begin{gathered}
 \nabla^2h_j^a+\operatorname{sym}(\mathfrak m_j^a\nabla v_j^a-\nabla e_j^a)
 \le K_j^a \mathbf{I}_3,\quad (t,x)\in[0,T_j]\times\R^3,\\
 T_j^2 K_j^a \exp\big(\norm{\mathfrak m_j^a}_{L^1([0,T_j];L^\infty(\R^3))}\big)
 \le\f{\pi^2}4,\quad
 \norm{\mathfrak m_j^a}_{L^1([0,T_j];L^\infty(\R^3))}\le\f1{16}.
 \end{gathered}
\end{equation}
\end{lemma}

\begin{proof}
See Appendix~\ref{subsec:appendix-proof-physical-layer-approximate-curvature}.
\end{proof}

\begin{lemma}[Radial envelope of the approximate solution]
\label{lem:physical-layer-approximate-radial}
Retain the radial smallness parameter $n_*>0$ chosen in \textbf{Step 5} of Section~\ref{subsec:physical-seed-right-inverse}.
There exists a bounded, nonnegative, nonincreasing function $B_j^a:[0,\infty)\to[0,\infty)$ such that
\begin{equation}\label{eq:physical-layer-approximate-radial}
 \begin{gathered}
 |\p_{t,x}(v_j^a,\rho_j^a)(t,x)|
 +|\nabla v_j^a(t,x)-(\nabla v_j^a(t,x))^{\mathsf T}|+|\mathfrak m_j^a(t,x)|
 \le B_j^a(|x|),\quad(t,x)\in[0,T_j]\times\R^3,\\
 \norm{B_j^a}_{L^1(0,\infty)}+T_j^{3/4}\norm{B_j^a}_{L^4(0,\infty)}
 \le\f58 n_*.
 \end{gathered}
\end{equation}
\end{lemma}

\begin{proof}
See Appendix~\ref{subsec:appendix-proof-physical-layer-approximate-radial}.
\end{proof}

\begin{lemma}[Flow map of the approximate solution]
\label{lem:physical-layer-approximate-flow}
Let $X_j^a$ be the flow map of $v_j^a$. Then
\begin{equation}\label{eq:physical-layer-approximate-flow-bounds}
 \sup_{0\le t\le T_j}
 \big(\norm{\nabla_y X_j^a(t)}_{L^\infty(\R^3)}
     +\norm{(\nabla_y X_j^a(t))^{-1}}_{L^\infty(\R^3)}\big)\le C_j.
\end{equation}
\end{lemma}

\begin{proof}
See Appendix~\ref{subsec:appendix-proof-physical-layer-approximate-flow}.
\end{proof}

\begin{lemma}[Choice of the radius of the spatial weight]
\label{lem:physical-layer-weight-radius}
One can choose the radius $R_j$ of the spatial weight independently of $\lambda_j$ so that
\begin{equation}\label{eq:physical-layer-radii}
 \max\{1,T_j,R_{j-1},R_{{\rm mean},j}\}\le R_j,\quad
 \log R_j\le C L_j^{1/4}.
\end{equation}
\end{lemma}

\begin{proof}
See Appendix~\ref{subsec:appendix-proof-physical-layer-weight-radius}.
\end{proof}

At this layer, we use the following parameters for all the spaces $E_b,F_b,\mathcal E_{\mathfrak a}$ and $\mathcal F_{\mathfrak a}$.
\begin{equation}\label{eq:physical-layer-newton-spaces}
 \begin{gathered}
 G_j=1+\log\lambda_j,\\
 (T,\lambda,R,b^*,G)=(T_j,\lambda_j,R_j,b_j+6,G_j).
 \end{gathered}
\end{equation}

\begin{lemma}[Estimates for the approximate solution and the residual]
\label{lem:physical-layer-approximate-Newton-data}
For fixed $b_j,N_j$ and sufficiently large $\lambda_j$, it holds that
\begin{equation}\label{eq:physical-layer-approximate-Newton-budget}
 \norm{(v_j^a,h_j^a)}_{\mathcal E_1}
 +\lambda_j^{N_j}\norm{\cN(v_j^a,h_j^a)}_{\mathcal F_1}\le e^{G_j}.
\end{equation}
\end{lemma}

\begin{proof}
See Appendix~\ref{subsec:appendix-proof-physical-layer-approximate-Newton-data}.
\end{proof}

\subsection{A right inverse for the equations linearized about the approximate solution at layer \texorpdfstring{$j$}{j}}
\label{subsec:physical-layer-right-inverse}

We follow the construction in Section~\ref{subsec:physical-seed-right-inverse}.
Choosing the parameters of the function spaces as in \eqref{eq:physical-layer-newton-spaces}.
Let $1\le\mathfrak a<2$ and suppose that $z\in\mathcal E_{\mathfrak a}^0$ satisfies
\begin{equation}\label{eq:physical-layer-Newton-neighborhood}
	\norm{z}_{\mathcal E_{\mathfrak a}}\le1,\quad
	\norm{z}_{E_{b_j+6}}\le e^{-\gamma_{b_j}G_j}.
\end{equation}
On $[0,T_j]\times\R^3$, set $(v,h)=(v_j^a,h_j^a)+z$
and retain the notation $\rho,\mathbf{\Omega},\mathfrak m,\widetilde{\mathbf{H}}$ from \eqref{eq:seed-linear-background}.
We can take $\gamma_{b_j}$ sufficiently large and follow the argument in Section~\ref{subsec:physical-seed-right-inverse}
to verify the following conditions (see Appendix~\ref{sec:appendix-outer-proofs}).

\begin{itemize}
	\item By \eqref{eq:physical-layer-approximate-state-parity} and $z\in\mathcal E_{\mathfrak a}^0$, the velocity $v$ is odd and the enthalpy $h$ is even.
	It follows from \eqref{eq:appendix-layer-weight-neighborhood-state} that
	$\f13\le1-2h\le3$, $|v|\le\f23\sqrt{1-2h}$.
	
	\item The estimate \eqref{eq:appendix-layer-weight-neighborhood-curvature} gives the existence of $K_{\rm eff}\ge0$ such that
	\begin{equation*}
		\operatorname{sym}\widetilde{\mathbf{H}}\le K_{\rm eff}\mathbf{I}_3,\quad
		T_j^2K_{\rm eff}\exp\big(\norm{\mathfrak m}_{L^1([0,T_j];L^\infty(\R^3))}\big)
		\le\f{\pi^2}{2}.
	\end{equation*}
	
	\item In view of \eqref{eq:appendix-layer-weight-neighborhood-radial}, one can choose a bounded, nonnegative, nonincreasing radial envelope $B:[0,\infty)\to[0,\infty)$ such that
	\begin{equation*}
		\begin{gathered}
			|\p_{t,x}(v,\rho)(t,x)|+|\mathbf{\Omega}(t,x)|+|\mathfrak m(t,x)|\le B(|x|),\\
			\norm{B}_{L^1(0,\infty)}+T_j^{3/4}\norm{B}_{L^4(0,\infty)}\le n_*.
		\end{gathered}
	\end{equation*}
	
	\item Taking $s=0$ in \eqref{eq:appendix-layer-newton-flow-jacobians}
	yields the first order derivative estimates for the flow map of $v$ and its inverse.
	Combining \eqref{eq:physical-layer-approximate-Newton-budget} and \eqref{eq:physical-layer-Newton-neighborhood} gives $\norm{(v,h)}_{\mathcal E_{\mathfrak a}}\le e^{G_j}+1$.
	
	\item Choose $R_j$ as in \eqref{eq:appendix-layer-weight-radius-choice}.
	The same argument as in \eqref{gaomu-1} shows that the contraction factor for the weighted iteration is at most $1/2$ uniformly for all $z$ satisfying \eqref{eq:physical-layer-Newton-neighborhood}.
\end{itemize}

The construction in Section~\ref{subsec:physical-seed-right-inverse} gives
an unweighted right inverse $\cG^\rho_{(v,h)}$ for \eqref{eq:seed-linear-density-mass}
and a weighted right inverse $\cG_j(z)$ for $\cN'(v,h)$.
For any $0<\delta\le2-\mathfrak a$ and $f\in\mathcal F_{\mathfrak a}^0$, one has
\begin{equation}\label{eq:physical-layer-uniform-linear-inverse}
	\begin{gathered}
		\cN'(v,h)\cG_j(z)f=f,\quad
		\cG_j(z)f\in\mathcal E_{\mathfrak a+\delta}^0,\\
		\norm{\cG_j(z)f}_{\mathcal E_{\mathfrak a+\delta}}
		\le e^{C_{b_j}^{\rm lin}G_j\delta^{-15}}\norm{f}_{\mathcal F_{\mathfrak a}}.
	\end{gathered}
\end{equation}
The constants $\gamma_{b_j}$ and $C_{b_j}^{\rm lin}$ can be fixed before $N_j$ is chosen and are independent of $\lambda_j$.
Taking $\gamma_{\rm ball}=\gamma_{b_j}$ and $C\ge C_{b_j}^{\rm lin}$
gives condition~\textup{(ii)} of Lemma~\ref{lem:prelim-direct-newton}.

\subsection{Correction of the approximate solution by Newton iteration}\label{subsec:physical-full-step}

Choosing the parameters of the function spaces as in \eqref{eq:physical-layer-newton-spaces}.
On $[0,T_j]$, set $\Phi_j(z)=\cN\big((v_j^a,h_j^a)+z\big)$.
As in Section~\ref{subsec:physical-newton}, we verify the conditions of Lemma~\ref{lem:prelim-direct-newton} one by one.

\begin{enumerate}[label=\textup{(\roman*)},leftmargin=*]
 \item \emph{The residual map.}
 By \eqref{eq:physical-layer-approximate-Newton-budget}, for every integer $b\ge b_j+6$ one has
 $(v_j^a,h_j^a)\in E_{b+1}$.
 Using \eqref{eq:physical-layer-approximate-state-parity} and arguing as in the verification of condition~\textup{(i)} in Section~\ref{subsec:physical-newton}, one finds that $\Phi_j:E_{b+1}^0\to F_b^0$ is a continuous quadratic polynomial.
 It follows from \eqref{eq:common-quadratic-identity} that
 \begin{equation}\label{eq:physical-layer-Newton-map}
  \Phi_j(z+w)=\Phi_j(z)+\Phi_j'(z)w+\cB(w,w),
  \quad z,w\in E_{b+1}^0.
 \end{equation}

 \item \emph{The right inverse.}
 With $\gamma_{\rm ball}=\gamma_{b_j}$, the condition \eqref{eq:direct-newton-neighborhood} is precisely
 \eqref{eq:physical-layer-Newton-neighborhood}.
Due to $\Phi_j'(z)=\cN'((v_j^a,h_j^a)+z)$, the estimate \eqref{eq:physical-layer-uniform-linear-inverse} gives \eqref{eq:direct-newton-loss-bounds} with constant $C_{b_j}^{\rm lin}$.

 \item \emph{The quadratic remainder.}
 The identity \eqref{eq:physical-layer-Newton-map} implies that $\f12\Phi_j''(0)(w,w)=\cB(w,w)$.
 Taking the parameters in \eqref{eq:physical-layer-newton-spaces} in Lemma~\ref{lem:physical-allorder-quadratic}, one obtains \eqref{eq:direct-newton-quadratic-bound} from \eqref{eq:seed-uniform-quadratic-remainder} with constant $C_{b_j+6}^{\rm quad}$.

 \item \emph{The initial residual.}
 In view of the parity properties in condition~\textup{(i)} and \eqref{eq:physical-layer-approximate-Newton-budget}, one has
 \begin{equation*}
  \Phi_j(0)=\cN(v_j^a,h_j^a)\in\mathcal F_1^0,\quad
  \norm{\Phi_j(0)}_{\mathcal F_1}\le e^{-N_j\log\lambda_j+G_j}.
 \end{equation*}
 Thus one takes $\mathcal K=N_j\log\lambda_j$ and $B=1$ in \eqref{eq:direct-newton-initial-residual}.
\end{enumerate}

\paragraph{\textbf{Choice of the parameters $N_j$ and $b_j$.}}
The frequency $\lambda_j=e^{L_j^{3/8}}$ has already been prescribed by \eqref{eq:physical-outer-scales}.
The aim is to choose the order of differentiation $b_j$ and the truncation order $N_j$ so that this frequency meets the lower bound $\underline\lambda_j(N_j,b_j)$ required for the approximate solution and the right inverse estimate.
For every integer $b\ge b_1$, taking in Lemma~\ref{lem:prelim-direct-newton} the parameters $b^*=b+6$ and
\begin{equation*}
 \begin{gathered}
 C=\max\{C_b^{\rm lin},C_{b+6}^{\rm quad}\},\quad
 B=1,\quad \gamma_{\rm ball}=\gamma_b,\\
 K_b=C_{\rm Newt}=2+3C\sum_{k=0}^\infty 2^{-(k+1)}\delta_k^{-15}.
 \end{gathered}
\end{equation*}
The step sizes $\delta_k$ are given by \eqref{eq:direct-newton-scale-schedule}.
Choose an integer $D_b>b+6+(1+1/\log2)K_b$ and set
\begin{equation}\label{eq:physical-layer-newton-threshold}
 N(b)=\max\big\{6,\ b+20+D_b,\
 \big\lceil\big(1+\f1{\log2}\big)(1+K_b+\gamma_b)\big\rceil\big\}.
\end{equation}

\begin{lemma}[Choice of parameters at layer $j$]\label{lem:physical-layer-newton-parameters}
Suppose that $j\ge2$ and that the induction hypotheses in Section~\ref{subsec:physical-layer-induction} hold.
There exists a nondecreasing function $C(b)\ge\max\{b,N(b),D_b\}$ independent of $j$ and $L_1$.
For $L_1$ sufficiently large, taking
\begin{equation}\label{eq:physical-layer-order-choice}
 b_j=\max\{b\in\N:b\ge b_1,\ C(b)\le L_j^{1/16}\},\quad N_j=N(b_j).
\end{equation}
Then $b_j\uparrow\infty$, and the frequency given by \eqref{eq:physical-outer-scales} satisfies
\begin{equation}\label{eq:physical-layer-frequency-cost}
 \log C_j+\log\underline\lambda_j(N_j,b_j)
 \le C(b_j)L_j^{1/4}\le L_j^{-1/16}\log\lambda_j .
\end{equation}
In particular, $\lambda_j\ge\underline\lambda_j(N_j,b_j)$.
For any fixed $\delta>0$, upon increasing $L_1$, one has $C_j\le\lambda_j^\delta$ for all $j\ge2$.

With $G_j$ as in \eqref{eq:physical-layer-newton-spaces}, one has
\begin{equation}\label{eq:physical-layer-newton-precision}
 N_j\log\lambda_j\ge(1+K_{b_j}+\gamma_{b_j})G_j,\quad
 N_j-D_{b_j}\ge b_j+20.
\end{equation}
\end{lemma}
\begin{proof}
The proof of Lemma~\ref{lem:physical-layer-newton-parameters} is given in Appendix~\ref{subsec:appendix-layer-newton-parameters}.
\end{proof}

\paragraph{\textbf{Application of Newton iteration.}}
Choosing $b_j$ and $N_j$ according to \eqref{eq:physical-layer-order-choice}.
It follows from \eqref{eq:physical-layer-frequency-cost} and \eqref{eq:physical-layer-newton-precision} that the prescribed $\lambda_j$ meets the lower bound on the frequency and that $\mathcal K=N_j\log\lambda_j$ satisfies the requirements of Lemma~\ref{lem:prelim-direct-newton}.
In \eqref{eq:direct-newton-iteration}, taking $\Phi=\Phi_j$ and $\cG(z)=\cG_j(z)$.
By Lemma~\ref{lem:prelim-direct-newton}, the iteration converges in $\mathcal E_{\mathfrak a_\infty}^0$ to $z_j$, and it holds that
\begin{equation}\label{eq:physical-layer-newton-iteration}
 \Phi_j(z_j)=0,\quad
 \norm{z_j}_{\mathcal E_{\mathfrak a_\infty}}\le\lambda_j^{-N_j}e^{K_{b_j}G_j}.
\end{equation}
Arguing as in the proof of Lemma \ref{lem:physical-correction}, one deduces from \eqref{eq:physical-layer-newton-iteration} that
\begin{equation}\label{eq:physical-layer-exact-correction-bounds}
 \begin{aligned}
  \max_{0\le r\le2}
  \|\varpi_{R_j}\p_t^r z_j\|_{C([0,T_j];H^{b_j+6-r}(\R^3;\R^4))}
  \le\lambda_j^{b_j+6}\norm{z_j}_{\mathcal E_{\mathfrak a_\infty}}
  \le\lambda_j^{-N_j+D_{b_j}}\le\lambda_j^{-b_j-20}.
 \end{aligned}
\end{equation}

In view of \eqref{eq:physical-layer-finite-expansion}, define the exact solution at layer $j$ by
\begin{equation}\label{eq:physical-full-layer}
 (v_j,h_j)=(v_j^a,h_j^a)+z_j
 =(v_{j-1},h_{j-1})+\sum_{n=1}^{N_j}\lambda_j^{-n}V_{n,j}(t,x,\lambda_j\phi_j(t,x))+z_j .
\end{equation}
Note that the relation \eqref{eq:physical-layer-newton-iteration} gives $\cN(v_j,h_j)=0$.
Setting $t=0$ in \eqref{eq:physical-full-layer} and using \eqref{eq:physical-layer-amplitude} and $z_j\in\mathcal E_{\mathfrak a_\infty}^0$, one finds that the initial data for $(v_j,h_j)$ satisfy
\begin{equation}\label{eq:physical-initial-recursion}
 \begin{gathered}
  (v_j,h_j)(0,x)=(v_{j-1},h_{j-1})(0,x)
  +\sum_{n=1}^{N_j}\lambda_j^{-n}V_{n,j}(0,x,\lambda_j\phi_j(0,x))+z_j(0,x),\\
  V_{1,j}(0,x,\theta)
  =\big(A_j\chi_{\rm osc}(e^{8L_j^{1/4}}x)\vec{\mathrm{a}}_j(0,x)f_{\nu_j}(\theta),0\big),
  \quad (z_j)_h(0,x)=0 .
 \end{gathered}
\end{equation}
This completes the construction of the exact solution at layer $j$.

\subsection{Properties of the exact solution at layer \texorpdfstring{$j$}{j}}\label{subsec:physical-layer-exact-properties}

Define $\rho_j=(1-2h_j)^{-1/2}$ and let $X_j$ be the flow map of $v_j$.

\begin{lemma}[State of the exact solution at layer $j$ and its structure at the origin]\label{lem:physical-layer-exact-properties}
With the parameters chosen according to \eqref{eq:physical-outer-scales} and \eqref{eq:physical-layer-order-choice},
the exact solution given by \eqref{eq:physical-full-layer} exists and is smooth on $[0,T_j]\times\R^3$ and satisfies
\begin{equation}\label{eq:physical-layer-exact-state-parity}
 \begin{gathered}
 v_j(t,-x)=-v_j(t,x),\quad h_j(t,-x)=h_j(t,x),\quad X_j(t,0)=0,\\
 \f12\le\rho_j(t,x)\le2,\quad
 |v_j(t,x)|\le\f23\sqrt{1-2h_j(t,x)},\quad (t,x)\in[0,T_j]\times\R^3 .
 \end{gathered}
\end{equation}
The velocity and the enthalpy satisfy the estimate
\begin{equation}\label{eq:physical-layer-exact-size}
 \norm{v_j}_{L^\infty([0,T_j]\times\R^3)}\ls\ve_1,\quad
 \norm{h_j}_{L^\infty([0,T_j]\times\R^3)}\ls\ve_1^2 .
\end{equation}
In the frame \eqref{eq:physical-frame}, the shear coefficient satisfies
\begin{subequations}\label{eq:physical-layer-actual-shear}
 \begin{gather}
 \mathfrak s_j(t)=\f{|\vec a_j(t,0)|\,|(\nabla\phi_j)(t,0)|}{\nu_j},
 \quad \mathfrak s_j(t_j)=\ve_1e^{L_j^{1/4}},\label{eq:physical-layer-actual-shear-size}\\
 \f{\dot{\mathfrak s}_j}{\mathfrak s_j}
 =-p_j^{\rm fr}\cdot(\nabla v_{j-1})(t,0)p_j^{\rm fr}
 -q_j^{\rm fr}\cdot(\nabla v_{j-1})(t,0)q_j^{\rm fr}.\label{eq:physical-layer-actual-shear-evolution}
 \end{gather}
\end{subequations}
For $0\le t\le T_j$, the quantities $p_j^{\rm fr}$ and $q_j^{\rm fr}$ in the frame \eqref{eq:physical-frame} satisfy
\begin{equation}\label{eq:physical-layer-frame-evolution}
	\begin{aligned}
		\dot p_j^{\rm fr}
		&=-(\nabla v_{j-1})(t,0)^{\mathsf T}p_j^{\rm fr}
		+\big(p_j^{\rm fr}\cdot(\nabla v_{j-1})(t,0)p_j^{\rm fr}\big)p_j^{\rm fr},\\
		\dot q_j^{\rm fr}
		&=-(\nabla v_{j-1})(t,0)q_j^{\rm fr}
		+2\big(p_j^{\rm fr}\cdot(\nabla v_{j-1})(t,0)q_j^{\rm fr}\big)p_j^{\rm fr}
		+\big(q_j^{\rm fr}\cdot(\nabla v_{j-1})(t,0)q_j^{\rm fr}\big)q_j^{\rm fr}.
	\end{aligned}
\end{equation}
The gradient at the origin satisfies
\begin{subequations}\label{eq:physical-center-update}
 \begin{gather}
 \nabla v_j(t,0)=\nabla v_{j-1}(t,0)
 +\mathfrak s_j(t)q_j^{\rm fr}(t)(p_j^{\rm fr}(t))^{\mathsf T}+\mathbf{E}_j(t),\label{eq:physical-center-update-gradient}\\
 \sup_{0\le t\le T_j}|\mathbf{E}_j(t)|\le\ve_1\lambda_j^{-1/4} .\label{eq:physical-center-update-error}
 \end{gather}
\end{subequations}
At the target time $t_j$, one has
\begin{equation}\label{eq:physical-layer-activation-bounds}
 \begin{gathered}
 (p_j^{\rm fr}(t_j))^{\mathsf T}
 [\nabla v_{j-1}(t_j,0)+\mathbf{E}_j(t_j)]p_j^{\rm fr}(t_j)<0,\\
 |\nabla v_{j-1}(t_j,0)+\mathbf{E}_j(t_j)|\le\f{\ve_1e^{L_j^{1/4}}}{L_j},\quad
 t_j^{-1}\le\ve_1e^{L_j^{1/4}} .
 \end{gathered}
\end{equation}
Taking $i=j$ in \eqref{eq:physical-a-beta} gives the coupling coefficients for the next layer, which satisfy
\begin{equation}\label{eq:physical-layer-frame-transfer-bounds}
 \f{\ve_1}{2}\le \alpha_{j+1}\le 2\ve_1,\quad \f12\le\beta_{j+1}L_j^2\le2 .
\end{equation}
\end{lemma}

\begin{proof}
See Appendix~\ref{subsec:appendix-proof-physical-layer-exact-properties}.
\end{proof}

\begin{lemma}[Radial estimates and derivative bounds for the exact solution and its flow map at layer $j$]
\label{lem:physical-layer-exact-flow-properties}
There exists a nonnegative nonincreasing function $B_j^\Delta:[0,\infty)\to[0,\infty)$ such that
\begin{equation}\label{eq:physical-radial-gradient}
 |\p_{t,x}(v_j-v_{j-1},\rho_j-\rho_{j-1})(t,x)|
 +|\nabla(h_j-h_{j-1})(t,x)|\le B_j^\Delta(|x|),
 \quad (t,x)\in[0,T_j]\times\R^3.
\end{equation}
The sum of the norms of $B_i^\Delta$ over $2\le i\le j$ satisfies the following bound
\begin{equation}\label{eq:physical-radial-budget}
 \sum_{i=2}^{j}\big(
 \norm{B_i^\Delta}_{L^1(0,\infty)}+T_1^{3/4}\norm{B_i^\Delta}_{L^4(0,\infty)}
 \big)\le\ve_1^2 .
\end{equation}
Set $B_j(r)=B_1(r)+3\sum_{i=2}^j B_i^\Delta(r)$ ($r\ge0$), where $B_1$ is given in \eqref{eq:physical-seed-exact-radial}.
Then
\begin{equation}\label{eq:physical-layer-exact-radial}
 \begin{gathered}
 |\p_{t,x}(v_j,\rho_j)(t,x)|+|\nabla v_j(t,x)-(\nabla v_j(t,x))^{\mathsf T}|
 \le B_j(|x|),\quad (t,x)\in[0,T_j]\times\R^3,\\
 \norm{B_j}_{L^1(0,\infty)}+T_1^{3/4}\norm{B_j}_{L^4(0,\infty)}\le\f{n_*}{2}.
 \end{gathered}
\end{equation}
The Hessian of the enthalpy satisfies
\begin{equation}\label{eq:physical-positive-curvature}
 T_1^2\max\big\{0,
 \sup_{\substack{1\le i\le j,\ 0\le t\le T_i\\x\in\R^3}}
 \lambda_{\max}(\nabla^2h_i(t,x))\big\}\le\f14.
\end{equation}
We also have the following bounds on $\nabla v_j$ and $\nabla^2h_j$
\begin{subequations}\label{eq:physical-layer-gradient-Hessian-bounds}
 \begin{gather}
 \norm{\nabla v_j}_{L^\infty([0,T_j]\times\R^3)}\ls\ve_1e^{L_j^{1/4}},\quad j\ge2,\label{eq:physical-layer-gradient-Hessian-bounds-velocity}\\
 \norm{\nabla^2h_2}_{L^\infty([0,T_2]\times\R^3)}
 \ls\ve_1^2L_1^{1000}e^{L_2^{1/4}},\label{eq:physical-layer-gradient-Hessian-bounds-second-layer}\\
 \norm{\nabla^2h_j}_{L^\infty([0,T_j]\times\R^3)}
 \ls\ve_1^2e^{L_j^{1/4}+L_{j-1}^{1/4}},\quad j\ge3 .\label{eq:physical-layer-gradient-Hessian-bounds-higher-layers}
 \end{gather}
\end{subequations}
For each $t\in[0,T_j]$, the map $X_j(t,\cdot)$ is a smooth diffeomorphism of $\R^3$.
With $R_j$ as in \eqref{eq:physical-layer-radii}, for each integer $m\ge0$ and each
$f\in\{v_j,h_j,X_j-\mathrm{id},X_j^{-1}-\mathrm{id},\nabla X_j-\mathbf{I}_3,(\nabla X_j)^{-1}-\mathbf{I}_3\}$,
one has
\begin{equation}\label{eq:physical-layer-inductive-derivative-class}
		\max_{0\le r\le2}\sup_{0\le t\le T_j}
		\norm{\varpi_{R_j}\nabla^m\p_t^r f(t)}_{L^2(\R^3)\cap L^\infty(\R^3)}
	\le (m!)^2e^{2L_j^{7/16}(1+m^{16})}.
\end{equation}
\end{lemma}

\begin{proof}
See Appendix~\ref{subsec:appendix-proof-physical-layer-exact-flow-properties}.
\end{proof}

\begin{lemma}\label{lem:physical-history-small}
With the parameters chosen according to \eqref{eq:physical-outer-scales} and \eqref{eq:physical-layer-order-choice},
for $j\ge2$ and every integer $0\le b\le b_j$, it holds that
\begin{equation}\label{eq:physical-history-small}
 \sup_{0\le t\le t_{j-1}}
 \big(\norm{(v_j-v_{j-1})(t)}_{H^b(\R^3)}
 +\norm{(h_j-h_{j-1})(t)}_{H^b(\R^3)}\big)
 \le\lambda_j^{-1}.
\end{equation}
\end{lemma}

\begin{proof}
See Appendix~\ref{subsec:appendix-proof-physical-history-small}.
\end{proof}

Lemmas~\ref{lem:physical-layer-exact-properties} and~\ref{lem:physical-layer-exact-flow-properties}, together with the frame \eqref{eq:physical-frame} and the radii of the spatial weights in \eqref{eq:physical-layer-radii}, imply that all the induction hypotheses in Section~\ref{subsec:physical-layer-induction} hold for $i=j$.

\section{Construction of the limiting solution and proof of Theorem \ref{thm:round7-small-Hs-blowup}}\label{sec:physical-limit}

\subsection{Construction of the limiting solution}

\paragraph{\textbf{Limit of the target times.}}\label{subsec:physical-time-limit}
By \eqref{eq:physical-layer-time-nesting}, the sequence $t_j$ is increasing and bounded above by $T_1$. Set $T_\infty=\lim_{j\to\infty}t_j$.
Taking $j=i+1$ in \eqref{eq:physical-time-increment-bounds} and then using \eqref{eq:physical-time-interval-choices} and \eqref{eq:physical-time-increment-ratio} yields
\begin{equation*}
 \begin{gathered}
  0<t_{i+1}-t_i\le\f13(T_i-t_i),\quad
  0<T_{i+1}-t_{i+1}\le\f12(T_i-t_i),\quad i\ge2.
 \end{gathered}
\end{equation*}
Consequently, for $j\ge2$,
\begin{equation}\label{eq:physical-time-nesting}
 \begin{aligned}
  0<T_\infty-t_j
  =\sum_{i=j}^{\infty}(t_{i+1}-t_i)
  \le\f13\sum_{i=j}^{\infty}(T_i-t_i)
  \le\f23(T_j-t_j).
 \end{aligned}
\end{equation}
It follows from $T_j-t_j\le2^{-(j-2)}(T_2-t_2)\to0$ and \eqref{eq:physical-layer-time-nesting} that $T_j\downarrow T_\infty$.
Setting $j=2$ in \eqref{eq:physical-time-nesting} and recalling \eqref{eq:physical-seed-parameter-choice-scales}, one obtains
\begin{equation}\label{eq:physical-time-limit}
 0<t_2<T_\infty<T_2<T_1=\f{6L_1^{-498}}{\ve_1}\le\ve_1^{-1}.
\end{equation}

\paragraph{\textbf{Convergence of the solutions at successive layers.}}
In view of \eqref{eq:physical-layer-lengths} and \eqref{eq:physical-outer-scales}, upon increasing $L_1$ we have
\begin{equation*}
 \log\lambda_2\ge2,\quad
 \log\lambda_{i+1}=(\log\lambda_i)^2,\quad
 \lambda_{i+1}^{-1}\le\f12\lambda_i^{-1},\quad i\ge2.
\end{equation*}
The choice \eqref{eq:physical-layer-order-choice} ensures that $b_i\uparrow\infty$. For $i>j\ge1$ and $0\le b\le b_{j+1},\ b\in\N_0$, restricting \eqref{eq:physical-history-small} to $[0,t_j]$ yields
\begin{equation}\label{eq:physical-future-tail}
 \begin{aligned}
 \sum_{i>j}\sup_{0\le t\le t_j}
 \big(\norm{(v_i-v_{i-1})(t)}_{H^b(\R^3)}
    +\norm{(h_i-h_{i-1})(t)}_{H^b(\R^3)}\big)\le\sum_{i>j}\lambda_i^{-1}\le2\lambda_{j+1}^{-1}.
 \end{aligned}
\end{equation}
Taking $r=0,1$ in \eqref{eq:physical-layer-inductive-derivative-class}, one sees that for $i\ge2$, $\ds(v_i,h_i)\in\bigcap_{b\in\N_0}C([0,T_i];H^{b+1}(\R^3;\R^4))$.
Fixing $0<T<T_\infty$ and an integer $b\ge3$, and choosing $j\ge2$ such that $T\le t_j$ and $b_{j+1}\ge b+1$. By \eqref{eq:physical-future-tail}, for $\ell>i\ge j$ one has
\begin{equation*}
 \norm{(v_\ell-v_i,h_\ell-h_i)}_{C([0,T];H^{b+1}(\R^3))}
 \le2\lambda_{i+1}^{-1}.
\end{equation*}
Write
\begin{equation*}
	(v_\infty,h_\infty)=\lim_{i\to\infty}(v_i,h_i),
	\quad (t,x)\in[0,T_\infty)\times\R^3.
\end{equation*}
By uniqueness of the limit,
the resulting limit is independent of the choice of $T$ and $b$. Write the first two lines of \eqref{eq:physical-vh} as
\begin{equation*}
 \binom{v_i(t)}{h_i(t)}
 =\binom{v_i(0)}{h_i(0)}
 -\int_0^t
 \binom{v_i\cdot\nabla v_i+\nabla h_i}
       {v_i\cdot\nabla h_i+(1-2h_i)\Div v_i}(\tau)\dd\tau.
\end{equation*}
By Sobolev embedding and the product estimate, the integrand converges in $C([0,T];H^b(\R^3))$. Letting $i\to\infty$, we arrive at
\begin{equation}\label{eq:physical-reference-regularity}
 \begin{gathered}
 (v_i,h_i)\longrightarrow(v_\infty,h_\infty)
 \quad\text{in }C([0,T];H^{b+1}(\R^3)),\\
 (v_\infty,h_\infty)
 \in C([0,T];H^{b+1}(\R^3))
 \cap C^1([0,T];H^b(\R^3)).
 \end{gathered}
\end{equation}
The limit satisfies the first two lines of \eqref{eq:physical-vh}. Taking arbitrary $b\ge3$ and successively differentiating these two equations in time, one concludes that $(v_\infty,h_\infty)$ is smooth.

Setting $t=0$ in \eqref{eq:physical-future-tail} gives the corresponding series for the initial velocity and enthalpy.
For each $b\ge0$, the resulted two series converge in $H^b(\R^3;\R^3)$ and $H^b(\R^3)$, respectively,
\begin{equation}\label{eq:physical-limit-data}
 \begin{gathered}
 v_\infty(0)=v_1(0)+\sum_{i\ge2}(v_i-v_{i-1})(0),\\
 h_\infty(0)=h_1(0)+\sum_{i\ge2}(h_i-h_{i-1})(0).
 \end{gathered}
\end{equation}
It follows from \eqref{eq:physical-layer-lengths}, \eqref{eq:physical-outer-scales} and \eqref{eq:physical-seed-parameter-choice-scales} that for $L_1$ sufficiently large,
\begin{equation*}
 \lambda_2^{-1}\ve_1^{-2}
 =e^{-L_1^{3/8}}L_1^{2\Lambda(s+10+s/\eta)}\le2^{-3}.
\end{equation*}
Due to $b_i\ge b_1>\lceil s\rceil$, one can take $b=\lceil s\rceil$ and $t=0$ in \eqref{eq:physical-history-small} to obtain
\begin{equation}\label{eq:physical-each-initial-budget}
 \begin{aligned}
 \norm{(v_i-v_{i-1})(0)}_{H^s(\R^3)}
 +\norm{(h_i-h_{i-1})(0)}_{H^s(\R^3)}
 \le\lambda_i^{-1}\le2^{-i-1}\ve_1^2,\quad i\ge2.
 \end{aligned}
\end{equation}
Applying \eqref{eq:physical-each-initial-budget} and \eqref{eq:physical-seed-state-initial} to \eqref{eq:physical-limit-data} yields
\begin{equation}\label{eq:physical-reference-data-budget}
 \begin{aligned}
 &\norm{v_\infty(0)}_{H^s(\R^3)}+\norm{h_\infty(0)}_{H^s(\R^3)}\\
 &\le\norm{v_1(0)}_{H^s(\R^3)}+\norm{h_1(0)}_{H^s(\R^3)}
      +\sum_{i\ge2}2^{-i-1}\ve_1^2
 \ls_{s,\eta}\ve_1\lambda_1^s+\ve_1^2.
 \end{aligned}
\end{equation}

\paragraph{\textbf{Continuous extension of the state.}}
By \eqref{eq:physical-time-nesting} and \eqref{eq:physical-time-limit}, $T_\infty<T_i$ for every $i\ge1$.
Taking $m=0$ and $r=0,1$ in \eqref{eq:physical-seed-exact-derivative-class} and \eqref{eq:physical-layer-inductive-derivative-class}, one obtains
\begin{equation*}
 (v_i,h_i)\in C([0,T_\infty];C_0(\R^3)),\quad i\ge1.
\end{equation*}
For $x=r\omega$ with $r\ge0$ and $|\omega|=1$, integration of \eqref{eq:physical-radial-gradient} along the ray gives
\begin{equation*}
 |(v_i-v_{i-1},h_i-h_{i-1})(t,r\omega)|
 \le\int_r^\infty B_i^\Delta(u)\dd u,\quad 0\le t\le T_\infty,\ i\ge2 .
\end{equation*}
In view of \eqref{eq:physical-radial-budget}, one has
\begin{equation}\label{eq:physical-limit-radial-summability}
 \sum_{i\ge2}
 \norm{(v_i-v_{i-1},h_i-h_{i-1})}_{C([0,T_\infty];C_0(\R^3;\R^4))}
 \le\sum_{i\ge2}\norm{B_i^\Delta}_{L^1(0,\infty)}\le\ve_1^2 .
\end{equation}
On $[0,T_\infty)$, the sum of the series equals the limit in \eqref{eq:physical-reference-regularity} and hence provides a continuous extension of this limit to $T_\infty$.

Passing to the limit in \eqref{eq:physical-layer-exact-state-parity}, we obtain that on $[0,T_\infty]\times\R^3$,
\begin{subequations}\label{eq:physical-reference-parity-and-density}
 \begin{gather}
 v_\infty(t,-x)=-v_\infty(t,x),\quad h_\infty(t,-x)=h_\infty(t,x),\label{eq:physical-reference-parity-and-density-parity}\\
 \f14\le1-2h_\infty(t,x)\le4,\quad
 |v_\infty(t,x)|\le\f23\sqrt{1-2h_\infty(t,x)}.\label{eq:physical-reference-parity-and-density-state}
 \end{gather}
\end{subequations}
Set $\rho_\infty=(1-2h_\infty)^{-1/2}$. Combining \eqref{eq:physical-seed-state-size} and \eqref{eq:physical-limit-radial-summability} yields
\begin{subequations}\label{eq:physical-reference-state}
 \begin{gather}
 v_\infty\in C([0,T_\infty];C_0(\R^3;\R^3)),\quad
 h_\infty,\ \rho_\infty-1\in C([0,T_\infty];C_0(\R^3)),\label{eq:physical-reference-state-continuity}\\
 \norm{v_\infty}_{L^\infty([0,T_\infty]\times\R^3)}\ls\ve_1,\label{eq:physical-reference-state-velocity}\\
 \norm{h_\infty}_{L^\infty([0,T_\infty]\times\R^3)}
 +\norm{\rho_\infty-1}_{L^\infty([0,T_\infty]\times\R^3)}
 \ls\ve_1^2 .\label{eq:physical-reference-state-enthalpy-density}
 \end{gather}
\end{subequations}

\paragraph{\textbf{Vorticity at the origin.}}
Taking $b=3$ in \eqref{eq:physical-future-tail} and using $H^3(\R^3)\hookrightarrow W^{1,\infty}(\R^3)$, one finds
\begin{equation}\label{eq:physical-curl-tail}
 \sup_{0\le t\le t_j}
 \norm{\curl(v_\infty-v_j)(t)}_{L^\infty(\R^3)}
 \ls\lambda_{j+1}^{-1},\quad j\ge1.
\end{equation}
Set $t=t_j$ in \eqref{eq:physical-center-update-gradient}.
It follows from the identity $\curl[(p\cdot x)q]=p\times q$ for constant vectors $p,q$ that
\begin{equation*}
	\big|\curl(v_j-v_{j-1})(t_j,0)
	-\mathfrak s_j(t_j)
	\bigl(p_j^{\rm fr}(t_j)\times q_j^{\rm fr}(t_j)\bigr)\big|
	\le C|\mathbf{E}_j(t_j)|.
\end{equation*}
By \eqref{eq:physical-frame}, one has $p_j^{\rm fr}\times q_j^{\rm fr}=n_j^{\rm fr}$.
Using also the shear coefficient in \eqref{eq:physical-layer-actual-shear-size} and the error estimate in \eqref{eq:physical-center-update-error} gives
\begin{equation*}
	\big|\curl v_j(t_j,0)-\curl v_{j-1}(t_j,0)
	-\ve_1e^{L_j^{1/4}}n_j^{\rm fr}(t_j)\big|
	\le C\ve_1\lambda_j^{-1/4}.
\end{equation*}
We can use \eqref{eq:physical-layer-gradient-Hessian-bounds-velocity} to estimate the preceding layer and \eqref{eq:physical-curl-tail} to estimate the subsequent layers.
For $L_1$ sufficiently large, one deduces from \eqref{eq:physical-layer-lengths} and $\lambda_{j+1}^{-1}\le\lambda_2^{-1}\le2^{-3}\ve_1^2$ that
\begin{equation}\label{eq:physical-vorticity-growth}
	\begin{aligned}
		|\curl v_\infty(t_j,0)|
		&=\big|\big[\curl(v_j-v_{j-1})+\curl v_{j-1}
		+\curl(v_\infty-v_j)\big](t_j,0)\big|\\
		&\ge \big|\curl(v_j-v_{j-1})(t_j,0)\big|
		-\big|\curl v_{j-1}(t_j,0)\big|
		-\big|\curl(v_\infty-v_j)(t_j,0)\big|\\
		&\ge \ve_1e^{L_j^{1/4}}
		-C\big(\ve_1e^{L_{j-1}^{1/4}}
		+\ve_1\lambda_j^{-1/4}+\lambda_{j+1}^{-1}\big)\\
		&\ge \f14\ve_1e^{L_j^{1/4}}\longrightarrow\infty,\quad j\ge3.
	\end{aligned}
\end{equation}
The regularity in \eqref{eq:physical-reference-regularity} and the growth in \eqref{eq:physical-vorticity-growth} imply
that the maximal existence time of the smooth limiting solution is $T_\infty$.

Write $D_\infty=\p_t+v_\infty\cdot\nabla$ and $\omega_\infty=\curl v_\infty$.
Taking the curl of the first line in \eqref{eq:physical-vh} and rewriting the second as the density equation yield
\begin{equation*}
 \begin{gathered}
  D_\infty\omega_\infty=(\nabla v_\infty)\omega_\infty
                         -(\Div v_\infty)\omega_\infty,\\
  D_\infty\rho_\infty=-\rho_\infty\Div v_\infty.
 \end{gathered}
\end{equation*}
By \eqref{eq:physical-reference-parity-and-density-parity}, one has $v_\infty(t,0)=0$. Hence
\begin{equation}\label{eq:physical-limit-origin-vorticity}
 \f{\dd}{\dd t}\big(\f{\omega_\infty}{\rho_\infty}\big)(t,0)
 =(\nabla v_\infty)(t,0)\big(\f{\omega_\infty}{\rho_\infty}\big)(t,0).
\end{equation}
The uniqueness of solutions to the linear equation \eqref{eq:physical-limit-origin-vorticity}, together with \eqref{eq:physical-vorticity-growth}, implies that $\omega_\infty(0,0)\ne0$.

\subsection{Cutoff}\label{subsec:physical-limit-cutoff}

Use $\chi_0$ from \eqref{eq:physical-base-cutoff} to cut off the initial data given by \eqref{eq:physical-limit-data}. Throughout this subsection, retain the initial amplitude parameter $\ve_1$ given by \eqref{eq:physical-seed-parameter-choice}.

\begin{lemma}\label{lem:physical-cutoff}
 Let $(v_\infty,h_\infty)$ be the limiting solution constructed above. For any $s\ge0$, there exists $R>2$ such that
 \begin{subequations}\label{eq:physical-cutoff-data}
  \begin{gather}
   (v_{\rm ini},h_{\rm ini})(x)=\chi_0(x/R)(v_\infty,h_\infty)(0,x),\label{eq:physical-cutoff-data-definition}\\
   (v_{\rm ini},h_{\rm ini})\in C_0^\infty(\R^3),\quad
   \inf_{x\in\R^3}(1-2h_{\rm ini}(x))\ge\f14,\label{eq:physical-cutoff-data-regularity}\\
   \norm{v_{\rm ini}-v_\infty(0)}_{H^s(\R^3)}
   +\norm{h_{\rm ini}-h_\infty(0)}_{H^s(\R^3)}<\ve_1^2.\label{eq:physical-cutoff-data-error}
  \end{gather}
 \end{subequations}
 The solution $(v,h)$ of \eqref{eq:physical-vh} with the above initial data satisfies
 \begin{subequations}\label{eq:physical-cutoff-coincidence}
  \begin{gather}
   (v,h)=(v_\infty,h_\infty),
    \quad (t,x)\in[0,T_\infty)\times B(0,R/2-1),\label{eq:physical-cutoff-coincidence-local}\\
   T_{\max}=T_\infty.\label{eq:physical-cutoff-coincidence-lifespan}
  \end{gather}
 \end{subequations}
 Its velocity and enthalpy satisfy
 \begin{subequations}\label{eq:physical-cutoff-state}
  \begin{gather}
   \norm{v}_{L^\infty([0,T_\infty]\times\R^3)}
    \le\max\big\{\norm{v_\infty}_{L^\infty([0,T_\infty]\times\R^3)},\ve_1^2\big\},\label{eq:physical-cutoff-state-velocity}\\
   \norm{h}_{L^\infty([0,T_\infty]\times\R^3)}
    \le\max\big\{\norm{h_\infty}_{L^\infty([0,T_\infty]\times\R^3)},\ve_1^2\big\},\label{eq:physical-cutoff-state-enthalpy}\\
   1-2h\ge\f14\quad\text{on }[0,T_\infty]\times\R^3.\label{eq:physical-cutoff-state-positivity}
  \end{gather}
 \end{subequations}
 Moreover, for every integer $b\ge3$ and every $0<T<T_\infty$, one has
 \begin{subequations}\label{eq:physical-cutoff-extension}
  \begin{gather}
   (v,h)\in C([0,T];H^b(\R^3))
              \cap C^1([0,T];H^{b-1}(\R^3)),\label{eq:physical-cutoff-extension-sobolev}\\
   (v,h)\in C([0,T_\infty];C_0(\R^3)).\label{eq:physical-cutoff-extension-continuity}
  \end{gather}
 \end{subequations}
\end{lemma}

\begin{proof}
	\emph{Exterior initial data.}
	For $R>2$, define $(v_{\rm ini},h_{\rm ini})$ by \eqref{eq:physical-cutoff-data-definition} and take
	\begin{equation*}
		(v_{\rm ini}^{\rm e},h_{\rm ini}^{\rm e})(x)
		=(1-\chi_0(8x/R))(v_{\rm ini},h_{\rm ini})(x).
	\end{equation*}
	It follows from \eqref{eq:physical-reference-parity-and-density-state} and the definition \eqref{eq:physical-base-cutoff} of the cutoff function $\chi_0$ that
	\begin{equation*}
		\min\{1-2h_{\rm ini}(x),1-2h_{\rm ini}^{\rm e}(x)\}
		\ge\min\{1,1-2h_\infty(0,x)\}\ge\f14 .
	\end{equation*}
	For any integer $b\ge\max\{5,\lceil s\rceil\}$, the Leibniz formula and the convergence of the series in \eqref{eq:physical-limit-data} in $H^b$ give
	\begin{equation*}
		\begin{aligned}
			&\norm{v_{\rm ini}-v_\infty(0)}_{H^s(\R^3)}
			+\norm{h_{\rm ini}-h_\infty(0)}_{H^s(\R^3)}
			+\norm{(v_{\rm ini}^{\rm e},h_{\rm ini}^{\rm e})}_{H^4(\R^3;\R^4)}\\
			&\ls_b\sum_{|\alpha|\le b}
			\norm{\nabla^\alpha(v_\infty,h_\infty)(0)}
			_{L^2(\{x\in\R^3:|x|>R/8\})}\longrightarrow0,\quad R\to\infty .
		\end{aligned}
	\end{equation*}
	Choose $R$ sufficiently large so that \eqref{eq:physical-cutoff-data-error} holds.
	
	\noindent\emph{The exterior solution.}
	With initial data $	(v_{\rm ini}^{\rm e},h_{\rm ini}^{\rm e})$, the local existence theory gives a local solution $(v^{\rm e},h^{\rm e})$, and one can choose $c_0>0$ such that
	\begin{equation*}
		\norm{(v^{\rm e},h^{\rm e})(t)}_{H^4(\R^3;\R^4)}\le c_0
		\quad\Longrightarrow\quad \f12\le1-2h^{\rm e}(t,x)\le\f32
		\quad (x\in\R^3).
	\end{equation*}
	On this interval, define
	\begin{equation*}
		E_4(t)=\sum_{|\alpha|\le4}\int_{\R^3}
		\big((1-2h^{\rm e})|\nabla^\alpha v^{\rm e}|^2+|\nabla^\alpha h^{\rm e}|^2\big)(t,x)\dd x .
	\end{equation*}
	Write
	\begin{equation*}
		\mathbf{A}_0^{\rm e}=\operatorname{diag}((1-2h^{\rm e})\mathbf{I}_3,1),\quad
		\mathbf{A}_k^{\rm e}
		=\begin{pmatrix}
			(1-2h^{\rm e})(v^{\rm e})^k \mathbf{I}_3 & (1-2h^{\rm e})e_k\\
			(1-2h^{\rm e})e_k^{\mathsf T} & (v^{\rm e})^k
		\end{pmatrix},
		\quad 1\le k\le3 .
	\end{equation*}
	Multiplying the first line of \eqref{eq:physical-vh} by $1-2h^{\rm e}$ and combining it with the second, one obtains
	\begin{equation*}
		\mathbf{A}_0^{\rm e}\p_t\binom{v^{\rm e}}{h^{\rm e}}
		+\sum_{k=1}^3\mathbf{A}_k^{\rm e}\p_k\binom{v^{\rm e}}{h^{\rm e}}=0.
	\end{equation*}
	By the second line of \eqref{eq:physical-vh} and \eqref{eq:app2-sobolev-commutator}, one has
	\begin{equation*}
		\begin{gathered}
			\|\p_t\mathbf{A}_0^{\rm e}+\sum_{k=1}^{3}\p_k\mathbf{A}_k^{\rm e}\|_{L^\infty(\R^3)}
			\ls\|\nabla(v^{\rm e},h^{\rm e})\|_{L^\infty(\R^3)},\\
			\begin{aligned}
				\|\sum_{k=1}^{3}
					[\nabla^\alpha,(\mathbf{A}_0^{\rm e})^{-1}\mathbf{A}_k^{\rm e}]
					\p_k(v^{\rm e},h^{\rm e})\|_{L^2(\R^3)}
				\ls\|\nabla(v^{\rm e},h^{\rm e})\|_{L^\infty(\R^3)}
				\norm{(v^{\rm e},h^{\rm e})}_{H^4(\R^3)},\quad |\alpha|\le4.
			\end{aligned}
		\end{gathered}
	\end{equation*}
	The standard energy method (see Lemma~\ref{lem:app2-linear-hyperbolic}), together with $H^4(\R^3)\hookrightarrow W^{1,\infty}(\R^3)$, yields
	\begin{equation}\label{gm-34}
		\f{\dd}{\dd t}E_4(t)
		\ls\norm{\nabla(v^{\rm e},h^{\rm e})(t)}_{L^\infty(\R^3)}E_4(t)
		\ls E_4(t)^{3/2}.
	\end{equation}
	Choosing an absolute constant $C$ sufficiently large and increase $R$ so that
	\begin{equation*}
		2CT_\infty E_4(0)^{1/2}\le\f12,\quad
		2C E_4(0)^{1/2}\le\min\{c_0/2,\ve_1^2\}.
	\end{equation*}

	Suppose that $0\le t\le2T_\infty$ and that the fourth order energy estimate holds on $[0,t]$.
	It can be deduced from \eqref{gm-34} and $CtE_4(0)^{1/2}\le\f12$ that
	\begin{equation*}
		E_4(t)^{1/2}
		\le\f{E_4(0)^{1/2}}{1-CtE_4(0)^{1/2}}
		\le 2E_4(0)^{1/2}.
	\end{equation*}
	In view of $E_4^{1/2}\asymp\norm{(v^{\rm e},h^{\rm e})}_{H^4(\R^3)}$, the above fourth order energy estimate and the continuation criterion for symmetric hyperbolic systems, one obtains
	\begin{equation*}
		\begin{gathered}
			\sup_{0\le t\le2T_\infty}
			\norm{(v^{\rm e},h^{\rm e})(t)}_{H^4(\R^3)}\le c_0/2,\\
			\sup_{0\le t\le2T_\infty}
			\big(\norm{v^{\rm e}(t)}_{L^\infty(\R^3)}
			+\norm{h^{\rm e}(t)}_{L^\infty(\R^3)}\big)\le\ve_1^2 .
		\end{gathered}
	\end{equation*}
	The same fourth order energy estimate and continuation criterion allow one to extend the \(H^b\) solution to \(2T_\infty\) for every integer \(b\ge5\). By uniqueness, these solutions coincide and the exterior solution smoothly exists on $[0,2T_\infty]$.
	
	\noindent\emph{Finite propagation and gluing.}
	Set $(w,\sigma)=(v_\infty-v^{\rm e},h_\infty-h^{\rm e})$. Substituting the two solutions into the first two lines of \eqref{eq:physical-vh}
and subtracting the resulting equations yield
	\begin{equation}\label{gm-35}
		\begin{cases}
			D_\infty w+\nabla\sigma=-w\cdot\nabla v^{\rm e},\\
			D_\infty\sigma+(1-2h_\infty)\Div w
			=-w\cdot\nabla h^{\rm e}+2\sigma\Div v^{\rm e}.
		\end{cases}
	\end{equation}
	For a unit vector $\omega$, the characteristic speeds of \eqref{gm-35} in the direction $\omega$ are $v_\infty\cdot\omega$ and $v_\infty\cdot\omega\pm\sqrt{1-2h_\infty}$.
	By \eqref{eq:physical-reference-parity-and-density-state}, one has
	\begin{equation*}
		|v_\infty\cdot\omega|+\sqrt{1-2h_\infty}\le\f{10}3<4 .
	\end{equation*}
	Thus one may take $a=4$ in \eqref{eq:app2-hyperbolic-cone}.
	In addition, the definition \eqref{eq:physical-base-cutoff} of the cutoff function $\chi_0$ implies that $(w,\sigma)(0)=0$ on $R/4<|x|<R$.
	Taking $R>8(1+4T_\infty)$ and applying Lemma~\ref{lem:app2-linear-hyperbolic}, one obtains
	\begin{equation*}
		\begin{aligned}
			\big||x|-R/2\big|\le1,\quad 0\le t<T_\infty
			&\quad\Longrightarrow\quad
			\{y:|y-x|\le4t\}\subset\{y:R/4<|y|<R\}\\
			&\quad\Longrightarrow\quad (w,\sigma)(t,x)=0 .
		\end{aligned}
	\end{equation*}
	
	Choosing a smooth function $0\le\chi_*\le1$ such that $\chi_*(x)=1$ for $|x|\le R/2-1$ and
	$\chi_*(x)=0$ for $|x|\ge R/2+1$. Set
	\begin{equation*}
		(v,h)=\chi_*(v_\infty,h_\infty)+(1-\chi_*)(v^{\rm e},h^{\rm e}).
	\end{equation*}
	From \eqref{eq:physical-residual-map} and \eqref{eq:physical-cutoff-data-definition}, one readily verifies that
	\begin{equation*}
		\cN(v,h)=0,\quad (v,h)(0)=(v_{\rm ini},h_{\rm ini}).
	\end{equation*}
	The regularity in \eqref{eq:physical-reference-regularity} and \eqref{eq:physical-reference-state-continuity}, together with that of the exterior solution, gives \eqref{eq:physical-cutoff-extension}.
	Combining \eqref{eq:physical-reference-parity-and-density-state} with the $L^\infty$ bounds on the interior and exterior solutions yields \eqref{eq:physical-cutoff-state}.
	
	Hence $T_{\max}\ge T_\infty$. Due to $v=v_\infty$ for $|x|<R/2-1$, it follows from \eqref{eq:physical-vorticity-growth} that
	\begin{equation*}
		|\curl v(t_j,0)|=|\curl v_\infty(t_j,0)|\longrightarrow\infty,
		\quad T_{\max}\le T_\infty .
	\end{equation*}
	This proves \eqref{eq:physical-cutoff-coincidence}.
\end{proof}

\subsection{\texorpdfstring{Proof of Theorem~\ref{thm:round7-small-Hs-blowup}}{Proof of Theorem 1.1}}

\begin{proof}
 Fixing $s>5/2$ and $\eta>0$. For $\ve>1$, we will use the initial data constructed for $\ve=1$. In what follows, $0<\ve\le1$
 is taken.

 Fixing $N_1$ and $\Lambda$ as in \eqref{eq:seed-Newton-final-choices}. In accordance with \eqref{eq:physical-seed-parameter-choice-scales}, set
 \begin{equation}\label{eq:physical-cutoff-amplitude-choice}
  \ve_1=d_{s,\eta}\ve^{1+\eta},\quad
  L_1=\ve_1^{-1/((s+10+s/\eta)\Lambda)},
 \end{equation}
 where $d_{s,\eta}\in(0,1/2]$ is a sufficiently small constant depending only on $s$ and $\eta$. By \eqref{eq:physical-seed-parameter-choice-scales}, one has
 \begin{equation*}
  \begin{gathered}
   (1+\eta)\big(1-\f{s}{s+10+s/\eta}\big)
     =1+\f{10\eta}{s+10+s/\eta}>1,\\
   \ve_1\lambda_1^s+\ve_1^2
    =\ve_1^{1-s/(s+10+s/\eta)}+\ve_1^2
    \le2\ve_1^{1/(1+\eta)}.
  \end{gathered}
 \end{equation*}
 In view of \eqref{eq:physical-cutoff-amplitude-choice}, choosing $d_{s,\eta}\in(0,1/2]$ sufficiently small ensures that $L_1$ meets the lower bounds required in Sections~\ref{sec:construct-1} and~\ref{sec:physical-one-step}.
 The smallness in \eqref{eq:iteration-chapter-small-data} and \eqref{eq:iteration-chapter-state-conclusion} follows from \eqref{eq:physical-reference-data-budget} and \eqref{eq:physical-reference-state}.

 Taking the cutoff initial data $(v_{\rm ini},h_{\rm ini})$ given by Lemma~\ref{lem:physical-cutoff} and setting $\rho_{\rm ini}=(1-2h_{\rm ini})^{-1/2}$.
 Combining \eqref{eq:physical-cutoff-data-definition}, \eqref{eq:physical-cutoff-data-regularity}, the definition \eqref{eq:physical-base-cutoff} of $\chi_{0}$ and \eqref{eq:physical-reference-parity-and-density-state} yields
 \begin{equation*}
  \begin{gathered}
   v_{\rm ini},\ \rho_{\rm ini}-1\in C_c^\infty(\R^3),\\
   \f14\le1-2h_{\rm ini}\le4,\quad \inf_{x\in\R^3}\rho_{\rm ini}(x)\ge\f12.
  \end{gathered}
 \end{equation*}
 One deduces from \eqref{eq:app2-sobolev-composition-single}, \eqref{eq:physical-cutoff-data-error} and \eqref{eq:physical-reference-data-budget} that
 \begin{equation}\label{eq:physical-cutoff-converted-data-budget}
  \begin{aligned}
  \norm{v_{\rm ini}}_{H^s(\R^3)}+\norm{\rho_{\rm ini}-1}_{H^s(\R^3)}
   &\ls_s\norm{v_\infty(0)}_{H^s(\R^3)}
          +\norm{h_\infty(0)}_{H^s(\R^3)}+\ve_1^2\\
   &\le C_{s,\eta}\ve_1^{1/(1+\eta)}
    =C_{s,\eta}d_{s,\eta}^{1/(1+\eta)}\ve\\
    &<\ve .
  \end{aligned}
 \end{equation}

 By \eqref{eq:physical-cutoff-state-positivity}, $\rho=(1-2h)^{-\frac{1}{2}}$ is well defined.
 Lemma~\ref{lem:physical-cutoff} gives a solution $(v,h)$ of \eqref{eq:physical-vh}.
 The equivalence in Section~\ref{subsec:enthalpy-reformulation} then shows that $(v,\rho)$ solves \eqref{eq:intro-euler-cauchy}.
 Taking an integer $b>s$ in \eqref{eq:physical-cutoff-extension-sobolev} and then using \eqref{eq:app2-sobolev-composition} and \eqref{eq:intro-euler-cauchy}, we arrive at
 \begin{equation*}
  (v,\rho-1)\in C([0,T_{\max});H^s(\R^3))
          \cap C^1([0,T_{\max});H^{s-1}(\R^3)).
 \end{equation*}
 It follows from \eqref{eq:physical-cutoff-coincidence-lifespan}, \eqref{eq:physical-time-limit} and \eqref{eq:physical-cutoff-amplitude-choice} that
 \begin{equation*}
  0<T_{\max}=T_\infty\le\ve_1^{-1}=d_{s,\eta}^{-1}\ve^{-1-\eta}.
 \end{equation*}
 The relations \eqref{eq:physical-cutoff-extension-continuity} and \eqref{eq:physical-cutoff-state-positivity}, together with $\rho=(1-2h)^{-1/2}$, yield
 \begin{equation*}
  v\in C([0,T_{\max}];C_0(\R^3)),\quad
  \rho-1\in C([0,T_{\max}];C_0(\R^3)).
 \end{equation*}
 Due to \eqref{eq:physical-reference-state} and \eqref{eq:physical-cutoff-state}, by choosing $d_{s,\eta}\in(0,1/2]$ sufficiently small,
 one has
 \begin{equation*}
  \begin{gathered}
   \norm{v}_{L^\infty([0,T_{\max}]\times\R^3)}
    \le C\ve_1\le C d_{s,\eta}\le1,\\
   \norm{\rho-1}_{L^\infty([0,T_{\max}]\times\R^3)}
    \le C\ve_1^2\le C d_{s,\eta}^2\le\f12 .
  \end{gathered}
 \end{equation*}
 Collecting \eqref{eq:physical-cutoff-coincidence-local}, \eqref{eq:physical-limit-origin-vorticity} and \eqref{eq:physical-vorticity-growth}
 yields
 \begin{equation*}
  \begin{gathered}
   \curl v_{\rm ini}(0)=\omega_\infty(0,0)\ne0,\\
   |\curl v(t_j,0)|=|\omega_\infty(t_j,0)|\longrightarrow\infty,\quad
   \norm{\nabla v(t_j)}_{L^\infty(\R^3)}\ge C^{-1}|\curl v(t_j,0)|.
  \end{gathered}
 \end{equation*}
By $t_j\uparrow T_{\max}$, \eqref{eq:round8-main-vorticity-and-endpoint} is proved.
Then Theorem \ref{thm:round7-small-Hs-blowup} follows.
\end{proof}

\appendix
\addtocontents{toc}{\protect\setcounter{tocdepth}{1}}

\section{Auxiliary Lemmas}\label{sec:appendix-displacement-tools}\label{sec:appendix-displacement-tools-2}

\subsection{Basic estimates}

\begin{lemma}[Lax-Milgram theorem]\label{lem:appendix-lax-milgram}
	Let $\mathcal H$ be a real Hilbert space, let $a:\mathcal H\times\mathcal H\to\R$ be a bilinear form, and let $\ell\in\mathcal H^*$.
	If there exist constants $C,\kappa>0$ such that for all $u,w\in\mathcal H$,
	\begin{equation}\label{eq:appendix-lax-milgram-assumptions}
		\abs{a(u,w)}\le C\norm u_{\mathcal H}\norm w_{\mathcal H},\quad
		a(u,u)\ge\kappa\norm u_{\mathcal H}^2,
	\end{equation}
	then there exists a unique $u\in\mathcal H$ satisfying
	\begin{equation}\label{eq:appendix-lax-milgram-conclusion}
		a(u,w)=\ell(w)\quad(w\in\mathcal H),\quad
		\norm u_{\mathcal H}\le\kappa^{-1}\norm\ell_{\mathcal H^*}.
	\end{equation}
\end{lemma}
\begin{proof}
	The proof is omitted.
\end{proof}

\begin{lemma}[Sobolev commutator and product estimates]\label{lem:app2-sobolev-commutator}
	For an integer $b\ge1$ and a multi-index
	$\alpha\in\N_0^3$ with $|\alpha|\le b$, if the norms on the right-hand side are finite, then
	\begin{equation}\label{eq:app2-sobolev-commutator}
		\norm{[\nabla^\alpha,f]g}_{L^2(\R^3)}
		\le e^{(b+1)^2\log(b+2)}
		\big(
		\norm{\nabla f}_{L^\infty(\R^3)}\norm{g}_{H^{b-1}(\R^3)}
		+\norm{\nabla f}_{H^{b-1}(\R^3)}\norm{g}_{L^\infty(\R^3)}
		\big),
	\end{equation}
	where $[\nabla^\alpha,f]g=\nabla^\alpha(fg)-f\nabla^\alpha g$.
	For an integer $b\ge0$, if the norms on the right-hand side are finite, then
	\begin{equation}\label{eq:app2-sobolev-product}
		\norm{fg}_{H^b(\R^3)}
		\le 4^b(2b+1)^{b^2/4}
		\big(
		\norm{f}_{L^\infty(\R^3)}\norm{g}_{H^b(\R^3)}
		+\norm{f}_{H^b(\R^3)}\norm{g}_{L^\infty(\R^3)}
		\big).
	\end{equation}
\end{lemma}

\begin{proof}
	For an integer $m\ge1$ and a smooth compactly supported function $u$, write
	\begin{equation*}
		q_0=\infty,\quad q_k=\f{2m}{k}\ (1\le k\le m),\quad
		a_k=\max\limits_{|\mu|=k}\norm{\nabla^\mu u}_{L^{q_k}_x}
		\ (0\le k\le m).
	\end{equation*}
	For $1\le k<m$ and $|\mu|=k$, choosing $i$ such that $\mu_i\ge1$ and denoting by $e_i$ the $i$-th unit multi-index.
	Integrating by parts in $x_i$ and then using $|\p_i(|w|^{q_k-2}w)|\le(q_k-1)|w|^{q_k-2}|\p_iw|$ and $\f{2}{q_k}=\f{1}{q_{k-1}}+\f{1}{q_{k+1}}$, one obtains that by H\"older's inequality,
	\begin{equation}\label{gm-a1}
		\begin{aligned}
			\norm{\nabla^\mu u}_{L^{q_k}_x}^{q_k}
			&=-\int_{\R^3}\nabla^{\mu-e_i}u\cdot
			\p_i\big(|\nabla^\mu u|^{q_k-2}\nabla^\mu u\big)\dd x\\
			&\le(q_k-1)a_{k-1}a_{k+1}\norm{\nabla^\mu u}_{L^{q_k}_x}^{q_k-2}.
		\end{aligned}
	\end{equation}
	This gives $a_k^2\le(2m+1)a_{k-1}a_{k+1}$.
	If $u\not\equiv0$, then $a_k>0$ for each index. Set $\widetilde a_k=(2m+1)^{-\frac{k(m-k)}{2}}a_k$. Multiplying \eqref{gm-a1} by $(2m+1)^{-k(m-k)}$
	yields $\widetilde a_k^2\le\widetilde a_{k-1}\widetilde a_{k+1}$, so that $\log\widetilde a_k$ is discretely convex.
	Due to $\widetilde a_0=a_0$ and $\widetilde a_m=a_m$, discrete convexity implies that
    $\log\widetilde a_k\le(1-\frac{k}{m})\log a_0+\frac{k}{m}\log a_m$.
    Exponentiating the above logarithmic inequality and then substituting the definition of $\widetilde a_k$ and the norm bounds at the two endpoints, we have
	\begin{equation}\label{eq:app2-sobolev-product-term-Tao}
		a_k\le(2m+1)^{\frac{k(m-k)}{2}}a_0^{1-\frac{k}{m}}a_m^{\frac{k}{m}}
		\le(2m+1)^{\frac{k(m-k)}{2}}
		\norm{u}_{L^\infty_x}^{1-\frac{k}{m}}\norm{u}_{H^m_x}^{\frac{k}{m}}
		\quad(0<k<m).
	\end{equation}

	At the endpoints $k=0,m$, using the definitions of $a_0,a_m$ in \eqref{eq:app2-sobolev-product-term-Tao} directly.
In addition, truncation and mollification extend the estimate to $u\in H^m(\R^3)\cap L^\infty(\R^3)$.
	
	Set $m=|\alpha|$ and $k=|\beta|$, where $0\le\beta\le\alpha$.
	When $0<k<m$, one has $\f{1}{q_k}+\f{1}{q_{m-k}}=\f{1}{2}$.
	It follows from H\"older's inequality, the interpolation inequality \eqref{eq:app2-sobolev-product-term-Tao} and the weighted
arithmetic-geometric mean inequality that
	\begin{equation}\label{eq:app2-sobolev-product-term}
		\begin{aligned}
			\|(\nabla^\beta f)\nabla^{\alpha-\beta}g\|_{L^2_x}
			&\le\|\nabla^\beta f\|_{L^{q_k}_x}
			\|\nabla^{\alpha-\beta}g\|_{L^{q_{m-k}}_x}\\
			&\le(2m+1)^{k(m-k)}
			\big(\norm{f}_{L^\infty_x}\norm{g}_{H^m_x}\big)^{1-\frac{k}{m}}
			\big(\norm{f}_{H^m_x}\norm{g}_{L^\infty_x}\big)^{\frac{k}{m}}\\
			&\le(2m+1)^{k(m-k)}
			\big(\norm{f}_{L^\infty_x}\norm{g}_{H^m_x}
			+\norm{f}_{H^m_x}\norm{g}_{L^\infty_x}\big).
		\end{aligned}
	\end{equation}
	When $k=0$ or $k=m$, the estimate \eqref{eq:app2-sobolev-product-term}
	follows directly from the product estimate for $L^\infty_x$ and $L^2_x$.
	
	Set $C_b^\alpha=\f{b!}{(b-|\alpha|)!\alpha!}$ ($|\alpha|\le b$).
	Then $(1+|\xi|^2)^b=\sum_{|\alpha|\le b}C_b^\alpha\xi^{2\alpha}$ and
	$\sum_{|\alpha|\le b}C_b^\alpha=4^b$.
	By Plancherel's theorem, the Leibniz formula and \eqref{eq:app2-sobolev-product-term},
	followed by the use of $\sum_{\beta\le\alpha}\binom{\alpha}{\beta}=2^{|\alpha|}$,
	$k(m-k)\le\frac{b^2}{4}$ and the monotonicity of the $H^m_x$ norm, one obtains
	\begin{equation*}
		\begin{aligned}
			\norm{fg}_{H^b_x}
			&=\big(\sum_{|\alpha|\le b}C_b^\alpha
			\norm{\nabla^\alpha(fg)}_{L^2_x}^2\big)^{\frac{1}{2}}\\
			&\le 2^b\max\limits_{|\alpha|\le b}
			\sum_{\beta\le\alpha}\binom{\alpha}{\beta}
			\norm{(\nabla^\beta f)\nabla^{\alpha-\beta}g}_{L^2_x}\\
			&\le 4^b(2b+1)^{\frac{b^2}{4}}
			\big(\norm{f}_{L^\infty_x}\norm{g}_{H^b_x}
			+\norm{f}_{H^b_x}\norm{g}_{L^\infty_x}\big),
		\end{aligned}
	\end{equation*}
	which proves \eqref{eq:app2-sobolev-product}.
	Note that the commutator vanishes when $|\alpha|=0$, in which case \eqref{eq:app2-sobolev-commutator} is immediate.
Henceforth it is assumed that $m=|\alpha|\ge1$.
	Expand $[\nabla^\alpha,f]g$ by the Leibniz formula and choose $i(\beta)$
	for each $0<\beta\le\alpha$ such that $\beta_{i(\beta)}\ge1$.
	Applying \eqref{eq:app2-sobolev-product-term} to $\p_{i(\beta)}f,g$
	and noting that $m\le b$ yield
	\begin{equation*}
		\begin{aligned}
			\norm{[\nabla^\alpha,f]g}_{L^2_x}
			&\le\sum_{0<\beta\le\alpha}\binom{\alpha}{\beta}
			\|(\nabla^{\beta-e_{i(\beta)}}\p_{i(\beta)}f)
			\nabla^{\alpha-\beta}g\|_{L^2_x}\\
			&\le(2^b-1)(2b-1)^{\frac{(b-1)^2}{4}}
			\big(\norm{\nabla f}_{L^\infty_x}\norm{g}_{H^{b-1}_x}
			+\norm{\nabla f}_{H^{b-1}_x}\norm{g}_{L^\infty_x}\big)\\
			&\le e^{(b+1)^2\log(b+2)}
			\big(\norm{\nabla f}_{L^\infty_x}\norm{g}_{H^{b-1}_x}
			+\norm{\nabla f}_{H^{b-1}_x}\norm{g}_{L^\infty_x}\big),
		\end{aligned}
	\end{equation*}
	which is \eqref{eq:app2-sobolev-commutator}.
\end{proof}

\begin{lemma}[The paralinearization theorem]\label{lem:app2-sobolev-calculus}
	Let $b\ge0$, let $K$ be a compact convex set containing $0$, and suppose that $F$ is smooth in a neighborhood of $K$ with $F(0)=0$.
	Suppose that $f,g$ take values in $K$ and that $\norm{f}_{H^b(\R^3)}+\norm{g}_{H^b(\R^3)}<\infty$. Then
	\begin{subequations}\label{eq:app2-sobolev-composition}
		\begin{gather}
			\norm{F(f)}_{H^b(\R^3)}\ls_{b,F,K}\norm{f}_{H^b(\R^3)},
			\label{eq:app2-sobolev-composition-single}\\
			\norm{F(f)-F(g)}_{H^b(\R^3)}\ls_{b,F,K}\norm{f-g}_{H^b(\R^3)}
			+\big(\norm{f}_{H^b(\R^3)}+\norm{g}_{H^b(\R^3)}\big)\norm{f-g}_{L^\infty(\R^3)} .
			\label{eq:app2-sobolev-composition-difference}
		\end{gather}
	\end{subequations}
\end{lemma}
\begin{proof}
	The estimate in the first line of \eqref{eq:app2-sobolev-composition} follows from \cite[Theorem~2.87]{Chemin}.
	Applying \cite[Corollary~2.91]{Chemin} to $z\mapsto F(z)-F'(0)z$ gives the estimate in the second line of \eqref{eq:app2-sobolev-composition}.
\end{proof}

\begin{lemma}[Poincar\'e inequality]\label{lem:appendix-time-poincare}
	Let $T>0$ and let $\mathcal H$ be a Hilbert space. If $f\in H^1_0((0,T);\mathcal H)$, then
	\begin{equation}\label{eq:appendix-poincare-two-ends}
		\norm f_{L^2((0,T);\mathcal H)}
		\le\f T\pi\norm{\p_t f}_{L^2((0,T);\mathcal H)}.
	\end{equation}
	If $f\in H^1((0,T);\mathcal H)$ and $f(0)=0$, then
	\begin{equation}\label{eq:appendix-poincare-one-end}
		\norm f_{L^2((0,T);\mathcal H)}^2
		\le\f{T^2}{2}\norm{\p_t f}_{L^2((0,T);\mathcal H)}^2.
	\end{equation}
\end{lemma}
\begin{proof}
	When $f(0)=f(T)=0$, let $f_n\in\mathcal H$ be the coefficients of $f$ in the normalized sine basis
	$\{\sqrt{\frac{2}{T}}\sin(\frac{n\pi t}{T})\}_{n\ge1}$. By Parseval's identity, one has
	\begin{equation*}
		\norm f_{L^2((0,T);\mathcal H)}^2
		=\sum\limits_{n\ge1}\norm{f_n}_{\mathcal H}^2
		\le\f{T^2}{\pi^2}\sum\limits_{n\ge1}\f{n^2\pi^2}{T^2}\norm{f_n}_{\mathcal H}^2
		=\f{T^2}{\pi^2}\norm{\p_tf}_{L^2((0,T);\mathcal H)}^2.
	\end{equation*}
	If only $f(0)=0$ is prescribed, then $f(t)=\int_0^t\p_s f(s)\dd s$. The Cauchy-Schwarz inequality and Tonelli's theorem yield
	\begin{equation*}
		\norm f_{L^2((0,T);\mathcal H)}^2
		\le\int_0^T t\int_0^t\norm{\p_sf(s)}_{\mathcal H}^2\dd s\dd t
		=\int_0^T\f{T^2-s^2}{2}\norm{\p_sf(s)}_{\mathcal H}^2\dd s
		\le\f{T^2}{2}\norm{\p_tf}_{L^2((0,T);\mathcal H)}^2.
	\end{equation*}
\end{proof}

For $I=[0,t]$, write $A_a=\{x\in\R^3:a\le |x|<2a\}$ with $a\in2^\Z$. Set
\begin{equation}\label{eq:app2-annular-norms}
	\begin{gathered}
		\norm{U}_{LE(I)}=\sup\limits_{a\in2^\Z}a^{-\frac{1}{2}}\norm{U}_{L^2(I\times A_a)},\quad
		\norm{H}_{LE^*(I)}=\sum\limits_{a\in2^\Z}a^{\frac{1}{2}}\norm{H}_{L^2(I\times A_a)}.
	\end{gathered}
\end{equation}

\begin{lemma}[Radial envelopes and Hardy inequalities]\label{lem:app2-annular-multipliers}
	Let $B:[0,\infty)\to[0,\infty)$ be nonincreasing, and let $U,H$ be measurable fields with values in $\R^m$, $m\ge1$. Whenever the respective right-hand sides are finite, one has
	\begin{subequations}\label{eq:app2-annular-multiplier}
		\begin{gather}
			\norm{B(|x|)U}_{LE^*(I)}\ls\norm{B}_{L^1(0,\infty)}\norm{U}_{LE(I)},\label{eq:app2-annular-multiplier-le-to-dual}\\
			\norm{B(|x|)U}_{LE^*(I)}\ls\norm{B}_{L^2(0,\infty)}\norm{U}_{L^2(I\times\R^3)},\label{eq:app2-annular-multiplier-l2-to-dual}\\
			\norm{B(|x|)U}_{L^2(I\times\R^3)}\ls\norm{B}_{L^2(0,\infty)}\norm{U}_{LE(I)},\label{eq:app2-annular-multiplier-le-to-l2}\\
			\big|\int_I\!\int_{\R^3} U\cdot H\,\dd x\dd t\big|
			\le \norm{U}_{LE(I)}\norm{H}_{LE^*(I)}.\label{eq:app2-annular-multiplier-pairing}
		\end{gather}
	\end{subequations}
	If $f(t,\cdot)\in\dot H^1(\R^3)$ for almost every $t\in I$, then
	\begin{subequations}\label{eq:app2-annular-hardy}
		\begin{gather}
			\big\|\f{f(t)}{|x|}\big\|_{L^2(\R^3)}\le2\norm{\nabla f(t)}_{L^2(\R^3)},\label{eq:app2-annular-hardy-l2}\\
			\big\|\f{f}{|x|}\big\|_{LE^*(I)}\ls\norm{\nabla f}_{LE^*(I)}.\label{eq:app2-annular-hardy-local-energy}
		\end{gather}
	\end{subequations}
	For $T>0$, one has
	\begin{equation}\label{eq:app2-radial-moments}
		\sqrt T\,\norm{B}_{L^2(0,\infty)}
		\le \norm{B}_{L^1(0,\infty)}^{1/3}\big(T^{3/4}\norm{B}_{L^4(0,\infty)}\big)^{2/3},
		\quad T^{3/2}\norm{B^2}_{L^2(0,\infty)}
		=\big(T^{3/4}\norm{B}_{L^4(0,\infty)}\big)^2.
	\end{equation}
	The implicit constants in this lemma may depend on $m$ and are independent of $I,T,B$.
\end{lemma}

\begin{proof}
	Since $B$ is nonincreasing, for $x\in A_a$ one has $B(|x|)\le B(a)$, and for $p=1,2$,
	\begin{equation}\label{eq:app2-annular-radial-sum}
		\sum_{a\in2^\Z}aB(a)^p
		\le 2\sum_{a\in2^\Z}\int_{a/2}^a B(r)^p\dd r=2\norm{B}_{L^p(0,\infty)}^p .
	\end{equation}
	It follows from the definition \eqref{eq:app2-annular-norms} and \eqref{eq:app2-annular-radial-sum} that
	\begin{equation*}
		\begin{aligned}
			\norm{B(|x|)U}_{LE^*(I)}
			&\le \sum_{a\in2^\Z}a^{1/2}B(a)\norm{U}_{L^2(I\times A_a)}\\
			&\le \norm{U}_{LE(I)}\sum_{a\in2^\Z}aB(a)
			\le 2\norm{B}_{L^1(0,\infty)}\norm{U}_{LE(I)},
		\end{aligned}
	\end{equation*}
	which is \eqref{eq:app2-annular-multiplier-le-to-dual}.
	
	Using \eqref{eq:app2-annular-norms} and \eqref{eq:app2-annular-radial-sum} again and applying the Cauchy-Schwarz inequality, one has
	\begin{equation*}
		\begin{aligned}
			\norm{B(|x|)U}_{LE^*(I)}
			&\le \sum_{\iota=1}^m\sum_{a\in2^\Z}a^{1/2}B(a)\norm{U_\iota}_{L^2(I\times A_a)}\\
			&\le \big(\sum_{a\in2^\Z}aB(a)^2\big)^{1/2}
			\sum_{\iota=1}^m\big(\sum_{a\in2^\Z}\norm{U_\iota}_{L^2(I\times A_a)}^2\big)^{1/2}\\
			&\le \sqrt{2m}\norm{B}_{L^2(0,\infty)}\norm{U}_{L^2(I\times\R^3)},
		\end{aligned}
	\end{equation*}
	which proves \eqref{eq:app2-annular-multiplier-l2-to-dual}.
	
	The annuli $A_a$ are pairwise disjoint and their union cover $\R^3\setminus\{0\}$. Hence, $B(|x|)\le B(a)$ for $x\in A_a$ and the definition \eqref{eq:app2-annular-norms} give
	\begin{equation*}
		\begin{aligned}
			\norm{B(|x|)U}_{L^2(I\times\R^3)}^2
			&=\sum_{a\in2^\Z}\norm{B(|x|)U}_{L^2(I\times A_a)}^2\\
			&\le\sum_{a\in2^\Z}B(a)^2\norm{U}_{L^2(I\times A_a)}^2\\
			&\le\norm{U}_{LE(I)}^2\sum_{a\in2^\Z}aB(a)^2
			\le 2\norm{U}_{LE(I)}^2\norm{B}_{L^2(0,\infty)}^2,
		\end{aligned}
	\end{equation*}
	where the last line uses \eqref{eq:app2-annular-radial-sum}. Taking square roots yields \eqref{eq:app2-annular-multiplier-le-to-l2}.
	
	Applying the Cauchy-Schwarz inequality on each $I\times A_a$ and then using the definition of the second norm in \eqref{eq:app2-annular-norms}, one finds
	\begin{equation*}
		\begin{aligned}
			\int_I\!\int_{\R^3}|U\cdot H|\dd x\dd t
			&\le \sum_{a\in2^\Z}\sum_{\iota=1}^m
			\norm{U_\iota}_{L^2(I\times A_a)}\norm{H_\iota}_{L^2(I\times A_a)}\\
			&\le \sum_{a\in2^\Z}
			\big(a^{-1/2}\norm{U}_{L^2(I\times A_a)}\big)
			\big(a^{1/2}\norm{H}_{L^2(I\times A_a)}\big)\\
			&\le \norm{U}_{LE(I)}\norm{H}_{LE^*(I)},
		\end{aligned}
	\end{equation*}
	which is \eqref{eq:app2-annular-multiplier-pairing}.
	
	The estimate \eqref{eq:app2-annular-hardy-l2} is the standard Hardy inequality in space dimension 3. For its proof, see Theorem 1.72 in \cite{Chemin}.
	
	Next, consider \eqref{eq:app2-annular-hardy-local-energy}. For almost every $(t,\omega)\in I\times\mathbb S^2$, it follows from $f(t)\in H^1_{\rm loc}(\R^3)$ and the transformation of polar coordinates that
	$s\mapsto f(t,s\omega)$ is locally absolutely continuous. The Cauchy-Schwarz inequality implies that
	\begin{equation*}
		\int_r^\infty|\p_s f(t,s\omega)|\dd s
		\le r^{-1/2}\big(\int_r^\infty|\p_s f(t,s\omega)|^2s^2\dd s\big)^{1/2}<\infty,\quad r>0 .
	\end{equation*}
	Thus $f(t,r\omega)$ has a limit as $r\to\infty$. Due to $\int_0^\infty|f(t,r\omega)|^6r^2\dd r<\infty$,
	this limit is zero and hence
	\begin{equation}\label{eq:app2-annular-hardy-ray}
		f(t,r\omega)=-\int_r^\infty\p_s f(t,s\omega)\dd s,\quad r>0.
	\end{equation}
	In view of the definition \eqref{eq:app2-annular-norms}, one deduces from \eqref{eq:app2-annular-hardy-ray}, Minkowski's inequality and the Cauchy-Schwarz inequality that
	\begin{equation*}
		\begin{aligned}
			\big\|\f{f}{|x|}\big\|_{LE^*(I)}
			&=\sum_{a\in2^\Z}a^{1/2}\big(
			\int_I\!\int_{\mathbb S^2}\!\int_a^{2a}|f(t,r\omega)|^2\dd r\dd\omega\dd t\big)^{1/2}\\
			&\le \sum_{a\in2^\Z}\sum_{\substack{d\in2^\Z\\d\ge a}}a
			\big\|\int_d^{2d}|\p_s f(t,s\omega)|\dd s\big\|_{L^2(I\times\mathbb S^2)}\\
			&\le \sum_{a\in2^\Z}\sum_{\substack{d\in2^\Z\\d\ge a}}
			a\big(\int_d^{2d}s^{-2}\dd s\big)^{1/2}\norm{\nabla f}_{L^2(I\times A_d)}\\
			&=\sum_{d\in2^\Z}\big(\sum_{\substack{a\in2^\Z\\a\le d}}a\big)
			(2d)^{-1/2}\norm{\nabla f}_{L^2(I\times A_d)}
			=\sqrt2\,\norm{\nabla f}_{LE^*(I)},
		\end{aligned}
	\end{equation*}
	which proves \eqref{eq:app2-annular-hardy-local-energy}.
	
	Finally, it remains to prove \eqref{eq:app2-radial-moments}. Applying H\"older's inequality to $B^{2/3}B^{4/3}$ yields
	\begin{equation*}
		\begin{aligned}
			\sqrt T\,\norm{B}_{L^2(0,\infty)}
			&=\sqrt T\big(\int_0^\infty B(r)^{2/3} B(r)^{4/3}\dd r\big)^{1/2}\\
			&\le T^{1/2}\big(\int_0^\infty B(r)\dd r\big)^{1/3}
			\big(\int_0^\infty B(r)^4\dd r\big)^{1/6}\\
			&=\norm{B}_{L^1(0,\infty)}^{1/3}
			\big(T^{3/4}\norm{B}_{L^4(0,\infty)}\big)^{2/3}.
		\end{aligned}
	\end{equation*}
	On the other hand,
	\begin{equation*}
		T^{3/2}\norm{B^2}_{L^2(0,\infty)}
		=T^{3/2}\big(\int_0^\infty B(r)^4\dd r\big)^{1/2}
		=\big(T^{3/4}\norm{B}_{L^4(0,\infty)}\big)^2.
	\end{equation*}
	This completes the proof of all the assertions of the lemma.
\end{proof}

To conclude this subsection, we state the classical energy estimate and the finite propagation speed property for linear symmetric hyperbolic systems.

\begin{lemma}\label{lem:app2-linear-hyperbolic}
	Let $T>0$, and let the matrices $\mathbf A_i$ be real and symmetric for $0\le i\le3$, where $c\mathbf I\le\mathbf A_0\le C\mathbf I$
	and $0<c\le C$. Suppose that $\mathbf A_i,\mathbf B_0\in C^1([0,T];C^\infty(\R^3))$,
	that the coefficients and all their spatial derivatives are bounded, and that $\p_t\mathbf A_0$ is bounded.
	For the linear system
	\begin{equation}\label{eq:app2-linear-hyperbolic}
		\mathbf A_0\p_tU+\sum_{i=1}^3\mathbf A_i\p_iU=\mathbf B_0U+F,\quad U(0)=U_0,
	\end{equation}
	if $U_0\in H^b(\R^3)$, $F\in L^1([0,T];H^b(\R^3))$ and $b\in\N_0$, then there exists a unique solution
	$U\in C([0,T];H^b(\R^3))$ and
	\begin{equation}\label{eq:app2-hyperbolic-energy}
		\norm{U}_{C([0,T];H^b(\R^3))}
		\le C_b\big(\norm{U_0}_{H^b(\R^3)}+\norm{F}_{L^1([0,T];H^b(\R^3))}\big),
	\end{equation}
	where $C_b$ depends only on $T,c,C$ and the bounds of the coefficients up to a finite order.
	Let $a>0$ and $0<t_*\le T$. Suppose that on the cone $0\le t\le t_*$, $|x-x_*|\le a(t_*-t)$, for every unit vector $\omega$ one has
	\begin{equation}\label{eq:app2-hyperbolic-cone}
		-a\mathbf A_0\le\sum_{i=1}^3\omega_i\mathbf A_i\le a\mathbf A_0 ,
	\end{equation}
	and that $F$ vanishes almost everywhere in this cone and $U_0$ almost everywhere on its base. Then for $0\le t<t_*$,
	$U(t)$ vanishes almost everywhere in $B(x_*,a(t_*-t))$. If $U$ is continuous, then $U$ vanishes everywhere on the closed cone.
\end{lemma}

\begin{proof}
	By Friedrichs' theorem (Theorem 2.2.1) in \cite{Rauch},
	together with smooth approximation of the coefficients and uniform energy estimates, one can prove existence and uniqueness of the solution and the estimate
	\eqref{eq:app2-hyperbolic-energy}. Integrating (2.3.2) in \cite{Rauch} over the backward cone
	and using \eqref{eq:app2-hyperbolic-cone} to bound the integral over the lateral boundary give the finite propagation speed property.
\end{proof}

\subsection{Weighted estimates}

\begin{lemma}[Frequency scaling and spatial weights]\label{lem:app2-scaled-weight}
 Let $\lambda,R\ge1$ and $\varpi_R(x)=\big\langle\f{x}{R}\big\rangle^{5/4}$.
 There exists an absolute constant $C\ge1$ such that for $\alpha\in\N_0^3$,
 \begin{equation}\label{eq:app2-weight-relative-derivatives}
  \norm{\varpi_R^{-1}\nabla^\alpha\varpi_R}_{L^\infty(\R^3)}
  +\norm{\varpi_R\nabla^\alpha(\varpi_R^{-1})}_{L^\infty(\R^3)}
  \le C^{|\alpha|+1}|\alpha|!\,R^{-|\alpha|}.
 \end{equation}
 For every integer $m\ge0$, one has
 \begin{equation}\label{eq:app2-weighted-scaled-sobolev-equivalence}
  \norm{\varpi_Rf}_{H_\lambda^m(\R^3)}
  \sim \sum_{|\alpha|\le m}\lambda^{-|\alpha|}
       \norm{\varpi_R\nabla^\alpha f}_{L^2(\R^3)},
 \end{equation}
 where the constants in both directions can be taken to be $e^{C(m+1)\log(m+2)}$.
 For $b>|\alpha|+\f32$ and $b'>\f32$, one has
 \begin{subequations}\label{eq:app2-scaled-embedding-product}
  \begin{gather}
   \norm{\varpi_R\nabla^\alpha f}_{L^\infty(\R^3)}
   \ls_{b,\alpha}\lambda^{|\alpha|+\frac32}\norm{\varpi_R f}_{H_\lambda^b(\R^3)},
   \label{eq:app2-scaled-embedding}\\
   \norm{\varpi_R(fg)}_{H_\lambda^{b'}(\R^3)}
   \ls_{b'}\lambda^{3/2}\norm{\varpi_R f}_{H_\lambda^{b'}(\R^3)}
                    \norm{g}_{H_\lambda^{b'}(\R^3)} .
   \label{eq:app2-scaled-product}
  \end{gather}
 \end{subequations}
\end{lemma}
\begin{proof}
For $x\in\R^3$, consider the complex polydisc $|z_j-x_j|\le\f{(R^2+|x|^2)^{\frac{1}{2}}}{8\sqrt{3}}$ ($1\le j\le3$). On this polydisc one has
\begin{equation*}
 \big|\f{R^2+\sum_{j=1}^3 z_j^2}{R^2+|x|^2}-1\big|
 \le\f{2|x||z-x|+|z-x|^2}{R^2+|x|^2}<\f{1}{2}.
\end{equation*}
Taking the principal branch of the power function in the right half-plane, one sees that
$\varpi_R(z)^{\pm1}=\big(\f{R^2+\sum_{j=1}^3 z_j^2}{R^2}\big)^{\pm\frac{5}{8}}$
is analytic on this polydisc and satisfies $|\varpi_R(z)^{\pm1}|\le2\varpi_R(x)^{\pm1}$.
The Cauchy estimates yield
\begin{equation*}
 |\nabla^\alpha(\varpi_R^{\pm1})(x)|
 \le 2(8\sqrt{3})^{|\alpha|}\alpha!\,
       (R^2+|x|^2)^{-\frac{|\alpha|}{2}}\varpi_R(x)^{\pm1}.
\end{equation*}
The estimate \eqref{eq:app2-weight-relative-derivatives} now follows from $\alpha!\le|\alpha|!$ and $R^2+|x|^2\ge R^2$.

For any $F$, by \eqref{eq:seed-frequency-Sobolev-norm} and Plancherel's formula, expanding $(1+\lambda^{-2}|\eta|^2)^m$ yields
\begin{equation}\label{eq:app2-scaled-sobolev-integer-expansion}
 \norm{F}_{H_\lambda^m}^2
 =\sum_{|\beta|\le m}\f{m!}{(m-|\beta|)!\,\beta!}
 \lambda^{-2|\beta|}\|\nabla^\beta F\|_{L^2}^2.
\end{equation}
Set $F=\varpi_R f$ in \eqref{eq:app2-scaled-sobolev-integer-expansion}. By direct computation, one has
\begin{equation*}
 \max\limits_{|\beta|\le m}\lambda^{-|\beta|}\|\nabla^\beta (\varpi_R f)\|_{L^2}
 \le\norm{\varpi_R f}_{H_\lambda^m}
 \le 2^m\max\limits_{|\beta|\le m}\lambda^{-|\beta|}\|\nabla^\beta (\varpi_R f)\|_{L^2}.
\end{equation*}
It follows from the Leibniz formula, \eqref{eq:app2-weight-relative-derivatives} and the relations
$\lambda^{-|\beta|}R^{-|\beta-\gamma|}\le\lambda^{-|\gamma|}$ and
$\ds\sum_{\gamma\le\beta}\binom{\beta}{\gamma}=2^{|\beta|}$ that
\begin{equation}\label{eq:app2-scaled-Tao1}
 \begin{aligned}
  \norm{\varpi_R f}_{H_\lambda^m}
  &\le 2^m C^{m+1}m!\max\limits_{|\beta|\le m}
       \sum_{\gamma\le\beta}\binom{\beta}{\gamma}
       \lambda^{-|\gamma|}\norm{\varpi_R\nabla^\gamma f}_{L^2}\\
  &\le 4^m C^{m+1}m!\sum_{|\gamma|\le m}
       \lambda^{-|\gamma|}\norm{\varpi_R\nabla^\gamma f}_{L^2}.
 \end{aligned}
\end{equation}
On the other hand, there are at most $(m+1)^3$ multi-indices with $|\beta|\le m$, so
\begin{equation}\label{eq:app2-scaled-Tao2}
 \begin{aligned}
  \sum_{|\beta|\le m}\lambda^{-|\beta|}\|\varpi_R\nabla^\beta f\|_{L^2}
  &\le C^{m+1}m!\sum_{|\beta|\le m}\sum_{\gamma\le\beta}\binom{\beta}{\gamma}
       \lambda^{-|\gamma|}\norm{\nabla^\gamma(\varpi_R f)}_{L^2}\\
  &\le (m+1)^3 2^m C^{m+1}m!\norm{\varpi_R f}_{H_\lambda^m}.
 \end{aligned}
\end{equation}
Noting that $m!\le(m+1)^m$, one deduces from \eqref{eq:app2-scaled-Tao1} and \eqref{eq:app2-scaled-Tao2} that both constants in \eqref{eq:app2-weighted-scaled-sobolev-equivalence} can be taken to be $e^{C(m+1)\log(m+2)}$.

Write $F_\lambda(y)=(\varpi_R f)\big(\frac{y}{\lambda}\big)$. By rescaling, one has
\begin{equation*}
 \norm{F_\lambda}_{H^b(\R^3)}=\lambda^{\frac{3}{2}}\norm{\varpi_R f}_{H_\lambda^b(\R^3)},\quad
 \|\nabla^\beta(\varpi_R f)\|_{L^\infty(\R^3)}
 =\lambda^{|\beta|}\|\nabla^\beta F_\lambda\|_{L^\infty(\R^3)} .
\end{equation*}
If $\gamma\le\alpha$, then $b>|\gamma|+\f{3}{2}$. It follows from the Fourier inversion and the Cauchy--Schwarz inequality that
\begin{equation}\label{eq:app2-scaled-Tao33}
 \begin{aligned}
 \norm{\nabla^\gamma F_\lambda}_{L^\infty}
 &\ls \int_{\R^3}|\eta|^{|\gamma|}|\widehat{F_\lambda}(\eta)|\dd\eta
 \le \big(\int_{\R^3}|\eta|^{2|\gamma|}(1+|\eta|^2)^{-b}\dd\eta\big)^{\frac{1}{2}}
      \norm{F_\lambda}_{H^b}
 \ls_{b,\alpha}\norm{F_\lambda}_{H^b}.
 \end{aligned}
\end{equation}
Applying the Leibniz formula to $f=\varpi_R^{-1}(\varpi_R f)$ and then combining \eqref{eq:app2-weight-relative-derivatives}
and \eqref{eq:app2-scaled-Tao33}, one obtains
\begin{equation*}
 \begin{aligned}
  \norm{\varpi_R\nabla^\alpha f}_{L^\infty}
  &\ls_\alpha\sum_{\gamma\le\alpha}R^{-|\alpha-\gamma|}
            \norm{\nabla^\gamma(\varpi_R f)}_{L^\infty}\\
  &=\sum_{\gamma\le\alpha}R^{-|\alpha-\gamma|}\lambda^{|\gamma|}
            \norm{\nabla^\gamma F_\lambda}_{L^\infty}
  \ls_{b,\alpha}\lambda^{|\alpha|+\frac{3}{2}}\norm{\varpi_R f}_{H_\lambda^b},
 \end{aligned}
\end{equation*}
which is \eqref{eq:app2-scaled-embedding}.

When $b'>\f32$, applying \cite[Corollary~2.86]{Chemin} and the embedding $H^{b'}(\R^3)\hookrightarrow L^\infty(\R^3)$ to $\varpi_R(fg)=(\varpi_R f)g$ yield
\begin{equation*}
 \norm{\varpi_R(fg)}_{H_\lambda^{b'}(\R^3)}
 =\lambda^{-\frac{3}{2}}\|F_\lambda\,g\big(\frac{\cdot}{\lambda}\big)\|_{H^{b'}(\R^3)}
 \ls_{b'}\lambda^{\frac{3}{2}}\norm{\varpi_R f}_{H_\lambda^{b'}(\R^3)}
 \norm{g}_{H_\lambda^{b'}(\R^3)},
\end{equation*}
which is \eqref{eq:app2-scaled-product}.
\end{proof}

\begin{lemma}[Estimates for weights, products and compositions]\label{lem:app2-derivative-shift}\label{lem:app2-allorder-algebra}
	\noindent\textup{(i)} Let $K\ge1$, $A,B\ge0$, $m,\ell\in\N_0$ and $0<\delta\le1$.
	There exists an absolute constant $C$ such that
	\begin{equation}\label{eq:app2-derivative-shift}
		K^{m+\ell}((m+\ell)!)^2 e^{A(m+\ell)^{16}+B(m+1)^{15}}
		\le K^\ell e^{C(1+A+B)(1+\ell)^{16}\delta^{-15}}
		K^m(m!)^2e^{(A+\delta(1+A+B))m^{16}}.
	\end{equation}
	If $A=B=0$, one also has
	\begin{equation}\label{eq:app2-gevrey-shift}
		K^{m+\ell}((m+\ell)!)^2\le (4K)^{m+\ell}(m!)^2(\ell!)^2 .
	\end{equation}
	
	\noindent\textup{(ii)} Let each of $\mathcal O,\mathcal O'$ be either an open set in a Euclidean space or $\R^3\times\T$, and let
	$H_f,H_g,A\ge0$ and $K_f,K_g\ge1$. For smooth functions $f,g$ defined on $\mathcal O'$ and $\mathcal O$, respectively, suppose that
	\begin{equation}\label{eq:app2-allorder-algebra-hypotheses}
		\begin{gathered}
			\norm{\nabla^m f}_{L^\infty(\mathcal O')}
			\le H_f K_f^m(m!)^2e^{Am^{16}},\quad
			\norm{\nabla^m g}_{L^\infty(\mathcal O)}
			\le H_g K_g^m(m!)^2e^{Am^{16}},\quad m\ge0.
		\end{gathered}
	\end{equation}
	For products, assume that $\mathcal O'=\mathcal O$ and that $fg$ is defined.
	For compositions, assume that $g:\mathcal O\to\mathcal O'$. Then one has, respectively,
	\begin{subequations}\label{eq:app2-allorder-algebra}
		\begin{gather}
			\norm{\nabla^m(fg)}_{L^\infty(\mathcal O)}
			\ls H_fH_g\max(K_f,K_g)^m(m!)^2e^{Am^{16}},
			\label{eq:app2-allorder-product}\\
			\norm{\nabla^m(f\circ g)}_{L^\infty(\mathcal O)}
			\le H_f\big(K_g(1+H_gK_f)e^A\big)^m(m!)^2e^{Am^{16}}.
			\label{eq:app2-allorder-composition}
		\end{gather}
	\end{subequations}
	The estimate \eqref{eq:app2-allorder-composition} requires only the bounds in \eqref{eq:app2-allorder-algebra-hypotheses} on
the derivatives of $g$ of order $1$ and higher.
	In the product case, if the left-hand side for $f$ in \eqref{eq:app2-allorder-algebra-hypotheses} is replaced by
	$\sum_{|\alpha|=m}\norm{\varpi_R\nabla^\alpha f}_{L^2(\mathcal O)}$, then
	\begin{equation}\label{eq:app2-allorder-weighted-product}
		\sum_{|\alpha|=m}\norm{\varpi_R\nabla^\alpha(fg)}_{L^2(\mathcal O)}
		\ls\binom{m+d-1}{d-1}H_fH_g\max(K_f,K_g)^m(m!)^2e^{Am^{16}},
		\quad d=\dim\mathcal O .
	\end{equation}
	The same estimate holds if the left-hand side for $g$ in \eqref{eq:app2-allorder-algebra-hypotheses} is replaced by the corresponding weighted $L^2$ norm.
\end{lemma}
\begin{proof}
		\noindent\textup{(i)} The binomial formula and the product representation of the factorial give
		\begin{equation*}
			\begin{gathered}
				(m+\ell)^{16}-m^{16}
				=\ell\sum_{j=1}^{16}\binom{16}{j}m^{16-j}\ell^{j-1}
				\le C(\ell m^{15}+\ell^{16}),\\
				\log\f{(m+\ell)!}{m!}
				=\sum_{j=1}^{\ell}\log(m+j)
				\le\ell\log(1+m+\ell)\le\ell(m+\ell).
			\end{gathered}
		\end{equation*}
		Applying Young's inequality to $\delta^{\frac{15}{16}}m^{15}$ and $C(1+\ell)\delta^{-\frac{15}{16}}$
		with exponents $\f{16}{15}$ and $16$ yields
		\begin{equation}\label{eq:app2-derivative-shift-young}
			C(1+\ell)m^{15}\le\delta m^{16}+C'(1+\ell)^{16}\delta^{-15}.
		\end{equation}
		It follows from $m\le m^{15}$, $(m+1)^{15}\le2^{14}(1+m^{15})$, $\delta^{-15}\ge1$ and \eqref{eq:app2-derivative-shift-young} that
		\begin{equation*}
			\begin{aligned}
				&\log\f{((m+\ell)!)^2e^{A(m+\ell)^{16}+B(m+1)^{15}}}{(m!)^2e^{Am^{16}}}\\
				&=A\big((m+\ell)^{16}-m^{16}\big)+B(m+1)^{15}
				+2\log\f{(m+\ell)!}{m!}\\
				&\le C(1+A+B)\big((1+\ell)m^{15}+(1+\ell)^{16}\big)\\
				&\le (1+A+B)\big(\delta m^{16}+C(1+\ell)^{16}\delta^{-15}\big).
			\end{aligned}
		\end{equation*}
		Exponentiating and multiplying both sides by $K^{m+\ell}(m!)^2e^{Am^{16}}$, one obtains \eqref{eq:app2-derivative-shift}.
		When $A=B=0$, the bound $\binom{m+\ell}{\ell}\le2^{m+\ell}$ implies
		\begin{equation*}
			K^{m+\ell}((m+\ell)!)^2
			=K^{m+\ell}\binom{m+\ell}{\ell}^{\!2}(m!)^2(\ell!)^2
			\le(4K)^{m+\ell}(m!)^2(\ell!)^2 ,
		\end{equation*}
		which is \eqref{eq:app2-gevrey-shift}.
		
		\noindent\textup{(ii)} If $m\ge2$, then $\binom mi\ge m$ for $1\le i\le m-1$, and the left-hand side below is at most $2+\f{m-1}{m}$.
		For $m=0,1$, the sum equals $1,2$, respectively. Thus
		\begin{equation}\label{eq:app2-allorder-binomial-sum}
			\sum_{i=0}^m\binom mi^{-1}\le3,\quad m\ge0.
		\end{equation}
		By the Leibniz formula, \eqref{eq:app2-allorder-algebra-hypotheses} and $i^{16}+(m-i)^{16}\le m^{16}$, one obtains
		\begin{equation*}
			\begin{aligned}
				\norm{\nabla^m(fg)}_{L^\infty(\mathcal O)}
				&\le\sum_{i=0}^m\binom mi
				\norm{\nabla^i f}_{L^\infty(\mathcal O)}\norm{\nabla^{m-i}g}_{L^\infty(\mathcal O)}\\
				&\le H_fH_g\max(K_f,K_g)^m(m!)^2e^{Am^{16}}
				\sum_{i=0}^m\binom mi^{-1},
			\end{aligned}
		\end{equation*}
		where $\binom mi(i!)^2((m-i)!)^2=(m!)^2\binom mi^{-1}$.
		A further application of \eqref{eq:app2-allorder-binomial-sum} gives \eqref{eq:app2-allorder-product}.
		
		Combining the Leibniz formula with \eqref{eq:app2-allorder-algebra-hypotheses} and \eqref{eq:app2-allorder-binomial-sum} yields
		\begin{equation*}
			\begin{aligned}
				\sum_{|\alpha|=m}\norm{\varpi_R\nabla^\alpha(fg)}_{L^2(\mathcal O)}
				&\le\sum_{i=0}^m\sum_{\substack{|\beta|=i\\|\gamma|=m-i}}
				\binom{\beta+\gamma}{\beta}
				\|\varpi_R\nabla^\beta f\|_{L^2(\mathcal O)}
				\|\nabla^\gamma g\|_{L^\infty(\mathcal O)}\\
				&\le\sum_{i=0}^m\binom mi\binom{m-i+d-1}{d-1}
				\|\nabla^{m-i}g\|_{L^\infty(\mathcal O)}
				\sum_{|\beta|=i}\|\varpi_R\nabla^\beta f\|_{L^2(\mathcal O)}\\
				&\le \binom{m+d-1}{d-1} H_fH_g\max(K_f,K_g)^m(m!)^2e^{Am^{16}}
				\sum_{i=0}^m\binom mi^{-1}\\
				&\le 3\binom{m+d-1}{d-1}H_fH_g\max(K_f,K_g)^m(m!)^2e^{Am^{16}},
			\end{aligned}
		\end{equation*}
		which is \eqref{eq:app2-allorder-weighted-product}. When the weight falls on $g$, interchange the roles of the two factors and argue in the same way.
		
		Finally, consider the estimate for compositions. Suppose that the order of differentiation is $m\ge1$. For $1\le k\le m$ and $n_1+\cdots+n_k=m$ ($n_i\ge1$),
		if $i\ne j$ and $n_i\ge n_j\ge2$, the factorial formula and the convexity of $x^{16}$ give
		\begin{equation}\label{eq:app2-allorder-composition-weights-Tao5}
			\begin{gathered}
				\f{(n_i+1)!(n_j-1)!}{n_i!n_j!}=\f{n_i+1}{n_j}\ge1,\\
				(n_i+1)^{16}-n_i^{16}\ge n_j^{16}-(n_j-1)^{16}.
			\end{gathered}
		\end{equation}
		Since $\binom{m}{k-1}\ge k$ and the convex function $x^{16}+(m+1-x)^{16}$ is bounded above on $[1,m]$ by $m^{16}+1$, one deduces from \eqref{eq:app2-allorder-composition-weights-Tao5} that
		\begin{equation}\label{eq:app2-allorder-composition-weights}
			\begin{gathered}
				k!\prod_{i=1}^k n_i!\le k!(m-k+1)!\le m!,\\
				k^{16}+\sum_{i=1}^k n_i^{16}
				\le k^{16}+(m-k+1)^{16}+k-1\le m^{16}+m .
			\end{gathered}
		\end{equation}
		
		In the Fa\`{a} di Bruno formula, sum over the partitions of the set of $m$ directions of differentiation. For given block sizes
		$n_1,\ldots,n_k$, there are $\f{m!}{\prod_{i=1}^k n_i!}$ ordered partitions into blocks, and each unordered partition occurs $k!$ times in the full sum.
		There are $\binom{m-1}{k-1}$ ordered tuples of positive integers satisfying $n_1+\cdots+n_k=m$.
		Using \eqref{eq:app2-allorder-algebra-hypotheses}, \eqref{eq:app2-allorder-composition-weights} and the binomial formula, one obtains
		\begin{equation*}
			\begin{aligned}
				\norm{\nabla^m(f\circ g)}_{L^\infty(\mathcal O)}
				&\le\sum_{k=1}^m\sum_{\substack{n_1+\cdots+n_k=m\\n_i\ge1}}
				\f{m!}{k!\prod_{i=1}^k n_i!}
				\|\nabla^k f\|_{L^\infty(\mathcal O')}
				\prod_{i=1}^k\norm{\nabla^{n_i}g}_{L^\infty(\mathcal O)}\\
				&\le H_fK_g^m m!\sum_{k=1}^m (H_gK_f)^k
				\sum_{\substack{n_1+\cdots+n_k=m\\n_i\ge1}}
				k!\big(\prod_{i=1}^k n_i!\big)
				e^{A(k^{16}+\sum_{i=1}^k n_i^{16})}\\
				&\le H_fK_g^m(m!)^2 e^{A(m^{16}+m)}H_gK_f(1+H_gK_f)^{m-1}\\
				&\le H_f\big(K_g(1+H_gK_f)e^A\big)^m(m!)^2e^{Am^{16}} .
			\end{aligned}
		\end{equation*}
		When $m=0$, the inclusion $g(\mathcal O)\subset\mathcal O'$ implies that
		$\norm{f\circ g}_{L^\infty(\mathcal O)}\le\norm f_{L^\infty(\mathcal O')}\le H_f$, which is \eqref{eq:app2-allorder-composition}.
\end{proof}

\begin{lemma}\label{lem:app2-phase-graph}
	Let $F(t,x,\theta)$ be periodic in $\theta\in\T$, let $\phi(t,x)$ be a real scalar field, and let
	$\lambda\ge1$, $q\in\{0,1,2\}$, $p\in\{2,\infty\}$, $K,H_\phi\ge1$, $H,A\ge0$.
	Suppose that the following bounds hold for $\ell+|\alpha|+k=m$, $0\le\ell\le q$ and for $\ell+|\alpha|=n$, $0\le\ell\le q$, $n\ge1$, respectively.
	\begin{subequations}\label{eq:app2-phase-graph-data}
		\begin{gather}
			\sup\limits_{0\le t\le T}\|\p_t^\ell\nabla_x^\alpha\p_\theta^k F(t)\|_{L^p(\R^3\times\T)}
			\le H K^m(m!)^2e^{Am^{16}},\label{eq:app2-phase-graph-data-field}\\
			\sup\limits_{0\le t\le T}\|\p_t^\ell\nabla_x^\alpha\phi(t)\|_{L^\infty(\R^3)}
			\le H_\phi K^n(n!)^2e^{An^{16}}.\label{eq:app2-phase-graph-data-phase}
		\end{gather}
	\end{subequations}
	Then for $\ell+|\alpha|=m$, $0\le\ell\le q$, one has
	\begin{equation}\label{eq:app2-phase-graph-jets}
		\lambda^{-m}\sup\limits_{0\le t\le T}
		\|\p_t^\ell\nabla_x^\alpha[F(t,x,\lambda\phi(t,x))]\|_{L^p(\R^3)}
		\le CHK\big(C(1+H_\phi)K^2\big)^m(m!)^2e^{CA(1+m^{16})},
	\end{equation}
	where $C$ is an absolute constant. The left-hand side requires only derivatives of $\phi$ up to order $m$ and derivatives of $F$ up to order $m+1$.
	When $p=\infty$, only derivatives of $F$ up to order $m$ are needed. All time derivatives are of order at most $q$.
	If $\varpi_R F$ satisfies \eqref{eq:app2-phase-graph-data-field}, then $F$ can be replaced by $\varpi_R F$ in \eqref{eq:app2-phase-graph-jets}.
\end{lemma}

\begin{proof}
	Set $\varphi(t,x)=(t,x,\lambda\phi(t,x))$. For a periodic profile $G$, take its continuous representative in $\theta$.
	It follows from $\norm{(G\circ\varphi)(t)}_{L^p(\R^3)}\le\norm{G(t)}_{L^p(\R^3;L^\infty(\T))}$ and $H^1(\T)\hookrightarrow L^\infty(\T)$ that
	\begin{equation}\label{eq:app2-phase-graph-trace}
		\norm{(G\circ\varphi)(t)}_{L^p(\R^3)}
		\le
		\begin{cases}
			C\big(\norm{G(t)}_{L^2(\R^3\times\T)}+\norm{\p_\theta G(t)}_{L^2(\R^3\times\T)}\big), & p=2,\\
			\norm{G(t)}_{L^\infty(\R^3\times\T)}, & p=\infty .
		\end{cases}
	\end{equation}
	When $m=0$, taking $G=F$ in \eqref{eq:app2-phase-graph-trace}
	and applying \eqref{eq:app2-phase-graph-data-field} give $\sup\limits_{0\le t\le T}\norm{(F\circ\varphi)(t)}_{L^p(\R^3)}\le CHKe^A$.
	
	Henceforth it is assumed that $m\ge1$. Denote the $m$ directions of differentiation in $\p_t^\ell\nabla_x^\alpha$ successively by $\mathfrak D_1,\ldots,\mathfrak D_m$.
	For $B\subset\{1,\ldots,m\}$, write $\mathfrak D_B=\prod_{j\in B}\mathfrak D_j$.
	Let $\mathcal P_k$ be the set of ordered partitions of $\{1,\ldots,m\}$ into $k$ nonempty blocks.
	For $(B_1,\ldots,B_k)\in\mathcal P_k$ and $I\subset\{1,\ldots,k\}$, write $n_i=|B_i|$ and
	$G=\big(\prod_{i\notin I}\mathfrak D_{B_i}\big)\p_\theta^{|I|}F$, where $\mathfrak D_j$ acts on $F$ with $\theta$ being fixed.
	The Fa\`{a} di Bruno formula yields
	\begin{equation}\label{eq:app2-phase-graph-chain}
		\begin{aligned}
			\p_t^\ell\nabla_x^\alpha(F\circ\varphi)
			&=\sum_{k=1}^m\f{1}{k!}
			\sum_{(B_1,\ldots,B_k)\in\mathcal P_k}
			\sum_{\substack{I\subset\{1,\ldots,k\}\\n_i=1\ (i\notin I)}}
			\lambda^{|I|}(G\circ\varphi)\prod_{i\in I}\mathfrak D_{B_i}\phi .
		\end{aligned}
	\end{equation}
	The total order of $G$ is $k$, and the orders of time differentiation in $G$, $\p_\theta G$ and each $\mathfrak D_{B_i}\phi$ are at most $\ell$.
	By \eqref{eq:app2-phase-graph-trace} and \eqref{eq:app2-phase-graph-data-field}, one has
	\begin{equation*}
		\sup\limits_{0\le t\le T}\norm{(G\circ\varphi)(t)}_{L^p(\R^3)}
		\le CHK^{k+1}((k+1)!)^2e^{A(k+1)^{16}}.
	\end{equation*}
	When $p=\infty$, the preceding estimate uses only derivatives of $F$ of order $k$.
	From \eqref{eq:app2-phase-graph-data-phase} and $|I|\le k\le m$ one deduces
	\begin{equation*}
		\begin{aligned}
			\lambda^{|I|-m}\prod_{i\in I}\sup\limits_{0\le t\le T}\norm{\mathfrak D_{B_i}\phi(t)}_{L^\infty(\R^3)}
			&\le H_\phi^{|I|}K^{\sum_{i\in I}n_i}
			\prod_{i\in I}(n_i!)^2 e^{A\sum_{i\in I}n_i^{16}}\\
			&\le (1+H_\phi)^k K^m\prod_{i=1}^k(n_i!)^2 e^{Am^{16}}.
		\end{aligned}
	\end{equation*}
Due to $(k+1)^{16}+m^{16}\le C(1+m^{16})$, one has
	\begin{equation}\label{eq:app2-phase-graph-term}
		\begin{aligned}
			&\lambda^{|I|-m}\sup\limits_{0\le t\le T}
			\|(G\circ\varphi)(t)\prod_{i\in I}\mathfrak D_{B_i}\phi(t)\|_{L^p(\R^3)}\\
			&\le CHK^{2m+1}e^{CA(1+m^{16})}(1+H_\phi)^k
			((k+1)!)^2\prod_{i=1}^k(n_i!)^2.
		\end{aligned}
	\end{equation}
	For given $n_1,\ldots,n_k$, there are $\f{m!}{\prod_{i=1}^k n_i!}$ ordered partitions into blocks and at most $2^k$ choices of $I$.
	In view of \eqref{eq:app2-allorder-composition-weights}, we have
	\begin{equation*}
		\f{m!}{k!\prod_{i=1}^k n_i!}((k+1)!)^2\prod_{i=1}^k(n_i!)^2
		=(k+1)^2m!\,k!\prod_{i=1}^k n_i!
		\le(k+1)^2(m!)^2 .
	\end{equation*}
	Substituting \eqref{eq:app2-phase-graph-term} into \eqref{eq:app2-phase-graph-chain},
	summing over the $\binom{m-1}{k-1}$ ordered distributions of the derivative orders, and using $(k+1)^2\le4^m$ and the binomial formula yield
	\begin{equation*}
		\begin{aligned}
			&\lambda^{-m}\sup\limits_{0\le t\le T}
			\|\p_t^\ell\nabla_x^\alpha(F\circ\varphi)(t)\|_{L^p(\R^3)}\\
			&\le CHK^{2m+1}(m!)^2e^{CA(1+m^{16})}
			\sum_{k=1}^m\binom{m-1}{k-1}(k+1)^2[2(1+H_\phi)]^k\\
			&\le CHK\big(C(1+H_\phi)K^2\big)^m(m!)^2e^{CA(1+m^{16})},
		\end{aligned}
	\end{equation*}
	which is \eqref{eq:app2-phase-graph-jets}.
	If $\varpi_R F$ satisfies \eqref{eq:app2-phase-graph-data-field}, it suffices to apply the same estimate to $\varpi_R F$  and note that
	$(\varpi_R F)\circ\varphi(t,x)=\varpi_R(x)(F\circ\varphi)(t,x)$.
\end{proof}

\subsection{Flow maps and related estimates}

\begin{lemma}[Weighted Poincar\'e inequality along the flow]\label{lem:appendix-flow-poincare}
	Let $T>0$. Suppose that $v,\rho$ and their first derivatives are continuous and bounded on $[0,T]\times\R^3$ and that $\rho$ has a positive lower bound.
	Let $X$ be the flow of $v$ defined by \eqref{eq:physical-flow}, and set
	$D=\p_t+v\cdot\nabla$, $\mathfrak m=\frac{\p_t\rho+\Div(\rho v)}{\rho}$.
	If $\xi\circ X\in H^1_0((0,T);L^2(\R^3;\R^3))$, then
	\begin{equation}\label{eq:appendix-flow-poincare}
		\int_0^T\!\!\int_{\R^3}\rho|\xi|^2\dd x\dd t
		\le\f{T^2}{\pi^2}\exp\big(\norm{\mathfrak m}_{L^1([0,T];L^\infty(\R^3))}\big)
		\int_0^T\!\!\int_{\R^3}\rho|(D+\mathfrak m)\xi|^2\dd x\dd t.
	\end{equation}
\end{lemma}
\begin{proof}
	A direct calculation shows that
	\begin{equation}\label{eq:appendix-flow-jacobian}
		\begin{aligned}
			\p_t(\det\nabla_yX)=((\Div v)\circ X)\det\nabla_yX .
		\end{aligned}
	\end{equation}
	Write $\varrho_X=(\rho\circ X)\det\nabla_yX$. By the chain rule, \eqref{eq:appendix-flow-jacobian} and the definition of $\mathfrak m$, one has
	\begin{equation}\label{eq:appendix-flow-mass-weight-evolution}
		\p_t \varrho_X
		=\big((D\rho+\rho\Div v)\circ X\big)\det\nabla_yX
		=(\mathfrak m\circ X)\varrho_X.
	\end{equation}
	Integrating \eqref{eq:appendix-flow-mass-weight-evolution} and using $\varrho_X(0,y)=\rho(0,y)$ yield
	\begin{equation}\label{eq:appendix-flow-mass-weight}
		\varrho_X(t,y)=\rho(t,X(t,y))\det\nabla_yX(t,y)
		=\rho(0,y)\exp\big(\int_0^t\mathfrak m(s,X(s,y))\dd s\big).
	\end{equation}
	It follows from \eqref{eq:appendix-flow-mass-weight} that for any $s,t\in[0,T]$,
	\begin{equation}\label{eq:appendix-flow-mass-weight-ratio}
		\f{\varrho_X(t,y)}{\varrho_X(s,y)}
		=\exp\big(\int_s^t\mathfrak m(\tau,X(\tau,y))\dd\tau\big)
		\le\exp\big(\norm{\mathfrak m}_{L^1([0,T];L^\infty(\R^3))}\big).
	\end{equation}
	
	The next step is to establish the identity
	\begin{equation}\label{eq:appendix-flow-mass-weighted-derivative}
		\p_t\big(\varrho_X(\xi\circ X)\big)=\varrho_X\big(((D+\mathfrak m)\xi)\circ X\big).
	\end{equation}
	To this end, take a test function $\varphi\in C_0^\infty((0,T)\times\R^3;\R^3)$.
	After integration by parts in $t$, a change of variables using \eqref{eq:physical-flow} and \eqref{eq:appendix-flow-mass-weight} gives
	\begin{equation*}
		\begin{aligned}
			\int_0^T\!\!\int_{\R^3}\p_t\big(\varrho_X(\xi\circ X)\big)\cdot(\varphi\circ X)\dd y\dd t
			&=-\int_0^T\!\!\int_{\R^3} \varrho_X(\xi\circ X)\cdot((D\varphi)\circ X)\dd y\dd t\\
			&=-\int_0^T\!\!\int_{\R^3}\rho\xi\cdot D\varphi\dd x\dd t .
		\end{aligned}
	\end{equation*}
Due to $\p_t\rho+\Div(\rho v)=\mathfrak m\rho$, the right-hand side is the action of $\rho(D+\mathfrak m)\xi$ on $\varphi$, which proves \eqref{eq:appendix-flow-mass-weighted-derivative}.

	By \eqref{eq:appendix-flow-mass-weight-evolution} and \eqref{eq:appendix-flow-mass-weight},
	$\varrho_X,\varrho_X^{-1},\p_t \varrho_X$ are bounded. Thus for almost every $y$,
	$\varrho_X(\cdot,y)(\xi\circ X)(\cdot,y)\in H^1_0((0,T);\R^3)$.
	
	After the change of variables $x=X(t,y)$, use \eqref{eq:appendix-flow-mass-weight} and apply \eqref{eq:appendix-poincare-two-ends}
	to $\big(\varrho_X(\xi\circ X)\big)(\cdot,y)$. Finally, using \eqref{eq:appendix-flow-mass-weight-ratio} and \eqref{eq:appendix-flow-mass-weighted-derivative}, one obtains
	\begin{equation*}
		\begin{aligned}
			\int_0^T\!\!\int_{\R^3}\rho|\xi|^2\dd x\dd t
			&=\int_{\R^3}\!\!\int_0^T\f{|\varrho_X(\xi\circ X)|^2}{\varrho_X}\dd t\dd y\\
			&\le\f{T^2}{\pi^2}\int_{\R^3}
			\f{\sup\limits_{0\le t\le T}\varrho_X(t,y)}{\inf\limits_{0\le t\le T}\varrho_X(t,y)}
			\int_0^T\f{|\p_t(\varrho_X(\xi\circ X))|^2}{\varrho_X}\dd t\dd y\\
			&\le\f{T^2}{\pi^2}\exp\big(\norm{\mathfrak m}_{L^1([0,T];L^\infty(\R^3))}\big)
			\int_{\R^3}\!\!\int_0^T \varrho_X|((D+\mathfrak m)\xi)\circ X|^2\dd t\dd y\\
			&=\f{T^2}{\pi^2}\exp\big(\norm{\mathfrak m}_{L^1([0,T];L^\infty(\R^3))}\big)
			\int_0^T\!\!\int_{\R^3}\rho|(D+\mathfrak m)\xi|^2\dd x\dd t .
		\end{aligned}
	\end{equation*}
	This is \eqref{eq:appendix-flow-poincare}.
\end{proof}

\begin{lemma}[Weighted Sobolev estimates for flow maps and compositions]\label{lem:app2-weighted-flow}
	Let $Y(t,s,\cdot)$ be the flow of the velocity field $b\in C([0,T];C^\infty(\R^3))$ from time $s$ to time $t$,
	$0\le t,s\le T$. Suppose that all spatial derivatives of $b$ are bounded
	and that $\varpi_R\nabla^\alpha b\in L^1([0,T];L^2(\R^3))$ at every order.
	Write
	\begin{equation}\label{eq:app2-weighted-flow-data}
		\begin{gathered}
			K=2+\sup\limits_{t,s\in[0,T]}
			\big(\norm{\nabla Y(t,s)}_{L^\infty(\R^3)}
			+\norm{(\nabla Y(t,s))^{-1}}_{L^\infty(\R^3)}\big),\\
			I_0=\int_0^T\norm{b(t)}_{L^\infty(\R^3)}\dd t,\quad
			I_1=\int_0^T\norm{\nabla b(t)}_{L^\infty(\R^3)}\dd t,\\
			Q_m=\big(1+\frac{I_0}{R}\big)^{\frac{5}{4}}
			e^{C(m+2)^3\log(m+3)}[K(1+I_1)]^{C(m+1)},\quad m\in\N_0,
		\end{gathered}
	\end{equation}
	where $R\ge1$ and $\varpi_R$ is as in Lemma~\ref{lem:app2-scaled-weight}. For $0\le t,s\le T$, it holds that
	\begin{equation}\label{eq:app2-weighted-flow-displacement}
		\norm{\varpi_R(Y(t,s)-\mathrm{id})}_{L^2(\R^3)}
		\ls \big(1+\frac{I_0}{R}\big)^{\frac{5}{4}}K^{\frac{3}{2}}\int_0^T\norm{\varpi_R b(t')}_{L^2(\R^3)}\dd t'.
	\end{equation}
	The derivative matrix of the flow map and its inverse satisfy
	\begin{equation}\label{eq:app2-weighted-flow-jets}
		\begin{aligned}
			&\norm{\varpi_R(\nabla Y(t,s)-\mathbf{I}_3)}_{H^m(\R^3)}
			+\norm{\varpi_R((\nabla Y(t,s))^{-1}-\mathbf{I}_3)}_{H^m(\R^3)}
			\le Q_m\int_0^T\norm{\varpi_R\nabla b(t')}_{H^m(\R^3)}\dd t' .
		\end{aligned}
	\end{equation}
	For smooth $f$, one has
	\begin{equation}\label{eq:app2-weighted-flow-composition}
		\norm{\varpi_R(f\circ Y(t,s))}_{H^m(\R^3)}
		\le Q_m\big(\norm{\varpi_R f}_{H^m(\R^3)}
		+\norm{\nabla f}_{L^\infty(\R^3)}\int_0^T\norm{\varpi_R b(t')}_{H^m(\R^3)}\dd t'\big).
	\end{equation}
	The constant $C$ is independent of $m,T,R,b,f$. All norms on the right-hand sides are assumed to be finite.
\end{lemma}
\begin{proof}
	Write $L^p_\varpi=L^p(\R^3;\varpi_R^2\dd x)$.
	The flow equation $\partial_t Y(t,s,x)=b(t,Y(t,s,x))$ and \eqref{eq:app2-weighted-flow-data} imply
	\begin{equation*}
		|Y(t,s,x)-x|\le I_0,\quad
		|\det\nabla Y(t,s,x)|^{-1}\le K^3,\quad
		\varpi_R(x)\le C\Big(1+\frac{I_0}{R}\Big)^{\frac{5}{4}}\varpi_R(Y(t,s,x)).
	\end{equation*}
	For $1\le p\le\infty$, changing variables by $x'=Y(t,s,x)$ and using the preceding estimate yield
	\begin{equation}\label{eq:app2-weighted-flow-pullback-tao6}
		\norm{f\circ Y(t,s)}_{L^p(\R^3;\varpi_R^2\dd x)}
		\le \big[C\big(1+\frac{I_0}{R}\big)^{\frac{5}{2}}K^3\big]^{\frac{1}{p}}\norm f_{L^p(\R^3;\varpi_R^2\dd x)} .
	\end{equation}
It follows from $\partial_t Y(t,s,x)=b(t,Y(t,s,x))$ that
	\begin{equation*}
		\varpi_R(x)\big(Y(t,s,x)-x\big)
		=\int_s^t\varpi_R(x)b(\tau,Y(\tau,s,x))\dd\tau .
	\end{equation*}
	Taking the $L^2(\R^3)$ norm of this identity, applying Minkowski's integral inequality and then taking $p=2$ and $f=b(\tau,\cdot)$ in \eqref{eq:app2-weighted-flow-pullback-tao6}
    , one obtains
	\begin{equation*}
		\begin{aligned}
			\norm{\varpi_R(Y(t,s)-\mathrm{id})}_{L^2(\R^3)}
			&\le\int_{\min(t,s)}^{\max(t,s)}
			\norm{\varpi_R(b(\tau)\circ Y(\tau,s))}_{L^2(\R^3)}\dd\tau\\
			&\le C\big(1+\frac{I_0}{R}\big)^{\frac54}K^{\frac32}
			\int_{\min(t,s)}^{\max(t,s)}\norm{\varpi_R b(\tau)}_{L^2(\R^3)}\dd\tau\\
			&\ls \big(1+\frac{I_0}{R}\big)^{\frac54}K^{\frac32}
			\int_0^T\norm{\varpi_R b(\tau)}_{L^2(\R^3)}\dd\tau.
		\end{aligned}
	\end{equation*}

For a smooth compactly supported tensor $a=(a_\iota)$ and an integer $m\ge1$, write
	\begin{equation*}
		q_0=\infty,\quad q_k=\f{2m}{k}\ (1\le k\le m),\quad
		A_k=\max_{\iota,\ |\alpha|\le k}
		\norm{\nabla^\alpha a_\iota}_{L^{q_k}(\R^3;\varpi_R^2\dd x)}\quad(0\le k\le m).
	\end{equation*}
	For $1\le|\alpha|\le k<m$, choose $j$ such that $\alpha_j\ge1$. Integrating by parts in $x_j$ and using $\p_j(\varpi_R^2)=2\varpi_R^2\p_j\log\varpi_R$ give
	\begin{equation*}
		\begin{aligned}
			\norm{\nabla^\alpha a_\iota}_{L^{q_k}(\R^3;\varpi_R^2\dd x)}^{q_k}
			&=-\int_{\R^3}\varpi_R^2 \nabla^{\alpha-e_j}a_\iota\,\p_j(|\nabla^\alpha a_\iota|^{q_k-2}\nabla^\alpha a_\iota)\dd x\\
			&\quad-2\int_{\R^3}\varpi_R^2(\p_j\log\varpi_R)\nabla^{\alpha-e_j}a_\iota|\nabla^\alpha a_\iota|^{q_k-2}
            \nabla^\alpha a_\iota\dd x .
		\end{aligned}
	\end{equation*}
	In view of $|\p_j\log\varpi_R|\le C$, $|\p_j(|\nabla^\alpha a_\iota|^{q_k-2}\nabla^\alpha a_\iota)|\le(q_k-1)|\nabla^\alpha a_\iota|^{q_k-2}|\p_j\nabla^\alpha a_\iota|$ and $q_k-1\le2m$, the right-hand side is bounded above by
	\begin{equation*}
		Cm\int_{\R^3}\varpi_R^2|\nabla^{\alpha-e_j}a_\iota|\,|\nabla^\alpha a_\iota|^{q_k-2}\bigl(|\p_j\nabla^\alpha a_\iota|+|\nabla^\alpha a_\iota|\bigr)\dd x .
	\end{equation*}
	Applying H\"older's inequality to $|\nabla^{\alpha-e_j}a_\iota|$, $|\nabla^\alpha a_\iota|^{q_k-2}$ and $|\p_j\nabla^\alpha a_\iota|+|\nabla^\alpha a_\iota|$ with respect to the measure $\varpi_R^2\dd x$,
	with exponents $q_{k-1}$, $\frac{q_k}{q_k-2}$ and $q_{k+1}$, respectively, one finds
	\begin{equation*}
		\begin{aligned}
			\norm{\nabla^\alpha a_\iota}_{L^{q_k}(\R^3;\varpi_R^2\dd x)}^{q_k}
			&\le Cm\int_{\R^3}\varpi_R^2|\nabla^{\alpha-e_j}a_\iota|
			|\nabla^\alpha a_\iota|^{q_k-2}
			\big(|\nabla^{\alpha+e_j}a_\iota|+|\nabla^\alpha a_\iota|\big)\dd x\\
			&\le Cm A_{k-1}A_{k+1}
			\norm{\nabla^\alpha a_\iota}_{L^{q_k}(\R^3;\varpi_R^2\dd x)}^{q_k-2}.
		\end{aligned}
	\end{equation*}
	For $|\alpha|=0$, it suffices to apply H\"older's inequality directly. Hence $A_k^2\le Cm A_{k-1}A_{k+1}$. When $a\not\equiv0$, the sequence $\{A_k(Cm)^{-\frac{k(m-k)}{2}}\}$ is positive and log-convex, which implies that
	\begin{equation}\label{eq:app2-weighted-flow-interpolation}
		A_k\le (Cm)^{\frac{k(m-k)}{2}}
		A_0^{1-\frac{k}{m}} A_m^{\frac{k}{m}},\quad 0\le k\le m .
	\end{equation}

	For $a$ with finite $A_0$ and $A_m$, it is multiplied  by a scaled cutoff function taking values in $[0,1]$.
	The the Leibniz formula gives convergence in the weighted $H^m$ norm and Fatou's lemma yields \eqref{eq:app2-weighted-flow-interpolation}.

	Denote the sum of the weighted norms of the flow derivatives and the time integral of the velocity derivatives by
	\begin{equation*}
		J_m=\sup\limits_{t,s\in[0,T]}\sum_{|\alpha|\le m}
		\norm{\nabla^\alpha(\nabla Y(t,s)-\mathbf I_3)}_{L^2_\varpi},
		\quad \mathcal I_m=\int_0^T\norm{\varpi_R\nabla b(\tau)}_{H^m(\R^3)}\dd\tau .
	\end{equation*}
	Integrating $\p_t\nabla Y=((\nabla b)\circ Y)\nabla Y$ and using \eqref{eq:app2-weighted-flow-pullback-tao6}, we obtain
	\begin{equation}\label{eq:app2-weighted-flow-variation-Tao99}
		J_0\le C (1+\f{I_0}{R})^{\frac{5}{4}}K^{\frac{5}{2}}\mathcal I_0.
	\end{equation}
	For $n\ge2$, set $F_n(t,s)=\p_t\nabla^nY(t,s)-((\nabla b(t))\circ Y(t,s))\nabla^nY(t,s)$.
	By the identity $\nabla^nY(s,s)=0$, one has
	\begin{equation}\label{eq:app2-weighted-flow-variation}
		\nabla^nY(t,s,x)
		=\int_s^t\nabla Y(t,\tau,Y(\tau,s,x))\,F_n(\tau,s,x)\dd\tau .
	\end{equation}
	The chain rule bounds the terms in $F_n$ by expressions of the form
	\begin{equation*}
		|(\nabla^\ell b(t))\circ Y|\prod_{\mu=1}^{\ell}|\nabla^{n_\mu}Y|,
		\quad 2\le\ell\le n,\quad n_\mu\ge1,\quad \sum_{\mu=1}^{\ell}n_\mu=n
	\end{equation*}
	with the sum of the coefficients at most $2^{n-1}n!$. Due to $n_\mu\le n-1$, one deduces from \eqref{eq:app2-weighted-flow-variation}
and order by order that $\nabla^nY$ is uniformly bounded. Next, using \eqref{eq:app2-weighted-flow-pullback-tao6} to put the velocity factor $(\nabla^\ell b)\circ Y$ in $L^1([0,T];L^2_\varpi)$ and taking the remaining factors in $L^\infty$. Substitution into \eqref{eq:app2-weighted-flow-variation}, together with $J_0<\infty$, gives $J_m<\infty$.

	Now for $1\le\ell\le n\le k+1$, $n_1+\cdots+n_\ell=n$ and $n_\mu\ge1$, set
	\begin{equation*}
		i_0=k+\ell-n,\quad i_\mu=n_\mu-1,\quad
		\vartheta=\f{i_0}{k},\quad
		\sum_{\mu=0}^\ell i_\mu=k,\quad i_0\ge\ell-1.
	\end{equation*}
	Apply \eqref{eq:app2-weighted-flow-pullback-tao6} to $(\nabla^\ell b)\circ Y$
	and \eqref{eq:app2-weighted-flow-interpolation} to each flow derivative $\nabla^{n_\mu}Y$ (take $m=k$ and $a=\nabla Y-\mathbf I_3$, and use $K$ directly when $n_\mu=1$).
	Take $q_0=\infty$ and $q_{i_\mu}=2k/i_\mu$ ($i_\mu>0$). In view of $\sum_{\mu=0}^\ell\f{1}{q_{i_\mu}}=\f12$ and $\sum_{\mu=0}^\ell i_\mu(k-i_\mu)\le k^2$, H\"older's inequality gives
	\begin{equation}\label{eq:app2-weighted-flow-chain-term-Tao8}
		\begin{aligned}
			&\||(\nabla^\ell b)\circ Y|\prod_{\mu=1}^\ell|\nabla^{n_\mu}Y|\|_{L^2_\varpi}\\
			&\le e^{C(k+1)^2\log(k+2)} ((1+\f{I_0}{R})^{\frac{5}{4}})^\vartheta K^{\ell-1+\frac{5}{2}\vartheta}
			\norm{\nabla b}_{L^\infty(\R^3)}^{1-\vartheta}
			\norm{\varpi_R\nabla b}_{H^k(\R^3)}^\vartheta J_k^{1-\vartheta},
		\end{aligned}
	\end{equation}
	where \eqref{eq:app2-weighted-flow-pullback-tao6} gives $((1+\f{I_0}{R})^{\frac{5}{4}})^\vartheta K^{\frac32\vartheta}$, and the lower
order factors from the flow derivatives are used to give the factor $K^{\ell-1+\vartheta}$.
	The constants arising from the norm equivalence in Lemma~\ref{lem:app2-scaled-weight} and the summation over derivative components are included in the exponential constant.

	H\"older's inequality gives
	\begin{equation}\label{eq:app2-weighted-flow-chain-term-Tao7}
		\int_0^T\norm{\nabla b(\tau)}_{L^\infty(\R^3)}^{1-\vartheta}
		\norm{\varpi_R\nabla b(\tau)}_{H^m(\R^3)}^\vartheta\dd\tau
		\le(1+I_1)^{1-\vartheta}\mathcal I_m^\vartheta .
	\end{equation}
	It follows from \eqref{eq:app2-weighted-flow-variation}, \eqref{eq:app2-weighted-flow-chain-term-Tao8} and
    \eqref{eq:app2-weighted-flow-chain-term-Tao7} that for $m\ge1$ and taking $k=m$
	\begin{equation}\label{eq:app2-weighted-flow-chain-term-Tao10}
		\begin{aligned}
			J_m &\le J_0+e^{C(m+1)^2\log(m+2)}
			\max\limits_{2\le\ell\le n\le m+1}
			\big[K^{\ell+\frac{5}{2}\vartheta}
			((1+\f{I_0}{R})^{\frac{5}{4}}\mathcal I_m)^\vartheta(1+I_1)^{1-\vartheta}J_m^{1-\vartheta}\big].
		\end{aligned}
	\end{equation}

    Applying Young's inequality to the second term on the right-hand side of \eqref{eq:app2-weighted-flow-chain-term-Tao10} yields
    \begin{equation}\label{eq:app2-weighted-flow-chain-term-Tao111}
		\begin{aligned}
		&e^{C(m+1)^2\log(m+2)}K^{\ell+\frac52\vartheta}(1+I_1)^{1-\vartheta}
      ((1+\f{I_0}{R})^{\frac{5}{4}}\mathcal I_m)^\vartheta J_m^{1-\vartheta}\\
&\leq  \f12J_m+(2e^{C(m+1)^2\log(m+2)}K^{\ell+\frac52\vartheta}(1+I_1)^{1-\vartheta})^{\frac{1}{\vartheta}}
      (1+\f{I_0}{R})^{\frac{5}{4}}\mathcal I_m.
		\end{aligned}
	\end{equation}
Substituting \eqref{eq:app2-weighted-flow-chain-term-Tao111} into \eqref{eq:app2-weighted-flow-chain-term-Tao10}.
Note that due to $\vartheta\ge\frac{\ell-1}{m}$, one has $\vartheta^{-1}\le m$ and $\frac{\ell}{\vartheta}\le2m$.
Then using \eqref{eq:app2-weighted-flow-variation-Tao99}, one obtains
    \begin{equation}\label{eq:app2-weighted-flow-direct-jets}
		J_m\le (1+\f{I_0}{R})^{\frac{5}{4}}e^{C_1(m+2)^3\log(m+3)}[K(1+I_1)]^{C_1(m+1)}\mathcal I_m,\quad m\ge0,
	\end{equation}
	where $C_1$ is an absolute constant and the case of $m=0$ follows from \eqref{eq:app2-weighted-flow-variation-Tao99}.

The identity $(\nabla Y)^{-1}-\mathbf I_3=-(\nabla Y)^{-1}(\nabla Y-\mathbf I_3)$
	implies that $\norm{(\nabla Y)^{-1}-\mathbf I_3}_{L^2_\varpi}\le KJ_0$.
	Successive differentiation of $\p_j (\nabla Y)^{-1}=-(\nabla Y)^{-1}(\p_j\nabla Y)(\nabla Y)^{-1}$ shows that the terms in $\nabla^\alpha (\nabla Y)^{-1}$ ($n=|\alpha|\ge1$) are of the form
	\begin{equation*}
		\begin{gathered}
		(\nabla Y)^{-1}(\nabla^{\beta_1}\nabla Y)(\nabla Y)^{-1}\cdots(\nabla^{\beta_\ell}\nabla Y)(\nabla Y)^{-1},\\
		i_\mu=|\beta_\mu|\ge1,\sum_{\mu=1}^{\ell}i_\mu=n .
		\end{gathered}
	\end{equation*}
	Taking $q_{i_\mu}=\frac{2n}{i_\mu}$ so that $\sum_{\mu=1}^{\ell}\frac{1}{q_{i_\mu}}=\frac12$.
	By H\"older's inequality and \eqref{eq:app2-weighted-flow-interpolation} (with $m=n$, $a=\nabla Y-\mathbf I_3$, $A_n\le J_n$ and $\norm{\nabla Y-\mathbf I_3}_{L^\infty}\le K$), one obtains
	\begin{equation*}
		\begin{aligned}
			&\|(\nabla Y)^{-1}(\nabla^{\beta_1}\nabla Y)(\nabla Y)^{-1}\cdots(\nabla^{\beta_\ell}\nabla Y)(\nabla Y)^{-1}\|_{L^2_\varpi}\\
			&\le K^{\ell+1}\prod_{\mu=1}^{\ell}\|\nabla^{\beta_\mu}\nabla Y}_{L^{q_{i_\mu}\|_\varpi}\\
			&\le K^{\ell+1}\prod_{\mu=1}^{\ell}
			\big[(Cn)^{\frac{i_\mu(n-i_\mu)}{2}} K^{1-\frac{i_\mu}{n}} J_n^{\frac{i_\mu}{n}}\big]\\
			&\le (Cn)^{\frac{n^2}{2}}K^{2\ell}J_n.
		\end{aligned}
	\end{equation*}
	Counting multiplicities according to the Leibniz formula, the number of terms in the derivative of order $n$ is at most $\prod_{r=0}^{n-1}(2r+1)\le(2n+1)^n$.
	Combining this with the zero-th order estimate and using $1\le\ell\le n\le m$ and $J_n\le J_m$ yield
	\begin{equation*}
		\sum_{|\alpha|\le m}\norm{\nabla^\alpha((\nabla Y)^{-1}-\mathbf I_3)}_{L^2_\varpi}
		\le e^{C(m+1)^2\log(m+2)}K^{2m+1}J_m .
	\end{equation*}
	The norm equivalence in Lemma~\ref{lem:app2-scaled-weight} and \eqref{eq:app2-weighted-flow-direct-jets} now give \eqref{eq:app2-weighted-flow-jets}.

Finally, we prove \eqref{eq:app2-weighted-flow-composition}. One infers from the two-sided norm equivalence in Lemma~\ref{lem:app2-scaled-weight} and the identity
	$\nabla^\alpha\nabla u=(\nabla^{\alpha+e_j}u)_{j=1}^3$
	\begin{equation}\label{eq:app2-weighted-flow-weighted-index}
		\norm{\varpi_R\nabla u}_{H^{n-1}(\R^3)}
		\le e^{Cn\log(n+1)}\norm{\varpi_R u}_{H^n(\R^3)},\quad n\ge1 .
	\end{equation}
Let $2\le n\le m$ and $|\alpha|=n$. By the chain rule, the terms in $\nabla^\alpha(f\circ Y)$ are bounded by expressions of the form
	\begin{equation*}
	|(\nabla^\ell f)\circ Y|\prod_{\mu=1}^{\ell}|\nabla^{n_\mu}Y|,
		\quad 1\le\ell\le n,\quad n_\mu\ge1,\quad \sum_{\mu=1}^{\ell}n_\mu=n
	\end{equation*}
	A calculation analogous to that in \eqref{eq:app2-weighted-flow-chain-term-Tao8} gives
	\begin{equation}\label{eq:app2-weighted-flow-weighted-index-Tao13}
		\begin{aligned}
			\big\||(\nabla^\ell f)\circ Y|\prod_{\mu=1}^{\ell}|\nabla^{n_\mu}Y|\big\|_{L^2_\varpi}
			&\le e^{Cn^2\log(n+1)}((1+\f{I_0}{R})^{\frac{5}{4}})^{\vartheta_\ell}K^{\ell-1+\frac52\vartheta_\ell}\\
			&\quad\times\norm{\varpi_R\nabla f}_{H^{n-1}(\R^3)}^{\vartheta_\ell}
			\bigl(\norm{\nabla f}_{L^\infty(\R^3)}J_{n-1}\bigr)^{1-\vartheta_\ell},
		\end{aligned}
	\end{equation}
where $\vartheta_\ell=\frac{\ell-1}{n-1}$.
	It follows from \eqref{eq:app2-weighted-flow-weighted-index} and \eqref{eq:app2-weighted-flow-direct-jets} that
	\begin{equation}\label{eq:app2-weighted-flow-weighted-index-Tao14}
		\begin{gathered}
			\norm{\varpi_R\nabla f}_{H^{n-1}(\R^3)}
			\le e^{Cn\log(n+1)}\norm{\varpi_R f}_{H^m(\R^3)},\\
			J_{n-1}
			\le (1+\f{I_0}{R})^{\frac{5}{4}} e^{C(n+1)^3\log(n+2)}[K(1+I_1)]^{Cn}
			\int_0^T\norm{\varpi_R b(\tau)}_{H^m(\R^3)}\dd\tau .
		\end{gathered}
	\end{equation}
	Substituting \eqref{eq:app2-weighted-flow-weighted-index-Tao14} into \eqref{eq:app2-weighted-flow-weighted-index-Tao13} and
   summing the terms in the chain rule over $\ell$ yield
	\begin{equation*}
		\begin{aligned}
			&\sum_{|\alpha|=n}\norm{\nabla^\alpha(f\circ Y(t,s))}_{L^2_\varpi}\\
			&\le (1+\f{I_0}{R})^{\frac{5}{4}} e^{C(m+2)^3\log(m+3)}[K(1+I_1)]^{C(m+1)}\\
			&\quad\times\sum_{\ell=1}^n\norm{\varpi_R f}_{H^m(\R^3)}^{\vartheta_\ell}
			\big(\norm{\nabla f}_{L^\infty(\R^3)}
			\int_0^T\norm{\varpi_R b(\tau)}_{H^m(\R^3)}\dd\tau\big)^{1-\vartheta_\ell}.
		\end{aligned}
	\end{equation*}

	The estimates of orders zero and one follow from \eqref{eq:app2-weighted-flow-pullback-tao6}
	and $\nabla(f\circ Y)=((\nabla f)\circ Y)\nabla Y$, respectively.
	Applying $a^\vartheta b^{1-\vartheta}\le\max(a,b)\le a+b$ ($a,b\ge0$) to the higher-order terms, summing and using the norm equivalence in Lemma~\ref{lem:app2-scaled-weight},
	one obtains \eqref{eq:app2-weighted-flow-composition} with $C$ in \eqref{eq:app2-weighted-flow-data} sufficiently large.
\end{proof}

\begin{lemma}\label{lem:app2-lifted-flow}
	Let $k\in\R^3$, $|k|=1$ and $\lambda\ge1$. Let $\tilde u_n(t,y,\theta)$ be smooth periodic vector fields
	with bounded first derivatives, $1\le n\le N$, and suppose that $k\cdot \tilde u_1=0$.
	Write $\widetilde u=\sum\limits_{n=1}^N\lambda^{-n}\tilde u_n$,
	and let $Y(t,s,\cdot)$ be the flow of $u(t,y)=\widetilde u(t,y,\lambda k\cdot y)$.
	Let $\widetilde Y(t,s,\cdot)$ be the flow of $(\widetilde u,\lambda k\cdot\widetilde u)$ on $\R^3\times\T$.
	Denote the projection by $\pi_y(y,\theta)=y$. For $t,s\in[0,T]$, one has
	\begin{subequations}\label{eq:app2-lifted-flow}
		\begin{gather}
			Y(t,s,y)=\pi_y\widetilde Y(t,s,y,\lambda k\cdot y),\label{eq:app2-lifted-flow-restriction}\\
			\norm{\nabla_yY(t,s)-\mathbf{I}_3}_{L^\infty(\R^3)}
			\le (1+\lambda)
			\big[\exp\big(\int_0^T
			\norm{\nabla_{y,\theta}(\widetilde u,\lambda k\cdot\widetilde u)(t')}_{L^\infty(\R^3\times\T)}
			\dd t'\big)-1\big].\label{eq:app2-lifted-flow-gradient}
		\end{gather}
	\end{subequations}
	If all the $\tilde u_n$ are fixed before $\lambda$ is chosen, then the integral in \eqref{eq:app2-lifted-flow-gradient} is $O(\lambda^{-1})$,
	so the first derivative estimates for $Y(t,s,\cdot)$ and its inverse can be taken independent of $\lambda$.
\end{lemma}

\begin{proof}
	Let $(\eta(\tau),\vartheta(\tau))$ be the trajectory of $(\widetilde u,\lambda k\cdot\widetilde u)$
    on $\R^3\times\R$ starting at time $s$ from $(y,\theta)$.
	Reducing its angular variable modulo $2\pi$ gives $\widetilde Y(\tau,s,y,\theta)$.
	The flow equation yields
	\begin{equation*}
		\begin{gathered}
			\dot\eta(\tau)=\widetilde u(\tau,\eta(\tau),\vartheta(\tau)),\quad
			\eta(s)=y,\quad \vartheta(s)=\theta,\\
			\dot\vartheta(\tau)=\lambda k\cdot\widetilde u(\tau,\eta(\tau),\vartheta(\tau))
			=\lambda k\cdot\dot\eta(\tau).
		\end{gathered}
	\end{equation*}
	Since $\lambda$ and $k$ are fixed, the fundamental theorem of calculus gives
	\begin{equation}\label{eq:app2-lifted-flow-phase-identity}
		\begin{aligned}
			\vartheta(\tau)-\lambda k\cdot\eta(\tau)
			=\vartheta(s)-\lambda k\cdot\eta(s)
			+\int_s^\tau\underbrace{\big(\dot\vartheta(r)-\lambda k\cdot\dot\eta(r)\big)}_{=0}\dd r
			=\theta-\lambda k\cdot y.
		\end{aligned}
	\end{equation}
	Taking $\theta=\lambda k\cdot y$ in \eqref{eq:app2-lifted-flow-phase-identity}, one obtains
	$\vartheta(\tau)=\lambda k\cdot\eta(\tau)$. Thus
	\begin{equation*}
		\dot\eta(\tau)=\widetilde u(\tau,\eta(\tau),\lambda k\cdot\eta(\tau))
		=u(\tau,\eta(\tau)),\quad \eta(s)=y.
	\end{equation*}
	By uniqueness of the flow, $\eta(t)=Y(t,s,y)$ holds, which is \eqref{eq:app2-lifted-flow-restriction}.

	Differentiating the flow equation with respect to $(y,\theta)$ yields
\begin{equation}\label{eq:app2-lifted-flow-variation}
  \begin{gathered}
  \p_t\nabla_{y,\theta}\widetilde Y(t,s)
  =\big[\nabla_{y,\theta}(\widetilde u,\lambda k\cdot\widetilde u)(t)\circ\widetilde Y(t,s)\big]
   \nabla_{y,\theta}\widetilde Y(t,s),\\
  \nabla_{y,\theta}\widetilde Y(s,s)=\mathbf I_4.
 \end{gathered}
\end{equation}
   It follows from Gronwall's inequality to \eqref{eq:app2-lifted-flow-variation} that
   \begin{equation}\label{gm-a2}
	\|(\nabla_{y,\theta}\widetilde Y)(\tau,s)\|_{L^\infty(\R^3\times\T)}
	\le
	\exp\big(
		\int_{\min(\tau,s)}^{\max(\tau,s)}
		\norm{\nabla_{y,\theta}(\widetilde u,\lambda k\cdot\widetilde u)(r)}_{L^\infty(\R^3\times\T)}\dd r
	\big).
    \end{equation}
	Integrating \eqref{eq:app2-lifted-flow-variation} from $s$ to $t$, taking the $L^\infty$ norm and then using \eqref{gm-a2}, one obtains
	\begin{equation}\label{eq:app2-lifted-flow-full-gradient-difference}
		\begin{aligned}
			&\|\nabla_{y,\theta}\widetilde Y)(t,s)-\mathbf I_4\|_{L^\infty(\R^3\times\T)}\\
			&\le \int_{\min(t,s)}^{\max(t,s)}
       \norm{\nabla_{y,\theta}(\widetilde u,\lambda k\cdot\widetilde u)(\tau)}_{L^\infty(\R^3\times\T)}
				\exp\big(\int_{\min(\tau,s)}^{\max(\tau,s)}\norm{\nabla_{y,\theta}(\widetilde u,\lambda k\cdot\widetilde u)
             (r)}_{L^\infty(\R^3\times\T)}\dd r\big)\dd\tau\\
			&=\exp\big(\int_{\min(t,s)}^{\max(t,s)}
      \norm{\nabla_{y,\theta}(\widetilde u,\lambda k\cdot\widetilde u)(\tau)}_{L^\infty(\R^3\times\T)}\dd\tau\big)-1.
		\end{aligned}
	\end{equation}
The projection $\pi_y(y,\theta)=y$ has Jacobian matrix $\nabla_{y,\theta}\pi_y=(\mathbf I_3\;\;0_{3\times1})$.
Differentiating \eqref{eq:app2-lifted-flow-restriction} with respect to $y$
and using $\nabla_{y,\theta}\pi_y\binom{\mathbf I_3}{\lambda k^{\mathsf T}}=\mathbf I_3$ give
	\begin{equation}\label{eq:app2-lifted-flow-matrix-bound-Tao-20}
		\nabla_yY(t,s,y)-\mathbf I_3
		=\nabla_{y,\theta}\pi_y\big((\nabla_{y,\theta}\widetilde Y)(t,s,y,\lambda k\cdot y)-\mathbf I_4\big)
		\binom{\mathbf I_3}{\lambda k^{\mathsf T}} .
	\end{equation}
	Due to $|\nabla_{y,\theta}\pi_y|_{\mathrm{op}}=1$ and
	$\big|\binom{\mathbf I_3}{\lambda k^{\mathsf T}}\big|_{\mathrm{op}}=\sqrt{1+\lambda^2}\le1+\lambda$,
	taking the $L^\infty(\R^3)$ norm in \eqref{eq:app2-lifted-flow-matrix-bound-Tao-20} and using \eqref{eq:app2-lifted-flow-full-gradient-difference} yield \eqref{eq:app2-lifted-flow-gradient}.

	It follows from $k\cdot \tilde u_1=0$ that $\lambda k\cdot\widetilde u=\sum_{n=2}^N\lambda^{1-n}k\cdot \tilde u_n$.
	Hence
	\begin{equation*}
		\begin{aligned}
			&\norm{\nabla_{y,\theta}(\widetilde u,\lambda k\cdot\widetilde u)(\tau)}_{L^\infty(\R^3\times\T)}\\
			&\le \sum_{n=1}^N\lambda^{-n}\norm{\nabla_{y,\theta} \tilde u_n(\tau)}_{L^\infty(\R^3\times\T)}
			    +\sum_{n=2}^N\lambda^{1-n}\norm{\nabla_{y,\theta}\tilde u_n(\tau)}_{L^\infty(\R^3\times\T)}\\
			&\le 2\lambda^{-1}\sum_{n=1}^N\norm{\nabla_{y,\theta}\tilde u_n(\tau)}_{L^\infty(\R^3\times\T)}.
		\end{aligned}
	\end{equation*}
	Write $I_u=2\sum_{n=1}^N\int_0^T\norm{\nabla_{y,\theta}\tilde u_n(\tau)}_{L^\infty(\R^3\times\T)}\dd\tau$.
	Once the functions $\tilde u_n$ have been fixed, one has $\int_0^T \norm{\nabla_{y,\theta}(\widetilde u,\lambda k\cdot\widetilde u)(\tau)}_{L^\infty(\R^3\times\T)}\dd\tau\le I_u\lambda^{-1}$ and $I_u$ is independent of $\lambda$.
	Combining \eqref{eq:app2-lifted-flow-gradient} with $e^u-1\le u e^u$ for $u\ge0$, one obtains
	\begin{equation*}
		\norm{\nabla_yY(t,s)-\mathbf I_3}_{L^\infty(\R^3)}
		\le (1+\lambda)(e^{I_u/\lambda}-1)
		\le (1+\lambda)\f{I_u}{\lambda}e^{I_u/\lambda}
		\le 2I_u e^{I_u}.
	\end{equation*}
	In view of $Y(t,s)^{-1}=Y(s,t)$, interchanging $t,s$ gives the first derivative estimate for the inverse flow map. In this case the first derivative estimates for the flow map and its inverse are independent of $\lambda$.
\end{proof}

\begin{lemma}[Piola transform]\label{lem:app2-piola}\label{lem:app2-piola-weak-form}\label{lem:app2-fixed-projection}
\noindent\textup{(i)} Let $X:\R^3\to\R^3$ be a smooth orientation-preserving diffeomorphism. For a smooth vector field $U$,
\begin{equation}\label{eq:app2-piola}
 \Div_y\big(\det(\nabla_yX)(\nabla_yX)^{-1}(U\circ X)\big)
 =\det(\nabla_yX)(\Div_xU)\circ X.
\end{equation}
Suppose that $X(t,\cdot)$ is the flow of $v$ on $[0,T]$, $T>0$. Let $v,\rho\in C^1_{\rm loc}([0,T]\times\R^3)$,
$\rho>0$ and $\mathfrak m=\frac{\p_t\rho+\Div(\rho v)}{\rho}$.
Write $D=\p_t+v\cdot\nabla$ and use $\varrho_X$ from \eqref{eq:appendix-flow-mass-weight} to define
\begin{equation}\label{eq:app2-piola-map}
 (\mathscr X_t Z)(y)=\varrho_X(t,y)(\nabla_yX(t,y))^{-1} Z(t,X(t,y)).
\end{equation}
For $Z\in L^2_{\rm loc}((0,T)\times\R^3;\R^3)$, one has the distributional identities
\begin{subequations}\label{eq:app2-mass-piola}
 \begin{gather}
  \Div_y(\mathscr X_t Z)=\det(\nabla_yX)(\Div_x(\rho Z))\circ X,\label{eq:app2-mass-piola-divergence}\\
  \p_t(\mathscr X_t Z)=\mathscr X_t\big((D+\mathfrak m)Z-(\nabla v)Z\big).\label{eq:app2-mass-piola-time}
 \end{gather}
\end{subequations}
Let $V=\{U\in L^2(\R^3;\R^3):\Div_y U=0\}$, let $\Pi_V$ be the orthogonal projection onto $V$, and define
$(\mathbb{P}_{\neq 0}Y)(t)=Y(t)-T^{-1}\int_0^T Y(s)\dd s$. Then
\begin{equation}\label{eq:app2-piola-time-projector}
 \eta\in H^1_0((0,T);V)
 \quad\Longleftrightarrow\quad
 \eta(t)=\int_0^t Y(s)\dd s,\quad
 Y\in L^2((0,T)\times\R^3;\R^3),\quad Y=\mathbb{P}_{\neq 0}\Pi_VY.
\end{equation}

\noindent\textup{(ii)} Retain the notation of part~\textup{(i)}. Suppose that the first derivatives of the flow map and its inverse, as well as $\varrho_X,\varrho_X^{-1},\nabla v$, are bounded.
Let $\mathbf{B}$ be a bounded matrix field, let $F_0,F_1\in L^2((0,T)\times\R^3;\R^3)$, and suppose that
\begin{equation}\label{eq:app2-piola-displacement-fields}
 \mathscr X_t\xi\in H^1_0((0,T);V),\quad
 u=(D+\mathfrak m)\xi-(\nabla v)\xi .
\end{equation}
If $Du+\mathbf{B}u=F_0+DF_1$ holds when tested against every $\zeta$ satisfying $\mathscr X_t\zeta\in H^1_0((0,T);V)$
(with the pairing taken with respect to $\rho\,\dd x\dd t$ and integration by parts in $Du,DF_1$ using $D^*=-D-\mathfrak m$), then
\begin{equation}\label{eq:app2-piola-weak-form}
 \begin{aligned}
 &\int_0^T\!\!\int_{\R^3}
 \big[
 \big(\f{(\nabla_yX)^{\mathsf T}\nabla_yX}{\varrho_X}\p_t(\mathscr X_t\xi)\big)
       \cdot\p_t(\mathscr X_t\zeta)\\
 &\quad+\big(\f{(\nabla_yX)^{\mathsf T}([(\nabla v)^{\mathsf T}-\mathbf{B}]\circ X)\nabla_yX}{\varrho_X}
               \p_t(\mathscr X_t\xi)\big)\cdot(\mathscr X_t\zeta)
 \big]\dd y\dd t\\
 &=\int_0^T\!\!\int_{\R^3}
 \big[
 (\nabla_yX)^{\mathsf T}\big(((\nabla v)^{\mathsf T}F_1-F_0)\circ X\big)\cdot(\mathscr X_t\zeta)
 +(\nabla_yX)^{\mathsf T}(F_1\circ X)\cdot\p_t(\mathscr X_t\zeta)
 \big]\dd y\dd t.
 \end{aligned}
\end{equation}
Conversely, if \eqref{eq:app2-piola-weak-form} holds as $\mathscr X_t\zeta$ ranges over $H^1_0((0,T);V)$,
then the integral identity for the equation holds for every such $\zeta$.

\noindent\textup{(iii)} Let $\mathcal H=L^2(\R^3;\mathfrak H)$, where $\mathfrak H$ is a real Hilbert space.
Suppose that $\Pi$ is an orthogonal projection commuting with spatial translations, that $\mathcal A=\mathcal A(x)\in\mathcal L(\mathfrak H)$
is a bounded multiplication operator, and that
\begin{equation}\label{eq:app2-fixed-projection-coercivity}
 (\mathcal A Y,Y)_{\mathcal H}\ge\kappa\norm{Y}_{\mathcal H}^{2}
 \quad(Y=\Pi Y),\quad \kappa>0.
\end{equation}
For $g\in\mathcal H$, there exists a unique $Y\in\mathcal H$ satisfying
\begin{equation}\label{eq:app2-fixed-projection-equation}
 Y=\Pi Y,\quad \Pi\mathcal A Y=\Pi g.
\end{equation}
If $b\in\N_0$, $g\in H^b(\R^3;\mathfrak H)$ and the weak spatial derivatives of $\mathcal A$ up to order $b$ are bounded, then
$Y\in H^b(\R^3;\mathfrak H)$, and for $|\alpha|\le b$ one has
\begin{equation}\label{eq:app2-fixed-projection-diff}
 \begin{gathered}
 \Pi\nabla^\alpha Y=\nabla^\alpha Y,\quad
 \Pi\mathcal A\nabla^\alpha Y
   =\Pi\big(\nabla^\alpha g-[\nabla^\alpha,\mathcal A]Y\big),\\
 \kappa\norm{\nabla^\alpha Y}_{\mathcal H}
 \le\norm{\Pi\big(\nabla^\alpha g-[\nabla^\alpha,\mathcal A]Y\big)}_{\mathcal H}.
 \end{gathered}
\end{equation}
\end{lemma}

\begin{proof}
\noindent\textup{(i)} For $\varphi\in C_c^\infty(\R^3)$, the identity $\nabla_y(\varphi\circ X)=(\nabla_yX)^{\mathsf T}((\nabla_x\varphi)\circ X)$
and the change of variables formula give
\begin{equation*}
 \begin{aligned}
 &\int_{\R^3}\Div_y\big(\det(\nabla_yX)(\nabla_yX)^{-1}(U\circ X)\big)(\varphi\circ X)\dd y\\
&=-\int_{\R^3}\det(\nabla_yX)(\nabla_yX)^{-1}(U\circ X)
                   \cdot(\nabla_yX)^{\mathsf T}((\nabla_x\varphi)\circ X)\dd y\\
 &=-\int_{\R^3}U\cdot\nabla_x\varphi\dd x
       =\int_{\R^3}(\Div_xU)\varphi\dd x
       =\int_{\R^3}\det(\nabla_yX)((\Div_xU)\circ X)(\varphi\circ X)\dd y .
 \end{aligned}
\end{equation*}
Since $\varphi\circ X$ ranges over $C_c^\infty(\R^3)$, this proves \eqref{eq:app2-piola}.

For $Z\in L^2_{\rm loc}((0,T)\times\R^3;\R^3)$, take $\varphi\in C_c^\infty((0,T)\times\R^3)$
and write $\varphi_X(t,x)=\varphi(t,X(t,\cdot)^{-1}(x))$.
Using $\nabla_y\varphi=(\nabla_yX)^{\mathsf T}((\nabla_x\varphi_X)\circ X)$
together with \eqref{eq:appendix-flow-mass-weight}, one obtains
\begin{equation*}
 \begin{aligned}
 \langle\Div_y(\mathscr X_t Z),\varphi\rangle
 &=-\int_0^T\!\!\int_{\R^3}\varrho_X(\nabla_yX)^{-1}(Z\circ X)
                           \cdot\nabla_y\varphi\dd y\dd t\\
 &=-\int_0^T\!\!\int_{\R^3}\varrho_X(Z\circ X)\cdot
                           ((\nabla_x\varphi_X)\circ X)\dd y\dd t\\
 &=-\int_0^T\!\!\int_{\R^3}\rho Z\cdot\nabla_x\varphi_X\dd x\dd t
 =\langle\Div_x(\rho Z),\varphi_X\rangle.
 \end{aligned}
\end{equation*}
As $\varphi_X\in C_c^1((0,T)\times\R^3)$, the last term is defined by the preceding integral.
By the change of variables formula, the distributional pairing of $\det(\nabla_yX)((\Div_x(\rho Z))\circ X)$ with $\varphi$
is defined to be $\langle\Div_x(\rho Z),\varphi_X\rangle$. Thus
\eqref{eq:app2-mass-piola-divergence} holds in the sense of distributions.

It follows from \eqref{eq:physical-flow} that $\p_t\nabla_yX=((\nabla v)\circ X)\nabla_yX$.
Differentiating $(\nabla_yX)^{-1}\nabla_yX=\mathbf I_3$ with respect to $t$ yields
\begin{equation}\label{eq:app2-piola-inverse-derivative}
 \p_t(\nabla_yX)^{-1}
 =-(\nabla_yX)^{-1}\big(\p_t\nabla_yX\big)(\nabla_yX)^{-1}
 =-(\nabla_yX)^{-1}\big((\nabla v)\circ X\big).
\end{equation}
For smooth \(Z\), differentiating \eqref{eq:app2-piola-map} and then using \eqref{eq:app2-piola-inverse-derivative},
\eqref{eq:appendix-flow-mass-weight-evolution} and the chain rule, one obtains
\begin{equation*}
 \begin{aligned}
 \p_t(\mathscr X_t Z)
 &=\big(\p_t(\nabla_yX)^{-1}\big)\varrho_X(Z\circ X)
   +(\nabla_yX)^{-1}\p_t\big(\varrho_X(Z\circ X)\big)\\
 &=\varrho_X(\nabla_yX)^{-1}\big[((D+\mathfrak m)Z)\circ X
                -((\nabla v)\circ X)(Z\circ X)\big]\\
 &=\mathscr X_t\big((D+\mathfrak m)Z-(\nabla v)Z\big).
 \end{aligned}
\end{equation*}
This is \eqref{eq:app2-mass-piola-time}.

Next, prove \eqref{eq:app2-mass-piola-time} in the sense of distributions. Taking a sequence of smooth functions $Z_k\to Z$ in $L^2_{\rm loc}$
and writing $A=\varrho_X(\nabla_yX)^{-1}$.
For any compact set $K\subset\subset(0,T)\times\R^3$, set $K_X=\{(t,X(t,y)):(t,y)\in K\}$.
By a change of variables and the boundedness of $(\det\nabla_yX)^{-1}$ on $K$, one has
\begin{equation*}
 \norm{(Z_k-Z)\circ X}_{L^2(K)}^2
 \le C_K\norm{Z_k-Z}_{L^2(K_X)}^2\longrightarrow 0.
\end{equation*}

Combining \eqref{eq:appendix-flow-mass-weight-evolution} and \eqref{eq:app2-piola-inverse-derivative} yields
\begin{equation*}
 \p_t A=(\mathfrak m\circ X)A-A((\nabla v)\circ X),\quad A,\p_t A\in L^\infty_{\rm loc}.
\end{equation*}
Taking $\psi\in C_0^\infty((0,T)\times\R^3;\R^3)$.
Using $(DZ_k)\circ X=\p_t(Z_k\circ X)$ and integrating by parts in $t$, one obtains
\begin{equation*}
 \begin{aligned}
 &\int_0^T\!\!\int_{\R^3}
 \mathscr X_t\big((D+\mathfrak m)Z_k-(\nabla v)Z_k\big)\cdot\psi\dd y\dd t\\
 &=\int_0^T\!\!\int_{\R^3}
 \big[A\p_t(Z_k\circ X)+(\p_t A)(Z_k\circ X)\big]\cdot\psi\dd y\dd t\\
 &=-\int_0^T\!\!\int_{\R^3} A(Z_k\circ X)\cdot\p_t\psi\dd y\dd t\\
 &\longrightarrow-\int_0^T\!\!\int_{\R^3} A(Z\circ X)\cdot\p_t\psi\dd y\dd t
 =\langle\p_t(\mathscr X_t Z),\psi\rangle,
 \end{aligned}
\end{equation*}
where this limit depends only on $Z$. Hence, \eqref{eq:app2-mass-piola-time} holds in the sense of distributions.

If $\eta\in H^1_0((0,T);V)$, set $Y=\p_t\eta$. It follows from $\eta(0)=\eta(T)=0$ that
\begin{equation*}
 \eta(t)=\int_0^tY(s)\dd s,\quad
 \Pi_VY=Y,\quad
 \int_0^T Y(s)\dd s=\eta(T)-\eta(0)=0,\quad \mathbb{P}_{\neq 0}\Pi_VY=Y .
\end{equation*}
Conversely, $Y=\mathbb{P}_{\neq 0}\Pi_VY$ implies that $Y(t)\in V$ and $\int_0^T Y(s)\dd s=0$. Thus $\eta(t)=\int_0^tY(s)\dd s$ belongs to $H^1_0((0,T);V)$.
This proves \eqref{eq:app2-piola-time-projector}.

\noindent\textup{(ii)} By \eqref{eq:app2-piola-map}, for any given function in $H^1_0((0,T);V)$ one can solve $\zeta$ so that $\mathscr X_t\zeta$ equals this function.
One further deduces from \eqref{eq:app2-mass-piola-time} and \eqref{eq:app2-piola-displacement-fields}
\begin{equation}\label{eq:app2-piola-test-pullback}
 \begin{gathered}
 u\circ X=\varrho_X^{-1}\nabla_yX\,\p_t(\mathscr X_t\xi),\quad
 \zeta\circ X=\varrho_X^{-1}\nabla_yX\,(\mathscr X_t\zeta),\\
 ((D+\mathfrak m)\zeta)\circ X
 =\varrho_X^{-1}\nabla_yX\,\p_t(\mathscr X_t\zeta)
  +((\nabla v)\circ X)\varrho_X^{-1}\nabla_yX\,(\mathscr X_t\zeta) .
 \end{gathered}
\end{equation}
The identities \eqref{eq:app2-mass-piola-divergence} and \eqref{eq:appendix-flow-mass-weight} give
\begin{equation*}
 \Div_x(\rho\zeta)=0,\quad
 \rho\circ X=\varrho_X\det((\nabla_yX)^{-1})\in L^\infty_{t,y},\quad \rho\,\dd x=\varrho_X\,\dd y.
\end{equation*}
It is clear from \eqref{eq:app2-piola-test-pullback} and $\p_t\nabla_yX=((\nabla v)\circ X)\nabla_yX$ that
\begin{equation*}
 \begin{gathered}
  u,\zeta,(D+\mathfrak m)\zeta\in L^2((0,T)\times\R^3;\rho\,\dd x\dd t),\\
  \varrho_X(\zeta\circ X)=(\nabla_yX)(\mathscr X_t\zeta)\in H^1_0((0,T);L^2(\R^3)).
 \end{gathered}
\end{equation*}
Writing $\langle U,W\rangle_\rho=\int_0^T\!\int_{\R^3}\rho\,U\cdot W\dd x\dd t$.
Integrating by parts in $Du$ and $DF_1$, and rearranging the resulting terms yield
\begin{equation}\label{eq:app2-piola-weighted-testing}
 \langle u,(D+\mathfrak m)\zeta\rangle_\rho-\langle\mathbf B u,\zeta\rangle_\rho
 =\langle F_1,(D+\mathfrak m)\zeta\rangle_\rho-\langle F_0,\zeta\rangle_\rho .
\end{equation}

Making the change of variables $x=X(t,y)$ according to \eqref{eq:appendix-flow-mass-weight} and substituting \eqref{eq:app2-piola-test-pullback}
into the left-hand side of \eqref{eq:app2-piola-weighted-testing}, one obtains
\begin{equation}\label{eq:app2-piola-weighted-testingTTT11}
 \begin{aligned}
 &\langle u,(D+\mathfrak m)\zeta\rangle_\rho-\langle\mathbf B u,\zeta\rangle_\rho\\
 &=\int_0^T\!\!\int_{\R^3}\varrho_X
 \big[(u\circ X)\cdot(((D+\mathfrak m)\zeta)\circ X)
          -(\mathbf B u)\circ X\cdot(\zeta\circ X)\big]\dd y\dd t\\
 &=\int_0^T\!\!\int_{\R^3}\big[
 \big(\f{(\nabla_yX)^{\mathsf T}\nabla_yX}{\varrho_X}\p_t(\mathscr X_t\xi)\big)\cdot\p_t(\mathscr X_t\zeta)\\
 &\quad+\big(\f{(\nabla_yX)^{\mathsf T}([(\nabla v)^{\mathsf T}-\mathbf B]\circ X)\nabla_yX}{\varrho_X}
            \p_t(\mathscr X_t\xi)\big)\cdot(\mathscr X_t\zeta)\big]\dd y\dd t .
 \end{aligned}
\end{equation}
The same change of variables on the right-hand side of \eqref{eq:app2-piola-weighted-testing} gives
\begin{equation}\label{eq:app2-piola-weighted-testingTTT22}
 \begin{aligned}
 &\langle F_1,(D+\mathfrak m)\zeta\rangle_\rho-\langle F_0,\zeta\rangle_\rho\\
 &=\int_0^T\!\!\int_{\R^3}\varrho_X
 \big[(F_1\circ X)\cdot(((D+\mathfrak m)\zeta)\circ X)
                 -(F_0\circ X)\cdot(\zeta\circ X)\big]\dd y\dd t\\
 &=\int_0^T\!\!\int_{\R^3}\big[
  (\nabla_yX)^{\mathsf T}(F_1\circ X)\cdot\p_t(\mathscr X_t\zeta)\\
  &\quad+(\nabla_yX)^{\mathsf T}\big(((\nabla v)^{\mathsf T}F_1-F_0)\circ X\big)\cdot(\mathscr X_t\zeta)\big]\dd y\dd t,
 \end{aligned}
\end{equation}
which is \eqref{eq:app2-piola-weak-form}. Conversely, if \eqref{eq:app2-piola-weak-form} holds as $\mathscr X_t\zeta$ ranges over $H^1_0((0,T);V)$, then for every $\zeta$ satisfying $\mathscr X_t\zeta\in H^1_0((0,T);V)$,
one can deduce the identity
\eqref{eq:app2-piola-weighted-testing} from \eqref{eq:app2-piola-weighted-testingTTT11} and \eqref{eq:app2-piola-weighted-testingTTT22}. Using $D^*=-D-\mathfrak m$ gives the weighted integral identity obtained by testing the original equation against $\zeta$.

\noindent\textup{(iii)} In view of \eqref{eq:app2-fixed-projection-coercivity}, applying Lemma~\ref{lem:appendix-lax-milgram} on $\Pi\mathcal H$
to solve $(\mathcal A Y,W)_{\mathcal H}=(g,W)_{\mathcal H}$ for all $W\in\Pi\mathcal H$. This yields \eqref{eq:app2-fixed-projection-equation}.
For $0\ne W=\Pi W$, the bound \eqref{eq:app2-fixed-projection-coercivity} and the Cauchy-Schwarz inequality imply that
\begin{equation}\label{eq:app2-fixed-projection-norm}
 \kappa\norm{W}_{\mathcal H}
 \le\f{(\mathcal A W,W)_{\mathcal H}}{\norm{W}_{\mathcal H}}
 =\f{(\Pi\mathcal A W,W)_{\mathcal H}}{\norm{W}_{\mathcal H}}
 \le\norm{\Pi\mathcal A W}_{\mathcal H}.
\end{equation}

Suppose that $Y\in H^r(\R^3;\mathfrak H)$, $0\le r<b$, and taking $|\alpha|=r$.
Using the Leibniz formula, $g\in H^{r+1}(\R^3;\mathfrak H)$ and the bounds on the weak derivatives of $\mathcal A$, one obtains
\begin{equation*}
 g_\alpha=\nabla^\alpha g-[\nabla^\alpha,\mathcal A]Y
    =\nabla^\alpha g-\sum_{0<\beta\le\alpha}\binom{\alpha}{\beta}
                 (\nabla^\beta\mathcal A)\nabla^{\alpha-\beta}Y
    \in H^1(\R^3;\mathfrak H).
\end{equation*}
Since $\Pi$ commutes with translations, passing to the limit in difference quotients gives $\Pi\nabla^\alpha=\nabla^\alpha\Pi$ on $H^r(\R^3;\mathfrak H)$.
Differentiating \eqref{eq:app2-fixed-projection-equation} yields
$\Pi\nabla^\alpha Y=\nabla^\alpha Y$ and $\Pi\mathcal A\nabla^\alpha Y=\Pi g_\alpha$, which proves the estimate in the first line of \eqref{eq:app2-fixed-projection-diff}.

Fixing a coordinate direction $e_i$ and writing $\Delta_h f(x)=h^{-1}(f(x+he_i)-f(x))$ for $h\ne0$.
By $\Pi\Delta_h=\Delta_h\Pi$ and the product rule, one has
\begin{equation}\label{eq:app2-fixed-projection-difference-equation}
 \Pi\mathcal A\Delta_h\nabla^\alpha Y
 =\Pi\big(\Delta_h g_\alpha-(\Delta_h\mathcal A)\nabla^\alpha Y(\cdot+he_i)\big).
\end{equation}
Combining \eqref{eq:app2-fixed-projection-norm}, \eqref{eq:app2-fixed-projection-difference-equation}
and $\Delta_h f=\int_0^1(\p_i f)(\cdot+\tau h e_i)\dd\tau$ yields
\begin{equation*}
 \begin{aligned}
 \kappa\norm{\Delta_h\nabla^\alpha Y}_{\mathcal H}
 &\le\norm{\Pi\big(\Delta_h g_\alpha-(\Delta_h\mathcal A)\nabla^\alpha Y(\cdot+he_i)\big)}_{\mathcal H}\\
 &\le\norm{\Delta_h g_\alpha}_{\mathcal H}
     +\norm{\Delta_h\mathcal A}_{L^\infty(\R^3;\mathcal L(\mathfrak H))}
      \norm{\nabla^\alpha Y}_{\mathcal H}\\
 &\le\norm{\p_i g_\alpha}_{\mathcal H}
     +\norm{\p_i\mathcal A}_{L^\infty(\R^3;\mathcal L(\mathfrak H))}
      \norm{\nabla^\alpha Y}_{\mathcal H}.
 \end{aligned}
\end{equation*}
Taking a weakly convergent subsequence as $h\to0$, one finds that for $\psi\in C_0^\infty(\R^3;\mathfrak H)$,
\begin{equation*}
 (\Delta_h\nabla^\alpha Y,\psi)_{\mathcal H}
 =-(\nabla^\alpha Y,\Delta_{-h}\psi)_{\mathcal H}
 \longrightarrow -(\nabla^\alpha Y,\p_i\psi)_{\mathcal H}.
\end{equation*}
Hence $\p_i\nabla^\alpha Y\in\mathcal H$ and further $Y\in H^{r+1}(\R^3;\mathfrak H)$.
Then induction argument gives $Y\in H^b(\R^3;\mathfrak H)$.

Differentiating \eqref{eq:app2-fixed-projection-equation} and then applying \eqref{eq:app2-fixed-projection-norm}, one obtains
\begin{equation*}
 \kappa\norm{\nabla^\alpha Y}_{\mathcal H}
 \le \norm{\Pi\mathcal A\nabla^\alpha Y}_{\mathcal H}
 =\norm{\Pi\big(\nabla^\alpha g-[\nabla^\alpha,\mathcal A]Y\big)}_{\mathcal H},
\end{equation*}
which is the estimate in the second line of \eqref{eq:app2-fixed-projection-diff}.

This completes the proof of all three parts of the lemma.
\end{proof}

\subsection{Density-weighted potentials and related estimates}

\begin{lemma}\label{lem:app2-mass-projection}
Suppose that $0<\rho_-\le\rho(t,x)\le\rho_+<\infty$.
For each $t$ and $U(t)\in L^2(\R^3;\R^3)$, the equation \eqref{eq:seed-linear-mass-projection}
has a unique solution $\Psi_\rho[U]$ in $\dot H^1(\R^3)$, and
\begin{equation}\label{eq:app2-mass-projection-L2}
 \norm{\nabla\Psi_\rho[U](t)}_{L^2(\R^3;\rho(t,x)\dd x)}
 \le\norm{U(t)}_{L^2(\R^3;\rho(t,x)\dd x)}.
\end{equation}
If $\rho\in W^{1,\infty}(I\times\R^3)$ and $U\in H^1(I\times\R^3;\R^3)$,
then for $\mu=t,x_1,x_2,x_3$, one has
\begin{equation}\label{eq:app2-mass-projection-diff}
 \Div\big(\rho\nabla\p_\mu\Psi_\rho[U]\big)
 =\Div\big(\rho\,\p_\mu U+(\p_\mu\rho)(U-\nabla\Psi_\rho[U])\big),\quad
 \nabla\p_\mu\Psi_\rho[U]\in L^2(I\times\R^3).
\end{equation}
Suppose that $\rho(t,x),\rho(t,0),U(t,x)$ are measurable and that $U(t)\in L^2(\R^3;\R^3)$ for almost every $t\in I$.
If the $L^\infty(I\times\R^3)$ norm of $\frac{\rho}{\rho(t,0)}-1$ is sufficiently small, then
\begin{equation}\label{eq:app2-mass-projection-LE}
 \norm{\nabla\Psi_\rho[U]}_{LE^*(I)}
 +\|\f{\Psi_\rho[U]}{|x|}\|_{LE^*(I)}\ls\norm{U}_{LE^*(I)},
\end{equation}
where $LE^*$ is defined by \eqref{eq:app2-annular-norms}. Suppose that for almost every $t\in I$, the function $\rho(t,\cdot)\in W^{1,1}_{\rm loc}(\R^3)$
has a continuous representative and its weak derivatives satisfy
$|\nabla_x\rho(t,x)|\le B(|x|)$ for almost every $(t,x)\in I\times\R^3$,
where $B\ge0$ and $B\in L^1(0,\infty)$.
Then, taking $\rho(t,0)$ to be the value of this continuous representative at the origin, it holds that
\begin{equation}\label{eq:app2-mass-projection-density-variation}
 \|\f{\rho}{\rho(t,0)}-1\|_{L^\infty(I\times\R^3)}
 \le\rho_-^{-1}\norm{B}_{L^1(0,\infty)} .
\end{equation}
\end{lemma}
\begin{proof}
Fixing $t$. Due to $0<\rho_-\le\rho(t,x)\le\rho_+$, the bilinear form
$(f,\varphi)\mapsto\int_{\R^3}\rho(t,x)\nabla f\cdot\nabla\varphi\dd x$
is bounded and coercive on $\dot H^1(\R^3)$. Moreover, the fact that $U(t)\in L^2(\R^3;\R^3)$ implies that
the functional $\varphi\mapsto\int_{\R^3}\rho(t,x)U(t,x)\cdot\nabla\varphi\dd x$ on the right hand side
is bounded. It follows from Lemma~\ref{lem:appendix-lax-milgram} that \eqref{eq:seed-linear-mass-projection} has a unique weak solution
$\Psi_\rho[U](t)\in\dot H^1(\R^3)$.
Testing with $\Psi_\rho[U](t)$ and applying the Cauchy-Schwarz inequality yields
\begin{equation*}
 \begin{aligned}
 \norm{\nabla\Psi_\rho[U](t)}_{L^2(\R^3;\rho(t,x)\dd x)}^2
 &=\int_{\R^3}\rho(t,x)U(t,x)\cdot\nabla\Psi_\rho[U](t,x)\dd x\\
 &\le \norm{U(t)}_{L^2(\R^3;\rho(t,x)\dd x)}
       \norm{\nabla\Psi_\rho[U](t)}_{L^2(\R^3;\rho(t,x)\dd x)},
 \end{aligned}
\end{equation*}
which is \eqref{eq:app2-mass-projection-L2}.

Let $S_h$ denote translation in the $\mu$ direction and set $\Delta_h=(S_h-\Id)/h$, $h\ne0$.
Take $I_h=\{t\in I:t+h\in I\}$ when $\mu=t$ and $I_h=I$ when $\mu=x_i$.
Taking a difference quotient in \eqref{eq:seed-linear-mass-projection}, one obtains
\begin{equation}\label{eq:app2-mass-projection-difference-quotient}
 \Div\big(\rho\nabla\Delta_h\Psi_\rho[U]\big)
 =\Div\big(\rho\Delta_h U+(\Delta_h\rho)S_h(U-\nabla\Psi_\rho[U])\big).
\end{equation}
First taking $\mu=t$. Multiplying \eqref{eq:app2-mass-projection-difference-quotient} by $h$ and applying
\eqref{eq:app2-mass-projection-L2}. By the continuity in time of $\rho$ and $U$ with values in $L^\infty_x$ and $L^2_x$, respectively,
we have $\nabla\Psi_\rho[U]\in C(I;L^2_x)$.

Next, consider \eqref{eq:app2-mass-projection-diff}.
When $\mu=x_i$, one has $S_h f(t,x)=f(t,x+he_i)$ and $I_h=I$.
Applying \eqref{eq:app2-mass-projection-L2} to \eqref{eq:app2-mass-projection-difference-quotient} and then using the translation and difference quotient estimates yield
\begin{equation*}
 \begin{aligned}
 \norm{\nabla\Delta_h\Psi_\rho[U]}_{L^2(I_h\times\R^3)}
 &\ls_{\rho_-,\rho_+}
 \norm{\Delta_h U}_{L^2(I_h\times\R^3)}
 +\norm{\Delta_h\rho}_{L^\infty(I_h\times\R^3)}
  \norm{U-\nabla\Psi_\rho[U]}_{L^2(I\times\R^3)}\\
 &\ls_{\rho_-,\rho_+}
 \norm{\p_\mu U}_{L^2(I\times\R^3)}
 +\norm{\p_\mu\rho}_{L^\infty(I\times\R^3)}
  \norm{U}_{L^2(I\times\R^3)}.
 \end{aligned}
\end{equation*}
Write $G_h=\nabla\Delta_h\Psi_\rho[U]$ on $I_h\times\R^3$.
When $\mu=t$, extending $G_h$ by zero on $(I\setminus I_h)\times\R^3$.
By the preceding estimate, one can choose $h_k\to0$ such that $G_{h_k}\rightharpoonup G_\mu$
in $L^2(I\times\R^3)$.
For $\varphi\in C_0^\infty(I^\circ\times\R^3;\R^3)$,
one has $\supp\varphi\subset I_{h_k}\times\R^3$ for all sufficiently large $k$.
A change of variables by translation and the convergence $\Delta_{-h_k}\varphi\to\p_\mu\varphi$ in $L^2$ give
\begin{equation*}
 \begin{aligned}
 \int_{I\times\R^3}G_\mu\cdot\varphi\dd x\dd t
 &=\lim\limits_{k\to\infty}
   \int_{I\times\R^3}G_{h_k}\cdot\varphi\dd x\dd t\\
 &=-\lim\limits_{k\to\infty}
   \int_{I\times\R^3}\nabla\Psi_\rho[U]\cdot\Delta_{-h_k}\varphi\dd x\dd t\\
 &=-\int_{I\times\R^3}\nabla\Psi_\rho[U]\cdot\p_\mu\varphi\dd x\dd t.
 \end{aligned}
\end{equation*}
Hence $G_\mu=\p_\mu\nabla\Psi_\rho[U]=\nabla\p_\mu\Psi_\rho[U]\in L^2$.
Differentiating \eqref{eq:seed-linear-mass-projection} in the sense of distributions, one obtains
\begin{equation*}
 \begin{aligned}
 0
 &=\p_\mu\Div\big(\rho(\nabla\Psi_\rho[U]-U)\big)\\
 &=\Div\big(
   \rho\nabla\p_\mu\Psi_\rho[U]-\rho\,\p_\mu U
   -(\p_\mu\rho)(U-\nabla\Psi_\rho[U])
   \big),
 \end{aligned}
\end{equation*}
which is \eqref{eq:app2-mass-projection-diff}.

Next, consider \eqref{eq:app2-mass-projection-LE}. Write $\Pi_\nabla=\nabla\Delta^{-1}\Div$. Taking the Fourier transform yields
that for $\xi\ne0$,
\begin{equation}\label{eq:app2-mass-projection-fourier}
 \widehat{\Pi_\nabla G}(\xi)=\f{\xi\xi^{\mathsf T}}{|\xi|^2}\widehat G(\xi),
 \quad
 \norm{\Pi_\nabla G}_{L^2_x}\ls\norm{G}_{L^2_x}.
\end{equation}

Let $a,a'\in2^\Z$ satisfy $\max(a,a')\ge4\min(a,a')$. For $x\in A_a$ and $y\in A_{a'}$,
one has $|x-y|\ge\max(a,a')/2$. Since the kernel of $\Pi_\nabla$ for $x\ne y$ is
$\nabla^2(-1/(4\pi|x-y|))$, it follows from $|x-y|\ge\max(a,a')/2$ and the Cauchy-Schwarz inequality that
\begin{equation}\label{eq:app2-mass-projection-annulus}
 \begin{aligned}
 \norm{\Pi_\nabla(\mathbf1_{A_{a'}}G)}_{L^2(I\times A_a)}
 &\ls \max(a,a')^{-3}|A_a|^{1/2}
           \|\int_{A_{a'}}|G(t,y)|\dd y\|_{L^2(I)}\\
 &\ls \max(a,a')^{-3}|A_a|^{1/2}|A_{a'}|^{1/2}\norm{G}_{L^2(I\times A_{a'})}\\
 &\ls \min\big(\f{a}{a'},\f{a'}{a}\big)^{3/2}\norm{G}_{L^2(I\times A_{a'})}.
 \end{aligned}
\end{equation}
When $\max(a,a')<4\min(a,a')$, the estimate \eqref{eq:app2-mass-projection-annulus} follows directly from \eqref{eq:app2-mass-projection-fourier}.

First suppose that $G$ is supported on finitely many annuli. Combining \eqref{eq:app2-annular-norms} and \eqref{eq:app2-mass-projection-annulus} yields
\begin{equation}\label{eq:app2-mass-projection-annular-bound}
 \begin{aligned}
 \norm{\Pi_\nabla G}_{LE^*(I)}
 &\le \sum_{a,a'\in2^\Z}a^{1/2}\norm{\Pi_\nabla(\mathbf1_{A_{a'}}G)}_{L^2(I\times A_a)}\\
 &\ls \sum_{a'\in2^\Z}{a'}^{1/2}\norm{G}_{L^2(I\times A_{a'})}
     \big(\sum_{\substack{a\in2^\Z\\a\le a'}}\big(\f{a}{a'}\big)^2
                +\sum_{\substack{a\in2^\Z\\a>a'}}\f {a'}a\big)\\
 &\ls \sum_{a'\in2^\Z}{a'}^{1/2}\norm{G}_{L^2(I\times A_{a'})}
 \ls \norm{G}_{LE^*(I)} .
 \end{aligned}
\end{equation}
For general $G$, assume that $G(t)\in L_x^2$ for almost every $t\in I$.
Set $G_n=\sum\limits_{\substack{a'\in2^\Z\\2^{-n}\le a'\le2^n}}\mathbf1_{A_{a'}}G$.
The annuli are pairwise disjoint and their union covers $\R^3\setminus\{0\}$. Consequently,
$G_n(t)\to G(t)$ in $L_x^2$. By \eqref{eq:app2-mass-projection-fourier},
it follows that $\Pi_\nabla G_n(t)\to\Pi_\nabla G(t)$ in $L_x^2$.
Fix $a\in2^\Z$. Applying Fatou's lemma yields
\begin{equation*}
 \begin{aligned}
 \norm{\Pi_\nabla G}_{L^2(I\times A_a)}^2
 =\int_I\lim\limits_{n\to\infty}
   \norm{\Pi_\nabla G_n(t)}_{L^2(A_a)}^2\dd t
 \le\liminf\limits_{n\to\infty}
   \norm{\Pi_\nabla G_n}_{L^2(I\times A_a)}^2.
 \end{aligned}
\end{equation*}
Taking square roots and summing over the annuli, then using Fatou's lemma and the estimate for finitely many annuli, one obtains
\begin{equation*}
 \begin{aligned}
 \norm{\Pi_\nabla G}_{LE^*(I)}
 \le\sum_{a\in2^\Z}a^{1/2}\liminf\limits_{n\to\infty}
       \norm{\Pi_\nabla G_n}_{L^2(I\times A_a)}
 \le\liminf\limits_{n\to\infty}\norm{\Pi_\nabla G_n}_{LE^*(I)}
 \ls\norm{G}_{LE^*(I)},
 \end{aligned}
\end{equation*}
where $\norm{G_n}_{LE^*(I)}\le\norm{G}_{LE^*(I)}$.
Thus \eqref{eq:app2-mass-projection-annular-bound} holds for general $G$.

Write $\delta=\norm{\rho/\rho(t,0)-1}_{L^\infty(I\times\R^3)}$.
Dividing \eqref{eq:seed-linear-mass-projection} by $\rho(t,0)$ and then using \eqref{eq:app2-mass-projection-fourier} yield
\begin{equation}\label{eq:app2-mass-projection-perturbative}
 \nabla\Psi_\rho[U]=\Pi_\nabla\big[
     \f{\rho}{\rho(t,0)}U-\big(\f{\rho}{\rho(t,0)}-1\big)\nabla\Psi_\rho[U]\big].
\end{equation}
Take $W^{(0)}=0$ and define
\begin{equation}\label{eq:app2-mass-projection-iteration}
 W^{(n+1)}=\Pi_\nabla\big[\f{\rho}{\rho(t,0)}U
                          -\big(\f{\rho}{\rho(t,0)}-1\big)W^{(n)}\big],
 \quad n\ge0.
\end{equation}
Choosing $C>0$ to bound the implicit constants in \eqref{eq:app2-mass-projection-fourier} and \eqref{eq:app2-mass-projection-annular-bound}.
For $\delta$ sufficiently small one can ensure that $C\delta\le1/2$. Subtracting \eqref{eq:app2-mass-projection-perturbative} from \eqref{eq:app2-mass-projection-iteration}, one obtains
\begin{equation}\label{eq:app2-mass-projection-iterate-convergence}
 \begin{aligned}
 \|W^{(n+1)}(t)-\nabla\Psi_\rho[U](t)\|_{L^2_x}
 &\le C\delta\|W^{(n)}(t)-\nabla\Psi_\rho[U](t)\|_{L^2_x}\\
 &\le (C\delta)^{n+1}\norm{\nabla\Psi_\rho[U](t)}_{L^2_x}.
 \end{aligned}
\end{equation}
It follows from \eqref{eq:app2-mass-projection-annular-bound} and \eqref{eq:app2-mass-projection-iteration} that
\begin{equation}\label{eq:app2-mass-projection-iterate-bound}
 \begin{aligned}
 \|W^{(n+1)}\|_{LE^*(I)}
 &\le C(1+\delta)\| U\|_{LE^*(I)}+C\delta\|W^{(n)}\|_{LE^*(I)}\\
 &\le C(1+\delta)\norm{U}_{LE^*(I)}\sum_{k=0}^n(C\delta)^k .
 \end{aligned}
\end{equation}
In view of \eqref{eq:app2-mass-projection-iterate-convergence}, one can apply Fatou's lemma on each annulus and to the sum over the annuli.
Then using \eqref{eq:app2-annular-hardy-local-energy} and \eqref{eq:app2-mass-projection-iterate-bound} gives
\begin{equation*}
 \begin{aligned}
 \norm{\nabla\Psi_\rho[U]}_{LE^*(I)}
 +\big\|\f{\Psi_\rho[U]}{|x|}\big\|_{LE^*(I)}
 &\ls\norm{\nabla\Psi_\rho[U]}_{LE^*(I)}
 \le\liminf_{n\to\infty}\big\|W^{(n)}\big\|_{LE^*(I)}\\
 &\ls (1+\delta)\norm{U}_{LE^*(I)}\sum_{k=0}^\infty(C\delta)^k
 \ls\norm{U}_{LE^*(I)} .
 \end{aligned}
\end{equation*}
This is \eqref{eq:app2-mass-projection-LE}.

Finally, it remains to prove \eqref{eq:app2-mass-projection-density-variation}.
By the change to polar coordinates and the absolute continuity of one-dimensional \(W^{1,1}\) functions, for almost every
$(t,\omega)\in I\times\mathbb S^2$, the map $r\mapsto\rho(t,r\omega)$ is locally absolutely continuous on $(0,\infty)$.
Integrating over $[r_0,r]$, using $\rho(t,\delta\omega)\to\rho(t,0)$
and $|\nabla_x\rho(t,s\omega)|\le B(s)$, and letting $r_0\downarrow0$, one obtains
\begin{equation*}
	\rho(t,r\omega)-\rho(t,0)
	=\int_0^r\omega\cdot\nabla_x\rho(t,s\omega)\dd s .
\end{equation*}
The preceding estimate and $\rho(t,0)\ge\rho_-$ imply that
\begin{equation*}
 \begin{aligned}
 \big\|\f{\rho}{\rho(t,0)}-1\big\|_{L^\infty(I\times\R^3)}
 &\le \rho_-^{-1}\operatorname*{ess\,sup}_{t\in I,\,r>0,\,\omega\in\mathbb S^2}
 \big|\int_0^r\omega\cdot\nabla\rho(t,s\omega)\dd s\big|\\
 &\le \rho_-^{-1}\int_0^\infty B(s)\dd s
 =\rho_-^{-1}\norm{B}_{L^1(0,\infty)} .
 \end{aligned}
\end{equation*}
This also proves \eqref{eq:app2-mass-projection-density-variation}.
\end{proof}

\begin{lemma}\label{lem:app2-velocity-time-trace}
Let $T>0$ and $\rho,v\in C^1([0,T];C^\infty(\R^3))$.
Suppose that $\rho,v$ and their first derivatives are bounded and that $0<\rho_-\le\rho\le\rho_+$.
Write $D=\p_t+v\cdot\nabla$, $\mathfrak m=\frac{\p_t\rho+\Div(\rho v)}{\rho}$ and
$\mathscr H_\rho=L^2((0,T)\times\R^3;\rho\,\dd x\dd t)$, with inner product denoted by $\langle\cdot,\cdot\rangle_\rho$.
Let $u,F_0,F_1\in\mathscr H_\rho$ be vector fields with $\Div(\rho u)=0$, let $\mathbf B$ be a bounded matrix field,
and write $\zeta=u-F_1+\nabla\Psi_\rho[F_1]$.
If for all $\varphi\in H^1((0,T)\times\R^3;\R^3)$ with time support compactly contained in $(0,T)$ and satisfying $\Div(\rho\varphi)=0$ one has
\begin{equation}\label{eq:app2-velocity-time-trace-testing}
 -\langle u,(D+\mathfrak m)\varphi\rangle_\rho+\langle\mathbf B u,\varphi\rangle_\rho
 =\langle F_0,\varphi\rangle_\rho-\langle F_1,(D+\mathfrak m)\varphi\rangle_\rho ,
\end{equation}
then one has the distributional identity
\begin{equation}\label{eq:app2-velocity-time-trace-equation}
 \begin{aligned}
 D\zeta
 = (\Id-\nabla\Psi_\rho)
       \bigl[F_0-(\nabla v)^{\mathsf T}\nabla\Psi_\rho[F_1]-\mathbf B u\bigr]
+\nabla\Psi_\rho\bigl[(\nabla v-\mathfrak m\mathbf I_3)\zeta\bigr].
 \end{aligned}
\end{equation}
In particular, $D\zeta\in\mathscr H_\rho$, $\zeta\in C([0,T];L^2(\R^3;\R^3))$ and
\begin{equation}\label{eq:app2-velocity-time-trace}
 \sup_{0\le t\le T}\norm{\zeta(t)}_{L^2(\R^3;\rho(t,x)\dd x)}
 \le e^{\frac12\norm{\mathfrak m}_{L^1([0,T];L^\infty(\R^3))}}
 \big(T^{-1/2}\norm{\zeta}_{\mathscr H_\rho}+T^{1/2}\norm{D\zeta}_{\mathscr H_\rho}\big).
\end{equation}
\end{lemma}
\begin{proof}
For $V\in\mathscr H_\rho$ and $\varphi\in H^1((0,T)\times\R^3;\R^3)$ with time support compactly contained in $(0,T)$,
writing the distributional material derivative as
\begin{equation*}
 \langle DV,\varphi\rangle_\rho:=-\langle V,(D+\mathfrak m)\varphi\rangle_\rho .
\end{equation*}
By \eqref{eq:app2-mass-projection-L2}, one has $\nabla\Psi_\rho[F_1]\in\mathscr H_\rho$,
and hence $\zeta=u-F_1+\nabla\Psi_\rho[F_1]\in\mathscr H_\rho$.
Moreover, \eqref{eq:seed-linear-mass-projection} and $\Div(\rho u)=0$ immediately imply $\Div(\rho \zeta)=0$.
The proof proceeds in four steps. First, decompose any test function $\varphi\in C_0^\infty((0,T)\times\R^3;\R^3)$
into a field with zero density-weighted divergence and a gradient field to derive \eqref{eq:app2-velocity-time-trace-equation}
and $D\zeta\in\mathscr H_\rho$. Then we will establish the continuity in time and the uniform estimate
\eqref{eq:app2-velocity-time-trace} along the characteristic flow.

\medskip
\noindent\textbf{Step 1. Computation of $\langle D\zeta,\varphi\rangle_\rho$ for test functions $\varphi$ satisfying $\Div(\rho\varphi)=0$}

Let $\varphi\in H^1((0,T)\times\R^3;\R^3)$ have time support compactly contained in $(0,T)$
and satisfy $\Div(\rho\varphi)=0$.
Substituting $u-F_1=\zeta-\nabla\Psi_\rho[F_1]$ into \eqref{eq:app2-velocity-time-trace-testing} and rearranging
the resulting terms give
\begin{equation}\label{eq:app2-velocity-time-trace-divergence-free-reduction}
 \langle D\zeta,\varphi\rangle_\rho
 =\langle F_0-\mathbf B u,\varphi\rangle_\rho
  +\langle D\nabla\Psi_\rho[F_1],\varphi\rangle_\rho .
\end{equation}
To compute the second term on the right-hand side, we approximate $F_1$ by smooth functions. One sees from \eqref{eq:app2-mass-projection-diff}
and \eqref{eq:app2-mass-projection-L2} that
$\Psi_\rho[F_1]\in L^2((0,T);\dot H^1(\R^3))$.
In this space, take a smooth compactly supported approximation $\chi_n\in C_0^\infty((0,T)\times\R^3)$.
The commutation relation $D\nabla\chi_n=\nabla D\chi_n-(\nabla v)^{\mathsf T}\nabla\chi_n$
and $\Div(\rho\varphi)=0$ (which implies $\langle\nabla D\chi_n,\varphi\rangle_\rho=0$) yield
\begin{equation}\label{eq:app2-velocity-time-trace-source-gradient}
 \begin{aligned}
 \langle D\nabla\Psi_\rho[F_1],\varphi\rangle_\rho
 &=-\lim_{n\to\infty}\langle\nabla\chi_n,(D+\mathfrak m)\varphi\rangle_\rho\\
 &=\lim_{n\to\infty}\langle\nabla D\chi_n-(\nabla v)^{\mathsf T}\nabla\chi_n,\varphi\rangle_\rho\\
 &=-\langle(\nabla v)^{\mathsf T}\nabla\Psi_\rho[F_1],\varphi\rangle_\rho .
 \end{aligned}
\end{equation}
Substituting \eqref{eq:app2-velocity-time-trace-source-gradient}
into \eqref{eq:app2-velocity-time-trace-divergence-free-reduction} yields
\begin{equation}\label{eq:app2-velocity-time-trace-divergence-free-test}
 \langle D\zeta,\varphi\rangle_\rho
 =\langle F_0-(\nabla v)^{\mathsf T}\nabla\Psi_\rho[F_1]-\mathbf B u,\varphi\rangle_\rho .
\end{equation}

\medskip
\noindent\textbf{Step 2. Computation of $\langle D\zeta,\nabla\Psi_\rho[\varphi]\rangle_\rho$}

Taking any $\varphi\in C_0^\infty((0,T)\times\R^3;\R^3)$ and decomposing it into a field with zero density-weighted divergence
and a gradient field as follows
\begin{equation*}
 \varphi=\big(\varphi-\nabla\Psi_\rho[\varphi]\big)+\nabla\Psi_\rho[\varphi] .
\end{equation*}
Due to $\rho\in W^{1,\infty}((0,T)\times\R^3)$, it follows from \eqref{eq:app2-mass-projection-L2}
and \eqref{eq:app2-mass-projection-diff} that
\begin{equation}\label{eq:app2-velocity-time-trace-test-regularity}
 \nabla\Psi_\rho[\varphi]\in H^1((0,T)\times\R^3;\R^3),\quad
 \Psi_\rho[\varphi]\in H^1((0,T);\dot H^1(\R^3)).
\end{equation}
By \eqref{eq:seed-linear-mass-projection} and \eqref{eq:app2-velocity-time-trace-test-regularity},
$\varphi-\nabla\Psi_\rho[\varphi]$ is an $H^1$ field satisfying $\Div\big(\rho(\varphi-\nabla\Psi_\rho[\varphi])\big)=0$.
Moreover, the uniqueness of the solution to the potential equation implies that whenever $\varphi(t)=0$, one has $\Psi_\rho[\varphi](t)=0$.
Hence the time supports of both $\varphi-\nabla\Psi_\rho[\varphi]$ and $\nabla\Psi_\rho[\varphi]$ are compactly contained in $(0,T)$.
Thus $\varphi-\nabla\Psi_\rho[\varphi]$ satisfies the conditions of Step 1, and $\nabla\Psi_\rho[\varphi]$ is also an admissible $H^1$ test field.

Furthermore, \eqref{eq:app2-velocity-time-trace-test-regularity} and the boundedness of $v,\nabla v$ imply that
\begin{equation}\label{eq:app2-velocity-time-trace-test-material-derivative}
 D\Psi_\rho[\varphi]=\p_t\Psi_\rho[\varphi]+v\cdot\nabla\Psi_\rho[\varphi]
 \in L^2((0,T);\dot H^1(\R^3)).
\end{equation}
In view of $\Div(\rho \zeta)=0$ and \eqref{eq:app2-velocity-time-trace-test-material-derivative},
integration by parts using the density of $C_0^\infty((0,T)\times\R^3)$ in $L^2((0,T);\dot H^1(\R^3))$
gives $\langle \zeta,\nabla D\Psi_\rho[\varphi]\rangle_\rho=0$.
Combining this with $(D+\mathfrak m)\nabla\Psi_\rho[\varphi]
=\nabla D\Psi_\rho[\varphi]
-\big((\nabla v)^{\mathsf T}-\mathfrak m\mathbf I_3\big)\nabla\Psi_\rho[\varphi]$, one obtains
\begin{equation}\label{eq:app2-velocity-time-trace-gradient-test}
 \begin{aligned}
 \langle D\zeta,\nabla\Psi_\rho[\varphi]\rangle_\rho
 &=-\langle \zeta,(D+\mathfrak m)\nabla\Psi_\rho[\varphi]\rangle_\rho\\
 &=-\langle \zeta,\nabla D\Psi_\rho[\varphi]
              -\big((\nabla v)^{\mathsf T}-\mathfrak m\mathbf I_3\big)
                \nabla\Psi_\rho[\varphi]\rangle_\rho\\
 &=\langle(\nabla v-\mathfrak m\mathbf I_3)\zeta,\nabla\Psi_\rho[\varphi]\rangle_\rho .
 \end{aligned}
\end{equation}

\medskip
\noindent\textbf{Step 3. Derivation of \eqref{eq:app2-velocity-time-trace-equation}
and $D\zeta\in\mathscr H_\rho$}

To move the operators $\Id-\nabla\Psi_\rho$ and $\nabla\Psi_\rho$ to the left side of the inner product,
note that \eqref{eq:seed-linear-mass-projection} implies that $\nabla\Psi_\rho$ is self-adjoint on $\mathscr H_\rho$.
In other words, for any $V,W\in\mathscr H_\rho$ one has
\begin{equation}\label{eq:app2-velocity-time-trace-potential-pairing}
 \langle V,\nabla\Psi_\rho[W]\rangle_\rho
 =\langle\nabla\Psi_\rho[V],\nabla\Psi_\rho[W]\rangle_\rho
 =\langle\nabla\Psi_\rho[V],W\rangle_\rho .
\end{equation}
Substituting $\varphi=\big(\varphi-\nabla\Psi_\rho[\varphi]\big)+\nabla\Psi_\rho[\varphi]$ into
$\langle D\zeta,\varphi\rangle_\rho$, combining \eqref{eq:app2-velocity-time-trace-divergence-free-test} and
\eqref{eq:app2-velocity-time-trace-gradient-test} and applying \eqref{eq:app2-velocity-time-trace-potential-pairing} yield
\begin{equation*}
 \begin{aligned}
 \langle D\zeta,\varphi\rangle_\rho
 &=\langle F_0-(\nabla v)^{\mathsf T}\nabla\Psi_\rho[F_1]-\mathbf B u,
            \varphi-\nabla\Psi_\rho[\varphi]\rangle_\rho\\
 &\quad+\langle(\nabla v-\mathfrak m\mathbf I_3)\zeta,\nabla\Psi_\rho[\varphi]\rangle_\rho\\
 &=\big\langle(\Id-\nabla\Psi_\rho)
     [F_0-(\nabla v)^{\mathsf T}\nabla\Psi_\rho[F_1]-\mathbf B u]
     +\nabla\Psi_\rho[(\nabla v-\mathfrak m\mathbf I_3)\zeta],\varphi\big\rangle_\rho .
 \end{aligned}
\end{equation*}
This is \eqref{eq:app2-velocity-time-trace-equation} in the sense of distributions.
Since $u,F_0,F_1,\zeta\in\mathscr H_\rho$ and since the coefficients $\nabla v,\mathbf B,\mathfrak m$ are bounded,
the boundedness of $\nabla\Psi_\rho$ on $\mathscr H_\rho$ in \eqref{eq:app2-mass-projection-L2}
immediately gives $D\zeta\in\mathscr H_\rho$.

\medskip
\noindent\textbf{Step 4. The uniform estimate \eqref{eq:app2-velocity-time-trace} along the characteristic flow}

Let $X$ be the flow defined by \eqref{eq:physical-flow}, where $\varrho_X$ is as in \eqref{eq:appendix-flow-mass-weight}.
The bounds on $\rho_\pm$ and $\mathfrak m$ imply that $\varrho_X,\varrho_X^{-1}$ are bounded.

\vskip 0.1 true cm

\noindent\textbf{(1) Weak time derivative along the flow.}
For any $\theta\in C_0^\infty((0,T)\times\R^3;\R^3)$, taking $\varphi\circ X=\varrho_X^{-1}\theta$.
By the first-order regularity of the flow map and $\varrho_X$ and the compact support of $\theta$,
$\varphi$ is an $H^1$ test function with time support compactly contained in $(0,T)$.
It follows from \eqref{eq:appendix-flow-mass-weight} and \eqref{eq:appendix-flow-mass-weighted-derivative} that
\begin{equation*}
 \begin{aligned}
 \int_0^T\!\int_{\R^3}((D\zeta)\circ X)\cdot\theta\,\dd y\dd t
 =\langle D\zeta,\varphi\rangle_\rho
 =-\langle \zeta,(D+\mathfrak m)\varphi\rangle_\rho
 =-\int_0^T\!\int_{\R^3}(\zeta\circ X)\cdot\p_t\theta\,\dd y\dd t .
 \end{aligned}
\end{equation*}
Moreover, the boundedness of $\varrho_X^{-1}$ implies that both $\zeta\circ X$ and $(D\zeta)\circ X$ belong to $L^2((0,T)\times\R^3;\R^3)$. Thus
\begin{equation}\label{eq:app2-velocity-time-trace-flow}
 \p_t(\zeta\circ X)=(D\zeta)\circ X,\quad
 \zeta\circ X\in H^1((0,T);L^2(\R^3;\R^3)).
\end{equation}

\noindent\textbf{(2) Continuity in variable t.}
For a smooth compactly supported function $G$, the dominated convergence theorem implies that $G\circ X^{-1}(t,\cdot)$ depends continuously on $t$ in $L_x^2$.
In view of the uniform bound on $\det\nabla_yX$, this conclusion extends by density to every $G\in L_y^2$.
It can be deduced from \eqref{eq:app2-velocity-time-trace-flow} that the map $\zeta\circ X$ is continuous in time with values in $L_y^2$.
We use its continuous representative to define $\zeta(t)=(\zeta\circ X)(t)\circ X^{-1}(t)$. Then, as $t\to s$,
\begin{equation*}
 \begin{aligned}
 \norm{\zeta(t)-\zeta(s)}_{L_x^2}
 &\le \norm{\det\nabla_yX(t)}_{L_y^\infty}^{1/2}
         \norm{(\zeta\circ X)(t)-(\zeta\circ X)(s)}_{L_y^2}\\
 &\quad+\norm{(\zeta\circ X)(s)\circ X^{-1}(t)-(\zeta\circ X)(s)\circ X^{-1}(s)}_{L_x^2}
 \longrightarrow0,
 \end{aligned}
\end{equation*}
which shows that $\zeta\in C([0,T];L^2(\R^3;\R^3))$.

\vskip 0.1 true cm

\noindent\textbf{(3) Uniform $L^2$ estimate.}

\vskip 0.1 true cm

Integrating \eqref{eq:app2-velocity-time-trace-flow} between $s$ and $t$,
and using \eqref{eq:appendix-flow-mass-weight-ratio} and Minkowski's inequality, one obtains
\begin{equation}\label{eq:app2-velocity-time-trace-between-times}
 \begin{aligned}
 \norm{\zeta(t)}_{L^2(\R^3;\rho(t,x)\dd x)}
 &=\big\|(\zeta\circ X)(s)+\int_s^t((D\zeta)\circ X)(\tau)\dd\tau\big\|
          _{L^2(\R^3;\varrho_X(t,y)\dd y)}\\
 &\le e^{\frac12\norm{\mathfrak m}_{L^1_tL^\infty_x}}
     \big(\norm{\zeta(s)}_{L^2(\R^3;\rho(s,x)\dd x)}
    +\int_{\min(s,t)}^{\max(s,t)}\norm{D\zeta(\tau)}_{L^2(\R^3;\rho(\tau,x)\dd x)}\dd\tau\big).
 \end{aligned}
\end{equation}
Averaging \eqref{eq:app2-velocity-time-trace-between-times} over $s\in[0,T]$
and applying the Cauchy--Schwarz inequality yield
\begin{equation*}
 \begin{aligned}
 &\sup_{0\le t\le T}\norm{\zeta(t)}_{L^2(\R^3;\rho(t,x)\dd x)}\\
 &\le e^{\frac12\norm{\mathfrak m}_{L^1_tL^\infty_x}}
   \big(T^{-1}\int_0^T\norm{\zeta(s)}_{L^2(\R^3;\rho(s,x)\dd x)}\dd s
   +\int_0^T\norm{D\zeta(\tau)}_{L^2(\R^3;\rho(\tau,x)\dd x)}\dd\tau\big)\\
 &\le e^{\frac12\norm{\mathfrak m}_{L^1_tL^\infty_x}}
            \big(T^{-1/2}\norm{\zeta}_{\mathscr H_\rho}
                 +T^{1/2}\norm{D\zeta}_{\mathscr H_\rho}\big),
 \end{aligned}
\end{equation*}
which is \eqref{eq:app2-velocity-time-trace}.
\end{proof}

\begin{lemma}\label{lem:app2-acoustic-step}
\noindent\textup{(i)} Let $T>0$, let $\rho,v\in C^1([0,T];C^\infty(\R^3))$, and suppose that
\begin{equation}\label{eq:app2-acoustic-coefficients}
 \begin{gathered}
 0<\rho_-\le\rho\le\rho_+,\quad |v|\le\nu_{\rm sub}\rho^{-1},\qquad 0\le\nu_{\rm sub}<1,\\
 v(t,-x)=-v(t,x),\quad |\p_{t,x}(\rho,v)|\le B(|x|),
 \end{gathered}
\end{equation}
where $B$ is bounded, nonnegative and nonincreasing, and $\norm{B}_{L^1(0,\infty)}$ is sufficiently small. Consider
\begin{subequations}\label{eq:app2-acoustic-system}
\begin{gather}
 \p_t\psi=\rho^{-3}\varrho-v\cdot\nabla\psi+f,\label{eq:app2-acoustic-system-potential}\\
 \p_t\varrho=\Div(\rho\nabla\psi-v\varrho)+G .\label{eq:app2-acoustic-system-density}
\end{gather}
\end{subequations}
Suppose that $\psi(0)\in\dot H^1(\R^3)\subset L^6(\R^3)$ and $\varrho(0)\in L^2(\R^3)$.
Decompose $(f,G)=(f^0,G^0)+(f^w,G^w)$.
For almost every $t\in[0,T]$, taking $f^0(t,\cdot)$ and $f^w(t,\cdot)$
to be the unique $L^6(\R^3)$ representatives of $\dot H^1(\R^3)$.
If the right-hand side of \eqref{eq:app2-acoustic-energy} is finite on $[0,T]$, then \eqref{eq:app2-acoustic-system} has a unique distributional solution
$(\psi,\varrho)\in C([0,T];\dot H^1(\R^3)\times L^2(\R^3))$, and for $0\le t\le T$ one has
\begin{equation}\label{eq:app2-acoustic-energy}
 \begin{aligned}
 &\norm{(\nabla\psi,\varrho)}_{C([0,t];L^2(\R^3))}
 +\big\|\big(\nabla\psi,\varrho,\f{\psi}{|x|}\big)\big\|_{LE([0,t])}\\
 &\ls \norm{(\nabla\psi,\varrho)(0)}_{L^2(\R^3)}
  +\norm{(\nabla f^0,G^0)}_{L^1([0,t];L^2(\R^3))}
  +\norm{(\nabla f^w,G^w)}_{LE^*([0,t])} .
 \end{aligned}
\end{equation}
The constant in the estimate and the smallness required of $\norm B_{L^1(0,\infty)}$ depend only on $\rho_-,\rho_+,\nu_{\rm sub}$.

\noindent\textup{(ii)} Suppose that the background satisfies the conditions of part~\textup{(i)} and that
$|\mathbf\Omega|+|\mathfrak m|\le B(|x|)$, where $\mathbf\Omega=\nabla v-(\nabla v)^{\mathsf T}$.
Given $u\in L^2((0,T)\times\R^3;\R^3)$ and $(f_v,f_\rho)\in L^2((0,T)\times\R^3;\R^4)$,
the system \eqref{eq:seed-linear-acoustic-step} has a unique solution with zero initial data in the solution space of part~\textup{(i)}, denoted by
$(\psi,\Delta_\rho)$, and
\begin{equation}\label{eq:app2-acoustic-step}
 \begin{aligned}
 &\norm{(\nabla\psi,\Delta_\rho)}_{C([0,T];L^2(\R^3))}
  +\big\|\big(\nabla\psi,\Delta_\rho,\f{\psi}{|x|}\big)\big\|_{LE([0,T])}\\
 &\ls\sqrt T\,\norm{(f_v,f_\rho)}_{L^2((0,T)\times\R^3)}
  +\norm B_{L^2(0,\infty)}\norm u_{L^2((0,T)\times\R^3)}.
 \end{aligned}
\end{equation}
\end{lemma}

\begin{proof}
\noindent\textup{(i)}
\textbf{Writing $r=|x|$.
Denote the left-hand side of \eqref{eq:app2-acoustic-energy} by $\mathcal N_{[0,t]}(\psi,\varrho)$ (abbreviated to $\mathcal N_{[0,t]}$)
and the sum of the norms on the right-hand side by $\mathscr S_{[0,t]}$.}
We first establish an a priori estimate for solutions in $C^1([0,T];C^\infty(\R^3))$ with compact spatial support,
then construct the general solution and prove uniqueness.

\medskip
\noindent\textbf{Step 1. Energy identity}\par\nobreak
\vskip 0.1 true cm
Define the energy by
\begin{equation}\label{eq:app2-acoustic-energy-equivalence}
 \mathscr E(s)=\f12\int_{\R^3}
 \big(\rho|\nabla\psi|^2+\rho^{-3}\varrho^2-2\varrho v\cdot\nabla\psi\big)\dd x .
\end{equation}
By the bound $|v|\le\nu_{\rm sub}\rho^{-1}$ in \eqref{eq:app2-acoustic-coefficients}
and the Cauchy--Schwarz inequality, one has
\begin{equation*}
 2|\varrho v\cdot\nabla\psi|
 \le 2\nu_{\rm sub}(\rho^{1/2}|\nabla\psi|)(\rho^{-3/2}|\varrho|)
 \le \nu_{\rm sub}\big(\rho|\nabla\psi|^2+\rho^{-3}\varrho^2\big).
\end{equation*}
Combining this with $0<\rho_-\le\rho\le\rho_+$ and $0\le\nu_{\rm sub}<1$,
one finds $\mathscr E(s)\sim\norm{(\nabla\psi,\varrho)(s)}_{L^2(\R^3)}^2$.

Differentiating $\mathscr E(s)$ with respect to $s$ and substituting \eqref{eq:app2-acoustic-system}.
Note that the terms arising from the spatial derivatives in the equations combine exactly into a divergence,
\begin{equation*}
 \begin{aligned}
 &\int_{\R^3}\big[(\rho\nabla\psi-v\varrho)\cdot\nabla(\rho^{-3}\varrho-v\cdot\nabla\psi)
     +(\rho^{-3}\varrho-v\cdot\nabla\psi)\Div(\rho\nabla\psi-v\varrho)\big]\dd x\\
 &=\int_{\R^3}\Div\big((\rho^{-3}\varrho-v\cdot\nabla\psi)(\rho\nabla\psi-v\varrho)\big)\dd x
 =0 .
 \end{aligned}
\end{equation*}
Thus the remaining terms involve only the time derivatives of the coefficients and the source terms $(f,G)$,
and one has
\begin{equation}\label{eq:app2-acoustic-energy-identity}
 \begin{aligned}
 \mathscr E'(s)
 &=\f12\int_{\R^3}
   \big[(\p_s\rho)|\nabla\psi|^2+(\p_s\rho^{-3})\varrho^2-2\varrho\,\p_s v\cdot\nabla\psi\big]\dd x\\
 &\quad+\int_{\R^3}
   \big[(\rho\nabla\psi-v\varrho)\cdot\nabla f+(\rho^{-3}\varrho-v\cdot\nabla\psi)G\big]\dd x .
 \end{aligned}
\end{equation}

\medskip
\noindent\textbf{Step 2. Local energy multiplier identity}\par\nobreak
\vskip 0.1 true cm

For $R>0$, set $B_R=\{r<R\}$, $b_R=1/\max\{r,R\}$ and $m_R=xb_R$.
Differentiating inside and outside the ball separately and accounting for the jump of $\p_r b_R$ across the sphere $\partial B_R$ yield
\begin{equation}\label{eq:app2-acoustic-multiplier-derivatives}
 \begin{gathered}
 \nabla m_R=R^{-1}\mathbf I_3\mathbf1_{\{r<R\}}
  +r^{-1}\big(\mathbf I_3-\f{x\otimes x}{r^2}\big)\mathbf1_{\{r>R\}},\\
 \Div m_R=2b_R+R^{-1}\mathbf1_{B_R},\quad
 \nabla b_R=-\f{x}{r^3}\mathbf1_{\{r>R\}},\quad
 -\Delta b_R=R^{-2}\dd S\big|_{\partial B_R}.
 \end{gathered}
\end{equation}
Define the multiplier functional $\mathscr M_R(s)=\int_{\R^3}\varrho(m_R\cdot\nabla\psi+b_R\psi)\dd x$.
Differentiating it and substituting the resulting equality into \eqref{eq:app2-acoustic-system}.
For the three groups of the terms involving spatial derivatives, integration by parts gives
\begin{equation}\label{eq:app2-acoustic-multiplier-parts}
 \begin{aligned}
 &\int_{\R^3}\varrho(m_R\cdot\nabla+b_R)(\rho^{-3}\varrho)\dd x\\
 &\qquad\qquad=-\f12\int_{\R^3}\rho^{-3}(\Div m_R-2b_R)\varrho^2\dd x
        +\f12\int_{\R^3}(m_R\cdot\nabla\rho^{-3})\varrho^2\dd x,\\
 &\int_{\R^3}\Div(\rho\nabla\psi)(m_R\cdot\nabla\psi+b_R\psi)\dd x\\
 &\qquad\qquad=-\int_{\R^3}\rho (\nabla\psi)^{\mathsf T}(\nabla m_R)\nabla\psi\dd x
        +\f12\int_{\R^3}\rho(\Div m_R-2b_R)|\nabla\psi|^2\dd x\\
 &\qquad\quad\qquad+\f12\int_{\R^3}
   \big[(m_R\cdot\nabla\rho)|\nabla\psi|^2+(\nabla\rho\cdot\nabla b_R)\psi^2\big]\dd x
        +\f12\langle\Delta b_R,\rho\psi^2\rangle,\\
 &-\int_{\R^3}\big[\Div(v\varrho)(m_R\cdot\nabla\psi+b_R\psi)
                 +\varrho(m_R\cdot\nabla+b_R)(v\cdot\nabla\psi)\big]\dd x\\
 &\qquad\qquad=\int_{\R^3}\varrho
   \big[(v\cdot\nabla m_R-m_R\cdot\nabla v)\cdot\nabla\psi+(v\cdot\nabla b_R)\psi\big]\dd x .
 \end{aligned}
\end{equation}
Substituting \eqref{eq:app2-acoustic-multiplier-derivatives} into
\eqref{eq:app2-acoustic-multiplier-parts} and denoting
\begin{equation*}
 \mathscr L_R(s)
 =\f1{2R}\int_{B_R}(\rho^{-3}\varrho^2+\rho|\nabla\psi|^2)\dd x
  +\int_{\{r>R\}}\f{\rho}{r}\Big|\nabla\psi-\p_r\psi\,\f{x}{r}\Big|^2\dd x
  +\f1{2R^2}\int_{\partial B_R}\rho\psi^2\dd S,
\end{equation*}
then we have
\begin{equation}\label{eq:app2-acoustic-multiplier-identity}
 \begin{aligned}
 \mathscr M_R'(s)+\mathscr L_R(s)
 &=\f12\int_{\R^3}
   \big[(m_R\cdot\nabla\rho^{-3})\varrho^2
       +(m_R\cdot\nabla\rho)|\nabla\psi|^2+(\nabla\rho\cdot\nabla b_R)\psi^2\big]\dd x\\
 &\quad+\int_{\R^3}\varrho
   \big[(v\cdot\nabla m_R-m_R\cdot\nabla v)\cdot\nabla\psi+(v\cdot\nabla b_R)\psi\big]\dd x\\
 &\quad+\int_{\R^3}
   \big[G(m_R\cdot\nabla\psi+b_R\psi)+\varrho(m_R\cdot\nabla f+b_R f)\big]\dd x .
 \end{aligned}
\end{equation}

\medskip
\noindent\textbf{Step 3. Estimation of the right-hand sides and closure of the a priori estimate}\par\nobreak

\vskip 0.1 true cm

First, by the oddness of $v$, integrating along a semicircle of radius $r$ joining $x$ to $-x$
and using $|\nabla v|\le B(r)$ (recall that $B$ depends only on the radius $r$), one obtains
\begin{equation}\label{eq:app2-acoustic-odd-velocity}
 |v(s,x)|=\f12|v(s,x)-v(s,-x)|\le\f{\pi}{2}r B(r),\quad r>0.
\end{equation}
The combination of \eqref{eq:app2-acoustic-coefficients}, \eqref{eq:app2-acoustic-multiplier-derivatives}
and \eqref{eq:app2-acoustic-odd-velocity} readily gives the pointwise bounds
\begin{equation}\label{eq:app2-acoustic-multiplier-coefficients}
 \begin{gathered}
 |m_R|\le1,\quad r b_R\le1,\quad r|\nabla m_R|_{\rm op}\le1,\quad
 r^2|\nabla b_R|\le1,\\
 |\p_{s,x}(\rho,\rho^{-3},v)|+|v\cdot\nabla m_R-m_R\cdot\nabla v|
  +r|v\cdot\nabla b_R|\ls B(r).
 \end{gathered}
\end{equation}
Then we can use \eqref{eq:app2-acoustic-multiplier-coefficients} to estimate separately the error terms involving derivatives of the coefficients and the source terms on the right-hand sides of \eqref{eq:app2-acoustic-energy-identity} and \eqref{eq:app2-acoustic-multiplier-identity}.

\vskip 0.1 true cm

\noindent\textbf{1. Error terms involving derivatives of the coefficients.}
The absolute values of the integrands in the first term on the right-hand side of \eqref{eq:app2-acoustic-energy-identity} and
in the first two terms on the right-hand side of \eqref{eq:app2-acoustic-multiplier-identity}
are all bounded by a constant times $B(r)(|\nabla\psi|^2+\varrho^2+|\psi/r|^2)$.
Integrating over $[0,t]$ and then using \eqref{eq:app2-annular-multiplier-le-to-dual}
and \eqref{eq:app2-annular-multiplier-pairing} yield
\begin{equation}\label{eq:app2-acoustic-error-integral}
 \begin{aligned}
 \int_0^t\int_{\R^3}B(r)(|\nabla\psi|^2+\varrho^2+|\psi/r|^2)\dd x\dd s
 &\ls \norm{(\nabla\psi,\varrho,\psi/r)}_{LE([0,t])}
       \norm{B(r)(\nabla\psi,\varrho,\psi/r)}_{LE^*([0,t])}\\
 &\ls \norm B_{L^1(0,\infty)}\mathcal N_{[0,t]}^2 .
 \end{aligned}
\end{equation}

\vskip 0.1 true cm

\noindent\textbf{2. Time endpoint term $\mathscr M_R(s)$.}
By $|m_R|\le1$ and $r b_R\le1$, together with \eqref{eq:app2-annular-hardy-l2}
and \eqref{eq:app2-acoustic-energy-equivalence}, one has
\begin{equation}\label{eq:app2-acoustic-multiplier-endpoints}
 |\mathscr M_R(s)|\le\norm{\varrho(s)}_{L^2_x}
   \big(\norm{\nabla\psi(s)}_{L^2_x}+\norm{\psi(s)/r}_{L^2_x}\big)
 \ls \mathscr E(s).
\end{equation}

\vskip 0.1 true cm
\noindent\textbf{3. Source terms.}
In the source terms involving $(f,G)$ on the right-hand sides of \eqref{eq:app2-acoustic-energy-identity} and \eqref{eq:app2-acoustic-multiplier-identity}, one can substitute the decomposition $(f,G)=(f^0,G^0)+(f^w,G^w)$ and
use $|m_R|\le1$ and $r b_R\le1$ to obtain upper bounds.
\begin{itemize}
 \item For the $(f^0,G^0)$ part, use the pairing between $L^\infty_tL^2_x$ and $L^1_tL^2_x$
 and the Hardy inequality \eqref{eq:app2-annular-hardy-l2} to obtain the bounds
 $\norm{f^0/r}_{L^2_x}\ls\norm{\nabla f^0}_{L^2_x}$
 and $\norm{\psi/r}_{L^2_x}\ls\norm{\nabla\psi}_{L^2_x}$. The time integral of this part is bounded by
 \begin{equation*}
  \norm{(\nabla\psi,\varrho,\psi/r)}_{L^\infty([0,t];L^2_x)}
  \norm{(\nabla f^0,G^0,f^0/r)}_{L^1([0,t];L^2_x)}
  \ls\mathcal N_{[0,t]}\norm{(\nabla f^0,G^0)}_{L^1([0,t];L^2_x)} .
 \end{equation*}
 \item For the treatment on  $(f^w,G^w)$, \eqref{eq:app2-annular-multiplier-pairing}
 and \eqref{eq:app2-annular-hardy-local-energy} can be applied. Its time integral is bounded by
 \begin{equation*}
  \norm{(\nabla\psi,\varrho,\psi/r)}_{LE([0,t])}
  \norm{(\nabla f^w,G^w,f^w/r)}_{LE^*([0,t])}
  \ls\mathcal N_{[0,t]}\norm{(\nabla f^w,G^w)}_{LE^*([0,t])} .
 \end{equation*}
\end{itemize}
Combining these two bounds, the total integral of the source terms over $[0,t]$ is at most $C\mathcal N_{[0,t]}\mathscr S_{[0,t]}$.

Integrating \eqref{eq:app2-acoustic-energy-identity} and
\eqref{eq:app2-acoustic-multiplier-identity} over $[0,s]\subset [0,t]$
and using \eqref{eq:app2-acoustic-error-integral},
\eqref{eq:app2-acoustic-multiplier-endpoints} and the estimates for the source terms, one obtains
\begin{equation}\label{eq:app2-acoustic-multiplier-integral}
 \begin{aligned}
 \sup_{s\in [0,t]}\mathscr E(s)
 &\ls \mathscr E(0)+\norm B_{L^1(0,\infty)}\mathcal N_{[0,t]}^2+\mathscr S_{[0,t]}\mathcal N_{[0,t]},\\
 \sup_{R>0}\int_0^t\mathscr L_R(s)\dd s
 &\ls \sup_{s\in [0,t]}\mathscr E(s)+\norm B_{L^1(0,\infty)}\mathcal N_{[0,t]}^2
        +\mathscr S_{[0,t]}\mathcal N_{[0,t]} .
 \end{aligned}
\end{equation}
To estimate $\norm{(\nabla\psi,\varrho,\psi/r)}_{LE([0,t])}$, for each $a\in2^\Z$,
we first use the interior term of $\mathscr L_{2a}$ to control $\nabla\psi$ and $\varrho$ on the annulus $A_a=\{a\le r<2a\}$.
Then integrating the surface term of $\mathscr L_R$ over $R\in[a,2a]$ to obtain
\begin{equation}\label{eq:app2-acoustic-annular-integrals}
 \begin{aligned}
 \f1a\int_0^t\int_{A_a}(|\nabla\psi|^2+\varrho^2)\dd x\dd s
 &\ls \int_0^t\mathscr L_{2a}(s)\dd s,\\
 \f1a\int_0^t\int_{A_a}\rho|\psi/r|^2\dd x\dd s
 &=\f1a\int_a^{2a}\int_0^t\f1{R^2}\int_{\partial B_R}\rho\psi^2\dd S\dd s\dd R\\
 &\le\f2a\int_a^{2a}\int_0^t\mathscr L_R(s)\dd s\dd R
 \le2\sup_{R>0}\int_0^t\mathscr L_R(s)\dd s .
 \end{aligned}
\end{equation}
It follows from $\rho\ge\rho_-$, \eqref{eq:app2-annular-norms},
\eqref{eq:app2-acoustic-energy-equivalence} and
\eqref{eq:app2-acoustic-multiplier-integral}--\eqref{eq:app2-acoustic-annular-integrals}
that there exists a constant $C_0>0$ depending only on $\rho_-,\rho_+,\nu_{\rm sub}$ such that
\begin{equation*}
 \mathcal N_{[0,t]}^2\le C_0
 \big(\mathscr S_{[0,t]}^2+\norm B_{L^1(0,\infty)}\mathcal N_{[0,t]}^2+\mathscr S_{[0,t]}\mathcal N_{[0,t]}\big).
\end{equation*}
Applying Young's inequality $C_0\mathscr S_{[0,t]}\mathcal N_{[0,t]}\le\f14\mathcal N_{[0,t]}^2+C_0^2\mathscr S_{[0,t]}^2$
to the cross term and rearranging the related terms yield
\begin{equation*}
 \big(\f34-C_0\norm B_{L^1(0,\infty)}\big)\mathcal N_{[0,t]}^2
 \le (C_0+C_0^2)\mathscr S_{[0,t]}^2.
\end{equation*}
Taking $\norm B_{L^1(0,\infty)}\le\f1{4C_0}$ so that the coefficient on the left-hand side is at least $\f12$.
Then taking square roots gives $\mathcal N_{[0,t]}\ls\mathscr S_{[0,t]}$, which is \eqref{eq:app2-acoustic-energy}.
Clearly, both the constant and the smallness condition on $\norm B_{L^1(0,\infty)}$ depend only on $\rho_-,\rho_+,\nu_{\rm sub}$.

\medskip
\noindent\textbf{Step 4. Construction of a solution and proof of uniqueness}\par\nobreak

\vskip 0.1 true cm
\noindent\textbf{(1) Smooth compactly supported data.}

\vskip 0.1 true cm
Taking the gradient of \eqref{eq:app2-acoustic-system-potential} and combining it with
\eqref{eq:app2-acoustic-system-density} to obtain the first order system for $U=(U_v,\varrho)$
\begin{equation}\label{eq:app2-acoustic-first-order-system}
 \begin{cases}
 \p_s U_v+v\cdot\nabla U_v-\rho^{-3}\nabla\varrho
   =(\nabla\rho^{-3})\varrho-(\nabla v)^{\mathsf T}U_v+\nabla f,\\
 \p_s\varrho+v\cdot\nabla\varrho-\rho\Div U_v
   =\nabla\rho\cdot U_v-(\Div v)\varrho+G,
 \end{cases}
\end{equation}
where $U_v$ consists of the first three components of $U$. Take $U_v(0)=\nabla\psi(0)$. Define the symmetric positive definite matrix $\mathbf A_0=\operatorname{diag}(\rho\mathbf I_3,\rho^{-3})$.
Multiply \eqref{eq:app2-acoustic-first-order-system} on the left by $\mathbf A_0$,
denote the coefficient matrices of the first-order spatial derivatives by $\mathbf A_i$ ($1\le i\le3$),
and write the right-hand side as $\mathbf B_0 U+\mathbf A_0\binom{\nabla f}{G}$.
For any unit vector $\omega\in\R^3$, one has
\begin{equation}\label{eq:app2-acoustic-cone-bound}
 \begin{aligned}
 \mathbf A_0^{-1/2}\big(\sum_{i=1}^3\omega_i\mathbf A_i\big)\mathbf A_0^{-1/2}
 &=(v\cdot\omega)\mathbf I_4-\rho^{-1}
    \begin{pmatrix}0&\omega\\ \omega^{\mathsf T}&0\end{pmatrix},\\
 \big|\mathbf A_0^{-1/2}\big(\sum_{i=1}^3\omega_i\mathbf A_i\big)
                    \mathbf A_0^{-1/2}\big|_{\rm op}
 &\le |v|+\rho^{-1}\le \f{1+\nu_{\rm sub}}{\rho_-}.
 \end{aligned}
\end{equation}
Choose a cutoff function $\chi\in C_0^\infty(B_2)$ satisfying $0\le\chi\le1$ and identically equal to $1$ on $B_1$.
Set $\chi_L(x)=\chi(x/L)$ and define the truncated coefficients by
\begin{equation*}
 \mathbf A_0^{(L)}=\chi_L\mathbf A_0+(1-\chi_L)\mathbf I_4,\quad
 \mathbf A_i^{(L)}=\chi_L\mathbf A_i\ (1\le i\le3),\quad
 \mathbf B_0^{(L)}=\chi_L\mathbf B_0.
\end{equation*}
Note that for each fixed $L$, the truncated coefficients are constant outside $B_{2L}$, then their spatial derivatives of all orders are bounded.
Set $c_*=(1+\nu_{\rm sub})/\rho_-$.
The definition of the truncation and \eqref{eq:app2-acoustic-cone-bound} imply that
\begin{equation*}
 \begin{gathered}
 \min\{1,\rho_-,\rho_+^{-3}\}\mathbf I_4
 \le \mathbf A_0^{(L)}
 \le \max\{1,\rho_+,\rho_-^{-3}\}\mathbf I_4,\\
 -c_*\mathbf A_0^{(L)}\le -c_*\chi_L\mathbf A_0
 \le \sum_{i=1}^3\omega_i\mathbf A_i^{(L)}
 \le c_*\chi_L\mathbf A_0\le c_*\mathbf A_0^{(L)}
 \qquad (|\omega|=1).
 \end{gathered}
\end{equation*}
Thus the truncated system
\[
\mathbf A_0^{(L)}\partial_s U
+\sum_{i=1}^3\mathbf A_i^{(L)}\partial_i U
=\mathbf B_0^{(L)}U
+\mathbf A_0^{(L)}\binom{\nabla f}{G}
\quad\text{with $U(0)=\binom{\nabla\psi(0)}{\varrho(0)}$}
\]
satisfies \eqref{eq:app2-hyperbolic-cone}, and one may take $c_*$ as the propagation speed.

Suppose that the smooth initial data and source terms are supported in $B_{R_0}$, and take $L>R_0+c_*T$.
By Lemma~\ref{lem:app2-linear-hyperbolic}, the truncated system has a solution $U$ satisfying
\begin{equation*}
 \begin{gathered}
 U\in C([0,T];H^b(\R^3))\qquad(b\in\N_0),\\
 \operatorname{supp}U(s)\subset\{r\le R_0+c_*s\}\subset\subset B_L
 \qquad(0\le s\le T).
 \end{gathered}
\end{equation*}
The truncated coefficients agree with the original ones in $B_L$, so $U$ solves the original system
\eqref{eq:app2-acoustic-first-order-system}. Consequently,
\begin{equation*}
 \p_s U\in C([0,T];H^{b-1}(\R^3;\R^4))\qquad(b\ge1).
\end{equation*}

To recover the potential $\psi$, write $C_{ij}=\p_i U_v^j-\p_j U_v^i$.
The curl of the first equation of \eqref{eq:app2-acoustic-first-order-system} (that is, taking the antisymmetric part of the derivatives) yields the homogeneous transport equation
\begin{equation*}
 (\p_s+v\cdot\nabla)C_{ij}
 +\sum_{k=1}^3\big((\p_i v^k)C_{kj}+(\p_j v^k)C_{ik}\big)=0,
 \quad C_{ij}(0)=0 .
\end{equation*}
Solving along the characteristic flow gives $C_{ij}\equiv0$, so $U_v$ is irrotational.
Thus the first equation of \eqref{eq:app2-acoustic-first-order-system} can be written as
$\p_s U_v=\nabla(\rho^{-3}\varrho-v\cdot U_v+f)$.
Define
\begin{equation*}
 \psi(s,x)=\psi(0,x)+\int_0^s(\rho^{-3}\varrho-v\cdot U_v+f)(\tau,x)\dd\tau .
\end{equation*}
Taking gradients on both sides and using $U_v(0)=\nabla\psi(0)$, one obtains $\nabla\psi=U_v$.
Hence $(\psi,\varrho)$ is a smooth compactly supported solution of \eqref{eq:app2-acoustic-system}.

\vskip 0.1 true cm

\noindent\textbf{(2) Approximation of general initial data and source terms.}
\vskip 0.1 true cm

Take $0<\delta<R$ and let $\chi_{\delta,R}$ be a smooth cutoff function
identically equal to $1$ on $\delta\le r\le R$, supported in $\delta/2\le r\le2R$,
and satisfying $0\le\chi_{\delta,R}\le1$ and $r|\nabla\chi_{\delta,R}|\le C$.
It follows from \eqref{eq:app2-annular-hardy-local-energy} and \eqref{eq:app2-annular-norms} that
\begin{equation}\label{eq:app2-acoustic-source-cutoff}
 \begin{aligned}
 &\norm{\nabla((1-\chi_{\delta,R})f^w)}_{LE^*([0,T])}
       +\norm{(1-\chi_{\delta,R})G^w}_{LE^*([0,T])}\\
 &\ls \norm{\mathbf1_{\{r<\delta\}\cup\{r>R\}}
                     (\nabla f^w,f^w/r,G^w)}_{LE^*([0,T])}
 \longrightarrow0\qquad(\delta\downarrow0,\ R\uparrow\infty).
 \end{aligned}
\end{equation}
With $\delta$ and $R$ fixed, approximating the truncated functions $\chi_{\delta,R}f^w$ and $\chi_{\delta,R}G^w$
by smooth functions in $L^2([0,T];H^1)$ and $L^2([0,T];L^2)$, respectively,
keeping the supports of the approximating functions in a union of finitely many annuli.
In conjunction with \eqref{eq:app2-acoustic-source-cutoff}, this gives
$(\nabla f_n^w,G_n^w)\to(\nabla f^w,G^w)$ in $LE^*([0,T])$.
At the same time, approximating the initial data, $f^0$ and $G^0$ by smooth compactly supported functions in $\dot H^1\times L^2$,
$L^1([0,T];\dot H^1)$ and $L^1([0,T];L^2)$, respectively.

Applying \eqref{eq:app2-acoustic-energy} to the differences of the corresponding smooth solutions $(\psi_n,\varrho_n)$ shows
that $(\psi_n,\varrho_n)$ converges in $C([0,T];\dot H^1\times L^2)$ to some $(\psi,\varrho)$
and that $(\nabla\psi_n,\varrho_n,\psi_n/r)$ converges in $LE([0,T])$.
By \eqref{eq:app2-annular-hardy-l2}, one has $\psi_n/r\to\psi/r$ in $C([0,T];L^2_x)$,
so the limits in the two senses agree on each annulus.
For any smooth compactly supported test function $\eta$, the estimates \eqref{eq:app2-annular-hardy-local-energy}
and \eqref{eq:app2-annular-multiplier-pairing} give
\begin{equation*}
 \begin{aligned}
 &\big|\langle f_n^w-f^w,\eta\rangle\big|
    +\big|\langle G_n^w-G^w,\eta\rangle\big|\\
 &\le\norm{(f_n^w-f^w)/r}_{LE^*([0,T])}\norm{r\eta}_{LE([0,T])}
       +\norm{G_n^w-G^w}_{LE^*([0,T])}\norm{\eta}_{LE([0,T])}
 \longrightarrow0 .
 \end{aligned}
\end{equation*}
Moreover, the embedding $\dot H^1\hookrightarrow L^6$ implies that $f_n^0\to f^0$ in $L^1([0,T];L^6)$.
Thus both types of source terms converge in the sense of distributions.
Passing to the limit as $n\to\infty$ in \eqref{eq:app2-acoustic-system} gives the desired distributional solution,
and the estimate \eqref{eq:app2-acoustic-energy} follows as well.

\vskip 0.1 true cm

\noindent\textbf{(3) Uniqueness.}

\vskip 0.1 true cm
Let $(\psi_1,\varrho_1)$ and $(\psi_2,\varrho_2)$ be two solutions with the same initial data and source terms. Write
$U=(\nabla(\psi_1-\psi_2),\varrho_1-\varrho_2)\in C([0,T];L^2_x)$.
Then $U$ satisfies the homogeneous system associated with \eqref{eq:app2-acoustic-first-order-system} with zero initial data.
Multiplying $U$ by the cutoff function $\chi_L$ above, one sees that $\chi_L U$ satisfies the truncated symmetric hyperbolic system with radius $2L$
and source term $\sum_{i=1}^3(\p_i\chi_L)\mathbf A_iU$ on the right-hand side.
For $L\ge1$, the bounds on $\p_s\mathbf A_0^{(2L)}$,
$\nabla\mathbf A_i^{(2L)}$ and $\mathbf B_0^{(2L)}$ needed for the zero-th order energy estimate are independent of $L$.
The zeroth-order energy estimate in \eqref{eq:app2-hyperbolic-energy} yields
\begin{equation*}
 \norm{\chi_L U}_{C([0,T];L^2_x)}
 \ls_T\sum_{i=1}^3\norm{(\p_i\chi_L)\mathbf A_iU}_{L^1([0,T];L^2_x)}
 \ls_T L^{-1}\norm U_{C([0,T];L^2_x)}
 \longrightarrow0\qquad(L\to\infty).
\end{equation*}
This implies $U\equiv0$.
Since the $L^6$ representative of a function in $\dot H^1$ is uniquely determined by its gradient, the two solutions coincide.

\medskip
\noindent\textup{(ii)}\enspace
\textbf{The coupled acoustic equations \eqref{eq:seed-linear-acoustic-step} with a prescribed field $u$}\par\nobreak

\vskip 0.1 true cm
Taking $(\psi,-\Delta_\rho)$ as the unknown in \eqref{eq:app2-acoustic-system}, one can decompose the source terms corresponding to \eqref{eq:seed-linear-acoustic-step} as
\begin{equation}\label{eq:app2-acoustic-step-sources}
 \begin{gathered}
 (f,G)=(\Psi_\rho[f_v],-f_\rho)+(f^w,-3\mathfrak m\Delta_\rho),\\
 f^w=-\Psi_\rho\big[\mathbf\Omega\nabla\psi+(2\nabla v-\mathfrak m\mathbf I_3)u\big].
 \end{gathered}
\end{equation}
We first estimate the two types of source terms. By \eqref{eq:app2-mass-projection-L2} and the Cauchy--Schwarz inequality, one has
\begin{equation}\label{eq:app2-acoustic-step-unweighted-source}
 \begin{aligned}
 \norm{(\nabla\Psi_\rho[f_v],-f_\rho)}_{L^1([0,T];L^2_x)}
 &\ls\int_0^T\big(\norm{f_v(s)}_{L^2_x}+\norm{f_\rho(s)}_{L^2_x}\big)\dd s\\
 &\ls\sqrt T\,\norm{(f_v,f_\rho)}_{L^2([0,T]\times\R^3)} .
 \end{aligned}
\end{equation}
It follows from \eqref{eq:app2-mass-projection-density-variation} that
$\norm{\rho/\rho(s,0)-1}_{L^\infty([0,T]\times\R^3)}
 \le\rho_-^{-1}\norm B_{L^1(0,\infty)}$,
so \eqref{eq:app2-mass-projection-LE} can be applied.
Combining this with the conditions $|\mathbf\Omega|+|\mathfrak m|\le B(r)$ and $|\nabla v|\le B(r)$
as well as \eqref{eq:app2-annular-multiplier-le-to-dual}
and \eqref{eq:app2-annular-multiplier-l2-to-dual} yields
\begin{equation}\label{eq:app2-acoustic-step-weighted-source}
 \begin{aligned}
 \norm{(\nabla f^w,-3\mathfrak m\Delta_\rho)}_{LE^*([0,T])}
 &\ls\norm{\mathbf\Omega\nabla\psi}_{LE^*([0,T])}
      +\norm{(2\nabla v-\mathfrak m\mathbf I_3)u}_{LE^*([0,T])}
      +\norm{3\mathfrak m\Delta_\rho}_{LE^*([0,T])}\\
 &\ls\norm{B(r)(\nabla\psi,\Delta_\rho)}_{LE^*([0,T])}+\norm{B(r)u}_{LE^*([0,T])}\\
 &\ls\norm B_{L^1(0,\infty)}\norm{(\nabla\psi,\Delta_\rho)}_{LE([0,T])}
      +\norm B_{L^2(0,\infty)}\norm u_{L^2([0,T]\times\R^3)} .
 \end{aligned}
\end{equation}

Define
\begin{equation*}
 X_{[0,T]}:=\big\{(\psi,\Delta_\rho)\in C([0,T];\dot H^1\times L^2):
                     \mathcal N_{[0,T]}(\psi,\Delta_\rho)<\infty\big\}.
\end{equation*}
Let $(\psi_n,\Delta_{\rho,n})$ be a Cauchy sequence with respect to $\mathcal N_{[0,T]}$
and denote its limit in $C([0,T];\dot H^1\times L^2)$ by $(\psi,\Delta_\rho)$.
One concludes from \eqref{eq:app2-annular-hardy-l2} that $\psi_n/r\to\psi/r$ in $C([0,T];L^2_x)$.
Passing to the limit on each annulus and then taking the supremum over the annuli give
\begin{equation*}
 \|\big(\nabla(\psi_n-\psi),\Delta_{\rho,n}-\Delta_\rho,\f{\psi_n-\psi}{r}\big)\|_{LE([0,T])}
 \le \liminf_{m\to\infty}\mathcal N_{[0,T]}(\psi_n-\psi_m,\Delta_{\rho,n}-\Delta_{\rho,m})
 \xrightarrow{n\to\infty}0.
\end{equation*}
Thus $(\psi,\Delta_\rho)\in X_{[0,T]}$, and $X_{[0,T]}$ is complete with respect to the norm $\mathcal N_{[0,T]}$.

Given $(\psi,\Delta_\rho)\in X_{[0,T]}$, take \eqref{eq:app2-acoustic-step-sources} as the source terms
and use \textup{(i)} to solve the zero initial data problem \eqref{eq:app2-acoustic-system}. Denote the resulting solution by $(\psi',-\Delta_\rho')$
and the image of $(\psi,\Delta_\rho)$ by $(\psi',\Delta_\rho')\in X_{[0,T]}$.

Take the difference of the images of any two pairs $(\psi_1,\Delta_{\rho,1}),(\psi_2,\Delta_{\rho,2})\in X_{[0,T]}$.
In view of \eqref{eq:app2-acoustic-step-sources}, the terms corresponding to $f_v,f_\rho,u$ can be cancelled, so the difference of the source terms is
\begin{equation*}
 \big(-\Psi_\rho[\mathbf\Omega\nabla(\psi_1-\psi_2)],
       -3\mathfrak m(\Delta_{\rho,1}-\Delta_{\rho,2})\big).
\end{equation*}
The estimates \eqref{eq:app2-acoustic-energy} and \eqref{eq:app2-acoustic-step-weighted-source} imply that
\begin{equation*}
 \begin{aligned}
 &\mathcal N_{[0,T]}(\psi_1'-\psi_2',\Delta_{\rho,1}'-\Delta_{\rho,2}')
\\
 &\ls \norm{\big(-\nabla\Psi_\rho[\mathbf\Omega\nabla(\psi_1-\psi_2)],-3\mathfrak m(\Delta_{\rho,1}-\Delta_{\rho,2})\big)}_{LE^*([0,T])}\\
 &\ls \norm B_{L^1(0,\infty)}\mathcal N_{[0,T]}(\psi_1-\psi_2,\Delta_{\rho,1}-\Delta_{\rho,2}).
 \end{aligned}
\end{equation*}
Take $\norm B_{L^1(0,\infty)}$ sufficiently small so that the above contraction constant is at most $\f12$.
By the Banach fixed point theorem, the map $(\psi,\Delta_\rho)\mapsto(\psi',\Delta_\rho')$ has a unique fixed point in $X_{[0,T]}$.

For this fixed point, substituting \eqref{eq:app2-acoustic-step-unweighted-source}
and \eqref{eq:app2-acoustic-step-weighted-source} into \eqref{eq:app2-acoustic-energy},
one finds a constant $C_1>0$ such that
\begin{equation*}
 \begin{aligned}
 &\mathcal N_{[0,T]}(\psi,\Delta_\rho)\\
 &\le C_1\big(\sqrt T\,\norm{(f_v,f_\rho)}_{L^2([0,T]\times\R^3)}
          +\norm B_{L^2(0,\infty)}\norm u_{L^2([0,T]\times\R^3)}
          +\norm B_{L^1(0,\infty)}\mathcal N_{[0,T]}(\psi,\Delta_\rho)\big).
 \end{aligned}
\end{equation*}
Note that $\norm B_{L^1(0,\infty)}$ is sufficiently small so that $C_1\norm B_{L^1(0,\infty)}\le\f12$.
Moving the last term on the right-hand side to the left gives
\begin{equation*}
 \f12\mathcal N_{[0,T]}(\psi,\Delta_\rho)
 \le C_1\big(\sqrt T\,\norm{(f_v,f_\rho)}_{L^2([0,T]\times\R^3)}
          +\norm B_{L^2(0,\infty)}\norm u_{L^2([0,T]\times\R^3)}\big).
\end{equation*}
Multiplying both sides by $2$ and using the definition of $\mathcal N_{[0,T]}$
yield \eqref{eq:app2-acoustic-step}.

Finally, verify uniqueness of the solution in $C([0,T];\dot H^1\times L^2)$.
Let $(\psi,\Delta_\rho)$ be any solution of \eqref{eq:seed-linear-acoustic-step} in this space with zero initial data.
It follows from \eqref{eq:app2-acoustic-step-sources} and \eqref{eq:app2-mass-projection-L2} that the full source terms satisfy
\begin{equation*}
 \begin{aligned}
 \norm{(\nabla f,G)}_{L^2([0,T];L^2_x)}
 &\ls \norm{(f_v,f_\rho)}_{L^2([0,T]\times\R^3)}\\
 &\quad+\norm B_{L^\infty(0,\infty)}
       \big(\norm{(\nabla\psi,\Delta_\rho)}_{L^2([0,T];L^2_x)}
              +\norm u_{L^2([0,T]\times\R^3)}\big)
 <\infty .
 \end{aligned}
\end{equation*}
In \textup{(i)}, we can use the $L^1([0,T];L_x^2)$ norm to estimate all the source terms $(\nabla f,G)$.
By uniqueness in \textup{(i)} and the estimate \eqref{eq:app2-acoustic-energy}, one obtains
\begin{equation*}
 \mathcal N_{[0,T]}(\psi,\Delta_\rho)
 \ls \norm{(\nabla f,G)}_{L^1([0,T];L^2_x)}
 \le \sqrt T\,\norm{(\nabla f,G)}_{L^2([0,T];L^2_x)}<\infty .
\end{equation*}
Thus $(\psi,\Delta_\rho)\in X_{[0,T]}$ and this pair is a fixed point of the above map \((\psi,\Delta_\rho)\mapsto(\psi',\Delta_\rho')\), so it coincides with the unique fixed point found above.
\end{proof}

\section{Proofs of the Lemmas in Section~\ref{sec:iteration-process}}\label{sec:appendix-0-proofs}

\subsection{Proof of Lemma~\ref{lem:physical-base}}\label{subsec:appendix-proof-physical-base}

\begin{proof}
In view of the cutoff estimate below \eqref{eq:physical-base-cutoff} and the data in \eqref{eq:physical-base-data}, one can fix $0<r_*\le1$ such that
\begin{equation*}
 \norm{(v_0(0),\nabla v_0(0))}_{\mathfrak G_{r_*}}\ls\ve_1,\quad
 \Div v_0(0)=0,\quad h_0(0)=0 .
\end{equation*}
On the existence interval of  the local smooth solution, write $U = (v_0,h_0)^T$,
\begin{equation}\label{gm-b1}
 \mathbf{A}_0=\operatorname{diag}((1-2h_0)\mathbf{I}_3,1),\quad
 \widetilde{\mathbf{A}}_i=\begin{pmatrix}
  v_0^i\mathbf{I}_3&e_i\\
  (1-2h_0)e_i^{\mathsf T}&v_0^i
 \end{pmatrix},\quad
 \mathbf{A}_i=\mathbf{A}_0\widetilde{\mathbf{A}}_i=\mathbf{A}_i^{\mathsf T},\quad 1\le i\le3 .
\end{equation}
It follows from \eqref{eq:physical-vh} that
\begin{equation}\label{gm-b3}
	\big(\p_t+\sum_{i=1}^3\widetilde{\mathbf{A}}_i\p_i\big)
	U=0.
\end{equation}
Applying $\p_k$ to this equation gives
\begin{equation*}
 \big(\p_t+\sum_{i=1}^3\widetilde{\mathbf{A}}_i\p_i\big)
 \p_kU
 =-\sum_{i=1}^3(\p_k\widetilde{\mathbf{A}}_i)\p_iU,
 \quad 1\le k\le3.
\end{equation*}
As in Lemma \ref{lem:seed-gevrey-energy}, writing $\mathscr E_m(V;t)=\sum_{|\alpha|=m}
\big(\sum_{|\beta|\le5}\int_{\R^3}
(\nabla^{\alpha+\beta}V)^{\mathsf T}\mathbf{A}_0
(\nabla^{\alpha+\beta}V)\,\dd x\big)^{1/2}.$
Take $r(t)=r_*e^{-C_*\ve_1t}$, where $C_*>0$ is a constant to be determined. With the notation for the weighted energy introduced above \eqref{eq:seed-gevrey-weighted-differential}, define
\begin{equation*}
 \widetilde{\mathscr E}_n(t)=\sum_{m=0}^n w_m(r(t))
 \big(\mathscr E_m(U;t)+\sum_{k=1}^3\mathscr E_m(\p_kU;t)\big),
 \quad n\in\N_0.
\end{equation*}
The initial data give $\widetilde{\mathscr E}_n(0)\le C_0\ve_1$, where $C_0$ is independent of $n,L_1$ and $\ve_1$.
Fix $n\in\N_0$. Suppose that the solution at layer~0 exists smoothly on $[0,T]$, where $0<T\le T_0$.
In what follows, work on $[0,T]$ and assume that
\begin{equation}\label{gm-b2}
	\begin{gathered}
		\f12\le1-2h_0(t,x)\le\f32,\quad (t,x)\in[0,T]\times\R^3,\\
		\sup_{0\le t\le T}\widetilde{\mathscr E}_n(t)\le2C_0\ve_1.
	\end{gathered}
\end{equation}
Due to $h_0(0)=0$ and $\widetilde{\mathscr E}_n(0)\le C_0\ve_1$, continuity ensures that
these two conditions in \eqref{gm-b2} hold on a sufficiently short time interval.

By \eqref{gm-24}, one has
\begin{equation*}
 \widetilde{\mathscr E}_n(t)\sim
 \norm{(v_0(t),h_0(t),\nabla v_0(t),\nabla h_0(t))}_{\mathfrak G_{r(t),n}},
\end{equation*}
where the equivalence constants are independent of $n$. From \eqref{gm-b1}, the second line of \eqref{eq:physical-vh} and \eqref{eq:seed-gevrey-G-product}, one readily verifies that
\begin{equation*}
 \begin{gathered}
  \|\p_t\mathbf{A}_0+\sum_{i=1}^3\p_i\mathbf{A}_i\|_{L^\infty_x}
  +\sum_{i=1}^3\|\nabla\widetilde{\mathbf{A}}_i\|_{\mathfrak G_{r(t),n}}
  \ls\widetilde{\mathscr E}_n(t),\\
  \sum_{k=1}^3\|
   \sum_{i=1}^3(\p_k\widetilde{\mathbf{A}}_i)\p_i(v_0,h_0)\|_{\mathfrak G_{r(t),n}}
  \ls \widetilde{\mathscr E}_n(t)^2 .
 \end{gathered}
\end{equation*}
Arguing as in \eqref{eq:seed-gevrey-order-energy}--\eqref{eq:seed-gevrey-weighted-differential} in the proof of Lemma~\ref{lem:seed-gevrey-energy}, applying the above estimates and $\widetilde{\mathscr E}_n(t)\le2C_0\ve_1$, one obtains that for $C_*\ge2CC_0$,
\begin{equation*}
	\begin{aligned}
		\widetilde{\mathscr E}_n'(t)
		&\le C\widetilde{\mathscr E}_n(t)^2
		+\underbrace{\bigl(C\widetilde{\mathscr E}_n(t)-C_*\ve_1\bigr)}_{\le0}
		\sum_{m=1}^n m w_m(r(t))
		\big(\mathscr E_m(U;t)
		+\sum_{k=1}^3\mathscr E_m(\p_kU;t)\big)\\
		&\le C\widetilde{\mathscr E}_n(t)^2
		\le2CC_0\ve_1\widetilde{\mathscr E}_n(t).
	\end{aligned}
\end{equation*}
Gronwall's inequality and \eqref{eq:physical-seed-time} imply that for sufficiently large $L_1$ and for $t\le T_0$,
\begin{equation*}
 \widetilde{\mathscr E}_n(t)\le C_0\ve_1e^{C\ve_1t}\le\f32 C_0\ve_1,\quad r(t)\ge r_*/2.
\end{equation*}
In view of $\widetilde{\mathscr E}_0\le\widetilde{\mathscr E}_n$ and the Sobolev embedding, for $\ve_1$ sufficiently small one has
\begin{equation*}
 \f34\le1-2h_0(t,x)\le\f54,\quad \norm{(v_0,h_0)(t)}_{W^{1,\infty}_x}\ls\ve_1.
\end{equation*}
This closes the estimates in \eqref{gm-b2}. The standard continuity argument, together with local existence and the continuation criterion, gives smooth existence up to $T_0$.
Letting $n\to\infty$ yields
\begin{equation}\label{eq:appendix-base-gevrey-spatial}
 \sup_{0\le t\le T_0}\norm{(v_0(t),h_0(t),\nabla v_0(t),\nabla h_0(t))}_{\mathfrak G_{r(t)}}\ls\ve_1 .
\end{equation}

Differentiate \eqref{gm-b3} $b$ times with respect to time,
where $b\ge1$ is an integer. Then by \eqref{gm-b1} and \eqref{eq:physical-bilinear}, one has
\begin{equation*}
 \sum_{i=1}^3(\p_t^k\widetilde{\mathbf{A}}_i)\p_i\p_t^{b-k}U
 =\cB\bigl(\p_t^kU,\p_t^{b-k}U\bigr),\quad 1\le k\le b.
\end{equation*}
The Leibniz formula gives
\begin{equation}\label{eq:appendix-base-gevrey-time-equation}
 \begin{aligned}
  \big(\p_t+\sum_{i=1}^3\widetilde{\mathbf{A}}_i\p_i\big)\p_t^bU
  +\cB\bigl(\p_t^bU,U\bigr)
  =-\sum_{k=1}^{b-1}\binom bk
   \cB\bigl(\p_t^kU,\p_t^{b-k}U\bigr).
 \end{aligned}
\end{equation}
Multiplying \eqref{eq:appendix-base-gevrey-time-equation} on the left by $\mathbf{A}_0$ yields a system of the form
\eqref{eq:seed-gevrey-system} with unknown $\p_t^bU$ and source term $\mathscr B$, where
\begin{equation*}
 \begin{gathered}
  \mathbf{B}_0V=-\mathbf{A}_0\cB\bigl(V,U\bigr),\quad V\in\R^4,\\
  \mathscr B=-\mathbf{A}_0\sum_{k=1}^{b-1}\binom bk
   \cB\bigl(\p_t^kU,\p_t^{b-k}U\bigr).
 \end{gathered}
\end{equation*}
It follows from the second line of \eqref{eq:physical-vh} and the series expansion of the inverse matrix that
\begin{equation*}
 \begin{gathered}
  \p_t h_0=-v_0\cdot\nabla h_0-(1-2h_0)\Div v_0,\quad
  \mathbf{A}_0^{-1}-\mathbf{I}_4=\operatorname{diag}\big(\sum_{k\ge1}(2h_0)^k \mathbf{I}_3,0\big).
 \end{gathered}
\end{equation*}
Combining \eqref{eq:appendix-base-gevrey-spatial} and \eqref{eq:seed-gevrey-G-product}, one obtains
that for $\ve_1$ sufficiently small,
\begin{equation*}
 \begin{gathered}
  \sum_{i=1}^3\norm{\mathbf{A}_i}_{L^\infty_{t,x}}\le10,\quad
  \norm{\mathbf{A}_0^{-1}}_{L^\infty_{t,x}}
  +\sup_{0\le t\le T_0}\norm{\mathbf{A}_0^{-1}(t)-\mathbf{I}_4}_{\mathfrak G_{r(t)}}\le3,\\
  \norm{\p_t\mathbf{A}_0}_{\mathfrak G_{r(t)}}+
  \sum_{i=0}^3\norm{\nabla\mathbf{A}_i}_{\mathfrak G_{r(t)}}+\norm{\mathbf{B}_0}_{\mathfrak G_{r(t)}}\ls\ve_1.
 \end{gathered}
\end{equation*}
Increase $C_*$ so that $M=C_*\ve_1/C\le1$ satisfies \eqref{gm-21} in Lemma~\ref{lem:seed-gevrey-energy},
where $C$ is the constant in Lemma~\ref{lem:seed-gevrey-energy} determining $r(t)$. Shifting the index by one in \eqref{eq:app-gevrey-norm} gives
\begin{equation}\label{eq:appendix-base-gevrey-radius}
 \norm{\nabla f}_{\mathfrak G_{r/2}}
 \ls r^{-1}\big(\sup_{m\ge0}2^{-m}(m+1)^2\big)\norm{f}_{\mathfrak G_r}
 \ls r^{-1}\norm{f}_{\mathfrak G_r}.
\end{equation}
By \eqref{eq:physical-base-data} and the first two lines of \eqref{eq:physical-vh}, one has
\begin{equation*}
 \p_t(v_0,h_0)(0)=\big(-v_0(0)\cdot\nabla v_0(0),0\big),\quad
 \norm{\p_t(v_0,h_0)(0)}_{\mathfrak G_{r_*/2}}\ls\ve_1^2.
\end{equation*}
Applying Lemma~\ref{lem:seed-gevrey-energy} to \eqref{eq:appendix-base-gevrey-time-equation}
with $r_{\rm ini}=2^{-b}r_*$ and proceeding by induction on $b$.
When $b\ge2$, suppose that for each \(1\le\ell\le b-1\),
\[
\sup_{0\le t\le T_0}
\|\partial_t^\ell(v_0,h_0)(t)\|_{\mathfrak G_{2^{-\ell}r(t)}}
\lesssim_\ell \varepsilon_1^2.
\]
Our aim is to prove the same estimate for \(\ell=b\). When $b\ge2$,
\begin{equation*}
 \begin{aligned}
  \p_t^b(v_0,h_0)(0)
  &=-\big(\nabla\p_t^{b-1}h_0,\Div\p_t^{b-1}v_0\big)(0)\\
  &\quad-\sum_{k=0}^{b-1}\binom{b-1}{k}
   \cB(\p_t^k(v_0,h_0),\p_t^{b-1-k}(v_0,h_0))(0).
 \end{aligned}
\end{equation*}
In view of \eqref{eq:seed-gevrey-G-product}, one has
\[
\|\mathcal B(V,W)\|_{\mathfrak G_{2^{-b}r_*}}
\lesssim
\|V\|_{\mathfrak G_{2^{-b}r_*}}
\|\nabla W\|_{\mathfrak G_{2^{-b}r_*}}.
\]
Using also \eqref{eq:appendix-base-gevrey-radius} and the induction hypothesis, one finds that
the initial data and the right-hand side of \eqref{eq:appendix-base-gevrey-time-equation} satisfy, respectively,
\begin{equation*}
 \begin{gathered}
  \|\p_t^b(v_0,h_0)(0)\|_{\mathfrak G_{2^{-b}r_*}}\ls_b\ve_1^2,\\
  \sup_{0\le t\le T_0}\|
   \sum_{k=1}^{b-1}\binom bk
   \cB(\p_t^k(v_0,h_0),\p_t^{b-k}(v_0,h_0))(t)\|_{\mathfrak G_{2^{-b}r(t)}}\ls_b\ve_1^4.
 \end{gathered}
\end{equation*}
Combining \eqref{gm-b1}, \eqref{eq:appendix-base-gevrey-spatial} and
\eqref{eq:seed-gevrey-G-product} yields
$\sup_{0\le t\le T_0}\norm{\mathscr B(t)}_{\mathfrak G_{2^{-b}r(t)}}\ls_b\ve_1^4$.
It thus follows from Lemma~\ref{lem:seed-gevrey-energy} and $\ve_1T_0\le1$ that
\begin{equation}\label{eq:appendix-base-gevrey-time}
 \sup_{0\le t\le T_0}\|\p_t^b(v_0,h_0)(t)\|_{\mathfrak G_{2^{-b}r(t)}}
 \ls_b\ve_1^2+T_0\ve_1^4\ls_b\ve_1^2,\quad b\ge1.
\end{equation}
Taking $r_B=2^{-B-1}r_*$ so that $r_1=r_*/4$. By $r(t)\ge r_*/2$,
\eqref{eq:appendix-base-gevrey-spatial} and \eqref{eq:appendix-base-gevrey-time}, one obtains \eqref{eq:physical-base-spatial-Gevrey-state} and \eqref{eq:physical-base-spatial-Gevrey-time}.
The first two lines of \eqref{eq:physical-vh} give
\begin{equation*}
 \nabla h_0=-\p_tv_0-v_0\cdot\nabla v_0,\quad
 \Div v_0=-\f{\p_th_0+v_0\cdot\nabla h_0}{1-2h_0}.
\end{equation*}
One finds from \eqref{eq:seed-gevrey-G-product},
\eqref{eq:appendix-base-gevrey-spatial}
and \eqref{eq:appendix-base-gevrey-time} with $b=1$ that
\begin{equation*}
 \sup_{0\le t\le T_0}\norm{(\nabla h_0(t),\Div v_0(t))}_{\mathfrak G_{r_1}}\ls\ve_1^2 .
\end{equation*}
The Sobolev norm estimates in \eqref{eq:round7-base-grades} follow from \eqref{eq:physical-base-spatial-Gevrey}.
By the interpolation inequality,
\begin{equation*}
 \norm{h_0(t)}_{L^\infty_x}
 \ls \norm{\nabla h_0(t)}_{L^2_x}^{1/2}\norm{\nabla^2h_0(t)}_{L^2_x}^{1/2}
 \ls\ve_1^2 .
\end{equation*}
Combining this with $\norm{v_0(t)}_{L^\infty_x}\ls\ve_1$ and $|(1-2h_0)^{-1/2}-1|\ls |h_0|$ yields \eqref{eq:physical-base-state}.

Since \eqref{eq:physical-base-data} and \eqref{eq:physical-vh} are invariant under
$(v,h)(t,x)\mapsto(-v(t,-x),h(t,-x))$, uniqueness implies that $v$ is odd and $h$ is even.

In view of \eqref{eq:physical-base-state}, for $|\omega|=1$ one has
\begin{equation*}
 \max_{\mu\in\operatorname{spec}(\sum_{i=1}^3\omega_i\widetilde{\mathbf{A}}_i)}|\mu|
 =|v_0\cdot\omega|+\sqrt{1-2h_0}\le\f32\sqrt{\f32}<2 .
\end{equation*}
where \(\operatorname{spec}\) denotes the set of eigenvalues of a matrix. Taking $a=2$ in Lemma~\ref{lem:app2-linear-hyperbolic} gives \eqref{eq:physical-base-parity-support-finite-propagation}.
It follows from \eqref{eq:physical-base-center} and \eqref{eq:round7-base-grades} that
\begin{equation*}
 |\nabla v_0(t,0)-\ve_1\mathbf{B}_{L_1}|
 \le \int_0^t|\nabla\p_t v_0(\tau,0)|\dd\tau\ls\ve_1^2t,
\end{equation*}
which is \eqref{eq:physical-base-center-evolution}.
\end{proof}

\subsection{Proof of Lemma~\ref{lem:physical-base-flow}}\label{subsec:appendix-proof-physical-base-flow}

\begin{proof}
	By \eqref{eq:round7-base-grades} and the Sobolev embedding, one has
	\begin{equation*}
		\sup_{0\le t\le T_0}
		\big(\norm{v_0(t)}_{L^\infty_x}+\norm{\nabla v_0(t)}_{L^\infty_x}\big)
		\ls\ve_1 .
	\end{equation*}
	Thus $\p_tX_0(t,y)=v_0(t,X_0(t,y)),\ X_0(0,y)=y$ has a unique solution on $[0,T_0]$ for each $y\in\R^3$.
	Smooth dependence of the flow on the initial data and solvability backwards in time imply that $X_0(t,\cdot)$ is a smooth diffeomorphism of $\R^3$.
	
	It follows from \eqref{eq:physical-base-parity-support-parity} and the definition of $X_0$ that
	\begin{equation*}
		\begin{gathered}
			\f{\dd}{\dd t}\bigl[-X_0(t,y)\bigr]
			=-v_0(t,X_0(t,y))=v_0(t,-X_0(t,y)),\\
			-X_0(0,y)=-y=X_0(0,-y).
		\end{gathered}
	\end{equation*}
	By uniqueness, $X_0(t,-y)=-X_0(t,y)$ holds. Setting $y=0$ gives $X_0(t,0)=0$,
	which is \eqref{eq:physical-base-flow-parity}.
	
	Integrating $\p_tX_0(t,y)=v_0(t,X_0(t,y))$ yields
	\begin{equation*}
		\norm{X_0(t)-\mathrm{id}}_{L^\infty_y}
		\le\int_0^t\norm{v_0(\tau)}_{L^\infty_x}\dd\tau
		\ls\ve_1t .
	\end{equation*}
	This gives \eqref{eq:physical-base-flow-position}.
	
	Differentiating \eqref{eq:physical-flow} with respect to $y$ and then differentiating the inverse matrix, one obtains
	\begin{equation*}
		\begin{gathered}
			\p_t\nabla_yX_0(t,y)
			=(\nabla v_0)(t,X_0(t,y))\nabla_yX_0(t,y),\\
			\p_t\big((\nabla_yX_0(t,y))^{-1}\big)
			=-(\nabla_yX_0(t,y))^{-1}(\nabla v_0)(t,X_0(t,y)).
		\end{gathered}
	\end{equation*}
	Due to $X_0(0,y)=y$, both matrices equal $\mathbf{I}_3$ at $t=0$. Integration gives
	\begin{subequations}\label{gm-b5}
		\begin{gather}
			\nabla_yX_0(t,y)-\mathbf{I}_3
			=\int_0^t(\nabla v_0)(\tau,X_0(\tau,y))
			\nabla_yX_0(\tau,y)\dd\tau,
			\label{eq:base-flow-integral-jacobian}\\
			(\nabla_yX_0(t,y))^{-1}-\mathbf{I}_3
			=-\int_0^t(\nabla_yX_0(\tau,y))^{-1}
			(\nabla v_0)(\tau,X_0(\tau,y))\dd\tau .
			\label{eq:base-flow-integral-inverse}
		\end{gather}
	\end{subequations}
	By \eqref{eq:base-flow-integral-jacobian}, for each $y$ one has
	\begin{equation*}
		\norm{\nabla_yX_0(t,y)}_{\rm op}
		\le1+\int_0^t\norm{\nabla v_0(\tau)}_{L^\infty_x}
		\norm{\nabla_yX_0(\tau,y)}_{\rm op}\dd\tau .
	\end{equation*}
	The identity \eqref{eq:base-flow-integral-inverse} implies the same integral inequality for the inverse matrix.
	Applying Gronwall's inequality to each and then taking the supremum over $y$ yields
	\begin{equation*}
		\norm{\nabla_yX_0(t)}_{L^\infty_y}
		+\norm{(\nabla_yX_0(t))^{-1}}_{L^\infty_y}
		\le2\exp\big(\int_0^t\norm{\nabla v_0(\tau)}_{L^\infty_x}\dd\tau\big)
		\le2e^{C\ve_1t}.
	\end{equation*}
	Substituting the preceding bound into \eqref{gm-b5} and using $\ve_1T_0=6L_1^{-498}\le1$ from \eqref{eq:physical-seed-time}, we have
	\begin{equation*}
		\begin{aligned}
			\norm{\nabla_yX_0(t)-\mathbf{I}_3}_{L^\infty_y}
			+\norm{(\nabla_yX_0(t))^{-1}-\mathbf{I}_3}_{L^\infty_y}
			\le2\int_0^t\norm{\nabla v_0(\tau)}_{L^\infty_x}
			e^{C\ve_1\tau}\dd\tau
			\ls\ve_1t,
		\end{aligned}
	\end{equation*}
	which gives \eqref{eq:physical-base-flow-jacobian}.
\end{proof}

\subsection{Proof of Lemma~\ref{lem:physical-base-flow-gevrey}}\label{subsec:appendix-proof-physical-base-flow-gevrey}

\begin{proof}
	The Gevrey estimates in Lemma~\ref{lem:physical-base} and the Sobolev embedding give a constant $C$ such that
	\begin{equation*}
		\norm{\nabla^m v_0}_{L^\infty([0,T_0]\times\R^3)}
		\le \ve_1 C^{m+1}(m!)^2,\quad m\ge0.
	\end{equation*}
	Applying the Fa\`{a} di Bruno formula to $v_0(t)\circ X_0(t)$ yields
	\begin{equation*}
		\begin{aligned}
			\norm{\nabla_y^m(v_0(t)\circ X_0(t))}_{L^\infty_y}
			\le \sum_{k=1}^m
			\f{m!}{k!}\|\nabla^k v_0(t)\|_{L^\infty_x}
			\sum_{\substack{n_1+\cdots+n_k=m\\ n_i\ge1}}
			\prod_{i=1}^k
			\f{\norm{\nabla_y^{n_i}X_0(t)}_{L^\infty_y}}{n_i!}.
		\end{aligned}
	\end{equation*}
	For $r>0$ and an integer $\ell\ge1$, write
	\begin{equation*}
		S_\ell(t)=\sum_{m=1}^{\ell}
		\f{r^m}{(m!)^2}\norm{\nabla_y^mX_0(t)}_{L^\infty_y}.
	\end{equation*}
	Substituting the Gevrey derivative estimates for $v_0$, using $r^m=\prod_{i=1}^k r^{n_i}$
	and taking a weighted sum over $1\le m\le\ell$, one obtains
	\begin{equation*}
		\begin{aligned}
			&\sum_{m=1}^{\ell}\f{r^m}{(m!)^2}
			\norm{\nabla_y^m(v_0(t)\circ X_0(t))}_{L^\infty_y}\\
			&\le C\ve_1\sum_{m=1}^{\ell}\sum_{k=1}^m C^k
			\sum_{\substack{n_1+\cdots+n_k=m\\ n_i\ge1}}
			\f{k!\prod_{i=1}^k n_i!}{m!}
			\prod_{i=1}^k\big(
			\f{r^{n_i}}{(n_i!)^2}\norm{\nabla_y^{n_i}X_0(t)}_{L^\infty_y}
			\big)\\
			&\le C\ve_1\sum_{k=1}^{\ell} C^k
			\big(\sum_{n=1}^{\ell}
			\f{r^n}{(n!)^2}\norm{\nabla_y^nX_0(t)}_{L^\infty_y}\big)^k
			=C\ve_1\sum_{k=1}^{\ell}(C S_\ell(t))^k,
		\end{aligned}
	\end{equation*}
	where we have used $k!\prod_{i=1}^k n_i!\le m!$
	and extended the summation from $n_1+\cdots+n_k\le\ell$ to $1\le n_i\le\ell$ in the second inequality.
	
	Due to $X_0(0,y)=y$, one has $\nabla_yX_0(0,y)=\mathbf{I}_3$ and
	$\nabla_y^mX_0(0,y)=0$ for $m\ge2$, so $S_\ell(0)=r$.
	Taking spatial derivatives in $\p_tX_0(t,y)=v_0(t,X_0(t,y))$ and integrating give
	\begin{equation*}
		\begin{aligned}
			S_\ell(t)
			&\le r+\int_0^t\sum_{m=1}^{\ell}\f{r^m}{(m!)^2}
			\norm{\nabla_y^m(v_0(\tau)\circ X_0(\tau))}_{L^\infty_y}\dd\tau\\
			&\le r+C\ve_1\int_0^t\sum_{k=1}^{\ell}(C S_\ell(\tau))^k\dd\tau .
		\end{aligned}
	\end{equation*}
	Fixing $r>0$ such that $2Cr\le\f12$.
	If $S_\ell\le2r$ holds on $[0,t]$, then for $\tau\in[0,t]$ one has
	\begin{equation*}
		\sum_{k=1}^{\ell}(C S_\ell(\tau))^k\le\frac{2Cr}{1-2Cr}\le4Cr,\quad
		S_\ell(t)\le r+4C^2\ve_1T_0r .
	\end{equation*}
	As $\ve_1T_0\to0$, the right-hand side is less than $2r$. Hence continuity implies that
	\begin{equation*}
		\sup\limits_{[0,T_0]}S_\ell\le2r .
	\end{equation*}
	The inverse flow map $X_0^{-1}(t,\cdot)$ is given by the flow of the velocity field $-v_0(t-\tau,\cdot)$ from $0$ to $t$.
	Analogously, one obtains
	\begin{equation*}
		\sum_{n=1}^{\ell}\f{r^n}{(n!)^2}
		\norm{\nabla_x^nX_0^{-1}(t)}_{L^\infty(\R^3)}
		\le 2r,\quad 0\le t\le T_0 .
	\end{equation*}
	Adding the terms of order $m+1$ in the preceding estimate and in $S_\ell(t)\le2r$ yields
	\begin{equation*}
		\f{r^{m+1}}{((m+1)!)^2}
		\big(
		\norm{\nabla_y^{m+1}X_0(t)}_{L^\infty(\R^3)}
		+\norm{\nabla_x^{m+1}X_0^{-1}(t)}_{L^\infty(\R^3)}
		\big)\le4r.
	\end{equation*}
	Setting $K=r^{-1}$ and $\ell=1$ in \eqref{eq:app2-gevrey-shift} then gives
	\begin{equation*}
		\norm{\nabla_y^{m+1}X_0(t)}
		_{L^\infty(\R^3)}
		+\norm{\nabla_x^{m+1}X_0^{-1}(t)}
		_{L^\infty(\R^3)}
		\le C^{m+1}(m!)^2 .
	\end{equation*}
\end{proof}

\section{Proofs of the Lemmas in Section~\ref{sec:construct-1}}\label{sec:appendix-seed-proofs}

\subsection{Proof of Lemma~\ref{lem:physical-leading-properties}}\label{subsec:appendix-proof-physical-leading-properties}

\begin{proof}
By \eqref{eq:physical-phase-gradient}, one has
\begin{equation*}
 (\nabla\phi_1)(t,X_0(t,y))=(\nabla_yX_0(t,y))^{-\mathsf T}e_1.
\end{equation*}
Applying \eqref{eq:physical-base-flow-jacobian} then gives that
for $0\le t\le T_0$ and $y\in\R^3$,
\begin{equation*}
\begin{aligned}
 \big|(\nabla\phi_1)(t,X_0(t,y))-e_1\big|
 &=\big|\big((\nabla_yX_0(t,y))^{-\mathsf T}-\mathbf{I}_3\big)e_1\big|\\
 &\le\big\|(\nabla_yX_0(t,y))^{-1}-\mathbf{I}_3\big\|_{L^\infty_y}\\
 &\le C\ve_1t\le C\ve_1T_0=6C L_1^{-498},
\end{aligned}
\end{equation*}
where $T_0=\f{6L_1^{-498}}{\ve_1}$ is used in the last line.
Choosing $L_1$ sufficiently large so that $6CL_1^{-498}\le\frac{1}{2}$ yields~\eqref{eq:physical-leading-phase-bounds}.

It follows from \eqref{eq:physical-base-flow-parity} that $X_0(t,-y)=-X_0(t,y)$. Hence, by~\eqref{eq:physical-phase},
\begin{equation*}
 \phi_1(t,-X_0(t,y))=\phi_1(t,X_0(t,-y))=-y_1=-\phi_1(t,X_0(t,y)),
\end{equation*}
then $\phi_1(t,\cdot)$ is odd.

The coefficients and initial data in \eqref{eq:physical-amplitude-2} are even in $y$, and zero initial data give the zero solution. Uniqueness implies that
\begin{equation*}
 \vec a_1(t,X_0(t,-y))=\vec a_1(t,X_0(t,y)),\quad
 \supp \vec a_1(t)\subset X_0(t,L_1^{-1000}\supp\chi_{\rm osc}).
\end{equation*}
Due to $\chi_{\rm osc}(x)=0$ when $|x|\ge\frac{1}{2}$, one has $|y|\le\frac{1}{2}L_1^{-1000}$ on the initial support.
Using also Lemma~\ref{lem:physical-base-flow} and the mean value theorem, one obtains
\begin{equation*}
 |X_0(t,y)|=|X_0(t,y)-X_0(t,0)|\le C|y|\le\frac{C}{2}L_1^{-1000}.
\end{equation*}
This proves~\eqref{eq:physical-leading-parity-support}.

Next, consider \eqref{eq:physical-leading-derivative-bounds}.
Denote the matrix coefficient on the right-hand side of the first line of \eqref{eq:physical-amplitude-2} by
\begin{equation*}
	\mathbf C(t,y)
	=-\big[
	\big(\mathbf I_3-2\f{\nabla\phi_1\otimes\nabla\phi_1}{|\nabla\phi_1|^2}\big)
	\nabla v_0
	\big](t,X_0(t,y)).
\end{equation*}
By the convention on tensor norms at the beginning of Section~\ref{sec:preliminaries}, the Sobolev embedding,
\eqref{eq:app-gevrey-norm}, \eqref{eq:physical-base-spatial-Gevrey-state}
and \eqref{eq:app2-gevrey-shift} give
\begin{equation*}
	\begin{aligned}
		\norm{\nabla_x^m(\nabla v_0)(t)}_{L^\infty_x}
		&\ls 3^{(m+1)/2}\norm{\nabla_x^{m+1}v_0(t)}_{H_x^5}\\
		&\ls 3^{(m+1)/2}\ve_1 r_1^{-m-1}((m+1)!)^2
		\le \ve_1 C^{m+1}(m!)^2 .
	\end{aligned}
\end{equation*}
It follows from \eqref{eq:physical-phase} and Lemma~\ref{lem:physical-base-flow-gevrey} that
\begin{equation*}
	\nabla\phi_1=(\nabla_xX_0^{-1})^{\mathsf T}e_1,\quad
	\norm{\nabla_x^m(\nabla\phi_1)(t)}_{L^\infty_x}
	\le C^{m+1}(m!)^2 .
\end{equation*}
By \eqref{eq:physical-leading-phase-bounds}, one has $|\nabla\phi_1|^2\ge\f14$.
For $z>\f18$, we have $|\p_z^m(z^{-1})|\le 8^{m+1}m!$.
Taking $A=0$ in part~\textup{(ii)} of Lemma~\ref{lem:app2-allorder-algebra}
and using the Leibniz rule and the Fa\`{a} di Bruno formula, one can show that
\begin{equation*}
	\norm{\nabla_y^m\mathbf C(t)}_{L^\infty_y}
	\le \ve_1 C^{m+1}(m!)^2,\quad 0\le t\le T_0.
\end{equation*}
Taking $0<r\le cL_1^{-1000}$ with $c>0$ sufficiently small. Write $w_m(r)=\f{r^m}{(m!)^2}$. Then
\begin{equation*}
	\sum_{m=0}^{\ell}w_m(r)\norm{\nabla_y^m\mathbf C(t)}_{L^\infty_y}
	\le C\ve_1\sum_{m=0}^{\ell}(Cr)^m
	\le 2C\ve_1 .
\end{equation*}

Set
\begin{equation*}
	S_\ell(t)=\sum_{m=0}^{\ell}w_m(r)
	\norm{\nabla_y^m[\vec a_1(t,X_0(t,\cdot))]}_{L^\infty_y}.
\end{equation*}
The quantity $S_\ell(t)$ here differs from the quantity $S_\ell(t)$ defined in Appendix~\ref{subsec:appendix-proof-physical-base-flow-gevrey}.
Integrate the first line of \eqref{eq:physical-amplitude-2} over $[0,t]$
and then differentiate with respect to $y$. Then it follows from Leibniz formula and \eqref{eq:seed-gevrey-product-weight} that
\begin{equation*}
	\begin{aligned}
		S_\ell(t)
		&\le S_\ell(0)+\int_0^t
		\sum_{m=0}^{\ell}\sum_{k=0}^m
		w_k(r)w_{m-k}(r)\|\nabla_y^k\mathbf C(\tau)\|_{L^\infty_y}
		\|\nabla_y^{m-k}[\vec a_1(\tau,X_0(\tau,\cdot))]\|_{L^\infty_y}\dd\tau\\
		&\le S_\ell(0)+\int_0^t
		\big(\sum_{k=0}^{\ell}w_k(r)\|\nabla_y^k\mathbf C(\tau)\|_{L^\infty_y}\big)
		S_\ell(\tau)\dd\tau\\
		&\le S_\ell(0)+C\ve_1\int_0^t S_\ell(\tau)\dd\tau.
	\end{aligned}
\end{equation*}
Gronwall's inequality and $X_0(0,y)=y$ yield
\begin{equation*}
	\sum_{m=0}^{\ell}\f{r^m}{(m!)^2}
	\norm{\nabla_y^m[\vec a_1(t,X_0(t,\cdot))]}_{L^\infty_y}
	\le e^{C\ve_1t}
	\sum_{m=0}^{\ell}\f{r^m}{(m!)^2}
	\norm{\nabla_y^m\vec a_1(0,\cdot)}_{L^\infty_y}.
\end{equation*}
Set $r=cL_1^{-1000}$. Using~\eqref{eq:physical-leading-initial} to estimate the right-hand side gives
\[
	\sum_{m=0}^{\ell}\frac{(cL_1^{-1000})^m}{(m!)^2}
	\|\nabla_y^m[\vec a_1(t,X_0(t,\cdot))]\|_{L^\infty_y}
	\le C\varepsilon_1L_1^{-10}.
\]
One thus concludes from $
\vec a_1(t,x)
=\bigl[\vec a_1(t,X_0(t,\cdot))\bigr]\bigl(X_0^{-1}(t,x)\bigr)
$ and part (ii) of Lemma~\ref{lem:app2-allorder-algebra} that
\begin{equation*}
 \norm{\nabla^m\vec a_1(t)}_{L^\infty(\R^3)}\le\ve_1 L_1^{C(m+1)}(m!)^2.
\end{equation*}
The amplitude equation~\eqref{eq:physical-amplitude} yields
\begin{equation*}
 \p_t\vec a_1=-v_0\cdot\nabla\vec a_1
 +
 \mathbf C(t,X_0^{-1}(t,x))\,\vec a_1 .
\end{equation*}
Each term on the right-hand side contains $v_0$ or $\mathbf C$, so the bound on $\p_t\vec a_1$ has a factor of $\ve_1^2$.
Fix $b$ and take $C_b$ sufficiently large. Proceeding recursively with \eqref{eq:physical-phase-gradient}, the amplitude equation \eqref{eq:physical-amplitude} and \eqref{eq:physical-base-spatial-Gevrey}, and then applying~\eqref{eq:app2-gevrey-shift}, one obtains
\begin{equation}\label{gm-c1}
 \|\nabla^m\p_t^\ell\nabla\phi_1\|_{L^\infty_{t,x}}
 \le \ve_1^{\min(1,\ell)}C_b^{m+1}(m!)^2,\quad
\|\nabla^m\p_t^\ell\vec a_1\|_{L^\infty_{t,x}}
 \le\ve_1^{1+\min(1,\ell)}L_1^{C_b(m+1)}(m!)^2.
\end{equation}
In view of~\eqref{eq:physical-periodic-profile} and $\nu_1=L_1^{-1010}$, one has
\begin{equation}\label{gm-c2}
\|\p_\theta^k f_{\nu_1}\|_{L^2(\T)\cap L^\infty(\T)}
 \le L_1^{C(k+1)}(k!)^2.
\end{equation}
By~\eqref{eq:physical-leading-parity-support}, all derivatives of $\vec a_1$ are supported in $B(0,CL_1^{-1000})$. Hence
\begin{equation}\label{gm-c3}
 \|\nabla_x^\alpha\p_t^\ell\vec a_1(t)\|_{L^2(\R^3)}
 \ls L_1^{-1500}\|\nabla_x^\alpha\p_t^\ell\vec a_1(t)\|_{L^\infty(\R^3)}.
\end{equation}
For $|\alpha|+k=m$, combining \eqref{gm-c1}--\eqref{gm-c3} and using $(|\alpha|!\,k!)^2\le(m!)^2$
give~\eqref{eq:physical-leading-derivative-bounds}.
\end{proof}

\subsection{Proof of Lemma~\ref{lem:seed-profile-derivatives}}\label{subsec:appendix-proof-seed-profile-derivatives}
\begin{proof}
	\textbf{(1) Prove the estimate \eqref{eq:seed-profile-derivative-grades}.}
	Fix $N_1$ and $b$. It follows from \eqref{eq:physical-seed-time} and
	\eqref{eq:physical-seed-parameter-choice-scales} that $T_1=T_0$ and $\ve_1T_1=6L_1^{-498}$.
	
	For $f$ with zero angular average, the Fourier expansion and the definition of $\p_\theta^{-1}$ below \eqref{eq:physical-periodic-profile} show that $\p_\theta^{-1}$ commutes with $\p_t,\nabla_x,\p_\theta$ and that
	\begin{equation*}
		\widehat{\p_\theta^{-1}f}(k)=\f{\widehat f(k)}{\ii k}\quad(k\ne0),\quad
		\widehat{\p_\theta^{-1}f}(0)=0,\quad
		\norm{\p_\theta^{-1}f}_{L^p(\T)}\le 4\pi\norm{f}_{L^p(\T)}
		\quad(p=2,\infty),
	\end{equation*}
	The third inequality also uses Parseval's identity. By the first line of \eqref{eq:physical-leading-derivative-bounds}, one has
	\begin{equation*}
		\|\nabla_x^\alpha\p_t^\ell\nabla\phi_1\|_{L^\infty_{t,x}}
		\le \ve_1^{\min(1,\ell)} C_{N_1,b}^{|\alpha|+1}(|\alpha|!)^2,
		\quad 0\le\ell\le b+N_1.
	\end{equation*}
	Lower bounds for $1-2h_0$ and $|\nabla\phi_1|^2$ are given in
	\eqref{eq:physical-base-state} and \eqref{eq:physical-leading-phase-bounds}, respectively.
	Take $\mathfrak g=1-2h_0$ or $\mathfrak g=|\nabla\phi_1|^2$. Differentiating both sides of $\mathfrak g\mathfrak g^{-1}=1$ gives
	\begin{equation*}
		\p_t^\ell \mathfrak g^{-1}
		=-\mathfrak g^{-1}\sum_{j=1}^\ell\binom{\ell}{j}
		(\p_t^j \mathfrak g)(\p_t^{\ell-j}\mathfrak g^{-1}),\quad \ell\ge1.
	\end{equation*}
	Computing $\nabla^{\alpha}(\mathfrak g^{-1})$ and then using this identity recursively for the time derivatives, one obtains
	\begin{equation*}
		\|\nabla_x^\beta\p_t^r(\mathfrak g^{-1})\|_{L^\infty_{t,x}}
		\le \ve_1^{\min(1,r)} C^{|\beta|+1}(|\beta|!)^2,
		\quad 0\le r\le b+N_1.
	\end{equation*}
	Thus, for $0\le\ell\le b+N_1$, one has
	\begin{equation}\label{eq:seed-phase-coefficient-derivatives}
		\begin{aligned}
			&\|\nabla_x^\alpha\p_t^\ell
				\big(\f{\nabla\phi_1}{|\nabla\phi_1|^2}\big)\|_{L^\infty_{t,x}}
			+\|\nabla_x^\alpha\p_t^\ell
				\big(\f{\nabla\phi_1}{(1-2h_0)|\nabla\phi_1|^2}\big)\|_{L^\infty_{t,x}}\\
			&\le \;\ve_1^{\min(1,\ell)}3^\ell C^{|\alpha|+1}
			\sum_{i+j+k=|\alpha|}
			\f{|\alpha|!}{i!j!k!}(i!j!k!)^2\\
			&\le \;\ve_1^{\min(1,\ell)}3^\ell C^{|\alpha|+1}
			(|\alpha|+1)^2(|\alpha|!)^2\\
			&\le \;\ve_1^{\min(1,\ell)}C_{N_1,b}^{|\alpha|+1}(|\alpha|!)^2.
		\end{aligned}
	\end{equation}
	
	By \eqref{eq:physical-first-profile-decomposition}, the field $P_{n,1}=(\mathbf{I}_4-\Pi_1)(V_{n,1}-\overline{V_{n,1}})$
	 has a zero angular average. Proceeding by induction on $n$ to prove simultaneously the estimate \eqref{eq:seed-profile-derivative-grades} for $V_{n,1}$ and the following two estimates for $P_{n,1}$, we arrive at
	\begin{equation*}
		\begin{gathered}
			\|\nabla_x^\alpha\p_\theta^k\p_t^\ell(P_{n,1})_v\|
			_{L^\infty_t(L^2_{x,\theta}\cap L^\infty_{x,\theta})}
			\le \ve_1^{1+\min(1,\ell)}L_1^{C_{N_1,b}(m+1)}(m!)^2,\\
			\|\nabla_x^\alpha\p_\theta^k\p_t^\ell(P_{n,1})_h\|
			_{L^\infty_t(L^2_{x,\theta}\cap L^\infty_{x,\theta})}
			\le \ve_1^2L_1^{C_{N_1,b}(m+1)}(m!)^2,\\
			2\le n\le N_1,\quad m=|\alpha|+k,\quad 0\le\ell\le b+N_1-n.
		\end{gathered}
	\end{equation*}

	First estimate $V_{1,1}$. In view of \eqref{eq:approx-1} and $T_1=T_0$,
	the second line of \eqref{eq:physical-leading-derivative-bounds} gives
	\begin{equation*}
		\begin{aligned}
			&\max_{|\alpha|+k=m}\sup_{0\le t\le T_1}
			\|\nabla_x^\alpha\p_\theta^k\p_t^\ell u_{1,1}(t)\|
			_{L^2(\R^3\times\T)\cap L^\infty(\R^3\times\T)}\\
			&={}\max_{|\alpha|+k=m}\sup_{0\le t\le T_0}
			\|\nabla_x^\alpha\p_\theta^k\p_t^\ell(\vec a_1f_{\nu_1})(t)\|
			_{L^2(\R^3\times\T)\cap L^\infty(\R^3\times\T)}\\
			&\le{}\ve_1^{1+\min(1,\ell)}L_1^{C_{b+N_1-1}(m+1)}(m!)^2\\
			&\le{}\ve_1^{1+\min(1,\ell)}L_1^{C_{N_1,b}(m+1)}(m!)^2,
			\quad C_{N_1,b}\ge C_{b+N_1-1}.
		\end{aligned}
	\end{equation*}
	Moreover, \eqref{eq:approx-1} implies that $\sigma_{1,1}=0$.
	Thus $V_{1,1}$ satisfies \eqref{eq:seed-profile-derivative-grades} for $0\le\ell\le b+N_1-1$.

	Next, we estimate $P_{2,1}$. In light of \eqref{eq:approx-1}, substituting $\p_\theta^{-1}u_{1,1}=\vec a_1\p_\theta^{-1}f_{\nu_1}$ into \eqref{eq:physical-second-profile} yields
	\begin{equation*}
		\begin{aligned}
			(P_{2,1})_v
			&=-\f{\nabla\phi_1}{|\nabla\phi_1|^2}\Div\p_\theta^{-1}u_{1,1}
			-\f{\nabla\phi_1}{(1-2h_0)|\nabla\phi_1|^2}
			\big(\nabla h_0\cdot\p_\theta^{-1}u_{1,1}\big),\\
			(P_{2,1})_h
			&=-2\f{\nabla\phi_1}{|\nabla\phi_1|^2}\cdot
			\big((\nabla v_0)\p_\theta^{-1}u_{1,1}\big).
		\end{aligned}
	\end{equation*}
	Taking $m=|\alpha|+k$ and $p=2,\infty$. It follows from \eqref{eq:physical-base-spatial-Gevrey}, the second line of \eqref{eq:physical-leading-derivative-bounds}, \eqref{eq:seed-phase-coefficient-derivatives} and \eqref{eq:app2-gevrey-shift} that for $0\le t\le T_1$,
	\begin{equation}\label{eq:seed-profile-acoustic-second-bounds}
		\begin{aligned}
			\|\nabla_x^\alpha\p_\theta^k\p_t^\ell(P_{2,1})_v\|_{L^p_{x,\theta}}
			&\le \big(\sum_{a=0}^\ell\binom{\ell}{a}
			\ve_1^{\min(1,a)}\ve_1^{1+\min(1,\ell-a)}+\ve_1^3\big)
			L_1^{C_{N_1,b}(m+1)}(m!)^2\\
			&\le \ve_1^{1+\min(1,\ell)}L_1^{C_{N_1,b}(m+1)}(m!)^2,\\
			\|\nabla_x^\alpha\p_\theta^k\p_t^\ell(P_{2,1})_h\|_{L^p_{x,\theta}}
			&\le \ve_1\cdot\ve_1 L_1^{C_{N_1,b}(m+1)}(m!)^2,\quad 0\le\ell\le b+N_1-2.
		\end{aligned}
	\end{equation}
	This proves both estimates for $P_{2,1}$. Suppose that $2\le n<N_1$, that \eqref{eq:seed-profile-derivative-grades} holds for $r<n$ and that $P_{n,1}$ satisfies both estimates in \eqref{eq:seed-profile-acoustic-second-bounds} for $0\le\ell\le b+N_1-n$.
	
	One infers from \eqref{eq:physical-bilinear}, \eqref{eq:physical-leading-orthogonality}, \eqref{eq:physical-fast-bilinear} and \eqref{eq:physical-first-profile-source} that the source term in \eqref{eq:physical-first-profile-recursion} satisfies
	\begin{equation*}
		\begin{aligned}
			S_{n,1}&=F_{n,1}+\cB_{\nabla\phi_1}(P_{n,1},\p_\theta V_{1,1}),\quad
			(S_{n,1}-F_{n,1})_h=-2(P_{n,1})_h(\vec a_1\cdot\nabla\phi_1)f'_{\nu_1}=0,\\
			(S_{n,1})_h&=\sum_{\substack{r+q=n\\r,q\ge1}}
			\big(u_{r,1}\cdot\nabla\sigma_{q,1}-2\sigma_{r,1}\Div u_{q,1}\big)
			+\sum_{\substack{r+q=n+1\\r,q\ge2}}
			\big((u_{r,1}\cdot\nabla\phi_1)\p_\theta\sigma_{q,1}
			-2\sigma_{r,1}\nabla\phi_1\cdot\p_\theta u_{q,1}\big).
		\end{aligned}
	\end{equation*}
	Taking the $L^\infty$ norm of the enthalpy and the $L^p$ norm of the velocity. Then combining the induction hypothesis for \eqref{eq:seed-profile-derivative-grades} with \eqref{eq:seed-profile-acoustic-second-bounds}, \eqref{eq:seed-gevrey-product-weight}, \eqref{eq:physical-leading-derivative-bounds} and \eqref{eq:app2-gevrey-shift} yields
	\begin{equation}\label{eq:seed-profile-source-mixed-bounds}
		\begin{aligned}
			\|\nabla_x^\alpha\p_\theta^k\p_t^\ell(S_{n,1})_v\|_{L^p_{x,\theta}}
			&\ls_{N_1,b}\sum_{a+c+d=\ell}\ve_1^{2+\min(1,a)+\min(1,c)+\min(1,d)}
			L_1^{C_{N_1,b}(m+1)}(m!)^2\\
			&\le \ve_1^{2+\min(1,\ell)}L_1^{C_{N_1,b}(m+1)}(m!)^2,\\
			\|\nabla_x^\alpha\p_\theta^k\p_t^\ell(S_{n,1})_h\|_{L^p_{x,\theta}}
			&\le\ve_1\cdot\ve_1^2 L_1^{C_{N_1,b}(m+1)}(m!)^2,\quad 0\le\ell\le b+N_1-n.
		\end{aligned}
	\end{equation}
	Take the angular average of \eqref{eq:physical-first-profile-recursion}. Choosing $r_{\rm ini}=L_1^{-C_{N_1,b}}$ sufficiently small, one obtains from \eqref{eq:app-gevrey-norm}, \eqref{eq:app2-gevrey-shift} and \eqref{eq:seed-profile-source-mixed-bounds} that
	\begin{equation}\label{eq:seed-profile-mean-source-bounds}
		\begin{aligned}
			\cL_0\overline{V_{n,1}}&=-\overline{S_{n,1}},\quad \overline{V_{n,1}}(0)=0,\\
			\|\p_t^\ell\overline{S_{n,1}}\|_{\mathfrak G_{r_{\rm ini}}}
			&\le C\sum_{j\ge0}\f{r_{\rm ini}^j}{(j!)^2}
			\|\nabla_x^j\p_t^\ell S_{n,1}\|_{L^2_\theta H^5_x}
			\ls\ve_1^{2+\min(1,\ell)}L_1^{C_{N_1,b}}\sum_{j\ge0}2^{-j}.
		\end{aligned}
	\end{equation}
	Lemma~\ref{lem:app2-linear-hyperbolic} gives $\overline{V_{n,1}}\in C_tH_x^j$ and $\p_t\overline{V_{n,1}}\in L_t^1H_x^j$ ($j\ge0$). The coefficients are the same as in \eqref{eq:appendix-base-gevrey-time-equation}. One therefore obtains that
from \eqref{eq:seed-gevrey-right-multiplier} and \eqref{gm-20}--\eqref{eq:seed-linear-gevrey-energy},
	\begin{equation}\label{eq:seed-profile-mean-zeroth-bound}
		\begin{aligned}
			M&=C\ve_1,\quad r=r_{\rm ini}e^{-CMT_1}\ge\tfrac12 r_{\rm ini},\quad \ve_1T_1=6L_1^{-498},\\
			\norm{\overline{V_{n,1}}(t)}_{\mathfrak G_r}
			&\ls\int_0^t\norm{\mathbf A_0\overline{S_{n,1}}(s)}_{\mathfrak G_{r_{\rm ini}}}\dd s
			\ls T_1\ve_1^2 L_1^{C_{N_1,b}}\le\ve_1 L_1^{C_{N_1,b}} .
		\end{aligned}
	\end{equation}
	The equation in \eqref{eq:seed-profile-mean-source-bounds} implies $(\p_t\overline{V_{n,1}})(0)=-\overline{S_{n,1}}(0)$. Differentiating the equation and using \eqref{eq:physical-base-spatial-Gevrey-time}, \eqref{eq:physical-first-linearization}, \eqref{eq:appendix-base-gevrey-radius} and \eqref{eq:seed-linear-gevrey-energy} yield
	\begin{equation}\label{eq:seed-profile-mean-first-time-bound}
		\begin{aligned}
			\cL_0\p_t\overline{V_{n,1}}
			&=-\p_t\overline{S_{n,1}}-\sum_{i=1}^3(\p_t\widetilde{\mathbf A}_i)\p_i\overline{V_{n,1}}
			-\cB(\overline{V_{n,1}},\p_t(v_0,h_0)),\\
			\norm{\cL_0\p_t\overline{V_{n,1}}}_{\mathfrak G_{\frac r2}}
			&\ls \norm{\p_t\overline{S_{n,1}}}_{\mathfrak G_{r_{\rm ini}}}
			+\ve_1^2(1+r^{-1})\norm{\overline{V_{n,1}}}_{\mathfrak G_r}
			\ls\ve_1^3 L_1^{C_{N_1,b}},\\
			\norm{\p_t\overline{V_{n,1}}(t)}_{\mathfrak G_{\frac r4}}
			&\ls\norm{\overline{S_{n,1}}(0)}_{\mathfrak G_{\frac r2}}
			+\int_0^t\norm{\cL_0\p_t\overline{V_{n,1}}(s)}_{\mathfrak G_{\frac r2}}\dd s\\
			&\ls(\ve_1^2+T_1\ve_1^3)L_1^{C_{N_1,b}}\ls\ve_1^2 L_1^{C_{N_1,b}} .
		\end{aligned}
	\end{equation}
	For $2\le\ell\le b+N_1-n$, differentiate \eqref{eq:seed-profile-mean-source-bounds}. Then by \eqref{eq:physical-base-spatial-Gevrey-time}, \eqref{eq:appendix-base-gevrey-radius} and \eqref{eq:seed-profile-mean-first-time-bound}, induction on $\ell$ gives
	\begin{equation}\label{eq:seed-profile-mean-higher-time-bound}
		\begin{gathered}
			\p_t^\ell\overline{V_{n,1}}
			=-\sum_{i=1}^3\sum_{a=0}^{\ell-1}\binom{\ell-1}{a}
			(\p_t^a\widetilde{\mathbf A}_i)\p_i\p_t^{\ell-1-a}\overline{V_{n,1}}
			-\p_t^{\ell-1}\big(\cB(\overline{V_{n,1}},(v_0,h_0))+\overline{S_{n,1}}\big),\\
			\begin{aligned}
				\|\p_t^\ell\overline{V_{n,1}}\|_{\mathfrak G_{2^{-\ell-1}r}}
				&\ls L_1^{C_{N_1,b}}\big(\ve_1^2\|\overline{V_{n,1}}\|_{\mathfrak G_r}
				+\sum_{j=1}^{\ell-1}\|\p_t^j\overline{V_{n,1}}\|_{\mathfrak G_{2^{-j-1}r}}
				+\norm{\p_t^{\ell-1}\overline{S_{n,1}}}_{\mathfrak G_{r_{\rm ini}}}\big)\\
				&\ls\ve_1^2 L_1^{C_{N_1,b}}.
			\end{aligned}
		\end{gathered}
	\end{equation}
	Taking $\tilde r=2^{-(b+N_1+2)}r$. It follows from the velocity equation in \eqref{eq:seed-profile-mean-source-bounds}, \eqref{eq:appendix-base-gevrey-radius} and \eqref{eq:seed-profile-mean-zeroth-bound}--\eqref{eq:seed-profile-mean-first-time-bound} that
	\begin{equation*}
		\begin{aligned}
			\nabla\overline{\sigma_{n,1}}
			&=-\p_t\overline{u_{n,1}}-v_0\cdot\nabla\overline{u_{n,1}}
			-(\nabla v_0)\overline{u_{n,1}}-(\overline{S_{n,1}})_v,\\
			\norm{\nabla\overline{\sigma_{n,1}}}_{\mathfrak G_{\tilde r}}
			&\ls\norm{\p_t\overline{V_{n,1}}}_{\mathfrak G_{\frac r4}}
			+\ve_1(1+r^{-1})\norm{\overline{V_{n,1}}}_{\mathfrak G_r}
			+\norm{\overline{S_{n,1}}}_{\mathfrak G_{r_{\rm ini}}}
			\ls\ve_1^2L_1^{C_{N_1,b}},\\
			\norm{\overline{\sigma_{n,1}}}_{L^\infty_x}
			&\ls\norm{\nabla\overline{\sigma_{n,1}}}_{L^2_x}^{1/2}
			\norm{\nabla^2\overline{\sigma_{n,1}}}_{L^2_x}^{1/2}
			\ls\ve_1^2L_1^{C_{N_1,b}},
		\end{aligned}
	\end{equation*}
	where the Gagliardo--Nirenberg inequality is used in the last line. One thus sees from \eqref{eq:app-gevrey-norm} and \eqref{eq:seed-profile-mean-zeroth-bound}--\eqref{eq:seed-profile-mean-higher-time-bound} that the average $\overline{V_{n,1}}$ satisfies \eqref{eq:seed-profile-derivative-grades}.
	
	Next, we estimate $K_{n,1}=(k_{n,1},0)$. For the source term in \eqref{gm-2}, the identities \eqref{eq:physical-first-linearization} and \eqref{eq:physical-linear-operators} and the definition of $H_{n,1}$ preceding \eqref{gm-13} give
	\begin{equation*}
		\begin{aligned}
			f_{n,1}&=-\big(\Pi_1(H_{n,1}-\overline{H_{n,1}})\big)_v,\\
			(H_{n,1})_v
			&=D_0(P_{n,1})_v+(\nabla v_0)(P_{n,1})_v
			+\nabla(P_{n,1})_h+(S_{n,1})_v+(\overline{u_{n,1}}\cdot\nabla\phi_1)\p_\theta u_{1,1}.
		\end{aligned}
	\end{equation*}
	Using \eqref{eq:seed-phase-coefficient-derivatives}--\eqref{eq:seed-profile-source-mixed-bounds} and the estimate \eqref{eq:seed-profile-derivative-grades} for the average to bound $f_{n,1}$. Then by means of \eqref{eq:physical-base-flow-jacobian}, \eqref{eq:physical-base-flow-gevrey} and \eqref{eq:app2-allorder-algebra}, one obtains that for $0\le\ell\le b+N_1-n-1$,
	\begin{equation}\label{eq:seed-profile-transport-forcing}
		\begin{gathered}
			\|\nabla_x^\alpha\p_\theta^k\p_t^\ell f_{n,1}\|_{L^p_{x,\theta}}
			\ls_{N_1,b}\big(\ve_1^{1+\min(1,\ell+1)}+\ve_1\cdot\ve_1+\ve_1^2\big)L_1^{C_{N_1,b}(m+1)}(m!)^2
			\le\ve_1^2 L_1^{C_{N_1,b}(m+1)}(m!)^2,\\
			x=X_0(t,y),\quad \dd y=|\det\nabla X_0^{-1}(t,x)|\,\dd x\ls\dd x,\\
			\|\nabla_y^\alpha\p_\theta^k[(\p_t^\ell f_{n,1})(t,X_0(t,y),\theta)]\|_{L^p_{y,\theta}}
			\le\ve_1^2 L_1^{C_{N_1,b}(m+1)}(m!)^2 .
		\end{gathered}
	\end{equation}
	Let $\mathbf C$ be the matrix coefficient in the first line of \eqref{eq:physical-amplitude-2}. Choose $r=L_1^{-C_{N_1,b}}$ sufficiently small. Using \eqref{gm-c1}, \eqref{eq:seed-gevrey-product-weight} and \eqref{eq:seed-profile-transport-forcing}, one applies Gronwall's inequality along $X_0$ to \eqref{gm-2} to obtain
	\begin{equation*}
		\begin{aligned}
			&\sum_{j\ge0}\f{r^j}{(j!)^2}\norm{\nabla_y^j\mathbf C}_{L^\infty_y}
			\le C\ve_1\sum_{j\ge0}(Cr)^j\ls\ve_1,\\
			&\f{r^m}{(m!)^2}\|\nabla_y^\alpha\p_\theta^k[k_{n,1}(t,X_0(t,y),\theta)]\|_{L^p_{y,\theta}}\\
			&\le{}\int_0^t e^{C\ve_1(t-s)}
			\sum_{|\beta|+q\le m}\f{r^{|\beta|+q}}{((|\beta|+q)!)^2}
			\|\nabla_y^\beta\p_\theta^q[f_{n,1}(s,X_0(s,y),\theta)]\|_{L^p_{y,\theta}}\dd s\\
			&\ls{}T_1\ve_1^2 L_1^{C_{N_1,b}}\le\ve_1 L_1^{C_{N_1,b}}.
		\end{aligned}
	\end{equation*}
	Composing with $X_0^{-1}$ and using \eqref{eq:physical-base-flow-gevrey} and \eqref{eq:app2-allorder-algebra} yield
	\begin{equation*}
		\|\nabla_x^\alpha\p_\theta^k k_{n,1}\|_{L^p_{x,\theta}}
		\le\ve_1 L_1^{C_{N_1,b}(m+1)}(m!)^2.
	\end{equation*}
	For $1\le\ell\le b+N_1-n$, induction based on \eqref{eq:physical-base-spatial-Gevrey}, \eqref{gm-2}, \eqref{eq:app2-gevrey-shift} and \eqref{eq:seed-profile-transport-forcing} gives
	\begin{equation*}
		\begin{aligned}
			\p_t^\ell k_{n,1}
			&=\p_t^{\ell-1}\big(-v_0\cdot\nabla k_{n,1}
			+\mathbf C(t,X_0^{-1}(t,x))k_{n,1}+f_{n,1}\big),\\
			\|\nabla_x^\alpha\p_\theta^k\p_t^\ell k_{n,1}\|_{L^p_{x,\theta}}
			&\ls_{N_1,b}\big(\ve_1\sum_{a=0}^{\ell-1}\binom{\ell-1}{a}
			\ve_1^{1+\min(1,a)}+\ve_1^2\big)L_1^{C_{N_1,b}(m+1)}(m!)^2\\
			&\le\ve_1^2L_1^{C_{N_1,b}(m+1)}(m!)^2.
		\end{aligned}
	\end{equation*}
	Thus $K_{n,1}=(k_{n,1},0)$ satisfies \eqref{eq:seed-profile-derivative-grades}. Adding the three parts according to \eqref{eq:physical-first-profile-decomposition} yields \eqref{eq:seed-profile-derivative-grades} at order $n$.
	
	In \eqref{eq:physical-first-profile-recursion}, set $Q=\cL_0V_{n,1}+S_{n,1}+\cB_{\nabla\phi_1}(\overline{V_{n,1}},\p_\theta V_{1,1})$. By \eqref{eq:physical-first-linearization}, \eqref{eq:physical-fast-bilinear} and \eqref{eq:physical-leading-orthogonality}, one has
	\begin{equation}\label{eq:seed-profile-next-acoustic-source}
		\begin{aligned}
			Q_v&=D_0u_{n,1}+(\nabla v_0)u_{n,1}+\nabla\sigma_{n,1}
			+(S_{n,1})_v+(\overline{u_{n,1}}\cdot\nabla\phi_1)\p_\theta u_{1,1},\\
			Q_h&=(1-2h_0)\Div u_{n,1}+D_0\sigma_{n,1}
			+u_{n,1}\cdot\nabla h_0-2\sigma_{n,1}\Div v_0+(S_{n,1})_h .
		\end{aligned}
	\end{equation}
	For $0\le\ell\le b+N_1-n-1$, using \eqref{eq:physical-base-spatial-Gevrey}, \eqref{eq:seed-profile-source-mixed-bounds} and the estimate \eqref{eq:seed-profile-derivative-grades} at order $n$ in \eqref{eq:seed-profile-next-acoustic-source} gives
	\begin{equation*}
		\begin{aligned}
			&\|\nabla_x^\alpha\p_\theta^k\p_t^\ell Q_v\|_{L^p_{x,\theta}}
			+\|\nabla_x^\alpha\p_\theta^k\p_t^\ell[Q_h-(1-2h_0)\Div u_{n,1}]\|_{L^p_{x,\theta}}
			\ls(\ve_1^2+\ve_1\cdot\ve_1)L_1^{C_{N_1,b}(m+1)}(m!)^2,\\
			&\|\nabla_x^\alpha\p_\theta^k\p_t^\ell Q_h\|_{L^p_{x,\theta}}\ls \big(\ve_1^2
+\ve_1^{1+\min(1,\ell)}\big)L_1^{C_{N_1,b}(m+1)}(m!)^2.
		\end{aligned}
	\end{equation*}
	It follows from \eqref{eq:seed-profile-mean-source-bounds} and \eqref{gm-13} that $\overline Q=0$ and $\Pi_1Q=0$. Using \eqref{eq:seed-phase-coefficient-derivatives} in \eqref{eq:physical-acoustic-inverse} and \eqref{eq:physical-first-profile-recursion} and differentiating the products as in \eqref{eq:seed-profile-acoustic-second-bounds}, one obtains
	\begin{equation}\label{eq:seed-profile-next-acoustic-bounds}
		\begin{gathered}
			(P_{n+1,1})_v=-\f{\nabla\phi_1}{(1-2h_0)|\nabla\phi_1|^2}\p_\theta^{-1}Q_h,\quad
			(P_{n+1,1})_h=-\f{\nabla\phi_1\cdot\p_\theta^{-1}Q_v}{|\nabla\phi_1|^2},\\
			\begin{aligned}
				\|\nabla_x^\alpha\p_\theta^k\p_t^\ell(P_{n+1,1})_v\|_{L^p_{x,\theta}}
				&\le \ve_1^{1+\min(1,\ell)}L_1^{C_{N_1,b}(m+1)}(m!)^2,\\
				\|\nabla_x^\alpha\p_\theta^k\p_t^\ell(P_{n+1,1})_h\|_{L^p_{x,\theta}}
				&\le\ve_1^2 L_1^{C_{N_1,b}(m+1)}(m!)^2 .
			\end{aligned}
		\end{gathered}
	\end{equation}
	This completes the induction. Due to $V_{N_1,1}=P_{N_1,1}$ as stated before \eqref{eq:approx-1}, the estimate \eqref{eq:seed-profile-derivative-grades} holds for $1\le n\le N_1$.

\vskip 0.1 true cm
	
	\textbf{(2) Prove the estimate \eqref{eq:seed-zero-mean-enthalpy}.}

\vskip 0.1 true cm
	By \eqref{eq:approx-1}, one has $\sigma_{1,1}=0$. For $n\ge2$, taking $b=m=\ell=0$ in \eqref{eq:seed-profile-acoustic-second-bounds} and \eqref{eq:seed-profile-next-acoustic-bounds}. The decomposition \eqref{eq:physical-first-profile-decomposition} now gives \eqref{eq:seed-zero-mean-enthalpy}, namely,
	\begin{equation*}
		\begin{aligned}
			\sup_{0\le t\le T_1}\norm{\sigma_{n,1}(t)-\overline{\sigma_{n,1}}(t)}_{L^2_{x,\theta}}
			&=\sup_{0\le t\le T_1}\norm{(P_{n,1})_h(t)}_{L^2_{x,\theta}}
			\le\ve_1^2L_1^{C_{N_1,0}} .
		\end{aligned}
	\end{equation*}

\vskip 0.1 true cm
	
	\textbf{(3) Prove the support property \eqref{eq:seed-profile-supports}.}

\vskip 0.1 true cm
	In view of \eqref{eq:physical-leading-parity-support}, \eqref{eq:approx-1}, \eqref{eq:physical-second-profile} and also \eqref{eq:physical-base-state} and \eqref{gm-b1}, one has that
	\begin{equation*}
		\begin{aligned}
			\supp_x V_{1,1}(t)\cup\supp_x P_{2,1}(t)&\subset B(0,CL_1^{-1000})\subset B(0,1),\\
			|v_0\cdot\omega|+\sqrt{1-2h_0}&\le\tfrac32\sqrt{\tfrac32}<4,\quad |\omega|=1 .
		\end{aligned}
	\end{equation*}
	Suppose that $V_{r,1}$ ($r<n$) and $P_{n,1}$ vanish for $|x|>1+4t$. Fix such a point $(t,x)$. For $0\le s\le t$, it follows from \eqref{eq:physical-first-profile-source} that
	\begin{equation*}
		|X_0(s,X_0^{-1}(t,x))-x|\le4(t-s),\quad |z-x|\le4(t-s)\ \Longrightarrow\
		|z|>1+4s,\quad S_{n,1}(s,z)=0 .
	\end{equation*}
	Applying \eqref{eq:app2-hyperbolic-cone}, \eqref{eq:seed-profile-mean-source-bounds} and \eqref{gm-2}, followed by \eqref{eq:seed-profile-next-acoustic-source}--\eqref{eq:seed-profile-next-acoustic-bounds}, one obtains successively for $|x|>1+4t$
	\begin{equation*}
		\overline{V_{n,1}}=0,\quad f_{n,1}=0,\quad k_{n,1}=0,\quad V_{n,1}=0,\quad Q=0,\quad \p_\theta^{-1}Q=0,\quad P_{n+1,1}=0.
	\end{equation*}
	Combining this with $V_{N_1,1}=P_{N_1,1}$ and $\{|x|\le1+4t\}\subset B(0,C(1+T_1))$ yields \eqref{eq:seed-profile-supports}.
\end{proof}

\subsection{Proof of Lemma~\ref{lem:physical-profiles}}\label{subsec:appendix-proof-physical-profiles}

\begin{proof}
Define
\begin{equation*}
 (\mathscr R V)(t,x,\theta)=(-V_v(t,-x,-\theta),V_h(t,-x,-\theta)).
\end{equation*}

In view of the parity properties \eqref{eq:physical-base-parity-support-parity} and \eqref{eq:physical-leading-parity-support}, substitution into~\eqref{eq:physical-fast-bilinear}--\eqref{eq:physical-acoustic-inverse} gives
\begin{equation*}
 \begin{gathered}
 \mathscr R\cL_0=\cL_0\mathscr R,\quad
 \mathscr R\Pi_1=\Pi_1\mathscr R,\quad
 \overline{\mathscr R V}=\mathscr R\overline V,\quad
 \mathscr R\p_\theta^{-1}=-\p_\theta^{-1}\mathscr R,\\
 \mathscr R\big(\cA_1^{-1}(\mathbf{I}_4-\Pi_1)\big)
       =-\cA_1^{-1}(\mathbf{I}_4-\Pi_1)\mathscr R,\quad
 \mathscr R\cB(V,W)=\cB(\mathscr RV,\mathscr RW),\\
 \mathscr R\cB_{\nabla\phi_1}(V,\p_\theta W)
       =\cB_{\nabla\phi_1}(\mathscr RV,\p_\theta\mathscr RW).
 \end{gathered}
\end{equation*}
The definition of $V_{1,1}$ and~\eqref{eq:physical-second-profile} imply that $\mathscr R V_{1,1}=V_{1,1}$ and $\mathscr R P_{2,1}=P_{2,1}$.
Proceeding by induction on $n$ and using~\eqref{gm-c4} and uniqueness of the solution of~\eqref{gm-2} with zero initial data, one obtains
\begin{equation*}
 \mathscr R\overline V_{n,1}=\overline V_{n,1},\quad \mathscr R K_{n,1}=K_{n,1}.
\end{equation*}
In the formula for $P_{n+1,1}$, the operator $\mathscr R$ anticommutes with both $\p_\theta^{-1}$ and $\cA_1^{-1}(\mathbf{I}_4-\Pi_1)$, so $\mathscr R P_{n+1,1}=P_{n+1,1}$. It follows from~\eqref{eq:physical-first-profile-decomposition} that
\begin{equation*}
 \mathscr R V_{n,1}=V_{n,1}\quad(1\le n\le N_1),\quad
 (v_1^a(t,-x),h_1^a(t,-x))=(-v_1^a(t,x),h_1^a(t,x)).
\end{equation*}
	Due to $\overline{\sigma_{n,1}}(0)=0\ (2\le n\le N_1)$, Lemmas~\ref{lem:seed-profile-derivatives} and~\ref{lem:app2-phase-graph} give
	\begin{align*}
		\norm{v_1^a(0)-v_0(0)}_{H^s_x}
		&=\|\sum_{n=1}^{N_1}\lambda_1^{-n}
			u_{n,1}(0,x,\lambda_1x_1)\|_{H^s_x}\\
		&\ls_s\sum_{n=1}^{N_1}\lambda_1^{-n}
		\|u_{n,1}(0,x,\lambda_1x_1)\|_{L^2_x}^{1-s/(\lfloor s\rfloor+1)}
		\norm{u_{n,1}(0,x,\lambda_1x_1)}_{H^{\lfloor s\rfloor+1}_x}^{s/(\lfloor s\rfloor+1)}\\
		&\ls_s\sum_{n=1}^{N_1}\lambda_1^{s-n}
		\sum_{|\alpha|+k\le \lfloor s\rfloor+2}
		\norm{\nabla_x^\alpha\p_\theta^k u_{n,1}(0)}_{L^2_{x,\theta}}\\
		&\ls\ve_1 L_1^{C_{N_1,s}}\sum_{n=1}^{N_1}\lambda_1^{s-n}
		=\ve_1 L_1^{C_{N_1,s}}\lambda_1^{s-1}
		\sum_{\ell=0}^{N_1-1}\lambda_1^{-\ell}\\
		&\ls\ve_1 L_1^{C_{N_1,s}}\lambda_1^{s-1}
	\end{align*}
	and
	\begin{align*}
		\norm{h_1^a(0)}_{H^s_x}
		&=\|\sum_{n=2}^{N_1}\lambda_1^{-n}
			\sigma_{n,1}(0,x,\lambda_1x_1)\|_{H^s_x}\\
		&\ls_s\sum_{n=2}^{N_1}\lambda_1^{-n}
		\norm{\sigma_{n,1}(0,x,\lambda_1x_1)}_{L^2_x}^{1-s/(\lfloor s\rfloor+1)}
		\norm{\sigma_{n,1}(0,x,\lambda_1x_1)}_{H^{\lfloor s\rfloor+1}_x}^{s/(\lfloor s\rfloor+1)}\\
		&\ls_s\sum_{n=2}^{N_1}\lambda_1^{s-n}
		\big(
		\norm{\sigma_{n,1}(0)-\overline{\sigma_{n,1}}(0)}_{L^2_{x,\theta}}
		+\sum_{1\le|\alpha|+k\le \lfloor s\rfloor+2}
		\norm{\nabla_x^\alpha\p_\theta^k\sigma_{n,1}(0)}_{L^2_{x,\theta}}
		\big)\\
		&\ls\ve_1^2 L_1^{C_{N_1,s}}\sum_{n=2}^{N_1}\lambda_1^{s-n}
		=\ve_1^2 L_1^{C_{N_1,s}}\lambda_1^{s-2}
		\sum_{\ell=0}^{N_1-2}\lambda_1^{-\ell}\\
		&\ls\ve_1^2 L_1^{C_{N_1,s}}\lambda_1^{s-2}.
	\end{align*}

Substituting \eqref{eq:round7-base-grades} and \eqref{eq:physical-base-parity-support-finite-propagation} of Lemma~\ref{lem:physical-base} and \eqref{eq:seed-profile-derivative-grades} and \eqref{eq:seed-profile-supports} of Lemma~\ref{lem:seed-profile-derivatives} into~\eqref{eq:approx-1} yields
\begin{equation*}
\begin{gathered}
	\|v_1^a\|_{L^\infty_{t,x}}
	\le \|v_0\|_{L^\infty_{t,x}}
	+\sum_{n=1}^{N_1}\lambda_1^{-n}\|u_{n,1}\|_{L^\infty_{t,x,\theta}}
	\lesssim \varepsilon_1\bigl(1+L_1^{C_{N_1,0}}\lambda_1^{-1}\bigr)
	\lesssim\varepsilon_1,\\
	\|h_1^a\|_{L^\infty_{t,x}}
	\le \|h_0\|_{L^\infty_{t,x}}
	+\sum_{n=2}^{N_1}\lambda_1^{-n}\|\sigma_{n,1}\|_{L^\infty_{t,x,\theta}}
	\lesssim \varepsilon_1^2\bigl(1+L_1^{C_{N_1,0}}\lambda_1^{-2}\bigr)
	\lesssim\varepsilon_1^2,\\
	\supp_x(v_1^a,h_1^a,e_1^a,\mathfrak m_1^a)\subseteq B(0,C(1+T_1)).
\end{gathered}
\end{equation*}

In what follows, take $b\in\N_0$ and $\ell\in\{0,1\}$, and let all sums over $r,k$ range over $1\le r,k\le N_1$.
By \eqref{gm-7} and the triangle inequality, followed by the use of
\eqref{eq:round7-base-grades}, \eqref{eq:physical-phase},
\eqref{eq:physical-leading-derivative-bounds} and \eqref{eq:seed-profile-derivative-grades}
together with the Leibniz formula and \eqref{eq:app2-phase-graph-jets}, we have
	\begin{align}
		\|\p_t^\ell e_1^a\|_{C_tH_x^b}
		&\le \lambda_1^{-N_1}
		\|\p_t^\ell
			\big[(\cL_0V_{N_1,1})_v\big]_{\theta=\lambda_1\phi_1(t,x)}\|_{C_tH_x^b}\notag\\
		&\quad+\sum_{r+k\ge N_1}\lambda_1^{-r-k}
		\|\p_t^\ell
			\big[(\cB(V_{r,1},V_{k,1}))_v\big]_{\theta=\lambda_1\phi_1(t,x)}\|_{C_tH_x^b}\notag\\
		&\quad+\sum_{r+k\ge N_1+1}\lambda_1^{1-r-k}
		\|\p_t^\ell
			\big[(\cB_{\nabla\phi_1}(V_{r,1},\p_\theta V_{k,1}))_v\big]
			_{\theta=\lambda_1\phi_1(t,x)}\|_{C_tH_x^b}\notag\\
		&\ls_{N_1,b}\lambda_1^{-N_1}\ve_1^2L_1^{C_{N_1,b}}\lambda_1^{b+\ell}
		+\sum_{r+k\ge N_1}\lambda_1^{-r-k}
		\ve_1^2L_1^{C_{N_1,b}}\lambda_1^{b+\ell}\notag\\
		&\quad+\sum_{r+k\ge N_1+1}\lambda_1^{1-r-k}
		\ve_1^2L_1^{C_{N_1,b}}\lambda_1^{b+\ell}\notag\\
		&\ls_{N_1,b}\ve_1^2L_1^{C_{N_1,b}}\lambda_1^{b+\ell-N_1}\label{gm-c10}.
	\end{align}
Similarly, one has
\begin{equation}\label{gm-c7}
	\|\p_t^\ell\cN_h(v_1^a,h_1^a)\|_{C_tH_x^b}
	\ls_{N_1,b}\ve_1L_1^{C_{N_1,b}}\lambda_1^{b+\ell-N_1}.
\end{equation}

Combining \eqref{eq:approx-1}, \eqref{eq:round7-base-grades},
\eqref{eq:seed-profile-derivative-grades} and \eqref{eq:app2-phase-graph-jets}
with the Sobolev embedding gives, for $0\le a\le1$ and $|\beta|\le b$, one has
\begin{equation}\label{gm-c6}
	\begin{aligned}
		\|\p_t^a\nabla_x^\beta h_1^a\|_{L^\infty_{t,x}}
		&\le \|\p_t^a\nabla_x^\beta h_0\|_{L^\infty_{t,x}}
		+\sum_{n=2}^{N_1}\lambda_1^{-n}
		\|\p_t^a\nabla_x^\beta
			[\sigma_{n,1}]_{\theta=\lambda_1\phi_1(t,x)}\|_{L^\infty_{t,x}}\\
		&\ls_{N_1,b}\ve_1^2
		+\ve_1^2L_1^{C_{N_1,b}}\lambda_1^{|\beta|+a}
		\sum_{n=2}^{N_1}\lambda_1^{-n}\\
		&\ls_{N_1,b}\ve_1^2L_1^{C_{N_1,b}}\lambda_1^{|\beta|+a}.
	\end{aligned}
\end{equation}
The estimate \eqref{eq:seed-approximate-state} and the smallness of $\ve_1$ imply that $1-2h_1^a\ge\f12$.
Using \eqref{gm-c6} together with the chain rule, one finds
\begin{equation}\label{gm-c8}
	\|\p_t^a\nabla_x^\beta(1-2h_1^a)^{-1}\|_{L^\infty_{t,x}}
	\ls_{N_1,b}L_1^{C_{N_1,b}}\lambda_1^{|\beta|+a},
	\quad 0\le a\le1,\quad |\beta|\le b.
\end{equation}

By \eqref{eq:seed-approximate-density-residuals} and the Leibniz formula,
followed by \eqref{gm-c7} and \eqref{gm-c8}, one obtains
\begin{equation*}
	\begin{aligned}
		\|\p_t^\ell\mathfrak m_1^a\|_{C_tH_x^b}
		&\ls_b\sum_{|\alpha|\le b}\sum_{\beta\le\alpha}\sum_{a=0}^\ell
		\|\p_t^a\nabla_x^\beta(1-2h_1^a)^{-1}\|_{L^\infty_{t,x}}
		\|\p_t^{\ell-a}\nabla_x^{\alpha-\beta}\cN_h(v_1^a,h_1^a)\|_{C_tL_x^2}\\
		&\ls_{N_1,b}\ve_1L_1^{C_{N_1,b}}
		\sum_{|\alpha|\le b}\sum_{\beta\le\alpha}\sum_{a=0}^\ell
		\lambda_1^{|\beta|+a}\lambda_1^{|\alpha|-|\beta|+\ell-a-N_1}\\
		&\ls_{N_1,b}\ve_1L_1^{C_{N_1,b}}\lambda_1^{b+\ell-N_1}.
	\end{aligned}
\end{equation*}
which is \eqref{eq:seed-finite-residual-grades-mass}.
Taking $\ell=0$ in \eqref{gm-c10} and \eqref{gm-c7},
one has
\begin{equation*}
	\begin{aligned}
		\norm{\cN(v_1^a,h_1^a)}_{C_tH_x^b}
		&\le \norm{e_1^a}_{C_tH_x^b}
		+\norm{\cN_h(v_1^a,h_1^a)}_{C_tH_x^b}\\
		&\ls_{N_1,b}(\ve_1^2+\ve_1)L_1^{C_{N_1,b}}\lambda_1^{b-N_1}\\
		&\ls_{N_1,b}\ve_1L_1^{C_{N_1,b}}\lambda_1^{b-N_1},
	\end{aligned}
\end{equation*}
which is \eqref{eq:seed-ordinary-Sobolev-residual}.
Similarly, setting $p=\infty$ in \eqref{eq:app2-phase-graph-jets},
one readily verifies that
\begin{equation*}
	\begin{gathered}
		\norm{\nabla e_1^a}_{L^\infty_{t,x}}
		\ls_{N_1}\ve_1^2L_1^{C_{N_1}}\lambda_1^{1-N_1},\\
		\norm{\mathfrak m_1^a}_{L^\infty_{t,x}}
		\le 2\norm{\cN_h(v_1^a,h_1^a)}_{L^\infty_{t,x}}
		\ls_{N_1}\ve_1L_1^{C_{N_1}}\lambda_1^{-N_1}.
	\end{gathered}
\end{equation*}
A further application of $T_1\ve_1=6L_1^{-498}$ gives
\begin{equation*}
	\begin{aligned}
		T_1\norm{\mathfrak m_1^a}_{L^\infty_{t,x}}
		+\ve_1^{-2}\norm{\nabla e_1^a}_{L^\infty_{t,x}}
		\ls_{N_1} L_1^{C_{N_1}}
		\bigl(6L_1^{-498}\lambda_1^{-N_1}+\lambda_1^{1-N_1}\bigr)
		\ls_{N_1}L_1^{C_{N_1}}\lambda_1^{1-N_1}.
	\end{aligned}
\end{equation*}
which is \eqref{eq:lem-seed-pointwise-residual}. This completes the proof of Lemma \ref{lem:physical-profiles}.
\end{proof}

\subsection{Proof of Lemma~\ref{lem:seed-approximate-center}}\label{subsec:appendix-proof-seed-approximate-center}

\begin{proof}
	It follows from \eqref{eq:physical-leading-parity-support} and \eqref{eq:physical-periodic-profile} that
	$\phi_1(t,0)=\p_t\phi_1(t,0)=0$, $f_{\nu_1}(0)=0$ and
	$f_{\nu_1}'(0)=\nu_1^{-1}$.
	Write
	\begin{equation}\label{eq:appendix-seed-center-error-expansion}
		\mathbf E_1^a(t)
		=\sum_{n=2}^{N_1}\lambda_1^{-n}
		\bigl(
		\nabla_x u_{n,1}(t,0,0)
		+\lambda_1(\p_\theta u_{n,1})(t,0,0)\otimes\nabla\phi_1(t,0)
		\bigr).
	\end{equation}
	Differentiating the velocity component of \eqref{eq:approx-1}, evaluating at the origin
	and then using $V_{1,1}=(\vec a_1f_{\nu_1},0)$ yield
	\begin{equation*}
		\begin{aligned}
			\nabla v_1^a(t,0)
			&=\nabla v_0(t,0)
			+\lambda_1^{-1}f_{\nu_1}(0)\nabla\vec a_1(t,0)
			+f_{\nu_1}'(0)\vec a_1(t,0)\otimes\nabla\phi_1(t,0)
			+\mathbf E_1^a(t)\\
			&=\nabla v_0(t,0)
			+\f1{\nu_1}\vec a_1(t,0)\otimes\nabla\phi_1(t,0)
			+\mathbf E_1^a(t),
		\end{aligned}
	\end{equation*}
	which is \eqref{eq:seed-approximate-center-gradient}.
	
	By \eqref{eq:appendix-seed-center-error-expansion},
	followed by \eqref{eq:seed-profile-derivative-grades} and
	\eqref{eq:physical-leading-phase-bounds}, one obtains
	\begin{equation*}
		\begin{aligned}
			\sup_{0\le t\le T_1}|\mathbf E_1^a(t)|
			&\le\sum_{n=2}^{N_1}\lambda_1^{-n}
			\bigl(
			\norm{\nabla_x u_{n,1}}_{L^\infty_{t,x,\theta}}
			+\lambda_1\norm{\p_\theta u_{n,1}}_{L^\infty_{t,x,\theta}}
			\norm{\nabla\phi_1}_{L^\infty_{t,x}}
			\bigr)\\
			&\ls\ve_1L_1^{C_{N_1}}
			\sum_{n=2}^{N_1}\bigl(\lambda_1^{-n}+\lambda_1^{1-n}\bigr)\\
			&\ls\ve_1L_1^{C_{N_1}}\lambda_1^{-1}.
		\end{aligned}
	\end{equation*}
	Differentiating \eqref{eq:appendix-seed-center-error-expansion}.
	The Leibniz formula, \eqref{eq:seed-profile-derivative-grades}
	and \eqref{eq:physical-leading-derivative-bounds} then give
	\begin{equation*}
		\begin{aligned}
			&\sup_{0\le t\le T_1}|\p_t\mathbf E_1^a(t)|\\
			&\le\sum_{n=2}^{N_1}\lambda_1^{-n}
			\bigl(
			\norm{\p_t\nabla_x u_{n,1}}_{L^\infty_{t,x,\theta}}
			+\lambda_1\norm{\p_t\p_\theta u_{n,1}}_{L^\infty_{t,x,\theta}}
			\norm{\nabla\phi_1}_{L^\infty_{t,x}}
			+\lambda_1\norm{\p_\theta u_{n,1}}_{L^\infty_{t,x,\theta}}
			\norm{\p_t\nabla\phi_1}_{L^\infty_{t,x}}
			\bigr)\\
			&\ls\ve_1^2L_1^{C_{N_1}}
			\sum_{n=2}^{N_1}\bigl(\lambda_1^{-n}+\lambda_1^{1-n}\bigr)
			\ls\ve_1^2L_1^{C_{N_1}}\lambda_1^{-1},
		\end{aligned}
	\end{equation*}
	which is \eqref{eq:seed-approximate-center-errors}.
	
	In view of \eqref{eq:physical-base-flow-parity} and \eqref{eq:physical-leading-initial},
	$X_0(t,0)=0$ and $\vec a_1(0,0)\ne0$.
	Uniqueness of the solution to \eqref{eq:physical-amplitude-2} and the bounds in \eqref{eq:physical-leading-phase-bounds} imply that
	both $|\vec a_1(t,0)|$ and $|\nabla\phi_1(t,0)|$ are positive.
	Combining \eqref{eq:physical-amplitude-2}, \eqref{eq:physical-phase-gradient} and
	\eqref{eq:round7-base-grades} with the Sobolev embedding yields
	\begin{equation}\label{eq:appendix-seed-center-log-shear}
		\begin{aligned}
			\big|\log\f{|\vec a_1(t,0)|\,|\nabla\phi_1(t,0)|}
			{|\vec a_1(0,0)|\,|\nabla\phi_1(0,0)|}\big|
			&\le \int_0^t
			\big(
			\f{|\p_\tau\vec a_1(\tau,0)|}{|\vec a_1(\tau,0)|}
			+\f{|\p_\tau\nabla\phi_1(\tau,0)|}{|\nabla\phi_1(\tau,0)|}
			\big)\dd\tau\\
			&\ls \int_0^t\norm{\nabla v_0(\tau)}_{L^\infty_x}\dd\tau
			\ls \ve_1t
			\ls L_1^{-498}.
		\end{aligned}
	\end{equation}
	Choosing $L_1$ sufficiently large so that the upper bound in \eqref{eq:appendix-seed-center-log-shear} is at most $\log 2$.
	Using also \eqref{eq:physical-leading-initial} and \eqref{eq:physical-seed-scales}, one obtains
	\begin{equation*}
		\begin{gathered}
			\f{|\vec a_1(0,0)|\,|\nabla\phi_1(0,0)|}{\nu_1}
			=\f{\ve_1 L_1^{-10}}{L_1^{-1010}}
			=\ve_1L_1^{1000},\\
			\f{\ve_1L_1^{1000}}2
			\le \f{|\vec a_1(t,0)|\,|\nabla\phi_1(t,0)|}{\nu_1}
			\le 2\ve_1L_1^{1000},
			\quad 0\le t\le T_1,
		\end{gathered}
	\end{equation*}
	which is \eqref{eq:seed-approximate-shear-size}.
\end{proof}

\subsection{Proof of Lemma~\ref{lem:seed-effective-curvature}}\label{subsec:appendix-proof-seed-effective-curvature}

\begin{proof}
	Throughout the proof, $0\le t\le T_1=\f{6L_1^{-498}}{\ve_1}$ holds.
	By \eqref{eq:physical-base-flow-parity} and \eqref{eq:physical-base-flow-jacobian}, one has
	$|X_0(t,y)|\ls |y|$.
	Using also \eqref{eq:physical-phase-gradient}, \eqref{eq:physical-base-center},
	\eqref{eq:round7-base-grades} and the Sobolev embedding yields
	\begin{equation}\label{eq:appendix-seed-curvature-comparison}
		\begin{gathered}
			|\nabla\phi_1(t,X_0(t,y))-e_1|
			\ls\ve_1t,\\
			\begin{aligned}
				|(\nabla v_0)(t,X_0(t,y))-\ve_1\mathbf B_{L_1}|
				&\le \int_0^t\norm{\p_\tau\nabla v_0(\tau)}_{L^\infty_x}\dd\tau
				+|X_0(t,y)|\norm{\nabla^2v_0(0)}_{L^\infty_x}\\
				&\ls\ve_1(\ve_1t+|y|).
			\end{aligned}
		\end{gathered}
	\end{equation}
	Combining \eqref{eq:physical-amplitude-2}
	and \eqref{eq:round7-base-grades} with Gronwall's inequality, one obtains
	\begin{equation}\label{eq:appendix-seed-curvature-label-amplitude}
		\begin{aligned}
			|\vec a_1(t,X_0(t,y))-\vec a_1(0,y)|
			&\ls\int_0^t\norm{\nabla v_0(\tau)}_{L^\infty_x}
			|\vec a_1(\tau,X_0(\tau,y))|\dd\tau\\
			&\ls\ve_1L_1^{-10}\chi_{\rm osc}(L_1^{1000}y)
			\int_0^t\ve_1e^{C\ve_1\tau}\dd\tau\\
			&\ls\ve_1^2tL_1^{-10}\chi_{\rm osc}(L_1^{1000}y).
		\end{aligned}
	\end{equation}
	It follows from \eqref{eq:physical-leading-initial}, \eqref{eq:appendix-seed-curvature-comparison}
	and \eqref{eq:appendix-seed-curvature-label-amplitude},
	together with $e_1\cdot\mathbf B_{L_1}e_2=1$, that for $|y|\le\f12L_1^{-1000}$,
	\begin{equation}\label{eq:appendix-seed-curvature-amplitude-sign}
		\begin{aligned}
			&\bigl[\nabla\phi_1\cdot((\nabla v_0)\vec a_1)\bigr](t,X_0(t,y))\\
			&=\ve_1 e_1\cdot\bigl(\mathbf B_{L_1}\vec a_1(0,y)\bigr)
			+\bigl[(\nabla\phi_1-e_1)\cdot((\nabla v_0)\vec a_1)\bigr](t,X_0(t,y))\\
			&\quad+\bigl[e_1\cdot((\nabla v_0-\ve_1\mathbf B_{L_1})\vec a_1)\bigr](t,X_0(t,y))
			+\ve_1e_1\cdot\bigl(
			\mathbf B_{L_1}\bigl(\vec a_1(t,X_0(t,y))-\vec a_1(0,y)\bigr)\bigr)\\
			&=\ve_1^2L_1^{-10}\chi_{\rm osc}(L_1^{1000}y)
			\bigl(1+O(\ve_1t)+O(\ve_1t+|y|)+O(\ve_1t)\bigr)\\
			&=\ve_1^2L_1^{-10}\chi_{\rm osc}(L_1^{1000}y)
			\bigl(1+O(\ve_1t+L_1^{-1000})\bigr).
		\end{aligned}
	\end{equation}
	By \eqref{eq:appendix-seed-curvature-amplitude-sign},
	$\operatorname{supp}\vec a_1(t,\cdot)
	\subseteq X_0\bigl(t,\{y:|y|\le\tfrac12L_1^{-1000}\}\bigr)
	$ (see \eqref{eq:physical-leading-parity-support}) and $\chi_{\rm osc}\ge0$,
	choosing $L_1$ sufficiently large yields
	\begin{equation}\label{eq:appendix-seed-curvature-sign}
		0\le\nabla\phi_1\cdot((\nabla v_0)\vec a_1)
		\ls\ve_1^2L_1^{-10}.
	\end{equation}
	
	The decomposition \eqref{eq:physical-first-profile-decomposition} implies that
	$\p_\theta^2\sigma_{2,1}=\p_\theta^2(P_{2,1})_h$.
	Differentiate the enthalpy component of \eqref{eq:approx-1} twice and use \eqref{eq:physical-second-profile}
	to write out the second derivatives in the term with $n=2$. Applying \eqref{eq:seed-profile-derivative-grades}
	and \eqref{eq:physical-leading-derivative-bounds} then yields
	\begin{equation}\label{eq:appendix-seed-curvature-Hessian-expansion}
		\begin{aligned}
			&\|\nabla^2h_1^a-\nabla^2h_0
				+\f{2\nabla\phi_1\cdot((\nabla v_0)\vec a_1)}{|\nabla\phi_1|^2}
				(\nabla\phi_1\otimes\nabla\phi_1)f_{\nu_1}'(\lambda_1\phi_1)
			\|_{L^\infty_{t,x}}\\
			&\le \lambda_1^{-2}
			\norm{\nabla_x^2\sigma_{2,1}}_{L^\infty_{t,x,\theta}}
			+\lambda_1^{-1}\bigl(
			2\norm{\nabla_x\p_\theta\sigma_{2,1}}_{L^\infty_{t,x,\theta}}
			\norm{\nabla\phi_1}_{L^\infty_{t,x}}
			+\norm{\p_\theta\sigma_{2,1}}_{L^\infty_{t,x,\theta}}
			\norm{\nabla^2\phi_1}_{L^\infty_{t,x}}\bigr)\\
			&\quad+
			\sum_{n=3}^{N_1}\lambda_1^{-n}
			\left\|
			\nabla_x^2\bigl(\sigma_{n,1}(t,x,\lambda_1\phi_1(t,x))\bigr)
			\right\|_{L^\infty_{t,x}}.
			\\
			&\ls \ve_1^2L_1^{C_{N_1}}
			\big(\lambda_1^{-2}+\lambda_1^{-1}
			+\sum_{n=3}^{N_1}\lambda_1^{2-n}\big)
			\ls\ve_1^2L_1^{C_{N_1}}\lambda_1^{-1}.
		\end{aligned}
	\end{equation}

	Fix $(t,x)\in[0,T_1]\times\R^3$ and take any unit vector $z\in\R^3$.
	Due to $|z^{\mathsf T}\mathbf A z|\le|\mathbf A z|\le|\mathbf A|_{\rm op}$,
	combining $z^{\mathsf T}(\nabla\phi_1\otimes\nabla\phi_1)z=|z\cdot\nabla\phi_1|^2$, \eqref{eq:appendix-seed-curvature-Hessian-expansion}
	and \eqref{eq:appendix-seed-curvature-sign}, we arrive at
	\begin{equation}\label{eq:appendix-seed-curvature-quadratic-form}
		\begin{aligned}
			z^{\mathsf T}\nabla^2h_1^a z
			&\le z^{\mathsf T}\nabla^2h_0 z
			-2\bigl(\nabla\phi_1\cdot((\nabla v_0)\vec a_1)\bigr)
			\f{|z\cdot\nabla\phi_1|^2}{|\nabla\phi_1|^2}
			f_{\nu_1}'(\lambda_1\phi_1)
			+C\ve_1^2L_1^{C_{N_1}}\lambda_1^{-1}\\
			&\le \norm{\nabla^2h_0}_{L^\infty_{t,x}}
			+2\bigl(\nabla\phi_1\cdot((\nabla v_0)\vec a_1)\bigr)
			\bigl(-f_{\nu_1}'(\lambda_1\phi_1)\bigr)_+
			+C\ve_1^2L_1^{C_{N_1}}\lambda_1^{-1}.
		\end{aligned}
	\end{equation}

	In \eqref{eq:appendix-seed-curvature-quadratic-form}, taking $z$ to be a unit eigenvector of
	$\nabla^2h_1^a(t,x)$ corresponding to its largest eigenvalue. Then
	$z^{\mathsf T}\nabla^2h_1^a(t,x)z=\lambda_{\max}(\nabla^2h_1^a(t,x))$.
	By \eqref{eq:appendix-seed-curvature-sign} and the bound $(-f_{\nu_1}')_+\ls1$ below \eqref{eq:physical-periodic-profile}, followed by \eqref{eq:round7-base-grades} and the Sobolev embedding, one has
	\begin{equation*}
		\begin{aligned}
			T_1^2\max\big\{0,\sup_{(t,x)\in[0,T_1]\times\R^3}
			\lambda_{\max}(\nabla^2h_1^a(t,x))\big\}
			&\ls T_1^2\bigl(
			\norm{\nabla^2h_0}_{L^\infty_{t,x}}
			+\ve_1^2L_1^{-10}
			+\ve_1^2L_1^{C_{N_1}}\lambda_1^{-1}\bigr)\\
			&\ls L_1^{-996}\bigl(1+L_1^{-10}+L_1^{C_{N_1}}\lambda_1^{-1}\bigr)
			\ls L_1^{-996},
		\end{aligned}
	\end{equation*}
	which is \eqref{eq:seed-positive-Hessian}.

	Differentiating the velocity component of \eqref{eq:approx-1} and using \eqref{eq:round7-base-grades},
	\eqref{eq:seed-profile-derivative-grades} and \eqref{eq:physical-leading-phase-bounds} yield
	\begin{equation}\label{eq:appendix-seed-curvature-velocity-gradient}
		\begin{aligned}
			\norm{\nabla v_1^a}_{L^\infty_{t,x}}
			&\le \norm{\nabla v_0}_{L^\infty_{t,x}}
			+\sum_{n=1}^{N_1}\lambda_1^{-n}
			\norm{\nabla_x\bigl(u_{n,1}(t,x,\lambda_1\phi_1(t,x))\bigr)}
			_{L^\infty_{t,x}}\\
			&\ls \ve_1+\ve_1L_1^{C_{N_1}}\sum_{n=1}^{N_1}\lambda_1^{1-n}
			\ls\ve_1L_1^{C_{N_1}}.
		\end{aligned}
	\end{equation}
	It follows from \eqref{eq:lem-seed-pointwise-residual} and
	\eqref{eq:appendix-seed-curvature-velocity-gradient} that for $L_1$ sufficiently large,
	\begin{equation}\label{eq:appendix-seed-curvature-residual-small}
		\begin{aligned}
			&\norm{\mathfrak m_1^a}_{L^1_tL^\infty_x}
			+\f{T_1^2}{\pi^2}
			\norm{\mathfrak m_1^a\nabla v_1^a-\nabla e_1^a}_{L^\infty_{t,x}}\\
			&\le
			\big(1+\f{T_1}{\pi^2}\norm{\nabla v_1^a}_{L^\infty_{t,x}}\big)
			T_1\norm{\mathfrak m_1^a}_{L^\infty_{t,x}}
			+\f{(\ve_1T_1)^2}{\pi^2}\ve_1^{-2}
			\norm{\nabla e_1^a}_{L^\infty_{t,x}}\\
			&\ls
			\bigl(1+L_1^{C_{N_1}-498}+L_1^{-996}\bigr)
			L_1^{C_{N_1}}\lambda_1^{1-N_1}
			\ls L_1^{C_{N_1}}\lambda_1^{1-N_1}
			\le\f1{16}.
		\end{aligned}
	\end{equation}
	
	Set
	\begin{equation}\label{eq:appendix-seed-curvature-constant}
		K_1^a=\max\big\{0,\sup_{(t,x)\in[0,T_1]\times\R^3}
		\lambda_{\max}(\nabla^2h_1^a(t,x))\big\}
		+\norm{\mathfrak m_1^a\nabla v_1^a-\nabla e_1^a}_{L^\infty_{t,x}}.
	\end{equation}
	For any unit vector $z\in\R^3$, the choice \eqref{eq:appendix-seed-curvature-constant} implies that
	\begin{equation*}
		z^{\mathsf T}\nabla^2h_1^a z
		+z^{\mathsf T}(\mathfrak m_1^a\nabla v_1^a-\nabla e_1^a)z
		\le K_1^a,
	\end{equation*}
	which is \eqref{eq:seed-effective-curvature-margin-matrix}.
	Increasing $L_1$ so that the left-hand side of \eqref{eq:seed-positive-Hessian} is at most $\f14$.
	Using \eqref{eq:appendix-seed-curvature-constant} and
	\eqref{eq:appendix-seed-curvature-residual-small}, one then obtains
	\begin{equation*}
		\f{T_1^2K_1^a}{\pi^2}
		\exp\bigl(\norm{\mathfrak m_1^a}_{L^1_tL^\infty_x}\bigr)
		\le
		\big(\f1{4\pi^2}+\f1{16}\big)e^{1/16}
		<\f14,
	\end{equation*}
	which is \eqref{eq:seed-effective-curvature-margin-time}.
\end{proof}

\subsection{Proof of Lemma~\ref{lem:seed-radial-envelope}}\label{subsec:appendix-proof-seed-radial-envelope}

\begin{proof}
	Throughout the proof, $0\le t\le T_1=\f{6L_1^{-498}}{\ve_1}$ holds.
	Choosing $\Lambda$ sufficiently large in accordance with \eqref{eq:physical-seed-scales}
	so that $L_1^{C_{N_1}}\lambda_1^{-1}\le1$ holds in this proof.
	
Recall $V_{1,1}=(\vec a_1f_{\nu_1},0)$. It follows from \eqref{eq:physical-leading-initial},
\eqref{eq:appendix-seed-curvature-label-amplitude} and
\eqref{eq:physical-periodic-profile} that
\begin{equation}\label{eq:appendix-seed-radial-leading-factors}
	\begin{aligned}
		\norm{\p_\theta V_{1,1}}_{L^\infty_{t,x,\theta}}
		\le \norm{\vec a_1}_{L^\infty_{t,x}}
		\norm{f_{\nu_1}'}_{L^\infty(\T)}
		\ls \ve_1 L_1^{-10}\nu_1^{-1}
		=\ve_1 L_1^{1000}.
	\end{aligned}
\end{equation}
By \eqref{eq:physical-phase}, \eqref{eq:physical-leading-phase-bounds}
and \eqref{eq:round7-base-grades}, one has
$\norm{\p_{t,x}\phi_1}_{L^\infty_{t,x}}
\le (1+\norm{v_0}_{L^\infty_{t,x}})\norm{\nabla\phi_1}_{L^\infty_{t,x}}\ls1$.

Using \eqref{eq:seed-profile-supports} and the chain rule,
followed by \eqref{eq:physical-leading-derivative-bounds} and
\eqref{eq:appendix-seed-radial-leading-factors}, one obtains
\begin{equation}\label{eq:appendix-seed-radial-first-derivative}
	\begin{aligned}
		&\left|\p_{t,x}\bigl(
		\lambda_1^{-1}V_{1,1}(t,x,\lambda_1\phi_1(t,x))
		\bigr)\right|\\
		&\le \big(
		\lambda_1^{-1}\norm{\p_{t,x}V_{1,1}}_{L^\infty_{t,x,\theta}}
		+\norm{\p_\theta V_{1,1}}_{L^\infty_{t,x,\theta}}
		\norm{\p_{t,x}\phi_1}_{L^\infty_{t,x}}
		\big)\boldsymbol1_{\{|x|\le CL_1^{-1000}\}}\\
		&\ls \bigl(\ve_1 L_1^C\lambda_1^{-1}+\ve_1L_1^{1000}\bigr)
		\boldsymbol1_{\{|x|\le CL_1^{-1000}\}}
		\ls \ve_1L_1^{1000}\boldsymbol1_{\{|x|\le CL_1^{-1000}\}}.
	\end{aligned}
\end{equation}
	
	In view of \eqref{eq:seed-profile-supports} and \eqref{eq:seed-profile-derivative-grades},
	taking $p=\infty$ in \eqref{eq:app2-phase-graph-jets} yields
	\begin{equation}\label{eq:appendix-seed-radial-high-derivative}
		\begin{aligned}
			&\big|\p_{t,x}\big(
			\sum_{n=2}^{N_1}\lambda_1^{-n}
			V_{n,1}(t,x,\lambda_1\phi_1(t,x))
			\big)\big|\\
			&\le
			\sum_{n=2}^{N_1}\lambda_1^{-n}
			\norm{\p_{t,x}\bigl(V_{n,1}(t,x,\lambda_1\phi_1(t,x))\bigr)}_{L^\infty_{t,x}}
			\boldsymbol1_{\{|x|\le C(1+T_1)\}}\\
			&\ls\ve_1L_1^{C_{N_1}}\sum_{n=2}^{N_1}\lambda_1^{1-n}
			\boldsymbol1_{\{|x|\le C(1+T_1)\}}
			\ls\ve_1\boldsymbol1_{\{|x|\le C(1+T_1)\}}.
		\end{aligned}
	\end{equation}
	
	The estimates \eqref{eq:round7-base-grades} and
	\eqref{eq:physical-base-parity-support-finite-propagation}, together with the Sobolev embedding, give
	\begin{equation}\label{eq:appendix-seed-radial-base-derivative}
		|\p_{t,x}(v_0,h_0)(t,x)|
		\ls\ve_1\boldsymbol1_{\{|x|\le C(1+T_1)\}}.
	\end{equation}
	Lemma~\ref{lem:physical-profiles} implies that $\supp_x\mathfrak m_1^a\subseteq B(0,C(1+T_1))$.
	Applying \eqref{eq:lem-seed-pointwise-residual} as well, one finds
	\begin{equation}\label{eq:appendix-seed-radial-background-residual}
		\begin{aligned}
			|\mathfrak m_1^a(t,x)|
			&\le\f1{T_1}\bigl(T_1\norm{\mathfrak m_1^a}_{L^\infty_{t,x}}\bigr)
			\boldsymbol1_{\{|x|\le C(1+T_1)\}}\\
			&\ls\ve_1 L_1^{C_{N_1}+498}\lambda_1^{1-N_1}
			\boldsymbol1_{\{|x|\le C(1+T_1)\}}
			\ls\ve_1\boldsymbol1_{\{|x|\le C(1+T_1)\}}.
		\end{aligned}
	\end{equation}
	
	By \eqref{eq:seed-approximate-state} and \eqref{eq:seed-approximate-density-residuals},
	$1-2h_1^a\ge\f12$ and $\p_{t,x}\rho_1^a=(\rho_1^a)^3\p_{t,x}h_1^a$.
	Differentiating \eqref{eq:approx-1} and then using
	\eqref{eq:appendix-seed-radial-first-derivative},
	\eqref{eq:appendix-seed-radial-high-derivative},
	\eqref{eq:appendix-seed-radial-base-derivative} and
	\eqref{eq:appendix-seed-radial-background-residual} yield
	\begin{equation*}
		\begin{aligned}
			&|\p_{t,x}(v_1^a,\rho_1^a)(t,x)|
			+|\nabla v_1^a-(\nabla v_1^a)^{\mathsf T}|(t,x)
			+|\mathfrak m_1^a(t,x)|\\
			&\ls
			|\p_{t,x}(v_0,h_0)(t,x)|
			+\left|\p_{t,x}
			\bigl(\lambda_1^{-1}\vec a_1 f_{\nu_1}(\lambda_1\phi_1)\bigr)(t,x)\right|\\
			&\quad+\big|\p_{t,x}\big(
			\sum_{n=2}^{N_1}\lambda_1^{-n}V_{n,1}(t,x,\lambda_1\phi_1(t,x))
			\big)\big|
			+|\mathfrak m_1^a(t,x)|\\
			&\ls\ve_1\boldsymbol1_{\{|x|\le C(1+T_1)\}}
			+\ve_1L_1^{1000}\boldsymbol1_{\{|x|\le CL_1^{-1000}\}}
			\ls B_1^a(|x|),
		\end{aligned}
	\end{equation*}
	which is \eqref{eq:seed-radial-coefficients}.
	
	Substituting $\norm{\boldsymbol1_{[0,a]}}_{L^p(0,\infty)}=a^{1/p}$
	with $p=1,4$ into \eqref{eq:seed-approximate-radial-envelope}, one obtains
	\begin{equation*}
		\begin{aligned}
			&\norm{B_1^a}_{L^1(0,\infty)}
			+T_1^{3/4}\norm{B_1^a}_{L^4(0,\infty)}\\
			&\le \ve_1(1+\lambda_1^{-2}L_1^{C_{N_1}})
			\bigl(C(1+T_1)+T_1^{3/4}(C(1+T_1))^{1/4}\bigr)\\
			&\quad+\ve_1L_1^{1000}
			\bigl(CL_1^{-1000}+T_1^{3/4}(CL_1^{-1000})^{1/4}\bigr)\\
			&\ls\ve_1(1+T_1)+\ve_1L_1^{750}T_1^{3/4}\\
			&=\ve_1+6L_1^{-498}+6^{3/4}\ve_1^{1/4}L_1^{753/2}\\
			&\ls\ve_1+L_1^{-498}+\ve_1^{1/4}L_1^{753/2},
		\end{aligned}
	\end{equation*}
	which is \eqref{eq:seed-radial-smallness}.
	It follows from \eqref{eq:physical-seed-scales} and $\Lambda\ge1000$ that
	\begin{equation*}
		\ve_1^{1/4}L_1^{753/2}
		=L_1^{753/2-\Lambda(s+10+s/\eta)/4}
		\le L_1^{753/2-2500}\rightarrow0.
	\end{equation*}
	Thus the right-hand side of \eqref{eq:seed-radial-smallness} tends to zero as $L_1\to\infty$.
\end{proof}

\subsection{Proof of Lemma~\ref{lem:seed-approximate-flow}}\label{subsec:appendix-proof-seed-approximate-flow}

\begin{proof}
	In Lemma~\ref{lem:app2-lifted-flow}, take $k=e_1$, $\lambda=\lambda_1$ and
	$T=T_1$, and set
	\begin{equation*}
		\tilde u_n(t,y,\theta)
		=(\nabla_yX_0(t,y))^{-1}u_{n,1}(t,X_0(t,y),\theta),
		\quad 1\le n\le N_1,\quad \widetilde u=\sum_{n=1}^{N_1}\lambda_1^{-n}\tilde u_n.
	\end{equation*}
	It follows from \eqref{eq:physical-phase-gradient}, \eqref{eq:physical-leading-orthogonality}
	and \eqref{eq:physical-first-profile-decomposition} that
	\begin{equation}\label{eq:appendix-seed-flow-longitudinal-profiles}
		\begin{gathered}
			e_1\cdot \tilde u_n(t,y,\theta)
			=(\nabla\phi_1\cdot u_{n,1})(t,X_0(t,y),\theta),
			\qquad e_1\cdot \tilde u_1=0,\\
			e_1\cdot \tilde u_2(t,y,\theta)
			=\bigl[\nabla\phi_1\cdot
			(\overline{u_{2,1}}+(P_{2,1})_v)\bigr](t,X_0(t,y),\theta).
		\end{gathered}
	\end{equation}
	
	In \eqref{eq:physical-second-profile}, use
	$\vec a_1\p_\theta^{-1}f_{\nu_1}=\p_\theta^{-1}u_{1,1}$.
	Then combining \eqref{eq:round7-base-grades}, \eqref{eq:physical-base-state},
	\eqref{eq:physical-leading-phase-bounds} and
	\eqref{eq:physical-leading-derivative-bounds} with the Leibniz formula
	and the $L^\infty(\T)$ estimate for $\p_\theta^{-1}$ yields
	\begin{equation}\label{eq:appendix-seed-flow-second-profile-bound}
		\norm{P_{2,1}}_{L^\infty_t W^{5,\infty}_{x,\theta}}
		\ls \norm{u_{1,1}}_{L^\infty_t W^{6,\infty}_{x,\theta}}
		\ls \ve_1 L_1^C .
	\end{equation}
	When $N_1=2$, one has $V_{2,1}=P_{2,1}$, so $\overline{V_{2,1}}=0$.
	When $N_1>2$, taking $n=2$ in \eqref{eq:physical-first-profile-source}
	gives $F_{2,1}=\cB(V_{1,1},V_{1,1})$.
	
	With $\mathbf A_0$ as in \eqref{gm-b1}, define
	\begin{equation*}
		\mathscr E_0(t)
		=\big(\sum_{|\beta|\le5}\int_{\R^3}
		\bigl[(\nabla^\beta\overline{V_{2,1}})^{\mathsf T}
		\mathbf A_0\nabla^\beta\overline{V_{2,1}}\bigr](t,x)\,\dd x\big)^{1/2}.
	\end{equation*}
	Follow the derivation of \eqref{eq:seed-gevrey-order-energy} for $m=0$, taking $U=\overline{V_{2,1}}$.
	By \eqref{eq:physical-first-linearization} and \eqref{eq:round7-base-grades}, one may take $M$ to be $C\ve_1$.
	Using also \eqref{gm-24} and the product estimate in $H_x^5$, one obtains that for almost every $t\in(0,T_1)$,
	\begin{equation}\label{eq:appendix-seed-flow-second-mean-energy}
		\begin{aligned}
			\mathscr E_0'(t)
			&\ls \ve_1\mathscr E_0(t)
			+\norm{\cB(\overline{V_{2,1}},(v_0,h_0))(t)}_{H_x^5}
			+\norm{(\cL_0\overline{V_{2,1}})(t)}_{H_x^5}\\
			&\ls \ve_1\mathscr E_0(t)
			+\norm{(\cL_0\overline{V_{2,1}})(t)}_{H_x^5}.
		\end{aligned}
	\end{equation}
	
	The identities \eqref{eq:physical-bilinear}, \eqref{eq:physical-fast-bilinear},
	\eqref{eq:physical-leading-orthogonality} and $\sigma_{1,1}=0$ imply that
	\begin{equation*}
		S_{2,1}
		=\bigl(u_{1,1}\cdot\nabla u_{1,1}
		+((P_{2,1})_v\cdot\nabla\phi_1)\p_\theta u_{1,1},\,0\bigr).
	\end{equation*}
	Take $n=2$ in \eqref{eq:seed-profile-mean-source-bounds}.
	Arguing as in the product estimate \eqref{eq:seed-profile-source-mixed-bounds}
	and using the bounds in \eqref{eq:physical-leading-derivative-bounds} for $b=\ell=0$ and $m\le6$
	together with \eqref{eq:appendix-seed-flow-second-profile-bound}, one finds
	\begin{equation}\label{eq:appendix-seed-flow-second-mean-source}
		\norm{(\cL_0\overline{V_{2,1}})(t)}_{H_x^5}
		\ls \norm{S_{2,1}(t)}_{L^2_\theta H_x^5}
		\ls \ve_1^2L_1^C,\qquad 0\le t\le T_1,
	\end{equation}
	where $C$ is independent of $N_1$.

	By the zero initial data in \eqref{gm-c4} and the estimate \eqref{eq:appendix-seed-flow-second-mean-energy},
	Gronwall's inequality followed by \eqref{gm-24},
	\eqref{eq:appendix-seed-flow-second-mean-source} and $\ve_1T_1\le1$ give
	\begin{equation}\label{eq:appendix-seed-flow-second-mean}
		\begin{aligned}
			\norm{\overline{V_{2,1}}(t)}_{H_x^5}
			&\ls \int_0^t e^{C\ve_1(t-\tau)}
			\norm{(\cL_0\overline{V_{2,1}})(\tau)}_{H_x^5}\dd\tau\\
			&\ls \ve_1^2L_1^C\int_0^t e^{C\ve_1(t-\tau)}\dd\tau
			\ls T_1\ve_1^2L_1^C
			\ls \ve_1L_1^C .
		\end{aligned}
	\end{equation}
	The constant $C$ in each of \eqref{eq:appendix-seed-flow-second-profile-bound} and \eqref{eq:appendix-seed-flow-second-mean} is independent of $N_1$.
	
	Recall the definition of $\tilde u_n$ and
	$(\nabla_yX_0(t,y))^{-1}=(\nabla_xX_0^{-1})(t,X_0(t,y))$.
	Use \eqref{eq:physical-base-flow-gevrey},
	\eqref{eq:physical-leading-derivative-bounds} and
	\eqref{eq:seed-profile-derivative-grades} to estimate $\tilde u_n$.
	For $e_1\cdot \tilde u_2$, substituting \eqref{eq:appendix-seed-flow-second-profile-bound} and \eqref{eq:appendix-seed-flow-second-mean} into \eqref{eq:appendix-seed-flow-longitudinal-profiles} and applying the Sobolev embedding yield
	\begin{equation}\label{eq:appendix-seed-flow-lifted-velocity}
		\begin{aligned}
			&\sum_{\ell=0}^2\int_0^{T_1}
			\|\nabla_{y,\theta}^\ell(\widetilde u,\lambda_1e_1\cdot\widetilde u)\|
			_{L^\infty_{y,\theta}}\dd t\\
			&\le \sum_{\ell=0}^2\int_0^{T_1}
			\big[
			\lambda_1^{-1}
			\bigl(\|\nabla_{y,\theta}^\ell \tilde u_1\|_{L^\infty_{y,\theta}}
			+\|\nabla_{y,\theta}^\ell(e_1\cdot \tilde u_2)\|_{L^\infty_{y,\theta}}\bigr)\\
			&\qquad\qquad
			+\sum_{n=2}^{N_1}\lambda_1^{-n}
			\|\nabla_{y,\theta}^\ell \tilde u_n\|_{L^\infty_{y,\theta}}
			+\sum_{n=3}^{N_1}\lambda_1^{1-n}
			\|\nabla_{y,\theta}^\ell(e_1\cdot \tilde u_n)\|_{L^\infty_{y,\theta}}
			\big]\dd t\\
			&\ls T_1\ve_1\big[
			\lambda_1^{-1}L_1^C+
			L_1^{C_{N_1}}\big(\sum_{n=2}^{N_1}\lambda_1^{-n}
			+\sum_{n=3}^{N_1}\lambda_1^{1-n}\big)
			\big]\\
			&\ls \lambda_1^{-1}L_1^C+\lambda_1^{-2}L_1^{C_{N_1}}.
		\end{aligned}
	\end{equation}
	It follows from the definition of $\tilde u_n$, \eqref{eq:physical-phase} and \eqref{eq:approx-1} that
	the flow $Y$ in Lemma~\ref{lem:app2-lifted-flow} satisfies
	\begin{equation*}
		\begin{aligned}
			\f{\dd}{\dd t}X_0(t,Y(t,0,y))
			&=v_0(t,X_0(t,Y(t,0,y)))\\
			&\quad+\sum_{n=1}^{N_1}\lambda_1^{-n}
			u_{n,1}\bigl(t,X_0(t,Y(t,0,y)),\lambda_1e_1\cdot Y(t,0,y)\bigr)\\
			&=v_1^a(t,X_0(t,Y(t,0,y))).
		\end{aligned}
	\end{equation*}
	Due to $X_0(0,Y(0,0,y))=y$, uniqueness of the solution to the flow equation implies that
	\begin{equation}\label{eq:appendix-seed-flow-composition}
		X_1^a(t,y)=X_0(t,Y(t,0,y)).
	\end{equation}
	Take $(t,0)$ and $(0,t)$, respectively, in \eqref{eq:app2-lifted-flow-gradient}.
	One deduces from \eqref{eq:appendix-seed-flow-composition},
	\eqref{eq:physical-base-flow-gevrey} and
	\eqref{eq:appendix-seed-flow-lifted-velocity} that
	\begin{equation}\label{eq:appendix-seed-flow-first-derivatives}
		\begin{aligned}
			\norm{\nabla_y X_1^a(t)}_{L^\infty_y}
			+\norm{(\nabla_y X_1^a(t))^{-1}}_{L^\infty_y}
			&\ls \norm{\nabla_yY(t,0)}_{L^\infty_y}
			+\norm{\nabla_yY(0,t)}_{L^\infty_y}\\
			&\ls 1+(1+\lambda_1)
			\bigl(e^{C(\lambda_1^{-1}L_1^C+\lambda_1^{-2}L_1^{C_{N_1}})}-1\bigr)\\
			&\ls 1+L_1^C+\lambda_1^{-1}L_1^{C_{N_1}}
			\ls L_1^C .
		\end{aligned}
	\end{equation}
	Here $\Lambda$ is chosen sufficiently large so that $\lambda_1^{-1}L_1^{C_{N_1}}\le1$
	and \(
	C\bigl(\lambda_1^{-1}L_1^{C}+\lambda_1^{-2}L_1^{C_{N_1}}\bigr)\le 1
	\). This is \eqref{eq:seed-approximate-flow-Jacobians}.
	
	Combining \eqref{eq:app2-lifted-flow-full-gradient-difference} and \eqref{eq:appendix-seed-flow-lifted-velocity} gives
	$\|\nabla_{y,\theta}\widetilde Y(t,0)\|_{L^\infty_{y,\theta}}\ls1$.
	Differentiating the flow equation twice and applying Duhamel's formula to the second variational equation with zero initial data, one obtains
	\begin{equation}\label{eq:appendix-seed-flow-lifted-second-derivative}
		\begin{aligned}
			\|\nabla_{y,\theta}^2\widetilde Y(t,0)\|_{L^\infty_{y,\theta}}
			&\ls \int_0^t
			\|\nabla_{y,\theta}^2(\widetilde u,\lambda_1e_1\cdot\widetilde u)(\tau)\|
			_{L^\infty_{y,\theta}}
			\|\nabla_{y,\theta}\widetilde Y(\tau,0)\|_{L^\infty_{y,\theta}}^2
			\dd\tau\\
			&\ls \lambda_1^{-1}L_1^C+\lambda_1^{-2}L_1^{C_{N_1}}
			\ls \lambda_1^{-1}L_1^C .
		\end{aligned}
	\end{equation}
	By \eqref{eq:appendix-seed-flow-composition} and
	\eqref{eq:app2-lifted-flow-restriction}, together with the chain rule
	and a further application of \eqref{eq:physical-base-flow-gevrey},
	\eqref{eq:appendix-seed-flow-first-derivatives} and
	\eqref{eq:appendix-seed-flow-lifted-second-derivative}, one has
	\begin{equation}\label{eq:appendix-seed-flow-second-derivative}
		\begin{aligned}
			\norm{\nabla_y^2X_1^a(t)}_{L^\infty_y}
			&\le \norm{\nabla_y^2 X_0(t)}_{L^\infty_y}
			\norm{\nabla_yY(t,0)}_{L^\infty_y}^2\\
			&\quad+\norm{\nabla_y X_0(t)}_{L^\infty_y}(1+\lambda_1)^2
			\|\nabla_{y,\theta}^2\widetilde Y(t,0)\|_{L^\infty_{y,\theta}}\\
			&\ls L_1^C+(1+\lambda_1)^2\lambda_1^{-1}L_1^C
			\ls \lambda_1L_1^C.
		\end{aligned}
	\end{equation}
	Differentiating $(\nabla_yX_1^a)^{-1}\nabla_yX_1^a=\mathbf I_3$
	and using \eqref{eq:seed-approximate-flow-Jacobians} and
	\eqref{eq:appendix-seed-flow-second-derivative} yield
	\begin{equation}\label{eq:appendix-seed-flow-inverse-derivative}
		\norm{\nabla_y\bigl((\nabla_yX_1^a)^{-1}\bigr)}_{L^\infty_{t,y}}
		\le \norm{(\nabla_yX_1^a)^{-1}}_{L^\infty_{t,y}}^2
		\norm{\nabla_y^2X_1^a}_{L^\infty_{t,y}}
		\ls \lambda_1 L_1^C .
	\end{equation}
	
	From \eqref{eq:approx-1}, followed by \eqref{eq:round7-base-grades},
	\eqref{eq:seed-profile-derivative-grades},
	\eqref{eq:physical-leading-derivative-bounds} and
	\eqref{eq:app2-phase-graph-jets}, one deduces
	\begin{equation}\label{eq:appendix-seed-flow-state-derivatives}
		\begin{aligned}
			\norm{\nabla^m(v_1^a,h_1^a)}_{L^\infty_{t,x}}
			&\le \norm{\nabla^m(v_0,h_0)}_{L^\infty_{t,x}}
			+\sum_{n=1}^{N_1}\lambda_1^{-n}
			\norm{\nabla_x^m\bigl(V_{n,1}(t,x,\lambda_1\phi_1(t,x))\bigr)}
			_{L^\infty_{t,x}}\\
			&\ls \ve_1+\ve_1 L_1^{C_{N_1}}\sum_{n=1}^{N_1}\lambda_1^{m-n}
			\ls \ve_1 L_1^{C_{N_1}}\lambda_1^{m-1},
			\quad 1\le m\le3 .
		\end{aligned}
	\end{equation}
	Taking $b=4$ and $\ell=0$ in \eqref{eq:seed-finite-residual-grades-momentum}
	and applying the Sobolev embedding give
	\begin{equation}\label{eq:appendix-seed-flow-residual-derivatives}
		\norm{\nabla e_1^a}_{L^\infty_tW^{1,\infty}_x}
		\ls \norm{e_1^a}_{C_tH_x^4}
		\ls \ve_1^2L_1^{C_{N_1}}\lambda_1^{4-N_1}.
	\end{equation}
	By \eqref{eq:seed-approximate-density-residuals} and
	\eqref{eq:physical-residual-map},
	$\p_t^2X_1^a=(e_1^a-\nabla h_1^a)\circ X_1^a$ holds.
	Differentiating $\p_t X_1^a=v_1^a\circ X_1^a$ and the preceding identity, one obtains
	\begin{equation}\label{eq:appendix-seed-flow-time-identities}
		\begin{gathered}
			\p_t\nabla_yX_1^a=((\nabla v_1^a)\circ X_1^a)\nabla_yX_1^a,\\
			\p_t^2\nabla_yX_1^a=
			((\nabla e_1^a-\nabla^2 h_1^a)\circ X_1^a)\nabla_yX_1^a .
		\end{gathered}
	\end{equation}
	In view of \eqref{eq:appendix-seed-flow-time-identities},
	\eqref{eq:seed-approximate-flow-Jacobians} and
	\eqref{eq:appendix-seed-flow-second-derivative}, a further application of
	\eqref{eq:appendix-seed-flow-state-derivatives} and
	\eqref{eq:appendix-seed-flow-residual-derivatives} yields
	\begin{equation}\label{eq:appendix-seed-flow-time-derivatives}
		\begin{aligned}
			\norm{(\p_t\nabla_yX_1^a,\p_t^2\nabla_yX_1^a)}
			_{L^\infty_tW_y^{1,\infty}}
			&\ls \norm{(\nabla v_1^a,\nabla e_1^a-\nabla^2h_1^a)}_{L^\infty_{t,x}}
			\bigl(\norm{\nabla_yX_1^a}_{L^\infty_{t,y}}
			+\norm{\nabla_y^2X_1^a}_{L^\infty_{t,y}}\bigr)\\
			&\quad+\norm{(\nabla^2 v_1^a,\nabla^2e_1^a-\nabla^3h_1^a)}_{L^\infty_{t,x}}
			\norm{\nabla_yX_1^a}_{L^\infty_{t,y}}^2\\
			&\ls L_1^{C_{N_1}}\lambda_1^2(\lambda_1 L_1^C+L_1^{2C})
			\ls L_1^{C_{N_1}}\lambda_1^3 .
		\end{aligned}
	\end{equation}
	It follows from \eqref{eq:seed-approximate-state} and
	\eqref{eq:seed-approximate-density-residuals} that
	$\norm{\rho_1^a}_{L^\infty_{t,x}}\ls1$ and
	$\nabla\rho_1^a=(\rho_1^a)^3\nabla h_1^a$.
	Combining \eqref{eq:appendix-seed-flow-state-derivatives} and
	\eqref{eq:seed-approximate-flow-Jacobians} with the chain rule gives
	\begin{equation}\label{eq:appendix-seed-flow-composed-derivatives}
		\begin{aligned}
			&\norm{((\nabla v_1^a)\circ X_1^a,(\nabla^2h_1^a)\circ X_1^a,
				\rho_1^a\circ X_1^a,\rho_1^a(0))}
			_{L^\infty_tW_y^{1,\infty}}\\
			&\ls \norm{(\nabla v_1^a,\nabla^2h_1^a,\rho_1^a)}_{L^\infty_tW_x^{1,\infty}}
			(1+\norm{\nabla_yX_1^a}_{L^\infty_{t,y}})
			\ls L_1^{C_{N_1}}\lambda_1^2 .
		\end{aligned}
	\end{equation}
	By \eqref{eq:seed-approximate-flow-Jacobians},
	\eqref{eq:appendix-seed-flow-second-derivative},
	\eqref{eq:appendix-seed-flow-inverse-derivative},
	\eqref{eq:appendix-seed-flow-time-derivatives} and
	\eqref{eq:appendix-seed-flow-composed-derivatives},
	both left-hand sides of \eqref{eq:seed-approximate-flow-jets} are bounded above by
	$L_1^{C_{N_1}}\lambda_1^3$.
	Choosing $\Lambda$ sufficiently large so that $L_1^{C_{N_1}}\lambda_1^3\le\lambda_1^{10}$
	proves \eqref{eq:seed-approximate-flow-jets}.
\end{proof}

\subsection{Proof of Lemma~\ref{lem:seed-allorder-background}}\label{subsec:appendix-proof-seed-allorder-background}

\begin{proof}
	By Lemma~\ref{lem:physical-profiles}, both components of $(v_1^a,h_1^a)$ are supported in $B(0,C(1+T_1))$ for $0\le t\le T_1$.
	Due to $R_1\ge\max\{1,T_1\}$, one has $\varpi_{R_1}\ls1$ on $B(0,C(1+T_1))$. Using also \eqref{eq:app2-weight-relative-derivatives} yields
	\begin{equation}\label{eq:appendix-seed-background-weight-derivatives}
		\sup_{|x|\le C(1+T_1)}|\nabla^\beta\varpi_{R_1}(x)|
		\le C^{|\beta|+1}|\beta|!R_1^{-|\beta|}.
	\end{equation}
	
	It follows from \eqref{eq:physical-leading-derivative-bounds} that
	for $|\alpha|\ge1$ and $0\le r\le2$, the derivative $\nabla_x^\alpha\p_t^r\phi_1$
	satisfies the bound in \eqref{eq:app2-phase-graph-data-phase} with $A=0$.
	When $|\alpha|=0$ and $r=1,2$, the equation \eqref{eq:physical-phase} gives
	$\p_t^r\phi_1=-\p_t^{r-1}(v_0\cdot\nabla\phi_1)$,
	and the same estimate follows by applying \eqref{eq:physical-base-spatial-Gevrey} and the Sobolev embedding.
	
	Let $0\le r\le2$ and $k=r+|\alpha|$.
	Using \eqref{eq:approx-1}, followed by \eqref{eq:physical-base-spatial-Gevrey},
	\eqref{eq:seed-profile-derivative-grades} and \eqref{eq:app2-phase-graph-jets}, one obtains
	\begin{equation}\label{eq:appendix-seed-background-unweighted-derivatives}
		\begin{aligned}
			&\lambda_1^{-k}
			\norm{\p_t^r\nabla_x^\alpha(v_1^a,h_1^a)}_{C_tL_x^2}\\
			&\le \lambda_1^{-k}
			\norm{\p_t^r\nabla_x^\alpha(v_0,h_0)}_{C_tL_x^2}
			+\sum_{n=1}^{N_1}\lambda_1^{-n-k}
			\|\p_t^r\nabla_x^\alpha
				\bigl(V_{n,1}(t,x,\lambda_1\phi_1(t,x))\bigr)\|_{C_tL_x^2}\\
			&\le L_1^{C_{N_1}(k+1)}(k!)^2
			\big(1+\sum_{n=1}^{N_1}\lambda_1^{-n}\big)\\
			&\le L_1^{C_{N_1}(k+1)}(k!)^2 .
		\end{aligned}
	\end{equation}
	
	By \eqref{eq:appendix-seed-background-weight-derivatives} and
	\eqref{eq:appendix-seed-background-unweighted-derivatives},
	together with the Leibniz formula, one has
	\begin{equation}\label{eq:appendix-seed-background-weighted-derivatives}
		\begin{aligned}
			&\lambda_1^{-k}
			\norm{\p_t^r\nabla_x^\alpha\bigl(\varpi_{R_1}(v_1^a,h_1^a)\bigr)}_{C_tL_x^2}\\
			&\le\sum_{\beta\le\alpha}\binom{\alpha}{\beta}
			C^{|\beta|+1}|\beta|!R_1^{-|\beta|}\lambda_1^{-k}
			\|\p_t^r\nabla_x^{\alpha-\beta}(v_1^a,h_1^a)\|_{C_tL_x^2}\\
			&\le\sum_{\beta\le\alpha}\binom{\alpha}{\beta}
			C^{|\beta|+1}|\beta|!(\lambda_1R_1)^{-|\beta|}
			L_1^{C_{N_1}(k-|\beta|+1)}((k-|\beta|)!)^2\\
			&\le L_1^{C_{N_1}(k+1)}(k!)^2,
		\end{aligned}
	\end{equation}
	where $\lambda_1R_1\ge1$,
	$|\beta|!((k-|\beta|)!)^2\le(k!)^2$ and
	$\sum_{\beta\le\alpha}\binom{\alpha}{\beta}=2^{|\alpha|}$ are used in the last step.
	
	Take $b=b_1+6+m$. Combining \eqref{eq:seed-correction-scale-norms-solution} and
	\eqref{eq:app2-scaled-sobolev-integer-expansion} and then using
	\eqref{eq:appendix-seed-background-weighted-derivatives} and \eqref{eq:app2-gevrey-shift} yield
	\begin{equation}\label{eq:appendix-seed-finite-order-background}
		\begin{aligned}
			\norm{(v_1^a,h_1^a)}_{E_{b_1+6+m}}
			&\le 2^b\max_{0\le r\le2}\sum_{|\alpha|\le b-r}
			\lambda_1^{-r-|\alpha|}
			\norm{\p_t^r\nabla_x^\alpha\bigl(\varpi_{R_1}(v_1^a,h_1^a)\bigr)}_{C_tL_x^2}\\
			&\le 2^b\binom{b+3}{3}L_1^{C_{N_1}(b+1)}(b!)^2
			\le L_1^{C_{N_1,b_1}(m+1)}(m!)^2 .
		\end{aligned}
	\end{equation}
	
	Take $\underline\Lambda(N_1,b_1+6)\ge C_{N_1,b_1}$.
	Then one deduces from \eqref{eq:physical-seed-parameter-choice}, \eqref{eq:seed-allorder-norms}
	and \eqref{eq:appendix-seed-finite-order-background} that
	\begin{equation*}
		\begin{aligned}
			\norm{(v_1^a,h_1^a)}_{\mathcal E_1}
			&=\sup_{m\ge0}
			\f{\norm{(v_1^a,h_1^a)}_{E_{b_1+6+m}}}
			{\lambda_1^m(m!)^2e^{G_1m^{16}}}\\
			&\le L_1^{C_{N_1,b_1}}\sup_{m\ge0}
			\big(\f{L_1^{C_{N_1,b_1}}}{\lambda_1}\big)^m e^{-G_1m^{16}}
			\le \lambda_1\le e^{G_1},
		\end{aligned}
	\end{equation*}
	which is \eqref{eq:seed-allorder-background}.
\end{proof}

\subsection{Proof of Lemma~\ref{lem:seed-displacement-contraction}}\label{subsec:appendix-displacement-pressure}

\begin{proof}
In what follows, $L^2_{t,x}$ and $L^\infty_{t,x}$ are taken over $[0,T_1]\times\R^3$, and
$LE=LE([0,T_1])$, $LE^*=LE^*([0,T_1])$ (the definition of $LE$ and $LE^*$ see \eqref{eq:app2-annular-norms}).
By \eqref{eq:app2-scaled-embedding} and \eqref{eq:seed-correction-scale-norms-solution},
for $g\in E_{b_1+6}$ and $r+|\alpha|\le2$ one has
\begin{equation}\label{eq:appendix-seed-contraction-embedding}
 \begin{aligned}
 \norm{\varpi_{R_1}\p_t^r\nabla^\alpha g}_{L^\infty_{t,x}}
 &\ls_{b_1}\lambda_1^{|\alpha|+\frac32}
 \norm{\varpi_{R_1}\p_t^r g}_{C_tH^{b_1+6-r}_{\lambda_1}}
 \le C_{b_1}\lambda_1^{r+|\alpha|+\frac32}\norm g_{E_{b_1+6}} .
 \end{aligned}
\end{equation}
Applying \eqref{eq:appendix-seed-contraction-embedding} to $g=z$
and using \eqref{eq:seed-Newton-neighborhood} and \eqref{eq:seed-approximate-state},
one obtains that for $\gamma_{b_1}$ and $L_1$ sufficiently large
\begin{equation}\label{eq:appendix-seed-contraction-state}
 \f12\le1-2h_1^a\le\f32,\quad
 \f13\le1-2h\le3,\quad |v|\le\f23\sqrt{1-2h}.
\end{equation}
It follows from Lemma~\ref{lem:physical-profiles} and $z\in\mathcal E_{\mathfrak a}^0$ that
$v$ is odd and $h$ is even.

Set $m=0$ in \eqref{eq:seed-allorder-norms}.
Combining \eqref{eq:seed-allorder-background} and \eqref{eq:appendix-seed-contraction-embedding}
and then using \eqref{eq:seed-approximate-density-residuals} and \eqref{eq:physical-residual-map} yield
\begin{equation}\label{eq:appendix-seed-contraction-background-coefficients}
 \begin{aligned}
 \max_{r+|\alpha|\le2}
 \norm{\p_t^r\nabla^\alpha(v_1^a,h_1^a)}_{L^\infty_{t,x}}
 +\norm{\nabla v}_{L^\infty_{t,x}}+\norm{\mathfrak m_1^a}_{L^\infty_{t,x}}
 \le e^{C_{b_1}G_1}.
 \end{aligned}
\end{equation}

Write $\mathbf\Omega_1^a=\mathbf\Omega|_{z=0}$.
In view of \eqref{eq:seed-linear-background} and \eqref{eq:physical-residual-map},
first write $\mathfrak m=\Div v+\f{Dh}{1-2h}$ and
$\widetilde{\mathbf H}=\mathfrak m\nabla v-\nabla(Dv)$,
then subtract the corresponding expressions at $z=0$ to obtain
\begin{equation}\label{eq:appendix-seed-contraction-coefficient-differences}
 \begin{aligned}
 \mathfrak m-\mathfrak m_1^a
 &=\Div z_v+\f{Dz_h+z_v\cdot\nabla h_1^a+2z_h(\mathfrak m_1^a-\Div v_1^a)}
 {1-2h},\\
 \widetilde{\mathbf H}-\widetilde{\mathbf H}^a
 &=(\mathfrak m-\mathfrak m_1^a)\nabla v+\mathfrak m_1^a\nabla z_v
 -\nabla\bigl(Dz_v+z_v\cdot\nabla v_1^a\bigr).
 \end{aligned}
\end{equation}
By the identities $\p_{t,x}(\rho-\rho_1^a)=\rho^3\p_{t,x}z_h+
(\rho^3-(\rho_1^a)^3)\p_{t,x}h_1^a$ and
$\mathbf\Omega-\mathbf\Omega_1^a=\nabla z_v-(\nabla z_v)^{\mathsf T}$,
followed by \eqref{eq:appendix-seed-contraction-state},
\eqref{eq:appendix-seed-contraction-coefficient-differences},
\eqref{eq:appendix-seed-contraction-background-coefficients} and
\eqref{eq:appendix-seed-contraction-embedding} together with the mean value theorem, one has
\begin{equation}\label{eq:appendix-seed-contraction-radial-increment}
 \begin{aligned}
 &|\p_{t,x}[(v,\rho)-(v_1^a,\rho_1^a)]|
 +|\mathbf\Omega-\mathbf\Omega_1^a|+|\mathfrak m-\mathfrak m_1^a|\\
 &\ls |\p_{t,x}z|
  +\bigl(1+|\p_{t,x}h_1^a|+|\mathfrak m_1^a-\Div v_1^a|\bigr)|z|
 \le e^{C_{b_1}G_1}\norm z_{E_{b_1+6}}\varpi_{R_1}^{-1}.
 \end{aligned}
\end{equation}
Starting from \eqref{eq:appendix-seed-contraction-coefficient-differences}
and applying \eqref{eq:appendix-seed-contraction-radial-increment},
\eqref{eq:appendix-seed-contraction-background-coefficients} and
\eqref{eq:appendix-seed-contraction-embedding} together with the Leibniz formula, we obtain
\begin{equation}\label{eq:appendix-seed-contraction-Hessian-increment}
 \begin{aligned}
 |\widetilde{\mathbf H}-\widetilde{\mathbf H}^a|
 &\ls |\mathfrak m-\mathfrak m_1^a||\nabla v|
 +\bigl(|\mathfrak m_1^a|+|\nabla v|+|\nabla v_1^a|\bigr)|\nabla z_v|\\
 &\quad+|\nabla\p_t z_v|+|v||\nabla^2 z_v|+|z_v||\nabla^2 v_1^a|\\
 &\le e^{C_{b_1}G_1}\norm z_{E_{b_1+6}}\varpi_{R_1}^{-1}.
 \end{aligned}
\end{equation}
The bounds \eqref{eq:appendix-seed-contraction-radial-increment},
\eqref{eq:appendix-seed-contraction-Hessian-increment} and
\eqref{eq:physical-seed-parameter-choice-weighted-parameters},
combined with $T_1\le R_1$, give
\begin{equation}\label{eq:seed-linear-curvature-stability}
 \begin{aligned}
 \norm{\mathfrak m-\mathfrak m_1^a}_{L^1_tL^\infty_x}
 +T_1^2\|\widetilde{\mathbf H}-\widetilde{\mathbf H}^a\|_{L^\infty_{t,x}}
 \le (T_1+T_1^2)e^{C_{b_1}G_1}\norm z_{E_{b_1+6}}
 \le e^{C_{b_1}G_1}\norm z_{E_{b_1+6}} .
 \end{aligned}
\end{equation}
All the constants $C_{b_1}$ above are independent of $N_1,\Lambda$ and $L_1$.

In view of \eqref{eq:seed-radial-coefficients} and \eqref{eq:appendix-seed-contraction-radial-increment},
one can take the bounded, nonnegative, nonincreasing radial envelope as
\begin{equation}\label{eq:appendix-seed-contraction-radial-envelope}
 \begin{gathered}
 B(r)=CB_1^a(r)+e^{C_{b_1}G_1}\norm z_{E_{b_1+6}}
 \big\langle r/R_1\big\rangle^{-5/4},\quad r\ge0,\\
 |\p_{t,x}(v,\rho)|+|\mathbf\Omega|+|\mathfrak m|\le B(|x|).
 \end{gathered}
\end{equation}
Write $N_B=\norm B_{L^1(0,\infty)}+T_1^{3/4}\norm B_{L^4(0,\infty)}$.
Changing variables in the second term of \eqref{eq:appendix-seed-contraction-radial-envelope}
and then using \eqref{eq:seed-radial-smallness} and \eqref{eq:seed-Newton-neighborhood} yield
\begin{equation}\label{eq:appendix-seed-contraction-radial-smallness}
 \begin{aligned}
 N_B
 &\ls \ve_1+L_1^{-498}+\ve_1^{1/4}L_1^{753/2}
 +(R_1+T_1^{3/4}R_1^{1/4})e^{C_{b_1}G_1}\norm z_{E_{b_1+6}}\\
 &\ls \ve_1+L_1^{-498}+\ve_1^{1/4}L_1^{753/2}
 +e^{-(\gamma_{b_1}-C_{b_1})G_1}\le n_* ,
 \end{aligned}
\end{equation}
where $L_1$ and $\gamma_{b_1}$ are taken sufficiently large.
Taking $T=T_1$ in \eqref{eq:app2-radial-moments}, one deduces from the definition of $N_B$ that
\begin{equation}\label{eq:appendix-seed-contraction-radial-interpolation}
 T_1^{1/2}\norm B_{L^2(0,\infty)}\le N_B,\quad
 T_1^{3/2}\norm{B^2}_{L^2(0,\infty)}\le N_B^2.
\end{equation}

The two estimates for the source terms below \eqref{eq:seed-linear-displacement-weak-bilinear-form} give
\begin{equation}\label{eq:appendix-seed-contraction-mass-bounds}
 \norm{\mathfrak m_1^a}_{L^1_tL^\infty_x}\le1,\quad
 \norm{\mathfrak m-\mathfrak m_1^a}_{L^1_tL^\infty_x}\le\f1{16}.
\end{equation}
Substituting the bound $\norm{\mathfrak m}_{L^1_tL^\infty_x}\le\f{17}{16}$ from \eqref{eq:appendix-seed-contraction-mass-bounds} into \eqref{eq:appendix-flow-poincare}.
Then combining this with the coercivity estimate below \eqref{eq:seed-linear-displacement-weak-bilinear-form} yields
\begin{equation}\label{eq:appendix-seed-contraction-displacement-energy}
 \norm{\xi}_{\mathscr H_\rho}\le\f{T_1}{\pi}e^{17/32}\norm{\xi}_{\cV},\quad
 a_\rho(\xi,\xi)\ge\f12\norm{\xi}_{\cV}^2.
\end{equation}

In the first equation of \eqref{eq:seed-linear-acoustic-step}, the contribution of
$u_1-u_2$ to the difference of the source terms is
$-\Psi_\rho\big[(2\nabla v-\mathfrak m\mathbf I_3)(u_1-u_2)\big]$.
Applying \eqref{eq:seed-linear-displacement-definition} to $u_1$ and $u_2$ gives
\begin{equation*}
	\begin{aligned}
		(2\nabla v-\mathfrak m\mathbf I_3)(u_1-u_2)
		=(2\nabla v-\mathfrak m\mathbf I_3)(D+\mathfrak m)(\xi_1-\xi_2)
		-(2\nabla v-\mathfrak m\mathbf I_3)(\nabla v)(\xi_1-\xi_2).
	\end{aligned}
\end{equation*}
By \eqref{eq:appendix-seed-contraction-radial-envelope},
\eqref{eq:app2-annular-multiplier-l2-to-dual} and
\eqref{eq:appendix-seed-contraction-displacement-energy}, followed by
\eqref{eq:appendix-seed-contraction-radial-interpolation}, one obtains
\begin{equation}\label{eq:appendix-seed-contraction-acoustic-source}
 \begin{aligned}
 &\norm{(2\nabla v-\mathfrak m\mathbf I_3)(u_1-u_2)}_{LE^*}\\
 &\ls \norm{B(|x|)(D+\mathfrak m)(\xi_1-\xi_2)}_{LE^*}
 +\norm{B(|x|)^2(\xi_1-\xi_2)}_{LE^*}\\
 &\ls \norm B_{L^2(0,\infty)}\norm{(D+\mathfrak m)(\xi_1-\xi_2)}_{L^2_{t,x}}
 +\norm{B^2}_{L^2(0,\infty)}\norm{\xi_1-\xi_2}_{L^2_{t,x}}\\
 &\ls \bigl(\norm B_{L^2(0,\infty)}+T_1\norm{B^2}_{L^2(0,\infty)}\bigr)
 \norm{\xi_1-\xi_2}_{\cV}\\
 &\le C T_1^{-1/2}(N_B+N_B^2)\norm{\xi_1-\xi_2}_{\cV}.
 \end{aligned}
\end{equation}
It follows from \eqref{eq:appendix-seed-contraction-state},
\eqref{eq:appendix-seed-contraction-radial-envelope} and
\eqref{eq:appendix-seed-contraction-radial-smallness} that the background satisfies
\eqref{eq:app2-acoustic-coefficients}. An application of Lemma~\ref{lem:app2-mass-projection} gives
\begin{equation}\label{eq:appendix-seed-contraction-density-variation}
 \norm{\rho/\rho(t,0)-1}_{L^\infty_{t,x}}
 \le\sqrt3\norm B_{L^1(0,\infty)}\le\sqrt3 n_* .
\end{equation}

Applying one step of \eqref{eq:seed-linear-displacement-iteration} separately to
$\xi_1,\xi_2\in\cV$, with the same background $(v,h,\rho)$ and the same forcing $(f_v,f_\rho)$.
For $i=1,2$, set $u_i=(D+\mathfrak m)\xi_i-(\nabla v)\xi_i$ as in
\eqref{eq:seed-linear-displacement-definition}, and let $(\psi_i,\Delta_{\rho,i})$
solve \eqref{eq:seed-linear-acoustic-step} with $u=u_i$ and zero initial data.

Subtracting the equations for $i=2$ from those for $i=1$ cancels $f_v$ and $f_\rho$.
Thus $(\psi_1-\psi_2,-(\Delta_{\rho,1}-\Delta_{\rho,2}))$ satisfies
\eqref{eq:app2-acoustic-system} with zero initial data and source terms
\begin{equation*}
	f=-\Psi_\rho\big[\mathbf\Omega\nabla(\psi_1-\psi_2)
	+(2\nabla v-\mathfrak m\mathbf I_3)(u_1-u_2)\big],\quad
	G=-3\mathfrak m(\Delta_{\rho,1}-\Delta_{\rho,2}).
\end{equation*}
Applying \eqref{eq:app2-acoustic-energy} with $(f^0,G^0)=(0,0)$ and $(f^w,G^w)=(f,G)$.
Then by \eqref{eq:appendix-seed-contraction-density-variation} and \eqref{eq:app2-mass-projection-LE},
followed by \eqref{eq:appendix-seed-contraction-radial-envelope} and
\eqref{eq:app2-annular-multiplier-le-to-dual}, one obtains
\begin{equation}\label{eq:appendix-seed-contraction-acoustic-energy}
	\begin{aligned}
		&\norm{(\nabla(\psi_1-\psi_2),\Delta_{\rho,1}-\Delta_{\rho,2})}_{C_tL_x^2\cap LE}\\
		&\ls \norm{\mathbf\Omega\nabla(\psi_1-\psi_2)}_{LE^*}
		+\norm{(2\nabla v-\mathfrak m\mathbf I_3)(u_1-u_2)}_{LE^*}
		+\norm{3\mathfrak m(\Delta_{\rho,1}-\Delta_{\rho,2})}_{LE^*}\\
		&\ls \norm B_{L^1(0,\infty)}
		\norm{(\nabla(\psi_1-\psi_2),\Delta_{\rho,1}-\Delta_{\rho,2})}_{LE}
		+\norm{(2\nabla v-\mathfrak m\mathbf I_3)(u_1-u_2)}_{LE^*}.
	\end{aligned}
\end{equation}
By \eqref{eq:appendix-seed-contraction-radial-smallness},
$C\norm B_{L^1(0,\infty)}\le CN_B\le Cn_*\le\f12$ holds for $n_*$ sufficiently small.
Absorbing the first term on the right of \eqref{eq:appendix-seed-contraction-acoustic-energy}
and bounding the remaining term by \eqref{eq:appendix-seed-contraction-acoustic-source} give
\begin{equation}\label{eq:appendix-seed-contraction-acoustic-difference}
	\norm{(\nabla(\psi_1-\psi_2),\Delta_{\rho,1}-\Delta_{\rho,2})}_{C_tL_x^2\cap LE}
	\ls T_1^{-1/2}(N_B+N_B^2)\norm{\xi_1-\xi_2}_{\cV}.
\end{equation}

For $i=1,2$, the displacement $\widetilde\xi_i$ obtained from $\xi_i$ in
\eqref{eq:seed-linear-displacement-iteration} solves \eqref{eq:seed-linear-displacement-weak-equation}
with $F=f_v-\mathbf\Omega\nabla\psi_i$.
Subtract the two weak equations, take $\zeta=\widetilde\xi_1-\widetilde\xi_2$,
and use \eqref{eq:seed-linear-displacement-weak-linear-form}.
By \eqref{eq:appendix-seed-contraction-displacement-energy} and $|\mathbf\Omega(t,x)|\le B(|x|)$,
then by \eqref{eq:app2-annular-multiplier-le-to-l2},
\eqref{eq:appendix-seed-contraction-radial-interpolation} and
\eqref{eq:appendix-seed-contraction-acoustic-difference}, one obtains
\begin{equation*}
	\begin{aligned}
		\|\widetilde\xi_1-\widetilde\xi_2\|_{\cV}^2
		&\le 2a_\rho(\widetilde\xi_1-\widetilde\xi_2,\widetilde\xi_1-\widetilde\xi_2)\\
		&=2\int_0^{T_1}\!\!\int_{\R^3}\rho\,\mathbf\Omega\nabla(\psi_1-\psi_2)
		\cdot(\widetilde\xi_1-\widetilde\xi_2)\dd x\dd t\\
		&\ls T_1\norm{B(|x|)\nabla(\psi_1-\psi_2)}_{L^2_{t,x}}
		\|\widetilde\xi_1-\widetilde\xi_2\|_{\cV}\\
		&\ls T_1\norm B_{L^2(0,\infty)}\norm{\nabla(\psi_1-\psi_2)}_{LE}
		\|\widetilde\xi_1-\widetilde\xi_2\|_{\cV}\\
		&\ls T_1^{1/2}N_B\,T_1^{-1/2}(N_B+N_B^2)
		\|\xi_1-\xi_2\|_{\cV}\|\widetilde\xi_1-\widetilde\xi_2\|_{\cV}\\
		&=N_B^2(1+N_B)\norm{\xi_1-\xi_2}_{\cV}\|\widetilde\xi_1-\widetilde\xi_2\|_{\cV}.
	\end{aligned}
\end{equation*}
Cancel $\|\widetilde\xi_1-\widetilde\xi_2\|_{\cV}$ when it is positive.
Using $N_B\le n_*$ from \eqref{eq:appendix-seed-contraction-radial-smallness}
and choosing $n_*$ so that $Cn_*^2(1+n_*)\le\f12$ yield
\begin{equation*}
	\|\widetilde\xi_1-\widetilde\xi_2\|_{\cV}
	\le Cn_*^2(1+n_*)\norm{\xi_1-\xi_2}_{\cV}
	\le\f12\norm{\xi_1-\xi_2}_{\cV},
\end{equation*}
which is \eqref{eq:seed-displacement-contraction}.
\end{proof}

\subsection{Proof of Lemma~\ref{lem:seed-unweighted-right-inverse}}\label{subsec:appendix-proof-seed-unweighted-right-inverse}

\begin{proof}
In what follows, $L^2_{t,x}$ and $L^\infty_{t,x}$ are taken over $[0,T_1]\times\R^3$, and
$LE=LE([0,T_1])$. Retain $B$ and $N_B$ from \eqref{eq:appendix-seed-contraction-radial-envelope} and \eqref{eq:appendix-seed-contraction-radial-smallness}.
By \eqref{eq:appendix-seed-contraction-state}, the norms of $\mathscr H_\rho$ and
$L^2_{t,x}$ are uniformly equivalent.

In \eqref{eq:seed-linear-displacement-iteration}, taking $\xi^{(0)}=0$
so that $u^{(0)}=0$. The estimate \eqref{eq:app2-acoustic-step} gives
\begin{equation}\label{eq:appendix-linear-first-acoustic}
 \|(\nabla\psi^{(0)},\Delta_\rho^{(0)})\|_{C_tL_x^2\cap LE}
 \ls \sqrt{T_1}\norm{(f_v,f_\rho)}_{L^2_{t,x}} .
\end{equation}
Taking $\zeta=\xi^{(1)}$ in \eqref{eq:seed-linear-displacement-weak-equation} satisfied by $\xi^{(1)}$.
Then using \eqref{eq:appendix-seed-contraction-displacement-energy} and
\eqref{eq:app2-annular-multiplier-le-to-l2}, followed by
\eqref{eq:appendix-seed-contraction-radial-interpolation} and
\eqref{eq:appendix-linear-first-acoustic}, one obtains
\begin{equation}\label{eq:appendix-linear-first-displacement}
 \begin{aligned}
 \|\xi^{(1)} \|_{\cV}^2
 &\le -2\int_0^{T_1}\!\!\int_{\R^3}
 \rho\bigl(f_v-\mathbf\Omega\nabla\psi^{(0)}\bigr)\cdot\xi^{(1)}\,\dd x\dd t\\
 &\ls T_1\bigl(\norm{f_v}_{L^2_{t,x}}
    + \|B\|_{L^2(0,\infty)} \|\nabla\psi^{(0)}\|_{LE}\bigr)
     \|\xi^{(1)}\|_{\cV}\\
 &\ls T_1(1+N_B) \|(f_v,f_\rho)\|_{L^2_{t,x}} \|\xi^{(1)} \|_{\cV}.
 \end{aligned}
\end{equation}
Combining \eqref{eq:seed-displacement-contraction} and \eqref{eq:appendix-linear-first-displacement} yields
\begin{equation}\label{eq:appendix-linear-fixed-displacement}
 \norm{\xi}_{\cV}
 \le\sum_{m\ge0} \|\xi^{(m+1)}-\xi^{(m)}\|_{\cV}
 \le\sum_{m\ge0}2^{-m} \|\xi^{(1)}\|_{\cV}
 \ls T_1\norm{(f_v,f_\rho)}_{L^2_{t,x}}.
\end{equation}
In \eqref{eq:appendix-seed-contraction-acoustic-difference}, take
$\xi_1=\xi$ and $\xi_2=0$. It then follows from \eqref{eq:appendix-linear-first-acoustic}
and \eqref{eq:appendix-linear-fixed-displacement} that
\begin{equation}\label{eq:appendix-linear-zero-energy}
 \begin{aligned}
 &T_1^{-1/2}\norm{\xi}_{\cV}+ \|(\nabla\psi,\Delta_\rho) \|_{C_tL_x^2\cap LE}\\
 &\le T_1^{-1/2}\norm{\xi}_{\cV}
 + \|(\nabla\psi^{(0)},\Delta_\rho^{(0)}) \|_{C_tL_x^2\cap LE}\\
 &\quad+ \|(\nabla(\psi-\psi^{(0)}),\Delta_\rho-\Delta_\rho^{(0)})\|_{C_tL_x^2\cap LE}\\
 &\ls \sqrt{T_1}\norm{(f_v,f_\rho)}_{L^2_{t,x}}
 +(1+N_B+N_B^2)T_1^{-1/2}\norm{\xi}_{\cV}\\
 &\ls \sqrt{T_1}\norm{(f_v,f_\rho)}_{L^2_{t,x}}.
 \end{aligned}
\end{equation}

By \eqref{eq:seed-linear-displacement-definition},
\eqref{eq:appendix-seed-contraction-displacement-energy} and
\eqref{eq:appendix-linear-fixed-displacement}, one has
\begin{equation}\label{eq:appendix-linear-zero-velocity}
 \begin{aligned}
 \norm{u}_{L^2_{t,x}}
 &\le \norm{(D+\mathfrak m)\xi}_{L^2_{t,x}}
     +\norm{\nabla v}_{L^\infty_{t,x}}\norm{\xi}_{L^2_{t,x}}\\
 &\ls (1+T_1\norm{\nabla v}_{L^\infty_{t,x}})\norm{\xi}_{\cV}\\
 &\ls T_1(1+T_1\norm{\nabla v}_{L^\infty_{t,x}})\norm{(f_v,f_\rho)}_{L^2_{t,x}} .
 \end{aligned}
\end{equation}
In Lemma~\ref{lem:app2-velocity-time-trace}, take $F_1=0$,
$F_0=f_v-\mathbf\Omega\nabla\psi$ and $\mathbf B=\nabla v$.
In view of \eqref{eq:app2-velocity-time-trace-equation}, \eqref{eq:app2-mass-projection-L2}
and \eqref{eq:app2-annular-multiplier-le-to-l2}, a further application of
\eqref{eq:appendix-seed-contraction-radial-interpolation}
and \eqref{eq:appendix-linear-zero-energy} gives
\begin{equation}\label{eq:appendix-linear-zero-material-velocity}
 \begin{aligned}
 \norm{Du}_{L^2_{t,x}}
 &\ls \norm{f_v-\mathbf\Omega\nabla\psi-(\nabla v)u}_{L^2_{t,x}}
       +\norm{(\nabla v-\mathfrak m\mathbf I_3)u}_{L^2_{t,x}}\\
 &\ls \norm{f_v}_{L^2_{t,x}}+\norm B_{L^2(0,\infty)}\norm{\nabla\psi}_{LE}
      +\norm{(\nabla v,\mathfrak m)}_{L^\infty_{t,x}}\norm{u}_{L^2_{t,x}}\\
 &\ls \norm{(f_v,f_\rho)}_{L^2_{t,x}}
      +\norm{(\nabla v,\mathfrak m)}_{L^\infty_{t,x}}\norm{u}_{L^2_{t,x}} .
 \end{aligned}
\end{equation}
The estimate \eqref{eq:appendix-seed-contraction-mass-bounds} and the triangle inequality imply that
\begin{equation}\label{eq:appendix-linear-zero-trace-mass-smallness}
 \norm{\mathfrak m}_{L^1_tL_x^\infty}\le1+\f1{16}.
\end{equation}
Substituting \eqref{eq:appendix-linear-zero-trace-mass-smallness},
\eqref{eq:appendix-linear-zero-velocity} and
\eqref{eq:appendix-linear-zero-material-velocity} into
\eqref{eq:app2-velocity-time-trace} and then using \eqref{eq:appendix-linear-zero-energy}, one obtains
\begin{equation}\label{eq:appendix-linear-zero-trace}
 \begin{aligned}
 \norm{(w,\Delta_\rho)}_{C_tL_x^2}
 &\le \norm{u}_{C_tL_x^2}+\norm{(\nabla\psi,\Delta_\rho)}_{C_tL_x^2}\\
 &\ls T_1^{-1/2}\norm{u}_{L^2_{t,x}}
     +T_1^{1/2}\norm{Du}_{L^2_{t,x}}
     +\norm{(\nabla\psi,\Delta_\rho)}_{C_tL_x^2}\\
 &\ls \sqrt{T_1}\bigl(1+T_1\norm{(\nabla v,\mathfrak m)}_{L^\infty_{t,x}}\bigr)^2
 \norm{(f_v,f_\rho)}_{L^2_{t,x}} .
 \end{aligned}
\end{equation}

Using \eqref{eq:appendix-seed-contraction-radial-envelope} and
\eqref{eq:seed-approximate-radial-envelope}, followed by \eqref{eq:seed-Newton-neighborhood}
and the choices \eqref{eq:physical-seed-parameter-choice-scales} and
\eqref{eq:physical-seed-parameter-choice-weighted-parameters}, we obtain
\begin{equation}\label{eq:appendix-linear-zero-uniform-coefficients}
 \begin{aligned}
 T_1\norm{(\nabla v,\mathfrak m)}_{L^\infty_{t,x}}
 &\ls T_1\ve_1\bigl(1+\lambda_1^{-2}L_1^{C_{N_1}}+L_1^{1000}\bigr)
    +T_1e^{-(\gamma_{b_1}-C_{b_1})G_1}\\
 &\ls L_1^{502}+1\ls L_1^{502},
 \end{aligned}
\end{equation}
where the bounds used are $\lambda_1^{-2}L_1^{C_{N_1}}\le1$, $T_1\le R_1$ and
$\gamma_{b_1}\ge C_{b_1}+2$.
Substituting \eqref{eq:appendix-linear-zero-uniform-coefficients} into
\eqref{eq:appendix-linear-zero-trace}. On the basis of \eqref{eq:seed-linear-density-inverse},
taking $\varkappa_1=C(1+\sqrt{T_1}(1+L_1^{502})^2)$ independent of $z$,
with $C\ge1$ sufficiently large. This gives \eqref{eq:seed-right-inverse-zeroth-order-estimate}.

It follows from \eqref{eq:physical-seed-parameter-choice-scales} and \eqref{eq:physical-seed-parameter-choice-weighted-parameters} that
\begin{equation*}
 \begin{gathered}
 \varkappa_1\ls 1+\ve_1^{-1/2}L_1^{-249}L_1^{1004}
 \ls \ve_1^{-1/2}L_1^{755},\\
 \f{\varkappa_1\sqrt{T_1}}{R_1}
 \ls \ve_1^{-1/2}L_1^{755}\,\ve_1^{-1/2}L_1^{-249}\,\ve_1^2
 =\ve_1L_1^{506},
 \end{gathered}
\end{equation*}
which is \eqref{eq:seed-right-inverse-zeroth-order-constants}.
\end{proof}

\subsection{Proof of Lemma~\ref{lem:seed-uniform-Newton-neighborhood}}\label{subsec:appendix-proof-seed-uniform-Newton-neighborhood}

\begin{proof}
Taking $(T,R,\lambda,b^*,G)=(T_1,R_1,\lambda_1,b_1+6,G_1)$.
Throughout the proof, the related time norms are taken over $[0,T]$ and spatial norms over $\R^3$.
For the fixed point $(\widetilde w,\widetilde{\Delta_\rho})$ of \eqref{eq:seed-linear-weighted-inverse-construction}, take
\begin{equation*}
 \psi=\Psi_\rho[\widetilde w],\quad u=\widetilde w-\nabla\psi.
\end{equation*}
Let $\xi$ be the displacement chosen for the unweighted right inverse in \eqref{eq:seed-linear-weighted-inverse-construction}.
By \eqref{eq:seed-linear-mass-projection}, \eqref{eq:seed-linear-displacement-definition}
and \eqref{eq:seed-linear-displacement-step-constraints}, one has
\begin{equation}\label{eq:appendix-linear-weighted-constraints}
 \Div(\rho u)=\Div(\rho\xi)=0,\quad
 \xi(0)=\xi(T)=0,\quad u=(D+\mathfrak m)\xi-(\nabla v)\xi.
\end{equation}

Substituting $\widetilde w=u+\nabla\psi$ into \eqref{eq:seed-linear-weighted-density}.
Then using $D\nabla\psi=\nabla D\psi-(\nabla v)^{\mathsf T}\nabla\psi$ and
$\beta=D\psi+\rho^{-3}\widetilde{\Delta_\rho}$ yield the first and third equations below.
The second equation follows from \eqref{eq:seed-linear-mass-divergence} and \eqref{eq:seed-linear-mass-projection}.
\begin{subequations}\label{eq:appendix-weighted-split}
 \begin{gather}
 \begin{aligned}
 Du+(\nabla v)u+\nabla\beta
 =\varpi_R f_v-\mathbf\Omega\nabla\psi+(v\cdot\nabla\log\varpi_R)\widetilde w
+\rho^{-3}\widetilde{\Delta_\rho}\nabla\log\varpi_R,
 \end{aligned}\label{eq:appendix-weighted-split-momentum}\\
 \begin{aligned}
 \beta=\Psi_\rho\bigl[\varpi_R f_v-\mathbf\Omega\nabla\psi-(2\nabla v-\mathfrak m\mathbf I_3)u
 +(v\cdot\nabla\log\varpi_R)\widetilde w
 +\rho^{-3}\widetilde{\Delta_\rho}\nabla\log\varpi_R\bigr],
 \end{aligned}\label{eq:appendix-weighted-split-potential}\\
 \begin{aligned}
 D\psi&=\beta-\rho^{-3}\widetilde{\Delta_\rho},\\
 \p_t\widetilde{\Delta_\rho}+\Div(\rho\nabla\psi+v\widetilde{\Delta_\rho})
 &=\varpi_R f_\rho+\rho\nabla\log\varpi_R\cdot\widetilde w
 +(v\cdot\nabla\log\varpi_R+3\mathfrak m)\widetilde{\Delta_\rho}.
 \end{aligned}\label{eq:appendix-weighted-split-acoustics}
 \end{gather}
\end{subequations}

The fixed point estimate below \eqref{gaomu-1} gives $ \|(\widetilde w,\widetilde{\Delta_\rho}) \|_{C_tL_x^2}\le2\varkappa_1\norm{\varpi_R(f_v,f_\rho)}_{L^2_{t,x}}$.
Applying also \eqref{eq:seed-linear-weight-commutator} and
\eqref{eq:seed-right-inverse-zeroth-order-constants}, one obtains
\begin{equation}\label{eq:appendix-linear-weighted-zero-source}
 \begin{aligned}
 & \|\varpi_R(f_v,f_\rho)+\operatorname{Comm}_R(\widetilde w,\widetilde{\Delta_\rho})\|_{L^2_{t,x}}\\
 &\ls\norm{\varpi_R(f_v,f_\rho)}_{L^2_{t,x}}
 +\f{\sqrt T}{R} \|(\widetilde w,\widetilde{\Delta_\rho}) \|_{C_tL_x^2}\\
 &\ls\bigl(1+\f{\varkappa_1\sqrt T}{R}\bigr)\norm{\varpi_R(f_v,f_\rho)}_{L^2_{t,x}}
 \ls\norm{\varpi_R(f_v,f_\rho)}_{L^2_{t,x}} .
 \end{aligned}
\end{equation}
Substituting \eqref{eq:appendix-linear-weighted-zero-source} into \eqref{eq:appendix-linear-zero-energy}.
Then using also \eqref{eq:appendix-seed-contraction-displacement-energy} and the fixed point estimate below \eqref{gaomu-1}
in the identity $u=\widetilde w-\nabla\psi$ yields
\begin{equation}\label{eq:appendix-linear-weighted-zero-state}
 \begin{aligned}
  \|(u,\nabla\psi,\widetilde{\Delta_\rho}) \|_{C_tL_x^2}
 +\norm{(D+\mathfrak m)\xi}_{L^2_{t,x}}+T^{-1}\norm{\xi}_{L^2_{t,x}}
 \ls(\varkappa_1+T+\sqrt T)\norm{\varpi_R(f_v,f_\rho)}_{L^2_{t,x}} .
 \end{aligned}
\end{equation}

It follows from \eqref{eq:seed-linear-displacement-definition} and
\eqref{eq:appendix-seed-contraction-displacement-energy} that
\begin{equation}\label{eq:appendix-weighted-displacement-small}
 \begin{aligned}
 &|\langle (v\cdot\nabla\log\varpi_R)u,\xi\rangle_\rho|\\
 &\le\norm{v\cdot\nabla\log\varpi_R}_{L^\infty_{t,x}}\norm{(D+\mathfrak m)\xi}_{\mathscr H_\rho}
 \norm{\xi}_{\mathscr H_\rho}
 +\norm{(v\cdot\nabla\log\varpi_R)\nabla v}_{L^\infty_{t,x}}\norm{\xi}_{\mathscr H_\rho}^2\\
 &\le C\bigl(T\norm{v\cdot\nabla\log\varpi_R}_{L^\infty_{t,x}}
 +T^2\norm{(v\cdot\nabla\log\varpi_R)\nabla v}_{L^\infty_{t,x}}\bigr)\norm{\xi}_{\cV}^2 .
 \end{aligned}
\end{equation}
In view of \eqref{eq:seed-approximate-state}, \eqref{eq:seed-Newton-neighborhood}
and \eqref{eq:appendix-seed-contraction-embedding}, one can choose $\gamma_{b_1}$ so that
$\norm v_{L^\infty_{t,x}}\ls\ve_1$.
Combining \eqref{eq:appendix-linear-zero-uniform-coefficients} and
\eqref{eq:physical-seed-parameter-choice} gives
\begin{equation}\label{eq:appendix-linear-weight-absorption}
 \begin{aligned}
 &T\norm{v\cdot\nabla\log\varpi_R}_{L^\infty_{t,x}}
 +T^2\norm{(v\cdot\nabla\log\varpi_R)\nabla v}_{L^\infty_{t,x}}\\
 &\ls \f{T}{R}\norm v_{L^\infty_{t,x}}\bigl(1+T\norm{\nabla v}_{L^\infty_{t,x}}\bigr)
 \ls \f{L_1^{-498}(1+L_1^{502})}{R_1}
 \ls \f{L_1^4}{R_1}.
 \end{aligned}
\end{equation}
Let $X$ be the flow of $v$. Differentiating $X(t,y)=X_1^a(t,Y(t,y))$ yields
\begin{equation}\label{eq:appendix-linear-relative-flow}
 Y(0,y)=y,\qquad
 \p_tY(t,y)=
 \bigl[(\nabla_y X_1^a)^{-1}(z_v\circ X_1^a)\bigr](t,Y(t,y)).
\end{equation}
By \eqref{eq:appendix-seed-contraction-embedding} and \eqref{eq:seed-Newton-neighborhood},
together with $\varpi_{R_1}\ge1$, one has $\norm{z_v}_{C_tW_x^{1,\infty}}\ls \lambda_1^{5/2}e^{-\gamma_{b_1}G_1}$.
Using also \eqref{eq:seed-approximate-flow-Jacobians} and \eqref{eq:seed-approximate-flow-jets}, we obtain
\begin{equation}\label{eq:appendix-linear-relative-flow-small}
 \begin{aligned}
 \int_0^{T_1}\norm{\nabla_y[(\nabla_y X_1^a)^{-1}(z_v\circ X_1^a)]}_{L_y^\infty}\dd t
\ls T_1(\lambda_1^{10}+L_1^{2C})\lambda_1^{5/2}e^{-\gamma_{b_1}G_1}
 \le\f12,
 \end{aligned}
\end{equation}
where $\gamma_{b_1}$ is increased in such a way that $\gamma_{b_1}$ still depends only on $b_1$.
It follows from \eqref{eq:appendix-linear-relative-flow}, \eqref{eq:appendix-linear-relative-flow-small}
and Gronwall's inequality that
$\norm{\nabla Y}_{L^\infty_{t,y}}+ \|(\nabla Y)^{-1} \|_{L^\infty_{t,y}}\le2e^{1/2}$.
Using $X(t)\circ X(s)^{-1}$ and \eqref{eq:seed-approximate-flow-Jacobians} yields
\begin{equation}\label{eq:appendix-linear-background-flow-Linfty}
 \sup_{0\le t,s\le T}
 \bigl(\norm{\nabla(X(t)\circ X(s)^{-1})}_{L^\infty}
    + \|\bigl(\nabla(X(t)\circ X(s)^{-1})\bigr)^{-1} \|_{L^\infty}\bigr)\ls L_1^C.
\end{equation}
Taking $m=8$ in \eqref{eq:seed-allorder-norms},
applying \eqref{eq:seed-allorder-background} and \eqref{eq:seed-Newton-neighborhood},
and then using \eqref{eq:seed-correction-scale-norms-solution}, one obtains
\begin{equation}\label{eq:appendix-linear-background-fixed-coefficients}
 \max_{0\le r\le2}\norm{\p_t^r(v,h)}_{C_tH_x^{b^*+6}}
 \ls_{b^*}\lambda_1^{b^*+8}\norm{(v,h)}_{E_{b^*+8}}
 \le e^{C_{b_1}G_1} .
\end{equation}
By \eqref{eq:appendix-linear-background-flow-Linfty},
\eqref{eq:appendix-linear-background-fixed-coefficients},
\eqref{eq:seed-right-inverse-zeroth-order-constants} and \eqref{eq:physical-seed-parameter-choice},
together with the Sobolev embedding, one can choose $2\le P\le e^{C_{b_1}G_1}$ such that
\begin{equation}\label{eq:appendix-linear-background-P}
 \begin{aligned}
 &T+T^{-1}+\varkappa_1+\int_0^T\norm{\nabla v(t)}_{L_x^\infty}\dd t
 +\max_{0\le r\le2}\norm{\p_t^r(v,h)}_{C_tH_x^{b^*+6}}\\
 &\quad+\sup_{0\le t,s\le T}
 \bigl(\norm{\nabla(X(t)\circ X(s)^{-1})}_{L^\infty}
    +\norm{\bigl(\nabla(X(t)\circ X(s)^{-1})\bigr)^{-1}}_{L^\infty}\bigr)\le P.
 \end{aligned}
\end{equation}

Write
\begin{equation*}
 \begin{gathered}
 \mathfrak b_m=1+\max_{0\le r\le1}\norm{\p_t^r(v,h)}_{C_tH_x^{m+2-r}},\quad
 C_m(P)=P^{C(m+1)}e^{C(m+1)^4},\\
 \mathscr C_m=\norm{(u,\nabla\psi,\widetilde{\Delta_\rho})}_{C_tH_x^m}
        +\norm{(D+\mathfrak m)\xi}_{L^2_tH_x^m}
        +T^{-1}\norm{\xi}_{L^2_tH_x^m}.
 \end{gathered}
\end{equation*}
In what follows, $C$ may be increased and depends only on the fixed order $b^*$.
For the matrix coefficient $\mathbf A$, the estimate \eqref{eq:app2-sobolev-commutator} gives
\begin{equation}\label{eq:appendix-linear-multiplier-tame}
 \norm{\mathbf A U}_{H^m}
 \le e^{C(m+1)^2\log(m+2)}
 \bigl(\norm{\mathbf A}_{W^{1,\infty}}\norm U_{H^m}
       +\norm{\nabla\mathbf A}_{H^{m-1}}\norm U_{L^\infty}\bigr),\quad m\ge1.
\end{equation}
To estimate $\rho,\rho^{-1},\rho^{\pm3}$, apply the Fa\`a di Bruno formula to $F(h)-F(0)$, where \(F(h)=\rho^p\) for $p\in\{\pm 1,\pm 3\}$.
For $\sum_i|\alpha_i|=k$ with $|\alpha_i|\ge1$, the interpolation argument in the proof of Lemma~\ref{lem:app2-sobolev-commutator}
and H\"older's inequality yield
\begin{equation*}
  \|\prod_{i=1}^\ell\nabla^{\alpha_i}h \|_{L^2}
 \le (2k+1)^{k^2/2}\norm h_{L^\infty}^{\ell-1}\norm h_{H^k}.
\end{equation*}
According to \eqref{eq:appendix-seed-contraction-state}, each $F^{(\ell)}$ is bounded on the range of $h$
by $C^{\ell+1}\ell!$. The resulting $H^m$ bound is at most
$e^{C(m+1)^2\log(m+2)}\norm h_{H^m}$.
Direct differentiation of $\nabla\log\varpi_R(x)=5x/[4(R^2+|x|^2)]$ gives
\begin{equation*}
 \begin{gathered}
 |\nabla^{k+1}\log\varpi_R(x)|\le C^{k+1}k!(R^2+|x|^2)^{-(k+1)/2},\\
 \norm{\nabla\log\varpi_R}_{L^\infty}\ls R^{-1},\quad
 \norm{\nabla^2\log\varpi_R}_{H^m}\le C^{m+1}(m+1)!.
 \end{gathered}
\end{equation*}

Set the weight equal to $1$ in the proof of Lemma~\ref{lem:app2-weighted-flow}.
Using \eqref{eq:appendix-linear-background-P}, one obtains
\begin{equation}\label{eq:appendix-linear-unweighted-flow-tame}
 \begin{gathered}
 \norm{\nabla X-\mathbf I_3}_{C_tH_y^m}
 +\norm{(\nabla X)^{-1}-\mathbf I_3}_{C_tH_y^m}\le C_m(P)\mathfrak b_m,\\
 \norm{U\circ X^{\pm1}(t)}_{H^m}
 \le C_m(P)\bigl(\norm U_{H^m}+\mathfrak b_m\norm{\nabla U}_{L^\infty}\bigr),
 \end{gathered}
\end{equation}
where $X^{-1}(t)$ is the flow from $t$ to $0$, and
$\int_0^T\norm v_{H^{m+1}}\dd t\le T\mathfrak b_m$.
In the composition estimate at a fixed order $m\le b^*+2$, one may use
$\norm{U\circ X^{\pm1}(t)}_{H^m}\le P^C\norm U_{H^m}$,
which follows from the $L^\infty$ bounds on the lower order flow derivatives and the chain rule.

Taking $J=(1-\Delta)^{-1}$. Combining \eqref{eq:appendix-weighted-split-acoustics}
with $D\rho=(\mathfrak m-\Div v)\rho$ yields
\begin{equation}\label{eq:appendix-linear-acoustic-material}
 \begin{aligned}
 D(\rho^{-1}\widetilde{\Delta_\rho})
 &=-\Delta\psi-\nabla\log\rho\cdot\nabla\psi+\nabla\log\varpi_R\cdot\widetilde w\\
 &\quad+\rho^{-1}\varpi_R f_\rho+(v\cdot\nabla\log\varpi_R+2\mathfrak m)\rho^{-1}\widetilde{\Delta_\rho},\\
 D\nabla\psi&=-\nabla(\rho^{-3}\widetilde{\Delta_\rho})+\nabla\beta-(\nabla v)^{\mathsf T}\nabla\psi .
 \end{aligned}
\end{equation}
Apply $\nabla J$ and $J\Div$ to the two equations of \eqref{eq:appendix-linear-acoustic-material}, respectively.
The identity $J\Delta=J-\Id$ gives
\begin{equation}\label{eq:appendix-linear-acoustic-smoothing}
 \begin{gathered}
 \nabla\psi=D\nabla J(\rho^{-1}\widetilde{\Delta_\rho})+R_\psi,\quad
 \rho^{-3}\widetilde{\Delta_\rho}=D J\Delta\psi+R_{\widetilde{\Delta_\rho}},\\
 \begin{aligned}
 R_\psi&=J\nabla\psi-[D,\nabla J](\rho^{-1}\widetilde{\Delta_\rho})\\
 &\quad+\nabla J\bigl[\nabla\log\rho\cdot\nabla\psi-\nabla\log\varpi_R\cdot\widetilde w
 -\rho^{-1}\varpi_R f_\rho\\
 &\qquad\qquad-(v\cdot\nabla\log\varpi_R+2\mathfrak m)\rho^{-1}\widetilde{\Delta_\rho}\bigr],\\
 R_{\widetilde{\Delta_\rho}}&=J(\rho^{-3}\widetilde{\Delta_\rho})-[D,J\Div]\nabla\psi
 -J\Div\bigl[\nabla\beta-(\nabla v)^{\mathsf T}\nabla\psi\bigr].
 \end{aligned}
 \end{gathered}
\end{equation}
Use $\widetilde w=u+\nabla\psi$ in \eqref{eq:appendix-weighted-split-momentum},
substitute the related equality into \eqref{eq:appendix-linear-acoustic-smoothing} and move the material derivative outside the product to obtain
\begin{equation*}
 Du+\bigl(\nabla v-(v\cdot\nabla\log\varpi_R)\mathbf I_3\bigr)u+\nabla\beta=F_0+DF_1,
\end{equation*}
where
\begin{equation}\label{eq:appendix-displacement-two-sources}
 \begin{aligned}
 F_1&=-\bigl(\mathbf\Omega-(v\cdot\nabla\log\varpi_R)\mathbf I_3\bigr)
 \nabla J(\rho^{-1}\widetilde{\Delta_\rho})+(\nabla\log\varpi_R)J\Delta\psi,\\
 F_0&=\varpi_R f_v-\bigl(\mathbf\Omega-(v\cdot\nabla\log\varpi_R)\mathbf I_3\bigr)R_\psi
 +R_{\widetilde{\Delta_\rho}}\nabla\log\varpi_R\\
 &\quad+D\bigl(\mathbf\Omega-(v\cdot\nabla\log\varpi_R)\mathbf I_3\bigr)
 \nabla J(\rho^{-1}\widetilde{\Delta_\rho})-(D\nabla\log\varpi_R)J\Delta\psi .
 \end{aligned}
\end{equation}

It follows from \eqref{eq:appendix-linear-weighted-constraints},
\eqref{eq:app2-mass-piola} and \eqref{eq:app2-piola-time-projector} that
$\mathscr X_t\xi$ satisfies $\p_t(\mathscr X_t\xi)=\mathscr X_tu$ and
$\p_t(\mathscr X_t\xi)=\mathbb{P}_{\neq 0}\Pi_V\p_t(\mathscr X_t\xi)$.
Take $\mathbf B=\nabla v-(v\cdot\nabla\log\varpi_R)\mathbf I_3$ in \eqref{eq:app2-piola-weak-form}.
In the two terms paired with $\mathscr X_t\zeta$, substitute $\mathscr X_t\zeta=\int_0^t\p_s(\mathscr X_s\zeta)\dd s$.
Interchanging the order of time integration gives the equation
\begin{equation}\label{eq:appendix-linear-piola-projected}
 \begin{gathered}
 \mathbb{P}_{\neq 0}\Pi_V\mathcal A\p_t(\mathscr X_t\xi)=\mathbb{P}_{\neq 0}\Pi_V\mathfrak F,\\
 (\mathcal A U)(t,y)=\mathbf M_0(t,y)U(t,y)+\int_t^T\mathbf M_1(s,y)U(s,y)\dd s,\\
 \mathbf M_0=\f{(\nabla_yX)^{\mathsf T}\nabla_yX}{\varrho_X},\quad
 \mathbf M_1=\f{(\nabla_yX)^{\mathsf T}\bigl((-\mathbf\Omega+(v\cdot\nabla\log\varpi_R)\mathbf I_3)\circ X\bigr)\nabla_yX}{\varrho_X},\\
 \begin{aligned}
 \mathfrak F(t,y)
 &= (\nabla_yX(t,y))^{\mathsf T}F_1(t,X(t,y))
 +\int_t^T (\nabla_yX(s,y))^{\mathsf T}
       [(\nabla v)^{\mathsf T}F_1-F_0](s,X(s,y))\,\dd s.
 \end{aligned}
 \end{gathered}
\end{equation}
For $U=\mathbb{P}_{\neq 0}\Pi_VU$, taking $\xi(t)=\mathscr X_t^{-1}\big(\int_0^t U(s)\dd s\big)$.
By \eqref{eq:app2-piola-weak-form}, the quadratic form of $\mathcal A$ equals
$a_\rho(\xi,\xi)+\langle (v\cdot\nabla\log\varpi_R)u,\xi\rangle_\rho$.
Combining \eqref{eq:appendix-weighted-displacement-small},
\eqref{eq:appendix-linear-weight-absorption} and
\eqref{eq:appendix-seed-contraction-displacement-energy} yields
\begin{equation}\label{eq:appendix-linear-piola-coercive}
 (\mathcal A U,U)_{L^2_{t,y}}\ge\tfrac14\norm{\xi}_{\cV}^2\ge P^{-C}\norm U_{L^2_{t,y}}^2.
\end{equation}
Note that we have used $U=\mathscr X_tu$ and
$u=(D+\mathfrak m)\xi-(\nabla v)\xi$ in the second inequality, together with the positive upper and lower bounds on $\varrho_X$.
The bounds on $\varrho_X$ follow from \eqref{eq:appendix-flow-mass-weight} and
\eqref{eq:appendix-linear-zero-trace-mass-smallness}.

Write $\varrho_X^{-1}=(\rho^{-1}\circ X)\det((\nabla_yX)^{-1})$.
In view of \eqref{eq:appendix-linear-unweighted-flow-tame} and
\eqref{eq:appendix-linear-multiplier-tame}, one obtains that for
the coefficients and the right-hand side of \eqref{eq:appendix-linear-piola-projected}
\begin{equation}\label{eq:appendix-linear-piola-coefficients}
 \begin{gathered}
 \norm{\mathbf M_0-\mathbf I_3}_{C_tH_y^m}+\norm{\mathbf M_1}_{C_tH_y^m}
       \le C_m(P)\mathfrak b_m,\quad
 \norm{(\mathbf M_0,\mathbf M_1)}_{C_tW_y^{1,\infty}}\le P^C,\\
 \norm{\mathfrak F}_{L^2_tH_y^m}
 \le C_m(P)\bigl(\norm{(F_0,F_1)}_{L^2_tH_x^m}
      +\mathfrak b_m\norm{(F_0,F_1)}_{L^2_tH_x^{b^*}}\bigr),\quad m\ge b^*,
 \end{gathered}
\end{equation}
where $\varrho_X^{-1}-1$ is expanded as
$((\rho^{-1}-1)\circ X)\det((\nabla_yX)^{-1})+\det((\nabla_yX)^{-1})-1$.
For the time integral, use
$\|\int_t^T U(s)\dd s\|_{L^2_tH_y^m}\le T\norm U_{L^2_tH_y^m}$.
When $m\le b^*$, the $W^{m,\infty}$ norms of the coefficients at fixed orders and the composition estimate
give $\norm{\mathfrak F}_{L^2_tH_y^m}\le P^C\norm{(F_0,F_1)}_{L^2_tH_x^m}$.

In Lemma~\ref{lem:app2-fixed-projection}, taking
$\mathfrak H=L^2((0,T);\R^3)$ and $\Pi=\mathbb{P}_{\neq 0}\Pi_V$ in \eqref{eq:appendix-linear-piola-projected} and
$\mathcal A$. The projection $\mathbb{P}_{\neq 0}\Pi_V$ commutes with translations in $y$. By \eqref{eq:app2-fixed-projection-diff} and
\eqref{eq:appendix-linear-piola-coercive}, for $|\alpha|\le m$ one has
\begin{equation}\label{eq:appendix-linear-piola-difference}
 \norm{\nabla_y^\alpha\p_t(\mathscr X_t\xi)}_{L^2_{t,y}}
 \le P^C\bigl(\norm{\nabla_y^\alpha\mathfrak F}_{L^2_{t,y}}
          +\norm{[\nabla_y^\alpha,\mathcal A]\p_t(\mathscr X_t\xi)}_{L^2_{t,y}}\bigr).
\end{equation}
For the latter term, first use
\begin{equation*}
 [\nabla_y^\alpha,\mathcal A]U(t)=
 [\nabla_y^\alpha,\mathbf M_0(t)]U(t)
 +\int_t^T[\nabla_y^\alpha,\mathbf M_1(s)]U(s)\dd s.
\end{equation*}
It then follows from \eqref{eq:app2-sobolev-commutator} and \eqref{eq:appendix-linear-piola-coefficients} that for $1\le|\alpha|\le m $,
\begin{equation}\label{eq:appendix-linear-piola-commutator}
 \begin{aligned}
 \norm{[\nabla_y^\alpha,\mathcal A]U}_{L^2_{t,y}}
 \le P^C e^{C(m+1)^2\log(m+2)}\norm{U}_{L^2_tH_y^{m-1}}
 +C_m(P)\mathfrak b_m\norm U_{L^2_tL_y^\infty}.
 \end{aligned}
\end{equation}
When $m\le b^*$, using the fixed-order coefficient norms in \eqref{eq:appendix-linear-piola-difference}
and proceeding recursively in the order give $\norm{\p_t(\mathscr X_t\xi)}_{L^2_tH_y^m}\le P^C\norm{(F_0,F_1)}_{L^2_tH_x^m}$.
When $m>b^*$, use the estimate of order $b^*$ in \eqref{eq:appendix-linear-piola-commutator} to control
$\norm{\p_t(\mathscr X_t\xi)}_{L^2_tL_y^\infty}$. In the recursion based on \eqref{eq:appendix-linear-piola-difference},
the product of the coefficients of the lower order terms is at most $P^{C(m+1)}e^{C(m+1)^3\log(m+2)}$. This yields
\begin{equation}\label{eq:appendix-fixed-piola-estimate}
 \norm{\p_t(\mathscr X_t\xi)}_{L^2_tH_y^m}
 \le C_m(P)\bigl(\norm{(F_0,F_1)}_{L^2_tH_x^m}
       +\mathfrak b_m\norm{(F_0,F_1)}_{L^2_tH_x^{b^*}}\bigr),\quad m\ge b^*.
\end{equation}

Write $\Pi_\nabla=\nabla\Delta^{-1}\Div$.
One can see from \eqref{eq:seed-linear-mass-projection} that $\Pi_\nabla\nabla\Psi_\rho[H]=\nabla\Psi_\rho[H]$ and
$\Pi_\nabla(\rho\nabla\Psi_\rho[H])=\Pi_\nabla(\rho H)$.
The coercivity constant of the coefficient $\rho$ is $\rho_-$.
The estimate \eqref{eq:appendix-linear-multiplier-tame} gives
\begin{equation*}
 \norm{\rho H}_{H_x^m}
 \le C_m(P)\bigl(\norm H_{H_x^m}+\mathfrak b_m\norm H_{H_x^{b^*}}\bigr)
 \quad(m\ge b^*).
\end{equation*}
In \eqref{eq:app2-fixed-projection-diff}, take \[
\Pi=\Pi_\nabla,\quad \mathcal A=\rho\mathbf I_3,\quad
Y=\nabla\Psi_\rho[H],\quad g=\rho H.
\]
The same recursion as in \eqref{eq:appendix-linear-piola-commutator} through \eqref{eq:appendix-fixed-piola-estimate} yields
\begin{equation}\label{eq:appendix-fixed-potential-estimate}
 \begin{gathered}
 \norm{\nabla\Psi_\rho[H]}_{H_x^m}\le P^C\norm H_{H_x^m},\quad 0\le m\le b^*,\\
 \norm{\nabla\Psi_\rho[H]}_{H_x^m}
 \le C_m(P)\bigl(\norm H_{H_x^m}+\mathfrak b_m\norm H_{H_x^{b^*}}\bigr),\quad m\ge b^*.
 \end{gathered}
\end{equation}

For fixed $U\in H_x^m$, subtracting the two instances of \eqref{eq:seed-linear-mass-projection} at times $t,s$ gives
\begin{equation}\label{eq:appendix-linear-potential-continuity}
 \nabla\Psi_{\rho(t)}[U]-\nabla\Psi_{\rho(s)}[U]
 =\nabla\Psi_{\rho(t)}
 \bigl[\rho(t)^{-1}(\rho(t)-\rho(s))(U-\nabla\Psi_{\rho(s)}[U])\bigr].
\end{equation}
By \eqref{eq:appendix-fixed-potential-estimate}, \eqref{eq:appendix-linear-multiplier-tame}
and continuity of the coefficients in time, $t\mapsto\nabla\Psi_{\rho(t)}$ is continuous in $\mathcal L(H_x^m)$.

Denote
\begin{equation*}
 \begin{gathered}
 \begin{aligned}
 H=\varpi_R f_v-\mathbf\Omega\nabla\psi-(2\nabla v-\mathfrak m\mathbf I_3)u
 +(v\cdot\nabla\log\varpi_R)\widetilde w
 +\rho^{-3}\widetilde{\Delta_\rho}\nabla\log\varpi_R,
 \end{aligned}\\
 \mathscr D_m=
 \begin{cases}
 \norm{\varpi_R(f_v,f_\rho)}_{L^2_tH_x^m}+\mathscr C_{m-1},&1\le m\le b^*,\\
 \norm{\varpi_R(f_v,f_\rho)}_{L^2_tH_x^m}+\mathscr C_{m-1}
       +\mathfrak b_m\norm{\varpi_R(f_v,f_\rho)}_{L^2_tH_x^{b^*}},&m>b^* .
 \end{cases}
 \end{gathered}
\end{equation*}
First we derive the estimates for $1\le m\le b^*$.
When $m>b^*$, the estimates below take
$\mathscr C_{b^*}\le P^C\norm{\varpi_R(f_v,f_\rho)}_{L^2_tH_x^{b^*}}$ as given.
Combining \eqref{eq:appendix-weighted-split-potential},
\eqref{eq:appendix-linear-multiplier-tame} and \eqref{eq:appendix-fixed-potential-estimate} yields
\begin{equation}\label{eq:appendix-linear-pressure-lower-order}
 \begin{aligned}
 \norm{(H,\nabla\beta)}_{L^2_tH_x^{m-1}}&\le
 \begin{cases}P^C\mathscr D_m,&1\le m\le b^*,\\ C_m(P)\mathscr D_m,&m>b^*,\end{cases}\\
 \norm{(H,\nabla\beta)}_{L^2_tH_x^{b^*}}&\le P^C\norm{\varpi_R(f_v,f_\rho)}_{L^2_tH_x^{b^*}}
 \qquad(m>b^*).
 \end{aligned}
\end{equation}
In the first inequality, for instance, to estimate $\rho^{-3}\widetilde{\Delta_\rho}\nabla\log\varpi_R$, first set $\mathbf A=\rho^{-3}\nabla\log\varpi_R$
and apply \eqref{eq:appendix-linear-multiplier-tame} to obtain
\begin{equation*}
 \begin{aligned}
 \|\rho^{-3}\widetilde{\Delta_\rho}\nabla\log\varpi_R\|_{L^2_tH_x^{m-1}}
 \le C_m(P)\bigl(\|\widetilde{\Delta_\rho}\|_{L^2_tH_x^{m-1}}
 +\mathfrak b_m\norm{\widetilde{\Delta_\rho}}_{L^2_tL_x^\infty}\bigr)\qquad(m>b^*).
 \end{aligned}
\end{equation*}
The higher order coefficients in the product are controlled by $\mathfrak b_m$, and
$\|\widetilde{\Delta_\rho}\|_{L^2_tL_x^\infty}\ls\sqrt T\,\mathscr C_{b^*}$.

Due to $J^{-1}=\Id-\Delta$, a calculation gives
\begin{equation}\label{eq:appendix-linear-smoothing-commutators}
 \begin{gathered}
 [D,J]=J[D,\Delta]J,\qquad
 [D,\nabla J]U=-(\nabla v)^{\mathsf T}\nabla JU+\nabla J[D,\Delta]JU,\\
 \begin{aligned}
 \bigl[D,J\Div\bigr]\nabla\psi
 &=J[D,\Delta]J\Delta\psi\\
 &\quad-J\sum_{i,\ell}\bigl(\p_\ell((\p_i v^\ell)\p_i\psi)-(\p_{i\ell}v^\ell)\p_i\psi\bigr),
 \end{aligned}\\
 [D,\Delta]U
 =-2\sum_{i,\ell}\p_i\bigl((\p_i v^\ell)\p_\ell U\bigr)
       +\sum_{\ell}(\Delta v^\ell)\p_\ell U .
 \end{gathered}
\end{equation}
The operators $\nabla J$, $J\Div$ and $J\p_i$ map $H^{m-1}$ into $H^m$.
In $J[D,\Delta]J\Delta\psi$, commute the outer $\p_i$ with $J$.
Then $\p_\ell J\Delta\psi$ requires only $\nabla\psi\in H^{m-1}$.
For $[D,\nabla J]$, one can use directly
$[D,\Delta]U=-2\sum_{i,\ell}(\p_i v^\ell)\p_{i\ell}U-\sum_\ell(\Delta v^\ell)\p_\ell U$.
It follows from \eqref{eq:appendix-linear-smoothing-commutators},
\eqref{eq:appendix-linear-acoustic-smoothing},
\eqref{eq:appendix-linear-multiplier-tame} and
\eqref{eq:appendix-linear-pressure-lower-order} that
\begin{equation}\label{eq:appendix-linear-smoothing-remainder}
 \|(R_\psi,R_{\widetilde{\Delta_\rho}})\|_{L^2_tH_x^m}\le
 \begin{cases}P^C\mathscr D_m,&1\le m\le b^*,\\ C_m(P)\mathscr D_m,&m>b^*,\end{cases}
\end{equation}
where $J\Div\nabla\beta$ is controlled by $\norm{\nabla\beta}_{L^2_tH_x^{m-1}}$.
For $D\bigl(\mathbf\Omega-(v\cdot\nabla\log\varpi_R)\mathbf I_3\bigr)$ and $D\nabla\log\varpi_R$ in $F_0$, use
\begin{equation*}
 \begin{gathered}
 D\mathbf\Omega=\p_t\mathbf\Omega+v\cdot\nabla\mathbf\Omega,\quad
 D\nabla\log\varpi_R=(v\cdot\nabla)\nabla\log\varpi_R,\\
 D(v\cdot\nabla\log\varpi_R)=(Dv)\cdot\nabla\log\varpi_R
 +v\cdot\bigl((v\cdot\nabla)\nabla\log\varpi_R\bigr),
 \end{gathered}
\end{equation*}
then by \eqref{eq:appendix-displacement-two-sources},
\eqref{eq:appendix-linear-smoothing-remainder} and \eqref{eq:appendix-linear-multiplier-tame}, one obtains
\begin{equation}\label{eq:appendix-linear-displacement-sources-tame}
 \norm{F_0}_{L^2_tH_x^m}+\norm{F_1}_{C_tH_x^m}\le
 \begin{cases}P^C\mathscr D_m,&1\le m\le b^*,\\ C_m(P)\mathscr D_m,&m>b^*.\end{cases}
\end{equation}
For example, in \eqref{eq:appendix-displacement-two-sources},
the higher order coefficients of $(D\mathbf\Omega)\nabla J(\rho^{-1}\widetilde{\Delta_\rho})$ require at most
the $H^{m+1}$ norm of $\p_t v$ and the $H^{m+2}$ norm of $v$.
These norms multiply only the $L^\infty$ norm of $\nabla J(\rho^{-1}\widetilde{\Delta_\rho})$.
When $m>b^*$, the estimate \eqref{eq:appendix-linear-displacement-sources-tame} at $m=b^*$
gives $\norm{F_0}_{L^2_tH_x^{b^*}}+\norm{F_1}_{C_tH_x^{b^*}}
\le P^C\norm{\varpi_R(f_v,f_\rho)}_{L^2_tH_x^{b^*}}$.

The identities \eqref{eq:app2-mass-piola-time} and \eqref{eq:seed-linear-displacement-definition} imply that
\begin{equation*}
 \begin{gathered}
 u\circ X=\varrho_X^{-1}\nabla_yX\,\p_t(\mathscr X_t\xi),\quad
 \xi\circ X=\varrho_X^{-1}\nabla_yX\,(\mathscr X_t\xi),\\
 \mathscr X_t\xi=\int_0^t\p_s(\mathscr X_s\xi)\dd s,\quad
 (D+\mathfrak m)\xi=u+(\nabla v)\xi.
 \end{gathered}
\end{equation*}
It can be deduced from \eqref{eq:appendix-fixed-piola-estimate},
\eqref{eq:appendix-linear-unweighted-flow-tame},
\eqref{eq:appendix-linear-displacement-sources-tame} and
\eqref{eq:appendix-linear-multiplier-tame} that
\begin{equation}\label{eq:appendix-linear-displacement-L2-order}
 \norm{u}_{L^2_tH_x^m}+\norm{(D+\mathfrak m)\xi}_{L^2_tH_x^m}
       +T^{-1}\norm{\xi}_{L^2_tH_x^m}
 \le\begin{cases}P^C\mathscr D_m,&1\le m\le b^*,\\ C_m(P)\mathscr D_m,&m>b^*.\end{cases}
\end{equation}
When recovering $\xi,u$ from $\mathscr X_t\xi$ and $\p_t(\mathscr X_t\xi)$,
the factors multiplying higher order derivatives of the flow map are controlled by $\|\p_t(\mathscr X_t\xi)\|_{L^2_tH_y^{b^*}}$
and $T^{-1}\|\mathscr X_t\xi\|_{L^2_tH_y^{b^*}}$, both of which are bounded above by $P^C\norm{\varpi_R(f_v,f_\rho)}_{L^2_tH_x^{b^*}}$.

Set $\zeta=u-F_1+\nabla\Psi_\rho[F_1]$.
Take $\mathbf B=\nabla v-(v\cdot\nabla\log\varpi_R)\mathbf I_3$ in \eqref{eq:app2-velocity-time-trace-equation}.
Using \eqref{eq:appendix-fixed-potential-estimate},
\eqref{eq:appendix-linear-displacement-L2-order},
\eqref{eq:appendix-linear-multiplier-tame} and
\eqref{eq:appendix-linear-displacement-sources-tame}, one obtains
\begin{equation}\label{eq:appendix-linear-material-L2-order}
 \norm{\zeta}_{L^2_tH_x^m}+\norm{D\zeta}_{L^2_tH_x^m}
 \le \begin{cases}P^C\mathscr D_m,&1\le m\le b^*,\\ C_m(P)\mathscr D_m,&m>b^*.\end{cases}
\end{equation}
Along $X$, one has $\p_t(\zeta\circ X)=(D\zeta)\circ X$.
Integrating in $H^m_y$ and averaging over the initial time give
\begin{equation}\label{eq:appendix-linear-piola-trace}
 \norm{\zeta\circ X}_{C_tH_y^m}
 \le T^{-1/2}\norm{\zeta\circ X}_{L^2_tH_y^m}
     +T^{1/2}\norm{(D\zeta)\circ X}_{L^2_tH_y^m}.
\end{equation}
Apply the composition estimates for $X$ and $X^{-1}$ to the two sides of \eqref{eq:appendix-linear-piola-trace}, respectively.
It follows from \eqref{eq:appendix-linear-unweighted-flow-tame},
\eqref{eq:appendix-linear-material-L2-order}, \eqref{eq:appendix-fixed-potential-estimate}
and \eqref{eq:appendix-linear-displacement-sources-tame} that
\begin{equation}\label{eq:appendix-linear-displacement-u-tame}
 \begin{aligned}
 \norm u_{C_tH_x^m}
 \le\norm{\zeta}_{C_tH_x^m}+\norm{F_1-\nabla\Psi_\rho[F_1]}_{C_tH_x^m}
 \le\begin{cases}P^C\mathscr D_m,&1\le m\le b^*,\\ C_m(P)\mathscr D_m,&m>b^*.\end{cases}
 \end{aligned}
\end{equation}
When $m>b^*$, the estimates of order $b^*$ in \eqref{eq:appendix-linear-material-L2-order} and \eqref{eq:appendix-linear-piola-trace} control, respectively,
the $L^2_tW_x^{1,\infty}$ norm of $(\zeta,D\zeta)$ and the $C_tW_y^{1,\infty}$ norm of $\zeta\circ X$.

Fix $u\in C_tH_x^m$ as in \eqref{eq:appendix-linear-displacement-u-tame}.
Due to $D=\p_t+v\cdot\nabla$, taking the gradient of the first equation in
\eqref{eq:appendix-weighted-split-acoustics} gives
\begin{equation*}
	\p_t\nabla\psi
	=\nabla\bigl(-\rho^{-3}\widetilde{\Delta_\rho}-v\cdot\nabla\psi\bigr)+\nabla\beta .
\end{equation*}
Substituting the expression for $\beta$ from \eqref{eq:appendix-weighted-split-potential}
and using $\widetilde w=u+\nabla\psi$, one obtains
\begin{equation*}
	\begin{aligned}
		\p_t\nabla\psi
		&=\nabla\bigl(-\rho^{-3}\widetilde{\Delta_\rho}-v\cdot\nabla\psi\bigr)\\
		&\quad+\nabla\Psi_\rho\bigl[\varpi_R f_v-\mathbf\Omega\nabla\psi
		-(2\nabla v-\mathfrak m\mathbf I_3)u
		+(v\cdot\nabla\log\varpi_R)(u+\nabla\psi)
		+\rho^{-3}\widetilde{\Delta_\rho}\nabla\log\varpi_R\bigr].
	\end{aligned}
\end{equation*}
Replacing $(\nabla\psi,-\widetilde{\Delta_\rho})$ by $Z=(Z_v,Z_\rho)$, we first solve the following equation, where $Z_v$ is the vector component and $Z_\rho$ the scalar component.
\begin{equation}\label{eq:appendix-linear-acoustic-Duhamel-system}
 \begin{gathered}
 \p_tZ=\binom{\nabla(\rho^{-3}Z_\rho-v\cdot Z_v)}{\Div(\rho Z_v-vZ_\rho)}
 +\mathcal K(t)Z+F_{\rm ac},\\
 \mathcal K(t)Z=
 \begin{pmatrix}
 -\nabla\Psi_\rho\bigl[\bigl(\mathbf\Omega-(v\cdot\nabla\log\varpi_R)\mathbf I_3\bigr)Z_v
 +\rho^{-3}Z_\rho\nabla\log\varpi_R\bigr]\\
 -\rho\nabla\log\varpi_R\cdot Z_v+(v\cdot\nabla\log\varpi_R+3\mathfrak m)Z_\rho
 \end{pmatrix},\\
 F_{\rm ac}=
 \begin{pmatrix}
 \nabla\Psi_\rho\bigl[\varpi_R f_v-\bigl(2\nabla v-(\mathfrak m+v\cdot\nabla\log\varpi_R)\mathbf I_3\bigr)u\bigr]\\
 -\varpi_R f_\rho-\rho\nabla\log\varpi_R\cdot u
 \end{pmatrix}.
 \end{gathered}
\end{equation}
The symmetrizer and the principal coefficients of the local system are
\begin{equation*}
 \mathbf S=\begin{pmatrix}\rho\mathbf I_3&-v\\-v^{\mathsf T}&\rho^{-3}\end{pmatrix},
 \quad
 \mathbf A_\ell=-\mathbf S
    \begin{pmatrix}0&e_\ell\\e_\ell^{\mathsf T}&0\end{pmatrix}\mathbf S .
\end{equation*}
By \eqref{eq:appendix-seed-contraction-state}, the quantity $\rho^{-3}-\rho^{-1}|v|^2$ has a uniform positive lower bound, so $\mathbf S$ is uniformly positive definite.

In view of \eqref{eq:appendix-linear-potential-continuity} and \eqref{eq:appendix-fixed-potential-estimate},
the operator $\mathcal K$ in \eqref{eq:appendix-linear-acoustic-Duhamel-system} is bounded and continuous with values in
$\mathcal L(H_x^m)$, and $F_{\rm ac}\in L^1_tH_x^m$ holds.
Lemma~\ref{lem:app2-linear-hyperbolic} implies that the two parameter semigroup $\mathcal S_{\rm ac}(t,s)$ of the local system
is uniformly bounded in $\mathcal L(H_x^m)$.
On a short interval $[s,s']$, we now solve
\begin{equation*}
 Z(t)=\mathcal S_{\rm ac}(t,s)Z(s)
      +\int_s^t\mathcal S_{\rm ac}(t,\tau)
             \bigl(\mathcal K(\tau)Z(\tau)+F_{\rm ac}(\tau)\bigr)\dd\tau.
\end{equation*}
Fix $Z(s)$ and substitute $Z_1,Z_2\in C([s,s'];H_x^m)$ into the right-hand side in turn. Taking the difference and using the triangle inequality yields
\begin{equation*}
 \begin{aligned}
 &\sup_{s\le t\le s'}\|\int_s^t\mathcal S_{\rm ac}(t,\tau)
      \mathcal K(\tau)(Z_1-Z_2)(\tau)\dd\tau\|_{H_x^m}\\
 &\le{}\sup_{s\le t\le s'}\int_s^t
      \|\mathcal S_{\rm ac}(t,\tau)\|\,\|\mathcal K(\tau)\|\,
      \|(Z_1-Z_2)(\tau)\|_{H_x^m}\dd\tau\\
 &\le{}(s'-s)\sup_{s\le\tau\le t\le s'}\|\mathcal S_{\rm ac}(t,\tau)\|
      \sup_{s\le\tau\le s'}\|\mathcal K(\tau)\|\,\|Z_1-Z_2\|_{C([s,s'];H_x^m)} .
 \end{aligned}
\end{equation*}
The strong continuity of $\mathcal S_{\rm ac}$ and the condition $F_{\rm ac}\in L^1_tH_x^m$ imply that the right-hand side of the integral equation is continuous in $t$ with values in $H_x^m$.
By the uniform bounds on the two operators, one can divide $[0,T]$ into finitely many equal subintervals $[s,s']$ such that on each of them,
\begin{equation*}
 (s'-s)\sup_{0\le\tau\le t\le T}\|\mathcal S_{\rm ac}(t,\tau)\|_{\mathcal L(H_x^r)}
 \sup_{0\le\tau\le T}\|\mathcal K(\tau)\|_{\mathcal L(H_x^r)}
 \le\frac{1}{2},\quad r\in\{0,m\}.
\end{equation*}
Take $Z(0)=0$ on the first subinterval and use the terminal value on each subinterval as the initial value on the next. The contraction mapping theorem gives a unique solution on each subinterval.
The solutions on adjacent subintervals agree at their common endpoint, then we have $Z\in C([0,T];H_x^m)$.

For the solution $Z$ above, define $\beta$ by replacing $(\nabla\psi,\widetilde{\Delta_\rho},\widetilde w)$ with $(Z_v,-Z_\rho,u+Z_v)$ in \eqref{eq:appendix-weighted-split-potential}.
It follows from the first component of \eqref{eq:appendix-linear-acoustic-Duhamel-system} and $Z_v(0)=0$ that in the sense of distributions,
\begin{equation*}
 \begin{aligned}
 \p_t Z_v&=\nabla(\rho^{-3}Z_\rho-v\cdot Z_v+\beta),\\
 \p_t\curl Z_v&=\curl\nabla(\rho^{-3}Z_\rho-v\cdot Z_v+\beta)=0,
 \quad \curl Z_v(t)=\curl Z_v(0)=0 .
 \end{aligned}
\end{equation*}
Taking the spatial Fourier transform of $\curl Z_v(t)=0$ and then using \eqref{eq:app2-mass-projection-fourier}, one obtains
that for almost every $\xi\ne0$,
\begin{equation*}
 \xi\times\widehat{Z_v}(t,\xi)=0,\quad
 \widehat{\Pi_\nabla Z_v}(t,\xi)
 =\f{\xi(\xi\cdot\widehat{Z_v}(t,\xi))}{|\xi|^2}=\widehat{Z_v}(t,\xi).
\end{equation*}
Hence $Z_v(t)=\Pi_\nabla Z_v(t)$.

Take $Z_1=Z$. By the zero initial data in \eqref{eq:seed-linear-acoustic-step} and the estimate \eqref{eq:appendix-linear-weighted-zero-state},
the field $Z_2$ determined by the fixed point \((\widetilde w,\widetilde{\Delta_\rho})\) of \eqref{eq:seed-linear-weighted-inverse-construction} satisfies
\begin{equation*}
 Z_2=\bigl(\nabla\Psi_\rho[\widetilde w],-\widetilde{\Delta_\rho}\bigr)\in C_tL_x^2,
 \quad Z_2(0)=Z_1(0)=0 .
\end{equation*}
In view of \eqref{eq:appendix-weighted-split-potential} and \eqref{eq:appendix-weighted-split-acoustics},
for the same $u$, the field $Z_2$ also satisfies \eqref{eq:appendix-linear-acoustic-Duhamel-system}.
If $Z_1(s)=Z_2(s)$, then by Lemma~\ref{lem:app2-linear-hyperbolic}, subtracting the integral equations for the two solutions in $L_x^2$ gives
\begin{equation*}
 \begin{aligned}
 (Z_1-Z_2)(t)&=\int_s^t\mathcal S_{\rm ac}(t,\tau)\mathcal K(\tau)(Z_1-Z_2)(\tau)\dd\tau,\\
 \|Z_1-Z_2\|_{C([s,s'];L_x^2)}&\le\frac{1}{2}\|Z_1-Z_2\|_{C([s,s'];L_x^2)} .
 \end{aligned}
\end{equation*}
Thus $Z_1=Z_2$ on this subinterval. Applying the same argument on successive subintervals starting at $s=0$ yields
$Z=(\nabla\Psi_\rho[\widetilde w],-\widetilde{\Delta_\rho})=(\nabla\psi,-\widetilde{\Delta_\rho})$ on $[0,T]$.

For $m\ge1$, take an index $I=(i_1,\ldots,i_m)\in\{1,2,3\}^m$
and write $\p_I=\p_{i_1}\cdots\p_{i_m}$, so that $\p_I Z=(\nabla\p_I\psi,-\p_I\widetilde{\Delta_\rho})$.
For $S\subseteq\{1,\ldots,m\}$, let $I_S$ denote the subsequence indexed by $S$.
It follows from \eqref{eq:app2-mass-projection-diff} and $\nabla\beta=\nabla\Psi_\rho[H]$ that
\begin{equation}\label{eq:appendix-linear-differentiated-pressure}
 \nabla\p_I\beta
 =\nabla\Psi_\rho\bigl[\p_I H+\rho^{-1}[\p_I,\rho](H-\nabla\beta)\bigr].
\end{equation}
Using $\p_i\p_\ell\psi=\p_\ell\p_i\psi$, write
\begin{equation}\label{eq:appendix-linear-same-order-commutators}
 \begin{aligned}
 V_I&=-\sum_{|S|=1}
 \bigl[(\p_{I_S}\rho^{-3})\nabla\p_{I_{S^c}}\widetilde{\Delta_\rho}
 +(\p_{I_S}v)\cdot\nabla(\nabla\p_{I_{S^c}}\psi)\bigr],\\
 J_I&=\sum_{|S|=1}
 \bigl[(\p_{I_S}\rho)\Delta\p_{I_{S^c}}\psi
 +(\p_{I_S}v)\cdot\nabla\p_{I_{S^c}}\widetilde{\Delta_\rho}\bigr].
 \end{aligned}
\end{equation}
We differentiate \eqref{eq:appendix-weighted-split-acoustics}.
Separating the terms of the same order by means of \eqref{eq:appendix-linear-differentiated-pressure}
and \eqref{eq:appendix-linear-same-order-commutators} yields
\begin{equation}\label{eq:appendix-linear-acoustic-differentiated-split}
 \begin{aligned}
 \p_t\nabla\p_I\psi
 &=-\nabla\bigl(\rho^{-3}\p_I\widetilde{\Delta_\rho}+v\cdot\nabla\p_I\psi\bigr)
 +\nabla f_I+\Pi_\nabla V_I\\
 &\quad-\nabla\Psi_\rho\bigl[\bigl(\mathbf\Omega-(v\cdot\nabla\log\varpi_R)\mathbf I_3\bigr)\nabla\p_I\psi
 -\rho^{-3}(\p_I\widetilde{\Delta_\rho})\nabla\log\varpi_R\bigr],\\
 \p_t\p_I\widetilde{\Delta_\rho}
 &=-\Div\bigl(\rho\nabla\p_I\psi+v\p_I\widetilde{\Delta_\rho}\bigr)-G_I-J_I\\
 &\quad+\rho\nabla\log\varpi_R\cdot\nabla\p_I\psi
 +(v\cdot\nabla\log\varpi_R+3\mathfrak m)\p_I\widetilde{\Delta_\rho} ,
 \end{aligned}
\end{equation}
where
\begin{equation}\label{eq:appendix-linear-acoustic-lower-order-sources}
 \begin{aligned}
 \nabla f_I
 &=\nabla\Psi_\rho\bigl[\p_I H
 +\bigl(\mathbf\Omega-(v\cdot\nabla\log\varpi_R)\mathbf I_3\bigr)\nabla\p_I\psi\\
 &\qquad\qquad-\rho^{-3}(\p_I\widetilde{\Delta_\rho})\nabla\log\varpi_R
 +\rho^{-1}[\p_I,\rho](H-\nabla\beta)\bigr]\\
 &\quad-\nabla\bigl([\p_I,\rho^{-3}]\widetilde{\Delta_\rho}+[\p_I,v]\cdot\nabla\psi\bigr)-\Pi_\nabla V_I,\\
 G_I&=-\p_I\bigl(\varpi_R f_\rho+\rho\nabla\log\varpi_R\cdot u\bigr)
 -[\p_I,\rho\nabla\log\varpi_R]\cdot\nabla\psi\\
 &\quad-[\p_I,v\cdot\nabla\log\varpi_R+3\mathfrak m]\widetilde{\Delta_\rho}
 +\Div\bigl([\p_I,\rho]\nabla\psi+[\p_I,v]\widetilde{\Delta_\rho}\bigr)-J_I .
 \end{aligned}
\end{equation}
Here $\Pi_\nabla V_I$ is the orthogonal projection of $V_I$ onto the space of gradient fields.
Applying \eqref{eq:app2-sobolev-commutator} to the pressure commutator in \eqref{eq:appendix-linear-acoustic-lower-order-sources}, one obtains
\begin{equation}\label{eq:appendix-linear-acoustic-pressure-commutator}
 \begin{aligned}
 \norm{\rho^{-1}[\p_I,\rho](H-\nabla\beta)}_{L^2_{t,x}}
 &\le e^{C(m+1)^2\log(m+2)}
 \bigl(\norm{\nabla\rho}_{L^\infty_{t,x}}\norm{H-\nabla\beta}_{L^2_tH_x^{m-1}}\\
 &\hspace{8em}+\norm{\nabla\rho}_{C_tH_x^{m-1}}\norm{H-\nabla\beta}_{L^2_tL_x^\infty}\bigr).
 \end{aligned}
\end{equation}
By $\Pi_\nabla\nabla=\nabla$, write the terms involving
$[\p_I,\rho^{-3}]$, $[\p_I,\rho]$ and $[\p_I,v]$ in
\eqref{eq:appendix-linear-acoustic-lower-order-sources} as
\begin{equation*}
	\begin{gathered}
		\Pi_\nabla\big[
		-\nabla\big([\p_I,\rho^{-3}]\widetilde{\Delta_\rho}
		+\sum_{j=1}^3[\p_I,v^j]\p_j\psi\big)-V_I\big],\\
		\sum_{j=1}^3\p_j\bigl([\p_I,\rho]\p_j\psi
		+[\p_I,v^j]\widetilde{\Delta_\rho}\bigr)-J_I .
	\end{gathered}
\end{equation*}
By \eqref{eq:appendix-linear-same-order-commutators}, the terms in the negative gradient
with exactly one derivative on $\rho^{-3}$ or $v^j$ sum to $V_I$.
The terms in the divergence with exactly one derivative on $\rho$ or $v^j$ sum to $J_I$.

After these cancellations, the four products displayed below have
$|\mu|+|\nu|=m+1$ and $|\mu|\ge2$, so $|\nu|\le m-1$.
Choose $\gamma\le\mu$ with $|\gamma|=2$. In \eqref{eq:app2-sobolev-product-term},
take $\beta=\mu-\gamma$ and $\alpha=\mu-\gamma+\nu$, so that $|\alpha|=m-1$.
Taking the $L^2_t$ norm gives, for each $j\in\{1,2,3\}$,
\begin{equation*}
	\begin{aligned}
		&\|(\nabla^\mu\rho^{-3})\nabla^\nu\widetilde{\Delta_\rho}\|_{L^2_{t,x}}
		+\norm{(\nabla^\mu v^j)\nabla^\nu\p_j\psi}_{L^2_{t,x}}
		+\norm{(\nabla^\mu\rho)\nabla^\nu\p_j\psi}_{L^2_{t,x}}
		+\|(\nabla^\mu v^j)\nabla^\nu\widetilde{\Delta_\rho}\|_{L^2_{t,x}}\\
		&\le e^{C(m+1)^2\log(m+2)}
		\norm{\nabla^\gamma(\rho^{-3},\rho,v^j)}_{L^\infty_{t,x}}
		\|(\widetilde{\Delta_\rho},\p_j\psi)\|_{L^2_tH_x^{m-1}}\\
		&\quad+e^{C(m+1)^2\log(m+2)}
		\norm{\nabla^\gamma(\rho^{-3},\rho,v^j)}_{C_tH_x^{m-1}}
		\|(\widetilde{\Delta_\rho},\p_j\psi)\|_{L^2_tL_x^\infty}.
	\end{aligned}
\end{equation*}
For $m=1$, one has $\gamma=\mu$ and $\nu=0$, and the same bound follows directly
from H\"older's inequality. For the term containing $\Pi_\nabla$, apply
\eqref{eq:app2-mass-projection-fourier} at each time.
Consequently, by \eqref{eq:appendix-linear-acoustic-lower-order-sources},
\eqref{eq:appendix-linear-acoustic-pressure-commutator},
\eqref{eq:appendix-linear-pressure-lower-order},
\eqref{eq:appendix-linear-displacement-u-tame} and
\eqref{eq:app2-mass-projection-L2}, one has
\begin{equation}\label{eq:appendix-linear-remainder-estimate}
 \norm{(\nabla f_I,G_I)_I}_{L^1_tL_x^2}
 \le \begin{cases}P^C\mathscr D_m,&1\le m\le b^*,\\ C_m(P)\mathscr D_m,&m>b^*.\end{cases}
\end{equation}
Here each product is estimated in $L^2_t$ and the result is multiplied by $\sqrt T$.
For $m>b^*$, the second line of \eqref{eq:appendix-linear-pressure-lower-order} controls
$\norm{H-\nabla\beta}_{L^2_tL_x^\infty}$, while
$\norm Z_{L^2_tL_x^\infty}\ls\sqrt T\,\mathscr C_{b^*}$.
For $m\le b^*$, take the $L^\infty$ norms of the coefficient derivatives directly.

In what follows, take the Euclidean norm of arrays indexed by $I$.
It follows from \eqref{eq:appendix-linear-same-order-commutators}
and \eqref{eq:appendix-seed-contraction-radial-envelope} that
\begin{equation}\label{eq:appendix-linear-acoustic-radial-same-order}
 \bigl|(\mathbf\Omega\nabla\p_I\psi,V_I,J_I-3\mathfrak m\p_I\widetilde{\Delta_\rho})_I\bigr|
 \le A_m B(|x|)|(\p_I Z)_I|,\quad A_m=C(m+1).
\end{equation}
For a fixed position in $S$ and a fixed direction of the outer derivative,
the indices of $\nabla\p_I\psi,\p_I\widetilde{\Delta_\rho}$ undergo only rearrangement and finite summation. Summing over the $m$ positions gives the coefficient $A_m$.
If $B\not\equiv0$, choose $\epsilon>0$ sufficiently small and set
\begin{equation}\label{eq:appendix-linear-acoustic-radial-cut}
 \begin{gathered}
 M=\bigl(A_m\norm{B}_{L^4(0,\infty)}^4/\epsilon\bigr)^{1/3},\quad
 \chi_-=\frac{\min(B,M)}{B},\quad \chi_+=\frac{(B-M)_+}{B}\quad(B>0),\\
 A_m\norm{(B-M)_+}_{L^1(0,\infty)}\le\epsilon,\quad
 A_m M=\epsilon^{-1/3}A_m^{4/3}\norm{B}_{L^4(0,\infty)}^{4/3}.
 \end{gathered}
\end{equation}
Put $\chi_-=\chi_+=0$ wherever $B=0$.
For $M>0$, use $(B-M)_+\le M^{-3}B^4$ to estimate the integral.
If $B\equiv0$, take $M=0$. All the radial terms of the same order then vanish.
In the radial terms of the same order in \eqref{eq:appendix-linear-acoustic-differentiated-split}, first multiply by $\chi_\ell$ and then project, giving
\begin{equation}\label{eq:appendix-linear-acoustic-radial-project}
 \begin{gathered}
 \nabla f_I^{(\ell)}=-\nabla\Psi_\rho[\chi_\ell\mathbf\Omega\nabla\p_I\psi]+\Pi_\nabla[\chi_\ell V_I],\\
 G_I^{(\ell)}=\chi_\ell(J_I-3\mathfrak m\p_I\widetilde{\Delta_\rho}),\quad \ell\in\{-,+\}.
 \end{gathered}
\end{equation}
In \eqref{eq:app2-mass-projection-LE}, taking
$\rho$ from \eqref{eq:appendix-seed-contraction-density-variation} and the constant density $1$ in turn yields
\begin{equation}\label{eq:appendix-linear-acoustic-gradient-projections}
 \norm{\nabla\Psi_\rho[U]}_{LE^*([0,t])}+\norm{\Pi_\nabla U}_{LE^*([0,t])}
 \ls \norm U_{LE^*([0,t])}.
\end{equation}
The $L^2$ estimates in the proof of Lemma~\ref{lem:app2-mass-projection} can be squared and summed over $I$,
so the same constant works for arrays in the preceding estimate.
One infers from \eqref{eq:appendix-linear-acoustic-radial-project},
\eqref{eq:appendix-linear-acoustic-radial-same-order} and \eqref{eq:appendix-linear-acoustic-radial-cut},
together with \eqref{eq:appendix-linear-acoustic-gradient-projections}
and \eqref{eq:app2-annular-multiplier-le-to-dual} that
\begin{equation}\label{eq:appendix-linear-acoustic-radial-high}
 \|(\nabla f_I^{(+)},G_I^{(+)})_I\|_{LE^*([0,t])}
 \le C\epsilon\norm{(\p_I Z)_I}_{LE([0,t])},\qquad 0\le t\le T .
\end{equation}
For the terms with $\ell=-$ in \eqref{eq:appendix-linear-acoustic-radial-project} and
the terms of the same order involving $\nabla\log\varpi_R$ in \eqref{eq:appendix-linear-acoustic-differentiated-split},
the estimates \eqref{eq:app2-mass-projection-L2},
\eqref{eq:appendix-linear-acoustic-radial-same-order} and \eqref{eq:appendix-linear-acoustic-radial-cut} give
\begin{equation}\label{eq:appendix-linear-acoustic-radial-low}
 \begin{aligned}
 &\|(\nabla f_I^{(-)},G_I^{(-)})_I\|_{L^1([0,t];L_x^2)}
 +\bigg\|\begin{pmatrix}
 \nabla\Psi_\rho\bigl[(v\cdot\nabla\log\varpi_R)\nabla\p_I\psi
 +\rho^{-3}(\p_I\widetilde{\Delta_\rho})\nabla\log\varpi_R\bigr]\\
 -\nabla\log\varpi_R\cdot(\rho\nabla\p_I\psi+v\p_I\widetilde{\Delta_\rho})
 \end{pmatrix}_I\bigg\|_{L^1([0,t];L_x^2)}\\
 &\le C(A_mM+R^{-1})\int_0^t\norm{(\p_I Z)_I(s)}_{L_x^2}\dd s,
 \end{aligned}
\end{equation}
where $|\nabla\log\varpi_R|+|v\cdot\nabla\log\varpi_R|\ls R^{-1}$.
Fix $0<t\le T$ and temporarily take the time norms over $[0,t]$.
In view of \eqref{eq:app2-mass-projection-L2}, \eqref{eq:app2-mass-projection-fourier} and $0\le\chi_+\le1$,
applying \eqref{eq:appendix-linear-acoustic-radial-same-order} in \eqref{eq:appendix-linear-acoustic-radial-project} yields
\begin{equation*}
 \begin{aligned}
 \|(\nabla f_I^{(+)},G_I^{(+)})_I\|_{L_t^1L_x^2}
 &\le C\int_0^t\|(\mathbf\Omega\nabla\p_I\psi,V_I,J_I-3\mathfrak m\p_I\widetilde{\Delta_\rho})_I(s)\|_{L_x^2}\dd s\\
 &\le Ct A_m\norm B_{L^\infty(0,\infty)}\norm{(\p_I Z)_I}_{C_tL_x^2}<\infty ,
 \end{aligned}
\end{equation*}
where the last step uses $Z\in C_tH_x^m$. The remaining source terms belong to $L_t^1L_x^2$ by \eqref{eq:appendix-linear-remainder-estimate} and \eqref{eq:appendix-linear-acoustic-radial-low}.
Due to $\p_I Z(0)=0$, we first put all the source terms in $L_t^1L_x^2$ in the estimate \eqref{eq:app2-acoustic-energy}. Estimating each of the finitely many indices $I$ separately gives $\norm{(\p_I Z)_I}_{LE}<\infty$.

Now apply \eqref{eq:app2-acoustic-energy} to $(\p_I\psi,-\p_I\widetilde{\Delta_\rho})$ in \eqref{eq:appendix-linear-acoustic-differentiated-split}.
Putting $(\nabla f_I^{(+)},G_I^{(+)})$ in $LE^*$ and dropping the term $\f{\p_I\psi}{|x|}$ on the left hand side, one obtains
\begin{equation*}
 \begin{aligned}
 &\norm{\p_I Z}_{C_tL_x^2}+\norm{\p_I Z}_{LE}\\
 &\le C\norm{(\nabla f_I,G_I)}_{L_t^1L_x^2}
 +C\|(\nabla f_I^{(-)},G_I^{(-)})\|_{L_t^1L_x^2}
 +C\|(\nabla f_I^{(+)},G_I^{(+)})\|_{LE^*}\\
 &\quad+C\norm{\begin{pmatrix}
 \nabla\Psi_\rho\bigl[(v\cdot\nabla\log\varpi_R)\nabla\p_I\psi
 +\rho^{-3}(\p_I\widetilde{\Delta_\rho})\nabla\log\varpi_R\bigr]\\
 -\nabla\log\varpi_R\cdot(\rho\nabla\p_I\psi+v\p_I\widetilde{\Delta_\rho})
 \end{pmatrix}}_{L_t^1L_x^2}.
 \end{aligned}
\end{equation*}
Taking the supremum on the left hand side and using \eqref{eq:app2-annular-norms} yield
\begin{equation*}
 \begin{aligned}
 \norm{(\p_I Z)_I}_{C_tL_x^2}
 &=\sup_{0\le s\le t}\big(\sum_I\norm{\p_I Z(s)}_{L_x^2}^2\big)^{\frac12}
 \le\big(\sum_I\norm{\p_I Z}_{C_tL_x^2}^2\big)^{\frac12},\\
 \norm{(\p_I Z)_I}_{LE}
 &=\sup_{d\in2^\Z}d^{-\frac12}\big(\sum_I\norm{\p_I Z}_{L^2([0,t]\times A_d)}^2\big)^{\frac12}
 \le\big(\sum_I\norm{\p_I Z}_{LE}^2\big)^{\frac12}.
 \end{aligned}
\end{equation*}
For any family of source terms $(F_I)_I$ on the right hand side, Minkowski's inequality gives
\begin{equation*}
 \begin{aligned}
 \big(\sum_I\norm{F_I}_{L_t^1L_x^2}^2\big)^{\frac12}
 &=\big[\sum_I\big(\int_0^t\norm{F_I(s)}_{L_x^2}\dd s\big)^2\big]^{\frac12}\\
 &\le\int_0^t\big(\sum_I\norm{F_I(s)}_{L_x^2}^2\big)^{\frac12}\dd s
 =\norm{(F_I)_I}_{L_t^1L_x^2},\\
 \big(\sum_I\norm{F_I}_{LE^*}^2\big)^{\frac12}
 &=\big[\sum_I\big(\sum_{d\in2^\Z}d^{\frac12}\norm{F_I}_{L^2([0,t]\times A_d)}\big)^2\big]^{\frac12}\\
 &\le\sum_{d\in2^\Z}d^{\frac12}\big(\sum_I\norm{F_I}_{L^2([0,t]\times A_d)}^2\big)^{\frac12}
 =\norm{(F_I)_I}_{LE^*}.
 \end{aligned}
\end{equation*}
Thus, taking the $\ell^2$ norm of the estimates indexed by $I$ and substituting \eqref{eq:appendix-linear-acoustic-radial-high} and \eqref{eq:appendix-linear-acoustic-radial-low}, one finds
\begin{equation*}
 \begin{aligned}
 &\norm{(\p_I Z)_I}_{C_tL_x^2}+\norm{(\p_I Z)_I}_{LE}\\
 &\le{} C\norm{(\nabla f_I,G_I)_I}_{L_t^1L_x^2}
       +C(A_mM+R^{-1})\int_0^t\norm{(\p_I Z)_I(s)}_{L_x^2}\dd s
       +C\epsilon\norm{(\p_I Z)_I}_{LE},
 \end{aligned}
\end{equation*}
where $C$ is independent of $m,t$. Choose $C\epsilon\le\frac{1}{2}$ and move the last term to the left hand side. The coefficient of the $LE$ norm is then $1-C\epsilon\ge\frac{1}{2}$.
It follows from \eqref{eq:appendix-linear-acoustic-radial-cut}, \eqref{eq:appendix-seed-contraction-radial-smallness} and the bound $T\le R$ after \eqref{eq:physical-seed-parameter-choice} that
\begin{equation*}
 T(A_mM+R^{-1})
 =\epsilon^{-\frac{1}{3}}A_m^{\frac{4}{3}}
    \bigl(T^{\frac{3}{4}}\norm B_{L^4(0,\infty)}\bigr)^{\frac{4}{3}}
    +\frac{T}{R}
 \le C(m+1)^{\frac{4}{3}}+1 .
\end{equation*}
Applying Gronwall's inequality and setting $t=T$ yield
\begin{equation}\label{eq:appendix-linear-acoustic-order-estimate}
 \begin{aligned}
 \|(\nabla\p_I\psi,\p_I\widetilde{\Delta_\rho})_I\|_{C_tL_x^2}
 +\|(\nabla\p_I\psi,\p_I\widetilde{\Delta_\rho})_I\|_{LE}
 \le e^{C(m+1)^{4/3}}\norm{(\nabla f_I,G_I)_I}_{L^1_tL_x^2}.
 \end{aligned}
\end{equation}

By \eqref{eq:appendix-linear-weighted-zero-state} and
\eqref{eq:appendix-linear-background-P}, one obtains
\begin{equation}\label{eq:appendix-linear-Uzero}
 \mathscr C_0\le P^C\norm{\varpi_R(f_v,f_\rho)}_{L^2_{t,x}}.
\end{equation}
Substituting \eqref{eq:appendix-linear-remainder-estimate} into \eqref{eq:appendix-linear-acoustic-order-estimate}
and then using \eqref{eq:appendix-linear-displacement-L2-order}
and \eqref{eq:appendix-linear-displacement-u-tame} give
\begin{equation}\label{eq:appendix-linear-fixed-order-recursion}
 \mathscr C_m\le
 \begin{cases}P^C\mathscr D_m,&1\le m\le b^*,\\ C_m(P)\mathscr D_m,&m>b^*.\end{cases}
\end{equation}
In view of \eqref{eq:appendix-linear-Uzero} and \eqref{eq:appendix-linear-fixed-order-recursion},
recursion over $1\le m\le b^*$ first gives $\mathscr C_{b^*}\le P^C\norm{\varpi_R(f_v,f_\rho)}_{L^2_tH_x^{b^*}}$.
Substitute successively into the estimates for $m>b^*$. Since $\mathfrak b_m$ and $\norm{\varpi_R(f_v,f_\rho)}_{L_t^2H_x^m}$ are nondecreasing in $m$, one obtains
\begin{equation}\label{eq:appendix-weighted-fixed-order}
 \begin{aligned}
 \mathscr C_m
 &\le P^{C(m+1)^2}e^{C(m+1)^5}
 \bigl(\norm{\varpi_R(f_v,f_\rho)}_{L^2_tH_x^m}+\mathfrak b_m\norm{\varpi_R(f_v,f_\rho)}_{L^2_tH_x^{b^*}}\bigr),
 \quad m\ge b^*,
 \end{aligned}
\end{equation}
where $\sum_{k=0}^m(k+1)\ls(m+1)^2$ and
$\sum_{k=0}^m(k+1)^4\ls(m+1)^5$ are used.

By \eqref{eq:seed-linear-inverse-definition}, one has
$\varpi_R(w,\sigma)=(u+\nabla\psi,\rho^{-3}\widetilde{\Delta_\rho})$.
Using $f_\rho=\rho^3 f_h$,
applying \eqref{eq:appendix-linear-multiplier-tame} to $\rho^3\varpi_R f_h$ and $\rho^{-3}\widetilde{\Delta_\rho}$,
and then invoking \eqref{eq:appendix-weighted-fixed-order} yield
\begin{equation}\label{eq:appendix-linear-weighted-space-order}
 \begin{aligned}
 \norm{\varpi_R(w,\sigma)}_{C_tH_x^b}
 &\le P^{C(b+1)^2}e^{C(b+1)^5}
 \bigl(\norm{\varpi_R f}_{C_tH_x^b}
       +\mathfrak b_b\norm{\varpi_R f}_{C_tH_x^{b^*}}\bigr),\quad b\ge b^*.
 \end{aligned}
\end{equation}
Here the higher order norms of $\rho^3$ and $\rho^{-3}$ multiply
$\norm{\varpi_R f_h}_{C_tL_x^\infty}$ and $\|\widetilde{\Delta_\rho}\|_{C_tL_x^\infty}$, respectively,
both of which are controlled by fixed order derivative estimates.

Multiply \eqref{eq:seed-linear-enthalpy-equations} by $\varpi_R$.
For $U=(U_v,U_h)$, define the first order spatial operator
\begin{equation*}
 \begin{aligned}
 (\mathcal L_\varpi(t)U)_v
 &=v\cdot\nabla U_v+(\nabla v)U_v+\nabla U_h
 -(v\cdot\nabla\log\varpi_R)U_v-U_h\nabla\log\varpi_R,\\
 (\mathcal L_\varpi(t)U)_h
 &=v\cdot\nabla U_h+U_v\cdot\nabla h
 +(1-2h)(\Div U_v-\nabla\log\varpi_R\cdot U_v)\\
 &\quad-(v\cdot\nabla\log\varpi_R+2\Div v)U_h.
 \end{aligned}
\end{equation*}
Then
\begin{equation}\label{eq:appendix-linear-weighted-time-diff}
 \begin{aligned}
 \varpi_R\p_t(w,\sigma)&=\varpi_R f-\mathcal L_\varpi(t)\bigl(\varpi_R(w,\sigma)\bigr),\\
 \varpi_R\p_t^2(w,\sigma)&=\varpi_R\p_t f-(\p_t\mathcal L_\varpi(t))\bigl(\varpi_R(w,\sigma)\bigr)\\
 &\quad-\mathcal L_\varpi(t)(\varpi_R f)+\mathcal L_\varpi(t)^2\bigl(\varpi_R(w,\sigma)\bigr).
 \end{aligned}
\end{equation}
Apply \eqref{eq:appendix-linear-multiplier-tame} to \eqref{eq:appendix-linear-weighted-time-diff}.
Note that $\mathcal L_\varpi^2\bigl(\varpi_R(w,\sigma)\bigr)$ contains first and second derivatives of $\varpi_R(w,\sigma)$ and first derivatives of the coefficients.
The zeroth order coefficient of $\p_t\mathcal L_\varpi$ involves at most $\p_t\nabla(v,h)$.
Through the higher-order coefficients multiply $\norm{\varpi_R(w,\sigma)}_{C_tH_x^{b^*}}$ or $\norm{\varpi_R f}_{C_tH_x^{b^*}}$,
then it follows from \eqref{eq:appendix-linear-weighted-space-order} that for $b\ge b^*$,
\begin{equation}\label{eq:appendix-linear-weighted-time-order}
 \begin{aligned}
 &\max_{0\le r\le2}\norm{\varpi_R\p_t^r(w,\sigma)}_{C_tH_x^{b-r}}
 \\
 &\le P^{C(b+1)^2}e^{C(b+1)^5}
 \bigl(\norm{\varpi_R f}_{C_tH_x^b}
       +\norm{\varpi_R\p_t f}_{C_tH_x^{b-1}}
 +\mathfrak b_b\norm{\varpi_R f}_{C_tH_x^{b^*}}\bigr).
 \end{aligned}
\end{equation}

Take $b=b^*+m$. One concludes from \eqref{eq:seed-frequency-Sobolev-norm} and
\eqref{eq:seed-correction-scale-norms} that for $\lambda\ge1$,
\begin{equation*}
 \norm{(w,\sigma)}_{E_b}\le\max_{0\le r\le2}\norm{\varpi_R\p_t^r(w,\sigma)}_{C_tH_x^{b-r}},
 \quad
 \norm{\varpi_R f}_{C_tH_x^b}+\norm{\varpi_R\p_t f}_{C_tH_x^{b-1}}\le 2\lambda^b\norm f_{F_b}.
\end{equation*}
In view of \eqref{eq:app2-weight-relative-derivatives}, applying the Leibniz formula to $\varpi_R^{-1}$ and then using
\eqref{eq:seed-correction-scale-norms-solution} give
\begin{equation*}
 \mathfrak b_b
 \le 1+e^{C(b+1)\log(b+2)}\lambda^{b+2}\norm{(v,h)}_{E_{b+2}} .
\end{equation*}
Substituting into \eqref{eq:appendix-linear-weighted-time-order} and using the bound $P\le e^{C_{b_1}G}$ in \eqref{eq:appendix-linear-background-P} and the inequality $\log\lambda\le G$, one obtains
\begin{equation}\label{eq:appendix-linear-finite-scaled}
 \begin{aligned}
 \norm{(w,\sigma)}_{E_{b^*+m}}
 &\le e^{C_{b^*}G(m+1)^6}
   \bigl(\norm f_{F_{b^*+m}}
      +(1+\norm{(v,h)}_{E_{b^*+m+2}})\norm f_{F_{b^*}}\bigr),\quad m\ge0.
 \end{aligned}
\end{equation}

Arguing as in the derivation of \eqref{eq:app2-derivative-shift}, for \(\ell\in\{0,2\}\) one has
\begin{equation}\label{eq:appendix-linear-allorder-division}
 \begin{aligned}
 \log\frac{e^{C_{b^*}G(m+1)^6}\lambda^{m+\ell}((m+\ell)!)^2
                      e^{\mathfrak a G(m+\ell)^{16}}}
               {\lambda^m(m!)^2e^{(\mathfrak a+\delta)Gm^{16}}}
 &\le G\bigl(C_{b^*}(m+1)^{15}-\delta m^{16}\bigr)
 \le C'_{b^*}G\delta^{-15}.
 \end{aligned}
\end{equation}
Divide \eqref{eq:appendix-linear-finite-scaled} by
$\lambda^m(m!)^2e^{(\mathfrak a+\delta)Gm^{16}}$.
Taking the supremum over $m$ and using \eqref{eq:seed-allorder-norms},
\eqref{eq:appendix-linear-allorder-division},
\eqref{eq:seed-allorder-background} and \eqref{eq:seed-Newton-neighborhood} yield
\begin{equation*}
 \begin{aligned}
 \norm{\cG_1(z)f}_{\mathcal E_{\mathfrak a+\delta}}
 \le e^{C_{b^*}G\delta^{-15}}\bigl(
       \norm f_{\mathcal F_{\mathfrak a}}
       +(1+\norm{(v,h)}_{\mathcal E_{\mathfrak a}})\norm f_{F_{b^*}}\bigr)
 \le e^{C_{b_1}^{\rm lin}G_1\delta^{-15}}\norm f_{\mathcal F_{\mathfrak a}} .
 \end{aligned}
\end{equation*}
The right inverse identity, the parity properties and the initial condition on the enthalpy component established below \eqref{eq:seed-linear-inverse-definition} now give \eqref{eq:seed-uniform-linear-inverse}.
\end{proof}

\subsection{Proof of Lemma~\ref{lem:physical-allorder-quadratic}}\label{subsec:appendix-proof-physical-allorder-quadratic}

\begin{proof}
Throughout the proof, time norms are taken over $[0,T]$ and spatial norms over $\R^3$.
By \eqref{eq:seed-frequency-Sobolev-norm} and the Cauchy-Schwarz inequality, one has
\begin{equation*}
 \|\widehat f\|_{L^1}
 \le\norm{\langle\xi/\lambda\rangle^{-2}}_{L^2_\xi}\norm f_{H_\lambda^2}
 \ls\lambda^{3/2}\norm f_{H_\lambda^2}.
\end{equation*}
Using also $\langle(\xi+\eta)/\lambda\rangle^k
\le 2^k(\langle\xi/\lambda\rangle^k+\langle\eta/\lambda\rangle^k)$ and the Fourier convolution formula,
one obtains for $k\ge2$
\begin{equation}\label{eq:appendix-quadratic-product}
 \begin{aligned}
 \norm{fg}_{H_\lambda^k}
 &\ls 2^k\bigl(\norm f_{H_\lambda^k}\norm{\widehat g}_{L^1}
                  +\norm{\widehat f}_{L^1}\norm g_{H_\lambda^k}\bigr)\\
 &\ls 2^k\lambda^{3/2}\bigl(\norm f_{H_\lambda^k}\norm g_{H_\lambda^2}
                  +\norm f_{H_\lambda^2}\norm g_{H_\lambda^k}\bigr).
 \end{aligned}
\end{equation}

In view of \eqref{eq:app2-scaled-sobolev-integer-expansion} and $\varpi_R\ge1$,
a further application of \eqref{eq:app2-weighted-scaled-sobolev-equivalence} yields
\begin{equation}\label{eq:appendix-quadratic-weighted-derivative}
 \begin{aligned}
  \norm{\p_i g}_{H_\lambda^k}
  \le 2^k\sum_{|\alpha|\le k}\lambda^{-|\alpha|}
       \norm{\varpi_R\nabla^\alpha\p_i g}_{L_x^2}
  \le \lambda e^{C(k+1)\log(k+2)}\norm{\varpi_Rg}_{H_\lambda^{k+1}} .
 \end{aligned}
\end{equation}

Let $b=b^*+m$, $r=0,1$ and $k=b-r$.
For scalar components $f,g$ of $w$ and $r_1,r_2\in\N_0$ with $r_1+r_2=r$,
take the two factors in \eqref{eq:appendix-quadratic-product} to be
$\varpi_R\p_t^{r_1}f$ and $\p_i\p_t^{r_2}g$.
It then follows from \eqref{eq:appendix-quadratic-weighted-derivative}
and \eqref{eq:seed-correction-scale-norms-solution} that
\begin{equation}\label{eq:appendix-quadratic-time-product}
 \begin{aligned}
 &\lambda^{-r}\norm{\varpi_R(\p_t^{r_1}f)\p_i\p_t^{r_2}g}_{C_tH_\lambda^k}\\
 \ls& e^{C(k+1)\log(k+2)}\lambda^{5/2}
 \bigl(\lambda^{-r_1}\norm{\varpi_R\p_t^{r_1}f}_{C_tH_\lambda^k}
             \lambda^{-r_2}\norm{\varpi_R\p_t^{r_2}g}_{C_tH_\lambda^3}\\
 &\qquad\qquad\qquad\qquad\quad+\lambda^{-r_1}\norm{\varpi_R\p_t^{r_1}f}_{C_tH_\lambda^2}
             \lambda^{-r_2}\norm{\varpi_R\p_t^{r_2}g}_{C_tH_\lambda^{k+1}}\bigr)\\
 \le& e^{C_{b^*}(m+1)^3}\lambda^{5/2}\norm w_{E_{b+1}}\norm w_{E_{b^*}},
 \end{aligned}
\end{equation}
the last step uses $k+r_1\le b$, $k+1+r_2\le b+1$ and $3+r_2\le b^*$.

On the basis of \eqref{eq:physical-bilinear}, one can differentiates $\cB(w,w)$ and applies
\eqref{eq:appendix-quadratic-time-product} term by term. By
\eqref{eq:seed-correction-scale-norms-source}, one obtains
\begin{equation}\label{eq:appendix-quadratic-finite-order}
 \begin{aligned}
 \norm{\cB(w,w)}_{F_b}
 &\le\max_{0\le r\le1}\sum_{\substack{r_1+r_2=r\\1\le i\le3}}
 \binom r{r_1}\lambda^{-r}
 \bigl(\norm{\varpi_R(\p_t^{r_1}w_v^i)\p_i\p_t^{r_2}w}_{C_tH_\lambda^{b-r}}\\
 &\hspace{10em}+2\norm{\varpi_R(\p_t^{r_1}w_h)\p_i\p_t^{r_2}w_v^i}_{C_tH_\lambda^{b-r}}\bigr)\\
 &\le e^{C_{b^*}(m+1)^3}\lambda^{5/2}\norm w_{E_{b^*+m+1}}\norm w_{E_{b^*}}.
 \end{aligned}
\end{equation}
Dividing \eqref{eq:appendix-quadratic-finite-order} by
$\lambda^m(m!)^2e^{(\mathfrak a+\delta)Gm^{16}}$, then
combining \eqref{eq:seed-allorder-norms} and \eqref{eq:seed-allorder-parameters} yields
\begin{equation*}
 \begin{aligned}
 \frac{\norm{\cB(w,w)}_{F_{b^*+m}}}{\lambda^m(m!)^2e^{(\mathfrak a+\delta)Gm^{16}}}
 &\le e^{C_{b^*}(m+1)^3}\lambda^{7/2}(m+1)^2
         e^{G[\mathfrak a((m+1)^{16}-m^{16})-\delta m^{16}]}
         \norm w_{\mathcal E_{\mathfrak a}}^2\\
 &\le e^{G[C'_{b^*}(m+1)^{15}-\delta m^{16}]}\norm w_{\mathcal E_{\mathfrak a}}^2
 \le e^{C_{b^*}^{\rm quad}G\delta^{-15}}\norm w_{\mathcal E_{\mathfrak a}}^2,
 \end{aligned}
\end{equation*}
the last two steps use $(m+1)^{16}-m^{16}\le16(m+1)^{15}$
and the argument in \eqref{eq:appendix-linear-allorder-division} to estimate
$C'_{b^*}(m+1)^{15}-\delta m^{16}$.

Taking the supremum over $m$ and using the parity properties stated before Lemma~\ref{lem:physical-allorder-quadratic}
gives \eqref{eq:seed-uniform-quadratic-remainder}.
\end{proof}

\subsection{Proof of Lemma~\ref{lem:seed-allorder-residual}}\label{subsec:appendix-proof-seed-allorder-residual}

\begin{proof}
	Retain the angular variable $\theta$ in \eqref{gm-7} and let $F(t,x,\theta)$ be any one of the profile coefficients
	\begin{equation*}
		\cL_0V_{N_1,1},\quad
		\cB(V_{r,1},V_{k,1}),\quad
		\cB_{\nabla\phi_1}(V_{r,1},\p_\theta V_{k,1}).
	\end{equation*}
	On expanding according to \eqref{eq:physical-first-linearization}, \eqref{eq:physical-bilinear} and
	\eqref{eq:physical-fast-bilinear}, each term contains at most three factors, one can take the
	$L^2_{x,\theta}$ norm of one profile factor and the $L^\infty_{x,\theta}$ norm of the remaining factors.

	By \eqref{eq:physical-base-spatial-Gevrey-state}, \eqref{eq:physical-base-spatial-Gevrey-time},
	\eqref{eq:physical-leading-derivative-bounds} and \eqref{eq:seed-profile-derivative-grades},
	together with the Sobolev embedding and the Leibniz formula, one obtains that for $n=\ell+|\alpha|+j$ and $\ell=0,1$,
	\begin{equation}\label{eq:appendix-seed-allorder-residual-coefficients}
		\begin{aligned}
			\|\p_t^\ell\nabla_x^\alpha\p_\theta^j F\|_{C_tL^2_{x,\theta}}
			&\le L_1^{C_{N_1}(n+1)}
			\sum_{\substack{n_1+n_2+n_3=n\\ n_i\ge0}}
			\f{n!}{n_1!\,n_2!\,n_3!}\prod_{i=1}^3(n_i!)^2
			\le L_1^{C_{N_1}(n+1)}(n!)^2,
		\end{aligned}
	\end{equation}
	the first derivatives already presented in the product are absorbed by $(n_i+1)!^2\le 4^{n_i}(n_i!)^2$.

	It follows from \eqref{eq:seed-profile-supports} that the spatial support of $F$ is contained in $B(0,C(1+T_1))$.
	Using also \eqref{eq:appendix-seed-background-weight-derivatives} and
	\eqref{eq:appendix-seed-allorder-residual-coefficients} yields
	\begin{equation}\label{eq:appendix-seed-allorder-residual-weighted-coefficients}
		\begin{aligned}
			\|\p_t^\ell\nabla_x^\alpha\p_\theta^j(\varpi_{R_1}F)\|_{C_tL^2_{x,\theta}}
			&\le \sum_{\beta\le\alpha}\binom{\alpha}{\beta}
			C^{|\beta|+1}|\beta|!R_1^{-|\beta|}
			\|\p_t^\ell\nabla_x^{\alpha-\beta}\p_\theta^j F\|_{C_tL^2_{x,\theta}}\\
			&\le L_1^{C_{N_1}(n+1)}(n!)^2 .
		\end{aligned}
	\end{equation}
	
	It was verified in Appendix~\ref{subsec:appendix-proof-seed-allorder-background} that $\phi_1$ satisfies
	the estimate \eqref{eq:app2-phase-graph-data-phase} for $A=0$ and $q=2$.
	Substituting \eqref{eq:appendix-seed-allorder-residual-weighted-coefficients}
	into \eqref{eq:app2-phase-graph-jets} and taking $p=2$, $q=1$ and $A=0$, one obtains
	\begin{equation}\label{eq:appendix-seed-allorder-residual-phase}
		\lambda_1^{-\ell-|\alpha|}
		\|\p_t^\ell\nabla_x^\alpha
			\bigl(\varpi_{R_1}(x)F(t,x,\lambda_1\phi_1(t,x))\bigr)\|_{C_tL^2_x}
		\le L_1^{C_{N_1}(\ell+|\alpha|+1)}((\ell+|\alpha|)!)^2,\quad \ell=0,1.
	\end{equation}

	Set $b=b_1+6+m$. Using \eqref{eq:seed-correction-scale-norms-source} and
	\eqref{eq:app2-scaled-sobolev-integer-expansion}, followed by
	\eqref{eq:appendix-seed-allorder-residual-phase} and \eqref{eq:app2-gevrey-shift}, we obtain
	\begin{equation}\label{eq:appendix-seed-allorder-residual-term-norm}
		\begin{aligned}
			\norm{F(t,x,\lambda_1\phi_1(t,x))}_{F_b}
			&\le 2^b\max_{0\le\ell\le1}\sum_{|\alpha|\le b-\ell}
			\lambda_1^{-\ell-|\alpha|}
			\|\p_t^\ell\nabla_x^\alpha
				\bigl(\varpi_{R_1}(x)F(t,x,\lambda_1\phi_1(t,x))\bigr)\|_{C_tL^2_x}\\
			&\le 2^b\binom{b+3}{3}L_1^{C_{N_1}(b+1)}(b!)^2
			\le L_1^{C_{N_1,b_1}(m+1)}(m!)^2.
		\end{aligned}
	\end{equation}
	Combining \eqref{gm-7} and \eqref{eq:appendix-seed-allorder-residual-term-norm} gives
	\begin{equation}\label{eq:appendix-seed-allorder-residual-finite}
		\begin{aligned}
			\lambda_1^{N_1}\norm{\Phi_1(0)}_{F_{b_1+6+m}}
			&\le \norm{[\cL_0V_{N_1,1}]_{\theta=\lambda_1\phi_1}}_{F_b}\\
			&\quad+\sum_{\substack{1\le r,k\le N_1\\r+k\ge N_1}}
			\lambda_1^{N_1-r-k}\norm{[\cB(V_{r,1},V_{k,1})]_{\theta=\lambda_1\phi_1}}_{F_b}\\
			&\quad+\sum_{\substack{1\le r,k\le N_1\\r+k\ge N_1+1}}
			\lambda_1^{N_1+1-r-k}
			\norm{[\cB_{\nabla\phi_1}(V_{r,1},\p_\theta V_{k,1})]_{\theta=\lambda_1\phi_1}}_{F_b}\\
			&\le (1+2N_1^2)L_1^{C_{N_1,b_1}(m+1)}(m!)^2
			\le L_1^{C_{N_1,b_1}(m+1)}(m!)^2 .
		\end{aligned}
	\end{equation}
	Take $\underline\Lambda(N_1,b_1+6)\ge C_{N_1,b_1}$, then it follows from
	\eqref{eq:seed-allorder-norms}, \eqref{eq:physical-seed-parameter-choice}
	and \eqref{eq:appendix-seed-allorder-residual-finite} that
	\begin{equation*}
		\begin{aligned}
			\lambda_1^{N_1}\norm{\Phi_1(0)}_{\mathcal F_1}
			&=\sup_{m\ge0}\f{\lambda_1^{N_1}\norm{\Phi_1(0)}_{F_{b_1+6+m}}}
				{\lambda_1^m(m!)^2e^{G_1m^{16}}}\\
			&\le L_1^{C_{N_1,b_1}}\sup_{m\ge0}
				\big(\f{L_1^{C_{N_1,b_1}}}{\lambda_1}\big)^m e^{-G_1m^{16}}
			\le\lambda_1\le e^{G_1}.
		\end{aligned}
	\end{equation*}
	By the mapping property in condition~\textup{(i)} of Section~\ref{subsec:physical-newton},
	$\Phi_1(0)\in F_b^0$ holds for all integers $b\ge b_1+6$.
	Substituting \eqref{eq:appendix-seed-allorder-residual-finite} into the definition of $\norm{\Phi_1(0)}_{\mathcal F_1}$ in \eqref{eq:seed-allorder-norms} yields \eqref{eq:seed-allorder-Newton-data}.
\end{proof}

\subsection{Proof of Lemma~\ref{lem:physical-seed}}\label{subsec:appendix-proof-physical-seed}

\begin{proof}
	The choices \eqref{eq:physical-seed-time} and
	\eqref{eq:physical-seed-parameter-choice-scales} give $T_1=T_0$.
	As shown at the end of Section~\ref{subsec:physical-newton}, the pair $(v_1,h_1)$ is smooth on $[0,T_1]\times\R^3$,
	with $v_1$ odd and $h_1$ even.
	Due to $v_1(t,0)=0$, uniqueness of the solution to \eqref{eq:physical-flow} implies that $X_1(t,0)=0$.
	It follows from \eqref{eq:physical-leading-parity-support} that $\phi_1(t,0)=0$, and hence $\p_t\phi_1(t,0)=0$.
	This proves \eqref{eq:physical-seed-parity}.

	Combining \eqref{eq:seed-Newton-final-choices-order} and \eqref{eq:physical-seed-parameter-choice-scales} yields
	\begin{equation}\label{eq:appendix-seed-exact-parameter-smallness}
		\lambda_1^{-N_1+D_{b_1}}
		\le \lambda_1^{-4(s+10+s/\eta)-2}
		=\ve_1^4\lambda_1^{-2}.
	\end{equation}
	By \eqref{eq:physical-exact-correction-estimate}, \eqref{eq:app2-weight-relative-derivatives}
	and \eqref{eq:appendix-seed-exact-parameter-smallness}, together with $s<b_1$ and $\varpi_{R_1}\ge1$, one has
	\begin{equation}\label{eq:appendix-seed-exact-low-order-correction}
		\begin{gathered}
			\norm{(z_1)_v(0)}_{H^s_x}
			\ls_{b_1}\norm{\varpi_{R_1}(z_1)_v(0)}_{H^{b_1}_x}
			\le\ve_1^4\lambda_1^{-2},\\
			\max_{0\le r\le1}\sum_{|\alpha|\le1}
			\norm{\nabla^\alpha\p_t^rz_1}_{C_tL^\infty_x}
			\le\ve_1^4\lambda_1^{-2}.
		\end{gathered}
	\end{equation}

	In \eqref{eq:seed-Newton-final-choices-frequency}, choose $\underline\Lambda(N_1,b_1+6)$ according to the exponents in \eqref{eq:physical-seed-formal-estimates} and \eqref{eq:seed-approximate-center-errors} so that
	\begin{equation}\label{eq:appendix-seed-exact-frequency-comparisons}
		L_1^{C_{N_1,s}}\le\lambda_1,\quad L_1^{C_{N_1}}\le\lambda_1^{1/2}.
	\end{equation}
	Taking $t=0$ in \eqref{eq:physical-exact-correction-definition},
	then the initial condition in \eqref{eq:physical-exact-correction-equations} gives $(z_1)_h(0)=0$.

	Using \eqref{eq:round7-base-grades}, \eqref{eq:physical-seed-formal-estimates},
	\eqref{eq:appendix-seed-exact-low-order-correction} and \eqref{eq:appendix-seed-exact-frequency-comparisons}, one obtains
	\begin{equation*}
		\begin{aligned}
			\norm{v_1(0)}_{H^s_x}+\norm{h_1(0)}_{H^s_x}
			&\le \norm{v_0(0)}_{H^s_x}+\norm{v_1^a(0)-v_0(0)}_{H^s_x}
				+\norm{(z_1)_v(0)}_{H^s_x}+\norm{h_1^a(0)}_{H^s_x}\\
			&\ls_{s,\eta}\ve_1+\ve_1 L_1^{C_{N_1,s}}\lambda_1^{s-1}
				+\ve_1^4\lambda_1^{-2}
				+\ve_1^2 L_1^{C_{N_1,s}}\lambda_1^{s-2}\\
			&\ls_{s,\eta}\ve_1\lambda_1^s+\ve_1^2,
		\end{aligned}
	\end{equation*}
	which is \eqref{eq:physical-seed-state-initial}.
	It follows from \eqref{eq:physical-exact-correction-definition},
	\eqref{eq:seed-approximate-state} and \eqref{eq:appendix-seed-exact-low-order-correction} that
	\begin{equation*}
		\begin{gathered}
			\norm{v_1}_{L^\infty_{t,x}}
			\le\norm{v_1^a}_{L^\infty_{t,x}}+\norm{(z_1)_v}_{L^\infty_{t,x}}
			\ls\ve_1+\ve_1^4\lambda_1^{-2}\ls\ve_1,\\
			\norm{h_1}_{L^\infty_{t,x}}
			\le\norm{h_1^a}_{L^\infty_{t,x}}+\norm{(z_1)_h}_{L^\infty_{t,x}}
			\ls\ve_1^2+\ve_1^4\lambda_1^{-2}\ls\ve_1^2,
		\end{gathered}
	\end{equation*}
	which is \eqref{eq:physical-seed-state-size}.
	Choose $L_1$ sufficiently large so that $|h_1|\le1/4$ and $|v_1|\le1/(2\sqrt2)$, then
	\begin{equation*}
		\begin{gathered}
			\f12\le1-2h_1\le\f32,\quad
			\f12\le\sqrt{\f23}\le\rho_1\le\sqrt2\le2,\\
			|v_1|\le\f1{2\sqrt2}\le\f12\sqrt{1-2h_1},
		\end{gathered}
	\end{equation*}
	this is \eqref{eq:physical-seed-state-density-speed}.

	By \eqref{eq:seed-approximate-shear-size}, both $\nabla\phi_1(t,0)$ and $\vec a_1(t,0)$ are nonzero.
	In view of \eqref{eq:physical-leading-orthogonality}, the frame given by \eqref{eq:physical-seed-frame} is orthonormal.
	The relations \eqref{eq:physical-leading-initial} and \eqref{eq:seed-approximate-shear-size} imply that
	$p_1^{\rm fr}(0)=e_1$, $q_1^{\rm fr}(0)=e_2$ and $\mathfrak s_1(0)=\ve_1 L_1^{1000}$.

	Write
	\begin{equation}\label{eq:appendix-seed-exact-center-error}
		\mathbf E_1(t)=\mathbf E_1^a(t)+\nabla(z_1)_v(t,0).
	\end{equation}
	Combining \eqref{eq:physical-exact-correction-definition}, \eqref{eq:seed-approximate-center-gradient}
	and \eqref{eq:physical-seed-frame} yields
	\begin{equation*}
		\begin{aligned}
			\nabla v_1(t,0)
			&=\nabla v_0(t,0)
			+\f1{\nu_1}\vec a_1(t,0)\otimes(\nabla\phi_1)(t,0)+\mathbf E_1(t)\\
			&=\nabla v_0(t,0)
			+\mathfrak s_1(t)q_1^{\rm fr}(t)(p_1^{\rm fr}(t))^{\mathsf T}+\mathbf E_1(t),
		\end{aligned}
	\end{equation*}
	which is \eqref{eq:physical-seed-center}.
	By \eqref{eq:appendix-seed-exact-center-error},
	\eqref{eq:seed-approximate-center-errors}, \eqref{eq:appendix-seed-exact-low-order-correction}
	and \eqref{eq:appendix-seed-exact-frequency-comparisons}, for $r=0,1$ one obtains
	\begin{equation*}
		\begin{aligned}
			\sup_{0\le t\le T_1}|\p_t^r\mathbf E_1(t)|
			&\le \sup_{0\le t\le T_1}|\p_t^r\mathbf E_1^a(t)|
				+\norm{\nabla\p_t^r(z_1)_v}_{C_tL^\infty_x}\\
			&\ls \ve_1^{1+r}L_1^{C_{N_1}}\lambda_1^{-1}+\ve_1^4\lambda_1^{-2}
			\ls \ve_1^{1+r}\lambda_1^{-1/2}
			\le\ve_1^{1+r}\lambda_1^{-1/4}.
		\end{aligned}
	\end{equation*}
	Note that last step holds for $L_1$ sufficiently large. This proves \eqref{eq:physical-seed-error}.

	It follows from \eqref{eq:physical-base-parity-support-parity} that $v_0(t,0)=0$, so $D_0$ is reduced to $\p_t$ at the origin.
	Differentiating the unit directions in \eqref{eq:physical-seed-frame}
	and substituting \eqref{eq:physical-phase-gradient} and \eqref{eq:physical-amplitude} yield
	\begin{equation*}
		\begin{aligned}
			\dot p_1^{\rm fr}
			&=-(\mathbf I_3-p_1^{\rm fr}\otimes p_1^{\rm fr})
				(\nabla v_0)(t,0)^{\mathsf T}p_1^{\rm fr}\\
			&=-(\nabla v_0)(t,0)^{\mathsf T}p_1^{\rm fr}
				+\big(p_1^{\rm fr}\cdot(\nabla v_0)(t,0)p_1^{\rm fr}\big)p_1^{\rm fr},\\
			\dot q_1^{\rm fr}
			&=(\mathbf I_3-q_1^{\rm fr}\otimes q_1^{\rm fr})\big(
				-(\nabla v_0)(t,0)q_1^{\rm fr}
				+2\big(p_1^{\rm fr}\cdot(\nabla v_0)(t,0)q_1^{\rm fr}\big)p_1^{\rm fr}\big)\\
			&=-(\nabla v_0)(t,0)q_1^{\rm fr}
				+2\big(p_1^{\rm fr}\cdot(\nabla v_0)(t,0)q_1^{\rm fr}\big)p_1^{\rm fr}
				+\big(q_1^{\rm fr}\cdot(\nabla v_0)(t,0)q_1^{\rm fr}\big)q_1^{\rm fr}.
		\end{aligned}
	\end{equation*}

	Differentiating the shear coefficient in \eqref{eq:physical-seed-frame}, using
	\eqref{eq:physical-phase-gradient}, \eqref{eq:physical-amplitude} and
	$p_1^{\rm fr}\cdot q_1^{\rm fr}=0$, one obtains
	\begin{equation*}
		\begin{aligned}
			\f{\dot{\mathfrak s}_1}{\mathfrak s_1}
			&=\f{(\nabla\phi_1)(t,0)\cdot(\p_t\nabla\phi_1)(t,0)}
				{|(\nabla\phi_1)(t,0)|^2}
				+\f{\vec a_1(t,0)\cdot\p_t\vec a_1(t,0)}{|\vec a_1(t,0)|^2}\\
			&=-p_1^{\rm fr}\cdot(\nabla v_0)(t,0)p_1^{\rm fr}
				-q_1^{\rm fr}\cdot(\nabla v_0)(t,0)q_1^{\rm fr},
		\end{aligned}
	\end{equation*}
	which is \eqref{eq:physical-seed-frame-evolution}.
\end{proof}

\subsection{Proof of Lemma~\ref{lem:physical-seed-flow-properties}}\label{subsec:appendix-proof-physical-seed-flow-properties}

\begin{proof}
	In view of \eqref{eq:seed-approximate-state} and \eqref{eq:physical-seed-state-density-speed},
	choosing $L_1$ sufficiently large so that $1/2\le\rho_1^a$ and $\rho_1\le2$.
	It follows from \eqref{eq:physical-exact-correction-definition} that
	\begin{equation*}
		\p_{t,x}\rho_1
		=\Big(\f{\rho_1}{\rho_1^a}\Big)^3\p_{t,x}\rho_1^a
		+\rho_1^3\p_{t,x}(z_1)_h.
	\end{equation*}
	Using also \eqref{eq:seed-radial-coefficients} and \eqref{eq:physical-exact-correction-estimate}, one can obtain
	\begin{equation}\label{eq:appendix-seed-exact-envelope-construction}
		\begin{aligned}
			&|\p_{t,x}(v_1,\rho_1)(t,x)|+
				|\nabla v_1(t,x)-(\nabla v_1(t,x))^{\mathsf T}|\\
			&\le C\big(B_1^a(|x|)+|\p_{t,x}z_1(t,x)|\big)\\
			&\le C\big(B_1^a(|x|)+\lambda_1^{-N_1+D_{b_1}}
				\left\langle\f{|x|}{R_1}\right\rangle^{-\frac54}\big)
			=:B_1(|x|),
		\end{aligned}
	\end{equation}
	where the function $B_1$ is nonnegative, bounded and nonincreasing.
	Changing variables to $r/R_1$ in \eqref{eq:appendix-seed-exact-envelope-construction},
	using \eqref{eq:seed-radial-smallness}, \eqref{eq:appendix-seed-exact-parameter-smallness}
	and $T_1\le R_1=\ve_1^{-2}$ yields
	\begin{equation*}
		\begin{aligned}
			&\norm{B_1}_{L^1(0,\infty)}+T_1^{3/4}\norm{B_1}_{L^4(0,\infty)}\\
			&\ls
				\norm{B_1^a}_{L^1(0,\infty)}+T_1^{3/4}\norm{B_1^a}_{L^4(0,\infty)}
				+\big(R_1+T_1^{3/4}R_1^{1/4}\big)\lambda_1^{-N_1+D_{b_1}}\\
			&\ls \ve_1+L_1^{-498}+\ve_1^{1/4}L_1^{753/2}
				+\ve_1^2\lambda_1^{-1}.
		\end{aligned}
	\end{equation*}
	Note that the right hand side tends to zero as $L_1\to\infty$, then we can choose $L_1$ sufficiently large so that the upper bound is at
    most $n_*/4$. This proves \eqref{eq:physical-seed-exact-radial}.

	By \eqref{eq:physical-exact-correction-definition}, for any unit vector $z\in\R^3$ one has
	\begin{equation*}
		\begin{aligned}
			z^{\mathsf T}\nabla^2h_1(t,x)z
			&=z^{\mathsf T}\nabla^2h_1^a(t,x)z+
				z^{\mathsf T}\nabla^2(z_1)_h(t,x)z\\
			&\le \lambda_{\max}(\nabla^2h_1^a(t,x))+
				|\nabla^2(z_1)_h(t,x)|_{\rm op}.
		\end{aligned}
	\end{equation*}
	Taking a unit eigenvector $z$ of $\nabla^2h_1(t,x)$ corresponding to its largest eigenvalue.
	Applying \eqref{eq:seed-positive-Hessian}, \eqref{eq:physical-exact-correction-estimate} and
	\eqref{eq:appendix-seed-exact-parameter-smallness} and then using $T_1\ve_1=6L_1^{-498}$ give
	\begin{equation*}
		\begin{aligned}
			&T_1^2\max\big\{0,\sup_{t,x}\lambda_{\max}(\nabla^2h_1(t,x))\big\}\\
			&\le T_1^2\max\big\{0,\sup_{t,x}\lambda_{\max}(\nabla^2h_1^a(t,x))\big\}
				+T_1^2\norm{\nabla^2(z_1)_h}_{L^\infty_{t,x}}\\
			&\ls L_1^{-996}+T_1^2\ve_1^4\lambda_1^{-2}
			\ls L_1^{-996},
		\end{aligned}
	\end{equation*}
	which is \eqref{eq:physical-seed-exact-curvature-flow-curvature}.

	The estimate \eqref{eq:appendix-seed-exact-envelope-construction}, together with
	\eqref{eq:seed-approximate-radial-envelope}, \eqref{eq:appendix-seed-exact-parameter-smallness} and
	$\lambda_1^{-2}L_1^{C_{N_1}}\le1$, gives
	\begin{equation*}
		\begin{aligned}
			\norm{\nabla v_1}_{L^\infty_{t,x}}\le B_1(0)
			\ls\ve_1\bigl(1+\lambda_1^{-2}L_1^{C_{N_1}}\bigr)+\ve_1 L_1^{1000}
				+\lambda_1^{-N_1+D_{b_1}}
			\ls\ve_1 L_1^{1000},
		\end{aligned}
	\end{equation*}
	which is \eqref{eq:physical-seed-exact-curvature-flow-gradient}.
	In view of \eqref{eq:physical-seed-state-size} and \eqref{eq:physical-seed-exact-curvature-flow-gradient},
	solving \eqref{eq:physical-flow} forwards and backwards in time shows that $X_1(t,\cdot)$ is a smooth diffeomorphism.

	Combining \eqref{eq:seed-Newton-threshold} and \eqref{eq:seed-newton-allorder-correction} yields
	\begin{equation*}
		\norm{z_1}_{E_{b_1+6}}\le\norm{z_1}_{\mathcal E_{\mathfrak a_\infty}}
		\le e^{-N_1\log\lambda_1+K_{b_1}G_1}\le e^{-(\gamma_{b_1}+1)G_1},
	\end{equation*}
	thus $z_1$ satisfies \eqref{eq:seed-Newton-neighborhood}.
	By \eqref{eq:physical-exact-correction-definition}, the background solution is now $(v_1,h_1)$,
	then taking $X=X_1$ and $s=0$ in \eqref{eq:appendix-linear-background-flow-Linfty}
	gives \eqref{eq:physical-seed-exact-curvature-flow-flow}.

	It follows from \eqref{eq:physical-exact-correction-definition}, \eqref{eq:seed-allorder-background},
	\eqref{eq:seed-newton-allorder-correction} and \eqref{gm-23} that
	\begin{equation}\label{eq:appendix-seed-exact-allorder-state}
		\norm{(v_1,h_1)}_{\mathcal E_{\mathfrak a_\infty}}
		\le e^{G_1}+\lambda_1^{-N_1}e^{K_{b_1}G_1}\le e^{C_{s,\eta}G_1}.
	\end{equation}
	By \eqref{eq:seed-correction-scale-norms-solution} and \eqref{eq:seed-allorder-norms},
	followed by \eqref{eq:appendix-seed-exact-allorder-state} and \eqref{eq:physical-seed-parameter-choice}, one has
	\begin{equation}\label{eq:appendix-seed-exact-weighted-state-sobolev}
		\begin{aligned}
			\max_{0\le r\le2}\sup_{0\le t\le T_1}
				\norm{\varpi_{R_1}\p_t^r(v_1,h_1)(t)}_{H_x^m}
			&\le \lambda_1^{m+2}\norm{(v_1,h_1)}_{E_{b_1+6+m}}\\
			&\le \lambda_1^{2m+2}(m!)^2 e^{(C_{s,\eta}+\mathfrak a_\infty m^{16})G_1}
			\le (m!)^2 L_1^{C_{s,\eta}(1+m^{16})}.
		\end{aligned}
	\end{equation}

	Setting $\lambda=1$ in \eqref{eq:app2-weighted-scaled-sobolev-equivalence} yields that for $m,k\in\N_0$,
	\begin{equation}\label{eq:appendix-seed-exact-weighted-derivative-shift}
		\begin{aligned}
			\sum_{|\alpha|=k}\norm{\varpi_{R_1}\nabla^\alpha f}_{H^m_x}
			&\le e^{C(m+1)\log(m+2)}\sum_{|\alpha|=k}\sum_{|\beta|\le m}
				\|\varpi_{R_1}\nabla^{\alpha+\beta} f\|_{L^2_x}\\
			&\le e^{C(m+k+1)\log(m+k+2)}\norm{\varpi_{R_1} f}_{H^{m+k}_x}.
		\end{aligned}
	\end{equation}

	For $0\le k\le2$, substituting \eqref{eq:appendix-seed-exact-weighted-state-sobolev} into
	\eqref{eq:appendix-seed-exact-weighted-derivative-shift},
	and then applying \eqref{eq:app2-derivative-shift}, we arrive at
	\begin{equation}\label{eq:appendix-seed-exact-weighted-state-shifts}
		\max_{0\le r\le2}\sup_{0\le t\le T_1}
		\|\varpi_{R_1}\nabla^k\p_t^r(v_1,h_1)(t)\|_{H_x^m}
		\le (m!)^2 L_1^{C_{s,\eta}(1+m^{16})}.
	\end{equation}

	In Lemma~\ref{lem:app2-weighted-flow}, taking $b=v_1$, $T=T_1$ and $R=R_1$,
	the flow map is then $X_1(t,\cdot)\circ X_1(s,\cdot)^{-1}$.
	Substitution of \eqref{eq:physical-seed-state-size}, \eqref{eq:physical-seed-exact-curvature-flow-flow},
	\eqref{eq:physical-seed-exact-curvature-flow-gradient} and \eqref{eq:physical-seed-parameter-choice}
	into \eqref{eq:app2-weighted-flow-data} gives
	\begin{equation}\label{eq:appendix-seed-exact-weighted-flow-constants}
		\begin{gathered}
			K+T_1\le L_1^{C_{s,\eta}},\quad
			I_0/R_1\ls\ve_1 T_1/R_1\ls1,\quad I_1\ls\ve_1 T_1 L_1^{1000}\ls L_1^{502},\\
			Q_m\le e^{C(m+2)^3\log(m+3)}L_1^{C_{s,\eta}(m+1)}.
		\end{gathered}
	\end{equation}
In both \eqref{eq:app2-weighted-flow-displacement} and
\eqref{eq:app2-weighted-flow-jets}, by taking $(t,0)$ and $(0,t)$,
the corresponding flow maps are $X_1(t,\cdot)$ and $X_1(t,\cdot)^{-1}$, respectively.
Set $\lambda=1$ in \eqref{eq:app2-weighted-scaled-sobolev-equivalence}, together with
\eqref{eq:appendix-seed-exact-weighted-flow-constants} and
\eqref{eq:appendix-seed-exact-weighted-state-shifts} gives
	\begin{equation}\label{eq:appendix-seed-exact-weighted-flow-spatial}
		\begin{aligned}
			\sup_{0\le t\le T_1}\norm{\varpi_{R_1} f(t)}_{H^m_x}
			&\le e^{C(m+1)\log(m+2)} Q_m\int_0^{T_1}
				\big(\norm{\varpi_{R_1}v_1(\tau)}_{L^2_x}
				+\norm{\varpi_{R_1}\nabla v_1(\tau)}_{H^m_x}\big)\dd\tau\\
			&\le (m!)^2 L_1^{C_{s,\eta}(1+m^{16})},
		\end{aligned}
	\end{equation}
	where $f\in\{X_1-\mathrm{id},X_1^{-1}-\mathrm{id},\nabla_yX_1-\mathbf I_3,(\nabla_yX_1)^{-1}-\mathbf I_3\}$.

	For $f=v_1,h_1$ and $0\le k\le2$, taking in \eqref{eq:app2-weighted-flow-composition}
	the functions $\nabla^k f(t,\cdot)$ and $X_1(t,\cdot)$.
	Then one deduces from \eqref{eq:appendix-seed-exact-weighted-state-shifts},
	\eqref{eq:appendix-seed-exact-weighted-flow-constants} and the Sobolev embedding that
	\begin{equation}\label{eq:appendix-seed-exact-composed-state-sobolev}
		\begin{aligned}
			&\sup_{0\le t\le T_1}\|\varpi_{R_1}\big((\nabla^k f(t))\circ X_1(t)\big)\|_{H_x^m}\\
			&\le Q_m\big(\sup_{0\le t\le T_1}\|\varpi_{R_1}\nabla^k f(t)\|_{H^m_x}
				+\sup_{0\le t\le T_1}\|\nabla^{k+1} f(t)\|_{L^\infty_x}
					\int_0^{T_1}\|\varpi_{R_1}v_1(\tau)\|_{H^m_x}\dd\tau\big)\\
			&\le (m!)^2 L_1^{C_{s,\eta}(1+m^{16})}.
		\end{aligned}
	\end{equation}

	Differentiating $X_1^{-1}(t,X_1(t,y))=y$ and $(\nabla_y X_1)^{-1}\nabla_y X_1=\mathbf I_3$,
	then it can be deduced from \eqref{eq:physical-flow}, \eqref{eq:physical-vh} and \eqref{eq:physical-gradient} that
	\begin{equation}\label{eq:appendix-seed-exact-flow-time-identities}
		\begin{aligned}
			\p_t X_1&=v_1\circ X_1,\qquad \p_t^2 X_1=-(\nabla h_1)\circ X_1,\\
			\p_t X_1^{-1}&=-(\nabla_x X_1^{-1})v_1,\\
			\p_t^2 X_1^{-1}&=\nabla_x\big((\nabla_x X_1^{-1})v_1\big)v_1
				-(\nabla_x X_1^{-1})\p_t v_1,\\
			\p_t\big((\nabla_y X_1)^{-1}\big)
			&=-(\nabla_y X_1)^{-1}\big((\nabla v_1)\circ X_1\big),\\
			\p_t^2\big((\nabla_y X_1)^{-1}\big)
			&=(\nabla_y X_1)^{-1}
				\big(2\big((\nabla v_1)\circ X_1\big)^2+(\nabla^2 h_1)\circ X_1\big).
		\end{aligned}
	\end{equation}

	Use \eqref{eq:app2-sobolev-product} to estimate $(\varpi_{R_1} f)(g-g_0)$,
	where $g_0$ is a constant. Combining this with the Sobolev embedding and Lemma~\ref{lem:app2-scaled-weight} yields
	\begin{equation}\label{eq:appendix-seed-exact-weighted-flow-product}
		\norm{\varpi_{R_1}fg}_{H_x^m}
		\le e^{C(m+3)^2\log(m+4)}\norm{\varpi_{R_1}f}_{H_x^{m+2}}
			\big(|g_0|+\norm{\varpi_{R_1}(g-g_0)}_{H_x^{m+2}}\big).
	\end{equation}
	The same argument can be applied when the order of the factors is reversed. Substituting the expression for $\p_t^2\big((\nabla_y X_1)^{-1}\big)$ in \eqref{eq:appendix-seed-exact-flow-time-identities} into \eqref{eq:appendix-seed-exact-weighted-flow-product}.
	Using also \eqref{eq:appendix-seed-exact-weighted-flow-spatial},
	\eqref{eq:appendix-seed-exact-composed-state-sobolev} and \eqref{eq:app2-derivative-shift}, one obtains
	\begin{equation*}
		\begin{aligned}
			\norm{\varpi_{R_1}\p_t^2\big((\nabla_y X_1)^{-1}\big)(t)}_{H_x^m}
			&\le e^{C(m+5)^2\log(m+6)}
				\big(1+\norm{\varpi_{R_1}\big((\nabla_y X_1)^{-1}-\mathbf I_3\big)(t)}_{H_x^{m+4}}\big)\\
			&\quad{}\times
				\big(\norm{\varpi_{R_1}\big((\nabla v_1)\circ X_1\big)(t)}_{H_x^{m+4}}^2+
				\norm{\varpi_{R_1}\big((\nabla^2 h_1)\circ X_1\big)(t)}_{H_x^{m+4}}\big)\\
			&\le (m!)^2 L_1^{C_{s,\eta}(1+m^{16})}.
		\end{aligned}
	\end{equation*}

	For $\p_t^r X_1^{-1}$ ($r=1,2$), proceed similarly, writing $\nabla_x X_1^{-1}$ as
	$\mathbf I_3+\nabla_x(X_1^{-1}-\mathrm{id})$ and applying \eqref{eq:appendix-seed-exact-weighted-state-shifts} to the velocity factor.
	For $\p_t^r\nabla_y X_1$, differentiating the identity for $\p_t^r X_1$ in \eqref{eq:appendix-seed-exact-flow-time-identities} and using \eqref{eq:appendix-seed-exact-weighted-derivative-shift} give the same estimate.
	Thus each field $f$ listed in \eqref{eq:physical-seed-exact-derivative-class} satisfies
	\begin{equation}\label{eq:appendix-seed-exact-weighted-time-sobolev}
		\max_{0\le r\le2}\sup_{0\le t\le T_1}
		\norm{\varpi_{R_1}\p_t^r f(t)}_{H_x^m}
		\le (m!)^2 L_1^{C_{s,\eta}(1+m^{16})}.
	\end{equation}

	Taking $k=m$ and Sobolev order $2$ in \eqref{eq:appendix-seed-exact-weighted-derivative-shift},
	then using \eqref{eq:appendix-seed-exact-weighted-time-sobolev}, \eqref{eq:app2-derivative-shift}
	and the Sobolev embedding yields
	\begin{equation*}
		\begin{aligned}
			\norm{\varpi_{R_1}\nabla^m\p_t^r f(t)}_{L_x^2\cap L_x^\infty}
			&\ls 3^{m/2}\sum_{|\alpha|=m}\norm{\varpi_{R_1}\nabla^\alpha\p_t^r f(t)}_{H_x^2}\\
			&\le e^{C(m+3)\log(m+4)}\norm{\varpi_{R_1}\p_t^r f(t)}_{H_x^{m+2}}
			\le (m!)^2 L_1^{C_{s,\eta}(1+m^{16})}.
		\end{aligned}
	\end{equation*}
	Thus one can take $H_{{\rm der},1}=L_1^{C_{s,\eta}}$, $K_{{\rm der},1}=1$ and
	$\Gamma_{{\rm der},1}=C_{s,\eta}\log L_1$. This proves \eqref{eq:physical-seed-exact-derivative-class}.
\end{proof}

\section{Proofs of the Lemmas in Section~\ref{sec:physical-one-step}}\label{sec:appendix-outer-proofs}

\subsection{Proof of Lemma~\ref{lem:physical-layer-amplitude-geometry}}\label{subsec:appendix-proof-physical-layer-amplitude-geometry}
The choice of the rotating frame and of the scalar amplitude equation below follows \cite[Section~4]{OpenAI2026}. In view of the length of the proof, we first state and prove several lemmas.

\begin{lemma}\label{lem:appendix-layer-history-trace}
Let $j\ge3$, suppose that the induction hypotheses in Section~\ref{subsec:physical-layer-induction} hold for layer $j$, and retain the notation of \eqref{gm-3} and \eqref{gm-4}.
Fix $y\in\R^3$. Given $f\in L^2((0,t_{j-1});\R^3)$ and $\xi_T\in\R^2$,
suppose that $\xi\in H^1((0,t_{j-1});\R^2)$ satisfies $\xi(0)=0$, $\xi(t_{j-1})=\xi_T$ and
\begin{equation}\label{gm-d1}
 a_y(\xi,\zeta)=-\int_0^{t_{j-1}} f\cdot(\mathbf M_j\zeta)\dd t,
 \quad \zeta\in H^1_0((0,t_{j-1});\R^2).
\end{equation}
Let $M\ge2$ bound $t_{j-1}+t_{j-1}^{-1}$ and the $L^\infty$ norms of $\mathbf M_j$, $\p_t\mathbf M_j$, $(\mathbf M_j^\perp)^{\mathsf T}(\nabla_yX_{j-1})^{-1}$ and $\mathbf H_{j-1}$ on $[0,t_{j-1}]$. Then
\begin{equation}\label{eq:app2-transverse-endpoint-trace}
 \norm{\p_t\xi}_{C([0,t_{j-1}];\R^2)}
 \le M^C\bigl(|\xi_T|+\norm{f}_{L^2((0,t_{j-1});\R^3)}\bigr).
\end{equation}
\end{lemma}

\begin{proof}
Set $\widetilde\xi=\xi-t\xi_T/t_{j-1}$, then $\widetilde\xi$ vanishes at both endpoints.
It follows from $(\mathbf M_j^\perp)^{\mathsf T}(\nabla_yX_{j-1})^{-1}\mathbf M_j=\mathbf I_2$
and \eqref{eq:appendix-poincare-one-end} that
\begin{equation*}
 \|\widetilde\xi\|_{H^1_t}
 \le M^C\big(\|\mathbf M_j\widetilde\xi\|_{L^2_t}
              +\|\p_t(\mathbf M_j\widetilde\xi)\|_{L^2_t}\big)
 \le M^C\|\p_t(\mathbf M_j\widetilde\xi)\|_{L^2_t}.
\end{equation*}
Taking $\zeta=\widetilde\xi$ in \eqref{gm-d1} and using \eqref{eq:physical-layer-history-coercivity} and \eqref{gm-4} yield
\begin{equation*}
 \begin{aligned}
  \|\widetilde\xi\|_{H^1_t}^2
  &\le M^C a_y(\widetilde\xi,\widetilde\xi)\\
  &= M^C\big(-a_y\big(\f{t}{t_{j-1}}\xi_T,\widetilde\xi\big)
        -\int_0^{t_{j-1}} f\cdot(\mathbf M_j\widetilde\xi)\dd t\big)\\
  &\le M^C\big(|\xi_T|+\norm{f}_{L^2_t}\big)\|\widetilde\xi\|_{H^1_t}.
 \end{aligned}
\end{equation*}
Due to $\xi=\widetilde\xi+t\xi_T/t_{j-1}$, one obtains
\begin{equation}\label{eq:appendix-layer-history-trace-H1}
 \norm{\xi}_{H^1_t}\le M^C\big(|\xi_T|+\norm{f}_{L^2_t}\big).
\end{equation}
Integrating by parts in \eqref{gm-d1} and using $\p_t^2\mathbf M_j=-\mathbf H_{j-1}\mathbf M_j$ give the equivalent distributional equation
\begin{equation}\label{eq:appendix-layer-history-forced-coordinates}
 \p_t^2\xi=(\mathbf M_j^{\mathsf T}\mathbf M_j)^{-1}\mathbf M_j^{\mathsf T}
                 \big[f-2(\p_t\mathbf M_j)\p_t\xi\big].
\end{equation}
Combining \eqref{eq:appendix-layer-history-forced-coordinates} with \eqref{eq:appendix-layer-history-trace-H1}, one has
\begin{equation*}
 \begin{aligned}
  \norm{\p_t\xi}_{C([0,t_{j-1}];\R^2)}
  \le t_{j-1}^{-1/2}\norm{\p_t\xi}_{L^2_t}
       +t_{j-1}^{1/2}\norm{\p_t^2\xi}_{L^2_t}
  \le M^C\big(|\xi_T|+\norm{f}_{L^2_t}\big),
 \end{aligned}
\end{equation*}
which is \eqref{eq:app2-transverse-endpoint-trace}.
\end{proof}

\begin{lemma}[Growth and propagation for the scalar amplitude equation]\label{lem:appendix-layer-scalar-growth}
Suppose that $0<\beta\le\beta_0$ and $T\ge\beta^{-1/2}$, where $\beta_0>0$ is a sufficiently small absolute constant.
Write $\mathscr T(\tau)=1+\beta^2\tau^4$. For $\gamma\ge0$,
let $V_\gamma$ solve
\begin{equation}\label{eq:appendix-layer-scalar-equation}
 (\mathscr T(\tau)V_\gamma')'=2(1-\beta^2\tau^2)V_\gamma,\quad
 V_\gamma(0)=1,\quad V_\gamma'(0)=\gamma
\end{equation}
on $[0,T]$, and set $U_\gamma=-V_\gamma'$.
Then $V_\gamma>0$ and
\begin{equation}\label{eq:appendix-layer-scalar-monotonicity}
 \begin{gathered}
 V_\gamma'\ge0\quad(\tau\le\beta^{-1/2}),\quad
 V_\gamma(\beta^{-1/2})\ge\cosh(1/\sqrt{2\beta}),\quad
 (\sqrt\beta\,\tau V_\gamma)'\ge0\quad(\tau\ge\beta^{-1/2}),\\
 \abs{\f{U_\gamma}{V_\gamma}}\le\sqrt2\,\coth(\sqrt2)\quad(\tau\ge1),\quad
 \abs{\f{U_0}{V_0}}\le\sqrt2\quad(0\le\tau\le T).
 \end{gathered}
\end{equation}
For $\tau\ge\beta^{-1/2}$, write $W_\gamma=\beta\tau-\beta\tau^2\f{U_\gamma}{V_\gamma}$. Then
\begin{equation}\label{eq:appendix-layer-scalar-direction}
 0\le W_\gamma\le3,\quad
W_\gamma^2=\f{2}{1+(\sqrt\beta\,\tau)^{-4}}+O(\sqrt\beta)\quad(\tau\ge2\beta^{-1/2}).
\end{equation}
Define $I(\tau)=\int_0^\tau \big(\mathscr T(u)V_0(u)^2\big)^{-1}\dd u$.
Let $\mathbf\Phi_0(\tau,\sigma)$ be the matrix of the two-parameter semigroup for $(U,V)=(-V',V)$ associated with \eqref{eq:appendix-layer-scalar-equation}. That is, for any solution $V$ of this differential equation,
\begin{equation*}
 \begin{pmatrix} U(\tau)\\ V(\tau)\end{pmatrix}
 =\mathbf\Phi_0(\tau,\sigma)
  \begin{pmatrix} U(\sigma)\\ V(\sigma)\end{pmatrix},
 \quad 0\le\sigma\le\tau\le T.
\end{equation*}
Then
\begin{equation}\label{eq:appendix-layer-scalar-propagator}
 \begin{gathered}
 V_\gamma(\tau)=V_0(\tau)(1+\gamma I(\tau)),\quad I(1)\ge\f12e^{-2\sqrt2},\\
 |\mathbf\Phi_0(\tau,\sigma)|_{\rm op}
 \le12T^8\f{V_0(\tau)}{V_0(\sigma)},\quad 0\le\sigma\le\tau\le T.
 \end{gathered}
\end{equation}
\end{lemma}

\begin{proof}
Taking $\beta_0\le\f12$. By \eqref{eq:appendix-layer-scalar-equation}, as long as $\tau\le\beta^{-1/2}$ and $V_\gamma>0$,
$\mathscr T(\tau)V_\gamma'$ is increasing, then $V_\gamma'\ge0$ and $V_\gamma>0$ persist up to $\tau=\beta^{-1/2}$.
Integrating twice on this interval and using $\mathscr T(\tau)\le2$ and $2(1-\beta^2\tau^2)\ge1$ yield
\begin{equation*}
 V_\gamma(\tau)\ge 1+\f{\gamma\tau}{2}
       +\f12\int_0^\tau(\tau-u)V_\gamma(u)\dd u
       \ge \cosh(\tau/\sqrt2),
\end{equation*}
where the last step follows by iterating the integral inequality starting with $V_\gamma\ge1$. At each iteration, substituting $\f{u^{2k}}{2^k(2k)!}$ into the integral
gives $\f{\tau^{2k+2}}{2^{k+1}(2k+2)!}$, and summation yields $\cosh(\tau/\sqrt2)$.

On an interval where $V_\gamma>0$, by differentiating $V_\gamma'/V_\gamma$, it follows from \eqref{eq:appendix-layer-scalar-equation} that
\begin{equation*}
 \big(\f{V_\gamma'}{V_\gamma}\big)'
 +\f{\mathscr T'}{\mathscr T}\,\f{V_\gamma'}{V_\gamma}
 +\big(\f{V_\gamma'}{V_\gamma}\big)^2
 =\f{2(1-\beta^2\tau^2)}{\mathscr T(\tau)}\le2.
\end{equation*}
Taking a positive solution $q$ of $q'=2-q^2$. Subtracting the two equations and using $\mathscr T'\ge0$ yield
\begin{equation*}
 \big(\f{V_\gamma'}{V_\gamma}-q\big)'
 +\big(\f{V_\gamma'}{V_\gamma}+q+\f{\mathscr T'}{\mathscr T}\big)
  \big(\f{V_\gamma'}{V_\gamma}-q\big)\le0.
\end{equation*}
Multiplying by the integrating factor $\mathscr T(\tau)V_\gamma(\tau)\exp(\int_\sigma^\tau q(u)\dd u)$ and integrating
the related inequality,
one finds that if $V_\gamma'/V_\gamma\le q$ at $\sigma$, then the comparison holds at all later times.

Taking $q(\tau)=\sqrt2\,\coth(\sqrt2\tau)$ so that $q'=2-q^2$. Since $q(\sigma)\to+\infty$ and
$V_\gamma'(\sigma)/V_\gamma(\sigma)\to\gamma$ as $\sigma\downarrow0$, for every $\tau>0$
one can choose $0<\sigma<\tau$ such that $V_\gamma'(\sigma)/V_\gamma(\sigma)\le q(\sigma)$.
When $\gamma=0$, taking $q\equiv\sqrt2$. The condition $V_0'(0)=0$ allows the comparison to start at $\sigma=0$. Thus
\begin{equation}\label{eq:appendix-layer-scalar-log-derivative-upper}
 \f{V_\gamma'}{V_\gamma}\le\sqrt2\,\coth(\sqrt2\tau)\quad(\tau>0),\quad
 \f{V_0'}{V_0}\le\sqrt2\quad(\tau\ge0).
\end{equation}

When $\tau\ge\beta^{-1/2}$, taking $\tilde\tau=(\sqrt\beta\,\tau)^{-1}$ and writing
$V_\gamma(\tau)=\tilde\tau F_\gamma(\tilde\tau)$.
Substituting $\p_\tau V_\gamma=-\sqrt\beta\,(\tilde\tau^2 F_\gamma+\tilde\tau^3\p_{\tilde\tau} F_\gamma)$ into
\eqref{eq:appendix-layer-scalar-equation} yields
\begin{equation}\label{eq:appendix-layer-scalar-reciprocal}
 \p_{\tilde\tau}\big((1+\tilde\tau^4)\p_{\tilde\tau} F_\gamma\big)
 = (2/\beta-2\tilde\tau^2)F_\gamma,\quad
 F_\gamma(1)>0,\quad \p_{\tilde\tau} F_\gamma(1)<0.
\end{equation}
Integrating \eqref{eq:appendix-layer-scalar-reciprocal} to the left from $\tilde\tau=1$ and using the positivity of the right
hand side, one obtains $F_\gamma>0$ and $\p_{\tilde\tau} F_\gamma<0$;
hence $\sqrt\beta\,\tau V_\gamma(\tau)$ is increasing. The relation $U_\gamma=-V_\gamma'$ and the definition of $W_\gamma$ give
$W_\gamma=-\sqrt\beta\,\p_{\tilde\tau} F_\gamma/F_\gamma$.
Setting $\mu(\tilde\tau)=\sqrt{(2-2\beta\tilde\tau^2)/(1+\tilde\tau^4)}$ in \eqref{eq:appendix-layer-scalar-reciprocal} yields
\begin{equation}\label{eq:appendix-layer-scalar-riccati}
 -\sqrt\beta\,\p_{\tilde\tau} W_\gamma
   =\mu^2-W_\gamma^2+\sqrt\beta\,\f{4\tilde\tau^3}{1+\tilde\tau^4}W_\gamma .
\end{equation}
By \eqref{eq:appendix-layer-scalar-log-derivative-upper}, at $\tilde\tau=1$ one has
\begin{equation*}
 W_\gamma
 =\sqrt\beta-\f{U_\gamma(\beta^{-1/2})}{V_\gamma(\beta^{-1/2})}
 \le\sqrt\beta+\sqrt2\,\coth(\sqrt2)<3.
\end{equation*}
Due to $\mu^2\le2$ and $4\tilde\tau^3/(1+\tilde\tau^4)\le2$, when $W_\gamma=3$
the right-hand side of \eqref{eq:appendix-layer-scalar-riccati} is at most $2-9+6\sqrt\beta<0$. Comparison to the left from $\tilde\tau=1$ gives $0\le W_\gamma\le3$.
It follows from $\beta\le\f12$ and $0\le\tilde\tau\le1$ that $1/\sqrt2\le\mu\le\sqrt2$ and $|\p_{\tilde\tau}\mu|\le8$.
For $W_\gamma-\mu$, one has
\begin{equation*}
 -\sqrt\beta\,\p_{\tilde\tau}(W_\gamma-\mu)
 =-(W_\gamma+\mu)(W_\gamma-\mu)
   +\sqrt\beta\big(\f{4\tilde\tau^3 W_\gamma}{1+\tilde\tau^4}+\p_{\tilde\tau}\mu\big).
\end{equation*}
An integrating factor with initial point $\tilde\tau=1$ yields
\begin{equation*}
 |W_\gamma-\mu|(\tilde\tau)
 \le 3e^{-(1-\tilde\tau)/\sqrt{2\beta}}+14\sqrt{2\beta}.
\end{equation*}
When $\tilde\tau\le\f12$, the exponential term is at most $2\sqrt{2\beta}$. Using
$W_\gamma+\mu\le3+\sqrt2$ and $\mu^2=(2-2\beta\tilde\tau^2)/(1+\tilde\tau^4)$
and then substituting the above estimate for $|W_\gamma-\mu|$, one obtains
\begin{equation*}
 \begin{aligned}
 \big|W_\gamma^2-\f{2}{1+(\sqrt\beta\,\tau)^{-4}}\big|
 &=\big|(W_\gamma+\mu)(W_\gamma-\mu)-\f{2\beta\tilde\tau^2}{1+\tilde\tau^4}\big|\\
 &\le (W_\gamma+\mu)\abs{W_\gamma-\mu}+\f{2\beta\tilde\tau^2}{1+\tilde\tau^4}\\
 &\le (3+\sqrt2)\big(3e^{-(1-\tilde\tau)/\sqrt{2\beta}}+14\sqrt{2\beta}\big)
      +\f{2\beta\tilde\tau^2}{1+\tilde\tau^4}\\
 &\le 20(3+\sqrt2)\sqrt{2\beta}+\f{\beta}{2}
 \le 130\sqrt\beta,\quad \tau\ge2\beta^{-1/2},
 \end{aligned}
\end{equation*}
which is \eqref{eq:appendix-layer-scalar-direction}.

When $\tau\le\beta^{-1/2}$, one has $U_\gamma/V_\gamma\le0$. If $\tau\ge\beta^{-1/2}$, the inequality $W_\gamma\ge0$ implies that
\begin{equation*}
 \f{U_\gamma}{V_\gamma}=\f1{\tau}-\f{W_\gamma}{\beta\tau^2}\le\f1{\tau}\le1.
\end{equation*}
One obtains from \eqref{eq:appendix-layer-scalar-log-derivative-upper} and the monotonicity of $\coth$ that
\begin{equation*}
 \begin{gathered}
 -\sqrt2\,\coth(\sqrt2)\le-\sqrt2\,\coth(\sqrt2\tau)
   \le\f{U_\gamma}{V_\gamma}\le1,\quad \tau\ge1,\\
 -\sqrt2\le\f{U_0}{V_0}\le1,\quad 0\le\tau\le T.
 \end{gathered}
\end{equation*}
These are the two estimates for $|U_\gamma/V_\gamma|$ and $|U_0/V_0|$ in \eqref{eq:appendix-layer-scalar-monotonicity}.

For any solution $V$ of \eqref{eq:appendix-layer-scalar-equation}, one has
$\big(\mathscr T(\tau)(V/V_0)'V_0^2\big)'=0$. Integration from $\sigma$ yields
\begin{equation}\label{eq:appendix-layer-scalar-variation}
 \begin{aligned}
 V(\tau)
 =\f{V_0(\tau)}{V_0(\sigma)}
 \big(V(\sigma)+\mathscr T(\sigma)\big(V'(\sigma)+\f{U_0(\sigma)}{V_0(\sigma)}V(\sigma)\big)
       \int_\sigma^\tau \f{V_0(\sigma)^2}{\mathscr T(u)V_0(u)^2}\dd u\big).
 \end{aligned}
\end{equation}
Taking $\sigma=0$ and $V=V_\gamma$ gives $V_\gamma=V_0(1+\gamma I)$.
It can be deduced from \eqref{eq:appendix-layer-scalar-log-derivative-upper} and $V_0(0)=1$ that $V_0(u)\le e^{\sqrt2 u}$.
The additional bound $\mathscr T(u)\le2$ for $0\le u\le1$ gives $I(1)\ge\f12e^{-2\sqrt2}$.

The monotonicity in \eqref{eq:appendix-layer-scalar-monotonicity} of $V_0$ for $\tau\le\beta^{-1/2}$ and
of $\tau V_0$ for $\tau\ge\beta^{-1/2}$ implies that for $0\le\sigma\le u\le T$,
$V_0(\sigma)/V_0(u)\le\max\{1,\sqrt\beta\,u\}\le T$ holds.
Moreover, $1\le\mathscr T(u)\le2T^4$, so the integral in \eqref{eq:appendix-layer-scalar-variation} is at most $T^3$.
Differentiating \eqref{eq:appendix-layer-scalar-variation} and then applying \eqref{eq:appendix-layer-scalar-monotonicity}
and the Cauchy--Schwarz inequality yield
\begin{equation*}
 \begin{aligned}
 \abs{(U(\tau),V(\tau))}
 &\le\sqrt3\,|V(\tau)|
+\f{V_0(\tau)}{V_0(\sigma)}
       \f{\mathscr T(\sigma)}{\mathscr T(\tau)}
       \Big(\f{V_0(\sigma)}{V_0(\tau)}\Big)^2
       \big|V'(\sigma)+\f{U_0(\sigma)}{V_0(\sigma)}V(\sigma)\big|\\
 &\le \big(\sqrt3+6T^7+2\sqrt3\,T^6\big)
          \f{V_0(\tau)}{V_0(\sigma)}\abs{(U(\sigma),V(\sigma))}\\
 &\le 12T^8\f{V_0(\tau)}{V_0(\sigma)}\abs{(U(\sigma),V(\sigma))},
 \end{aligned}
\end{equation*}
which is \eqref{eq:appendix-layer-scalar-propagator}.
\end{proof}

\begin{proof}[Proof of Lemma \ref{lem:physical-layer-amplitude-geometry}]
Writing $\mathfrak s=\mathfrak s_{j-1}(t_{j-1})$, and throughout this proof taking
\begin{equation*}
 (p(t),q(t),n(t))=(p_{j-1}^{\rm fr}(t),q_{j-1}^{\rm fr}(t),n_{j-1}^{\rm fr}(t)).
\end{equation*}
Denote the phase gradient and the velocity gradient evaluated along the flow by
\begin{equation*}
 \varphi_{j}(t,y)=(\nabla\phi_j)(t,X_{j-1}(t,y)),\quad
 \mathbf V_{j-1}(t,y)=(\nabla v_{j-1})(t,X_{j-1}(t,y)).
\end{equation*}
Define
\begin{equation*}
 \begin{aligned}
 K_{{\rm flow},j}
 &=2+\norm{\big(\nabla_y X_{j-1},(\nabla_y X_{j-1})^{-1},
       \p_t\nabla_y X_{j-1},\mathbf V_{j-1},(\nabla^2h_{j-1})\circ X_{j-1}\big)}
       _{L^\infty ([0,T_j];W^{1,\infty}(\R^3))}\\
 &\quad+T_j+\alpha_j^{-1}+\mathfrak s^{-1}
       +\begin{cases} 0,&j=2,\\ t_{j-1}^{-1},&j\ge3 .\end{cases}
 \end{aligned}
\end{equation*}
By the estimates for derivatives of order at most three in \eqref{eq:physical-induction-weighted-derivatives},
followed by \eqref{eq:physical-induction-coupling}, \eqref{eq:physical-target-time} and
\eqref{eq:physical-layer-time-nesting}, one obtains
\begin{equation}\label{eq:appendix-layer-flow-geometry-constants}
 \log K_{{\rm flow},j}\ls
 \begin{cases}
  \log L_1,&j=2,\\
  L_{j-1}^{7/16}+\log L_1,&j\ge3,
 \end{cases}
\end{equation}
where for $j\ge3$ one uses $t_2\le t_{j-1}\le T_1$, and $L_{j-1}^{7/16}=L_j^{7/32}$.

When $j\ge3$, for $x^*\in\operatorname{span}\{p(t_{j-1}),q(t_{j-1})\}$,
let $\xi_j^{[x^*]}$ denote the minimizing path for \eqref{eq:physical-layer-history-action} at $y=0$.
Its initial value is zero and its terminal value is determined by \eqref{gm-d2}, namely,
\begin{equation*}
	\xi_j^{[x^*]}(0,0)=0,\quad
	\xi_j^{[x^*]}(t_{j-1},0)
	=(\mathbf M_j^\perp)^{\mathsf T}
	(\nabla_yX_{j-1}(t_{j-1},0))^{-1}x^*.
\end{equation*}
Integration by parts in \eqref{eq:physical-layer-history-euler-lagrange} gives that for the two terminal values $x^*,y^*$,
\begin{equation*}
 x^*\cdot\mathbf\Lambda_j y^*
 \defeq x^*\cdot\p_t(\mathbf M_j\xi_j^{[y^*]})(t_{j-1},0)
 =a_0(\xi_j^{[y^*]},\xi_j^{[x^*]})=y^*\cdot\mathbf\Lambda_j x^* .
\end{equation*}
It follows from \eqref{eq:physical-layer-history-coercivity} that $\mathbf\Lambda_j$ is positive semidefinite.
Set
\begin{equation*}
 \ell^{-1}=t_{j-1}^{-1}+\norm{\nabla v_{j-1}}_{L^\infty([0,t_{j-1}]\times\R^3)}
                   +\norm{\nabla^2h_{j-1}}_{L^\infty([0,t_{j-1}]\times\R^3)}^{1/2}.
\end{equation*}
Combining \eqref{eq:physical-induction-activation}, \eqref{eq:physical-induction-low-derivatives}
and \eqref{eq:physical-induction-center} yields
\begin{equation*}
 \f{\ell^{-1}}{\mathfrak s}\ls 1+
 \begin{cases}
  L_1^{500}e^{-L_2^{1/4}/2},&j=3,\\
  e^{(L_{j-2}^{1/4}-L_{j-1}^{1/4})/2},&j\ge4
 \end{cases}
 \ls1 .
\end{equation*}
By \eqref{gm-3} and \eqref{eq:physical-layer-phase-gradient-flow},
we know that $\varphi_{j}(t,0)\ne0$ and the range of $\mathbf M_j(t,0)$ is $\varphi_{j}(t,0)^\perp$. Taking
\begin{equation}\label{eq:appendix-layer-history-comparison-displacement}
 \tilde{x}^*(t)=\max\Big\{0,1+\f{t-t_{j-1}}{\ell}\Big\}
       \big(\mathbf I_3-\f{\varphi_{j}(t,0)\otimes \varphi_{j}(t,0)}{|\varphi_{j}(t,0)|^2}\big)x^*,
 \quad 0\le t\le t_{j-1}.
\end{equation}
Due to $\ell\le t_{j-1}$, one has $\tilde{x}^*(t)=0$ on $[0,t_{j-1}-\ell]$.
The relation \eqref{gm-d2} implies that $x^*\in \varphi_{j}(t_{j-1},0)^\perp$, so $\tilde{x}^*(t_{j-1})=x^*$.

Applying the left inverse of $\mathbf M_j(t,0)$ to $\tilde{x}^*(t)$, set
\begin{equation*}
 \tilde{\xi}(t)=(\mathbf M_j^\perp)^{\mathsf T}
   (\nabla_y X_{j-1}(t,0))^{-1}\tilde{x}^*(t).
\end{equation*}
The path $\tilde{x}^*$ is continuous and piecewise smooth and the left inverse is smooth, so $\tilde{\xi}\in H^1((0,t_{j-1});\R^2)$.
It holds that $\mathbf M_j(t,0)\tilde{\xi}(t)=\tilde{x}^*(t)$ with $\tilde{\xi}(0)=0$ and $\tilde{\xi}(t_{j-1})=\xi_j^{[x^*]}(t_{j-1},0)$.

An application of \eqref{eq:physical-layer-phase-gradient-transport} along $X_{j-1}(t,0)$ gives $\p_t \varphi_{j}(t,0)=-\mathbf V_{j-1}(t,0)^{\mathsf T}\varphi_{j}(t,0)$, then the chain rule yields
\begin{equation}\label{eq:appendix-layer-history-comparison-projection}
 \begin{aligned}
 \big|\p_t\big(\mathbf I_3-\f{\varphi_{j}\otimes\varphi_{j}}{|\varphi_{j}|^2}\big)\big|_{\rm op}
 &\le 2\big|\p_t\f{\varphi_{j}}{|\varphi_{j}|}\big|\\
 &=2\big|\big(\mathbf I_3-\f{\varphi_{j}\otimes\varphi_{j}}{|\varphi_{j}|^2}\big)
      \f{\mathbf V_{j-1}^{\mathsf T}\varphi_{j}}{|\varphi_{j}|}\big|\\
 &\le 2\norm{\nabla v_{j-1}}_{L^\infty([0,t_{j-1}]\times\R^3)},
 \end{aligned}
\end{equation}
where both $\varphi_{j}$ and $\mathbf V_{j-1}$ are evaluated at $(t,0)$.

On $[t_{j-1}-\ell,t_{j-1}]$, the factor multiplying $x^*$ in \eqref{eq:appendix-layer-history-comparison-displacement} is at most $1$
and its derivative is $\ell^{-1}$. Taking the path $\tilde{\xi}$ in \eqref{eq:physical-layer-history-action}.
In view of \eqref{gm-4} and \eqref{eq:appendix-layer-history-comparison-projection},
using the Leibniz formula, the definition of $\ell$ and $\ell^{-1}\ls\mathfrak s$, one obtains
\begin{equation}\label{eq:appendix-layer-history-endpoint-form}
 \begin{aligned}
 0\le x^*\cdot\mathbf\Lambda_jx^*
 &=a_0(\xi_j^{[x^*]},\xi_j^{[x^*]})\le a_0(\tilde{\xi},\tilde{\xi})\\
 &=\int_{t_{j-1}-\ell}^{t_{j-1}}
   \bigl(|\p_t\tilde{x}^*(t)|^2
      -\tilde{x}^*(t)^{\mathsf T}\mathbf H_{j-1}(t,0)\tilde{x}^*(t)\bigr)\dd t\\
 &\le\int_{t_{j-1}-\ell}^{t_{j-1}}
    \Big[\big(\ell^{-1}+2\norm{\nabla v_{j-1}}_{L^\infty([0,t_{j-1}]\times\R^3)}\big)^2
         +\norm{\nabla^2h_{j-1}}_{L^\infty([0,t_{j-1}]\times\R^3)}\Big]|x^*|^2\dd t\\
 &\le\big(2\ell^{-1}+8\ell\norm{\nabla v_{j-1}}_{L^\infty([0,t_{j-1}]\times\R^3)}^2
                     +\ell\norm{\nabla^2h_{j-1}}_{L^\infty([0,t_{j-1}]\times\R^3)}\big)|x^*|^2\\
 &\le 11\ell^{-1}|x^*|^2\ls\mathfrak s|x^*|^2 .
 \end{aligned}
\end{equation}

In the following calculation, we take $t=t_{j-1}$. It follows from \eqref{eq:physical-layer-history-amplitude} and \eqref{eq:physical-induction-center} that
the matrix of $\mathcal T_j$ defined by \eqref{gm-d3} in the basis $(p(t_{j-1}),q(t_{j-1}))$ is
\begin{equation}\label{eq:appendix-layer-history-endpoint-matrix}
 \begin{aligned}
 \mathcal T_j&=\mathbf\Lambda_j-
 \begin{pmatrix}0&0\\ \mathfrak s&0\end{pmatrix}
 -\begin{pmatrix}p(t_{j-1})^{\mathsf T}\\q(t_{j-1})^{\mathsf T}\end{pmatrix}
 \big[\nabla v_{j-2}(t_{j-1},0)+\mathbf E_{j-1}(t_{j-1})\big](p(t_{j-1}),q(t_{j-1})).
 \end{aligned}
\end{equation}
By \eqref{eq:physical-induction-activation}, the norm of the last term is at most $\mathfrak s/L_{j-1}$, and
$p(t_{j-1})\cdot\mathcal T_jp(t_{j-1})>0$.
If $x^*_j=-p(t_{j-1})$ is chosen in \eqref{eq:physical-layer-history-trial-endpoint}, then
\begin{equation*}
 q(t_{j-1})\cdot\mathcal T_jx^*_j\ge \mathfrak s/4,\quad -C\mathfrak s\le p(t_{j-1})\cdot\mathcal T_jx^*_j<0.
\end{equation*}
If $q(t_{j-1})\cdot\mathcal T_jp(t_{j-1})>-\mathfrak s/4$, it follows from \eqref{eq:appendix-layer-history-endpoint-matrix}
and the symmetry of $\mathbf\Lambda_j$ that $(\mathbf\Lambda_j)_{pq}\ge \mathfrak s/2$.
Substituting this into \eqref{eq:physical-layer-history-trial-endpoint} and then using \eqref{eq:appendix-layer-history-endpoint-form} yield
\begin{equation*}
 \begin{gathered}
 p(t_{j-1})\cdot\mathcal T_jx^*_j=0,\\
 q(t_{j-1})\cdot\mathcal T_jx^*_j=\f{\det\mathcal T_j}{\mathfrak s}
 =\f{\det\mathbf\Lambda_j+\mathfrak s(\mathbf\Lambda_j)_{pq}+O(\mathfrak s^2/L_{j-1})}{\mathfrak s}
 \ge \mathfrak s/4,
 \end{gathered}
\end{equation*}
which is \eqref{eq:physical-layer-trial-amplitude}.
In both cases, $|x^*_j|\le C$.
Combining \eqref{eq:physical-layer-history-endpoint-choice} and \eqref{eq:physical-layer-trial-amplitude} gives
\begin{equation}\label{eq:appendix-layer-history-normalized-endpoint}
 |\xi_j^*|\le C\mathfrak s^{-1}|(\nabla_y X_{j-1}(t_{j-1},0))^{-1}|_{\rm op}.
\end{equation}
By \eqref{eq:physical-layer-history-endpoint-choice}, the linearity of $\mathcal T_j$ and
\eqref{eq:physical-layer-trial-amplitude}, one obtains
\begin{equation*}
 \begin{gathered}
 q(t_{j-1})\cdot\vec{\mathrm a}_j(t_{j-1},0)
  =\f{q(t_{j-1})\cdot\mathcal T_jx_j^*}{q(t_{j-1})\cdot\mathcal T_jx_j^*}=1,\\
 -C\le p(t_{j-1})\cdot\vec{\mathrm a}_j(t_{j-1},0)
  =\f{p(t_{j-1})\cdot\mathcal T_jx_j^*}{q(t_{j-1})\cdot\mathcal T_jx_j^*}\le0,
 \end{gathered}
\end{equation*}
which is \eqref{eq:physical-layer-history-end-value}.

For the above $\xi_j^*$, taking $y,y'\in\R^3$ with $y\ne y'$.
Define $\xi_j(\cdot,y), \xi_j(\cdot,y')$ by \eqref{eq:physical-layer-history-action}. Then
$\xi_j(\cdot,y)-\xi_j(\cdot,y')$ vanishes at both endpoints.
Write $\mathbf C_j=-2(\mathbf M_j^{\mathsf T}\mathbf M_j)^{-1}\mathbf M_j^{\mathsf T}\p_t\mathbf M_j$.
For $\zeta\in H^1_0((0,t_{j-1});\R^2)$, substitute $\xi_j(\cdot,y)+\epsilon\zeta$ into \eqref{eq:physical-layer-history-action}
and differentiate with respect to $\epsilon$ at $0$. This gives the stationarity condition $a_y(\xi_j(\cdot,y),\zeta)=0$, which is \eqref{gm-d1} with $f=0$.
The same holds at $y'$.
Subtracting the two instances of \eqref{eq:appendix-layer-history-forced-coordinates} for these paths yields
\begin{equation*}
 \begin{aligned}
 \p_t^2\big(\xi_j(t,y)-\xi_j(t,y')\big)
 &=\mathbf C_j(t,y)\p_t\xi_j(t,y)-\mathbf C_j(t,y')\p_t\xi_j(t,y')\\
 &=\mathbf C_j(t,y)\p_t\big(\xi_j(t,y)-\xi_j(t,y')\big)
 +\big(\mathbf C_j(t,y)-\mathbf C_j(t,y')\big)\p_t\xi_j(t,y').
 \end{aligned}
\end{equation*}
Due to $(\mathbf M_j^{\mathsf T}\mathbf M_j)^{-1}\mathbf M_j^{\mathsf T}\mathbf M_j=\mathbf I_2$,
the difference $\xi_j(\cdot,y)-\xi_j(\cdot,y')$ satisfies \eqref{eq:appendix-layer-history-forced-coordinates} at $y$ with source term
\begin{equation}\label{eq:appendix-layer-history-difference-source}
 f(t)=\mathbf M_j(t,y)\big(\mathbf C_j(t,y)-\mathbf C_j(t,y')\big)\p_t\xi_j(t,y').
\end{equation}

 For $(t,y)\in [0,t_{j-1}]\times\R^3$, it follows from \eqref{gm-3} and the orthonormality of the columns of $\mathbf M_j^\perp$
that for $z\in\R^2$,
\begin{equation*}
 |\mathbf M_j(t,y)z|\ge
 \f{|\mathbf M_j^\perp z|}{|(\nabla_yX_{j-1}(t,y))^{-1}|_{\rm op}}
 \ge K_{{\rm flow},j}^{-1}|z|.
\end{equation*}
Combining this with the definition of $K_{{\rm flow},j}$ and \eqref{gm-3} gives
\begin{equation}\label{eq:appendix-layer-history-coordinate-matrix-bounds}
 \begin{gathered}
 \max\big\{\norm{\mathbf M_j}_{L^\infty_{t,y}},\norm{\p_t\mathbf M_j}_{L^\infty_{t,y}},
          \norm{\p_{y_k}\mathbf M_j}_{L^\infty_{t,y}},
          \norm{\p_{y_k}\p_t\mathbf M_j}_{L^\infty_{t,y}}\big\}
 \le K_{{\rm flow},j},\quad 1\le k\le3,\\
 \norm{(\mathbf M_j^{\mathsf T}\mathbf M_j)^{-1}}_{L^\infty_{t,y}}
 \le K_{{\rm flow},j}^{2}.
 \end{gathered}
\end{equation}
Differentiating $\mathbf C_j$ yields
\begin{equation}\label{eq:appendix-layer-history-coordinate-matrix-differentiation}
 \begin{aligned}
 \p_{y_k}\mathbf C_j
 &=2(\mathbf M_j^{\mathsf T}\mathbf M_j)^{-1}
    \p_{y_k}(\mathbf M_j^{\mathsf T}\mathbf M_j)
    (\mathbf M_j^{\mathsf T}\mathbf M_j)^{-1}\mathbf M_j^{\mathsf T}\p_t\mathbf M_j\\
 &\quad-2(\mathbf M_j^{\mathsf T}\mathbf M_j)^{-1}
       \big((\p_{y_k}\mathbf M_j)^{\mathsf T}\p_t\mathbf M_j
           +\mathbf M_j^{\mathsf T}\p_{y_k}\p_t\mathbf M_j\big).
 \end{aligned}
\end{equation}
In \eqref{eq:appendix-layer-history-coordinate-matrix-differentiation}, substituting
$\p_{y_k}(\mathbf M_j^{\mathsf T}\mathbf M_j)=(\p_{y_k}\mathbf M_j)^{\mathsf T}\mathbf M_j+\mathbf M_j^{\mathsf T}\p_{y_k}\mathbf M_j$,
and then using \eqref{eq:appendix-layer-history-coordinate-matrix-bounds} to obtain
\begin{equation}\label{eq:appendix-layer-history-coordinate-coefficient-gradient}
 \begin{aligned}
 \norm{\nabla_y\mathbf C_j}_{L^\infty_{t,y}}
 &\le \sqrt3\max_{1\le k\le3}\norm{\p_{y_k}\mathbf C_j}_{L^\infty_{t,y}}\\
 &\le \sqrt3\big(2(K_{{\rm flow},j}^{2})^2(2K_{{\rm flow},j}^2)K_{{\rm flow},j}^2
                       +4K_{{\rm flow},j}^4\big)
 \le K_{{\rm flow},j}^{12}.
 \end{aligned}
\end{equation}

By \eqref{gm-3} and the definition of $K_{{\rm flow},j}$,
$(\mathbf M_j^\perp)^{\mathsf T}(\nabla_yX_{j-1})^{-1}$ and all the quantities needed for the endpoint estimate are controlled by $K_{{\rm flow},j}$.
Taking $M=K_{{\rm flow},j}$, $f=0$ and $\xi_T=\xi_j^*$ in \eqref{eq:app2-transverse-endpoint-trace} for both paths gives
\begin{equation}\label{eq:appendix-layer-history-single-path-trace}
 \max\big\{\norm{\p_t\xi_j(\cdot,y)}_{C_t},
           \norm{\p_t\xi_j(\cdot,y')}_{C_t}\big\}\le K_{{\rm flow},j}^{C}|\xi_j^*|.
\end{equation}
For $\xi_j(\cdot,y)-\xi_j(\cdot,y')$, one recovers \eqref{gm-d1} from \eqref{eq:appendix-layer-history-forced-coordinates} with $\xi_T=0$.
Substituting \eqref{eq:appendix-layer-history-difference-source} into \eqref{eq:app2-transverse-endpoint-trace}
and using \eqref{eq:appendix-layer-history-coordinate-matrix-bounds}, \eqref{eq:appendix-layer-history-coordinate-coefficient-gradient}
and \eqref{eq:appendix-layer-history-single-path-trace}, one obtains
\begin{equation}\label{eq:appendix-layer-history-difference-trace}
 \begin{aligned}
 \norm{\p_t\big(\xi_j(\cdot,y)-\xi_j(\cdot,y')\big)}_{C_t}
 &\le K_{{\rm flow},j}^C\norm{f}_{L^2_t}\\
 &\le K_{{\rm flow},j}^C\sqrt{t_{j-1}}\norm{\mathbf M_j}_{L^\infty_{t,y}}
       \norm{\nabla_y\mathbf C_j}_{L^\infty_{t,y}}
       |y-y'|\norm{\p_t\xi_j(\cdot,y')}_{C_t}\\
 &\le K_{{\rm flow},j}^C|y-y'|\,|\xi_j^*|.
 \end{aligned}
\end{equation}

In the amplitude difference given by \eqref{eq:physical-layer-history-amplitude}, adding and subtracting
$\mathbf M_j(t,y)\p_t\xi_j(t,y')$, it then follows from \eqref{eq:appendix-layer-history-coordinate-matrix-bounds},
\eqref{eq:appendix-layer-history-single-path-trace}, \eqref{eq:appendix-layer-history-difference-trace}
and \eqref{eq:appendix-layer-history-normalized-endpoint} that
\begin{equation}\label{eq:appendix-layer-history-label-variation}
 \begin{aligned}
 &\sup_{0\le t\le t_{j-1}}|\vec{\mathrm a}_j(t,y)|
   +\sup_{0\le t\le t_{j-1}}
        \f{|\vec{\mathrm a}_j(t,y)-\vec{\mathrm a}_j(t,y')|}{|y-y'|}\\
 &\le \norm{\mathbf M_j(\cdot,y)}_{L^\infty_t}
             \norm{\p_t\xi_j(\cdot,y)}_{C_t}
 +\norm{\mathbf M_j(\cdot,y)}_{L^\infty_t}
      \f{\norm{\p_t(\xi_j(\cdot,y)-\xi_j(\cdot,y'))}_{C_t}}{|y-y'|}\\
 &\quad +\f{\norm{\mathbf M_j(\cdot,y)-\mathbf M_j(\cdot,y')}_{L^\infty_t}}{|y-y'|}
                   \norm{\p_t\xi_j(\cdot,y')}_{C_t}\\
 &\le K_{{\rm flow},j}^C|\xi_j^*|
 \le K_{{\rm flow},j}^{C},\quad y\ne y'.
 \end{aligned}
\end{equation}

Write $\mathbf V_{0,j-2}(t)=\mathbf V_{j-2}(t,0)=(\nabla v_{j-2})(t,0)$, $\tau=\tau_j(t)$ and $\Theta_j=4 L_j L_{j-1}$.
By \eqref{eq:physical-induction-center}, \eqref{eq:physical-induction-coupling}, \eqref{eq:physical-target-time}
and \eqref{eq:physical-time-interval-choices}, for $j\ge 2$ and sufficiently large $L_1$ one has
\begin{equation}\label{eq:appendix-layer-geometry-time-margin}
 \sqrt{\beta_j}\,\tau_j(t_j)=L_j,\quad
 0\le\tau_j(T_j)-\tau_j(t_j)=
 \f{6L_{j+1}L_j\sqrt{\alpha_j \mathfrak s}}{\ve_1 e^{L_j^{1/4}/2}}
 \le\Theta_j^{-60},\quad \tau_j(T_j)\le\Theta_j.
\end{equation}
When $j=2$, one has $t_1=0$, and $\vec{\mathrm a}_2(0,y)=q_1^{\rm fr}(0)$ implies that
$\vec{\mathrm a}_2(0,y)-\vec{\mathrm a}_2(0,0)=0$.
When $j\ge3$, setting $y'=0$ in \eqref{eq:appendix-layer-history-label-variation} gives
$|\vec{\mathrm a}_j(t_{j-1},y)-\vec{\mathrm a}_j(t_{j-1},0)|
\le K_{{\rm flow},j}^{C}|y|$.
Using also \eqref{eq:physical-layer-phase-initial}, \eqref{eq:physical-layer-phase-gradient-flow}
and the definition of $K_{{\rm flow},j}$, one obtains that for $|y|\le\nu_j/2$,
\begin{equation}\label{eq:appendix-layer-ray-initial-variation}
 \begin{aligned}
 |\mathbf V_{j-1}(t,y)-\mathbf V_{j-1}(t,0)|+|\varphi_{j}(t_{j-1},y)-\varphi_{j}(t_{j-1},0)|
+|\vec{\mathrm a}_j(t_{j-1},y)-\vec{\mathrm a}_j(t_{j-1},0)|
 \le \nu_j K_{{\rm flow},j}^C .
 \end{aligned}
\end{equation}
Write
\begin{equation}\label{eq:appendix-layer-geometry-smallness-definition}
 \begin{gathered}
  V_*=1+\alpha_j^{-1}\big(\norm{\mathbf V_{0,j-2}}_{L^\infty(0,T_j)}
                       +\|\dot{\mathbf V}_{0,j-2}\|_{L^\infty(0,T_j)}^{1/2}\big),\quad
  E_*=\alpha_j^{-1}\norm{\mathbf E_{j-1}}_{L^\infty(0,T_j)},\\
  e_*=\Theta_j V_*^2\sqrt{\f{\alpha_j}{\mathfrak s}}
      +E_*+\f{\nu_j K_{{\rm flow},j}^{C}\sqrt{\mathfrak s}}{\alpha_j^{3/2}},
 \end{gathered}
\end{equation}
where $C$ is sufficiently large to control \eqref{eq:appendix-layer-ray-initial-variation}.
Taking $x=0$ and $(v,h)=(v_{j-2},h_{j-2})$ in \eqref{eq:physical-gradient} yields
$\dot{\mathbf V}_{0,j-2}=-\mathbf V_{0,j-2}^2-(\nabla^2h_{j-2})(t,0)$.
It can be deduced from \eqref{eq:physical-induction-low-derivatives}, \eqref{eq:physical-induction-coupling}
and \eqref{eq:physical-layer-time-nesting} that
\begin{equation}\label{eq:appendix-layer-old-gradient-scale}
 V_*\ls
 \begin{cases}
  1,&j=2,\\
  L_1^C,&j=3,\\
  e^{L_{j-2}^{1/4}},&j\ge4.
 \end{cases}
\end{equation}
When $j=2$, in view of \eqref{eq:physical-layer-lengths}, \eqref{eq:physical-outer-scales},
\eqref{eq:appendix-layer-old-gradient-scale}, \eqref{eq:physical-induction-center}
and \eqref{eq:appendix-layer-flow-geometry-constants},
substituting $\alpha_2=\ve_1$, $\mathfrak s=\ve_1L_1^{1000}$ and $\ve_1^{-1}=L_1^{\Lambda(s+10+s/\eta)}$ gives
\begin{equation}\label{eq:appendix-layer-seed-smallness-terms}
 \begin{gathered}
  \Theta_2^{61}V_*^2\sqrt{\f{\alpha_2}{\mathfrak s}}
  \le C(4L_1^2)^{61}L_1^{-500}\le CL_1^{-378},\\
  \Theta_2^{60}E_*
  \le (4L_1^2)^{60}\lambda_1^{-1/4}=4^{60}L_1^{120}\lambda_1^{-1/4},\\
  \begin{aligned}
   \Theta_2^{60}\f{\nu_2 K_{{\rm flow},2}^{C}\sqrt{\mathfrak s}}{\alpha_2^{3/2}}
   =(4L_1^2)^{60}K_{{\rm flow},2}^{C}
            L_1^{500+\Lambda(s+10+s/\eta)}e^{-8L_1^{1/4}}
   \le L_1^C e^{-8L_1^{1/4}} .
  \end{aligned}
 \end{gathered}
\end{equation}
When $j\ge3$, one deduces from \eqref{eq:physical-induction-center}, \eqref{eq:physical-induction-coupling},
\eqref{eq:physical-layer-lengths} and \eqref{eq:appendix-layer-old-gradient-scale} that
\begin{equation}\label{eq:appendix-layer-old-gradient-smallness}
 \begin{aligned}
  \Theta_j^{61}V_*^2\sqrt{\f{\alpha_j}{\mathfrak s}}
  &\le \sqrt2\,(4L_jL_{j-1})^{61}V_*^2 e^{-\f12L_{j-1}^{1/4}}\\
  &\le
  \begin{cases}
   \exp\big(-\f12 L_{j-1}^{1/4}+C\log L_j\big),&j=3,\\
   \exp\big(-\f12 L_{j-1}^{1/4}+2L_{j-2}^{1/4}+C\log L_j\big),&j\ge4 .
  \end{cases}
 \end{aligned}
\end{equation}
Combining \eqref{eq:physical-induction-center}, \eqref{eq:physical-induction-coupling},
\eqref{eq:physical-layer-lengths}, \eqref{eq:physical-outer-scales}
and \eqref{eq:appendix-layer-flow-geometry-constants} yields
\begin{equation}\label{eq:appendix-layer-outer-smallness-terms}
 \begin{gathered}
  \Theta_j^{60}E_*
  \le \Theta_j^{60}\f{\ve_1}{\alpha_j}\lambda_{j-1}^{-1/4}
  \le 2\cdot4^{60}L_j^{90}e^{-\f14 L_{j-1}^{3/8}},\\
  \begin{aligned}
   \Theta_j^{60}\f{\nu_j K_{{\rm flow},j}^{C}\sqrt{\mathfrak s}}{\alpha_j^{3/2}}
   &\le 2^{3/2}\Theta_j^{60}K_{{\rm flow},j}^C L_1^{\Lambda(s+10+s/\eta)}
         e^{-8L_j^{1/4}+\f12 L_{j-1}^{1/4}}\\
   &\le \exp\big(-8L_j^{1/4}+C(L_j^{7/32}+\log L_j)\big).
  \end{aligned}
 \end{gathered}
\end{equation}
Substituting \eqref{eq:appendix-layer-seed-smallness-terms}, \eqref{eq:appendix-layer-old-gradient-smallness}
and \eqref{eq:appendix-layer-outer-smallness-terms} into \eqref{eq:appendix-layer-geometry-smallness-definition},
and then using $\Lambda\ge1000$ and $L_{j-2}^{1/4}=L_{j-1}^{1/8}$ ($j\ge4$), one obtains that for sufficiently large $L_1$,
\begin{equation}\label{eq:appendix-layer-geometry-error-small}
 e_*\Theta_j^{60}\ll L_{j-1}^{-10}.
\end{equation}

Let $\mathbf P_{\rm fr}$ have columns $p(t),q(t),n(t)$, set $\mathbf Q_{\rm fr}=\mathbf P_{\rm fr}^{\mathsf T}\dot{\mathbf P}_{\rm fr}$
and write $\widehat{\mathbf V}_{j-1}=\mathbf P_{\rm fr}^{\mathsf T}\mathbf V_{j-1}\mathbf P_{\rm fr}$.
By \eqref{eq:physical-induction-frame-evolution}, one has
\begin{equation}\label{eq:appendix-layer-frame-angular-velocity}
 \begin{gathered}
  (\mathbf Q_{\rm fr})_{12}=p(t)^{\mathsf T}\mathbf V_{0,j-2} q(t),\quad
  (\mathbf Q_{\rm fr})_{13}=p(t)^{\mathsf T}\mathbf V_{0,j-2} n(t),\\
  (\mathbf Q_{\rm fr})_{32}=-n(t)^{\mathsf T}\mathbf V_{0,j-2} q(t),\quad
  \mathbf Q_{\rm fr}^{\mathsf T}=-\mathbf Q_{\rm fr}.
 \end{gathered}
\end{equation}
Set $\widehat{\varphi}_{j}=\mathbf P_{\rm fr}^{\mathsf T}\varphi_{j}$ and $\widehat a=\mathbf P_{\rm fr}^{\mathsf T}\vec{\mathrm a}_j$.
The identities \eqref{eq:physical-layer-phase-gradient-transport} and \eqref{eq:physical-ray-system} give
\begin{subequations}\label{eq:appendix-layer-rotating-ray-equations}
 \begin{gather}
  \dot{\widehat{\varphi}}_{j}=-(\widehat{\mathbf V}_{j-1}-\mathbf Q_{\rm fr})^{\mathsf T}\widehat{\varphi}_{j},\\
  \dot{\widehat a}=-(\widehat{\mathbf V}_{j-1}+\mathbf Q_{\rm fr})\widehat a+
       2\widehat{\varphi}_{j}\,\f{\widehat{\varphi}_{j}\cdot\widehat{\mathbf V}_{j-1}\widehat a}{|\widehat{\varphi}_{j}|^2}\label{gm-d7}.
 \end{gather}
\end{subequations}

It follows from \eqref{eq:physical-induction-state} that $X_{j-1}(t_{j-1},0)=0$, and hence
$\varphi_{j}(t_{j-1},0)=\nabla\phi_j(t_{j-1},0)$. Write
\begin{equation}\label{eq:appendix-layer-scaled-ray-components}
 \begin{gathered}
  \widehat{\varphi}_{j}
   =|\nabla\phi_j(t_{j-1},0)|\big(P,\sqrt{\alpha_j/\mathfrak s}\,Q,N\big)^{\mathsf T},\\
  \widehat a=\big(\sqrt{\alpha_j/\mathfrak s}\,U,V,\sqrt{\alpha_j/\mathfrak s}\,W\big)^{\mathsf T},\\
  \gamma=-U(0,0)\ge0 .
 \end{gathered}
\end{equation}
It can be seen from \eqref{eq:physical-layer-phase-initial} and \eqref{eq:physical-layer-phase-gradient-flow} that
$\varphi_j(t_{j-1},0)$ and $n(t_{j-1})$ point in the same direction.
When $j=2$, substituting $\vec{\mathrm a}_2(0,y)=q_1^{\rm fr}(0)=q(0)$ into
\eqref{eq:appendix-layer-scaled-ray-components} gives $(U,V)(0,y)=(0,1)$.
When $j\ge3$, one deduces from \eqref{eq:physical-layer-history-end-value} and
\eqref{eq:appendix-layer-scaled-ray-components} that $(U,V)(0,0)=(-\gamma,1)$,
with $0\le\gamma\le C\sqrt{\mathfrak s/\alpha_j}$.
Using also \eqref{eq:appendix-layer-ray-initial-variation} and
\eqref{eq:appendix-layer-geometry-smallness-definition}, one obtains for $|y|\le\nu_j/2$
\begin{equation}\label{eq:appendix-layer-scaled-ray-initial}
 \begin{gathered}
 (P,Q,N)(0,y)=(0,0,1)+O(e_*),\qquad
 (U,V)(0,y)=(-\gamma,1)+O(e_*),\\
 0\le\gamma\le C\sqrt{\f{\mathfrak s}{\alpha_j}},\\
 |\nabla\phi_j(t_{j-1},0)|+{|\nabla\phi_j(t_{j-1},0)|}^{-1}\le K_{{\rm flow},j}^{C},
 \end{gathered}
\end{equation}
where $\gamma=0$ when $j=2$; the last estimate uses \eqref{eq:physical-layer-phase-gradient-flow} and $|\nabla\phi_j(0,y)|=1$.

Set $\widehat{\mathbf V}_{0,j-2}=\mathbf P_{\rm fr}^{\mathsf T}\mathbf V_{0,j-2}\mathbf P_{\rm fr}$.
Combining \eqref{eq:physical-induction-center}, \eqref{eq:physical-induction-frame-evolution}
and \eqref{eq:appendix-layer-ray-initial-variation} yields
\begin{equation}\label{eq:appendix-layer-rotating-shear-coefficients}
 \begin{gathered}
 \widehat{\mathbf V}_{j-1}
 =\widehat{\mathbf V}_{0,j-2}+\mathfrak s_{j-1}(t)e_2e_1^{\mathsf T}
       +O\big(\alpha_j E_*+\nu_j K_{{\rm flow},j}^C\big),\\
 \f{\mathfrak s_{j-1}(t)}{\mathfrak s}
 =1+O\big(\Theta_j V_*\sqrt{\alpha_j/\mathfrak s}\big),\\
 \f{(\widehat{\mathbf V}_{0,j-2})_{12}(t)}{\alpha_j}=1+O\big(\Theta_j V_*^2\sqrt{\alpha_j/\mathfrak s}\big),\\
 \f{(\widehat{\mathbf V}_{0,j-2})_{32}(t)}{\alpha_j}=\beta_j+O\big(\Theta_j V_*^2\sqrt{\alpha_j/\mathfrak s}\big),
 \end{gathered}
\end{equation}
where  $|\dot{\widehat{\mathbf V}}_{0,j-2}|\ls\alpha_j^2V_*^2$,
$|\p_t\log\mathfrak s_{j-1}|\ls\alpha_jV_*$ and $t-t_{j-1}\le\Theta_j/\sqrt{\alpha_j\mathfrak s}$ are used.

Substitution of \eqref{eq:appendix-layer-scaled-ray-components}, \eqref{eq:appendix-layer-frame-angular-velocity} and \eqref{eq:appendix-layer-rotating-shear-coefficients} into the phase equation in \eqref{eq:appendix-layer-rotating-ray-equations} gives
\begin{equation}\label{eq:appendix-layer-ray-leading-system}
 \f{\dd}{\dd\tau}\begin{pmatrix}P\\Q\\N\end{pmatrix}
 =\begin{pmatrix}0&-1&0\\0&0&-2\beta_j\\0&0&0\end{pmatrix}
       \begin{pmatrix}P\\Q\\N\end{pmatrix}
       +O(e_*)(P,Q,N)^{\mathsf T},
\end{equation}
where $\tau=\tau_j(t)=\sqrt{\alpha_j\mathfrak s}\,(t-t_{j-1})$ and $O(e_*)$ is a matrix remainder.

Set $P_0=\beta_j\tau^2$ and $Q_0=-2\beta_j\tau$. After the error term is dropped, the solution of \eqref{eq:appendix-layer-ray-leading-system} starting from $(0,0,1)$ is
$(P_0,Q_0,1)$, and the norm of its propagation matrix is at most $C\Theta_j^2$.
It follows from \eqref{eq:appendix-layer-scaled-ray-initial} and Duhamel's formula that
\begin{equation*}
 \begin{aligned}
 \sup_\tau \big|(P,Q,N)-(P_0,Q_0,1)\big|
 &\le Ce_*\Theta_j^5+
 Ce_*\Theta_j^3\sup_\tau\big|(P,Q,N)-(P_0,Q_0,1)\big|.
 \end{aligned}
\end{equation*}
Using \eqref{eq:appendix-layer-geometry-error-small} to absorb the second term on the right-hand side yields
\begin{equation}\label{eq:appendix-layer-phase-component-error}
 |P-P_0|+|Q-Q_0|+|N-1|\le Ce_*\Theta_j^5,\quad N\ge\tfrac12 .
\end{equation}

By \eqref{gm-1}, one has $W=-(PU+QV)/N$.
The estimates \eqref{eq:appendix-layer-rotating-shear-coefficients} and
\eqref{eq:appendix-layer-phase-component-error} imply that
\begin{equation}\label{eq:appendix-layer-scaled-gradient-rows}
 \begin{gathered}
 |W|\ls\Theta_j^2(|U|+|V|),\\
 \big|P^2+(\alpha_j/\mathfrak s)Q^2+N^2-(1+\beta_j^2\tau^4)\big|
   \ls e_*\Theta_j^7,\\
 \operatorname{diag}\big(\alpha_j^{-1},(\alpha_j\mathfrak s)^{-1/2},\alpha_j^{-1}\big)
       \widehat{\mathbf V}_{j-1}
       \big(\sqrt{\alpha_j/\mathfrak s}\,U,V,\sqrt{\alpha_j/\mathfrak s}\,W\big)^{\mathsf T}
=(V,U,\beta_j V)^{\mathsf T}+O(e_*\Theta_j^2)(|U|+|V|).
 \end{gathered}
\end{equation}
Multiplying both sides of the last identity in \eqref{eq:appendix-layer-scaled-gradient-rows} on the left by $(P,Q,N)$
and then using \eqref{eq:appendix-layer-scaled-ray-components} and \eqref{eq:appendix-layer-phase-component-error}, one obtains
\begin{equation}\label{eq:appendix-layer-sign-leading-expression}
 \f{\varphi_{j}\cdot\mathbf V_{j-1}\vec{\mathrm a}_j}{\alpha_j|\nabla\phi_j(t_{j-1},0)|}
 =(P_0+\beta_j)V+Q_0U+O(e_*\Theta_j^5)(|U|+|V|).
\end{equation}
Substituting \eqref{eq:appendix-layer-scaled-ray-components}, \eqref{eq:appendix-layer-frame-angular-velocity} and \eqref{eq:appendix-layer-rotating-shear-coefficients} into \eqref{gm-d7} yields
\begin{equation*}
 \begin{aligned}
 \f{\dd}{\dd\tau}U
 &=-2V+\f{2\big(\varphi_{j}\cdot\mathbf V_{j-1}\vec{\mathrm a}_j\big)P}
    {\alpha_j|\nabla\phi_j(t_{j-1},0)|\big(P^2+(\alpha_j/\mathfrak s)Q^2+N^2\big)}
    +O(e_*\Theta_j^2)(|U|+|V|),\\
 \f{\dd}{\dd\tau}V
 &=-U+\f{2\big(\varphi_{j}\cdot\mathbf V_{j-1}\vec{\mathrm a}_j\big)Q}
    {\mathfrak s|\nabla\phi_j(t_{j-1},0)|\big(P^2+(\alpha_j/\mathfrak s)Q^2+N^2\big)}
    +O(e_*\Theta_j^2)(|U|+|V|).
 \end{aligned}
\end{equation*}
In view of \eqref{eq:appendix-layer-scaled-gradient-rows}, \eqref{eq:appendix-layer-sign-leading-expression}
and \eqref{eq:appendix-layer-phase-component-error}, using $P^2+(\alpha_j/\mathfrak s)Q^2+N^2\ge N^2\ge1/4$ gives
\begin{equation}\label{eq:appendix-layer-velocity-leading-system}
 \f{\dd}{\dd\tau}\begin{pmatrix}U\\V\end{pmatrix}
 =\begin{pmatrix}
     -2V+\f{2P_0((P_0+\beta_j)V+Q_0U)}{1+P_0^2}\\[3pt]
     -U
   \end{pmatrix}
   +\Delta\mathbf A(\tau,y)\begin{pmatrix}U\\V\end{pmatrix},\quad
 |\Delta\mathbf A(\tau,y)|_{\rm op}\le Ce_*\Theta_j^{12}.
\end{equation}
Set $\Delta\mathbf A=0$ in \eqref{eq:appendix-layer-velocity-leading-system}, the second component of the
first equation gives $U=-\f{\dd}{\dd\tau}V$. Using $P_0=\beta_j\tau^2$ and
$\f{\dd}{\dd\tau}(1+P_0^2)=-2P_0Q_0$, one obtains
\begin{equation*}
 \begin{aligned}
 \f{\dd}{\dd\tau}\big((1+\beta_j^2\tau^4)\f{\dd}{\dd\tau}V\big)
 &=-\f{\dd}{\dd\tau}\big((1+P_0^2)U\big)\\
 &=-(1+P_0^2)\f{\dd}{\dd\tau}U+2P_0Q_0U\\
 &=2(1+P_0^2)V-2P_0(P_0+\beta_j)V
      -2P_0Q_0U+2P_0Q_0U\\
 &=2(1-\beta_j^2\tau^2)V,
 \end{aligned}
\end{equation*}
which is \eqref{eq:appendix-layer-scalar-equation} with $\beta=\beta_j$.

In Lemma~\ref{lem:appendix-layer-scalar-growth}, taking $\beta=\beta_j$ and $T=\Theta_j$.
For $\gamma=-U(0,0)\ge0$, let $V_\gamma$ be the solution of the above scalar equation on $[0,\Theta_j]$ satisfying
\begin{equation*}
 V_\gamma(0)=1,\quad \left.\f{\dd}{\dd\tau}V_\gamma\right|_{\tau=0}=\gamma
\end{equation*}
and set $U_\gamma=-\f{\dd}{\dd\tau}V_\gamma$.
Then $(U_\gamma,V_\gamma)$ solves \eqref{eq:appendix-layer-velocity-leading-system}
with $\Delta\mathbf A=0$ and initial value $(-\gamma,1)$.

Let $\mathbf\Phi(\tau,\sigma;y)$ denote the propagation matrix for \eqref{eq:appendix-layer-velocity-leading-system}
with $y$ fixed.
It follows from \eqref{eq:appendix-layer-scalar-propagator} and Duhamel's formula that
\begin{equation*}
 \begin{aligned}
 \sup_{\sigma\le\tau}\f{V_0(\sigma)}{V_0(\tau)}|\mathbf\Phi(\tau,\sigma;y)|_{\rm op}
\le 12\Theta_j^8+
 12\Theta_j^8\sup_\sigma\int_\sigma^{\tau_j(T_j)}|\Delta\mathbf A(u,y)|_{\rm op}\dd u\,
       \sup_{\sigma\le\tau}\f{V_0(\sigma)}{V_0(\tau)}|\mathbf\Phi(\tau,\sigma;y)|_{\rm op}.
 \end{aligned}
\end{equation*}
One sees from \eqref{eq:appendix-layer-geometry-error-small}, \eqref{eq:appendix-layer-geometry-time-margin}
and \eqref{eq:appendix-layer-velocity-leading-system} that the coefficient of the second term is at most $Ce_*\Theta_j^{21}\ll1$.
Hence
\begin{equation}\label{eq:appendix-layer-scaled-propagator}
 |\mathbf\Phi(\tau,\sigma;y)|_{\rm op}\le C\Theta_j^8\f{V_0(\tau)}{V_0(\sigma)} .
\end{equation}
Applying \eqref{eq:appendix-layer-scaled-ray-initial}, \eqref{eq:appendix-layer-velocity-leading-system} and \eqref{eq:appendix-layer-scaled-propagator} to $(U,V)-(U_\gamma,V_\gamma)$ gives
\begin{equation}\label{eq:appendix-layer-scaled-velocity-comparison}
 \begin{aligned}
 |U-U_\gamma|+|V-V_\gamma|
 &\le Ce_*\Theta_j^8 V_0(\tau)+
 Ce_*\Theta_j^{20} V_0(\tau)\int_0^\tau
        \f{|U_\gamma(u)|+|V_\gamma(u)|}{V_0(u)}\dd u\\
 &\le Ce_*\Theta_j^{29}(1+\gamma)V_0(\tau),
 \end{aligned}
\end{equation}
where the last step uses \eqref{eq:appendix-layer-scalar-propagator} for $(U_\gamma,V_\gamma)$.
When $\tau\ge1$, the bound \eqref{eq:appendix-layer-scalar-propagator} gives $V_\gamma\ge\f12 e^{-2\sqrt2}(1+\gamma)V_0$.
The additional use of \eqref{eq:appendix-layer-scalar-monotonicity}, \eqref{eq:appendix-layer-phase-component-error}
and \eqref{eq:appendix-layer-scaled-velocity-comparison} gives
\begin{equation}\label{eq:appendix-layer-scaled-direction-comparison}
 \begin{gathered}
 \f{V}{V_\gamma}=1+O(e_*\Theta_j^{29}),\quad
 \f UV=\f{U_\gamma}{V_\gamma}+O(e_*\Theta_j^{29}),\quad
 \f WV=-P_0\f{U_\gamma}{V_\gamma}-Q_0+O(e_*\Theta_j^{31}).
 \end{gathered}
\end{equation}
In this case $V>0$, one deduces from \eqref{eq:appendix-layer-sign-leading-expression} and
\eqref{eq:appendix-layer-scaled-direction-comparison} that
\begin{equation}\label{eq:appendix-layer-exact-sign-ratio}
 \f{\varphi_{j}\cdot\mathbf V_{j-1}\vec{\mathrm a}_j}{\alpha_j|\nabla\phi_j(t_{j-1},0)|\,V}
 =\beta_j\tau^2+\beta_j+Q_0\f{U_\gamma}{V_\gamma}+O(e_*\Theta_j^{33}).
\end{equation}
When $\tau\le\beta_j^{-1/2}$, one has $Q_0\f{U_\gamma}{V_\gamma}\ge0$ by \eqref{eq:appendix-layer-scalar-monotonicity}.
When $\tau\ge\beta_j^{-1/2}$, the estimate \eqref{eq:appendix-layer-scalar-direction} implies that
\begin{equation*}
 \beta_j\tau^2+\beta_j+Q_0\f{U_\gamma}{V_\gamma}=\beta_j\tau^2-\beta_j+\f{2W_\gamma}{\tau}\ge1-\beta_j.
\end{equation*}
Combining \eqref{eq:appendix-layer-geometry-error-small} and \eqref{eq:physical-induction-coupling} yields
$e_*\Theta_j^{33}\ll\beta_j$.
When $\tau_j(t)\ge1$ and $x\in\supp\vec a_j(t,\cdot)$, set $y=X_{j-1}^{-1}(t,x)$.
By \eqref{eq:physical-layer-amplitude}, \eqref{eq:physical-outer-scales} and the support of $\chi_{\rm osc}$, one has $|y|\le\nu_j/2$.
The estimate \eqref{eq:physical-induction-coupling} gives $\beta_j\le2L_{j-1}^{-2}\le1/2$.
In \eqref{eq:appendix-layer-exact-sign-ratio}, when $1\le\tau\le\beta_j^{-1/2}$,
the leading term on the right-hand side is at least $\beta_j\tau^2+\beta_j\ge2\beta_j$.
When $\tau\ge\beta_j^{-1/2}$, the leading term on the right-hand side is at least $1-\beta_j\ge\beta_j$.
In view of \eqref{eq:physical-layer-amplitude} and \eqref{eq:appendix-layer-exact-sign-ratio},
using $A_j>0$, $\chi_{\rm osc}\ge0$, $V>0$ and $e_*\Theta_j^{33}\ll\beta_j$, one obtains
\begin{equation*}
 \begin{aligned}
 \big[(\nabla\phi_j)\cdot((\nabla v_{j-1})\vec a_j)\big](t,x)
 &=A_j\chi_{\rm osc}(e^{8L_j^{1/4}}y)
   \big[\varphi_{j}\cdot(\mathbf V_{j-1}\vec{\mathrm a}_j)\big](t,y)\\
 &\ge A_j\chi_{\rm osc}(e^{8L_j^{1/4}}y)
         \alpha_j|\nabla\phi_j(t_{j-1},0)|\,V(\tau_j(t),y)
         \big(\beta_j-Ce_*\Theta_j^{33}\big)\\
 &\ge \f12 A_j\chi_{\rm osc}(e^{8L_j^{1/4}}y)
         \alpha_j\beta_j|\nabla\phi_j(t_{j-1},0)|\,V(\tau_j(t),y)\ge0,
 \end{aligned}
\end{equation*}
which is \eqref{eq:physical-layer-amplitude-comparison-2}.

It follows from \eqref{eq:appendix-layer-scaled-gradient-rows} and
\eqref{eq:appendix-layer-scaled-direction-comparison}, together with $\Theta_j^2\sqrt{\alpha_j/\mathfrak s}\ll1$, that when $\tau_j(t)\ge1$,
\begin{equation}\label{eq:appendix-layer-large-time-size}
 |\vec{\mathrm a}_j(t,y)|\,|\varphi_{j}(t,y)|
 \sim|\nabla\phi_j(t_{j-1},0)|\sqrt{1+\beta_j^2\tau_j(t)^4}\,V_\gamma(\tau_j(t)).
\end{equation}
By \eqref{eq:appendix-layer-scalar-monotonicity}, the quantity $\sqrt{1+\beta_j^2\tau^4}\,V_\gamma$ is increasing for
$\tau\le\beta_j^{-1/2}$ and is comparable to the increasing function $\beta_j\tau^2 V_\gamma$ for $\tau\ge\beta_j^{-1/2}$.
When $\tau\ge\beta_j^{-1/2}$, the estimate \eqref{eq:appendix-layer-scalar-direction} gives
\begin{equation*}
 \f{\dd}{\dd\tau}\log(\beta_j\tau^2 V_\gamma)=\f1{\tau}
                          +\f{W_\gamma}{\beta_j\tau^2}\le4.
\end{equation*}
Using also \eqref{eq:appendix-layer-geometry-time-margin} and \eqref{eq:appendix-layer-large-time-size} yields
\begin{equation}\label{eq:appendix-layer-size-relative}
 \f{|\vec{\mathrm a}_j(t,y)|\,|\varphi_{j}(t,y)|}
   {|\vec{\mathrm a}_j(t_j,0)|\,|\varphi_{j}(t_j,0)|}\le C\qquad(\tau_j(t)\ge1).
\end{equation}
Combining \eqref{eq:appendix-layer-large-time-size}, \eqref{eq:appendix-layer-scalar-monotonicity}
and \eqref{eq:physical-induction-coupling} and then using $\cosh x\ge e^x/2$, one obtains
\begin{equation}\label{eq:appendix-layer-target-size-lower}
 \begin{aligned}
 |\vec{\mathrm a}_j(t_j,0)|\,|\varphi_{j}(t_j,0)|
 &\ge c|\nabla\phi_j(t_{j-1},0)|\,L_j^2 V_\gamma(\tau_j(t_j))\\
 &\ge c|\nabla\phi_j(t_{j-1},0)|\,L_j V_\gamma(\beta_j^{-1/2})\\
 &\ge c|\nabla\phi_j(t_{j-1},0)|\,L_j e^{L_{j-1}/2} .
 \end{aligned}
\end{equation}
When $t\le t_{j-1}$, use \eqref{eq:appendix-layer-history-label-variation} and
\eqref{eq:physical-layer-phase-gradient-flow} to control $|\vec{\mathrm a}_j|\,|\varphi_{j}|$.
For $j=2$, use the initial value at $t_1=0$ directly.
When $0\le\tau<1$, it follows from \eqref{eq:appendix-layer-scaled-propagator}, \eqref{eq:appendix-layer-scaled-ray-initial}
and $V_0(\tau)\le e^{\sqrt2}$ that $|U|+|V|\le C\Theta_j^8(1+\gamma)$.
By \eqref{eq:appendix-layer-scaled-gradient-rows} and \eqref{eq:appendix-layer-target-size-lower}, one has
\begin{equation}\label{eq:appendix-layer-history-size-relative}
 \f{|\vec{\mathrm a}_j(t,y)|\,|\varphi_{j}(t,y)|}
   {|\vec{\mathrm a}_j(t_j,0)|\,|\varphi_{j}(t_j,0)|}
 \le K_{{\rm flow},j}^C\Theta_j^C(\mathfrak s/\alpha_j)^{C/2}e^{-cL_{j-1}}
 \qquad(\tau_j(t)<1).
\end{equation}
The estimates \eqref{eq:appendix-layer-flow-geometry-constants}, \eqref{eq:physical-induction-center},
\eqref{eq:physical-induction-coupling} and \eqref{eq:physical-layer-lengths} give
\begin{equation}\label{eq:appendix-layer-polynomial-geometry-cost}
 \log\big(K_{{\rm flow},j}^C\Theta_j^C(\mathfrak s/\alpha_j)^{C/2}\big)\ls L_j^{1/4}.
\end{equation}
Taking $C_j=C K_{{\rm flow},j}^C\Theta_j^C(\mathfrak s/\alpha_j)^{C/2}$, where $C\ge1$ is a sufficiently large uniform constant.
One deduces from \eqref{eq:appendix-layer-polynomial-geometry-cost} that $\log C_j\le C L_j^{1/4}$,
which is \eqref{eq:physical-layer-amplitude-constant}.
Take $d_{\rm dec}=\min\{c,1/2\}$, where $c$ is the constant in \eqref{eq:appendix-layer-history-size-relative}.
It follows from \eqref{eq:physical-layer-lengths} that $L_{j-1}\ge L_j^{15/32}$.
For $x\in\supp\vec a_j(t,\cdot)$, again take $y=X_{j-1}^{-1}(t,x)$, so that $|y|\le\nu_j/2$.
In view of \eqref{eq:physical-alpha}, \eqref{eq:physical-layer-amplitude}, \eqref{eq:appendix-layer-size-relative}
and \eqref{eq:appendix-layer-history-size-relative}, using $X_{j-1}(t_j,0)=0$ and $0\le\chi_{\rm osc}\le1$ yields
\begin{equation*}
 \begin{aligned}
 \f{|\vec a_j(t,x)|\,|(\nabla\phi_j)(t,x)|}{\nu_j}
 &=\ve_1 e^{L_j^{1/4}}\chi_{\rm osc}(e^{8L_j^{1/4}}y)
    \f{|\vec{\mathrm a}_j(t,y)|\,|\varphi_j(t,y)|}
       {|\vec{\mathrm a}_j(t_j,0)|\,|\varphi_j(t_j,0)|}\\
 &\le C\ve_1 e^{L_j^{1/4}}
  \begin{cases}
   C_j e^{-d_{\rm dec}L_j^{15/32}},&\tau_j(t)<1,\\
   1,&\tau_j(t)\ge1 .
  \end{cases}
 \end{aligned}
\end{equation*}
Combining \eqref{eq:physical-alpha}, \eqref{eq:appendix-layer-target-size-lower}
and \eqref{eq:appendix-layer-scaled-ray-initial} and using $\nu_j\ve_1 e^{L_j^{1/4}}\le1$, one obtains
\begin{equation*}
 \begin{aligned}
 A_j
 &\le\f{\nu_j\ve_1 e^{L_j^{1/4}}}
           {c|\nabla\phi_j(t_{j-1},0)|\,L_j e^{L_{j-1}/2}}
 \le C K_{{\rm flow},j}^{C}e^{-L_{j-1}/2}
 \le C_j e^{-d_{\rm dec}L_j^{15/32}},
 \end{aligned}
\end{equation*}
which is \eqref{eq:physical-layer-amplitude-comparison}.

Next, we prove \eqref{eq:physical-layer-amplitude-propagator}.
Let $g_j(t)=V_\gamma(\tau_j(t))$. One infers from \eqref{eq:appendix-layer-scalar-propagator} that
$g_j(t_{j-1})=1$ and $V_0(\tau)/V_0(\sigma)\le V_\gamma(\tau)/V_\gamma(\sigma)$.
Fix $|y|\le e^{-8L_j^{1/4}}/2$. Suppose that $\mathbf a(\cdot,y)$ satisfies on $[t_{j-1},T_j]$
the equation \eqref{eq:physical-ray-system} and the condition $\mathbf a(t,y)\cdot(\nabla\phi_j)(t,X_{j-1}(t,y))=0$.
Following \eqref{eq:appendix-layer-scaled-ray-components}, write
\begin{equation*}
 \mathbf P_{\rm fr}(t)^{\mathsf T}\mathbf a(t,y)
 =\big(\sqrt{\alpha_j/\mathfrak s}\,U_{\mathbf a}(\tau_j(t),y),
       V_{\mathbf a}(\tau_j(t),y),
       \sqrt{\alpha_j/\mathfrak s}\,W_{\mathbf a}(\tau_j(t),y)\big)^{\mathsf T}.
\end{equation*}
The orthogonality condition and the expression for $\widehat{\varphi}_j$ in \eqref{eq:appendix-layer-scaled-ray-components} give
\begin{equation*}
 0=\widehat{\varphi}_j\cdot(\mathbf P_{\rm fr}^{\mathsf T}\mathbf a)
 =|\nabla\phi_j(t_{j-1},0)|\sqrt{\alpha_j/\mathfrak s}
       (PU_{\mathbf a}+QV_{\mathbf a}+NW_{\mathbf a}).
\end{equation*}
It is clear from $N\ge1/2$ in \eqref{eq:appendix-layer-phase-component-error} that
$W_{\mathbf a}=-(PU_{\mathbf a}+QV_{\mathbf a})/N$.
Substituting the above components and the expression for $W_{\mathbf a}$ into \eqref{gm-d7}.
Changing variables from $t$ to $\tau=\tau_j(t)$, one finds that $(U_{\mathbf a},V_{\mathbf a})$ satisfies \eqref{eq:appendix-layer-velocity-leading-system}.

From \eqref{eq:appendix-layer-geometry-smallness-definition} and \eqref{eq:appendix-layer-geometry-error-small},
one has $\alpha_j/\mathfrak s\le1$.
Using the orthogonality of $\mathbf P_{\rm fr}$ and arguing as in the estimate for $W$ in \eqref{eq:appendix-layer-scaled-gradient-rows},
we have
\begin{equation}\label{eq:appendix-layer-amplitude-change-norms}
 \begin{gathered}
 |(U_{\mathbf a},V_{\mathbf a})|
 \le\sqrt{\mathfrak s/\alpha_j}\,|\mathbf P_{\rm fr}^{\mathsf T}\mathbf a|
  =\sqrt{\mathfrak s/\alpha_j}\,|\mathbf a|,\\
 |\mathbf a|
 =|\mathbf P_{\rm fr}^{\mathsf T}\mathbf a|
 \le |V_{\mathbf a}|+\sqrt{\alpha_j/\mathfrak s}\,
      \big(|U_{\mathbf a}|+\f{|PU_{\mathbf a}+QV_{\mathbf a}|}{N}\big)
 \le C\big(1+\Theta_j^2\sqrt{\alpha_j/\mathfrak s}\big)
        |(U_{\mathbf a},V_{\mathbf a})|.
 \end{gathered}
\end{equation}
In view of \eqref{eq:appendix-layer-amplitude-change-norms}, \eqref{eq:appendix-layer-scaled-propagator},
$V_0(\tau)/V_0(\sigma)\le V_\gamma(\tau)/V_\gamma(\sigma)$
and the choice of $C_j$, for $t_{j-1}\le t'\le t\le T_j$ one has
\begin{equation*}
 \begin{aligned}
 |\mathbf a(t,y)|
 &\le C\Theta_j^8\big(\sqrt{\mathfrak s/\alpha_j}+\Theta_j^2\big)
       \f{g_j(t)}{g_j(t')}|\mathbf a(t',y)|
 \le C_j\f{g_j(t)}{g_j(t')}|\mathbf a(t',y)|.
 \end{aligned}
\end{equation*}
It follows from \eqref{eq:appendix-layer-scalar-monotonicity} and \eqref{eq:appendix-layer-geometry-time-margin} that
$\sup_{t_{j-1}\le t\le T_j}g_j(t)\le C L_j^2 V_\gamma(\tau_j(t_j))$.
Substituting this into \eqref{eq:physical-alpha} and the first inequality in \eqref{eq:appendix-layer-target-size-lower}
and then using \eqref{eq:appendix-layer-scaled-ray-initial} and the choice of $C_j$ yield
\begin{equation*}
 A_j\sup_{t_{j-1}\le t\le T_j}g_j(t)
 \ls \f{\nu_j\ve_1 e^{L_j^{1/4}}}{|\nabla\phi_j(t_{j-1},0)|}
 \le K_{{\rm flow},j}^{C}\le C_j,
\end{equation*}
which is \eqref{eq:physical-layer-amplitude-propagator}.

Finally, it remains to prove \eqref{eq:physical-layer-frame-comparison}.
All components below are evaluated at $(t_j,0)$, where $\sqrt{\beta_j}\,\tau=L_j$.
Write $E_v=1+\f{\alpha_j(U^2+W^2)}{\mathfrak s V^2}$ and set
\begin{equation*}
 \mathbf T=(T_p,T_q,T_n)^{\mathsf T}
 =\f{\widehat{\mathbf V}_{j-1}\widehat a}{\alpha_j V}
 =\widehat{\mathbf V}_{j-1}
 \big(\f{U}{V\sqrt{\alpha_j\mathfrak s}},\alpha_j^{-1},\f{W}{V\sqrt{\alpha_j\mathfrak s}}\big)^{\mathsf T}.
\end{equation*}
Inserting \eqref{eq:appendix-layer-scaled-ray-components} into
\eqref{eq:physical-frame} and \eqref{eq:physical-a-beta}, one obtains
\begin{equation}\label{eq:appendix-layer-frame-ratios}
 \begin{gathered}
 \f{\alpha_{j+1}}{\alpha_j}
 =\f{\varphi_{j}\cdot\mathbf V_{j-1}\vec{\mathrm a}_j}
    {\alpha_j|\nabla\phi_j(t_{j-1},0)|\,V\sqrt{P^2+(\alpha_j/\mathfrak s)Q^2+N^2}\sqrt{E_v}},\\
 \begin{aligned}
 \beta_{j+1}
 =\f{\alpha_j|\nabla\phi_j(t_{j-1},0)|\,V}
      {\big(\varphi_{j}\cdot\mathbf V_{j-1}\vec{\mathrm a}_j\big)\sqrt{E_v}}
\big[\big(-N+\f{\alpha_j QW}{\mathfrak s V}\big)T_p
        +\f{NU-PW}{V}\sqrt{\alpha_j/\mathfrak s}\,T_q
        +\big(P-\f{\alpha_j QU}{\mathfrak s V}\big)T_n\big].
 \end{aligned}
 \end{gathered}
\end{equation}
By \eqref{eq:appendix-layer-scaled-gradient-rows} and
\eqref{eq:appendix-layer-scaled-direction-comparison}, one has
\begin{equation*}
 \big(T_p,\sqrt{\alpha_j/\mathfrak s}\,T_q,T_n\big)=(1,\f{U_\gamma}{V_\gamma},\beta_j)+O(e_*\Theta_j^{31}).
\end{equation*}
Using also \eqref{eq:appendix-layer-phase-component-error} and
\eqref{eq:appendix-layer-scaled-direction-comparison},
one finds that the sum in square brackets on the right hand side of the expression for $\beta_{j+1}$ in \eqref{eq:appendix-layer-frame-ratios} is
\begin{equation*}
 \begin{aligned}
 &-1+\beta_j P_0+(1+P_0^2)\bigg(\f{U_\gamma}{V_\gamma}\bigg)^2+P_0Q_0 \f{U_\gamma}{V_\gamma}+O(e_*\Theta_j^{40})\\
 &\quad=-1+(1+L_j^{-4})W_\gamma^2+\beta_j L_j^{-2}
         -2\sqrt{\beta_j}\,W_\gamma L_j^{-3}+O(e_*\Theta_j^{40})
 =1+O(\sqrt{\beta_j}+e_*\Theta_j^{40}),
 \end{aligned}
\end{equation*}
where the second step uses $\f{U_\gamma}{V_\gamma}=\f1{\tau}-\f{W_\gamma}{\beta_j\tau^2}$ and $\sqrt{\beta_j}\,\tau=L_j$,
and the last step uses \eqref{eq:appendix-layer-scalar-direction}.
Combining \eqref{eq:appendix-layer-exact-sign-ratio}, \eqref{eq:appendix-layer-scaled-gradient-rows}
and \eqref{eq:appendix-layer-scaled-direction-comparison} yields
\begin{equation*}
 \begin{gathered}
 \f{\varphi_{j}\cdot\mathbf V_{j-1}\vec{\mathrm a}_j}{\alpha_j|\nabla\phi_j(t_{j-1},0)|\,V}
 =L_j^2-\beta_j+\f{2\sqrt{\beta_j}\,W_\gamma}{L_j}+O(e_*\Theta_j^{33}),\\
 P^2+(\alpha_j/\mathfrak s)Q^2+N^2=1+L_j^4+O(e_*\Theta_j^7),\quad
 E_v=1+O\big(\alpha_j\Theta_j^4/\mathfrak s\big).
 \end{gathered}
\end{equation*}
Substituting back into \eqref{eq:appendix-layer-frame-ratios} and using \eqref{eq:appendix-layer-geometry-error-small}
and \eqref{eq:physical-induction-coupling} yield
\begin{equation}\label{eq:appendix-layer-relative-coupling}
 \begin{gathered}
 \f{\alpha_{j+1}}{\alpha_j}
 =1+O\big(L_j^{-4}+\beta_jL_j^{-2}+\sqrt{\beta_j}L_j^{-3}+e_*\Theta_j^{40}\big)
 =1+O(L_{j-1}^{-4}),\\
 \beta_{j+1}L_j^2=1+O\big(\sqrt{\beta_j}+L_j^{-4}+e_*\Theta_j^{40}\big)
 =1+O(L_{j-1}^{-1}).
 \end{gathered}
\end{equation}
Due to $\alpha_2=\ve_1$, multiplying the successive relations in \eqref{eq:appendix-layer-relative-coupling} and taking $L_1$ sufficiently large give
\begin{equation*}
 \big|\log\f{\alpha_{j+1}}{\ve_1}\big|
 \ls\sum_{i=2}^{j}L_{i-1}^{-4}\ls L_1^{-4}\le\log 2.
\end{equation*}
Exponentiating and applying the estimate for $\beta_{j+1}$ in \eqref{eq:appendix-layer-relative-coupling} yield
\begin{equation*}
 \f{\ve_1}{2}\le\alpha_{j+1}\le2\ve_1,\quad
 \f12\le1-CL_{j-1}^{-1}\le\beta_{j+1}L_j^2\le1+CL_{j-1}^{-1}\le2,
\end{equation*}
which is \eqref{eq:physical-layer-frame-comparison-coupling}.

It follows from \eqref{eq:appendix-layer-geometry-smallness-definition} and
\eqref{eq:appendix-layer-geometry-error-small} that $\Theta_j\sqrt{\alpha_j/\mathfrak s}(V_*+E_*)\ls e_*\ll1$.
The estimates \eqref{eq:appendix-layer-phase-component-error} and \eqref{eq:appendix-layer-scaled-gradient-rows} give
$QP\le-c\sqrt{\beta_j}L_j^3$ and $P^2+(\alpha_j/\mathfrak s)Q^2+N^2\le C L_j^4$.
By \eqref{eq:physical-induction-center},
\eqref{eq:appendix-layer-rotating-shear-coefficients}, \eqref{eq:physical-induction-coupling} and $L_{j-1}\ge1$, one obtains
\begin{equation*}
 \begin{aligned}
 -(p_j^{\rm fr}(t_j))^{\mathsf T}(\nabla v_{j-1})(t_j,0)p_j^{\rm fr}(t_j)
 &=-\f{\mathfrak s_{j-1}(t_j)}{\mathfrak s}
        \f{\sqrt{\alpha_j\mathfrak s}\,QP}{P^2+(\alpha_j/\mathfrak s)Q^2+N^2}
           +O\big(\alpha_j(V_*+E_*)\big)\\
 &\ge c\f{\sqrt{\alpha_j\mathfrak s}}{L_{j-1}L_j}-C\alpha_j(V_*+E_*)\\
 &=\f{\sqrt{\alpha_j\mathfrak s}}{L_{j-1}L_j}
    \big(c-\f C4\Theta_j\sqrt{\f{\alpha_j}{\mathfrak s}}(V_*+E_*)\big)\\
 &\ge\f c2\f{\sqrt{\alpha_j\mathfrak s}}{L_{j-1}L_j}
        \ge\f c2\f{\sqrt{\alpha_j\mathfrak s}}{L_{j-1}^2L_j},
 \end{aligned}
\end{equation*}
which is \eqref{eq:physical-layer-frame-comparison-compression}.
\end{proof}

\subsection{Proof of Lemma~\ref{lem:physical-layer-mean-unweighted-right-inverse}}\label{subsec:appendix-proof-physical-layer-mean-unweighted-right-inverse}

\begin{proof}
	In what follows, we take $(v,h,\rho)=(v_{j-1},h_{j-1},\rho_{j-1})$ and retain the notation of
	\eqref{eq:seed-linear-background}. The space-time norms below are taken over $[0,T_j]\times\R^3$, and $LE=LE([0,T_j])$.
    Since $(v_{j-1},h_{j-1})$ is an exact solution, $e=\mathfrak m=0$ and $\widetilde{\mathbf H}=\nabla^2h$.

	By \eqref{eq:physical-induction-state}, the velocity $v$ is odd and $|v|\le\frac23\rho^{-1}$.
	Given $\norm h_{L^\infty_{t,x}}\ls\ve_1^2$, taking $L_1$ sufficiently large gives $1/\sqrt3\le\rho\le\sqrt3$, so the norms of $\mathscr H_\rho$ and $L^2_{t,x}$ are uniformly equivalent.
	In view of \eqref{eq:physical-induction-radial-pointwise}, setting $B=B_{j-1}$ yields
	$|\p_{t,x}(v,\rho)|+|\mathbf\Omega|\le B(|x|)$.
	It follows from \eqref{eq:physical-induction-radial-smallness}, $T_j\le T_1$ and \eqref{eq:app2-radial-moments} that
	\begin{equation}\label{eq:appendix-layer-mean-radial-moments}
		\begin{gathered}
			\norm{B}_{L^1(0,\infty)}+T_j^{3/4}\norm{B}_{L^4(0,\infty)}
			\le n_*/2,\\
			\sqrt{T_j}\norm{B}_{L^2(0,\infty)}\le n_*/2.
		\end{gathered}
	\end{equation}
	Thus \eqref{eq:app2-acoustic-step} can be applied.

	The estimate \eqref{eq:physical-induction-curvature} gives $T_j^2K_+\le 1/4$.
	Taking $T=T_j$ and $\mathfrak m=0$ in \eqref{eq:appendix-flow-poincare}
	and substituting into \eqref{eq:seed-linear-displacement-weak-bilinear-form}, one obtains
	\begin{equation}\label{eq:appendix-layer-mean-displacement-energy}
		\norm{\xi}_{\mathscr H_\rho}\le\f{T_j}{\pi}\norm{\xi}_{\cV},\quad
		a_\rho(\xi,\xi)\ge\big(1-\f{T_j^2K_+}{\pi^2}\big)\norm{\xi}_{\cV}^2
		\ge\f12\norm{\xi}_{\cV}^2.
	\end{equation}
	By \eqref{eq:appendix-layer-mean-radial-moments} and
	\eqref{eq:appendix-layer-mean-displacement-energy}, arguing as in the proof of
	\eqref{eq:appendix-linear-first-acoustic} through \eqref{eq:appendix-linear-zero-energy},
	one finds that the fixed point of \eqref{eq:seed-linear-displacement-iteration} satisfies
	\begin{equation}\label{eq:appendix-layer-mean-zero-energy}
		T_j^{-1/2}\norm{\xi}_{\cV}
		+\norm{(\nabla\psi,\Delta_\rho)}_{C_tL^2_x\cap LE}
		\ls\sqrt{T_j}\norm{(f_v,f_\rho)}_{L^2_{t,x}} .
	\end{equation}

	Taking $\mathfrak m=0$ and proceeding as in the derivation of \eqref{eq:appendix-linear-zero-velocity} and
	\eqref{eq:appendix-linear-zero-material-velocity} yield
	\begin{equation}\label{eq:appendix-layer-mean-velocity-estimates}
		\begin{gathered}
			\norm{u}_{L^2_{t,x}}\ls(1+T_j\norm{\nabla v}_{L^\infty_{t,x}})\norm{\xi}_{\cV},\\
			\norm{Du}_{L^2_{t,x}}\ls \norm{f_v}_{L^2_{t,x}}
			+\norm{B}_{L^2(0,\infty)}\norm{\nabla\psi}_{LE}
			+\norm{\nabla v}_{L^\infty_{t,x}}\norm{u}_{L^2_{t,x}}.
		\end{gathered}
	\end{equation}
	In \eqref{eq:app2-velocity-time-trace}, taking $\zeta=u$ and $\mathfrak m=0$,
	and then substituting \eqref{eq:appendix-layer-mean-velocity-estimates}, \eqref{eq:appendix-layer-mean-zero-energy}
	and \eqref{eq:appendix-layer-mean-radial-moments}. As in the derivation of \eqref{eq:appendix-linear-zero-trace}, one obtains
	\begin{equation*}
		\norm{(w,\Delta_\rho)}_{C_tL_x^2}
		\ls\sqrt{T_j}(1+T_j\norm{\nabla v}_{L^\infty_{t,x}})^2\norm{(f_v,f_\rho)}_{L^2_{t,x}} .
	\end{equation*}
	Taking
	\begin{equation*}
		\varkappa_j^{\mathrm{mean}}
		=\max\big\{1,C\sqrt{T_j}(1+T_j\norm{\nabla v}_{L^\infty_{t,x}})^2\big\}
		\le C(1+\sqrt{T_j})(1+T_j\norm{\nabla v}_{L^\infty_{t,x}})^3
	\end{equation*}
	proves \eqref{eq:physical-layer-mean-unweighted-right-inverse}, where $C\ge1$ is a uniform constant.
\end{proof}

\subsection{Proof of Lemma~\ref{lem:physical-layer-mean-weighted-right-inverse}}\label{subsec:appendix-proof-physical-layer-mean-weighted-right-inverse}

\begin{proof}
Taking $(T,\lambda,R)=(T_j,2,R_{{\rm mean},j})$ and
$(v,h,\rho,X)=(v_{j-1},h_{j-1},\rho_{j-1},X_{j-1})$.
All time norms below are taken over $[0,T]$. And we retain the notation of \eqref{eq:seed-linear-background}.

Since $(v,h)$ is an exact solution,
$e=\mathfrak m=0$ and $\widetilde{\mathbf H}=\nabla^2h$.
Let $f=(f_v,f_h)\in\bigcap_{b\ge1}F_b^0$ be given.
Denote by $(\widetilde w,\widetilde{\Delta_\rho})$ the fixed point of \eqref{eq:seed-linear-weighted-inverse-construction}
with $R_1=R$ and $f_\rho=\rho^3f_h$.
By Section~\ref{subsec:physical-layer-mean-right-inverse}, the contraction constant in $C_tL_x^2$ is at most
$C\varkappa_j^{\mathrm{mean}}\sqrt T/R\le\f12$.

Combining \eqref{eq:physical-layer-mean-unweighted-right-inverse-estimate} with this upper bound on the contraction constant yields
\begin{equation}\label{eq:appendix-layer-mean-weighted-fixed-point}
 \|(\widetilde w,\widetilde{\Delta_\rho})\|_{C_tL_x^2}
 \le 2\varkappa_j^{\mathrm{mean}}\norm{\varpi_R(f_v,\rho^3 f_h)}_{L^2_{t,x}}.
\end{equation}
Following \eqref{eq:seed-linear-inverse-definition}, we take
\begin{equation*}
 (w,\sigma)=\cG_j^{\rm mean}f
 =\varpi_R^{-1}(\widetilde w,\rho^{-3}\widetilde{\Delta_\rho}).
\end{equation*}
Using \eqref{eq:seed-linear-weight-commutator} and the product rule,
one divides \eqref{eq:seed-linear-weighted-density} by $\varpi_R$ to obtain \eqref{eq:seed-linear-density-mass}.

In \eqref{eq:seed-linear-density-mass}, substituting $\Delta_\rho=\rho^3\sigma$ and
$f_\rho=\rho^3 f_h$ yields the distributional identity
\begin{equation*}
 \cN'(v,h)\cG_j^{\rm mean}f=f .
\end{equation*}
The linearity of the unweighted right inverse and uniqueness of the solution to \eqref{eq:seed-linear-weighted-inverse-construction} imply that
$\cG_j^{\rm mean}$ is linear.

In view of \eqref{eq:physical-induction-state}, the parity of $f$ and the evenness of $\varpi_R$,
both iterations are invariant under reflection $x\mapsto-x$ accompanied by a change of sign of the vector components.
It follows from uniqueness of the solutions to \eqref{eq:seed-linear-displacement-iteration} and \eqref{eq:seed-linear-weighted-inverse-construction} that
\begin{equation*}
 w(t,-x)=-w(t,x),\quad \sigma(t,-x)=\sigma(t,x).
\end{equation*}
By \eqref{eq:seed-initial-gaomu} and \eqref{eq:seed-linear-inverse-definition}, one has $\sigma(0,x)=0$.

Appendix~\ref{subsec:appendix-proof-physical-layer-mean-unweighted-right-inverse}
has already verified that the background solution satisfies \eqref{eq:app2-acoustic-coefficients}.
Taking $\rho_-=1/2$ and $B=B_{j-1}$ in \eqref{eq:app2-mass-projection-density-variation}
and then using \eqref{eq:appendix-layer-mean-radial-moments} yield
\begin{equation*}
 \norm{\rho/\rho(t,0)-1}_{L^\infty_{t,x}}
 \le 2\norm{B_{j-1}}_{L^1(0,\infty)}\le n_* .
\end{equation*}
Thus \eqref{eq:app2-mass-projection-LE} can be applied.
Setting $\mathfrak m=0$ in \eqref{eq:appendix-flow-mass-weight}
gives $\varrho_X(t,y)=\rho(0,y)\in[1/2,2]$.

Take $\mathfrak m=0$ in \eqref{eq:appendix-weighted-split}. Write
\begin{equation*}
 u=\widetilde w-\nabla\Psi_\rho[\widetilde w].
\end{equation*}
Let $\xi$ denote the displacement that the unweighted right inverse in \eqref{eq:seed-linear-weighted-inverse-construction} assigns to
$\varpi_R(f_v,\rho^3f_h)+\operatorname{Comm}_R(\widetilde w,\widetilde{\Delta_\rho})$.

Arguing as in \eqref{eq:appendix-linear-weighted-zero-source} and using \eqref{eq:seed-linear-weight-commutator}, \eqref{eq:appendix-layer-mean-weighted-fixed-point}
and $\varkappa_j^{\mathrm{mean}}\sqrt T/R\ls1$, one obtains
\begin{equation}\label{eq:appendix-layer-mean-weighted-source}
 \|\varpi_R(f_v,\rho^3f_h)+\operatorname{Comm}_R(\widetilde w,\widetilde{\Delta_\rho})\|_{L^2_{t,x}}
 \ls\norm{\varpi_R(f_v,\rho^3 f_h)}_{L^2_{t,x}} .
\end{equation}
Substituting \eqref{eq:appendix-layer-mean-weighted-source} into \eqref{eq:appendix-layer-mean-zero-energy},
using also \eqref{eq:appendix-layer-mean-displacement-energy} and \eqref{eq:appendix-layer-mean-weighted-fixed-point}
and arguing as in \eqref{eq:appendix-linear-weighted-zero-state} yield
\begin{equation}\label{eq:appendix-layer-mean-weighted-zero-order}
 \begin{aligned}
 &\|(u,\nabla\Psi_\rho[\widetilde w],\widetilde{\Delta_\rho})\|_{C_tL_x^2}
   +\norm{D\xi}_{L^2_{t,x}}+T^{-1}\norm{\xi}_{L^2_{t,x}}
\\
 &\ls(\varkappa_j^{\mathrm{mean}}+T+\sqrt T)
    \norm{\varpi_R(f_v,\rho^3 f_h)}_{L^2_{t,x}}.
 \end{aligned}
\end{equation}

Let $C$ be the constant in \eqref{eq:appendix-weighted-displacement-small}.
The definition of $R_{{\rm mean},j}$ allows one to take $R\ge 5CT(1+T\norm{\nabla v}_{L^\infty_{t,x}})$.
In view of $|\nabla\log\varpi_R|\le 5/(8R)$ and \eqref{eq:physical-induction-state},
the first step of the argument for \eqref{eq:appendix-linear-weight-absorption} gives
\begin{equation}\label{eq:appendix-layer-mean-weight-absorption}
 \begin{aligned}
  C\big(T\norm{v\cdot\nabla\log\varpi_R}_{L^\infty_{t,x}}
     +T^2\norm{(v\cdot\nabla\log\varpi_R)\nabla v}_{L^\infty_{t,x}}\big)
  \le \f18\norm v_{L^\infty_{t,x}}\le\f14.
 \end{aligned}
\end{equation}
In \eqref{eq:appendix-weighted-displacement-small}, taking $\xi=\zeta\in\cV$ and
$u=D\zeta-(\nabla v)\zeta$. From \eqref{eq:appendix-layer-mean-displacement-energy} and
\eqref{eq:appendix-layer-mean-weight-absorption}, one obtains as in the first inequality of \eqref{eq:appendix-linear-piola-coercive}
\begin{equation}\label{eq:appendix-layer-mean-weighted-displacement-coercivity}
 a_\rho(\zeta,\zeta)
 +\big\langle (v\cdot\nabla\log\varpi_R)(D\zeta-(\nabla v)\zeta),\zeta\big\rangle_\rho
 \ge \f14\norm\zeta_{\cV}^2 .
\end{equation}

Taking $m\in\N_0$.
It follows from \eqref{eq:physical-induction-weighted-derivatives}, \eqref{eq:physical-induction-seed-derivative-constants}
and $(m+b^*+6)!/m!\le(m+b^*+6)^{b^*+6}$ that
\begin{equation}\label{eq:appendix-layer-mean-background-orders}
 \begin{aligned}
  &1+\max_{0\le r\le2}\norm{\p_t^r(v,h)}_{L^\infty_tH_x^{b^*+m+6}}\\
  &\le 1+C^{b^*+m+6}\max_{0\le r\le2}\sum_{k=0}^{b^*+m+6}
    \|\varpi_{R_{j-1}}\nabla^k\p_t^r(v,h)\|_{L^\infty_tL_x^2}\\
  &\le 1+C^{b^*+m+6}\sum_{k=0}^{b^*+m+6}(k!)^2
    \begin{cases}
      H_{{\rm der},1}K_{{\rm der},1}^{k}e^{\Gamma_{{\rm der},1}k^{16}},& j=2,\\
      e^{2L_{j-1}^{7/16}(1+k^{16})},&j\ge3
    \end{cases}\\
  &\le (m!)^2
    \begin{cases}
      e^{C_{b^*}(1+\log L_1)(1+m^{16})},&j=2,\\
      e^{C_{b^*}(1+L_{j-1}^{7/16})(1+m^{16})},&j\ge3 .
    \end{cases}
 \end{aligned}
\end{equation}

In \eqref{eq:appendix-linear-background-P}, replacing $\varkappa_1$ by $\varkappa_j^{\mathrm{mean}}$.
Let $P$ be the sum of the left hand side of this expression, $2$ and the $L^\infty$ norms of the derivatives of $X$ and $X^{-1}$ of orders $1$ through $b^*+2$.
Combining \eqref{eq:physical-layer-time-nesting}, \eqref{eq:physical-target-time} and
\eqref{eq:physical-seed-parameter-choice-scales} yields
\begin{equation*}
 T+T^{-1}\le T_1+t_2^{-1}
 =6\ve_1^{-1}L_1^{-498}+\ve_1L_1^{498}\ls L_1^C .
\end{equation*}
The chain rule gives that for $0\le t,s\le T$,
\begin{equation*}
 \norm{\nabla(X(t)\circ X(s)^{-1})}_{L^\infty}
 \le \norm{\nabla X(t)}_{L^\infty}\norm{\nabla X(s)^{-1}}_{L^\infty}.
\end{equation*}
For the inverse map, interchange $t,s$.
The Sobolev embedding and \eqref{eq:physical-layer-mean-unweighted-right-inverse-constant} give
\begin{equation*}
 \begin{gathered}
  \int_0^T\norm{\nabla v(t)}_{L_x^\infty}\dd t
  \le T\norm{\nabla v}_{L^\infty_{t,x}}\ls T\norm v_{C_tH_x^{b^*+6}},\\
  \varkappa_j^{\mathrm{mean}}
  \le C(1+\sqrt T)(1+T\norm{\nabla v}_{L^\infty_{t,x}})^3
  \ls (1+T)^4(1+\norm v_{C_tH_x^{b^*+6}})^3 .
 \end{gathered}
\end{equation*}
In \eqref{eq:physical-induction-weighted-derivatives}, take $i=j-1$ and
$f=X-\mathrm{id},X^{-1}-\mathrm{id}$, and then use \eqref{eq:physical-induction-seed-derivative-constants}.
Substituting the resulting bounds on the flow derivatives and the estimate in \eqref{eq:appendix-layer-mean-background-orders} for $m=0$ into $P$ yields
\begin{equation}\label{eq:appendix-layer-mean-background-P}
 2\le P,\qquad \log P\le
 \begin{cases}
  C_{b^*}(1+\log L_1), & j=2,\\
  C_{b^*}(1+L_{j-1}^{7/16}+\log L_1), & j\ge3 .
 \end{cases}
\end{equation}

For $\mathcal A$ in \eqref{eq:appendix-linear-piola-projected},
it follows from \eqref{eq:appendix-layer-mean-weighted-displacement-coercivity},
\eqref{eq:appendix-layer-mean-background-P} and $1/2\le \varrho_X\le2$, as in \eqref{eq:appendix-linear-piola-coercive}, that
\begin{equation}\label{eq:appendix-layer-mean-piola-coercivity}
 (\mathcal A U,U)_{L^2_{t,y}}
 \ge P^{-C}\norm U_{L^2_{t,y}}^2,\quad U=\mathbb{P}_{\neq 0}\Pi_V U.
\end{equation}
Using \eqref{eq:appendix-layer-mean-background-P} and \eqref{eq:appendix-layer-mean-piola-coercivity},
estimate $u$ order by order as in \eqref{eq:appendix-linear-displacement-u-tame}.
Set $\mathfrak m=0$ in \eqref{eq:appendix-linear-acoustic-Duhamel-system} and use the chosen $u$.
By the zero initial data in \eqref{eq:seed-linear-acoustic-step} and uniqueness of the solution of that equation, the resulting solution is $(\nabla\Psi_\rho[\widetilde w],-\widetilde{\Delta_\rho})$ given by the fixed point.

Use \eqref{eq:appendix-layer-mean-radial-moments}, \eqref{eq:app2-mass-projection-LE} and $T/R\le1$
to estimate $(\nabla\Psi_\rho[\widetilde w],-\widetilde{\Delta_\rho})$ as in \eqref{eq:appendix-linear-acoustic-order-estimate}.
Combining this with \eqref{eq:appendix-layer-mean-weighted-zero-order} and arguing as in \eqref{eq:appendix-linear-fixed-order-recursion}
and \eqref{eq:appendix-weighted-fixed-order}, one obtains
\begin{equation}\label{eq:appendix-layer-mean-weighted-spatial-state}
 \begin{aligned}
 &\|(u,\nabla\Psi_\rho[\widetilde w],\widetilde{\Delta_\rho})\|_{C_tH_x^b}
   +\norm{D\xi}_{L^2_tH_x^b}+T^{-1}\norm{\xi}_{L^2_tH_x^b}\\
 &\le P^{C(b+1)^2}e^{C(b+1)^5}\big(
     \norm{\varpi_R(f_v,\rho^3 f_h)}_{L^2_tH_x^b}\\
 &\quad+
    \big(1+\max_{0\le r\le1}\norm{\p_t^r(v,h)}_{C_tH_x^{b+2-r}}\big)
    \norm{\varpi_R(f_v,\rho^3 f_h)}_{L^2_tH_x^{b^*}}\big),\quad b\ge b^*.
 \end{aligned}
\end{equation}
Apply \eqref{eq:appendix-layer-mean-weighted-spatial-state} to
$\varpi_R(w,\sigma)=(\widetilde w,\rho^{-3}\widetilde{\Delta_\rho})$ to obtain the spatial estimate as in \eqref{eq:appendix-linear-weighted-space-order}.
Using also \eqref{eq:appendix-linear-weighted-time-diff} and proceeding as in \eqref{eq:appendix-linear-weighted-time-order} give
\begin{equation}\label{eq:appendix-layer-mean-weighted-finite-order}
 \begin{aligned}
  \max_{0\le r\le2}\norm{\varpi_R\p_t^r(w,\sigma)}_{C_tH_x^{b-r}}
  &\le P^{C(b+1)^2}e^{C(b+1)^5}
  \big(\norm{\varpi_R f}_{C_tH_x^b}+\norm{\varpi_R\p_t f}_{C_tH_x^{b-1}}\\
  &\qquad+
   \big(1+\max_{0\le r\le1}\norm{\p_t^r(v,h)}_{C_tH_x^{b+2-r}}\big)
   \norm{\varpi_R f}_{C_tH_x^{b^*}}\big),\quad b\ge b^*.
 \end{aligned}
\end{equation}
Hence
$\cG_j^{\rm mean}f\in\bigcap_{b\ge1}E_b^0$.
This proves \eqref{eq:physical-layer-mean-right-inverse}.

By \eqref{eq:physical-layer-lengths}, one has $L_2=L_1$, and for $j\ge3$, $L_{j-1}^{7/16}=L_j^{7/32}\le L_j^{1/4}$ holds.
Substituting these two relations and $\log L_1\ls L_j^{1/4}$ into \eqref{eq:appendix-layer-mean-background-orders} and \eqref{eq:appendix-layer-mean-background-P},
one can choose $G=G_{{\rm mean},j}=C_{b^*}(1+L_j^{1/4})\ge1+\log 2$ such that
\begin{equation}\label{eq:appendix-layer-mean-G}
 \begin{gathered}
 P\le e^G,\quad
 1+\max_{0\le r\le1}\norm{\p_t^r(v,h)}_{C_tH_x^{b^*+m+2-r}}
 \le e^G(m!)^2e^{Gm^{16}},\quad m\ge0.
 \end{gathered}
\end{equation}
Taking $1\le\mathfrak a<\mathfrak a+\delta\le2$ and $f\in\mathcal F_{\mathfrak a}^0$.
Set $b=b^*+m$ in \eqref{eq:appendix-layer-mean-weighted-finite-order} and convert the norms as in \eqref{eq:appendix-linear-finite-scaled}.
Together with \eqref{eq:appendix-layer-mean-G}, \eqref{eq:seed-allorder-norms} and $\mathfrak a\ge1$, this yields
\begin{equation}\label{eq:appendix-layer-mean-scaled-order}
 \begin{aligned}
  \norm{\cG_j^{\rm mean}f}_{E_{b^*+m}}
  &\le e^{C_{b^*}G(m+1)^6}
     \big(\norm f_{F_{b^*+m}}+(m!)^2e^{Gm^{16}}\norm f_{F_{b^*}}\big)\\
  &\le 2e^{C_{b^*}G(m+1)^6}\,2^m(m!)^2e^{\mathfrak aGm^{16}}
      \norm f_{\mathcal F_{\mathfrak a}}.
 \end{aligned}
\end{equation}
In view of \eqref{eq:appendix-layer-mean-scaled-order} and \eqref{eq:seed-allorder-norms},
taking $\lambda=2$ and $\ell=0$ in \eqref{eq:appendix-linear-allorder-division} gives
\begin{equation*}
 \norm{\cG_j^{\rm mean}f}_{\mathcal E_{\mathfrak a+\delta}}
 \le e^{C_{b^*}G_{{\rm mean},j}\delta^{-15}}\norm f_{\mathcal F_{\mathfrak a}},
\end{equation*}
where $C_{b^*}$ is independent of $j,L_1,\lambda_j$. Together with \eqref{eq:physical-layer-mean-right-inverse} shows that $\cG_j^{\rm mean}f\in\mathcal E_{\mathfrak a+\delta}^0$.
This proves \eqref{eq:physical-layer-mean-allorder-inverse}.
\end{proof}

\subsection{Proof of Lemma~\ref{lem:physical-layer-profile-support}}\label{subsec:appendix-proof-physical-layer-profile-support}

\begin{proof}
Write
\begin{equation*}
 \mathcal U_j=\{(t,x)\in[0,T_j]\times\R^3:
                  |X_{j-1}^{-1}(t,x)|>\nu_j/2\}.
\end{equation*}
By \eqref{eq:physical-base-cutoff} and $\chi_{\rm osc}(x)=\chi_0(4x)$,
$\chi_{\rm osc}(y/\nu_j)=0$ for $|y|>\nu_j/2$.
Substituting \eqref{eq:physical-outer-scales} into \eqref{eq:physical-layer-amplitude} gives $\vec a_j=0$ on $\mathcal U_j$.
Inserting the zero values of $\vec a_j$ and $\Div\vec a_j$ on $\mathcal U_j$ into
$V_{1,j}=(\vec a_j f_{\nu_j},0)$ and \eqref{eq:physical-layer-second-profile-definition}, one obtains
\begin{equation}\label{eq:appendix-layer-profile-support-base}
 V_{1,j}=\overline{V_{1,j}}=P_{2,j}=0,
 \quad(t,x,\theta)\in\mathcal U_j\times\T .
\end{equation}

Suppose that $2\le n<N_j$ and that $V_{r,j}=\overline{V_{r,j}}$ ($1\le r<n$)
and $P_{n,j}=0$ hold on $\mathcal U_j\times\T$.
Substitution of the induction hypothesis into \eqref{eq:physical-layer-profile-source} yields
\begin{equation*}
 F_{n,j}
 =\sum_{\substack{r+k=n\\r,k\ge1}}
   \cB(\overline{V_{r,j}},\overline{V_{k,j}})
 =\overline{F_{n,j}},
 \quad(t,x,\theta)\in\mathcal U_j\times\T.
\end{equation*}
It follows from \eqref{eq:physical-layer-linearization} that $\cL_{j-1}P_{n,j}=0$ on $\mathcal U_j\times\T$.
Using also \eqref{eq:appendix-layer-profile-support-base} and the definition of $H_{n,j}$ gives
\begin{equation}\label{eq:appendix-layer-profile-support-source}
 H_{n,j}=F_{n,j}=\overline{F_{n,j}},
 \quad H_{n,j}-\overline{H_{n,j}}=0,
 \quad(t,x,\theta)\in\mathcal U_j\times\T.
\end{equation}

Fix $|y|>\nu_j/2$ and $\theta\in\T$.
By \eqref{eq:appendix-layer-profile-support-source}, the source term in \eqref{gm-5} satisfies
\begin{equation*}
 -\bigl(\Pi_j(H_{n,j}-\overline{H_{n,j}})\bigr)_v
       (t,X_{j-1}(t,y),\theta)=0,\quad 0\le t\le T_j.
\end{equation*}
When $j\ge3$, one has $f_{n,j}(\cdot,y,\theta)=0$.
Uniqueness of the solution to \eqref{gm-6} implies that $\xi_{n,j}(\cdot,y,\theta)=0$ on $[0,t_{j-1}]$.
One deduces from \eqref{eq:physical-layer-transverse-endpoints-velocity} that
\begin{equation*}
 k_{n,j}(t,X_{j-1}(t,y),\theta)
 =\mathbf M_j(t,y)\p_t\xi_{n,j}(t,y,\theta)=0,\quad 0\le t\le t_{j-1}.
\end{equation*}
When $j=2$, one has $t_{j-1}=0$ and $k_{n,2}(0,y,\theta)=0$.
In both cases, the initial value at $t_{j-1}$ is zero. Uniqueness of the solution to \eqref{gm-5} implies that
$k_{n,j}(t,X_{j-1}(t,y),\theta)=0$ for $t_{j-1}\le t\le T_j$.
Thus the decomposition \eqref{eq:physical-layer-profile-decomposition} gives
\begin{equation}\label{eq:appendix-layer-profile-support-transverse}
 K_{n,j}=0,\quad V_{n,j}=\overline{V_{n,j}}
 \quad(t,x,\theta)\in\mathcal U_j\times\T.
\end{equation}

On $\mathcal U_j\times\T$, one deduces from \eqref{eq:appendix-layer-profile-support-base},
\eqref{eq:appendix-layer-profile-support-source}, \eqref{eq:appendix-layer-profile-support-transverse}
and \eqref{eq:physical-layer-mean-equation} that
\begin{equation*}
 \begin{aligned}
 \cL_{j-1}V_{n,j}
   +\cB_{\nabla\phi_j}(\overline{V_{n,j}}+P_{n,j},\p_\theta V_{1,j})+F_{n,j}
=\cL_{j-1}\overline{V_{n,j}}+\overline{F_{n,j}}=0 .
 \end{aligned}
\end{equation*}
Substituting into \eqref{eq:physical-layer-acoustic-equation} yields $P_{n+1,j}=0$ on $\mathcal U_j\times\T$.
Continuing the induction up to $n=N_j-1$ and using $V_{N_j,j}=P_{N_j,j}$ and
\eqref{eq:physical-layer-profile-decomposition}, one obtains
$(K_{n,j}+P_{n,j})(t,x,\theta)=0$ on $\mathcal U_j\times\T$ for $2\le n\le N_j$.

For $|y|\le\nu_j/2$, the relations \eqref{eq:physical-induction-state}, \eqref{eq:physical-outer-scales}
and \eqref{eq:physical-layer-physical-support-radius} imply that
\begin{equation*}
 \begin{aligned}
 |X_{j-1}(t,y)|
 &=|X_{j-1}(t,y)-X_{j-1}(t,0)|\\
 &\le\int_0^1|(\nabla_yX_{j-1})(t,sy)y|\dd s
 \le\f{\nu_j}{2}\norm{\nabla_yX_{j-1}}_{L^\infty([0,T_j]\times\R^3)}
 =r_j .
 \end{aligned}
\end{equation*}
By taking $y=X_{j-1}^{-1}(t,x)$ in this estimate and using the vanishing on $\mathcal U_j$, we have
\begin{equation*}
 \begin{aligned}
 \supp_x\big((K_{n,j}+P_{n,j})(t,\cdot,\theta)\big)
 \subseteq \{x\in\R^3:|X_{j-1}^{-1}(t,x)|\le\nu_j/2\}
 \subseteq \{x\in\R^3:|x|\le r_j\},
 \end{aligned}
\end{equation*}
which is \eqref{eq:physical-layer-profile-support}.
\end{proof}

\subsection{Proof of Lemma~\ref{lem:physical-layer-approximate-state}}\label{subsec:appendix-proof-physical-layer-approximate-state}

\begin{proof}
Retain the reflection operator $\mathscr R$ from Appendix~\ref{subsec:appendix-proof-physical-profiles}.
The conclusions of the paragraph on the phase in Section~\ref{subsec:physical-layer-leading} give
\begin{equation}\label{eq:appendix-layer-state-phase-parity}
 X_{j-1}(t,-y)=-X_{j-1}(t,y),\quad
 \phi_j(t,-x)=-\phi_j(t,x).
\end{equation}
Thus $\nabla v_{j-1}$ and $\nabla\phi_j$ are both even,
and the matrix multiplying $\vec{\mathrm a}_j$ in \eqref{eq:physical-ray-system} is even in $y$.
In view of \eqref{eq:appendix-layer-state-phase-parity} and the evenness of $h_{j-1}$,
substitution into \eqref{gm-3} and \eqref{gm-4} yields
\begin{equation}\label{eq:appendix-layer-state-history-parity}
 \mathbf M_j(t,-y)=\mathbf M_j(t,y),\quad
 \mathbf H_{j-1}(t,-y)=\mathbf H_{j-1}(t,y),\quad
 a_{-y}(\xi,\zeta)=a_y(\xi,\zeta).
\end{equation}
When $j\ge3$, the vector $\xi_j^*$ given by \eqref{eq:physical-layer-history-endpoint-choice} is independent of $y$.
By \eqref{eq:appendix-layer-state-history-parity} and
uniqueness of the minimizing path for \eqref{eq:physical-layer-history-action},
$\xi_j(t,-y)=\xi_j(t,y)$ for $0\le t\le t_{j-1}$.
It follows from \eqref{eq:physical-layer-history-amplitude} and
\eqref{eq:appendix-layer-state-history-parity} that $\vec{\mathrm a}_j(t,-y)=\vec{\mathrm a}_j(t,y)$ on $[0,t_{j-1}]$.
When $j=2$, one has $t_1=0$ and $\vec{\mathrm a}_2(0,y)=q_1^{\rm fr}(0)$.
In both cases, the evenness of the initial data at $t_{j-1}$ and uniqueness of the solution to \eqref{eq:physical-ray-system} imply that
$\vec{\mathrm a}_j$ is even in $y$ on $[t_{j-1},T_j]$.

One can see from \eqref{eq:physical-layer-amplitude}, \eqref{eq:appendix-layer-state-phase-parity}
and the evenness of $\chi_{\rm osc}$ that the amplitude $\vec a_j$ is even in $x$.
The definition \eqref{eq:physical-periodic-profile} shows that $f_{\nu_j}$ is odd and $\p_\theta^{-1}f_{\nu_j}$ is even.
Using the parity of the amplitude and of the periodic function in $V_{1,j}=(\vec a_j f_{\nu_j},0)$
and \eqref{eq:physical-layer-second-profile-definition}, one obtains
\begin{equation*}
 \mathscr R V_{1,j}=V_{1,j},\quad \mathscr R P_{2,j}=P_{2,j}.
\end{equation*}

Suppose that $2\le n<N_j$, $\mathscr R V_{r,j}=V_{r,j}$ ($1\le r<n$) and $\mathscr R P_{n,j}=P_{n,j}$.
As in the reflection calculation in Appendix~\ref{subsec:appendix-proof-physical-profiles}, take the background and the phase to be
$(v_{j-1},h_{j-1})$ and $\phi_j$, respectively. Then
$\cL_{j-1}$, $\Pi_j$ and angular averaging commute with $\mathscr R$, and
\begin{equation}\label{eq:appendix-layer-state-reflection-products}
 \begin{gathered}
 \mathscr R\cB(V,W)=\cB(\mathscr RV,\mathscr RW),\\
 \mathscr R\cB_{\nabla\phi_j}(V,\p_\theta W)
 =\cB_{\nabla\phi_j}(\mathscr RV,\p_\theta\mathscr RW).
 \end{gathered}
\end{equation}
It can be deduced from \eqref{eq:physical-layer-profile-source} and \eqref{eq:appendix-layer-state-reflection-products} that
$\mathscr R F_{n,j}=F_{n,j}$ and that the right hand side of \eqref{eq:physical-layer-mean-equation} is invariant under $\mathscr R$.
The mapping property in \eqref{eq:physical-layer-mean-right-inverse} now gives
$\mathscr R\overline V_{n,j}=\overline V_{n,j}$.
Since $\cL_{j-1}$ commutes with $\mathscr R$, \eqref{eq:appendix-layer-state-reflection-products} implies that
each term in $H_{n,j}$ is invariant under $\mathscr R$, so $\mathscr R H_{n,j}=H_{n,j}$.
Taking $x=X_{j-1}(t,y)$ in the source term of \eqref{gm-5} gives
\begin{equation*}
 f_{n,j}(t,y,\theta)
 =-\bigl[\Pi_j(H_{n,j}-\overline{H_{n,j}})\bigr]_v
   (t,X_{j-1}(t,y),\theta),\quad 0\le t\le T_j.
\end{equation*}
By the commutation of $\Pi_j$ with $\mathscr R$ and the identity \eqref{eq:appendix-layer-state-phase-parity}, one has
\begin{equation}\label{eq:appendix-layer-state-transverse-source-parity}
 \begin{aligned}
 f_{n,j}(t,-y,-\theta)
 =-\bigl[\Pi_j(H_{n,j}-\overline{H_{n,j}})\bigr]_v
     (t,-X_{j-1}(t,y),-\theta)
 =-f_{n,j}(t,y,\theta).
 \end{aligned}
\end{equation}

When $j\ge3$, it follows from \eqref{eq:appendix-layer-state-history-parity},
\eqref{eq:appendix-layer-state-transverse-source-parity} and \eqref{gm-6} that for any
$\zeta\in H^1_0((0,t_{j-1});\R^2)$,
\begin{equation*}
 \begin{aligned}
 a_y(-\xi_{n,j}(\cdot,-y,-\theta),\zeta)
 &=\int_0^{t_{j-1}} f_{n,j}(t,-y,-\theta)\cdot
                   \mathbf M_j(t,-y)\zeta(t)\dd t\\
 &=-\int_0^{t_{j-1}} f_{n,j}(t,y,\theta)\cdot\mathbf M_j(t,y)\zeta(t)\dd t .
 \end{aligned}
\end{equation*}
Reflection preserves the zero endpoint values in \eqref{eq:physical-layer-transverse-endpoints-boundary}.
Uniqueness of the solution to \eqref{gm-6} implies that
$\xi_{n,j}(t,-y,-\theta)=-\xi_{n,j}(t,y,\theta)$.
Using \eqref{eq:physical-layer-transverse-endpoints-velocity} as well,
one obtains $k_{n,j}(t,-x,-\theta)=-k_{n,j}(t,x,\theta)$ for $0\le t\le t_{j-1}$.
Along the flow, the coefficients of \eqref{gm-5} are even in $y$, and the source term satisfies
\eqref{eq:appendix-layer-state-transverse-source-parity}.
The oddness of the initial data for the forward problem and uniqueness of the solution to \eqref{gm-5} imply $\mathscr R K_{n,j}=K_{n,j}$ on $[0,T_j]$.
Here, when $j=2$, the zero initial data at $t_1=0$ are used.

The decomposition \eqref{eq:physical-layer-profile-decomposition} gives $\mathscr R V_{n,j}=V_{n,j}$.
As in the calculation in Appendix~\ref{subsec:appendix-proof-physical-profiles},
both $\p_\theta^{-1}$ and $\cA_j^{-1}(\mathbf I_4-\Pi_j)$ anticommute with $\mathscr R$.
It thus follows from \eqref{eq:physical-layer-acoustic-equation} that $\mathscr R P_{n+1,j}=P_{n+1,j}$.
Continuing the induction up to $n=N_j-1$ and using $V_{N_j,j}=P_{N_j,j}$ yields $\mathscr R V_{n,j}=V_{n,j}$ for all $1\le n\le N_j$.
Applying \eqref{eq:appendix-layer-state-phase-parity} in \eqref{eq:physical-layer-finite-expansion}, one obtains
\begin{equation*}
 \begin{aligned}
 (v_j^a,h_j^a)(t,-x)
 =(-v_{j-1},h_{j-1})(t,x)
   +\sum_{n=1}^{N_j}\lambda_j^{-n}(-u_{n,j},\sigma_{n,j})(t,x,\lambda_j\phi_j(t,x))
 =(-v_j^a,h_j^a)(t,x),
 \end{aligned}
\end{equation*}
which is \eqref{eq:physical-layer-approximate-state-parity}.

In \eqref{eq:appendix-outer-profile-jets}, taking $m=\ell=0$, $N=N_j$ and $b=b_j$.
Extending $g_j$ to $[0,T_j]$ by setting $g_j(t)=1$ for $0\le t\le t_{j-1}$.
Then \eqref{eq:physical-layer-amplitude-propagator},
\eqref{eq:physical-layer-amplitude-constant} and
$\varpi_{R_{{\rm mean},j}}\ge1$ yield
\begin{equation}\label{eq:appendix-layer-state-profile-sup}
 \begin{aligned}
 \sum_{n=1}^{N_j}\norm{V_{n,j}(t)}_{L^\infty(\R^3\times\T)}
 &\le \max\{1,A_jg_j(t)\}e^{C_{b_j,N_j}L_j^{1/4}}
 \le e^{C_{b_j,N_j}L_j^{1/4}},\quad 0\le t\le T_j .
 \end{aligned}
\end{equation}
Combining \eqref{eq:physical-layer-finite-expansion},
\eqref{eq:appendix-layer-state-profile-sup} and $\sigma_{1,j}=0$ yields
\begin{equation}\label{eq:appendix-layer-state-increment}
 \begin{aligned}
 \norm{v_j^a-v_{j-1}}_{L^\infty_{t,x}}
 &\le\sup_{0\le t\le T_j}\sum_{n=1}^{N_j}
      \lambda_j^{-n}\norm{u_{n,j}(t)}_{L^\infty(\R^3\times\T)}
 \le\lambda_j^{-1}e^{C_{b_j,N_j}L_j^{1/4}},\\
 \norm{h_j^a-h_{j-1}}_{L^\infty_{t,x}}
 &\le\sup_{0\le t\le T_j}\sum_{n=2}^{N_j}
      \lambda_j^{-n}\norm{\sigma_{n,j}(t)}_{L^\infty(\R^3\times\T)}
 \le\lambda_j^{-2}e^{C_{b_j,N_j}L_j^{1/4}} .
 \end{aligned}
\end{equation}
Increasing $\underline\lambda_j(N_j,b_j)$ to at least
$\ve_1^{-1}e^{C_{b_j,N_j}L_j^{1/4}}$.
It follows from \eqref{eq:physical-seed-parameter-choice-scales} and \eqref{eq:physical-layer-lengths} that
$\log\ve_1^{-1}\ls\log L_1\ls L_j^{1/4}$.
The estimates \eqref{eq:appendix-layer-state-increment} and \eqref{eq:physical-induction-state} give
\begin{equation*}
 \norm{v_j^a}_{L^\infty_{t,x}}\le C\ve_1,\quad
 \norm{h_j^a}_{L^\infty_{t,x}}\le C\ve_1^2.
\end{equation*}
Taking $L_1$ sufficiently large so that $C\ve_1^2\le\f14$ and $C\ve_1\le(2\sqrt2)^{-1}$, one obtains
\begin{equation*}
 \f12\le1-2h_j^a\le\f32\le2,\quad
 |v_j^a|\le\f1{2\sqrt2}\le\f12\sqrt{1-2h_j^a},
\end{equation*}
which is \eqref{eq:physical-layer-approximate-state-bounds}.
\end{proof}

\subsection{Proof of Lemma~\ref{lem:physical-layer-approximate-curvature}}\label{subsec:appendix-proof-physical-layer-approximate-curvature}

\begin{proof}
The $L^\infty_{t,x}$ norms below are taken over $[0,T_j]\times\R^3$.
In \eqref{eq:appendix-outer-profile-jets}, taking $b=b_j$ and $N=N_j$,
and setting $g_j=1$ on $[0,t_{j-1}]$.
Combining \eqref{eq:appendix-outer-jet-majorant}, \eqref{eq:physical-layer-amplitude-propagator}
and \eqref{eq:physical-layer-amplitude-constant} yields
\begin{equation}\label{eq:appendix-layer-curvature-profile-derivatives}
 \begin{gathered}
 \max_{|\alpha|\le2}\norm{\nabla_x^\alpha(v_{j-1},h_{j-1})}_{L^\infty_{t,x}}
 +\norm{\nabla\phi_j}_{L^\infty_{t,x}}+\norm{\nabla^2\phi_j}_{L^\infty_{t,x}}\le C_j,\\
 \sum_{n=1}^{N_j}\sum_{|\alpha|+k\le2}\max_{0\le\ell\le1}
 \|\varpi_{R_{{\rm mean},j}}\p_t^\ell\nabla_x^\alpha\p_\theta^k V_{n,j}\|_{L^\infty_{t,x,\theta}}
 \le C_j,\quad \log C_j\le C_{b_j,N_j}L_j^{1/4}.
 \end{gathered}
\end{equation}
In what follows, the constant $C_j$, independent of $\lambda_j$, may be increased while retaining $\log C_j\le C_{b_j,N_j}L_j^{1/4}$.

By \eqref{eq:physical-layer-profile-decomposition}, one has
$\p_\theta^2\sigma_{2,j}=\p_\theta^2(P_{2,j})_h$.
Differentiating the enthalpy component of \eqref{eq:physical-layer-finite-expansion} twice
and substituting \eqref{eq:physical-layer-second-profile-definition} into $\p_\theta^2(P_{2,j})_h$.
Decomposing the remainder as in \eqref{eq:appendix-seed-curvature-Hessian-expansion}
and then using \eqref{eq:appendix-layer-curvature-profile-derivatives}, one obtains
\begin{equation}\label{eq:appendix-outer-hessian-leading}
 \begin{aligned}
  \nabla^2(h_j^a-h_{j-1})
  &=-2\f{\nabla\phi_j\cdot((\nabla v_{j-1})\vec a_j)}{|\nabla\phi_j|^2}
    (\nabla\phi_j\otimes\nabla\phi_j) f_{\nu_j}'(\lambda_j\phi_j)+\mathcal R_{h,j},\\
  \norm{\mathcal R_{h,j}}_{L^\infty_{t,x}}
  &\le C_j\big(\lambda_j^{-2}+\lambda_j^{-1}
        +\sum_{n=3}^{N_j}\lambda_j^{2-n}\big)\le C_j\lambda_j^{-1},
 \end{aligned}
\end{equation}
where $\vec a_j$ is given by \eqref{eq:physical-layer-amplitude}.

It follows from \eqref{eq:physical-periodic-profile} and $0\le\eta_0\le1$ that
$-C\le f_{\nu_j}'\le\nu_j^{-1}$.
Fix $(t,x)\in[0,T_j]\times\R^3$ and a unit vector $z\in\R^3$.

When $\tau_j(t)\ge1$ and $x\in\supp\vec a_j(t,\cdot)$, the estimate \eqref{eq:physical-layer-amplitude-comparison-2} implies that
$\nabla\phi_j\cdot((\nabla v_{j-1})\vec a_j)\ge0$.
When $x\notin\supp\vec a_j(t,\cdot)$, one has $\vec a_j(t,x)=0$.
Using \eqref{eq:appendix-outer-hessian-leading},
followed by $|z\cdot\nabla\phi_j|\le|\nabla\phi_j|$ and $-C\le f_{\nu_j}'\le\nu_j^{-1}$, one obtains
\begin{equation}\label{eq:appendix-layer-curvature-quadratic-form}
 \begin{aligned}
 z^{\mathsf T}\nabla^2(h_j^a-h_{j-1})z
 &=-2\bigl(\nabla\phi_j\cdot((\nabla v_{j-1})\vec a_j)\bigr)
       \f{|z\cdot\nabla\phi_j|^2}{|\nabla\phi_j|^2}
       f_{\nu_j}'(\lambda_j\phi_j)+z^{\mathsf T}\mathcal R_{h,j}z\\
 &\le C|\vec a_j|\,|\nabla\phi_j|\,\norm{\nabla v_{j-1}}_{L^\infty_{t,x}}
  \begin{cases}
   \nu_j^{-1}, & \tau_j(t)<1,\\
   1, & \tau_j(t)\ge1
  \end{cases}
  +C_j\lambda_j^{-1}.
 \end{aligned}
\end{equation}

Taking $i=j-1$ in \eqref{eq:physical-induction-low-derivatives}
and using \eqref{eq:physical-layer-lengths} yield
$\norm{\nabla v_{j-1}}_{L^\infty_{t,x}}\le C\ve_1e^{L_j^{1/4}}$.
In \eqref{eq:appendix-layer-curvature-quadratic-form}, taking a unit eigenvector $z$ corresponding to the largest eigenvalue.
It can be deduced from \eqref{eq:physical-layer-amplitude-comparison}, \eqref{eq:physical-layer-amplitude-constant}
and \eqref{eq:physical-outer-scales} that
\begin{equation}\label{eq:appendix-outer-positive-increment}
 \begin{aligned}
 \lambda_{\max}\bigl(\nabla^2(h_j^a-h_{j-1})\bigr)
 &\le C\ve_1^2e^{2L_j^{1/4}}
       \bigl(\nu_j+e^{CL_j^{1/4}-d_{\rm dec}L_j^{15/32}}\bigr)
       +C_j\lambda_j^{-1}\\
 &\le C\ve_1^2e^{-cL_j^{1/4}}+C_j\lambda_j^{-1}.
 \end{aligned}
\end{equation}

Differentiating the velocity component of \eqref{eq:physical-layer-finite-expansion}
and using \eqref{eq:appendix-layer-curvature-profile-derivatives} give
\begin{equation}\label{eq:appendix-layer-curvature-velocity-gradient}
 \begin{aligned}
 \norm{\nabla v_j^a}_{L^\infty_{t,x}}
 &\le\norm{\nabla v_{j-1}}_{L^\infty_{t,x}}
  +\sum_{n=1}^{N_j}\lambda_j^{-n}
   \big(\norm{\nabla_x u_{n,j}}_{L^\infty_{t,x,\theta}}
    +\lambda_j\norm{\p_\theta u_{n,j}}_{L^\infty_{t,x,\theta}}
               \norm{\nabla\phi_j}_{L^\infty_{t,x}}\big)\\
 &\le C_j\big(1+\sum_{n=1}^{N_j}\lambda_j^{1-n}\big)\le C_j.
 \end{aligned}
\end{equation}
For $\ell=0,1$, expanding the residual as in \eqref{gm-7} and substituting \eqref{eq:appendix-layer-curvature-profile-derivatives}
into each term, the chain rule yields
\begin{equation}\label{eq:appendix-layer-curvature-residual}
 \begin{aligned}
 &\|\varpi_{R_{{\rm mean},j}}\nabla^\ell\cN(v_j^a,h_j^a)\|_{L^\infty_{t,x}}\\
 &\le \lambda_j^{-N_j}
  \|\varpi_{R_{{\rm mean},j}}\nabla^\ell
   \bigl([\cL_{j-1}V_{N_j,j}]_{\theta=\lambda_j\phi_j(t,x)}\bigr)\|_{L^\infty_{t,x}}\\
 &\quad+\sum_{\substack{1\le r,k\le N_j\\r+k\ge N_j}}\lambda_j^{-r-k}
   \|\varpi_{R_{{\rm mean},j}}\nabla^\ell
   \bigl([\cB(V_{r,j},V_{k,j})]_{\theta=\lambda_j\phi_j(t,x)}\bigr)\|_{L^\infty_{t,x}}\\
 &\quad+\sum_{\substack{1\le r,k\le N_j\\r+k\ge N_j+1}}\lambda_j^{1-r-k}
   \|\varpi_{R_{{\rm mean},j}}\nabla^\ell
   \bigl([\cB_{\nabla\phi_j}(V_{r,j},\p_\theta V_{k,j})]_{\theta=\lambda_j\phi_j(t,x)}\bigr)\|_{L^\infty_{t,x}}\\
 &\le C_j\lambda_j^\ell
   \big(\lambda_j^{-N_j}
     +\sum_{\substack{1\le r,k\le N_j\\r+k\ge N_j}}\lambda_j^{-r-k}
     +\sum_{\substack{1\le r,k\le N_j\\r+k\ge N_j+1}}\lambda_j^{1-r-k}\big)\le C_j\lambda_j^{\ell-N_j}.
 \end{aligned}
\end{equation}
Taking the weighted norm of one profile in each product and bounding the remaining factors in the unweighted $L^\infty$ norm.
One infers from \eqref{eq:physical-layer-approximate-density-residuals},
\eqref{eq:physical-layer-approximate-state-bounds} and \eqref{eq:appendix-layer-curvature-residual} that
\begin{equation}\label{eq:appendix-layer-curvature-mass-residual}
 \norm{\varpi_{R_{{\rm mean},j}}\mathfrak m_j^a}_{L^\infty_{t,x}}
 +\lambda_j^{-1}\norm{\varpi_{R_{{\rm mean},j}}\nabla e_j^a}_{L^\infty_{t,x}}
 \le C_j\lambda_j^{-N_j}.
\end{equation}
In view of \eqref{eq:physical-layer-time-nesting} and \eqref{eq:physical-seed-parameter-choice-scales},
$T_j+T_j^2$ is bounded by a fixed power of $L_1$ and can be absorbed into $C_j$.
Combining \eqref{eq:appendix-layer-curvature-velocity-gradient} and
\eqref{eq:appendix-layer-curvature-mass-residual} yields
\begin{equation}\label{eq:appendix-layer-curvature-residual-small}
 \begin{aligned}
 &\norm{\mathfrak m_j^a}_{L^1_tL^\infty_x}
   +T_j^2\norm{\mathfrak m_j^a\nabla v_j^a-\nabla e_j^a}_{L^\infty_{t,x}}\\
 &\le
  \big(T_j+T_j^2\norm{\nabla v_j^a}_{L^\infty_{t,x}}\big)
             \norm{\mathfrak m_j^a}_{L^\infty_{t,x}}
     +T_j^2\norm{\nabla e_j^a}_{L^\infty_{t,x}}
 \le C_j\lambda_j^{1-N_j}.
 \end{aligned}
\end{equation}

In accordance with \eqref{eq:physical-induction-curvature} and \eqref{eq:appendix-outer-positive-increment},
taking
\begin{equation}\label{eq:appendix-layer-curvature-constant}
 K_j^a=\f1{4T_1^2}+C\ve_1^2e^{-cL_j^{1/4}}+C_j\lambda_j^{-1}
          +\norm{\mathfrak m_j^a\nabla v_j^a-\nabla e_j^a}_{L^\infty_{t,x}}.
\end{equation}
For any unit vector $z$, the identity $z^{\mathsf T}(\operatorname{sym}\mathbf A)z=z^{\mathsf T}\mathbf A z$
and the bound $|z^{\mathsf T}\mathbf A z|\le|\mathbf A|_{\rm op}$ imply that
\begin{equation*}
 z^{\mathsf T}\bigl(\nabla^2h_j^a+
      \operatorname{sym}(\mathfrak m_j^a\nabla v_j^a-\nabla e_j^a)\bigr)z\le K_j^a.
\end{equation*}
Using also \eqref{eq:appendix-layer-curvature-constant}, \eqref{eq:appendix-layer-curvature-residual-small}
and $T_j\le T_1$, one obtains
\begin{equation*}
 \begin{gathered}
 T_j^2K_j^a\le\f14+C(T_j\ve_1)^2e^{-cL_j^{1/4}}
                         +C_j(\lambda_j^{-1}+\lambda_j^{1-N_j}),\\
 \norm{\mathfrak m_j^a}_{L^1_tL^\infty_x}\le C_j\lambda_j^{1-N_j}.
 \end{gathered}
\end{equation*}
Due to $T_j\ve_1\le6L_1^{-498}$, we first take $L_1$ sufficiently large and then increase $\underline\lambda_j(N_j,b_j)$ so that
$C_j\lambda_j^{-1}\le\f1{16}$. Consequently,
\begin{equation*}
 \norm{\mathfrak m_j^a}_{L^1_tL^\infty_x}\le\f1{16},
 \quad
 T_j^2K_j^a\exp\bigl(\norm{\mathfrak m_j^a}_{L^1_tL^\infty_x}\bigr)
 \le\f12e^{1/16}<\f{\pi^2}4,
\end{equation*}
which is \eqref{eq:physical-layer-approximate-effective-curvature}.
\end{proof}

\subsection{Proof of Lemma~\ref{lem:physical-layer-approximate-radial}}\label{subsec:appendix-proof-physical-layer-approximate-radial}

\begin{proof}
Throughout the proof, $C_j$ is independent of $\lambda_j$ and satisfies $\log C_j\le C_{b_j,N_j}L_j^{1/4}$.
By \eqref{eq:physical-layer-phase-transport} and \eqref{eq:physical-induction-state}, one has
$|\p_{t,x}\phi_j|\le(1+|v_{j-1}|)|\nabla\phi_j|\le C|\nabla\phi_j|$.
The definition \eqref{eq:physical-periodic-profile} gives $\|f_{\nu_j}'\|_{L^\infty(\T)}\le C\nu_j^{-1}$.
Using also \eqref{eq:physical-layer-amplitude-comparison}, \eqref{eq:physical-layer-amplitude-constant}
and \eqref{eq:physical-layer-physical-support-radius}, one obtains
\begin{equation}\label{eq:appendix-layer-radial-leading-factor}
 \begin{aligned}
 |\vec a_j|\,|\p_{t,x}\phi_j|\,|f_{\nu_j}'(\lambda_j\phi_j)|
 &\le C\ve_1e^{L_j^{1/4}}
   \max\{1,e^{CL_j^{1/4}-d_{\rm dec}L_j^{15/32}}\}\mathbf1_{[0,r_j]}(|x|)\\
 &\le C\ve_1e^{L_j^{1/4}}\mathbf1_{[0,r_j]}(|x|).
 \end{aligned}
\end{equation}
Combining \eqref{eq:physical-layer-physical-support-radius},
\eqref{eq:appendix-layer-curvature-profile-derivatives} and \eqref{eq:appendix-layer-radial-leading-factor} yields
\begin{equation}\label{eq:appendix-layer-radial-first-profile}
 \begin{aligned}
 &\big|\p_{t,x}\bigl(\lambda_j^{-1}V_{1,j}(t,x,\lambda_j\phi_j(t,x))\bigr)\big|\\
 &\le\lambda_j^{-1}|(\p_{t,x} V_{1,j})(t,x,\lambda_j\phi_j(t,x))|
          +|\vec a_j|\,|\p_{t,x}\phi_j|\,|f_{\nu_j}'(\lambda_j\phi_j)|\\
 &\le C(\ve_1e^{L_j^{1/4}}+C_j\lambda_j^{-1})\mathbf1_{[0,r_j]}(|x|).
 \end{aligned}
\end{equation}

It follows from \eqref{eq:physical-layer-profile-decomposition} that
$K_{n,j}+P_{n,j}=V_{n,j}-\overline{V_{n,j}}$.
By \eqref{eq:physical-layer-profile-support}, \eqref{eq:appendix-layer-curvature-profile-derivatives}
and the chain rule, one has
\begin{equation}\label{eq:appendix-layer-radial-higher-profiles}
 \begin{aligned}
 &\sum_{n=2}^{N_j}\lambda_j^{-n}
 \bigl(
 |(K_{n,j}+P_{n,j})(t,x,\lambda_j\phi_j(t,x))|
 +\big|\p_{t,x}\big((K_{n,j}+P_{n,j})(t,x,\lambda_j\phi_j(t,x))\big)\big|
 \bigr)\\
 &\le C_j\sum_{n=2}^{N_j}\lambda_j^{1-n}\mathbf1_{[0,r_j]}(|x|)
 \le C_j\lambda_j^{-1}\mathbf1_{[0,r_j]}(|x|).
 \end{aligned}
\end{equation}
Taking angular averages of $V_{n,j}$ and its derivatives and using \eqref{eq:appendix-layer-curvature-profile-derivatives} give
\begin{equation}\label{eq:appendix-layer-radial-profile-means}
 \sum_{n=2}^{N_j}\lambda_j^{-n}
 \bigl(|\overline{V_{n,j}}|+|\p_{t,x}\overline{V_{n,j}}|\bigr)
 \le C_j\lambda_j^{-2}\varpi_{R_{{\rm mean},j}}(x)^{-1}.
\end{equation}

In view of \eqref{eq:physical-layer-approximate-state-bounds} and \eqref{eq:physical-induction-state},
$|(\rho_j^a)^3-\rho_{j-1}^3|\le C|h_j^a-h_{j-1}|$ holds.
The equation \eqref{eq:physical-vh} and the estimate \eqref{eq:appendix-layer-curvature-profile-derivatives} imply that
$|\p_{t,x}h_{j-1}|\le C_j$.
Differentiating the density in \eqref{eq:physical-layer-approximate-density-residuals} yields
\begin{equation*}
 \p_{t,x}(\rho_j^a-\rho_{j-1})
 =(\rho_j^a)^3\p_{t,x}(h_j^a-h_{j-1})
   +\bigl((\rho_j^a)^3-\rho_{j-1}^3\bigr)\p_{t,x}h_{j-1}.
\end{equation*}
Due to $(V_{1,j})_h=0$, substituting \eqref{eq:appendix-layer-radial-higher-profiles} and
\eqref{eq:appendix-layer-radial-profile-means} into the enthalpy component of \eqref{eq:physical-layer-finite-expansion} gives
\begin{equation}\label{eq:appendix-layer-radial-density-increment}
 \begin{aligned}
 |\p_{t,x}(\rho_j^a-\rho_{j-1})|+|\nabla(h_j^a-h_{j-1})|
 &\le C|\p_{t,x}(h_j^a-h_{j-1})|+C_j|h_j^a-h_{j-1}|\\
 &\le C_j\lambda_j^{-1}\mathbf1_{[0,r_j]}(|x|)
       +C_j\lambda_j^{-2}\varpi_{R_{{\rm mean},j}}(x)^{-1}.
 \end{aligned}
\end{equation}

Differentiate the velocity component of \eqref{eq:physical-layer-finite-expansion}
and use \eqref{eq:appendix-layer-radial-first-profile} through \eqref{eq:appendix-layer-radial-profile-means}.
Then applying also \eqref{eq:appendix-layer-radial-density-increment}
and \eqref{eq:appendix-layer-curvature-mass-residual}, one obtains
\begin{equation}\label{eq:appendix-layer-radial-increment-a}
 \begin{aligned}
 &|\p_{t,x}(v_j^a-v_{j-1},\rho_j^a-\rho_{j-1})|
  +|\nabla(h_j^a-h_{j-1})|+|\mathfrak m_j^a|\\
 &\le C(\ve_1e^{L_j^{1/4}}+C_j\lambda_j^{-1})\mathbf1_{[0,r_j]}(|x|)
   +C_j(\lambda_j^{-2}+\lambda_j^{-N_j})\varpi_{R_{{\rm mean},j}}(x)^{-1}.
 \end{aligned}
\end{equation}
Write
\begin{equation}\label{eq:appendix-layer-radial-envelope}
 \begin{aligned}
 B_j^a(r)=B_{j-1}(r)
 +3C(\ve_1e^{L_j^{1/4}}+C_j\lambda_j^{-1})\mathbf1_{[0,r_j]}(r)
 +3C_j(\lambda_j^{-2}+\lambda_j^{-N_j})
       \left\langle\f r{R_{{\rm mean},j}}\right\rangle^{-5/4}.
 \end{aligned}
\end{equation}
It follows from \eqref{eq:physical-induction-radial-pointwise} and \eqref{eq:appendix-layer-radial-increment-a} that
\begin{equation*}
 \begin{aligned}
 &|\p_{t,x}(v_j^a,\rho_j^a)|
      +|\nabla v_j^a-(\nabla v_j^a)^{\mathsf T}|+|\mathfrak m_j^a|\\
 &\le B_{j-1}(|x|)+3|\p_{t,x}(v_j^a-v_{j-1},\rho_j^a-\rho_{j-1})|
                 +|\mathfrak m_j^a|\le B_j^a(|x|).
 \end{aligned}
\end{equation*}
Note that each term in \eqref{eq:appendix-layer-radial-envelope} is bounded, nonnegative and nonincreasing.

By \eqref{eq:physical-layer-physical-support-radius},
\eqref{eq:physical-induction-weighted-derivatives} and \eqref{eq:physical-induction-seed-derivative-constants},
followed by \eqref{eq:physical-layer-lengths}, one has
\begin{equation}\label{eq:appendix-layer-radial-radius-small}
 \log r_j\le -8L_j^{1/4}
 +C\begin{cases}1+\log L_1,&j=2,\\1+L_j^{7/32},&j\ge3,\end{cases}
 \le -7L_j^{1/4},
\end{equation}
where $L_1$ is taken sufficiently large in the last step.

In \eqref{eq:appendix-layer-radial-envelope}, using
$\|\mathbf1_{[0,r_j]}\|_{L^p(0,\infty)}=r_j^{1/p}$ ($p=1,4$). The change of variables $r=Ru$ gives
\begin{equation}\label{gm-d8}
 \big\|\big\langle\f rR\big\rangle^{-5/4}\big\|_{L^p(0,\infty)}^p
 =R\int_0^\infty(1+u^2)^{-5p/8}\dd u
 \le R\big(1+\f1{5p/4-1}\big)\le5R.
\end{equation}
One can see from \eqref{eq:physical-seed-parameter-choice-scales} and the estimate $\log R_{{\rm mean},j}\ls L_j^{1/4}$ in Section~\ref{subsec:physical-layer-mean-right-inverse} that $1+T_1+R_{{\rm mean},j}\le e^{CL_j^{1/4}}$.
Using \eqref{eq:appendix-layer-radial-envelope}--\eqref{gm-d8} and finally noting that $\ve_1\le1$ and $\ve_1 T_1\le1$, one obtains
\begin{equation}\label{eq:appendix-layer-radial-envelope-norm-increment}
 \begin{aligned}
 &\|B_j^a-B_{j-1}\|_{L^1(0,\infty)}
    +T_1^{3/4}\|B_j^a-B_{j-1}\|_{L^4(0,\infty)}\\
 &\le C(\ve_1e^{L_j^{1/4}}+C_j\lambda_j^{-1})
                   (r_j+T_1^{3/4}r_j^{1/4})
+C_j(\lambda_j^{-2}+\lambda_j^{-N_j})
                  (R_{{\rm mean},j}+T_1^{3/4}R_{{\rm mean},j}^{1/4})\\
 &\le C\ve_1e^{-6L_j^{1/4}}+C\ve_1 T_1^{3/4}e^{-3L_j^{1/4}/4}+C_j\lambda_j^{-1}\\
 &\le Ce^{-3L_j^{1/4}/4}+C_j\lambda_j^{-1}.
 \end{aligned}
\end{equation}
We first increase $L_1$ and then $\underline\lambda_j(N_j,b_j)$
so that each of the two terms in the last line of \eqref{eq:appendix-layer-radial-envelope-norm-increment} is at most $n_*/16$.
The estimate \eqref{eq:physical-induction-radial-smallness} and the bound $T_j\le T_1$ yield
\begin{equation*}
 \|B_j^a\|_{L^1(0,\infty)}+T_j^{3/4}\|B_j^a\|_{L^4(0,\infty)}
 \le\f{n_*}2+\f{n_*}8=\f58 n_*,
\end{equation*}
which is \eqref{eq:physical-layer-approximate-radial}.
\end{proof}

\subsection{Proof of Lemma~\ref{lem:physical-layer-approximate-flow}}\label{subsec:appendix-proof-physical-layer-approximate-flow}

\begin{proof}
In Lemma~\ref{lem:app2-lifted-flow}, take $\lambda=\lambda_j$, $N=N_j$
and $k$ equal to $\nabla\phi_j(0,0)$, and write
\begin{equation}\label{eq:appendix-layer-lifted-profiles}
 \tilde u_n(t,y,\theta)=(\nabla_yX_{j-1}(t,y))^{-1}
       u_{n,j}(t,X_{j-1}(t,y),\theta),\quad
 \widetilde u=\sum_{n=1}^{N_j}\lambda_j^{-n}\tilde u_n.
\end{equation}
It follows from \eqref{eq:physical-layer-phase-initial} and \eqref{eq:physical-layer-phase-transport} that
$|\nabla\phi_j(0,0)|=1$ and $\phi_j(t,X_{j-1}(t,y))=\nabla\phi_j(0,0)\cdot y$.
Combining \eqref{eq:physical-layer-phase-gradient-flow} and
\eqref{eq:physical-layer-amplitude-equation-orthogonality} gives
\begin{equation}\label{eq:appendix-layer-lifted-transversality}
 \begin{gathered}
 \nabla\phi_j(0,0)\cdot \tilde u_1(t,y,\theta)
 =\bigl[\nabla\phi_j\cdot\vec a_j\bigr](t,X_{j-1}(t,y))f_{\nu_j}(\theta)=0,\\
 \lambda_j \nabla\phi_j(0,0)\cdot\widetilde u=\sum_{n=2}^{N_j}\lambda_j^{1-n}\nabla\phi_j(0,0)\cdot \tilde u_n .
 \end{gathered}
\end{equation}

In \eqref{eq:physical-induction-weighted-derivatives}, take $i=j-1$, $r=0$ and $0\le m\le2$.
By \eqref{eq:physical-induction-seed-derivative-constants} and \eqref{eq:physical-layer-lengths}, one obtains
\begin{equation}\label{eq:appendix-layer-flow-old-derivatives}
 \sum_{\ell=0}^2\big(
   \|\nabla_y^{\ell+1}X_{j-1}\|_{L^\infty_{t,y}}
   +\|\nabla_y^\ell((\nabla_yX_{j-1})^{-1})\|_{L^\infty_{t,y}}
 \big)\le C_j,\quad \log C_j\le C L_j^{1/4}.
\end{equation}
In what follows, $C_j$ may be increased subject to $\log C_j\le C_{b_j,N_j}L_j^{1/4}$ and is independent of $\lambda_j$.
Differentiating \eqref{eq:appendix-layer-lifted-profiles} and using
\eqref{eq:appendix-layer-flow-old-derivatives} and \eqref{eq:appendix-layer-curvature-profile-derivatives} yield
\begin{equation}\label{eq:appendix-layer-lifted-profile-derivatives}
 \begin{aligned}
 \sum_{\ell=0}^2\|\nabla_{y,\theta}^\ell \tilde u_n\|_{L^\infty_{t,y,\theta}}
 &\ls \big(\sum_{\ell=0}^2
      \|\nabla_y^\ell((\nabla_yX_{j-1})^{-1})\|_{L^\infty_{t,y}}\big)
 \bigl(1+\|\nabla_yX_{j-1}\|_{L^\infty_{t,y}}^2
         +\|\nabla_y^2X_{j-1}\|_{L^\infty_{t,y}}\bigr)\\
 &\qquad\times\sum_{\ell=0}^2\|\nabla_{x,\theta}^\ell u_{n,j}\|_{L^\infty_{t,x,\theta}}
 \le C_j.
 \end{aligned}
\end{equation}
In view of \eqref{eq:physical-layer-time-nesting} and \eqref{eq:physical-seed-parameter-choice-scales},
$T_j\le T_1\le L_1^C$ holds.
Substituting \eqref{eq:appendix-layer-lifted-profile-derivatives} into \eqref{eq:appendix-layer-lifted-profiles} and
\eqref{eq:appendix-layer-lifted-transversality} and absorbing $T_j$ into the last constant $C_j$, one obtains
\begin{equation}\label{eq:appendix-layer-lifted-velocity}
 \begin{aligned}
 &\sum_{\ell=0}^2\int_0^{T_j}
 \|\nabla_{y,\theta}^\ell(\widetilde u,\lambda_j \nabla\phi_j(0,0)\cdot\widetilde u)(t)\|
      _{L^\infty(\R^3\times\T)}\dd t
\\
 &\le C_j T_j\big(\sum_{n=1}^{N_j}\lambda_j^{-n}+\sum_{n=2}^{N_j}\lambda_j^{1-n}\big)
 \le C_j\lambda_j^{-1}.
 \end{aligned}
\end{equation}

Retain $u(t,y)=\widetilde u(t,y,\lambda_j \nabla\phi_j(0,0)\cdot y)$ and the flow maps $Y,\widetilde Y$ from Lemma~\ref{lem:app2-lifted-flow}.
Differentiating $X_{j-1}(t,Y(t,0,y))$ and substituting $\phi_j(t,X_{j-1}(t,y))=\nabla\phi_j(0,0)\cdot y$ and
\eqref{eq:appendix-layer-lifted-profiles} into \eqref{eq:physical-layer-finite-expansion}, one finds
\begin{equation*}
 \begin{aligned}
 \f{\dd}{\dd t}X_{j-1}(t,Y(t,0,y))
 &=\bigl[\p_t X_{j-1}+(\nabla_yX_{j-1})u\bigr](t,Y(t,0,y))\\
 &=v_j^a\bigl(t,X_{j-1}(t,Y(t,0,y))\bigr).
 \end{aligned}
\end{equation*}
The initial condition $X_{j-1}(0,Y(0,0,y))=y$ and uniqueness of the solution to the flow equation imply that
\begin{equation}\label{eq:appendix-layer-approximate-flow-composition}
 X_j^a(t,y)=X_{j-1}(t,Y(t,0,y)).
\end{equation}

Increase $\underline\lambda_j(N_j,b_j)$ so that the upper bound in \eqref{eq:appendix-layer-lifted-velocity} satisfies
$C_j\lambda_j^{-1}\le1$.
Taking $(t,0)$ and $(0,t)$ in \eqref{eq:app2-lifted-flow-gradient} in turn, one obtains
\begin{equation}\label{eq:appendix-layer-flow-label-first-derivatives}
 \norm{\nabla_yY(t,0)}_{L^\infty_y}+\norm{\nabla_yY(0,t)}_{L^\infty_y}
 \le 2\bigl(1+(1+\lambda_j)(e^{C_j/\lambda_j}-1)\bigr)\le C_j,
\end{equation}
where the last step uses $e^u-1\le eu$ for $0\le u\le1$.
Differentiating \eqref{eq:appendix-layer-approximate-flow-composition} and the identity $Y(t,0)^{-1}=Y(0,t)$,
using also \eqref{eq:appendix-layer-flow-old-derivatives} and \eqref{eq:appendix-layer-flow-label-first-derivatives} yields
\begin{equation*}
 \begin{aligned}
 \norm{\nabla_yX_j^a(t)}_{L^\infty_y}+\norm{(\nabla_yX_j^a(t))^{-1}}_{L^\infty_y}
 &\le C_j\bigl(\norm{\nabla_yY(t,0)}_{L^\infty_y}+\norm{\nabla_yY(0,t)}_{L^\infty_y}\bigr)
 \le C_j .
 \end{aligned}
\end{equation*}
Taking the supremum over $t$ gives \eqref{eq:physical-layer-approximate-flow-bounds}.

By \eqref{eq:appendix-layer-lifted-velocity}, arguing as in \eqref{eq:appendix-seed-flow-lifted-second-derivative}, one has
\begin{equation}\label{eq:appendix-layer-lifted-flow-second-derivative}
 \begin{aligned}
 &\|\nabla_{y,\theta}^2\widetilde Y(t,0)\|_{L^\infty_{y,\theta}}
\\
 &\le e^{C_j/\lambda_j}
   \int_0^t\norm{\nabla_{y,\theta}^2(\widetilde u,\lambda_j \nabla\phi_j(0,0)\cdot\widetilde u)(\tau)}
   _{L^\infty_{y,\theta}}
   \|\nabla_{y,\theta}\widetilde Y(\tau,0)\|_{L^\infty_{y,\theta}}^2\dd\tau
 \le C_j\lambda_j^{-1},
 \end{aligned}
\end{equation}
where $\|\nabla_{y,\theta}\widetilde Y(\tau,0)\|_{L^\infty_{y,\theta}}\le e^{C_j/\lambda_j}$ is used.
Differentiating \eqref{eq:appendix-layer-approximate-flow-composition} twice
and substituting \eqref{eq:app2-lifted-flow-restriction} into the term containing $\nabla_y^2Y$.
It then follows from \eqref{eq:appendix-layer-flow-old-derivatives}, \eqref{eq:appendix-layer-flow-label-first-derivatives}
and \eqref{eq:appendix-layer-lifted-flow-second-derivative} that
\begin{equation}\label{eq:appendix-outer-approximate-second-flow}
 \begin{aligned}
 \norm{\nabla_y^2X_j^a(t)}_{L^\infty_y}
 &\le \norm{\nabla_y^2X_{j-1}(t)}_{L^\infty_y}\norm{\nabla_yY(t,0)}_{L^\infty_y}^2\\
 &\quad+\norm{\nabla_yX_{j-1}(t)}_{L^\infty_y}(1+\lambda_j)^2
             \|\nabla_{y,\theta}^2\widetilde Y(t,0)\|_{L^\infty_{y,\theta}}\\
 &\le C_j\bigl(1+(1+\lambda_j)^2\lambda_j^{-1}\bigr)\le C_j\lambda_j.
 \end{aligned}
\end{equation}
Differentiating the inverse matrix as in \eqref{eq:appendix-seed-flow-inverse-derivative}
and applying \eqref{eq:physical-layer-approximate-flow-bounds} and \eqref{eq:appendix-outer-approximate-second-flow} yield
\begin{equation*}
 \norm{\nabla_y((\nabla_yX_j^a)^{-1})}_{L^\infty_{t,y}}
 \le \norm{(\nabla_yX_j^a)^{-1}}_{L^\infty_{t,y}}^2
 \norm{\nabla_y^2X_j^a}_{L^\infty_{t,y}}\le C_j\lambda_j.
\end{equation*}
\end{proof}

\subsection{Proof of Lemma~\ref{lem:physical-layer-weight-radius} and properties needed in Section~\ref{subsec:physical-layer-right-inverse}}\label{subsec:appendix-proof-physical-layer-weight-radius}

\begin{proof}
Choosing a sufficiently large uniform constant $C\ge1$ and setting
\begin{equation}\label{eq:appendix-layer-unweighted-inverse-constant}
 \varkappa_j=C(1+\sqrt{T_j})\bigl(1+T_j(1+\ve_1e^{L_j^{1/4}})\bigr)^3.
\end{equation}
Taking the radius of the spatial weight to be
\begin{equation}\label{eq:appendix-layer-weight-radius-choice}
 \begin{aligned}
 R_j=\max\big\{&1,T_j,R_{j-1},R_{{\rm mean},j},\
  2C\varkappa_j\sqrt{T_j},\
  CT_j\bigl(1+T_j(1+\ve_1e^{L_j^{1/4}})\bigr)\big\}.
 \end{aligned}
\end{equation}
It follows from \eqref{eq:physical-layer-time-nesting} and \eqref{eq:physical-seed-parameter-choice-scales} that
$T_j\le T_1\le L_1^C$. By \eqref{eq:physical-induction-radii} and $L_j\ge L_1$,
$\log R_{j-1}\ls L_j^{1/4}$ holds.
Section~\ref{subsec:physical-layer-mean-right-inverse} gives
$\log R_{{\rm mean},j}\ls L_j^{1/4}$. Substitution into \eqref{eq:appendix-layer-unweighted-inverse-constant}
and \eqref{eq:appendix-layer-weight-radius-choice} yields
\begin{equation*}
 \log R_j\le\max\bigl\{\log R_{j-1},\log R_{{\rm mean},j},
       C(1+\log(1+T_1)+L_j^{1/4})\bigr\}\ls L_j^{1/4},
\end{equation*}
which is \eqref{eq:physical-layer-radii}.

Taking the parameters in \eqref{eq:physical-layer-newton-spaces},
supposing that $z\in\mathcal E_{\mathfrak a}^0$ satisfies \eqref{eq:physical-layer-Newton-neighborhood},
and setting $(v,h)=(v_j^a,h_j^a)+z$.
Applying \eqref{eq:app2-scaled-embedding} to $\p_t^r z$ with $b=b_j+6-r$
and then using \eqref{eq:seed-correction-scale-norms-solution}, one obtains
\begin{equation}\label{eq:appendix-layer-weight-neighborhood-embedding}
 \max_{r+|\alpha|\le2}\norm{\varpi_{R_j}\p_t^r\nabla_x^\alpha z}_{L^\infty_{t,x}}
 \le C_{b_j}\lambda_j^{7/2}\norm z_{E_{b_j+6}}.
\end{equation}
In view of \eqref{eq:physical-layer-Newton-neighborhood} and
\eqref{eq:physical-layer-approximate-state-bounds}, taking $\gamma_{b_j}$ sufficiently large gives
\begin{equation}\label{eq:appendix-layer-weight-neighborhood-state}
 \f13\le1-2h\le3,\quad |v|\le\f23\sqrt{1-2h}.
\end{equation}
One sees from \eqref{eq:physical-layer-approximate-state-parity} and $z\in\mathcal E_{\mathfrak a}^0$ that
$v$ is odd and $h$ is even.

Using \eqref{eq:physical-vh}, \eqref{eq:physical-layer-phase-transport} and
\eqref{eq:appendix-layer-curvature-profile-derivatives}, one finds upon differentiating
\eqref{eq:physical-layer-finite-expansion} that
\begin{equation}\label{eq:appendix-layer-weight-approximate-derivatives}
 \begin{aligned}
 \norm{(v_j^a,h_j^a)}_{L^\infty_{t,x}}
  +\norm{\p_{t,x}(v_j^a,h_j^a)}_{L^\infty_{t,x}}
  +\norm{\nabla_x^2(v_j^a,h_j^a)}_{L^\infty_{t,x}}
 \le C_j\big(1+\sum_{n=1}^{N_j}\lambda_j^{2-n}\big)
         \le C_j\lambda_j.
 \end{aligned}
\end{equation}
Take the same constant $C_j$ in \eqref{eq:appendix-layer-weight-approximate-derivatives} and \eqref{eq:appendix-layer-radial-increment-a},
one still has $\log C_j\le C_{b_j,N_j}L_j^{1/4}$.
Increase $\underline{\lambda}_j(N_j,b_j)$ so that $C_j\le\lambda_j$ and $\log\lambda_j\ge L_j^{1/4}$.

Retain $\rho,\mathbf\Omega,\mathfrak m,\widetilde{\mathbf H}$ from \eqref{eq:seed-linear-background}
and write $\mathbf\Omega_j^a=\mathbf\Omega|_{z=0}$ and $\widetilde{\mathbf H}^a=\widetilde{\mathbf H}|_{z=0}$.
Arguing as in the calculation from \eqref{eq:appendix-seed-contraction-coefficient-differences} to
\eqref{eq:appendix-seed-contraction-Hessian-increment}, and using
\eqref{eq:appendix-layer-weight-neighborhood-embedding}, \eqref{eq:appendix-layer-weight-neighborhood-state}
and \eqref{eq:appendix-layer-weight-approximate-derivatives}, one obtains
\begin{equation}\label{eq:appendix-layer-weight-background-increments}
 \begin{aligned}
 &|\p_{t,x}((v,\rho)-(v_j^a,\rho_j^a))|+|\mathbf\Omega-\mathbf\Omega_j^a|
       +|\mathfrak m-\mathfrak m_j^a|+|\widetilde{\mathbf H}-\widetilde{\mathbf H}^a|\\
 &\le e^{C_{b_j}G_j}\norm z_{E_{b_j+6}}\varpi_{R_j}(x)^{-1}
 \le e^{-(\gamma_{b_j}-C_{b_j})G_j}\varpi_{R_j}(x)^{-1},
 \end{aligned}
\end{equation}
where $C_{b_j}$ can be taken independent of $N_j$ since the upper bound in \eqref{eq:appendix-layer-weight-approximate-derivatives}
is already controlled by $\lambda_j^2$.

In view of \eqref{eq:physical-layer-approximate-radial} and \eqref{eq:appendix-layer-weight-background-increments},
we take the radial envelope
\begin{equation*}
 B(r)=B_j^a(r)+e^{-(\gamma_{b_j}-C_{b_j})G_j}\left\langle\f r{R_j}\right\rangle^{-5/4}.
\end{equation*}
As in \eqref{gm-d8},
for $p=1,4$ one has $\norm{\langle r/R_j\rangle^{-5/4}}_{L^p(0,\infty)}\le(5R_j)^{1/p}$,
then it follows from \eqref{eq:physical-layer-radii} and \eqref{eq:appendix-layer-weight-background-increments} that
\begin{equation}\label{eq:appendix-layer-weight-neighborhood-margins}
 \begin{aligned}
 &\norm{B-B_j^a}_{L^1(0,\infty)}
    +T_j^{3/4}\norm{B-B_j^a}_{L^4(0,\infty)}
    +\norm{\mathfrak m-\mathfrak m_j^a}_{L^1_tL^\infty_x}
    +T_j^2\|\widetilde{\mathbf H}-\widetilde{\mathbf H}^a\|_{L^\infty_{t,x}}\\
 &\le
 C\bigl(R_j+T_j^{3/4}R_j^{1/4}+T_j+T_j^2\bigr)e^{-(\gamma_{b_j}-C_{b_j})G_j}\\
 &\le e^{-(\gamma_{b_j}-C_{b_j})G_j}\le\min\{n_*/8,1/16\},
 \end{aligned}
\end{equation}
where $C_{b_j}$ is increased and then $\gamma_{b_j}$ is taken sufficiently large.
Combining \eqref{eq:physical-layer-approximate-radial} and \eqref{eq:appendix-layer-weight-background-increments} yields
\begin{equation}\label{eq:appendix-layer-weight-neighborhood-radial}
 |\p_{t,x}(v,\rho)|+|\mathbf\Omega|+|\mathfrak m|\le B(|x|),\quad
 \norm B_{L^1(0,\infty)}+T_j^{3/4}\norm B_{L^4(0,\infty)}\le n_* .
\end{equation}
Set $K_{\rm eff}=K_j^a+\|\widetilde{\mathbf H}-\widetilde{\mathbf H}^a\|_{L^\infty_{t,x}}$.
By \eqref{eq:physical-layer-approximate-effective-curvature} and
\eqref{eq:appendix-layer-weight-neighborhood-margins}, one obtains
\begin{equation}\label{eq:appendix-layer-weight-neighborhood-curvature}
 \begin{gathered}
 \operatorname{sym}\widetilde{\mathbf H}\le K_{\rm eff}\mathbf I_3,\quad
 \norm{\mathfrak m}_{L^1_tL^\infty_x}\le\f18,\\
 T_j^2K_{\rm eff}e^{\norm{\mathfrak m}_{L^1_tL^\infty_x}}
 \le\f{\pi^2}4 e^{1/16}+\f1{16}e^{1/8}<\f{\pi^2}2 .
 \end{gathered}
\end{equation}
Using \eqref{eq:appendix-layer-weight-neighborhood-curvature} and \eqref{eq:appendix-flow-poincare}
and arguing as in the proof of \eqref{eq:appendix-seed-contraction-displacement-energy} give
\begin{equation}\label{eq:appendix-layer-weight-displacement-energy}
 \norm{\xi}_{\mathscr H_\rho}\ls T_j\norm{\xi}_{\cV},\quad
 a_\rho(\xi,\xi)\ge\f12\norm{\xi}_{\cV}^2.
\end{equation}

Substituting \eqref{eq:appendix-layer-radial-increment-a} and \eqref{eq:appendix-layer-weight-background-increments}
into $\nabla v=\nabla v_{j-1}+\nabla(v_j^a-v_{j-1})+\nabla z_v$ and
$\mathfrak m=\mathfrak m_j^a+(\mathfrak m-\mathfrak m_j^a)$.
Applying also \eqref{eq:physical-induction-low-derivatives} and \eqref{eq:physical-layer-lengths}, one obtains
\begin{equation}\label{eq:appendix-layer-weight-uniform-coefficients}
 \begin{aligned}
 \norm{\nabla v}_{L^\infty_{t,x}}+\norm{\mathfrak m}_{L^\infty_{t,x}}
 &\ls \ve_1e^{L_j^{1/4}}+C_j(\lambda_j^{-1}+\lambda_j^{-2}+\lambda_j^{-N_j})
          +e^{-(\gamma_{b_j}-C_{b_j})G_j}\\
 &\ls 1+\ve_1e^{L_j^{1/4}} .
 \end{aligned}
\end{equation}
In view of \eqref{eq:appendix-layer-weight-neighborhood-state}, \eqref{eq:appendix-layer-weight-neighborhood-radial}
and \eqref{eq:appendix-layer-weight-displacement-energy},
the argument in the proof of \eqref{eq:seed-displacement-contraction} shows that the contraction constant for the displacement iteration is at most $\f12$.
\begin{subequations}
Proceeding as in the proof of \eqref{eq:appendix-linear-first-acoustic} through \eqref{eq:appendix-linear-zero-trace}
and estimating the coefficients by \eqref{eq:appendix-layer-weight-uniform-coefficients} yield
\begin{equation}\label{eq:appendix-layer-unweighted-inverse-bound}
 \begin{aligned}
 \|\cG^\rho_{(v,h)}(f_v,f_\rho) \|_{C_tL_x^2}
 &\le C\sqrt{T_j}\bigl(1+T_j\norm{(\nabla v,\mathfrak m)}_{L^\infty_{t,x}}\bigr)^2
       \norm{(f_v,f_\rho)}_{L^2_{t,x}}\\
 &\le \varkappa_j\norm{(f_v,f_\rho)}_{L^2_{t,x}} .
 \end{aligned}
\end{equation}
By \eqref{eq:appendix-layer-unweighted-inverse-bound} and
\eqref{eq:appendix-layer-weight-radius-choice}, as in the derivation of \eqref{gaomu-1},
the contraction constant for the weighted iteration is at most
\begin{equation}\label{eq:appendix-layer-weighted-contraction}
 \f{C\varkappa_j\sqrt{T_j}}{R_j}\le\f12 .
\end{equation}
Substituting \eqref{eq:appendix-layer-weight-neighborhood-state}, \eqref{eq:appendix-layer-weight-uniform-coefficients}
and \eqref{eq:appendix-layer-weight-radius-choice} into \eqref{eq:appendix-weighted-displacement-small}
and then applying \eqref{eq:appendix-layer-weight-displacement-energy} give
\begin{equation}\label{eq:appendix-layer-newton-weighted-coercivity}
\begin{gathered}
|\langle(v\cdot\nabla\log\varpi_{R_j})u,\xi\rangle_\rho|
\le \f{CT_j}{R_j}\bigl(1+T_j(1+\ve_1e^{L_j^{1/4}})\bigr)\norm{\xi}_{\cV}^2
\le\f14\norm{\xi}_{\cV}^2,\\
a_\rho(\xi,\xi)+\langle(v\cdot\nabla\log\varpi_{R_j})u,\xi\rangle_\rho\ge\f14\norm{\xi}_{\cV}^2.
\end{gathered}
\end{equation}
\end{subequations}
\end{proof}

\subsection{Proof of Lemma~\ref{lem:physical-layer-approximate-Newton-data}}\label{subsec:appendix-proof-physical-layer-approximate-Newton-data}

\begin{proof}
Fix $N=N_j$ and $b=b_j$. Unless otherwise specified, the time norms below are taken over $[0,T_j]$.
The constant $C_{b,N}$ may be increased and is independent of $j,L_1$ and $\lambda_j$. In addition, take \(\mathbf M_2^\perp=(e_1,e_2)\) and define \(\mathbf M_2(t,y)=\nabla_yX_1(t,y)\mathbf M_2^\perp\).

\medskip
\noindent\textbf{(1) Derivative estimates for the preceding solution, the flow map and the phase.}
Taking $i=j-1$ in \eqref{eq:physical-induction-weighted-derivatives}.
By \eqref{eq:physical-induction-seed-derivative-constants} and \eqref{eq:physical-layer-lengths},
using $\log L_1\ls L_2^{1/4}$ and $L_{j-1}^{7/16}=L_j^{7/32}$ ($j\ge3$), one obtains
\begin{equation}\label{eq:appendix-outer-old-state-base-jets}
 \|\varpi_{R_{j-1}}\nabla^m\p_t^\ell f \|_{L^\infty_t(L^2_x\cap L^\infty_x)}
 \le (m!)^2 e^{C L_j^{1/4}(1+m+m^{16})},
 \quad f=v_{j-1},h_{j-1},\quad m\ge0,\quad 0\le\ell\le2.
\end{equation}
In \eqref{eq:physical-induction-weighted-derivatives}, take $r=0$ and
$f=X_{j-1}-\mathrm{id},X_{j-1}^{-1}-\mathrm{id}$.
Using $\varpi_{R_{j-1}}\ge1$ and including the contribution of $\nabla\mathrm{id}=\mathbf I_3$ when $m=1$, one obtains similarly
\begin{equation}\label{eq:appendix-outer-old-flow-base-jets}
 \max\bigl\{\norm{\nabla_y^m X_{j-1}}_{L^\infty_{t,y}},
             \|\nabla_x^m X_{j-1}^{-1}\|_{L^\infty_{t,x}}\bigr\}
 \le (m!)^2 e^{C L_j^{1/4}(1+m+m^{16})},\quad m\ge1.
\end{equation}

It follows from \eqref{eq:physical-vh}, \eqref{eq:physical-flow} and
$X_{j-1}^{-1}(t,X_{j-1}(t,y))=y$ that for $1\le\ell\le N+3$,
\begin{equation*}
 \begin{gathered}
 \p_t^\ell v_{j-1}=-\p_t^{\ell-1}(v_{j-1}\cdot\nabla v_{j-1}+\nabla h_{j-1}),\\
 \p_t^\ell h_{j-1}=-\p_t^{\ell-1}\big(v_{j-1}\cdot\nabla h_{j-1}
                 +(1-2h_{j-1})\Div v_{j-1}\big),\\
 \p_t^\ell X_{j-1}=\p_t^{\ell-1}(v_{j-1}\circ X_{j-1}),\quad
 \p_t^\ell X_{j-1}^{-1}=-\p_t^{\ell-1}\big((\nabla_x X_{j-1}^{-1})v_{j-1}\big).
 \end{gathered}
\end{equation*}
In view of \eqref{eq:appendix-outer-old-state-base-jets} and \eqref{eq:appendix-outer-old-flow-base-jets},
applying induction on $\ell$ and using \eqref{eq:app2-allorder-algebra}, \eqref{eq:app2-allorder-weighted-product} and \eqref{eq:app2-derivative-shift} yield
\begin{equation}\label{eq:appendix-outer-jet-majorant}
 \begin{gathered}
 \max_{f=v_{j-1},h_{j-1}}\sup_{0\le t\le T_j}
 \|\varpi_{R_{j-1}}\nabla^m\p_t^\ell f(t)\|_{L^2_x\cap L^\infty_x}
 \le (m!)^2 e^{C_{b,N}L_j^{1/4}(1+m+m^{16})},\\
 \max_{X=X_{j-1},\,X_{j-1}^{-1}}\sup_{0\le t\le T_j}
 \|\nabla^m\p_t^\ell X(t)\|_{L^\infty(\R^3)}
 \le (m!)^2 e^{C_{b,N}L_j^{1/4}(1+m+m^{16})},\quad m+\ell\ge1,
 \end{gathered}
\end{equation}
where $0\le\ell\le N+3$.

By \eqref{eq:physical-layer-phase-initial} and \eqref{eq:physical-layer-phase-transport},
$\phi_j(t,x)=\nabla\phi_j(0,0)\cdot X_{j-1}^{-1}(t,x)$ and $|\nabla\phi_j(0,0)|=1$.
Combining \eqref{eq:physical-layer-phase-gradient-flow} and \eqref{gm-3} gives
\begin{equation*}
 \begin{gathered}
 |\nabla\phi_j(t,X_{j-1}(t,y))|
 \ge \f1{|\nabla_yX_{j-1}(t,y)|_{\mathrm{op}}},\quad
 |\mathbf M_j(t,y)z|
 \ge \f{|z|}{|(\nabla_yX_{j-1}(t,y))^{-1}|_{\mathrm{op}}},\\
 \det(\mathbf M_j^{\mathsf T}\mathbf M_j)
 \ge |(\nabla_yX_{j-1})^{-1}|_{\mathrm{op}}^{-4}.
 \end{gathered}
\end{equation*}
Define
\begin{equation*}
 \mathbf M_j^\dagger=(\mathbf M_j^{\mathsf T}\mathbf M_j)^{-1}\mathbf M_j^{\mathsf T},
 \quad \mathbf C_j=-2\mathbf M_j^\dagger\p_t\mathbf M_j.
\end{equation*}
It can be deduced from \eqref{eq:physical-induction-state} that $1-2h_{j-1}\ge1/4$.
When estimating reciprocals by \eqref{eq:app2-allorder-composition}, one can use
$\ds|(\f{\dd}{\dd s})^k s^{-1}|=k!s^{-k-1}$ and the positive lower bound on the denominator in the related terms.

In what follows, let $F(t,x)$ stand in turn for $\phi_j(t,x)$ or any of the variable coefficients of the following operators.
Expanding $D_{j-1}=\p_t+v_{j-1}\cdot\nabla$ in \eqref{eq:physical-layer-linearization}.
The nonconstant coefficients are
\begin{equation*}
 F=v_{j-1},\quad \nabla v_{j-1},\quad \nabla h_{j-1},\quad 1-2h_{j-1},\quad -2\Div v_{j-1}.
\end{equation*}
Replacing $\phi_1$ by $\phi_j$ in \eqref{eq:physical-fast-bilinear} gives the coefficients $F=\nabla\phi_j,-2\nabla\phi_j$ of $\cB_{\nabla\phi_j}$.
In \eqref{eq:physical-linear-operators} and \eqref{eq:physical-acoustic-inverse}, replace $\phi_1,h_0$ by $\phi_j,h_{j-1}$, respectively.
The matrix representing the action of $\Pi_j$ on the velocity component is
\begin{equation*}
 F=\mathbf I_3-|\nabla\phi_j|^{-2}(\nabla\phi_j\otimes\nabla\phi_j).
\end{equation*}
In $\cA_j^{-1}(\mathbf I_4-\Pi_j)$, one has
\begin{equation*}
 F=(1-2h_{j-1})^{-1}|\nabla\phi_j|^{-2}\nabla\phi_j,\quad
 |\nabla\phi_j|^{-2}(\nabla\phi_j)^{\mathsf T}.
\end{equation*}

One can use \eqref{eq:appendix-outer-jet-majorant} and $\varpi_{R_{j-1}}\ge1$ to estimate the coefficients of $\cL_{j-1}$,
and use the derivative bounds of order $m+1$ on the underlying fields to estimate $\nabla v_{j-1}$, $\nabla h_{j-1}$ and $\Div v_{j-1}$.
The identity $\phi_j(t,x)=\nabla\phi_j(0,0)\cdot X_{j-1}^{-1}(t,x)$ and the normalization $|\nabla\phi_j(0,0)|=1$ imply that
\begin{equation*}
 \|\p_t^\ell\nabla_x^m\nabla\phi_j\|_{L^\infty_{t,x}}
 \le \|\p_t^\ell\nabla_x^{m+1}X_{j-1}^{-1}\|_{L^\infty_{t,x}}.
\end{equation*}
Bounding the right-hand side by \eqref{eq:appendix-outer-jet-majorant} gives the coefficient estimates for $\cB_{\nabla\phi_j}$.
For $|\nabla\phi_j|^2$, we first expand $\p_t^\ell$ by the Leibniz formula and then use \eqref{eq:app2-allorder-product} to obtain a bound.
In \eqref{eq:app2-allorder-composition}, apply $s\mapsto s^{-1}$ with $s=|\nabla\phi_j|^2$ and $s=1-2h_{j-1}$ in turn,
and then use \eqref{eq:app2-allorder-product} to estimate the products in $\Pi_j$ and $\cA_j^{-1}(\mathbf I_4-\Pi_j)$.

For $F(t,y)$, also take $F=\mathbf M_j,\p_t\mathbf M_j,\mathbf H_{j-1},\mathbf M_j^\dagger,\mathbf C_j$.
In view of \eqref{gm-3} and \eqref{eq:appendix-outer-jet-majorant},
we treat $\mathbf M_j$ and $\p_t\mathbf M_j$ by estimating $\p_t^\ell\nabla_y^{m+1}X_{j-1}$ and $\p_t^{\ell+1}\nabla_y^{m+1}X_{j-1}$, respectively.
For $\mathbf H_{j-1}=(\nabla^2h_{j-1})\circ X_{j-1}$, use the chain rule and \eqref{eq:app2-allorder-composition}.
For $\mathbf M_j^\dagger$, use the adjugate formula for $\mathbf M_j^{\mathsf T}\mathbf M_j$
and take $s=\det(\mathbf M_j^{\mathsf T}\mathbf M_j)$ in \eqref{eq:app2-allorder-composition} to estimate $s^{-1}$.
Then use \eqref{eq:app2-allorder-product} to estimate $\mathbf C_j=-2\mathbf M_j^\dagger\p_t\mathbf M_j$
and \eqref{eq:app2-derivative-shift} to absorb the additional orders of differentiation. For each of the listed choices of $F$,
it holds that
\begin{equation}\label{eq:appendix-outer-coefficient-derivatives}
 \|\p_t^\ell\nabla_x^m F\|_{L^\infty_{t,x}}
 \le (m!)^2 e^{C_{b,N}L_j^{1/4}(1+m+m^{16})},\quad 0\le\ell\le N+2.
\end{equation}
For $F(t,y)$, replace $\nabla_x$ and $L^\infty_{t,x}$ by $\nabla_y$ and $L^\infty_{t,y}$, respectively.
When $F=\phi_j$, require $m+\ell\ge1$.

\medskip
\noindent\textbf{(2) Estimates for $\vec{\mathrm a}_j$ and $k_{n,j}$ along the flow.}
In view of \eqref{eq:physical-layer-amplitude} and \eqref{eq:physical-layer-profile-support},
take $|y|\le\nu_j/2$ in what follows. When $j\ge3$, set $g_j=1$ on $[0,t_{j-1}]$.
It follows from \eqref{eq:physical-layer-amplitude-propagator}, \eqref{eq:physical-layer-amplitude-constant}
and $g_j(t_{j-1})=1$ that
\begin{equation}\label{eq:appendix-outer-amplitude-factor}
 A_jg_j(t)\le e^{CL_j^{1/4}},\quad 0\le t\le T_j.
\end{equation}

Take $(\vec g,f)=(\vec{\mathrm a}_j,0)$ and $(k_{n,j}\circ X_{j-1},f_{n,j})$ in turn, where by \eqref{gm-5},
\begin{equation}\label{eq:appendix-outer-coordinate-source}
 f_{n,j}(t,y,\theta)
 =-\bigl[\Pi_j(H_{n,j}-\overline{H_{n,j}})\bigr]_v
     (t,X_{j-1}(t,y),\theta).
\end{equation}
When $j\ge3$, on $[0,t_{j-1}]$ take $\xi_j$ from \eqref{eq:physical-layer-history-action}
and $\xi_{n,j}$ from \eqref{gm-6}, respectively. Both vanish at $t=0$ and have values $\xi_j^*$ and $0$ at $t=t_{j-1}$, respectively.
On $[t_{j-1},T_j]$, continue each solution from its respective endpoint value by solving $\p_t\xi=\mathbf M_j^\dagger \vec g$.
When $j=2$, take $\xi(0)=0$, with $\p_t\xi(0)$ equal to $(\mathbf M_2^\perp)^{\mathsf T}q_1^{\rm fr}(0)$ and $0$, respectively.

On $[0,t_{j-1}]$, use \eqref{eq:physical-layer-history-amplitude}, \eqref{eq:physical-layer-transverse-endpoints-velocity}
and \eqref{eq:appendix-layer-history-forced-coordinates}.
On $[t_{j-1},T_j]$, by \eqref{gm-1} and $K_{n,j}=\Pi_j K_{n,j}$, both choices of $\vec g$ are orthogonal to $(\nabla\phi_j)\circ X_{j-1}$.
Applying \eqref{eq:physical-layer-phase-gradient-flow} and \eqref{gm-3} as well gives $\vec g=\mathbf M_j\mathbf M_j^\dagger \vec g$.
One can see from \eqref{gm-3} and \eqref{eq:physical-flow} that
$\p_t\mathbf M_j=((\nabla v_{j-1})\circ X_{j-1})\mathbf M_j$.
Using $\mathbf M_j^\dagger((\nabla\phi_j)\circ X_{j-1})=0$, one deduces from \eqref{eq:physical-ray-system} or \eqref{gm-5} that
\begin{equation}\label{eq:appendix-outer-coordinate-equation}
 \begin{aligned}
 \vec g&=\mathbf M_j\p_t\xi,\\
 \p_t^2\xi
 &=\mathbf M_j^\dagger\big(\p_t \vec g-(\p_t\mathbf M_j)\p_t\xi\big)
 =\mathbf C_j\p_t\xi+\mathbf M_j^\dagger f .
 \end{aligned}
\end{equation}
On $[0,t_{j-1}]$, the argument determining the initial derivative after \eqref{eq:physical-layer-history-euler-lagrange}
shows that $\xi_j$ is smooth in $y$. For $\xi_{n,j}$, we subtract the particular solution with $\xi(0)=\p_t\xi(0)=0$. The same argument gives smoothness in $(y,\theta)$.
The values of $\p_t\xi$ from the two sides agree at $t_{j-1}$. Differentiating \eqref{eq:appendix-outer-coordinate-equation} shows that the derivatives of all orders also agree there.

Suppose that $\p_t^2\xi=\mathbf C_j\p_t\xi+F$ holds, where $F$ takes values in $\R^2$.
By the equivalence of \eqref{gm-d1} and \eqref{eq:appendix-layer-history-forced-coordinates},
take $f=\mathbf M_jF$ in \eqref{eq:app2-transverse-endpoint-trace}.
Relations~\eqref{eq:physical-target-time}, \eqref{eq:physical-layer-time-nesting} and
\eqref{eq:physical-seed-parameter-choice-scales} imply $t_{j-1}^{-1}+T_j\le t_2^{-1}+T_1\ls L_1^C$ ($j\ge3$).
Estimating $M^C$ by \eqref{eq:appendix-outer-jet-majorant} and \eqref{eq:appendix-outer-coefficient-derivatives} gives
\begin{equation}\label{eq:appendix-outer-coordinate-history-estimate}
 \sup_{0\le t\le t_{j-1}}|\p_t\xi(t,y,\theta)|
 \le e^{C_{b,N}L_j^{1/4}}
 \big(|\xi(t_{j-1},y,\theta)|+
       \sqrt{t_{j-1}}\sup_{0\le s\le t_{j-1}}|F(s,y,\theta)|\big).
\end{equation}
One deduces from \eqref{eq:appendix-layer-history-normalized-endpoint}, \eqref{eq:physical-induction-center}
and \eqref{eq:appendix-outer-jet-majorant} that
$|\xi_j^*|\ls\ve_1^{-1}|(\nabla_y X_{j-1}(t_{j-1},0))^{-1}|_{\rm op}\le e^{C_{b,N}L_j^{1/4}}$.

On $[t_{j-1},T_j]$, differentiating $\mathbf M_j\p_t\xi$ and using the definition of $\mathbf C_j$ yield
\begin{equation*}
	\begin{aligned}
		\p_t(\mathbf M_j\p_t\xi)
		&=(\p_t\mathbf M_j)\p_t\xi
		+\mathbf M_j(\mathbf C_j\p_t\xi+F)\\
		&=(\mathbf I_3-2\mathbf M_j\mathbf M_j^\dagger)
		((\nabla v_{j-1})\circ X_{j-1})\mathbf M_j\p_t\xi
		+\mathbf M_jF.
	\end{aligned}
\end{equation*}
The identities \eqref{eq:physical-layer-phase-gradient-flow} and \eqref{gm-3} imply that
$\mathbf M_j\mathbf M_j^\dagger=(\mathbf I_3-\nabla\phi_j\otimes\nabla\phi_j/|\nabla\phi_j|^2)\circ X_{j-1}$.
In addition, applying Duhamel's formula and \eqref{eq:physical-layer-amplitude-propagator} to $\mathbf M_j\p_t\xi$
with initial value $(\mathbf M_j\p_t\xi)(t_{j-1})$ and source term $\mathbf M_jF$.
Multiplying by $\mathbf M_j^\dagger(t,y)$ and using \eqref{eq:appendix-outer-coefficient-derivatives} then give
\begin{equation}\label{eq:appendix-outer-coordinate-zero-order}
 \f{|\p_t\xi(t,y,\theta)|}{g_j(t)}
 \le e^{C_{b,N}L_j^{1/4}}
 \big(|\p_t\xi(t_{j-1},y,\theta)|
       +\int_{t_{j-1}}^t\f{|F(s,y,\theta)|}{g_j(s)}\dd s\big),
 \quad t_{j-1}\le t\le T_j .
\end{equation}

In view of \eqref{eq:appendix-outer-coefficient-derivatives}, choosing $B,K\ge1$ and $A\ge0$ such that
\begin{equation*}
 \max_{\mathbf A=\mathbf C_j,\,\mathbf M_j^\dagger}
 \norm{\nabla_y^m\mathbf A}_{L^\infty_{t,y}}\le BK^m(m!)^2e^{Am^{16}},
 \quad \log B+\log K+A\le C_{b,N}L_j^{1/4}.
\end{equation*}
Write
\begin{equation*}
 \Xi_m=\max_{|\mu|+k=m}\sup_{0\le t\le T_j}
 \f{1}{g_j(t)} \|\nabla_y^\mu\p_\theta^k\p_t\xi(t)\|_{L^\infty(B(0,\nu_j/2)\times\T)}.
\end{equation*}
Suppose that
\begin{equation}\label{eq:appendix-outer-coordinate-source-assumption}
 \f{1}{g_j(t)}\|\nabla_y^\mu\p_\theta^kf(t)\|_{L^\infty(B(0,\nu_j/2)\times\T)}
 \le HK^m(m!)^2e^{Am^{16}},\quad |\mu|+k=m,
\end{equation}
where $H$ is a constant. Take $|\xi(t_{j-1})|\le H$ when $j\ge3$ and $|\p_t\xi(0)|\le H$ when $j=2$.
Differentiating \eqref{eq:appendix-outer-coordinate-equation} yields
\begin{equation*}
 \begin{aligned}
 (\p_t^2-\mathbf C_j\p_t)\nabla_y^\mu\p_\theta^k\xi
 =\nabla_y^\mu\p_\theta^k(\mathbf M_j^\dagger f)
+\sum_{0<\beta\le\mu}\binom{\mu}{\beta}
     (\nabla_y^\beta\mathbf C_j)\nabla_y^{\mu-\beta}\p_\theta^k\p_t\xi .
 \end{aligned}
\end{equation*}
When $m\ge1$, one has
\begin{equation*}
 \begin{gathered}
  \nabla_y^\mu\p_\theta^k\xi(0,y,\theta)=\nabla_y^\mu\p_\theta^k\xi(t_{j-1},y,\theta)=0,\quad j\ge3,\\
  \nabla_y^\mu\p_\theta^k\xi(0,y,\theta)=\nabla_y^\mu\p_\theta^k\p_t\xi(0,y,\theta)=0,\quad j=2.
 \end{gathered}
\end{equation*}
Combining \eqref{eq:appendix-outer-coordinate-history-estimate}, \eqref{eq:appendix-outer-coordinate-zero-order}
and \eqref{eq:app2-allorder-product} gives $\Xi_0\le PH$ and
\begin{equation}\label{eq:appendix-outer-coordinate-recurrence}
 \Xi_m\le P\big(HK^m(m!)^2e^{Am^{16}}
    +B\sum_{i=1}^m\binom mi K^i(i!)^2e^{Ai^{16}}\Xi_{m-i}\big),\quad m\ge1,
\end{equation}
where $P\le e^{C_{b,N}L_j^{1/4}}$, with $\sqrt{t_{j-1}}$, $T_j$ and the constant $CB$ in the estimate for $\mathbf M_j^\dagger f$ already included.
Set $K'=2K(1+PB)$, it follows by induction from \eqref{eq:appendix-outer-coordinate-recurrence} that
\begin{equation}\label{eq:appendix-outer-coordinate-derivatives}
 \begin{aligned}
 \Xi_m&\le PH(K')^m(m!)^2 e^{Am^{16}}\big(1+2PB\sum_{i=1}^m(K/K')^i\big)\\
    &\le 2PH(K')^m(m!)^2 e^{Am^{16}},\quad m\ge0,
 \end{aligned}
\end{equation}
where one uses $\binom mi(i!)^2((m-i)!)^2\le(m!)^2$ and $i^{16}+(m-i)^{16}\le m^{16}$.

One reads off from \eqref{eq:appendix-outer-coordinate-equation} that
$\p_t^\ell(\p_t\xi)=\p_t^{\ell-1}(\mathbf C_j\p_t\xi+\mathbf M_j^\dagger f)$ ($\ell\ge1$).
Thus the estimate of $\p_t^\ell(\p_t\xi)$ requires only derivatives of $f$ with respect to $t$ up to order $\ell-1$.
If the derivatives $\p_t^r f$ ($0\le r\le\max\{0,\ell-1\}$) all satisfy \eqref{eq:appendix-outer-coordinate-source-assumption},
then \eqref{eq:appendix-outer-coordinate-derivatives} and \eqref{eq:app2-allorder-algebra} yield
\begin{equation}\label{eq:appendix-outer-coordinate-composed}
 \begin{aligned}
 &\|\p_t^\ell\nabla_x^\mu\p_\theta^k[\vec g(t,X_{j-1}^{-1}(t,x),\theta)]\|
  _{L^\infty(\{|X_{j-1}^{-1}(t,x)|\le\nu_j/2\}\times\T)}\\
 &\quad\le Hg_j(t)(m!)^2e^{C_{b,N}L_j^{1/4}(1+m+m^{16})},\quad |\mu|+k=m,
 \end{aligned}
\end{equation}
where \eqref{eq:appendix-outer-jet-majorant} and \eqref{eq:appendix-outer-coefficient-derivatives} are used
to control the coefficients in compositions and products for $0\le\ell\le N+1$.

\medskip
\noindent\textbf{(3) Estimates for profiles of all orders.}
For $\chi_{\rm osc}=\chi_0(4\,\cdot)$, use $\norm{\nabla^m\chi_0}_{L^\infty}\le C^{m+1}(m!)^2$.
For $f_{\nu_j}$, applying \eqref{eq:physical-periodic-profile} and $\|\eta_0^{(m)}\|_{L^\infty}\le C^{m+1}(m!)^2$ gives
\begin{equation}\label{eq:appendix-outer-profile-cutoffs}
\|\nabla_y^m[\chi_{\rm osc}(\nu_j^{-1}y)]\|_{L^\infty_y}
 +\norm{\p_\theta^m f_{\nu_j}}_{L^\infty(\T)}
 \le C^{m+1}\nu_j^{-m-1}(m!)^2,\quad m\ge0.
\end{equation}
By \eqref{eq:appendix-layer-radial-radius-small} and $R_{{\rm mean},j}\ge1$,
one has $\varpi_{R_{{\rm mean},j}}\le2^{5/8}$ on $|x|\le r_j\le1$.
For $F$ supported in $|x|\le r_j$, one has
$\norm{\varpi_{R_{{\rm mean},j}}F}_{L^2_{x,\theta}\cap L^\infty_{x,\theta}}
 \ls\norm F_{L^\infty_{x,\theta}}$.

In what follows, the domain for $L^2_{x,\theta}$ and $L^\infty_{x,\theta}$ is $\R^3\times\T$.
The claim, to be proved by induction on $1\le n\le N$, is that when $|\mu|+k=m$ and $0\le\ell\le N-n+2$,
\begin{equation}\label{eq:appendix-outer-profile-induction}
 \begin{aligned}
 &\|\varpi_{R_{{\rm mean},j}}\p_t^\ell\nabla_x^\mu\p_\theta^k\overline{V_{n,j}}(t)\|
       _{L^2_{x,\theta}\cap L^\infty_{x,\theta}}+\f{1}{A_jg_j(t)}\|\varpi_{R_{{\rm mean},j}}\p_t^\ell\nabla_x^\mu\p_\theta^k(K_{n,j}+P_{n,j})(t)\|
 _{L^2_{x,\theta}\cap L^\infty_{x,\theta}}\\
 &\le(m!)^2e^{C_{b,N}L_j^{1/4}(1+m+m^{16})}.
 \end{aligned}
\end{equation}
Before constructing $K_{n,j}$, we establish the following estimate for $P_{n,j}$.
\begin{equation}\label{eq:appendix-outer-profile-P-estimate}
 \f{1}{A_jg_j(t)}\|\varpi_{R_{{\rm mean},j}}\p_t^\ell\nabla_x^\mu\p_\theta^k P_{n,j}(t)\|
 _{L^2_{x,\theta}\cap L^\infty_{x,\theta}}
 \le(m!)^2e^{C_{b,N}L_j^{1/4}(1+m+m^{16})},\quad 0\le\ell\le N-n+2 .
\end{equation}

In \eqref{eq:appendix-outer-coordinate-composed}, take $\vec g=\vec{\mathrm a}_j$, $f=0$ and
$H=e^{C_{b,N}L_j^{1/4}}$. Using also \eqref{eq:physical-layer-amplitude},
\eqref{eq:appendix-outer-profile-cutoffs} and \eqref{eq:physical-outer-scales}, one obtains
\begin{equation}\label{eq:appendix-outer-profile-first-estimate}
 \begin{aligned}
 \|\p_t^\ell\nabla_x^\mu\p_\theta^k V_{1,j}(t)\|_{L^\infty_{x,\theta}}
 &=A_j\|\p_t^\ell\nabla_x^\mu
   [\chi_{\rm osc}(\nu_j^{-1}X_{j-1}^{-1})\,\vec{\mathrm a}_j\circ X_{j-1}^{-1}](t)\|_{L^\infty_x}
      \|\p_\theta^k f_{\nu_j}\|_{L^\infty(\T)}\\
 &\le A_jg_j(t)(m!)^2e^{C_{b,N}L_j^{1/4}(1+m+m^{16})},\quad 0\le\ell\le N+1.
 \end{aligned}
\end{equation}
In view of \eqref{eq:physical-layer-physical-support-radius}, $K_{1,j}=V_{1,j}$ and $\overline{V_{1,j}}=P_{1,j}=0$,
this is \eqref{eq:appendix-outer-profile-induction} for $n=1$.

The formula for the periodic primitive gives
\begin{equation}\label{eq:appendix-outer-profile-primitive}
 \norm{\p_\theta^{-1}F}_{L^p(\T)}\le C\norm F_{L^p(\T)}
 \quad(\overline F=0,\ p=2,\infty),\quad
 [\p_t,\p_\theta^{-1}]=[\nabla_x,\p_\theta^{-1}]=0.
\end{equation}
One deduces from \eqref{eq:physical-layer-second-profile-cancellation} that
$P_{2,j}=-\p_\theta^{-1}\cA_j^{-1}(\mathbf I_4-\Pi_j)\cL_{j-1}V_{1,j}$.
Applying \eqref{eq:appendix-outer-profile-primitive},
\eqref{eq:appendix-outer-coefficient-derivatives} and \eqref{eq:app2-allorder-product} to this identity yields
\begin{equation*}
 \begin{aligned}
 \|\p_t^\ell\nabla_x^\mu\p_\theta^k P_{2,j}(t)\|_{L^\infty_{x,\theta}}
 &\le C\|\p_t^\ell\nabla_x^\mu\p_\theta^k
    [\cA_j^{-1}(\mathbf I_4-\Pi_j)\cL_{j-1}V_{1,j}](t)\|_{L^\infty_{x,\theta}}\\
 &\le A_jg_j(t)(m!)^2e^{C_{b,N}L_j^{1/4}(1+m+m^{16})},\quad 0\le\ell\le N,
 \end{aligned}
\end{equation*}
where the estimate for $\cL_{j-1}V_{1,j}$ uses \eqref{eq:appendix-outer-profile-first-estimate} up to order $\ell+1$.
By \eqref{eq:physical-layer-profile-support}, this is \eqref{eq:appendix-outer-profile-P-estimate} for $n=2$.

Suppose that $2\le n<N$ and that \eqref{eq:appendix-outer-profile-induction} holds for $V_{r,j}$ ($1\le r<n$)
and \eqref{eq:appendix-outer-profile-P-estimate} holds for $P_{n,j}$.
In both sums in \eqref{eq:physical-layer-profile-source}, one has $r,k<n$.
For $K_{r,j}+P_{r,j}$ in these profiles and for $P_{n,j}$, use \eqref{eq:appendix-outer-amplitude-factor} to bound $A_jg_j(t)$.
Applying \eqref{eq:app2-allorder-weighted-product} to the right-hand side of \eqref{eq:physical-layer-mean-equation}
and then using Plancherel's formula and \eqref{eq:app2-derivative-shift}, one obtains
\begin{equation}\label{eq:appendix-outer-profile-mean-source}
 \|\overline{\cB_{\nabla\phi_j}(P_{n,j},\p_\theta V_{1,j})+F_{n,j}}\|_{F_{b+6+m}}
 \le(m!)^2e^{C_{b,N}L_j^{1/4}(1+m+m^{16})},
\end{equation}
where $(T,\lambda,R)=(T_j,2,R_{{\rm mean},j})$.
One concludes from \eqref{eq:appendix-layer-state-reflection-products} that
the field $\overline{\cB_{\nabla\phi_j}(P_{n,j},\p_\theta V_{1,j})+F_{n,j}}$ has an odd velocity component and an even enthalpy component.

In \eqref{eq:seed-allorder-norms}, take $b^*=b+6$ and
$G=C_{b,N}(1+L_j^{1/4})\ge G_{{\rm mean},j}$.
Using \eqref{eq:appendix-layer-mean-G} with the increased value of $G$
and arguing as in the derivation of \eqref{eq:appendix-layer-mean-scaled-order}, take $\mathfrak a=1$ and $\delta=1/2$ to obtain
\begin{equation}\label{eq:appendix-outer-profile-mean-order}
 \begin{aligned}
 \norm{\overline{V_{n,j}}}_{\mathcal E_{3/2}}
 &\le e^{C_bG}\|\overline{\cB_{\nabla\phi_j}(P_{n,j},\p_\theta V_{1,j})+F_{n,j}}\|_{\mathcal F_1}\\
 &\le e^{C_bG}\sup_{m\ge0}2^{-m}e^{C_{b,N}L_j^{1/4}(1+m+m^{16})-Gm^{16}}
 \le e^{C_{b,N}L_j^{1/4}},
 \end{aligned}
\end{equation}
where the second step uses \eqref{eq:appendix-outer-profile-mean-source} and the last step takes $G\ge2C_{b,N}L_j^{1/4}$ and uses $m\le m^{16}$.
By \eqref{eq:app2-weight-relative-derivatives}, \eqref{eq:seed-correction-scale-norms-solution}
and the Sobolev embedding, followed by \eqref{eq:seed-allorder-norms} and \eqref{eq:appendix-outer-profile-mean-order}, one has
\begin{equation}\label{eq:appendix-outer-profile-mean-jets}
 \begin{aligned}
 &\|\varpi_{R_{{\rm mean},j}}\p_t^\ell\nabla_x^\mu\overline{V_{n,j}}\|_{C_t(L^2_x\cap L^\infty_x)}\\
 &\le e^{C_b(m+1)\log(m+2)}\norm{\overline{V_{n,j}}}_{E_{b+6+m}}\\
 &\le e^{C_b(m+1)\log(m+2)}2^m(m!)^2e^{\f32Gm^{16}}
          \norm{\overline{V_{n,j}}}_{\mathcal E_{3/2}}\\
 &\le(m!)^2e^{C_{b,N}L_j^{1/4}(1+m+m^{16})},\quad m=|\mu|,\quad 0\le\ell\le2.
 \end{aligned}
\end{equation}

For $3\le\ell\le N-n+2$, the equation \eqref{eq:physical-layer-mean-equation} gives
\begin{equation}\label{eq:appendix-outer-mean-time-derivatives}
 \p_t^\ell\overline{V_{n,j}}
 =-\p_t^{\ell-1}\big[(\cL_{j-1}-\p_t)\overline{V_{n,j}}
         +\overline{\cB_{\nabla\phi_j}(P_{n,j},\p_\theta V_{1,j})+F_{n,j}}\big].
\end{equation}
For the first term, use the bounds on $\overline{V_{n,j}}$ up to order $\ell-1$. For the other two terms, use
the bounds in \eqref{eq:appendix-outer-profile-induction} and \eqref{eq:appendix-outer-profile-P-estimate}
up to order $\ell-1$. The same product estimate as in \eqref{eq:appendix-outer-profile-mean-source} and recursion in $\ell$ yield
\begin{equation*}
 \|\varpi_{R_{{\rm mean},j}}\p_t^\ell\nabla_x^\mu\overline{V_{n,j}}\|_{C_t(L^2_x\cap L^\infty_x)}
 \le(m!)^2e^{C_{b,N}L_j^{1/4}(1+m+m^{16})},\quad m=|\mu|,\quad 3\le\ell\le N-n+2 .
\end{equation*}
Each product introduces at most one additional derivative in $x$ or $\theta$, for which one uses \eqref{eq:app2-derivative-shift}.
When $k>0$, one has $\p_\theta^k\overline{V_{n,j}}=0$. This proves the estimate for the average in \eqref{eq:appendix-outer-profile-induction}.

To estimate \eqref{eq:appendix-outer-coordinate-source}, differentiate $\Pi_jP_{n,j}=0$ with respect to $t$ to obtain
\begin{equation}\label{eq:appendix-outer-projected-profile}
 \begin{aligned}
 \Pi_jH_{n,j}
 =-(\p_t\Pi_j)P_{n,j}+\Pi_j(\cL_{j-1}-\p_t)P_{n,j}
 +\Pi_j\cB_{\nabla\phi_j}(\overline{V_{n,j}}+P_{n,j},\p_\theta V_{1,j})+\Pi_jF_{n,j}.
 \end{aligned}
\end{equation}
From \eqref{eq:physical-layer-profile-decomposition}, one obtains in \eqref{eq:physical-layer-profile-source}
\begin{equation}\label{eq:appendix-outer-oscillatory-products}
 \begin{aligned}
 \cB(V_{r,j},V_{k,j})-\cB(\overline{V_{r,j}},\overline{V_{k,j}})
 &=\cB(K_{r,j}+P_{r,j},V_{k,j})+\cB(\overline{V_{r,j}},K_{k,j}+P_{k,j}),\\
 \p_\theta V_{k,j}&=\p_\theta(K_{k,j}+P_{k,j}) .
 \end{aligned}
\end{equation}
When the angular average is subtracted in \eqref{eq:appendix-outer-coordinate-source}, the term $\cB(\overline{V_{r,j}},\overline{V_{k,j}})$
can be cancelled.
In view of \eqref{eq:appendix-outer-projected-profile} and \eqref{eq:appendix-outer-oscillatory-products},
we extract a factor $A_jg_j(t)$ in each term from $P_{n,j}$, $\p_\theta V_{1,j}$, $K_{r,j}+P_{r,j}$ or $K_{k,j}+P_{k,j}$.
The occurrences of $A_jg_j(t)$ in the remaining factors are controlled by \eqref{eq:appendix-outer-amplitude-factor}.
Estimating the factors by \eqref{eq:appendix-outer-profile-induction}, \eqref{eq:appendix-outer-profile-P-estimate}
and \eqref{eq:appendix-outer-coefficient-derivatives} and then using \eqref{eq:app2-allorder-algebra} to evaluate along $X_{j-1}$ give
\begin{equation}\label{eq:appendix-outer-coordinate-source-jets}
 \f{1}{g_j(t)}\|\p_t^\ell\nabla_y^\mu\p_\theta^k f_{n,j}(t)\|
 _{L^\infty(B(0,\nu_j/2)\times\T)}
 \le A_j(m!)^2e^{C_{b,N}L_j^{1/4}(1+m+m^{16})},\quad 0\le\ell\le N-n+1.
\end{equation}
By \eqref{eq:appendix-outer-projected-profile}, the derivative of $f_{n,j}$ of order $\ell$ with respect to $t$ requires only derivatives of $P_{n,j}$ up to order $\ell$ in $t$.

In \eqref{eq:appendix-outer-coordinate-composed}, take
$\vec g=k_{n,j}\circ X_{j-1}$, $f=f_{n,j}$ and $H=A_je^{C_{b,N}L_j^{1/4}}$.
Using \eqref{eq:appendix-outer-coordinate-source-jets} and \eqref{eq:physical-layer-profile-support}
and proceeding as in the passage from \eqref{eq:appendix-outer-profile-first-estimate} to \eqref{eq:appendix-outer-profile-induction} for $n=1$, one obtains
\begin{equation*}
 \f{1}{A_jg_j(t)}\|\varpi_{R_{{\rm mean},j}}\p_t^\ell\nabla_x^\mu\p_\theta^k K_{n,j}(t)\|
 _{L^2_{x,\theta}\cap L^\infty_{x,\theta}}
 \le(m!)^2e^{C_{b,N}L_j^{1/4}(1+m+m^{16})},\quad 0\le\ell\le N-n+2 .
\end{equation*}
Together with \eqref{eq:appendix-outer-profile-P-estimate}, this proves the estimate for $K_{n,j}+P_{n,j}$ in \eqref{eq:appendix-outer-profile-induction}.

Substitution of \eqref{eq:physical-layer-mean-equation} into \eqref{eq:physical-layer-acoustic-equation} yields
\begin{equation*}
 \begin{aligned}
 P_{n+1,j}=-\p_\theta^{-1}\cA_j^{-1}(\mathbf I_4-\Pi_j)\big[&
  \cL_{j-1}(K_{n,j}+P_{n,j})
  +\cB_{\nabla\phi_j}(\overline{V_{n,j}}+P_{n,j},\p_\theta V_{1,j})\\
 &+F_{n,j}-\overline{\cB_{\nabla\phi_j}(P_{n,j},\p_\theta V_{1,j})+F_{n,j}}\big] .
 \end{aligned}
\end{equation*}
By \eqref{eq:appendix-outer-oscillatory-products}, one can again extract a factor of $A_jg_j(t)$ from each term of $F_{n,j}-\overline{F_{n,j}}$.
For $\cL_{j-1}(K_{n,j}+P_{n,j})$, use the bound of order $\ell+1$ in \eqref{eq:appendix-outer-profile-induction}.
Arguing as in the estimate for $P_{2,j}$ and using also \eqref{eq:appendix-outer-profile-primitive} and \eqref{eq:app2-allorder-product},
one obtains \eqref{eq:appendix-outer-profile-P-estimate} at $n+1$, where $\ell\le N-n+1$.

Take $V_{N,j}=P_{N,j}$ so that $\overline{V_{N,j}}=K_{N,j}=0$. Summation using \eqref{eq:appendix-outer-profile-induction} and \eqref{eq:appendix-outer-profile-P-estimate} yields
\begin{equation}\label{eq:appendix-outer-profile-jets}
 \begin{aligned}
 &\sum_{n=1}^{N}\big[
 \|\varpi_{R_{{\rm mean},j}}\p_t^\ell\nabla_x^\mu\p_\theta^k\overline{V_{n,j}}(t)\|
       _{L^2_{x,\theta}\cap L^\infty_{x,\theta}}
 +\f{1}{A_jg_j(t)}\|\varpi_{R_{{\rm mean},j}}\p_t^\ell\nabla_x^\mu\p_\theta^k(K_{n,j}+P_{n,j})(t)\|
 _{L^2_{x,\theta}\cap L^\infty_{x,\theta}}\big]\\
 &\le(m!)^2e^{C_{b,N}L_j^{1/4}(1+m+m^{16})},
 \quad |\mu|+k=m,\quad 0\le\ell\le2.
 \end{aligned}
\end{equation}
The equations along the flow and \eqref{eq:physical-layer-acoustic-equation} show that $K_{n,j}$ and $P_{n,j}$ are smooth.
It follows from \eqref{eq:physical-layer-profile-decomposition}, \eqref{eq:physical-layer-profile-support}
and \eqref{eq:physical-layer-physical-support-radius} that both are supported in $|x|\le r_j$.
By \eqref{eq:appendix-outer-profile-mean-jets} and \eqref{eq:appendix-outer-mean-time-derivatives},
the weighted derivatives of the mean profiles are continuous in $t$ with values in $L^2_x$.

\medskip
\noindent\textbf{(4) The $\mathcal E_1,\ \mathcal F_1 $ norms of the approximate solution and the residual.}
It follows from \eqref{eq:physical-layer-radii} that
$\varpi_{R_j}\le\min\{\varpi_{R_{{\rm mean},j}},\varpi_{R_{j-1}}\}$.
For $F=V_{n,j}$ ($1\le n\le N$), take $0\le\ell\le2$, and for
\begin{equation}\label{eq:appendix-outer-phase-residual-fields}
\text{$F=\cL_{j-1}V_{N,j},\ \cB(V_{r,j},V_{k,j}),\
   \cB_{\nabla\phi_j}(V_{r,j},\p_\theta V_{k,j})$ with $1\le r,k\le N$},
\end{equation}
take $0\le\ell\le1$.
In \eqref{eq:appendix-outer-profile-jets}, use \eqref{eq:appendix-outer-amplitude-factor} to control $A_jg_j(t)$.
For the products in \eqref{eq:appendix-outer-phase-residual-fields}, place $\varpi_{R_j}$ on one profile factor.
Combining \eqref{eq:appendix-outer-coefficient-derivatives}, \eqref{eq:app2-allorder-weighted-product}
and \eqref{eq:app2-weight-relative-derivatives} gives
\begin{equation}\label{eq:appendix-outer-weighted-coefficients}
 \|\p_t^\ell\nabla_x^\mu\p_\theta^k(\varpi_{R_j}F)\|_{C_t L^2_{x,\theta}}
 \le (m!)^2e^{C_{b,N}L_j^{1/4}(1+m+m^{16})},\quad m=|\mu|+k.
\end{equation}
The term $\cL_{j-1}V_{N,j}$ requires derivatives of $V_{N,j}$ up to order $\ell+1$ in $t$.
The additional derivative in $x$ or $\theta$ in each term is absorbed by \eqref{eq:app2-derivative-shift}.

In \eqref{eq:app2-phase-graph-jets}, take $p=2$, $\lambda=\lambda_j$ and $\phi=\phi_j$.
For $F=V_{n,j}$ take $q=2$, and for $F$ in \eqref{eq:appendix-outer-phase-residual-fields} take $q=1$.
By \eqref{eq:physical-layer-physical-support-radius}, \eqref{eq:physical-layer-profile-support} and
\eqref{eq:appendix-outer-oscillatory-products}, for each chosen $F$ one has
\begin{equation*}
 \supp_x\bigl((F-\overline F)(t,\cdot,\theta)\bigr)\subseteq\{x\in\R^3:|x|\le r_j\}.
\end{equation*}
Take the angular average of $F$ in \eqref{eq:appendix-outer-weighted-coefficients}.
For $F-\overline F$, using the Sobolev embedding, the chain rule and the support condition $|x|\le r_j$ yields
\begin{equation*}
 \begin{gathered}
 \p_t^\ell\nabla_x^\alpha(\varpi_{R_j}\overline F)\in C_tL^2_x,\\
 \p_t^\ell\nabla_x^\alpha
 \bigl[\varpi_{R_j}(x)(F-\overline F)(t,x,\lambda_j\phi_j(t,x))\bigr]\in C_tL^2_x,
 \quad 0\le\ell\le q.
 \end{gathered}
\end{equation*}
Substituting \eqref{eq:appendix-outer-weighted-coefficients} and \eqref{eq:appendix-outer-coefficient-derivatives}
into \eqref{eq:app2-phase-graph-jets} and then using \eqref{eq:app2-derivative-shift}, one obtains
\begin{equation}\label{eq:appendix-outer-weighted-phase}
 \lambda_j^{-\ell-|\alpha|}\|\p_t^\ell\nabla_x^\alpha
   [\varpi_{R_j}(x)F(t,x,\lambda_j\phi_j(t,x))]\|_{C_tL^2_x}
 \le (m!)^2e^{C_{b,N}L_j^{1/4}(1+m+m^{16})},\quad m=\ell+|\alpha|.
\end{equation}

In what follows, $E_b$ and $F_b$ have the parameters in \eqref{eq:physical-layer-newton-spaces}.
In view of \eqref{eq:seed-frequency-Sobolev-norm} and Plancherel's formula,
estimating the terms with $|\alpha|\le b+6+m-\ell$ by \eqref{eq:appendix-outer-weighted-phase}
and then using \eqref{eq:app2-derivative-shift} give
\begin{equation}\label{eq:appendix-outer-phase-finite-order}
 \begin{gathered}
 \norm{V_{n,j}(t,x,\lambda_j\phi_j(t,x))}_{E_{b+6+m}}
 \le(m!)^2e^{C_{b,N}L_j^{1/4}(1+m+m^{16})},\\
 \norm{F(t,x,\lambda_j\phi_j(t,x))}_{F_{b+6+m}}
 \le(m!)^2e^{C_{b,N}L_j^{1/4}(1+m+m^{16})},
 \end{gathered}
\end{equation}
where $F$ ranges over the terms listed in \eqref{eq:appendix-outer-phase-residual-fields}. Only $\ell\le1$ is used in the second inequality, and the norm conversion is the same.
In light of \eqref{eq:appendix-outer-jet-majorant} and \eqref{eq:app2-weight-relative-derivatives},
one can likewise use $\lambda_j^{-\ell-|\alpha|}\le1$ in the same Plancherel estimate to obtain
\begin{equation}\label{eq:appendix-outer-old-state-finite-order}
 \norm{(v_{j-1},h_{j-1})}_{E_{b+6+m}}
 \le(m!)^2e^{C_{b,N}L_j^{1/4}(1+m+m^{16})}.
\end{equation}

It follows from \eqref{eq:physical-layer-finite-expansion}, \eqref{eq:appendix-outer-old-state-finite-order}
and \eqref{eq:appendix-outer-phase-finite-order} that
\begin{equation}\label{eq:appendix-outer-approximate-finite-order}
 \begin{aligned}
 \norm{(v_j^a,h_j^a)}_{E_{b+6+m}}
 &\le \norm{(v_{j-1},h_{j-1})}_{E_{b+6+m}}
   +\sum_{n=1}^N\lambda_j^{-n}\norm{V_{n,j}(t,x,\lambda_j\phi_j(t,x))}_{E_{b+6+m}}\\
 &\le (m!)^2e^{C_{b,N}L_j^{1/4}(1+m+m^{16})}.
 \end{aligned}
\end{equation}
Expanding the residual as in \eqref{eq:appendix-layer-curvature-residual}
and then using the $F_{b+6+m}$ estimate in \eqref{eq:appendix-outer-phase-finite-order} yield
\begin{equation}\label{eq:appendix-outer-residual-finite-order}
 \begin{aligned}
 \lambda_j^N\norm{\cN(v_j^a,h_j^a)}_{F_{b+6+m}}
 &\le\big(1+\sum_{\substack{1\le r,k\le N\\r+k\ge N}}\lambda_j^{N-r-k}
      +\sum_{\substack{1\le r,k\le N\\r+k\ge N+1}}\lambda_j^{N+1-r-k}\big)\\
 &\quad{}\cdot(m!)^2e^{C_{b,N}L_j^{1/4}(1+m+m^{16})}\\
 &\le (1+2N^2)(m!)^2e^{C_{b,N}L_j^{1/4}(1+m+m^{16})}.
 \end{aligned}
\end{equation}
Combining \eqref{eq:appendix-outer-approximate-finite-order} and \eqref{eq:appendix-outer-residual-finite-order}
and increasing $C_{b,N}$ yield
\begin{equation}\label{eq:appendix-outer-prepared-allorders}
 \norm{(v_j^a,h_j^a)}_{E_{b+6+m}}
 +\lambda_j^N\norm{\cN(v_j^a,h_j^a)}_{F_{b+6+m}}
 \le (m!)^2e^{C_{b,N}L_j^{1/4}(1+m+m^{16})}.
\end{equation}
Taking $\log\lambda_j\ge C_{b,N}L_j^{1/4}$,
then using \eqref{eq:physical-layer-newton-spaces} and \eqref{eq:appendix-outer-prepared-allorders}
in \eqref{eq:seed-allorder-norms}, one obtains
\begin{equation*}
 \begin{aligned}
 \norm{(v_j^a,h_j^a)}_{\mathcal E_1}
  +\lambda_j^N\norm{\cN(v_j^a,h_j^a)}_{\mathcal F_1}
 \le 2\sup_{m\ge0}\f{e^{C_{b,N}L_j^{1/4}(1+m+m^{16})}}{\lambda_j^m e^{G_jm^{16}}}
 \le 2\lambda_j\le e^{G_j},
 \end{aligned}
\end{equation*}
which is \eqref{eq:physical-layer-approximate-Newton-budget}.
\end{proof}

\subsection{Proof of Lemma~\ref{lem:physical-layer-newton-parameters}}\label{subsec:appendix-layer-newton-parameters}

\begin{proof}
\noindent\textbf{(1) Derivative estimates for the background flow map.}
We first choose a lower bound on the frequency. Fixing $b\ge b_1$ and $N\ge6$. Temporarily, we take $(b_j,N_j)=(b,N)$ and $b^*=b+6$, and initially regard $\lambda_j\ge2$ as an independent parameter.
It follows from \eqref{eq:physical-target-time}, \eqref{eq:physical-layer-time-nesting} and \eqref{eq:physical-seed-parameter-choice-scales} that
\begin{equation*}
 T_j+T_j^{-1}+\ve_1^{-1}\le T_1+t_2^{-1}+\ve_1^{-1}\ls L_1^C .
\end{equation*}
Using also \eqref{eq:physical-layer-radii} and \eqref{eq:appendix-layer-unweighted-inverse-constant} gives
\begin{equation}\label{eq:appendix-layer-newton-fixed-scales}
 1+T_j+T_j^{-1}+\ve_1^{-1}+R_j+\varkappa_j\le e^{CL_j^{\frac{1}{4}}}.
\end{equation}
By \eqref{eq:physical-layer-amplitude-constant}, \eqref{eq:appendix-outer-jet-majorant} and \eqref{eq:appendix-outer-profile-jets},
for fixed $b$ and $N$ such that the corresponding constants in the required finite order estimates and their finite products can be included in $C_j$, where
\begin{equation*}
 1\le C_j\le e^{C_{b,N}L_j^{\frac{1}{4}}}.
\end{equation*}
We first take $\lambda_j$ to meet the lower bound on the frequency required for the approximate solution and to satisfy
\begin{equation}\label{eq:appendix-layer-newton-frequency-preliminary}
 \log\lambda_j\ge L_j^{\frac{1}{4}},\quad C_j\le\lambda_j .
\end{equation}
Let $z\in\mathcal E_{\mathfrak a}^0$ satisfy \eqref{eq:physical-layer-Newton-neighborhood} with $1\le\mathfrak a<2$, and set $(v,h)=(v_j^a,h_j^a)+z$.
In view of \eqref{eq:appendix-layer-weight-neighborhood-embedding} and \eqref{eq:appendix-layer-weight-neighborhood-margins}, one can first fix $\gamma_b$ so that \eqref{eq:appendix-layer-weight-neighborhood-state}, \eqref{eq:appendix-layer-weight-neighborhood-radial} and \eqref{eq:appendix-layer-weight-neighborhood-curvature} hold.

Next, we compare the flow maps of $v$ and $v_j^a$. Let $X$ be the flow map of $v$. Differentiating $X(t,y)=X_j^a(t,Y(t,y))$ in time and using \eqref{eq:physical-flow} yield
\begin{equation*}
 Y(0,y)=y,\quad
 \p_t Y(t,y)
 =\big[(\nabla_yX_j^a)^{-1}(z_v\circ X_j^a)\big](t,Y(t,y)).
\end{equation*}
For the inverse matrix, differentiate as in \eqref{eq:appendix-seed-flow-inverse-derivative}. The estimates \eqref{eq:physical-layer-approximate-flow-bounds} and \eqref{eq:appendix-outer-approximate-second-flow} then give
\begin{equation*}
 \norm{\nabla_y((\nabla_yX_j^a)^{-1})}_{L^\infty_{t,y}}
 \le \norm{(\nabla_yX_j^a)^{-1}}_{L^\infty_{t,y}}^2
       \norm{\nabla_y^2X_j^a}_{L^\infty_{t,y}}\le C_j\lambda_j .
\end{equation*}
Thus the product rule, together with \eqref{eq:appendix-layer-weight-neighborhood-embedding}, \eqref{eq:physical-layer-Newton-neighborhood}, \eqref{eq:appendix-layer-newton-fixed-scales} and \eqref{eq:appendix-layer-newton-frequency-preliminary}, gives
\begin{equation}\label{eq:appendix-layer-newton-relative-small}
 \begin{aligned}
 &\int_0^{T_j}\norm{\nabla_y[(\nabla_yX_j^a)^{-1}(z_v\circ X_j^a)]}_{L^\infty_y}\dd t\\
 &\le{}T_j\big(\norm{\nabla_y((\nabla_yX_j^a)^{-1})}_\infty\norm{z_v}_\infty
   +\norm{(\nabla_yX_j^a)^{-1}}_\infty\norm{\nabla_yX_j^a}_\infty\norm{\nabla z_v}_\infty\big)\\
 &\le{}C_b T_j C_j(1+\lambda_j)\lambda_j^{\frac{7}{2}} e^{-\gamma_bG_j}
 \le e^{-(\gamma_b-C_b)G_j}\le\frac{1}{2}.
 \end{aligned}
\end{equation}
For the last step it suffices to increase $\gamma_b$ according only to $b$. In view of \eqref{eq:appendix-layer-newton-relative-small}, applying Gronwall's inequality to the variational equation for $Y$ and the equation for its inverse matrix yields
\begin{equation*}
 \max\{\norm{\nabla_yY}_{L^\infty_{t,y}},\norm{(\nabla_yY)^{-1}}_{L^\infty_{t,y}}\}\le e^{\frac{1}{2}}.
\end{equation*}
Using \eqref{eq:physical-layer-approximate-flow-bounds} in $X(t)\circ X(s)^{-1}=X_j^a(t)\circ Y(t)\circ Y(s)^{-1}\circ X_j^a(s)^{-1}$, one obtains the following bound on the derivative of the flow map and the inverse of that derivative
\begin{equation}\label{eq:appendix-layer-newton-flow-jacobians}
 \sup_{0\le t,s\le T_j}\big(
 \norm{\nabla(X(t)\circ X(s)^{-1})}_{L^\infty}
 +\norm{(\nabla(X(t)\circ X(s)^{-1}))^{-1}}_{L^\infty}
 \big)\le C C_j^2.
\end{equation}

\medskip
\noindent\textbf{(2) Estimates for the weighted right inverse.}
To apply \eqref{eq:appendix-linear-background-P}, we first estimate the derivatives of the velocity, enthalpy and flow map. It follows from \eqref{eq:seed-allorder-norms}, \eqref{eq:physical-layer-approximate-Newton-budget} and \eqref{eq:physical-layer-Newton-neighborhood} that
\begin{equation*}
 \norm{(v,h)}_{\mathcal E_{\mathfrak a}}
 \le \norm{(v_j^a,h_j^a)}_{\mathcal E_1}+\norm z_{\mathcal E_{\mathfrak a}}
 \le e^{G_j}+1.
\end{equation*}
Taking $m=8$ in \eqref{eq:seed-allorder-norms} and then using \eqref{eq:seed-frequency-Sobolev-norm} and \eqref{eq:seed-correction-scale-norms-solution} yield
\begin{equation}\label{eq:appendix-layer-newton-fixed-background}
 \begin{aligned}
 \max_{0\le r\le2}\norm{\varpi_{R_j}\p_t^r(v,h)}_{C_tH_x^{b^*+6}}
 &\le\lambda_j^{b^*+8}\norm{(v,h)}_{E_{b^*+8}}\\
 &\le \lambda_j^{b^*+16}(8!)^2e^{\mathfrak a G_j8^{16}}(e^{G_j}+1)
 \le e^{C_bG_j}.
 \end{aligned}
\end{equation}
In \eqref{eq:app2-weighted-flow-data}, take velocity $v$, $T=T_j$ and $R=R_j$, then by \eqref{eq:appendix-layer-weight-neighborhood-state}, \eqref{eq:appendix-layer-weight-uniform-coefficients}, \eqref{eq:appendix-layer-newton-fixed-scales} and \eqref{eq:appendix-layer-newton-flow-jacobians}, one obtains
\begin{equation}\label{eq:appendix-layer-newton-flow-data}
 \begin{gathered}
 \frac{I_0}{R_j}\le\frac{T_j}{R_j}\norm v_{L^\infty_{t,x}}\ls 1,\\
 K+I_1\le 2+C C_j^2+T_j\norm{\nabla v}_{L^\infty_{t,x}}
 \ls 1+C_j^2+T_j(1+\ve_1e^{L_j^{\frac{1}{4}}})\le e^{CG_j}.
 \end{gathered}
\end{equation}
In \eqref{eq:app2-weighted-flow-jets}, take $m=b^*+4$ and $(t,0),(0,t)$. Combining \eqref{eq:appendix-layer-newton-flow-data}, \eqref{eq:app2-weighted-scaled-sobolev-equivalence} ($\lambda=1$) and \eqref{eq:appendix-layer-newton-fixed-background} gives
\begin{equation*}
 \begin{aligned}
 Q_{b^*+4}\int_0^{T_j}\norm{\varpi_{R_j}\nabla v(t)}_{H_x^{b^*+4}}\dd t
 \le{}C_b Q_{b^*+4}T_j\norm{\varpi_{R_j}v}_{C_tH_x^{b^*+5}}\le e^{C_bG_j}.
 \end{aligned}
\end{equation*}
The Sobolev embedding and \eqref{eq:app2-weight-relative-derivatives} show that the spatial derivatives of $X(t)$ and $X(t)^{-1}$ of orders $1$ through $b^*+2$ are bounded by $e^{C_bG_j}$.
In \eqref{eq:appendix-linear-background-P}, take $(T,\varkappa_1)=(T_j,\varkappa_j)$ and let $P$ be $2$ plus the sum of the left-hand side and the above norms of the derivatives of the flow map.
Using \eqref{eq:app2-weight-relative-derivatives} to remove the weight in \eqref{eq:appendix-layer-newton-fixed-background} and then applying \eqref{eq:appendix-layer-newton-fixed-scales}, \eqref{eq:appendix-layer-newton-flow-jacobians} and \eqref{eq:appendix-layer-newton-flow-data}, we obtain the following bound for $P$
\begin{equation}\label{eq:appendix-layer-newton-background-P}
 2\le P\le e^{C_bG_j}.
\end{equation}

Next, we prove the norm estimate in \eqref{eq:physical-layer-uniform-linear-inverse}. Set $f_\rho=\rho^3 f_h$ as in \eqref{eq:seed-linear-density-mass}. By \eqref{eq:appendix-layer-unweighted-inverse-bound} and \eqref{eq:appendix-layer-weighted-contraction}, the weighted fixed point satisfies
\begin{equation*}
 \begin{aligned}
 \|(\widetilde w,\widetilde{\Delta_\rho})\|_{C_tL_x^2}
 \le{}\varkappa_j\norm{\varpi_{R_j}(f_v,f_\rho)}_{L^2_{t,x}}
    +\frac{1}{2}\|(\widetilde w,\widetilde{\Delta_\rho})\|
    _{C_tL_x^2}.
 \end{aligned}
\end{equation*}
Rearranging gives the zeroth order bounds needed for \eqref{eq:appendix-linear-weighted-zero-source} and \eqref{eq:appendix-linear-weighted-zero-state}, with $\varkappa_1$ replaced by $\varkappa_j$.
The coercivity of the displacement equation is given by \eqref{eq:appendix-layer-newton-weighted-coercivity}. In \eqref{eq:appendix-linear-acoustic-radial-cut}, take the radial upper bound $B$ from \eqref{eq:appendix-layer-weight-neighborhood-radial}.
Use \eqref{eq:appendix-linear-acoustic-radial-high} to absorb the terms of the same order containing $\chi_+$ and estimate the other terms of that order by \eqref{eq:appendix-linear-acoustic-radial-low}. Thus the derivations of \eqref{eq:appendix-linear-weighted-space-order} and \eqref{eq:appendix-linear-weighted-time-order} can be applied to this layer.
Substituting \eqref{eq:appendix-layer-newton-background-P} and taking $(\lambda,G)=(\lambda_j,G_j)$, then the argument leading to \eqref{eq:appendix-linear-finite-scaled} yields
\begin{equation}\label{eq:appendix-layer-newton-finite-scaled}
 \begin{aligned}
 \norm{\cG_j(z)f}_{E_{b^*+m}}
 \le e^{C_bG_j(m+1)^6}\big(\norm f_{F_{b^*+m}}
 {}+\bigl(1+\norm{(v,h)}_{E_{b^*+m+2}}\bigr)\norm f_{F_{b^*}}\big),\quad m\ge0.
 \end{aligned}
\end{equation}
Take $0<\delta\le2-\mathfrak a$, and divide \eqref{eq:appendix-layer-newton-finite-scaled} by the denominator for $\mathcal E_{\mathfrak a+\delta}$ in \eqref{eq:seed-allorder-norms}, then by applying \eqref{eq:appendix-linear-allorder-division} ($\ell=0,2$) and taking the supremum over $m$ give the desired norm estimate
\begin{equation*}
 \begin{aligned}
 \norm{\cG_j(z)f}_{\mathcal E_{\mathfrak a+\delta}}
 &\le e^{C_bG_j\delta^{-15}}\bigl(\norm f_{\mathcal F_{\mathfrak a}}
         +(1+\norm{(v,h)}_{\mathcal E_{\mathfrak a}})\norm f_{F_{b^*}}\bigr)\\
 &\le e^{C_b^{\rm lin}G_j\delta^{-15}}\norm f_{\mathcal F_{\mathfrak a}} .
 \end{aligned}
\end{equation*}

Next, we verify the right inverse identity, the parity of the solution and the initial condition on its enthalpy component. Taking $\sigma=\rho^{-3}\Delta_\rho$ as in \eqref{eq:seed-linear-inverse-definition}, it follows from \eqref{eq:seed-linear-weight-commutator}, \eqref{eq:seed-linear-weighted-density} and \eqref{eq:seed-linear-density-mass} that
\begin{equation*}
 \cG_j(z)f=(w,\sigma)=\varpi_{R_j}^{-1}(\widetilde w,\rho^{-3}\widetilde{\Delta_\rho}),
 \quad \cN'(v,h)(w,\sigma)=f .
\end{equation*}
Linearity of the equation in \eqref{eq:seed-linear-weighted-inverse-construction} and uniqueness of its solution imply that $\cG_j(z)$ is linear in $f$.
For $f\in\mathcal F_{\mathfrak a}^0$, by \eqref{eq:physical-layer-approximate-state-parity}, $z\in\mathcal E_{\mathfrak a}^0$ and uniqueness of the fixed point, $w$ is odd and $\sigma$ is even.
The initial data relation in \eqref{eq:seed-initial-gaomu} gives $\sigma(0)=\rho(0)^{-3}\Delta_\rho(0)=0$. This proves \eqref{eq:physical-layer-uniform-linear-inverse} with $C_b^{\rm lin}$ independent of $N$.

\medskip
\noindent\textbf{(3) Choice of the truncation order and frequency.}
First, we determine the truncation order $N(b)$ and the corresponding lower bound on the frequency. Take $b^*=b+6$ in \eqref{eq:seed-uniform-quadratic-remainder}. By \eqref{eq:direct-newton-scale-schedule}, one has
\begin{equation*}
 2^{-(k+1)}\delta_k^{-15}=\frac{\delta_0^{-15}}{2}\,2^{-\frac{k}{2}},
 \quad \sum_{k=0}^\infty 2^{-(k+1)}\delta_k^{-15}
 =\frac{\delta_0^{-15}}{2(1-2^{-\frac{1}{2}})},
\end{equation*}
thus one can first fix $K_b$ and $D_b$ according to the definitions preceding \eqref{eq:physical-layer-newton-threshold} and then take $N=N(b)$.
In view of \eqref{eq:appendix-layer-state-increment}, \eqref{eq:appendix-layer-curvature-residual-small},
\eqref{eq:appendix-layer-radial-envelope-norm-increment} and \eqref{eq:appendix-layer-lifted-velocity},
the frequency conditions in the estimates for the approximate solution can be taken to be
\begin{equation*}
 \ve_1^{-1}C_j\lambda_j^{-1}\le1,\quad
 C_j\lambda_j^{-1}\le\min\big\{\frac{1}{16},\frac{n_*}{16}\big\},
\end{equation*}
where all fixed powers and factors of $T_j$ are included in $C_j$. The estimates \eqref{eq:appendix-outer-prepared-allorders} and \eqref{eq:appendix-layer-newton-frequency-preliminary} also require $\log\lambda_j\ge C_{b,N}L_j^{\frac{1}{4}}$.
Based on \eqref{eq:appendix-layer-newton-fixed-scales} and $\log C_j\le C_{b,N}L_j^{\frac{1}{4}}$, one may increase $C_{b,N}$ and take
\begin{equation}\label{eq:appendix-layer-newton-preassigned-frequency}
 \underline\lambda_j(N,b)=\exp(C_{b,N}L_j^{\frac{1}{4}}),\quad
 \log C_j+\log\underline\lambda_j(N,b)\le C'_{b,N}L_j^{\frac{1}{4}}.
\end{equation}
Due to $\lambda_j\ge2$, the definition \eqref{eq:physical-layer-newton-spaces} gives $G_j\le(1+\frac{1}{\log 2})\log\lambda_j$. Hence the truncation order in \eqref{eq:physical-layer-newton-threshold} satisfies
\begin{equation}\label{eq:appendix-layer-newton-fixed-order-precision}
 (1+K_b+\gamma_b)G_j\le N(b)\log\lambda_j,\quad
 N(b)-D_b\ge b+20 .
\end{equation}

To determine $C(b)$ in \eqref{eq:physical-layer-order-choice}, we temporarily take $N=N(b)$ and $\lambda_j\ge\underline\lambda_j(N(b),b)$.
In Lemma~\ref{lem:prelim-direct-newton}, we take $\mathcal K=N(b)\log\lambda_j$. Using \eqref{eq:physical-layer-approximate-Newton-budget}, \eqref{eq:physical-layer-uniform-linear-inverse}, \eqref{eq:physical-layer-Newton-map}, \eqref{eq:seed-uniform-quadratic-remainder} and \eqref{eq:appendix-layer-newton-fixed-order-precision}, one obtains from \eqref{eq:direct-newton-conclusion} that
\begin{equation*}
 \norm{z_j}_{E_{b^*}}\le\norm{z_j}_{\mathcal E_{\mathfrak a_\infty}}
 \le e^{-N(b)\log\lambda_j+K_bG_j}\le e^{-(1+\gamma_b)G_j},
\end{equation*}
thus $z_j$ satisfies \eqref{eq:physical-layer-Newton-neighborhood}. Combining \eqref{eq:seed-frequency-Sobolev-norm}, \eqref{eq:seed-correction-scale-norms-solution}, \eqref{eq:seed-allorder-norms} and \eqref{eq:physical-layer-approximate-Newton-budget} gives
\begin{equation*}
 \begin{aligned}
 \max_{0\le r\le2}\|\varpi_{R_j}\p_t^r(v_j,h_j)\|_{C_tH_x^m}
 &\le \lambda_j^{m+2}\norm{(v_j,h_j)}_{E_{b^*+m}}\\
 &\le \lambda_j^{2m+2}(m!)^2
          e^{(C_b+\mathfrak a_\infty m^{16})G_j}
 \le (m!)^2e^{C_b G_j(1+m^{16})}.
 \end{aligned}
\end{equation*}
For $v_j$, applying \eqref{eq:appendix-layer-newton-flow-data} in \eqref{eq:app2-weighted-flow-data} yields
\begin{equation*}
 Q_m\le e^{C(m+2)^3\log(m+3)+C_bG_j(m+1)} .
\end{equation*}
Apply \eqref{eq:app2-weighted-flow-displacement} and \eqref{eq:app2-weighted-flow-jets} to $X_j$ and its inverse. For compositions use \eqref{eq:app2-weighted-flow-composition}, and for time derivatives use \eqref{eq:appendix-seed-exact-flow-time-identities} and \eqref{eq:appendix-seed-exact-weighted-flow-product}.
Proceeding as in the calculation from \eqref{eq:appendix-seed-exact-weighted-flow-spatial} to \eqref{eq:appendix-seed-exact-weighted-time-sobolev} and using \eqref{eq:app2-derivative-shift} to absorb the finite loss of derivatives, one obtains that for each field $f$ listed in \eqref{eq:physical-layer-inductive-derivative-class},
\begin{equation*}
 \max_{0\le r\le2}\sup_{0\le t\le T_j}\norm{\varpi_{R_j}\p_t^r f(t)}_{H_x^m}
 \le (m!)^2 e^{C_bG_j(1+m^{16})}.
\end{equation*}
Absorb the coefficient $C_b$ of the exponent into the constant $C'_{b,N(b)}$ of \eqref{eq:appendix-layer-newton-preassigned-frequency}.
In \eqref{eq:appendix-outer-coefficient-derivatives}, \eqref{eq:appendix-outer-profile-jets} and \eqref{eq:app2-phase-graph-jets},
we take derivatives up to order $k+1$ and include the upper bounds on the logarithms of the fixed order constants in $C'_{k,N(k)}L_j^{\frac{1}{4}}$.
Set
\begin{equation*}
 C(b)=\max_{b_1\le k\le b}\max\{k,N(k),D_k,C'_{k,N(k)}\},
\end{equation*}
it follows from \eqref{eq:appendix-layer-newton-preassigned-frequency} that $C(b)$ is independent of $j,L_1$ and nondecreasing in $b$.

Now choose $b_j$ according to \eqref{eq:physical-layer-order-choice}. Take $L_1$ so that $C(b_1)\le L_2^{\frac{1}{16}}$, by \eqref{eq:physical-layer-lengths} and $C(b)\ge b$, one has
\begin{equation*}
 b_1\le b_j\le L_j^{\frac{1}{16}},\quad b_j\le b_{j+1},\quad
 L_j^{\frac{1}{16}}\ge C(b)\ \Longrightarrow\ b_j\ge b .
\end{equation*}
Thus \eqref{eq:physical-layer-order-choice} defines $b_j$, and $b_j\uparrow\infty$.

Finally, we verify \eqref{eq:physical-layer-frequency-cost} and \eqref{eq:physical-layer-newton-precision}. In \eqref{eq:appendix-layer-newton-preassigned-frequency}, take $b=b_j$ and $N=N_j$.
Using \eqref{eq:physical-layer-order-choice} and \eqref{eq:physical-outer-scales}, one obtains
\begin{equation*}
 \log C_j+\log\underline\lambda_j(N_j,b_j)
 \le C(b_j)L_j^{\frac{1}{4}}
 \le L_j^{\frac{5}{16}}=L_j^{-\frac{1}{16}}\log\lambda_j,
\end{equation*}
which is \eqref{eq:physical-layer-frequency-cost}.
Due to $C_j\ge1$, one has $\lambda_j\ge\underline\lambda_j(N_j,b_j)$. For fixed $\delta>0$, if $L_2^{-\frac{1}{16}}\le\delta$, then $C_j\le\lambda_j^\delta$.
Taking $b=b_j$ in \eqref{eq:appendix-layer-newton-fixed-order-precision} now yields \eqref{eq:physical-layer-newton-precision}.
\end{proof}

\subsection{Proof of Lemma~\ref{lem:physical-layer-exact-properties}}\label{subsec:appendix-proof-physical-layer-exact-properties}

\begin{proof}
\noindent\textbf{(1) Smoothness and state estimates.}
In what follows, the time norms at layer $i$ are taken over $[0,T_i]$. First, we establish smoothness of the exact solution. Combining \eqref{eq:physical-layer-approximate-Newton-budget}, \eqref{eq:physical-layer-newton-iteration} and \eqref{eq:physical-full-layer} yields
\begin{equation*}
 (v_j,h_j)\in E_{b_j+6+m},\quad m\ge0,\quad \cN(v_j,h_j)=0.
\end{equation*}
By \eqref{eq:seed-frequency-Sobolev-norm}, \eqref{eq:seed-correction-scale-norms-solution} and \eqref{eq:app2-weight-relative-derivatives}, one has $(v_j,h_j)\in C_tH_x^m$ for every integer $m\ge0$.
Differentiating \eqref{eq:physical-vh} $r$ times with respect to time and using the Leibniz formula give
\begin{equation*}
 \begin{aligned}
 \p_t^{r+1}v_j
 &=-\nabla\p_t^r h_j-\sum_{k=0}^r\binom{r}{k}
        (\p_t^k v_j\cdot\nabla)\p_t^{r-k}v_j,\\
 \p_t^{r+1}h_j
 &=-\Div\p_t^r v_j+\sum_{k=0}^r\binom{r}{k}
       \big(2\p_t^kh_j\,\Div\p_t^{r-k}v_j-(\p_t^kv_j\cdot\nabla)\p_t^{r-k}h_j\big).
 \end{aligned}
\end{equation*}
If all time derivatives up to order $r$ belong to $C_tH_x^{m+3}$ ($m\ge0$), then the Sobolev embedding and \eqref{eq:app2-sobolev-product} imply that both right hand sides belong to $C_tH_x^m$.
Induction on $r$ followed by the Sobolev embedding proves that the solution is smooth on $[0,T_j]$.

Next, we consider \eqref{eq:physical-layer-exact-state-parity}. It follows from \eqref{eq:physical-layer-approximate-state-parity}, \eqref{eq:physical-full-layer} and $z_j\in\mathcal E_{\mathfrak a_\infty}^0$ that $v_j$ is odd and $h_j$ is even.
Since $v_j(t,0)=0$ and $\nabla v_j$ is bounded, uniqueness of the solution to \eqref{eq:physical-flow} gives $X_j(t,0)=0$.
One obtains from \eqref{eq:physical-layer-newton-iteration} and \eqref{eq:physical-layer-newton-precision} that
\begin{equation*}
 \norm{z_j}_{E_{b_j+6}}\le\norm{z_j}_{\mathcal E_{\mathfrak a_\infty}}
 \le e^{-N_j\log\lambda_j+K_{b_j}G_j}\le e^{-(1+\gamma_{b_j})G_j},
\end{equation*}
hence $z_j$ satisfies \eqref{eq:physical-layer-Newton-neighborhood}. Taking $z=z_j$ in \eqref{eq:appendix-layer-weight-neighborhood-state} and using $\rho_j=(1-2h_j)^{-\frac{1}{2}}$ yield
\begin{equation*}
 \frac{1}{2}\le\frac{1}{\sqrt{3}}\le\rho_j\le\sqrt{3}\le2,\quad
 |v_j|\le\frac{2}{3}\sqrt{1-2h_j},
\end{equation*}
which is \eqref{eq:physical-layer-exact-state-parity}.

\medskip
\noindent\textbf{(2) Size of the velocity and enthalpy.}
To prove \eqref{eq:physical-layer-exact-size}, we first estimate the increments at each layer. For $2\le i\le j$, the estimate \eqref{eq:app2-weight-relative-derivatives}, the Sobolev embedding and \eqref{eq:physical-layer-exact-correction-bounds} give
\begin{equation}\label{eq:appendix-layer-exact-correction-pointwise}
 \begin{aligned}
 \max_{r+|\alpha|\le2}\norm{\varpi_{R_i}\p_t^r\nabla_x^\alpha z_i}_{C_tL_x^\infty}
 &\ls \max_{0\le r\le2}\norm{\varpi_{R_i}\p_t^r z_i}_{C_tH_x^{4-r}}
 \le\lambda_i^{-N_i+D_{b_i}} .
 \end{aligned}
\end{equation}
It can be deduced from \eqref{eq:physical-layer-frequency-cost} and \(L_i^{-1/16}\le 1/4\) that $C_i\le\lambda_i^{\frac{1}{4}}$. Combining \eqref{eq:physical-full-layer}, \eqref{eq:appendix-layer-state-increment}, \eqref{eq:appendix-layer-exact-correction-pointwise} and \eqref{eq:physical-layer-newton-precision} yields
\begin{equation}\label{eq:appendix-layer-exact-state-increments}
 \begin{aligned}
 \norm{v_i-v_{i-1}}_{L^\infty([0,T_i]\times\R^3)}
 &\le \norm{v_i^a-v_{i-1}}_{L^\infty_{t,x}}+\norm{(z_i)_v}_{L^\infty_{t,x}}
 \ls C_i\lambda_i^{-1}+\lambda_i^{-N_i+D_{b_i}}\ls\lambda_i^{-\frac{3}{4}},\\
 \norm{h_i-h_{i-1}}_{L^\infty([0,T_i]\times\R^3)}
 &\le \norm{h_i^a-h_{i-1}}_{L^\infty_{t,x}}+\norm{(z_i)_h}_{L^\infty_{t,x}}
 \ls C_i\lambda_i^{-2}+\lambda_i^{-N_i+D_{b_i}}\ls\lambda_i^{-\frac{7}{4}}.
 \end{aligned}
\end{equation}
This, together \eqref{eq:physical-layer-lengths} and \eqref{eq:physical-outer-scales} implies $L_2=L_1$ and $\lambda_{i+1}\ge\lambda_i^2$ for $i\ge2$. For $a>0$ and $\ell\ge0$, one deduces from \eqref{eq:physical-seed-parameter-choice-scales} that
\begin{equation}\label{eq:appendix-layer-exact-frequency-tail}
 \begin{aligned}
 \ve_1^{-\ell}\sum_{i=2}^\infty\lambda_i^{-a}
 &\le \ve_1^{-\ell}\sum_{i=2}^\infty\lambda_2^{-a(i-1)}
 =\frac{\ve_1^{-\ell}\lambda_2^{-a}}{1-\lambda_2^{-a}}\\
 &\le 2L_1^{\ell\Lambda(s+10+\frac{s}{\eta})}e^{-aL_1^{\frac{3}{8}}}\longrightarrow0
 \quad (L_1\to\infty).
 \end{aligned}
\end{equation}
In view of \eqref{eq:physical-layer-time-nesting}, one has $[0,T_j]\subseteq[0,T_i]$ for $i\le j$. Summing \eqref{eq:appendix-layer-exact-state-increments} and then using \eqref{eq:appendix-layer-exact-frequency-tail} and \eqref{eq:physical-seed-state-size} yield
\begin{equation*}
 \begin{aligned}
 \norm{v_j}_{L^\infty([0,T_j]\times\R^3)}
 &\le\norm{v_1}_{L^\infty([0,T_1]\times\R^3)}
      +\sum_{i=2}^j\norm{v_i-v_{i-1}}_{L^\infty([0,T_i]\times\R^3)}
 \ls\ve_1+\sum_{i=2}^j\lambda_i^{-\frac{3}{4}}\ls\ve_1,\\
 \norm{h_j}_{L^\infty([0,T_j]\times\R^3)}
 &\le\norm{h_1}_{L^\infty([0,T_1]\times\R^3)}
      +\sum_{i=2}^j\norm{h_i-h_{i-1}}_{L^\infty([0,T_i]\times\R^3)}
 \ls\ve_1^2+\sum_{i=2}^j\lambda_i^{-\frac{7}{4}}\ls\ve_1^2,
 \end{aligned}
\end{equation*}
which is \eqref{eq:physical-layer-exact-size}.

\medskip
\noindent\textbf{(3) Frame and shear at the origin.}
First, we show that the frame at the origin is well defined and compute the shear coefficient. One sees from \eqref{eq:physical-layer-phase-initial}, \eqref{eq:physical-layer-phase-gradient-flow} and the invertibility of $\nabla_yX_{j-1}$ that $\nabla\phi_j(t,0)\ne0$.
At time $t_{j-1}$, one has $\vec{\mathrm a}_2(0,0)=q_1^{\rm fr}(0)$ when $j=2$, whereas for $j\ge3$ the relation \eqref{eq:physical-layer-history-end-value} gives $\vec{\mathrm a}_j(t_{j-1},0)\ne0$.
Uniqueness of the solution to the linear equation \eqref{eq:physical-ray-system} implies that $\vec{\mathrm a}_j(t,0)\ne0$ for $0\le t\le T_j$.
Due to $X_{j-1}(t,0)=0$ and $\chi_{\rm osc}(0)=1$, it follows from \eqref{eq:physical-layer-amplitude}, \eqref{eq:physical-layer-amplitude-equation-orthogonality} and \eqref{eq:physical-frame} that
\begin{equation*}
 \vec a_j(t,0)=A_j\vec{\mathrm a}_j(t,0)\ne0,\quad
 |p_j^{\rm fr}|=|q_j^{\rm fr}|=1,\quad p_j^{\rm fr}\cdot q_j^{\rm fr}=0.
\end{equation*}
Thus the frame is well defined throughout the time interval. The definition \eqref{eq:physical-alpha} yields
\begin{equation*}
 \mathfrak s_j(t)=\frac{|\vec a_j(t,0)|\,|\nabla\phi_j(t,0)|}{\nu_j},\quad
 \mathfrak s_j(t_j)=\frac{A_j|\vec{\mathrm a}_j(t_j,0)|\,|\nabla\phi_j(t_j,0)|}{\nu_j}
 =\ve_1e^{L_j^{\frac{1}{4}}},
\end{equation*}
this gives \eqref{eq:physical-layer-actual-shear-size}.

Next, we compute the time derivatives of the frame and the shear coefficient. At the origin, $v_{j-1}(t,0)=0$. Differentiating the unit vectors in \eqref{eq:physical-frame} and using \eqref{eq:physical-layer-phase-gradient-transport} and \eqref{eq:physical-layer-amplitude-equation-transport}, one obtains
\begin{equation*}
 \begin{aligned}
 \dot p_j^{\rm fr}
 &=-(\mathbf I_3-p_j^{\rm fr}(p_j^{\rm fr})^{\mathsf T})
       (\nabla v_{j-1})(t,0)^{\mathsf T}p_j^{\rm fr}\\
 &=-(\nabla v_{j-1})(t,0)^{\mathsf T}p_j^{\rm fr}
       +\big(p_j^{\rm fr}\cdot(\nabla v_{j-1})(t,0)p_j^{\rm fr}\big)p_j^{\rm fr},\\
 \dot q_j^{\rm fr}
 &=-(\mathbf I_3-q_j^{\rm fr}(q_j^{\rm fr})^{\mathsf T})
        (\nabla v_{j-1})(t,0)q_j^{\rm fr}
     +2\big(p_j^{\rm fr}\cdot(\nabla v_{j-1})(t,0)q_j^{\rm fr}\big)p_j^{\rm fr}\\
 &=-(\nabla v_{j-1})(t,0)q_j^{\rm fr}
     +2\big(p_j^{\rm fr}\cdot(\nabla v_{j-1})(t,0)q_j^{\rm fr}\big)p_j^{\rm fr}
+\big(q_j^{\rm fr}\cdot(\nabla v_{j-1})(t,0)q_j^{\rm fr}\big)q_j^{\rm fr},
 \end{aligned}
\end{equation*}
which is \eqref{eq:physical-layer-frame-evolution}.
Differentiating the expression for $\mathfrak s_j(t)$ in \eqref{eq:physical-layer-actual-shear-size}.
The equations \eqref{eq:physical-layer-phase-gradient-transport} and \eqref{eq:physical-layer-amplitude-equation-transport} then give
\begin{equation*}
 \begin{aligned}
 \frac{\dot{\mathfrak s}_j}{\mathfrak s_j}
 &=\frac{(\nabla\phi_j)(t,0)\cdot(\p_t\nabla\phi_j)(t,0)}{|(\nabla\phi_j)(t,0)|^2}
      +\frac{\vec a_j(t,0)\cdot\p_t\vec a_j(t,0)}{|\vec a_j(t,0)|^2}\\
 &=-p_j^{\rm fr}\cdot(\nabla v_{j-1})(t,0)p_j^{\rm fr}
      -q_j^{\rm fr}\cdot(\nabla v_{j-1})(t,0)q_j^{\rm fr},
 \end{aligned}
\end{equation*}
which is \eqref{eq:physical-layer-actual-shear-evolution}.

Now, we compute the velocity gradient at the origin. By \eqref{eq:appendix-layer-state-phase-parity} and \eqref{eq:physical-periodic-profile}, one has $\phi_j(t,0)=f_{\nu_j}(0)=0$ and $f'_{\nu_j}(0)=\nu_j^{-1}$.
In view of \eqref{eq:physical-layer-leading-approximation}, differentiating the first order velocity increment at the origin yields
\begin{equation*}
 \left.\nabla_x\big[\lambda_j^{-1}\vec a_j f_{\nu_j}(\lambda_j\phi_j)\big]\right|_{x=0}
 =\nu_j^{-1}\vec a_j(t,0)(\nabla\phi_j(t,0))^{\mathsf T}.
\end{equation*}
Then we differentiate the remaining velocity terms in \eqref{eq:physical-full-layer}. Let $u_{n,j}$ be the velocity
component of $V_{n,j}$ and set
\begin{equation}\label{eq:appendix-layer-exact-center-error}
 \begin{aligned}
 \mathbf E_j(t)
 =\sum_{n=2}^{N_j}\lambda_j^{-n}
  \big(\nabla_x u_{n,j}(t,0,0)
   +\lambda_j(\p_\theta u_{n,j})(t,0,0)(\nabla\phi_j(t,0))^{\mathsf T}\big)
  +\nabla(z_j)_v(t,0).
 \end{aligned}
\end{equation}
It follows from \eqref{eq:physical-frame} and \eqref{eq:physical-layer-actual-shear-size} that
\begin{equation*}
 \begin{aligned}
 \nabla v_j(t,0)
 &=\nabla v_{j-1}(t,0)+\nu_j^{-1}\vec a_j(t,0)(\nabla\phi_j(t,0))^{\mathsf T}+\mathbf E_j(t)\\
 &=\nabla v_{j-1}(t,0)+\mathfrak s_j(t)q_j^{\rm fr}(t)(p_j^{\rm fr}(t))^{\mathsf T}+\mathbf E_j(t),
 \end{aligned}
\end{equation*}
which is \eqref{eq:physical-center-update-gradient}.

Next, we estimate the remainder in \eqref{eq:physical-center-update-gradient}. In \eqref{eq:appendix-layer-exact-center-error}, use the two lines of \eqref{eq:appendix-layer-curvature-profile-derivatives} to estimate the phase gradient and the profile derivatives, respectively, and use \eqref{eq:appendix-layer-exact-correction-pointwise} to estimate the correction. This gives
\begin{equation}\label{eq:appendix-layer-exact-center-error-rate}
 \begin{aligned}
 \sup_{0\le t\le T_j}|\mathbf E_j(t)|
 &\le\sum_{n=2}^{N_j}\lambda_j^{-n}
     \big(\norm{\nabla_x u_{n,j}}_\infty
       +\lambda_j\norm{\p_\theta u_{n,j}}_\infty\norm{\nabla\phi_j}_\infty\big)
 +\norm{\nabla(z_j)_v}_{L^\infty_{t,x}}\\
 &\ls C_j^2\lambda_j^{-1}+\lambda_j^{-N_j+D_{b_j}}\ls\lambda_j^{-\frac{1}{2}},
 \end{aligned}
\end{equation}
where the last step uses \eqref{eq:physical-layer-frequency-cost} and \eqref{eq:physical-layer-newton-precision}. Combining \eqref{eq:appendix-layer-exact-frequency-tail} and \eqref{eq:appendix-layer-exact-center-error-rate} yields
\begin{equation*}
 \sup_{0\le t\le T_j}|\mathbf E_j(t)|
 \le \ve_1\lambda_j^{-\frac{1}{4}}
       \big(C\ve_1^{-1}\sum_{i=2}^\infty\lambda_i^{-\frac{1}{4}}\big)
 \le \ve_1\lambda_j^{-\frac{1}{4}}.
\end{equation*}
This proves \eqref{eq:physical-center-update-error}.

\medskip
\noindent\textbf{(4) Compression at the target time and coupling coefficients for the next layer.}
Finally, we consider \eqref{eq:physical-layer-activation-bounds} and \eqref{eq:physical-layer-frame-transfer-bounds}. By \eqref{eq:physical-induction-coupling} and \eqref{eq:physical-induction-center}, one has $\sqrt{\alpha_j\mathfrak s_{j-1}(t_{j-1})}\ge\frac{\ve_1}{\sqrt{2}}$.
Taking $t=t_j$ in \eqref{eq:physical-center-update-error} and using \eqref{eq:physical-layer-lengths} and \eqref{eq:physical-outer-scales} give
\begin{equation}\label{eq:appendix-layer-exact-compression-error}
 \frac{L_{j-1}^2L_j|\mathbf E_j(t_j)|}{\sqrt{\alpha_j\mathfrak s_{j-1}(t_{j-1})}}
 \le\sqrt{2}\,L_j^3e^{-\frac{1}{4}L_j^{\frac{3}{8}}},
\end{equation}
where the right hand side tends to zero uniformly as $L_1\to\infty$. It follows from \eqref{eq:physical-layer-frame-comparison-compression}, \eqref{eq:appendix-layer-exact-compression-error} and $|p_j^{\rm fr}(t_j)|=1$ that
\begin{equation*}
 \begin{aligned}
 (p_j^{\rm fr}(t_j))^{\mathsf T}
  [\nabla v_{j-1}(t_j,0)+\mathbf E_j(t_j)]p_j^{\rm fr}(t_j)
 \le{}&-c\frac{\sqrt{\alpha_j\mathfrak s_{j-1}(t_{j-1})}}{L_{j-1}^2L_j}+|\mathbf E_j(t_j)|\\
 \le{}&-\frac{c}{2}\frac{\sqrt{\alpha_j\mathfrak s_{j-1}(t_{j-1})}}{L_{j-1}^2L_j}<0 .
 \end{aligned}
\end{equation*}
For the other two terms in \eqref{eq:physical-layer-activation-bounds}, one obtains from \eqref{eq:physical-layer-time-nesting}, \eqref{eq:physical-induction-low-derivatives}, \eqref{eq:physical-center-update-error} and \eqref{eq:physical-layer-lengths} that
\begin{equation*}
 \begin{aligned}
 \frac{L_j|\nabla v_{j-1}(t_j,0)+\mathbf E_j(t_j)|}{\ve_1 e^{L_j^{\frac{1}{4}}}}
 &\le \frac{L_j}{\ve_1e^{L_j^{\frac{1}{4}}}}
     \big(\norm{\nabla v_{j-1}}_{L^\infty([0,T_{j-1}]\times\R^3)}
             +\ve_1\lambda_j^{-\frac{1}{4}}\big)\\
 &\ls\begin{cases}
       L_1^{1001}e^{-L_1^{\frac{1}{4}}}, & j=2,\\
       L_j e^{L_j^{\frac{1}{8}}-L_j^{\frac{1}{4}}}, & j\ge3 .
      \end{cases}
 \end{aligned}
\end{equation*}
In both cases, the upper bounds tend to zero uniformly as $L_1\to\infty$. Using also \eqref{eq:physical-target-time} yields
\begin{equation*}
 t_j^{-1}\le t_2^{-1}=\ve_1L_1^{498}\le\ve_1e^{L_j^{\frac{1}{4}}}.
\end{equation*}
This proves \eqref{eq:physical-layer-activation-bounds}. For $i=j$, \eqref{eq:physical-a-beta} gives precisely the frame \eqref{eq:physical-frame}, so \eqref{eq:physical-layer-frame-comparison-coupling} implies \eqref{eq:physical-layer-frame-transfer-bounds}.
\end{proof}

\subsection{Proof of Lemma~\ref{lem:physical-layer-exact-flow-properties}}\label{subsec:appendix-proof-physical-layer-exact-flow-properties}

\begin{proof}
At layer $i$ the time interval is $[0,T_i]$, and the spatial variable ranges over $\R^3$. First, we estimate the frequency factors used in the summations below. By \eqref{eq:physical-layer-frequency-cost} and \eqref{eq:physical-layer-newton-precision}, for $2\le i\le j$ one has
\begin{equation*}
 C_i\le\lambda_i^{\frac{1}{4}},\quad N_i-D_{b_i}\ge b_i+20 .
\end{equation*}
Take $a=\frac{1}{2}$ and $\ell=2$ in \eqref{eq:appendix-layer-exact-frequency-tail}. Choosing $L_1$ sufficiently large so that $\lambda_i^{-\frac{1}{2}}\le\ve_1^2$ and then using \eqref{eq:physical-outer-scales} give the upper bounds
\begin{equation}\label{eq:appendix-layer-exact-frequency-remainders}
 \begin{aligned}
 C_i\lambda_i^{-1}+\lambda_i^{-N_i+D_{b_i}}
 \le 2\lambda_i^{-\frac{3}{4}}
    =2\lambda_i^{-\frac{1}{2}}e^{-\frac{1}{4}L_i^{\frac{3}{8}}}
 \le 2\ve_1^2 e^{-L_i^{\frac{1}{4}}}.
 \end{aligned}
\end{equation}

\medskip
\noindent\textbf{(1) Radial increments and their sum.}
First, we construct $B_j^\Delta$ in \eqref{eq:physical-radial-gradient}. The enthalpy component of the first order term in \eqref{eq:physical-layer-finite-expansion} vanishes. It follows from \eqref{eq:appendix-layer-radial-higher-profiles}, \eqref{eq:appendix-layer-radial-profile-means} and \eqref{eq:appendix-outer-jet-majorant} that
\begin{equation*}
 \norm{\p_{t,x}h_j^a}_{L^\infty_{t,x}}
 \le \norm{\p_{t,x}h_{j-1}}_{L^\infty([0,T_j]\times\R^3)}
      +C_j(\lambda_j^{-1}+\lambda_j^{-2})\ls C_j .
\end{equation*}
One infers from \eqref{eq:physical-layer-approximate-state-bounds} and \eqref{eq:physical-layer-exact-state-parity} that $h_j^a,h_j\in[-\frac{3}{2},\frac{3}{8}]$. The identity \eqref{eq:physical-full-layer} and the mean value theorem yield
\begin{equation*}
 |\rho_j^3-(\rho_j^a)^3|
 \le \max_{-\frac{3}{2}\le h\le\frac{3}{8}}3(1-2h)^{-\frac{5}{2}}\,|h_j-h_j^a|
 \le 96|(z_j)_h| .
\end{equation*}
Differentiating $\rho=(1-2h)^{-\frac{1}{2}}$ gives $\p_{t,x}\rho=\rho^3\p_{t,x}h$. Hence, by \eqref{eq:appendix-layer-exact-correction-pointwise},
\begin{equation}\label{eq:appendix-layer-exact-density-correction}
 \begin{aligned}
 |\p_{t,x}(\rho_j-\rho_j^a)|
 &=\big|\rho_j^3\p_{t,x}(z_j)_h+
       \big(\rho_j^3-(\rho_j^a)^3\big)\p_{t,x}h_j^a\big|\\
 &\ls |\p_{t,x}(z_j)_h|+C_j|(z_j)_h|
 \ls C_j\lambda_j^{-N_j+D_{b_j}}\varpi_{R_j}(x)^{-1}.
 \end{aligned}
\end{equation}
For $r\ge0$, we define
\begin{equation}\label{eq:appendix-layer-exact-radial-envelope}
 \begin{aligned}
 B_j^\Delta(r) =C(\ve_1e^{L_j^{\frac{1}{4}}}+C_j\lambda_j^{-1})\mathbf 1_{[0,r_j]}(r)
+C_j\lambda_j^{-2}\bigg\langle\frac{r}{R_{{\rm mean},j}}\bigg\rangle^{-\frac{5}{4}}
      +C_j\lambda_j^{-N_j+D_{b_j}}\bigg\langle\frac{r}{R_j}\bigg\rangle^{-\frac{5}{4}} .
 \end{aligned}
\end{equation}
Each term is nonnegative and nonincreasing in $r$. Combining \eqref{eq:appendix-layer-radial-increment-a}, \eqref{eq:appendix-layer-exact-correction-pointwise}, \eqref{eq:appendix-layer-exact-density-correction} and $\lambda_j^{-N_j}\le\lambda_j^{-2}$ gives \eqref{eq:physical-radial-gradient}.

Next, we sum the radial increments over the layers to prove \eqref{eq:physical-radial-budget} and \eqref{eq:physical-layer-exact-radial}. As in the proof of \eqref{eq:appendix-layer-radial-envelope-norm-increment}, for $p=1,4$ and $R>0$ one has
\begin{equation*}
 \|\mathbf 1_{[0,r_j]}\|_{L^p(0,\infty)}=r_j^{\frac{1}{p}},\quad
 \|\big\langle\frac{r}{R}\big\rangle^{-\frac{5}{4}}\|_{L^p(0,\infty)}^p
 =R\int_0^\infty(1+u^2)^{-\frac{5p}{8}}\dd u\le 5R.
\end{equation*}
Substituting these two relations into \eqref{eq:appendix-layer-exact-radial-envelope}. Then it follows from \eqref{eq:appendix-layer-radial-radius-small}, \eqref{eq:physical-layer-radii}, \eqref{eq:appendix-layer-exact-frequency-remainders} and \eqref{eq:physical-outer-scales} that
\begin{equation}\label{eq:appendix-layer-exact-radial-increment-budget}
 \begin{aligned}
 &\mathopen{}\norm{B_j^\Delta}_{L^1(0,\infty)}+T_1^{\frac{3}{4}}\norm{B_j^\Delta}_{L^4(0,\infty)}\\
 &\ls{} (\ve_1e^{L_j^{\frac{1}{4}}}+C_j\lambda_j^{-1})
       (r_j+T_1^{\frac{3}{4}}r_j^{\frac{1}{4}})
       +C_j(\lambda_j^{-2}+\lambda_j^{-N_j+D_{b_j}})
       (R_j+T_1^{\frac{3}{4}}R_j^{\frac{1}{4}})\\
 &\ls{} (1+T_1^{\frac{3}{4}})
       \big(\ve_1 e^{-\frac{3}{4}L_j^{\frac{1}{4}}}+e^{CL_j^{\frac{1}{4}}}\lambda_j^{-\frac{3}{4}}\big)\\
 &\ls{} (1+T_1^{\frac{3}{4}})e^{-cL_j^{\frac{1}{4}}}.
 \end{aligned}
\end{equation}
Fix $a>0$ and take $L_1$ sufficiently large. By \eqref{eq:physical-layer-lengths}, one has
\begin{equation}\label{eq:appendix-layer-exact-exponential-tail}
 \begin{aligned}
 \frac{e^{-aL_{i+1}^{\frac{1}{4}}}}{e^{-aL_i^{\frac{1}{4}}}}
 &=e^{-a(L_i^{\frac{1}{2}}-L_i^{\frac{1}{4}})}\le\frac{1}{2},\quad i\ge2,\\
 \sum_{i=2}^\infty e^{-aL_i^{\frac{1}{4}}}
 &\le e^{-aL_2^{\frac{1}{4}}}\sum_{\ell=0}^\infty 2^{-\ell}
  =2e^{-aL_1^{\frac{1}{4}}}.
 \end{aligned}
\end{equation}
The choice \eqref{eq:physical-seed-parameter-choice-scales} gives $\ve_1^{-2}(1+T_1^{\frac{3}{4}})\ls L_1^C$. Taking \eqref{eq:appendix-layer-exact-radial-envelope} at each layer and using \eqref{eq:appendix-layer-exact-radial-increment-budget} and \eqref{eq:appendix-layer-exact-exponential-tail} yield
\begin{equation*}
 \begin{aligned}
 \mathopen{}\sum_{i=2}^{j}\big(\norm{B_i^\Delta}_{L^1(0,\infty)}
        +T_1^{\frac{3}{4}}\norm{B_i^\Delta}_{L^4(0,\infty)}\big)
 \le{} C(1+T_1^{\frac{3}{4}})e^{-cL_1^{\frac{1}{4}}}
   \le\min\big\{\ve_1^2,\frac{n_*}{12}\big\},
 \end{aligned}
\end{equation*}
then the upper bound $\ve_1^2$ gives \eqref{eq:physical-radial-budget}. With $\frac{n_*}{12}$ as the upper bound, one deduces from \eqref{eq:physical-seed-exact-radial} and $B_j=B_1+3\sum_{i=2}^jB_i^\Delta$ that
\begin{equation*}
 \norm{B_j}_{L^1(0,\infty)}+T_1^{\frac{3}{4}}\norm{B_j}_{L^4(0,\infty)}
 \le\frac{n_*}{4}+3\cdot\frac{n_*}{12}=\frac{n_*}{2}.
\end{equation*}
In view of \eqref{eq:physical-layer-time-nesting}, sum \eqref{eq:physical-radial-gradient} for $0\le t\le T_j$. Using \eqref{eq:physical-seed-exact-radial} and $|\mathbf A-\mathbf A^{\mathsf T}|\le2|\mathbf A|$, one obtains
\begin{equation*}
 \begin{aligned}
 &|\p_{t,x}(v_j,\rho_j)|+|\nabla v_j-(\nabla v_j)^{\mathsf T}|\\
 &\le{} B_1(|x|)+\sum_{i=2}^j\big(B_i^\Delta(|x|)+2|\nabla(v_i-v_{i-1})|\big)\\
 &\le{} B_1(|x|)+3\sum_{i=2}^j B_i^\Delta(|x|)=B_j(|x|).
 \end{aligned}
\end{equation*}
This proves \eqref{eq:physical-layer-exact-radial}.

\medskip
\noindent\textbf{(2) Bounds on the largest eigenvalue and the norm of the enthalpy Hessian.}
First, we prove the upper bound \eqref{eq:physical-positive-curvature} on the largest eigenvalue. Take $2\le i\le j$. Decrease $c$ in \eqref{eq:appendix-outer-positive-increment} so that $0<c\le1$, the estimates \eqref{eq:appendix-layer-exact-correction-pointwise} and \eqref{eq:appendix-layer-exact-frequency-remainders} give
\begin{equation}\label{eq:appendix-layer-exact-curvature-increment}
 \begin{aligned}
 \lambda_{\max}\big(\nabla^2(h_i-h_{i-1})\big)
 &\le \lambda_{\max}\big(\nabla^2(h_i^a-h_{i-1})\big)+|\nabla^2(z_i)_h|_{\rm op}\\
 &\ls \ve_1^2e^{-cL_i^{\frac{1}{4}}}+C_i\lambda_i^{-1}+\lambda_i^{-N_i+D_{b_i}}\\
 &\ls \ve_1^2e^{-cL_i^{\frac{1}{4}}}.
 \end{aligned}
\end{equation}
By \eqref{eq:physical-layer-time-nesting}, layers $1$ through $i$ are all defined for $0\le t\le T_i$. Subadditivity of the largest eigenvalue yields
\begin{equation*}
 \begin{aligned}
 \lambda_{\max}(\nabla^2h_i)
 &=\lambda_{\max}\big(\nabla^2h_1+\sum_{k=2}^i\nabla^2(h_k-h_{k-1})\big)\\
 &\le\lambda_{\max}(\nabla^2h_1)+\sum_{k=2}^i\lambda_{\max}\big(\nabla^2(h_k-h_{k-1})\big).
 \end{aligned}
\end{equation*}
Using \eqref{eq:physical-seed-exact-curvature-flow-curvature} for the first term and \eqref{eq:appendix-layer-exact-curvature-increment} for each increment. Then it follows from \eqref{eq:appendix-layer-exact-exponential-tail} and the relation $T_1\ve_1=6L_1^{-498}$ in \eqref{eq:physical-seed-parameter-choice-scales} that
\begin{equation*}
 \begin{aligned}
 &T_1^2\max\big\{0,\sup_{\substack{1\le i\le j,\;0\le t\le T_i\\x\in\R^3}}
       \lambda_{\max}(\nabla^2 h_i(t,x))\big\}\\
 \le{} &C L_1^{-996}+C(T_1\ve_1)^2\sum_{k=2}^j e^{-cL_k^{\frac{1}{4}}}
 \le C L_1^{-996}\le\frac{1}{4}.
 \end{aligned}
\end{equation*}
This proves \eqref{eq:physical-positive-curvature}.

Next, we estimate the velocity gradient and the second derivatives of the enthalpy. Applying \eqref{eq:appendix-layer-radial-increment-a}, \eqref{eq:appendix-layer-exact-correction-pointwise} and \eqref{eq:appendix-layer-exact-frequency-remainders} to the velocity increment gives
\begin{equation}\label{eq:appendix-layer-exact-velocity-gradient-increment}
 \begin{aligned}
 \norm{\nabla(v_i-v_{i-1})}_{L^\infty_{t,x}}
 &\le\norm{\nabla(v_i^a-v_{i-1})}_{L^\infty_{t,x}}+\norm{\nabla(z_i)_v}_{L^\infty_{t,x}}\\
 &\ls\ve_1e^{L_i^{\frac{1}{4}}}+C_i\lambda_i^{-1}+\lambda_i^{-N_i+D_{b_i}}
 \ls\ve_1e^{L_i^{\frac{1}{4}}}.
 \end{aligned}
\end{equation}
Set $a=1$ in the first line of \eqref{eq:appendix-layer-exact-exponential-tail}, by summing \eqref{eq:appendix-layer-exact-velocity-gradient-increment} and then using \eqref{eq:physical-seed-exact-curvature-flow-gradient}, one obtains
\begin{equation*}
 \begin{aligned}
 \norm{\nabla v_i}_{L^\infty_{t,x}}
 &\le\norm{\nabla v_1}_{L^\infty([0,T_1]\times\R^3)}
       +\sum_{k=2}^i\norm{\nabla(v_k-v_{k-1})}_{L^\infty([0,T_k]\times\R^3)}\\
 &\ls\ve_1 L_1^{1000}+\ve_1 e^{L_i^{\frac{1}{4}}}\sum_{\ell=0}^{i-2}2^{-\ell}
 \ls\ve_1 e^{L_i^{\frac{1}{4}}}.
 \end{aligned}
\end{equation*}
Taking $i=j$ gives \eqref{eq:physical-layer-gradient-Hessian-bounds-velocity}.

Using $|\nabla\phi_i\otimes\nabla\phi_i|_{\rm op}=|\nabla\phi_i|^2$ in \eqref{eq:appendix-outer-hessian-leading} yields
\begin{equation*}
 \begin{aligned}
 \bigg|\frac{\nabla\phi_i\cdot((\nabla v_{i-1})\vec a_i)}{|\nabla\phi_i|^2}
       (\nabla\phi_i\otimes\nabla\phi_i)\bigg|_{\rm op}
 ={} |\nabla\phi_i\cdot((\nabla v_{i-1})\vec a_i)|
 \le |\p_{t,x}\phi_i|\,|\nabla v_{i-1}|_{\rm op}\,|\vec a_i|.
 \end{aligned}
\end{equation*}
Multiplying by $|f_{\nu_i}'(\lambda_i\phi_i)|$ and applying \eqref{eq:appendix-layer-radial-leading-factor}, by the remainder estimate in \eqref{eq:appendix-outer-hessian-leading}, together with \eqref{eq:appendix-layer-exact-correction-pointwise} and \eqref{eq:appendix-layer-exact-frequency-remainders}, one has
\begin{equation}\label{eq:appendix-layer-exact-hessian-increment}
 \begin{aligned}
 &\mathopen{}\norm{\nabla^2(h_i-h_{i-1})}_{L^\infty_{t,x}}\\
 &\le{} \mathopen{}\norm{\nabla^2(h_i^a-h_{i-1})}_{L^\infty_{t,x}}
            +\norm{\nabla^2(z_i)_h}_{L^\infty_{t,x}}\\
  &\ls{}\ve_1 e^{L_i^{\frac{1}{4}}}\norm{\nabla v_{i-1}}_{L^\infty([0,T_{i-1}]\times\R^3)}
           +C_i\lambda_i^{-1}+\lambda_i^{-N_i+D_{b_i}}\\
 &\ls{} \ve_1 e^{L_i^{\frac{1}{4}}}\norm{\nabla v_{i-1}}_{L^\infty([0,T_{i-1}]\times\R^3)}
           +\ve_1^2e^{-L_i^{\frac{1}{4}}}.
 \end{aligned}
\end{equation}
Take $i=2$ in \eqref{eq:appendix-layer-exact-hessian-increment}. Combining \eqref{eq:physical-seed-exact-curvature-flow-gradient}, the estimate for $i=1$ in \eqref{eq:physical-induction-low-derivatives} and the identity $L_2=L_1$ gives
\begin{equation*}
 \begin{aligned}
 \norm{\nabla^2h_2}_{L^\infty_{t,x}}
 &\le\norm{\nabla^2h_1}_{L^\infty([0,T_1]\times\R^3)}
       +\norm{\nabla^2(h_2-h_1)}_{L^\infty_{t,x}}\\
 &\ls\ve_1^2 L_1^C+\ve_1^2 L_1^{1000}e^{L_2^{\frac{1}{4}}}
 \ls\ve_1^2 L_1^{1000}e^{L_2^{\frac{1}{4}}}.
 \end{aligned}
\end{equation*}
This proves \eqref{eq:physical-layer-gradient-Hessian-bounds-second-layer}.

When $j\ge3$, it follows from \eqref{eq:physical-layer-lengths} and the first line of \eqref{eq:appendix-layer-exact-exponential-tail} that
\begin{equation*}
 L_1^{1000}\le e^{L_3^{\frac{1}{4}}},\quad
 \frac{e^{L_i^{\frac{1}{4}}+L_{i-1}^{\frac{1}{4}}}}{e^{L_{i+1}^{\frac{1}{4}}+L_i^{\frac{1}{4}}}}
 =e^{L_{i-1}^{\frac{1}{4}}-L_{i+1}^{\frac{1}{4}}}\le\frac{1}{2},\quad i\ge3 .
\end{equation*}
Substituting \eqref{eq:physical-layer-gradient-Hessian-bounds-velocity} into \eqref{eq:appendix-layer-exact-hessian-increment}, summing from $i=3$ onwards and then using \eqref{eq:physical-layer-gradient-Hessian-bounds-second-layer}, we have
\begin{equation*}
 \begin{aligned}
 \norm{\nabla^2h_j}_{L^\infty_{t,x}}
 &\ls\ve_1^2 L_1^{1000}e^{L_2^{\frac{1}{4}}}
        +\ve_1^2\sum_{i=3}^j e^{L_i^{\frac{1}{4}}+L_{i-1}^{\frac{1}{4}}}\\
 &\ls\ve_1^2 e^{L_j^{\frac{1}{4}}+L_{j-1}^{\frac{1}{4}}}
             \big(1+\sum_{\ell=0}^{j-3}2^{-\ell}\big)
 \ls\ve_1^2 e^{L_j^{\frac{1}{4}}+L_{j-1}^{\frac{1}{4}}}.
 \end{aligned}
\end{equation*}
Thus \eqref{eq:physical-layer-gradient-Hessian-bounds-higher-layers} holds.

\medskip
\noindent\textbf{(3) Weighted derivatives of the exact solution and the flow map.}
First, we show that $X_j(t)$ is a smooth diffeomorphism. By Lemma~\ref{lem:physical-layer-exact-properties} and \eqref{eq:physical-layer-gradient-Hessian-bounds-velocity}, the velocity $v_j$ is smooth and $v_j,\nabla v_j$ are bounded.
Denote by $Y(t,s)$ the flow of the velocity field $v_j$ from $s$ to $t$. Uniqueness of the solution to \eqref{eq:physical-flow} implies that
\begin{equation*}
 Y(t,0)=X_j(t),\quad Y(t,0)\circ Y(0,t)=Y(0,t)\circ Y(t,0)=\mathrm{id}.
\end{equation*}
The flow depends smoothly on the initial position, so $X_j(t)$ is a smooth diffeomorphism of $\R^3$ with inverse $Y(0,t)$.

Next, we estimate the weighted derivatives of the exact solution. One deduces from \eqref{gm-23}, \eqref{eq:physical-layer-newton-precision} and \eqref{eq:physical-layer-newton-iteration} that
\begin{equation*}
 \norm{z_j}_{E_{b_j+6}}\le\norm{z_j}_{\mathcal E_{\mathfrak a_\infty}}
 \le\lambda_j^{-N_j}e^{K_{b_j}G_j}\le e^{-(1+\gamma_{b_j})G_j},
\end{equation*}
hence $z_j$ satisfies \eqref{eq:physical-layer-Newton-neighborhood}.

In \eqref{eq:app2-weighted-flow-data}, take $b=v_j$, $T=T_j$ and $R=R_j$. It follows from \eqref{eq:physical-layer-radii}, \eqref{eq:physical-layer-exact-size} and \eqref{eq:appendix-layer-newton-flow-data} that
\begin{equation}\label{eq:appendix-layer-exact-flow-constants}
 \begin{aligned}
 \frac{I_0}{R_j}&\le\frac{T_j}{R_j}\norm{v_j}_{L^\infty_{t,x}}\ls\ve_1,\quad
 K+I_1\le e^{CG_j},\\
 Q_m&=\big(1+\frac{I_0}{R_j}\big)^{\frac{5}{4}}
    e^{C(m+2)^3\log(m+3)}[K(1+I_1)]^{C(m+1)}\\
 &\le e^{C(m+2)^3\log(m+3)+CG_j(m+1)}.
 \end{aligned}
\end{equation}
Decompose the exact solution according to \eqref{eq:physical-full-layer}. Taking $\mathfrak a=1$ and $\mathfrak a'=\mathfrak a_\infty$ in \eqref{gm-23} and then using \eqref{eq:physical-layer-approximate-Newton-budget} give
\begin{equation*}
 \begin{aligned}
 \norm{(v_j,h_j)}_{\mathcal E_{\mathfrak a_\infty}}
 &\le\norm{(v_j^a,h_j^a)}_{\mathcal E_{\mathfrak a_\infty}}+\norm{z_j}_{\mathcal E_{\mathfrak a_\infty}}\\
 &\le\norm{(v_j^a,h_j^a)}_{\mathcal E_1}+1\le e^{G_j}+1 .
 \end{aligned}
\end{equation*}
By \eqref{eq:seed-frequency-Sobolev-norm}, \eqref{eq:seed-correction-scale-norms-solution} and \eqref{eq:seed-allorder-norms}, with $b^*=b_j+6$ and $G_j=1+\log\lambda_j$ as in \eqref{eq:physical-layer-newton-spaces}, one obtains
\begin{equation}\label{eq:appendix-layer-exact-weighted-state-sobolev}
 \begin{aligned}
 \max_{0\le r\le2}\norm{\varpi_{R_j}\p_t^r(v_j,h_j)}_{C_tH_x^m}
 &\le\lambda_j^{m+2}\norm{(v_j,h_j)}_{E_{b_j+6+m}}\\
 &\le\lambda_j^{2m+2}(m!)^2 e^{\mathfrak a_\infty G_jm^{16}}(e^{G_j}+1)\\
 &\le(m!)^2e^{C_{b_j}G_j(1+m^{16})}.
 \end{aligned}
\end{equation}
Expand $\nabla^m f$ by using the tensor operator norm specified at the beginning of Section~\ref{sec:preliminaries}. The sum of the absolute values of the coefficients in this expansion is at most
\begin{equation*}
 \big(\sup_{|\xi|=1}\sum_{a=1}^3|\xi_a|\big)^m
 \le \big(\sup_{|\xi|=1}\sqrt{3}\,|\xi|\big)^m=3^{\frac{m}{2}}.
\end{equation*}
In \eqref{eq:app2-weighted-scaled-sobolev-equivalence} and \eqref{eq:app2-scaled-embedding}, take $\lambda=1$ and $R=R_j$, and in the latter take $b=2$ and $\alpha=0$. The bounds \eqref{eq:appendix-layer-exact-weighted-state-sobolev} and \eqref{eq:app2-derivative-shift} yield the following weighted derivative estimates for the velocity and enthalpy.
\begin{equation}\label{gm-30}
 \begin{aligned}
 &\mathopen{}\max_{0\le r\le2}\sup_{0\le t\le T_j}\max\big\{
    \sum_{|\alpha|=m}\norm{\varpi_{R_j}\nabla^\alpha\p_t^r(v_j,h_j)(t)}_{L^2_x},
    \norm{\varpi_{R_j}\nabla^m\p_t^r(v_j,h_j)(t)}_{L^\infty_x}\big\}\\
&\ls{} 3^{\frac{m}{2}}\max_{0\le r\le2}\sum_{|\alpha|=m}
    \norm{\varpi_{R_j}\nabla^\alpha\p_t^r(v_j,h_j)}_{C_t H_x^2}\\
 &\le{} e^{C(m+3)\log(m+4)}\max_{0\le r\le2}\norm{\varpi_{R_j}\p_t^r(v_j,h_j)}_{C_tH_x^{m+2}}\\
 &\le{} (m!)^2e^{C_{b_j}G_j(1+m^{16})}.
 \end{aligned}
\end{equation}

Next, we estimate the spatial derivatives of the flow map and the compositions of the derivatives of the velocity and enthalpy with the flow map. For $Y(t,0)$ and $Y(0,t)$, use \eqref{eq:app2-weighted-flow-displacement} to estimate the displacement and \eqref{eq:app2-weighted-flow-jets} to estimate the derivative matrix and its inverse. Thus, for
\begin{equation*}
 f\in\big\{X_j-\mathrm{id},\,X_j^{-1}-\mathrm{id},\,\nabla_y X_j-\mathbf I_3,\,
                 (\nabla_yX_j)^{-1}-\mathbf I_3\big\},
\end{equation*}
one obtains from \eqref{eq:app2-weighted-scaled-sobolev-equivalence}, \eqref{eq:appendix-layer-exact-flow-constants} and \eqref{eq:appendix-layer-exact-weighted-state-sobolev}, using \eqref{eq:appendix-layer-newton-fixed-scales} to estimate $T_j$ and \eqref{eq:app2-derivative-shift} to handle derivatives of order $m+1$,
\begin{equation}\label{eq:appendix-layer-exact-weighted-flow-spatial}
 \begin{aligned}
 \mathopen{}\sup_{0\le t\le T_j}\|\varpi_{R_j} f(t)\|_{H_x^m}
 \le{} &e^{C(m+1)\log(m+2)}Q_m\int_0^{T_j}
       \big(\norm{\varpi_{R_j}v_j(\tau)}_{L^2_x}
          +\norm{\varpi_{R_j}\nabla v_j(\tau)}_{H_x^m}\big)\dd\tau\\
 \le{} &(m!)^2 e^{C_{b_j}G_j(1+m^{16})}.
 \end{aligned}
\end{equation}
For $f=v_j,h_j$ and $0\le k\le2$, it follows from \eqref{eq:app2-weighted-scaled-sobolev-equivalence}, \eqref{eq:appendix-layer-exact-weighted-state-sobolev} and \eqref{eq:app2-derivative-shift} that
\begin{equation*}
 \begin{aligned}
 \|\varpi_{R_j}\nabla^k f\|_{C_tH_x^m}
 &\le e^{C(m+k+1)\log(m+k+2)}\norm{\varpi_{R_j} f}_{C_tH_x^{m+k}}\\
 &\le(m!)^2 e^{C_{b_j}G_j(1+m^{16})}.
 \end{aligned}
\end{equation*}
Substituting $\nabla^k f(t)$ and $Y(t,0)$ into \eqref{eq:app2-weighted-flow-composition}, and combining \eqref{eq:appendix-layer-newton-fixed-scales}, \eqref{eq:appendix-layer-exact-flow-constants}, \eqref{eq:appendix-layer-exact-weighted-state-sobolev} and \eqref{gm-30} give the composition estimate
\begin{equation}\label{eq:appendix-layer-exact-weighted-composed-state}
 \begin{aligned}
 &\mathopen{}\sup_{0\le t\le T_j}\|\varpi_{R_j}\big((\nabla^k f(t))\circ X_j(t)\big)\|_{H_x^m}\\
 &\le{} Q_m\big(\|\varpi_{R_j}\nabla^k f\|_{C_tH_x^m}
    +\|\nabla^{k+1}f\|_{L^\infty_{t,x}}
       \int_0^{T_j}\|\varpi_{R_j}v_j(\tau)\|_{H_x^m}\dd\tau\big)\\
 &\le{} (m!)^2e^{C_{b_j}G_j(1+m^{16})}.
 \end{aligned}
\end{equation}

Finally, we estimate the time derivatives of the flow map and its inverse to prove \eqref{eq:physical-layer-inductive-derivative-class}. In view of \eqref{eq:physical-vh} and \eqref{eq:physical-flow}, differentiation along the flow yields
\begin{equation*}
	\p_t X_j=v_j\circ X_j,\quad
	\p_t^2X_j=\big(\p_t v_j+(v_j\cdot\nabla)v_j\big)\circ X_j=-(\nabla h_j)\circ X_j .
\end{equation*}
In \eqref{eq:appendix-layer-exact-weighted-composed-state}, take $(f,k)=(v_j,0), (h_j,1)$ in turn.
By \eqref{eq:app2-weighted-scaled-sobolev-equivalence} and \eqref{eq:app2-derivative-shift}, one obtains
\begin{equation*}
	\begin{aligned}
		&\max_{\substack{1\le r\le2\\0\le k\le1}}\sup_{0\le t\le T_j}
		\|\varpi_{R_j}\nabla_y^k\p_t^r X_j(t)\|_{H_x^m}\\
		\le{}&e^{C(m+2)\log(m+3)}\sup_{0\le t\le T_j}
		\big(\norm{\varpi_{R_j}(v_j(t)\circ X_j(t))}_{H_x^{m+1}}
		+\norm{\varpi_{R_j}((\nabla h_j)(t)\circ X_j(t))}_{H_x^{m+1}}\big)\\
		\le{}&(m!)^2 e^{C_{b_j}G_j(1+m^{16})}.
	\end{aligned}
\end{equation*}
Differentiating $(\nabla_yX_j)^{-1}\nabla_yX_j=\mathbf I_3$ in time, then the identity \eqref{eq:physical-gradient} and the calculation in \eqref{eq:appendix-seed-exact-flow-time-identities} give
\begin{equation*}
	\begin{aligned}
		\p_t\big((\nabla_yX_j)^{-1}\big)
		&=-(\nabla_yX_j)^{-1}\big((\nabla v_j)\circ X_j\big),\\
		\p_t^2\big((\nabla_yX_j)^{-1}\big)
		&=(\nabla_yX_j)^{-1}
		\big(2\big((\nabla v_j)\circ X_j\big)^2+(\nabla^2 h_j)\circ X_j\big).
	\end{aligned}
\end{equation*}
Differentiating $X_j^{-1}(t,X_j(t,y))=y$ and then differentiating once more in time at fixed $x$ yields
\begin{equation*}
	\begin{aligned}
		\p_tX_j^{-1}&=-(\nabla_xX_j^{-1})v_j,\\
		\p_t^2X_j^{-1}
		&=\nabla_x\big((\nabla_xX_j^{-1})v_j\big)v_j-(\nabla_xX_j^{-1})\p_t v_j\\
		&=\nabla_x^2(X_j^{-1}-\mathrm{id})[v_j,v_j]
		+(\nabla_xX_j^{-1})\big((\nabla v_j)v_j-\p_t v_j\big).
	\end{aligned}
\end{equation*}
For a constant $g_0$, arguing as in the proof of \eqref{eq:appendix-seed-exact-weighted-flow-product}, one deduces from \eqref{eq:app2-sobolev-product} and \eqref{eq:app2-weighted-scaled-sobolev-equivalence} that
\begin{equation*}
	\begin{aligned}
		\norm{\varpi_{R_j}fg}_{H_x^m}
		&\le |g_0|\norm{\varpi_{R_j}f}_{H_x^m}+\norm{(\varpi_{R_j}f)(g-g_0)}_{H_x^m}\\
		&\le e^{C(m+3)^2\log(m+4)}\norm{\varpi_{R_j}f}_{H_x^{m+2}}
		\big(|g_0|+\norm{\varpi_{R_j}(g-g_0)}_{H_x^{m+2}}\big).
	\end{aligned}
\end{equation*}
Taking $g=v_j$ and $g_0=0$ for each of the two velocity factors in turn and then taking the supremum over $t$ gives
\begin{equation*}
	\begin{aligned}
		&\sup_{0\le t\le T_j}
		\|\varpi_{R_j}\big(\nabla_x^2(X_j^{-1}-\mathrm{id})[v_j,v_j]\big)(t)\|_{H_x^m}\\
		\le{}&e^{C(m+5)^2\log(m+6)}\sup_{0\le t\le T_j}
		\|\varpi_{R_j}\nabla_x^2(X_j^{-1}(t)-\mathrm{id})\|_{H_x^{m+4}}
		\sup_{0\le t\le T_j}\norm{\varpi_{R_j}v_j(t)}_{H_x^{m+4}}^2.
	\end{aligned}
\end{equation*}
For the matrix factor, by taking $g_0=\mathbf I_3$, the estimate for $(\nabla_y X_j)^{-1}-\mathbf I_3$ follows from \eqref{eq:appendix-layer-exact-weighted-flow-spatial}.
For the inverse flow map $X_j^{-1}$, one obtains from \eqref{eq:app2-weighted-scaled-sobolev-equivalence} that
\begin{equation*}
	\begin{aligned}
		&\sup_{0\le t\le T_j}
		\|\varpi_{R_j}(\nabla_x X_j^{-1}(t)-\mathbf I_3)\|_{H_x^m}\\
		={}&\sup_{0\le t\le T_j}
		\|\varpi_{R_j}\nabla_x(X_j^{-1}(t)-\mathrm{id})\|_{H_x^m}\\
		\le{}&e^{C(m+2)\log(m+3)}\sup_{0\le t\le T_j}
		\|\varpi_{R_j}(X_j^{-1}(t)-\mathrm{id})\|_{H_x^{m+1}}.
	\end{aligned}
\end{equation*}
The two product estimates require derivatives of order at most $m+4$. Including the second spatial derivatives of the inverse flow map $X_j^{-1}$ raises this order to at most $m+6$. Note that
\begin{equation*}
	\log((m+6)!)\le(m+6)\log(m+6),\quad (m+6)^{16}\le7^{16}(1+m^{16}),
\end{equation*}
and each term contains at most three factors. Hence, by \eqref{eq:appendix-layer-exact-weighted-state-sobolev}, \eqref{eq:appendix-layer-exact-weighted-flow-spatial} and \eqref{eq:appendix-layer-exact-weighted-composed-state}, for each $f$ in \eqref{eq:physical-layer-inductive-derivative-class}, one obtains
\begin{equation}\label{eq:appendix-layer-exact-weighted-time-sobolev}
	\begin{aligned}
		\max_{0\le r\le2}\sup_{0\le t\le T_j}\norm{\varpi_{R_j}\p_t^r f(t)}_{H_x^m}
		&\le ((m+6)!)^6e^{C_{b_j}G_j(1+(m+6)^{16})}\\
		&\le (m!)^2e^{C_{b_j}G_j(1+m^{16})}.
	\end{aligned}
\end{equation}
As in \eqref{gm-30}, applying \eqref{eq:app2-weighted-scaled-sobolev-equivalence} and \eqref{eq:app2-scaled-embedding} to each component,
using also \eqref{eq:appendix-layer-exact-weighted-time-sobolev}, \eqref{eq:app2-derivative-shift} and $G_j\ge1$, one obtains for $0\le r\le2$
\begin{equation*}
	\begin{aligned}
		&\sup_{0\le t\le T_j}\|\varpi_{R_j}\nabla^m\p_t^r f(t)\|_{L_x^2\cap L_x^\infty}\\
		\ls{}&3^{\frac{m}{2}}\sup_{0\le t\le T_j}\sum_{|\alpha|=m}
		\norm{\varpi_{R_j}\nabla^\alpha\p_t^r f(t)}_{H_x^2}\\
		\le{}&e^{C(m+3)\log(m+4)}\sup_{0\le t\le T_j}
		\norm{\varpi_{R_j}\p_t^r f(t)}_{H_x^{m+2}}\\
		\le{}&e^{C(m+3)\log(m+4)}((m+2)!)^2
		e^{C_{b_j}G_j(1+(m+2)^{16})}\\
		\le{}&(m!)^2 e^{C(1+C_{b_j})G_j(1+m^{16})}.
	\end{aligned}
\end{equation*}
For each fixed $b\ge b_1$ and $N=N(b)$, the coefficient $C(1+C_b)$ in the exponent above is independent of $m,j,L_1$.
When applying Lemma~\ref{lem:physical-layer-newton-parameters}, we first take $C'_{b,N(b)}\ge C(1+C_b)$ in \eqref{eq:appendix-layer-newton-preassigned-frequency} and then choose $b_j$ according to \eqref{eq:physical-layer-order-choice}.
\begin{samepage}
	It follows from $C(b)\ge C'_{b,N(b)}$, \eqref{eq:physical-outer-scales}, \eqref{eq:physical-layer-newton-spaces} and \eqref{eq:physical-layer-order-choice} that
	\begin{equation*}
		\begin{aligned}
			C(1+C_{b_j})G_j
			&\le C(b_j)(1+L_j^{\frac{3}{8}})\\
			&\le L_j^{\frac{1}{16}}(1+L_j^{\frac{3}{8}})
			\le 2L_j^{\frac{7}{16}} .
		\end{aligned}
	\end{equation*}
	Substitution into the above $L_x^2\cap L_x^\infty$ estimate gives \eqref{eq:physical-layer-inductive-derivative-class}.\qedhere
\end{samepage}
\end{proof}

\subsection{Proof of Lemma~\ref{lem:physical-history-small}}\label{subsec:appendix-proof-physical-history-small}

\begin{proof}
\noindent\textbf{(1) Spatial derivatives of the oscillatory terms.}
In \eqref{eq:physical-layer-amplitude-propagator}, the positive function $g_j$ controls the growth of the amplitude. To estimate the oscillatory terms, we first determine its values on $[0,t_{j-1}]$. By \eqref{eq:appendix-layer-scalar-equation} and the construction in Lemma~\ref{lem:physical-layer-amplitude-geometry} \textup{(iv)},
\begin{equation*}
 g_j(t)=V_\gamma(\tau_j(t))\quad(t_{j-1}\le t\le T_j),\quad
 g_j(t_{j-1})=V_\gamma(0)=1 .
\end{equation*}
In what follows, take $0\le t\le t_{j-1}$. When $j=2$, the only time is $t=t_1=0$. When $j\ge3$, set $g_j(t)=1$ according to the convention preceding \eqref{eq:appendix-layer-curvature-profile-derivatives}.
The definition \eqref{eq:physical-periodic-profile}, the orthogonality in \eqref{eq:physical-layer-amplitude-equation-orthogonality} and the first order term in \eqref{eq:physical-layer-finite-expansion} give $K_{1,j}=V_{1,j}$ and $\overline{V_{1,j}}=P_{1,j}=0$.
Fix $0\le b\le b_j$. Taking $\ell=0$ in \eqref{eq:appendix-outer-profile-jets} and using $\varpi_{R_{{\rm mean},j}}\ge1$ and $A_jg_j(t)=A_j$ yield
\begin{equation*}
 \max_{|\mu|+k\le b+1}\|\nabla_x^\mu\p_\theta^k(K_{n,j}+P_{n,j})(t)\|_{L^2_{x,\theta}}
 \le C_j A_j,\quad 1\le n\le N_j.
\end{equation*}
For fixed $t$, take $p=2$ and $q=0$ in \eqref{eq:app2-phase-graph-jets}. Evaluation along $\theta=\lambda_j\phi_j$ requires one additional angular derivative and spatial derivatives of the phase of order at most $b$.
Use \eqref{eq:appendix-outer-coefficient-derivatives} to estimate the phase derivatives and \eqref{eq:appendix-outer-profile-jets} to estimate the profile derivatives. Thus, for $|\alpha|\le b$, the oscillatory terms satisfy
\begin{equation}\label{eq:appendix-layer-history-phase-evaluation}
 \begin{aligned}
 &\norm{\nabla_x^\alpha[(K_{n,j}+P_{n,j})(t,\cdot,\lambda_j\phi_j(t,\cdot))]}_{L^2_x}\\
 &\le{}C_j\lambda_j^{|\alpha|}
  \max_{|\mu|+k\le|\alpha|+1}\|\nabla_x^\mu\p_\theta^k(K_{n,j}+P_{n,j})(t)\|_{L^2_{x,\theta}}\\
 &\le{}C_j A_j\lambda_j^{|\alpha|},\quad 1\le n\le N_j.
 \end{aligned}
\end{equation}

\medskip
\noindent\textbf{(2) $H^b$ estimates for the individual terms.}
Next, we estimate the oscillatory terms, the mean terms and the correction in turn. Summing \eqref{eq:appendix-layer-history-phase-evaluation} over $|\alpha|\le b$ and then using $\lambda_j\ge2$ give
\begin{equation}\label{eq:appendix-layer-history-oscillatory-increment}
 \begin{aligned}
  &\|\sum_{n=1}^{N_j}\lambda_j^{-n}
        (K_{n,j}+P_{n,j})(t,\cdot,\lambda_j\phi_j(t,\cdot))\|_{H^b_x}\\
 &\le{}\sum_{n=1}^{N_j}\lambda_j^{-n}
         \norm{(K_{n,j}+P_{n,j})(t,\cdot,\lambda_j\phi_j(t,\cdot))}_{H^b_x}\\
 &\le{}C_j A_j\lambda_j^b\sum_{n=1}^{N_j}\lambda_j^{-n}
 \le 2C_j A_j\lambda_j^{b-1}.
 \end{aligned}
\end{equation}
The mean terms start at $n=2$. Setting $k=\ell=0$ in \eqref{eq:appendix-outer-profile-jets} and summing over $|\mu|\le b$, one obtains
\begin{equation}\label{eq:appendix-layer-history-mean-increment}
\|\sum_{n=2}^{N_j}\lambda_j^{-n}\overline{V_{n,j}}(t)\|_{H^b_x}
 \le C_j\sum_{n=2}^{N_j}\lambda_j^{-n}\le 2C_j\lambda_j^{-2}.
\end{equation}
Applying the Leibniz formula to $z_j=\varpi_{R_j}^{-1}(\varpi_{R_j}z_j)$ and using \eqref{eq:app2-weight-relative-derivatives} and \eqref{eq:physical-layer-exact-correction-bounds} yield the bound on the correction
\begin{equation}\label{eq:appendix-layer-history-correction-increment}
 \begin{aligned}
 \norm{z_j(t)}_{H^b_x}
 &\le C_j\norm{\varpi_{R_j}z_j(t)}_{H^b_x}
 \le C_j\norm{\varpi_{R_j}z_j(t)}_{H_x^{b_j+6}}
 \le C_j\lambda_j^{-b_j-20}.
 \end{aligned}
\end{equation}

\medskip
\noindent\textbf{(3) Summation of the increments.}
Finally, we add the three upper bounds to prove \eqref{eq:physical-history-small}. In view of \eqref{eq:appendix-layer-newton-preassigned-frequency} and \eqref{eq:physical-layer-order-choice}, the constants above up to order $b_j+1$ are all included in $C_j$ in \eqref{eq:physical-layer-frequency-cost}, so $\log C_j\le C L_j^{\frac{5}{16}}$.
By \eqref{eq:physical-layer-amplitude-comparison}, one has $A_j\le C_j e^{-d_{\rm dec}L_j^{\frac{15}{32}}}$, then it follows from \eqref{eq:physical-outer-scales}, \eqref{eq:physical-layer-order-choice} and $b\le b_j$ that
\begin{equation}\label{eq:appendix-layer-history-oscillatory-small}
 \begin{aligned}
  \log(C_j A_j\lambda_j^b)
  &\le -d_{\rm dec}L_j^{\frac{15}{32}}+C L_j^{\frac{5}{16}}+bL_j^{\frac{3}{8}}\\
  &\le -d_{\rm dec}L_j^{\frac{15}{32}}+C L_j^{\frac{5}{16}}+L_j^{\frac{7}{16}}\le -\frac{d_{\rm dec}}{2}L_j^{\frac{15}{32}},
 \end{aligned}
\end{equation}
where $\frac{5}{16}<\frac{7}{16}<\frac{15}{32}$. Similarly, \eqref{eq:physical-outer-scales} gives
\begin{equation}\label{eq:appendix-layer-history-constant-small}
 C_j\lambda_j^{-1}\le e^{C L_j^{\frac{5}{16}}-L_j^{\frac{3}{8}}}
 \le e^{-\frac{1}{2}L_j^{\frac{3}{8}}}.
\end{equation}
Substituting \eqref{eq:physical-layer-profile-decomposition} into \eqref{eq:physical-full-layer} and estimating the three terms
there by \eqref{eq:appendix-layer-history-oscillatory-increment}, \eqref{eq:appendix-layer-history-mean-increment} and \eqref{eq:appendix-layer-history-correction-increment}, respectively; using also \eqref{eq:appendix-layer-history-oscillatory-small} and \eqref{eq:appendix-layer-history-constant-small}, one obtains
\begin{equation*}
 \begin{aligned}
 &\sup_{0\le t\le t_{j-1}}\big(\norm{(v_j-v_{j-1})(t)}_{H_x^b}
    +\norm{(h_j-h_{j-1})(t)}_{H_x^b}\big)\\
 &\le{}2C_j A_j\lambda_j^{b-1}+2C_j\lambda_j^{-2}+C_j\lambda_j^{-b_j-20}\\
 &\le{}\lambda_j^{-1}\big(2e^{-\frac{d_{\rm dec}}{2}L_j^{\frac{15}{32}}}
                         +3e^{-\frac{1}{2}L_j^{\frac{3}{8}}}\big)
 \le\lambda_j^{-1}.
 \end{aligned}
\end{equation*}
Due to $L_j\ge L_1$, by taking $L_1$ sufficiently large, then \eqref{eq:physical-history-small} is proved for all $j\ge2$ and $0\le b\le b_j$.
\end{proof}

\section{Notations}\label{sec:notations}

\smallskip
\noindent\textbf{Basic notation and operators}\par\nobreak
\begin{description}[nosep]
	\item[$\blacktriangleright$] $\p=(\p_t,\nabla)=(\p_t,\p_1,\p_2,\p_3)$.
	\item[$\blacktriangleright$] $\nabla^a=\p_1^{a_1}\p_2^{a_2}\p_3^{a_3}$, where $a\in\N_0^3$ and $\N_0=\N\cup\{0\}$.
	\item[$\blacktriangleright$] For $m\in\N_0$, $\nabla^m f$ is the tensor of spatial derivatives of $f$ of order $m$,
	with components $(\nabla^m f)_{i_1\cdots i_m}=\p_{i_1}\cdots\p_{i_m}f$
	($i_1,\ldots,i_m\in\{1,2,3\}$), where $\nabla^0 f=f$.
	\item[$\blacktriangleright$] For a tensor $\mathbf A$ of order $k$ ($k\ge 1$), $\ds
	\abs{\mathbf A}_{\mathrm{op}}
	=\sup_{\abs{z_1}=\cdots=\abs{z_k}=1}
	\abs{\mathbf A[z_1,\ldots,z_k]}$.
	
	\item[$\blacktriangleright$] For a tensor $\mathbf A$ of order $k$ ($k\ge 1$), $\ds
	\norm{\mathbf A}_{L^\infty(\R^3)}
	=\operatorname*{ess\,sup}_{x\in\R^3}
	\abs{\mathbf A(x)}_{\mathrm{op}}$.
	
	\item[$\blacktriangleright$] $\ds
	\norm{\mathbf A}_{H^s(\R^3)}
	=\sum_{\iota\in\mathcal I}\norm{A_\iota}_{H^s(\R^3)}$,
	where $\mathbf A=(A_\iota)_{\iota\in\mathcal I},\ s\in\R$.
	
	\item[$\blacktriangleright$] $\ds
	\norm{\nabla^m \mathbf A}_{H^s(\R^3)}
	=
	\sum_{\substack{\alpha\in\N_0^3\\|\alpha|=m}}
	\norm{\nabla^\alpha\mathbf A}_{H^s(\R^3)}
	=
	\sum_{\substack{\alpha\in\N_0^3\\|\alpha|=m}}
	\sum_{\iota\in\mathcal I}
	\norm{\nabla^\alpha A_\iota}_{H^s(\R^3)}$.

	\item[$\blacktriangleright$] The spatial derivative matrix of a vector field is given by $(\nabla v)_{ij}=\p_jv^i$.
	\item[$\blacktriangleright$] $\Div v=\nabla\cdot v$, $\curl v=\nabla\times v$, $\Delta=\sum_{i=1}^3\p_i^2$.
	\item[$\blacktriangleright$] $\mathbf{I},\mathbf{I}_3,\mathbf{I}_4$ denote identity matrices, and $e_i$ is the $i$-th standard basis vector.
	\item[$\blacktriangleright$] For a matrix $\mathbf{A}$, $\mathbf{A}^{\mathsf T}$ denotes its transpose, and $\operatorname{sym}\mathbf{A}=(\mathbf{A}+\mathbf{A}^{\mathsf T})/2$.
	\item[$\blacktriangleright$] For real symmetric matrices, $\mathbf{A}\le \mathbf{B}$ means that $\mathbf{B}-\mathbf{A}$ is positive semidefinite.
	\item[$\blacktriangleright$] The notation $f\ls_\alpha g$ means $f\le C_\alpha g$, with the dependence of the constant specified by the subscript and the corresponding statement.
\end{description}

\smallskip
\noindent\textbf{Equations and state variables}\par\nobreak
\begin{description}[nosep]
	\item[$\blacktriangleright$] $v,\rho$ are the velocity and density in \eqref{eq:intro-euler-cauchy}, and $h=(1-\rho^{-2})/2$.
	\item[$\blacktriangleright$] $D=\p_t+v\cdot\nabla$, $D_i=\p_t+v_i\cdot\nabla$.
	\item[$\blacktriangleright$] $(v_0,h_0)$ is the exact solution at layer~0 with initial data \eqref{eq:physical-base-data}. For $j\ge 1$,
	the exact solution $(v_j,h_j)$ at layer $j$ is defined by \eqref{eq:physical-exact-correction} for the first layer and \eqref{eq:physical-full-layer} for the subsequent layers.
	The approximate solution $(v_j^a,h_j^a)$ at layer $j$ is defined by \eqref{eq:approx-1} for the first layer and \eqref{eq:physical-layer-finite-expansion} for the subsequent layers.
	\item[$\blacktriangleright$] $(v_\infty,h_\infty)=\lim_{i\to\infty}(v_i,h_i)$, with convergence as in \eqref{eq:physical-reference-regularity}.
	\item[$\blacktriangleright$] $\rho_i=(1-2h_i)^{-1/2}$, $\rho_i^a=(1-2h_i^a)^{-1/2}$, $\rho_\infty=(1-2h_\infty)^{-1/2}$.
	\item[$\blacktriangleright$] $(v_{\rm ini},h_{\rm ini},\rho_{\rm ini})=(v,h,\rho)|_{t=0}$.
\end{description}

\smallskip
\noindent\textbf{Parameters at each layer}\par\nobreak
\begin{description}[nosep]
	\item[$\blacktriangleright$] $\ve_1=\lambda_1^{-(s+10+s/\eta)}$ is a small parameter.
	\item[$\blacktriangleright$] $L_1\ge2$ is a large parameter, $L_2=L_1$ and $L_{j+1}=L_j^2$ ($j\ge2$).
	\item[$\blacktriangleright$] The oscillation frequencies are $\lambda_1=L_1^\Lambda$ and $\lambda_j=e^{L_j^{3/8}}$ ($j\ge2$). The exponent $\Lambda=\underline\Lambda(N_1,b_1+6)$ is sufficiently large and is chosen as in \eqref{eq:seed-Newton-final-choices}.
	\item[$\blacktriangleright$] The lower bound $\underline\lambda_j(N_j,b_j)$ on the frequency at layer $j$ is given at the beginning of Section~\ref{subsec:physical-layer-approximate-properties}.
	\item[$\blacktriangleright$] The scales of the periodic profiles are $\nu_1=L_1^{-1010}$ and $\nu_j=e^{-8L_j^{1/4}}$ ($j\ge2$).
	\item[$\blacktriangleright$] The truncation orders $N_1,N_j$ are chosen as in \eqref{eq:seed-Newton-final-choices} and \eqref{eq:physical-layer-order-choice}, respectively.
	\item[$\blacktriangleright$] $b_1=\lceil s\rceil+20$, and $b_j$ is chosen as in \eqref{eq:physical-layer-order-choice}.
	\item[$\blacktriangleright$] $t_1=0$, and the subsequent target times $t_j$ in the main text are given by \eqref{eq:physical-target-time}.
	\item[$\blacktriangleright$] $T_0=T_1=6\ve_1^{-1}L_1^{-498}$, and $T_j$ ($j\ge2$) is given by \eqref{eq:physical-time-interval-choices}.
	\item[$\blacktriangleright$] $T_\infty=\lim_{j\to\infty}t_j=\lim_{j\to\infty}T_j$, and $T_{\max}$ is the maximal time of smooth existence of the solution.
	\item[$\blacktriangleright$] $R_1=\ve_1^{-2}$, and the subsequent spatial weight radii $R_j$ are chosen as in \eqref{eq:physical-layer-radii}.
	\item[$\blacktriangleright$] $R_{{\rm mean},j}$ is defined above Lemma \ref{lem:physical-layer-mean-weighted-right-inverse}.
	\item[$\blacktriangleright$] $G_1=1+\log\lambda_1+\log\ve_1^{-1}$, $G_j=1+\log\lambda_j$ ($j\ge2$).
\end{description}

\smallskip
\noindent\textbf{Weighted spaces and Gevrey estimates}\par\nobreak
\begin{description}[nosep]
	\item[$\blacktriangleright$] In the proofs, $L^p_x,H^b_x$ are taken over $\R^3$. The time interval is specified separately.
	\item[$\blacktriangleright$] $\varpi_R(x)=\langle x/R\rangle^{5/4}$, $\langle x\rangle=(1+|x|^2)^{1/2}$.
	\item[$\blacktriangleright$] $\norm f_{H_\lambda^b}=\norm{(1-\lambda^{-2}\Delta)^{b/2}f}_{L_x^2}$.
	\item[$\blacktriangleright$] $H_{\lambda,\varpi}^b=\{f:\varpi_R f\in H_\lambda^b\}$, with norm $\norm{\varpi_R f}_{H_\lambda^b}$.
	\item[$\blacktriangleright$] $E_b,F_b$ are defined in \eqref{eq:seed-correction-scale-norms}. In $E_b^0,F_b^0$, the vector component is odd and the scalar component is even. In $E_b^0$, the scalar component must also have zero initial value.
	\item[$\blacktriangleright$] The weighted normed spaces $\mathcal E_{\mathfrak a},\mathcal F_{\mathfrak a}$ are defined in \eqref{eq:seed-allorder-norms}.
	$\mathcal E_{\mathfrak a}^0=\mathcal E_{\mathfrak a}\cap E_{b^*}^0$, $\mathcal F_{\mathfrak a}^0=\mathcal F_{\mathfrak a}\cap F_{b^*}^0$.
	\item[$\blacktriangleright$] The Gevrey norm $\norm{\cdot}_{\mathfrak G_r}$ is defined in \eqref{eq:app-gevrey-norm}.
\end{description}

\smallskip
\noindent\textbf{Phase, amplitude and expansion}\par\nobreak
\begin{description}[nosep]
	\item[$\blacktriangleright$] $\theta$ is the periodic angular variable, $\theta\in\T=\R/(2\pi\Z)$.
	\item[$\blacktriangleright$] $\overline V=(2\pi)^{-1}\int_0^{2\pi}V(\theta)\dd\theta$ is the angular average.
	\item[$\blacktriangleright$] For a periodic function $V$ with zero average, $\p_\theta(\p_\theta^{-1}V)=V$ and $\overline{\p_\theta^{-1}V}=0$.
	\item[$\blacktriangleright$] $\chi_0$ is defined in \eqref{eq:physical-base-cutoff}, and $\chi_{\rm osc}(x)=\chi_0(4x)$.
	\item[$\blacktriangleright$] The periodic profile $f_\nu$ is defined in \eqref{eq:physical-periodic-profile}, with $\nu=\nu_1,\nu_j$ at the respective layers.
	\item[$\blacktriangleright$] $\phi_1(t,x)=e_1\cdot X_0^{-1}(t,x)$, and $\phi_j$ ($j\ge2$) is given by \eqref{eq:physical-layer-phase}.
	\item[$\blacktriangleright$] The amplitudes $\vec a_1,\vec a_j$ are given by \eqref{eq:physical-amplitude-2} and \eqref{eq:physical-layer-amplitude}, respectively.
	The unnormalized amplitude $\vec{\mathrm a}_j$ satisfies \eqref{eq:physical-ray-system}, and the normalization factor $A_j$ is given in \eqref{eq:physical-alpha}.
	\item[$\blacktriangleright$] For the frame $p_i^{\rm fr},q_i^{\rm fr},n_i^{\rm fr}$ at the origin, see \eqref{eq:physical-seed-frame} and \eqref{eq:physical-frame}.
	\item[$\blacktriangleright$] $\mathfrak s_i(t)=\nu_i^{-1}|\vec a_i(t,0)|\,|\nabla\phi_i(t,0)|$ is the shear coefficient at the origin.
	\item[$\blacktriangleright$] The error matrices $\mathbf{E}_1,\mathbf{E}_j$ are given in \eqref{eq:physical-seed-center} and \eqref{eq:physical-center-update}, respectively.
	\item[$\blacktriangleright$] The coupling coefficients $\alpha_j,\beta_j$ are defined by \eqref{eq:physical-a-beta}.
	\item[$\blacktriangleright$] $V_{n,i}=(u_{n,i},\sigma_{n,i})$ is the profile in \eqref{eq:approx-1} and \eqref{eq:physical-layer-finite-expansion}.
	\item[$\blacktriangleright$] The columns of $\mathbf{M}_j^\perp$ form an orthonormal basis of $(\nabla\phi_j(0,0))^\perp$, and $\mathbf M_j=\nabla_yX_{j-1}\mathbf{M}_j^\perp$.
\end{description}

\smallskip
\noindent\textbf{Residual and right inverse of the linearization}\par\nobreak
\begin{description}[nosep]
	\item[$\blacktriangleright$] The residual map $\cN=(\cN_v,\cN_h)$ is defined in \eqref{eq:physical-residual-map}.
	\item[$\blacktriangleright$] $\cL_0=\cN'(v_0,h_0)$, $\cL_{j-1}=\cN'(v_{j-1},h_{j-1})$.
	\item[$\blacktriangleright$] Each of $V,W$ is a pair consisting of a vector and a scalar. The bilinear operator $\cB(V,W)$ is defined in \eqref{eq:physical-bilinear}.
	\item[$\blacktriangleright$] $e=\cN_v(v,h)$, $\mathfrak m=\rho^2\cN_h(v,h)$.
	\item[$\blacktriangleright$] $\mathbf{\Omega}=\nabla v-(\nabla v)^{\mathsf T}$, $\widetilde{\mathbf{H}}=\nabla^2h+\mathfrak m\nabla v-\nabla e$.
	\item[$\blacktriangleright$] $K_1^a,K_j^a$ are taken from \eqref{eq:seed-effective-curvature-margin} and \eqref{eq:physical-layer-approximate-effective-curvature}, respectively.
	\item[$\blacktriangleright$] The radial envelopes $B_1^a,B_j^a$ are given in \eqref{eq:seed-approximate-radial-envelope} and \eqref{eq:physical-layer-approximate-radial}, and $B_1$ is given in \eqref{eq:physical-seed-exact-radial}. One has $B_j=B_1+3\sum_{i=2}^j B_i^\Delta$, with $B_i^\Delta$ as in \eqref{eq:physical-induction-radial-increments}.
	\item[$\blacktriangleright$] The potential operator $\Psi_\rho$ is defined by \eqref{eq:seed-linear-mass-projection}, and $\psi=\Psi_\rho[w]$.
	\item[$\blacktriangleright$] The unweighted right inverse $\cG^\rho_{(v,h)}$ is defined in \eqref{eq:seed-linear-density-inverse}.
	\item[$\blacktriangleright$] The right inverse $\cG_j^{\rm mean}$ for the mean is defined above \eqref{eq:physical-layer-mean-right-inverse}.
	\item[$\blacktriangleright$] The weighted right inverse $\cG_1(z)$ is defined by \eqref{eq:seed-linear-inverse-definition}. For $\cG_j(z)$, see \eqref{eq:physical-layer-uniform-linear-inverse}.
\end{description}

\smallskip
\noindent\textbf{Newton iteration}\par\nobreak
\begin{description}[nosep]
	\item[$\blacktriangleright$] $\Phi:E_{b+1}^0\to F_b^0$ is the quadratic residual map, and $\Phi_i(z)=\cN((v_i^a,h_i^a)+z)$.
	
	\item[$\blacktriangleright$] In the layer construction, $z_i=(v_i,h_i)-(v_i^a,h_i^a)$ is the total correction at layer $i$.
	\item[$\blacktriangleright$] For the recursion and choice of $\mathfrak a_k,\delta_k$, see \eqref{eq:direct-newton-scale-schedule}. One has $\mathfrak a_\infty=\lim_{k\to\infty}\mathfrak a_k=3/2$.
	\item[$\blacktriangleright$] $\gamma_{\rm ball}$ is the exponent controlling the low-order correction in \eqref{eq:direct-newton-neighborhood}. The exponents $\gamma_{b_1},\gamma_{b_j}$ are taken from \eqref{eq:seed-Newton-neighborhood} and \eqref{eq:physical-layer-Newton-neighborhood}, respectively.
	\item[$\blacktriangleright$] $\mathcal K$ is the decay exponent in \eqref{eq:direct-newton-initial-residual}. At layer $i$, it is taken to be $N_i\log\lambda_i$.
	\item[$\blacktriangleright$] For the right inverse constants $C_{b_1}^{\rm lin},C_{b_j}^{\rm lin}$, see \eqref{eq:seed-uniform-linear-inverse} and \eqref{eq:physical-layer-uniform-linear-inverse}, respectively.
	\item[$\blacktriangleright$] For the constant $C_{b^*}^{\rm quad}$ in the quadratic estimate, see \eqref{eq:seed-uniform-quadratic-remainder}.
	\item[$\blacktriangleright$] $C_{\rm Newt}=1+B+3C\sum_{k\ge0}2^{-(k+1)}\delta_k^{-15}$.
	\item[$\blacktriangleright$] $K_{b_1},K_b$ are the values of $C_{\rm Newt}$ fixed before \eqref{eq:seed-Newton-threshold} and \eqref{eq:physical-layer-newton-threshold}, respectively.
	\item[$\blacktriangleright$] $D_{b_1},D_b$ are chosen above \eqref{eq:seed-Newton-final-choices} and \eqref{eq:physical-layer-newton-threshold}, respectively.
\end{description}

\vskip 0.2 true cm
{\bf \color{blue}{Conflict of interest}}
\vskip 0.2 true cm

{\bf On behalf of all authors, the corresponding author states that there is no conflict of interest.}

\vskip 0.2 true cm

{\bf \color{blue}{Data and code availability}}

\vskip 0.2 true cm

{\bf No new datasets were generated in this study.
	The Lean~4 source code accompanying this paper, together
	with instructions for reproducing the formal verification,
	is publicly available at
	\url{https://github.com/Majda-Conjecture/3D-Chaplygin-Gas}.}

\vskip 0.2 true cm

{\bf \color{blue}{Declaration on the use of AI}}

\vskip 0.2 true cm

{\bf The mathematical proofs, including the development
	of the arguments and the derivation of the estimates,
	were obtained with assistance from GPT-6.0 Astra (OpenAI)
	in Chat mode.
	GPT-6.1 Sol, GPT-6.2 Sol, GPT-6.0 Astra, and GPT-6.2 Astra
	(OpenAI) were subsequently used to refine the mathematical
	arguments, improve the exposition, and construct the
	formal proofs in Lean~4.}

\vskip 0.2 true cm

{\bf \color{blue}{The authors take full responsibility for the contents
	of this work.}}

\addtocontents{toc}{\protect\setcounter{tocdepth}{2}}

\end{document}